\pdfoutput=1
\documentclass[11pt,reqno]{amsart}

\usepackage[T1]{fontenc}
\usepackage{lmodern}
\usepackage{microtype}
\usepackage[a4paper,margin=2.33cm]{geometry}
\usepackage{amsmath,amssymb,mathtools,mathrsfs}
\usepackage{booktabs,longtable,array,tabularx}
\usepackage{enumitem}
\usepackage[dvipsnames]{xcolor}
\usepackage{tikz}
\usetikzlibrary{arrows.meta}
\usepackage[colorlinks=true,linkcolor=red,citecolor=blue,urlcolor=OliveGreen]{hyperref}
\usepackage{url}
\usepackage[nameinlink,noabbrev,capitalise,sort]{cleveref}

\allowdisplaybreaks
\hypersetup{
  pdftitle={Higher Gessel-Lucas congruences and logarithmic columns for the fifteen sporadic Apery-like sequences},
  pdfauthor={Santiago Pineda Montoya}
}

\newcommand{\Z}{\mathbb Z}
\newcommand{\Q}{\mathbb Q}
\newcommand{\Zp}{\mathbb Z_p}
\newcommand{\Qp}{\mathbb Q_p}
\newcommand{\Fp}{\mathbb F_p}
\newcommand{\CT}{\operatorname{CT}}
\newcommand{\row}{\mathfrak s}%
\newcommand{\pa}{\mathsf a}
\newcommand{\pb}{\mathsf b}
\newcommand{\pc}{\mathsf c}
\newcommand{\pd}{\mathsf d}
\newcommand{\sP}{\mathsf P}
\newcommand{\sR}{\mathsf R}
\newcommand{\spol}{\mathsf s}
\newcommand{\rA}{\mathbf A}
\newcommand{\rB}{\mathbf B}
\newcommand{\rC}{\mathbf C}
\newcommand{\rD}{\mathbf D}
\newcommand{\rE}{\mathbf E}
\newcommand{\rF}{\mathbf F}
\newcommand{\bz}{\mathfrak b_0}%
\newcommand{\bo}{\mathfrak b_1}
\newcommand{\bt}{\mathfrak b_2}
\newcommand{\ft}{\mathfrak t}%
\newcommand{\cb}{\operatorname{cb}}%

\newcommand{\Qone}{Q_{(1)}}
\newcommand{\Qtwo}{Q_{(2)}}
\newcommand{\Qa}{Q_{[1]}}
\newcommand{\Qb}{Q_{[2]}}
\newcommand{\prL}{\operatorname{pr}_{\mathbb L}}

\theoremstyle{plain}
\newtheorem{theorem}{Theorem}[section]
\newtheorem{proposition}[theorem]{Proposition}
\newtheorem{lemma}[theorem]{Lemma}
\newtheorem{corollary}[theorem]{Corollary}

\theoremstyle{definition}

\newtheorem{example}[theorem]{Example}
\theoremstyle{remark}
\newtheorem{remark}[theorem]{Remark}

\crefname{maintheorem}{Theorem}{Theorems}
\Crefname{maintheorem}{Theorem}{Theorems}

\newcounter{inssub}[section]
\renewcommand{\thetheorem}{\thesection.\arabic{theorem}\ifnum\value{inssub}>0\alph{inssub}\fi}
\newcommand{\OrigStmt}[1]{\setcounter{theorem}{#1}\addtocounter{theorem}{-1}\setcounter{inssub}{0}}
\newcommand{\InsStmt}{\addtocounter{theorem}{-1}\stepcounter{inssub}}
\newcommand{\AppStmt}{\setcounter{inssub}{0}}
\theoremstyle{definition}
\newtheorem*{definitionx}{Definition}
\numberwithin{equation}{section}
\title[Higher Gessel--Lucas congruences and logarithmic columns]{Higher Gessel--Lucas congruences\\ and logarithmic columns for the fifteen\\ sporadic Ap\'ery-like sequences}
\author[S. Pineda Montoya]{Santiago Pineda Montoya}
\date{December 9, 2026}
\makeatletter\@ifundefined{theHtheorem}{}{}\makeatother
\begin{document}
\begin{abstract}
Let $A$ be one of the fifteen sporadic Ap\'ery-like sequences and let $D$ be the
coefficient sequence of the canonical logarithmic solution of its
differential equation. For every prime $p\ge5$ and all integers $r,m\ge1$ we prove
\[
 v_p\bigl(p^rD(p^rm)-p^{r-1}D(p^{r-1}m)\bigr)
 \ge \lambda r-\lfloor\log_p m\rfloor ,
\]
where $\lambda\in\{2,3\}$ is the exponent of the scalar supercongruence
$A(p^rm)\equiv A(p^{r-1}m)\pmod{p^{\lambda r}}$; explicit exponents are given at
$p=2,3$, and the loss $\lfloor\log_p m\rfloor$ is shown to be attained.
As a consequence the Gessel--Lucas congruence of Straub, valid modulo $p^2$,
is extended to
$A(p^rm+k)\equiv(A(k)+p^rmD(k))A(p^{r-1}m)\pmod{p^{2r}}$ for $0\le k<p$,
together with its analogue for $D$, a quadratic refinement modulo $p^{3r}$, and
a third column for the nine recurrences of order three.
The arithmetic input is a family of descent theorems for all Taylor
coefficients of deformed binomial sums, valid for infinitely many
exponent patterns and at every prime. Further results are the leading
term of the defect for the four rows with $\lambda=2$, with a quadratic
character governing the dependence on $r$; an unconditional digit reduction
for the second solution of every recurrence at every prime, with sharp
denominators; a corrected formula for every offset below $p^r$; the exact
minimal dimension of linear digit schemes modulo $p^2$ and $p^3$; and the scalar
congruence modulo $2^{2r}$ with the sign normalization suggested by Straub.
\end{abstract}
\maketitle
\setcounter{tocdepth}{1}
\tableofcontents
\clearpage

\section{Introduction}\label{sec:main}
The subject is the action of the base-$p$ digits of the index on the solutions
of the recurrences of the fifteen sporadic Ap\'ery-like sequences, both on the
sequences themselves and on the coefficients of their logarithmic solutions.
The introduction states the problem, fixes the notation for the fifteen rows,
recalls the results against which the main theorems are measured, states these
theorems and outlines the method of proof.

\subsection{The problem}
The Ap\'ery numbers $\sum_k\binom nk^2\binom{n+k}k^2$ satisfy two classical
families of congruences. The \emph{supercongruences}
$A(p^rm)\equiv A(p^{r-1}m)\pmod{p^{3r}}$ compare two scales, and the
\emph{Lucas congruences} $A(pm+k)\equiv A(m)A(k)\pmod p$, $0\le k<p$, describe
one base-$p$ digit. Gessel \cite{Gessel1982} combined them at the first level:
modulo $p^2$ the value $A(pm+k)$ is $(A(k)+pmA'(k))A(m)$, where $A'$ is a
formal derivative of the sequence. Straub \cite{Straub2024} proved the same
statement for each of the fifteen sporadic Ap\'ery-like sequences of Zagier,
Almkvist--Zudilin and Cooper. The formal derivative that occurs is the
coefficient sequence of the logarithmic solution of the associated
differential equation; it will be called the \emph{logarithmic column} and
denoted by $D$.

Two questions are left open by the first-level statement. The first, asked in
\cite[Section~6]{Straub2024}, is whether the congruence persists at depth $r$
with the modulus $p^{2r}$ of the scalar supercongruence. The second is what
happens to the logarithmic column \emph{at the large index itself}: its
denominators grow with the index, and binomial summands that vanish at integer
arguments have nonzero derivatives, so no congruence for $D(p^rm)$ follows by
differentiating a congruence between integers. Both questions are answered
below for all fifteen sequences, and the method yields congruences for every
Taylor coefficient of large families of deformed binomial sums.

\subsection{The fifteen rows, jets and responses}\label{sec:rows}
Throughout, a \emph{row} $\row$ is one of the fifteen entries of
\cref{tab:rows}. Its sequence $A=A_\row$ is defined by $A(0)=1$, $A(n)=0$ for
$n<0$ and, for $n\ge0$, by one of the recurrences
\begin{align}
 (n+1)^2 A(n+1)&=(\pa n(n+1)+\pb)A(n)-\pc n^2A(n-1),\label{eq:typeI}\\
 (n+1)^3 A(n+1)&=(2n+1)(\pa n(n+1)+\pb)A(n)
                 -n(\pc n^2+\pd)A(n-1).\label{eq:typeII}
\end{align}
Recurrence \eqref{eq:typeI} is called type~I and has order $e=2$; recurrence
\eqref{eq:typeII} is called type~II and has order $e=3$. The parameters
$\pa,\pb,\pc,\pd$ are printed in sans-serif type to distinguish them from
local variables. The notation and signs follow
\cite[equations~(1)--(2), pp.~1--2 of the corrected author version]{Straub2024}.
The exponent $\lambda$ in the last column is the exponent of the scalar
supercongruence recalled in \eqref{eq:scalar-input}; it must not be confused
with the order $e$.
\begin{table}[ht]
\centering
\begin{tabular}{@{}lrrrrrr@{\qquad\qquad}lrrrrrr@{}}
\toprule
Row&$e$&$\pa$&$\pb$&$\pc$&$\pd$&$\lambda$&Row&$e$&$\pa$&$\pb$&$\pc$&$\pd$&$\lambda$\\\midrule
$\rA$&2&7&2&$-8$&--&3&$(\alpha)$&3&10&4&64&0&3\\
$\rB$&2&9&3&27&--&2&$(\eta)$&3&11&5&125&0&3\\
$\rC$&2&10&3&9&--&2&$(\varepsilon)$&3&12&4&16&0&3\\
$\rD$&2&11&3&$-1$&--&3&$(\gamma)$&3&17&5&1&0&3\\
$\rE$&2&12&4&32&--&2&$s_7$&3&13&4&$-27$&3&3\\
$\rF$&2&17&6&72&--&2&$s_{10}$&3&6&2&$-64$&4&3\\
$(\delta)$&3&7&3&81&0&3&$s_{18}$&3&14&6&192&$-12$&2\\
$(\zeta)$&3&9&3&$-27$&0&3&&&&&&&\\
\bottomrule
\end{tabular}
\caption{The fifteen rows. The rows $s_7,s_{10},s_{18}$ are the Cooper rows.}
\label{tab:rows}
\end{table}

Row labels are printed in bold ($\rA,\ldots,\rF$) or in parentheses
($(\alpha),\ldots,(\eta)$); thus $D_{\rD}$ is the logarithmic column of row
$\rD$. All fifteen sequences are integral; this follows, for instance, from the
Laurent polynomial representations of
\cite[Proposition~3.3, pp.~648--649]{Gorodetsky2023}, which are reproduced in
\cref{sec:digmin}.

Put
\[
 (\sP(x),\sR(x))=
 \begin{cases}
 (\pa x(x+1)+\pb,\ \pc x^2),& e=2,\\
 ((2x+1)(\pa x(x+1)+\pb),\ x(\pc x^2+\pd)),&e=3,
 \end{cases}
\]
Thus $\sP(n)$ and $\sR(n)$ are the coefficients of $A(n)$ and of $A(n-1)$ in
\eqref{eq:typeI} and \eqref{eq:typeII}, which both read
$(n+1)^eA(n+1)=\sP(n)A(n)-\sR(n)A(n-1)$; for instance $\sR(n)=\pc n^2$ for
type~I. Put also $c_0(x)=x^e$, $c_1(x)=-\sP(x-1)$, $c_2(x)=\sR(x-1)$, so that
both recurrences read $\sum_{i=0}^2 c_i(k)A(k-i)=0$ for $k\ge1$.

\begin{definitionx}[Jets and responses]\label{def:jets}
Let $T$ be an indeterminate; it plays the role of a perturbation of the index
$k$, and $\Q(T)$ is the field of rational functions in $T$. The
\emph{principal response} is the sequence of rational functions
$U_k(T)\in\Q(T)$ defined by $U_0=1$, $U_k=0$ for $k<0$ and
\begin{equation}\label{eq:Urec}
 \sum_{i=0}^2 c_i(k+T)U_{k-i}(T)=0\qquad(k\ge1).
\end{equation}
The \emph{boundary response} $W_k(T)$ is defined by $W_0=0$,
$W_1(T)=(1+T)^{-e}$ and \eqref{eq:Urec}, with $W$ in place of $U$, for $k\ge2$.
Since the denominators are products of factors $(i+T)^e$ with $1\le i\le k$,
both functions are regular at $T=0$. For a rational function $f$ regular at
$T=0$, $[T^j]f$ denotes the coefficient of $T^j$ in its Taylor expansion at
$T=0$. The \emph{jets} of the row are
\[
 J_j(k)=[T^j]U_k(T)\quad(j\ge0),\qquad A(k)=J_0(k),\qquad D(k)=J_1(k),
\]
and $W(k)=W_k(0)$. To indicate the row we write $J_{j,\row}$, $D_\row$,
and so on.
\end{definitionx}

In \eqref{eq:Urec} the coefficients of the recurrence are evaluated at the
perturbed index $k+T$. Thus, for a number $x$, the sequences $U_k(x)$ and
$W_k(x)$, $k\ge0$, are the two solutions of the recurrence translated to the
origin $x$, that is, of $(k+x)^ey_k=\sP(k+x-1)y_{k-1}-\sR(k+x-1)y_{k-2}$, with
the initial values $(y_0,y_1)=\bigl(1,\sP(x)/(1+x)^e\bigr)$ and
$\bigl(0,(1+x)^{-e}\bigr)$, respectively. At an integer $x=N$ they transfer the
values of $A$ at $N-1$ and $N$ to the index $N+k$:
$A(N+k)=U_k(N)A(N)-W_k(N)\,\sR(N)A(N-1)$ (\cref{prop:cocycle} at $T=0$). At
$x=0$ the first solution is $A$ itself: $U_k(0)=A(k)$. For example, for
the row $\rA$, $U_1(T)=(7T^2+7T+2)/(1+T)^2=2+3T+O(T^2)$, so that $A(1)=2$ and
$D(1)=3$.

Thus $J_0=A$, the first jet $D$ satisfies
\begin{equation}\label{eq:derrec}
 \sum_{i=0}^2\bigl(c_i(k)D(k-i)+c'_i(k)A(k-i)\bigr)=0\quad(k\ge1),\qquad
 D(u)=0\ \ (u\le0),
\end{equation}
and in general, writing $c_i^{[h]}(k)=[T^h]c_i(k+T)$,
\begin{equation}\label{eq:jetrec}
 k^e J_j(k)=-\!\!\!\sum_{\substack{0\le i\le2,\ 0\le h\le j\\(i,h)\ne(0,0)}}
 c_i^{[h]}(k)J_{j-h}(k-i)\qquad(k\ge1).
\end{equation}
The system \eqref{eq:jetrec} is triangular in $k$ and then in $j$, and for
$k<p$ all divisions are by $p$-adic units. The numbers $J_j(k)$ are
Hasse coefficients: the factorial is already divided out. Since
$U_1(T)=\sP(T)/(1+T)^e$,
\begin{equation}\label{eq:first-values}
 A(1)=\pb,\qquad D(1)=\sP'(0)-e\pb=
 \begin{cases}\pa-2\pb,&e=2,\\\pa-\pb,&e=3.\end{cases}
\end{equation}
It is shown in \cref{sec:propagation} that $F\log z+G$, with
$F=\sum A(k)z^k$ and $G=\sum D(k)z^k$, is the logarithmic solution of the
differential equation of the row; this explains the name logarithmic column.
The sequence $W(k)$ is the second solution of the recurrence, normalized by
$W(0)=0$, $W(1)=1$; it measures the effect of the value just before a block
of indices.

\subsection{Earlier results}
For each of the fifteen rows Malik and Straub
\cite[Theorem~3.1, p.~6 of the preprint]{MalikStraub2016} proved the Lucas
congruences $A(pm+k)\equiv A(m)A(k)\pmod p$ for $0\le k<p$. The scalar
supercongruences
\begin{equation}\label{eq:scalar-input}
 A(p^rm)\equiv A(p^{r-1}m)\pmod{p^{\lambda r}}\qquad(p\ge5,\ r,m\ge1)
\end{equation}
are the result of a long development. For $\lambda=3$ the sources are collected
in \cref{tab:scalar-sources}; the exponents are those of
\cite[Conjecture~3.1]{Straub2024}, and the programme is recorded in
\cite[Section~4 and Tables~1--2, p.~515]{OsburnSahuStraub2016} and
\cite[Sections~1.1 and 1.3, pp.~642--644]{Gorodetsky2023}. For every row and
every odd prime, Straub \cite[Theorem~1.1, p.~2]{Straub2024} proved
\eqref{eq:scalar-input} with $2r$ in place of $\lambda r$.
\begin{table}[ht]
\centering\small
\begin{tabularx}{\linewidth}{@{}lX@{}}\toprule
Rows & Source of \eqref{eq:scalar-input} with $\lambda=3$\\\midrule
$\rA,\rD,(\gamma),(\varepsilon),s_7,s_{10}$&
\cite[Theorem~1.2, pp.~504--505]{OsburnSahuStraub2016}, with exponent triples
$(3,0,0)$, $(2,1,0)$, $(2,2,0)$, $(2,0,2)$, $(2,1,1)$, $(4,0,0)$ respectively.\\
$(\eta)$&\cite[Example~3.1, (3.1)--(3.2), p.~513]{OsburnSahuStraub2016},
including $p=5$.\\
$(\alpha)$&\cite[Theorem~1.1, p.~2, with exponents $(2,1,1)$]{OsburnSahu2013}.\\
$(\zeta)$&\cite[Corollary~1.4, (1.13), p.~5 of the preprint]{Gorodetsky2019}.\\
$(\delta)$&\cite[Theorem~1.2, (1.4), p.~2 of the preprint]{AlinquantOsburn2024}.
The sign convention is that of their equation~(1.1).\\\bottomrule
\end{tabularx}
\caption{Sources for the scalar supercongruences with exponent $3r$ ($p\ge5$).
Page references to preprints refer to the versions listed in the
bibliography.}
\label{tab:scalar-sources}
\end{table}

The first-level Gessel--Lucas congruence
\begin{equation}\label{eq:straub-GL}
 A(pm+k)\equiv\bigl(A(k)+pmD(k)\bigr)A(m)\pmod{p^2}\qquad(0\le k<p)
\end{equation}
is due to Gessel \cite{Gessel1982} for $(\gamma)$ and to Straub
\cite[Theorem~1.3, p.~3]{Straub2024} for all fifteen rows; the corrected range
$0\le k<p$ is taken from \cite{StraubErrata}. For the extension of Gessel's
congruence to integer indices see
\cite[equations~(3)--(4), p.~2, and Theorem~8, equation~(10), p.~11]{RYK2021}.

For the second solution of the six type~I recurrences, Tsuruta
\cite[Theorem~1 and Proposition~4, pp.~10--13]{Tsuruta2026} proves the
congruence $p^2W(pk)\equiv A(p-1)^{-1}W(k)\pmod p$ for $p\ge5$ and $k$ up to the
first index at which $A$ vanishes modulo $p$, and in general under an
unproved hypothesis; the bound $\operatorname{lcm}(1,\ldots,n)^2W(n)\in\Z$ is
verified there numerically. For the root corrections modulo $p^3$ in the rows
with $\lambda=2$, closed forms in terms of Bernoulli polynomials are known for
row $\rC$ \cite[Theorem~2.2, p.~3]{Liu2024Bernoulli} and, in a preprint, for row
$\rF$ \cite[Theorem~1.4, p.~3]{MaoFranel2023}. At fixed precision, Beukers
gives a general construction of linear $p$-schemes and exhibits two
coordinates for the Ap\'ery numbers modulo $p^2$
\cite[discussion following Theorem~1.4 and Corollary~1.5, pp.~700--701]{Beukers2022};
bounds for the size of automata are given in
\cite[Theorem~3, p.~5 of the preprint]{RowlandYassawi2026} and
\cite[Theorem~1.2, p.~2, and Proposition~8.1, p.~27]{Shvets2026}, and the
extraction of initial digits by Cartier operators is treated in
\cite[Proposition~23, p.~13]{Kohen2026}.

\subsection{Main results}
Fix a prime $p$ and integers $r,m\ge1$, and write throughout
\[
 q=p^r,\quad N=p^rm,\quad M=p^{r-1}m,\quad
 \ell=\ell_p(m)=\lfloor\log_p m\rfloor,\quad
 \Delta_r(m)=p^rD(N)-p^{r-1}D(M).
\]
The first theorem is the counterpart of \eqref{eq:scalar-input} for the
logarithmic column.

\OrigStmt{1}
\begin{theorem}[Vertical logarithmic law]\label{thm:vertical}
For each of the fifteen rows $\row$, every prime $p$ and all $r,m\ge1$,
\[
 \Delta_r(m)\in p^{\,b_p(\row,r)-\ell}\Zp ,
\]
where $b_p(\row,r)=\lambda r$ for $p\ge5$ and, for $p=2,3$, the exponent
$b_p(\row,r)$ is given in \cref{tab:small-primes}.
\end{theorem}
\begin{table}[ht]
\centering
\begin{tabular}{@{}lcc@{}}
\toprule
Row $\row$& $b_3(\row,r)$& $b_2(\row,r)$\\\midrule
$\rA$&$3r$&$3r-2$\\
$\rB$&$2r$&$2r-1$\\
$\rC,\rE,\rF$&$2r$&$2r$\\
$\rD,(\zeta),(\eta),(\varepsilon),s_7$&$3r-1$&$3r-2$\\
$(\delta)$&$3r-1$&$\max(2r+1,3r-1)$\\
$(\alpha)$&$3r-1$&$3r-1$\\
$(\gamma),s_{10}$&$3r-1$&$3r$\\
$s_{18}$&$2r-1$&$2r$\\
\bottomrule
\end{tabular}
\caption{Guaranteed exponents in \cref{thm:vertical} at the two small primes.}
\label{tab:small-primes}
\end{table}

\Cref{thm:vertical} has the same exponent $\lambda r$ as the scalar
supercongruence \eqref{eq:scalar-input} of \cref{tab:scalar-sources} and of
\cite[Theorem~1.1]{Straub2024}, up to the loss $\ell=\lfloor\log_pm\rfloor$,
which vanishes for $m<p$ and cannot be removed in general
(\cref{thm:E-defect}\,(iii)). It is not a consequence of the scalar statement:
it is proved by comparing explicit deformations before the linear term is
extracted. For $\rB$ at $p=2$ one can take $2r$ except when $r=1$ and $m\ge3$ is
odd, in which case $v_2(\Delta_1(m))=1-\ell$
(\cref{cor:dyadic-BF-derivative}). At $p=3$ the exponent can be raised to
$2r+1$ for $\rB$ if $r\ge2$ and for $\rC,\rF$ if $r\ge3$
(\cref{prop:ternary-four}). Optimality is not claimed for every row and prime;
the loss at $(s_{18},3)$ is necessary already for $r=m=1$.

The second theorem extends \eqref{eq:straub-GL} to depth $r$. For $0\le k<p$
put
\[
 U^{(1)}=A(k)+ND(k),\qquad U^{(2)}=A(k)+ND(k)+N^2J_2(k),
\]
and define the \emph{boundary data} at the index preceding $N$ by
\begin{equation}\label{eq:boundary-data}
 \mathfrak b_j=\mathfrak b_j(N)=[T^j]\,\sR(N+T)\,U_{N-1}(T)
 =\sum_{i=0}^{j}\frac{\sR^{(j-i)}(N)}{(j-i)!}\,J_i(N-1)\qquad(j\ge0),
\end{equation}
where $\sR$ is the polynomial of the recurrence and $U_{N-1}$ is the
principal response, both defined in \cref{sec:rows}, and $[T^j]$ is the
coefficient of $T^j$ at $T=0$. Thus $\mathfrak b_j$ is the $j$th Taylor
coefficient of the factor $\sR(N+T)U_{N-1}(T)$ of the last term of the cocycle
identity (\cref{prop:cocycle}), which carries the value of the sequence at
the index $N-1$ into the block starting at $N$. In particular
$\bz=\sR(N)A(N-1)$ and $\bo=\sR'(N)A(N-1)+\sR(N)D(N-1)$.

\OrigStmt{2}
\begin{theorem}[A digit after a multiple of $p^r$]\label{thm:digit-main}
Let $0\le k<p$.
\begin{enumerate}[label=\textup{(\roman*)}]
\item For all odd primes and all fifteen rows,
\begin{equation}\label{eq:first-main}
 A(N+k)\equiv U^{(1)}A(M)\pmod {p^{2r}}.
\end{equation}
\item For $p\ge5$, and also for $p=3$ outside $s_{18}$,
\begin{equation}\label{eq:first-tan}
 p^rD(N+k)\equiv U^{(1)}\,p^{r-1}D(M)+p^rD(k)A(M)\pmod {p^{2r-\ell}}.
\end{equation}
For $s_{18}$ at $p=3$ the exponent in \eqref{eq:first-tan} is reduced by one.
\item For the ten rows with $\lambda=3$ and $p\ge5$,
\begin{align}
 A(N+k)&\equiv U^{(2)}A(M)-W(k)\,\bz \pmod {p^{3r}},\label{eq:second-A}\\
 p^rD(N+k)&\equiv U^{(2)}\,p^{r-1}D(M)+p^r\bigl(D(k)+2NJ_2(k)\bigr)A(M)
              -p^rW(k)\,\bo\pmod {p^{3r-\ell}}.\label{eq:second-D}
\end{align}
The two terms involving the preceding index can be dropped for type~II with
$\pd=0$.
\end{enumerate}
All congruences extend to $m=0$ by the normalizations above.
\end{theorem}

For $r=1$, part~(i) is \eqref{eq:straub-GL}, that is,
\cite[Theorem~1.3]{Straub2024}. For general $r$ it improves the modulus from
$p^2$ to $p^{2r}$ and answers the question of \cite[Section~6]{Straub2024} for
one free final digit and an arbitrary leading part $m$; part~(iii) gives the
refinement modulo $p^{3r}$ suggested by the cubic exponents. Parts~(ii)
and~(iii) concern the logarithmic column and have no counterpart in the
earlier literature. For $1\le m<p$ the loss $\ell$ vanishes, and
\eqref{eq:first-main}--\eqref{eq:first-tan} give a triangular action on the two
columns with common diagonal $U^{(1)}$ and lower-left entry $p^rD(k)$. The
restriction $k<p$ is essential in the linear formula
(\cref{ex:long-offset}); it is removed in \cref{thm:F-response}.

\AppStmt
\begin{theorem}[Third column]\label{thm:C-third}
For each of the nine type~II rows put
$\mathcal J(i,y)=A(i)+yD(i)+y^2J_2(i)$. Let $p\ge11$, $1\le3m<p$ and
$0\le k<p$. Let $\xi$ be an indeterminate and $Y=N+p^r\xi$. Then, in
$\Qp[\xi]/(\xi^3)$, that is, coefficientwise modulo $\xi^3$,
\begin{equation}\label{eq:third-simple}
 \mathcal J(N+k,p^r\xi)
 \equiv\mathcal J(k,Y)\,\mathcal J(M,p^{r-1}\xi)
 -W_k(Y)\,\sR(Y)\,\mathcal J(N-1,p^r\xi)\pmod{p^{\lambda r}} .
\end{equation}
The last term can be omitted for $\pd=0$. For all primes and all $m\ge1$ the
congruence holds with the explicit modulus of \cref{cor:dual-block}.
\end{theorem}

The next theorem contains the arithmetic input in a form that is not
restricted to the fifteen rows. For integers $a\ge2$ and $b\ge0$ let
$J_{a,b;j}(n)$ be the coefficient of $z^j$ in the polynomial
\begin{equation}\label{eq:Sab}
 \sum_{k=0}^n\binom{n+z}k^a\binom{n+z+k}k^b .
\end{equation}
For integers $a,b\ge1$, $c\ge0$ with $a+\min(b,c)\ge2$ let
$\mathcal B_j(n)=\mathcal B_{a,b,c;j}(n)$ be the coefficient of $z^j$ in
\begin{equation}\label{eq:Dabc}
 \sum_{k=0}^n\binom{n+z}k^a\binom{2k}k^b
 \left(\binom{2(n-k)}{n-k}
 \frac{\prod_{i=1}^{2(n-k)}(1+2z/i)}{\prod_{i=1}^{n-k}(1+z/i)^2}\right)^{c}.
\end{equation}
In both cases the coefficient of $z^0$ is the binomial sum itself, and the
coefficient of $z^1$ is the same sum weighted by harmonic numbers, for
instance
$J_{a,b;1}(n)=\sum_k\binom nk^a\binom{n+k}k^b\bigl(a(H_n-H_{n-k})+b(H_{n+k}-H_n)\bigr)$.

\AppStmt
\begin{theorem}[Descent for all Taylor coefficients]\label{thm:D-descent}
Let $p$ be any prime, $r,m\ge1$ and $j\ge0$.
\begin{enumerate}[label=\textup{(\roman*)}]
\item For all integers $a\ge2$, $b\ge0$,
\[
 p^{jr}J_{a,b;j}(N)-p^{j(r-1)}J_{a,b;j}(M)\in p^{3r-v_p(12)-j\ell}\Zp .
\]
\item For all integers $a,b\ge1$, $c\ge0$ with $a+\min(b,c)\ge2$, put
$\mu=\min(3,a+\min(b,c))$. Then
\[
 p^{jr}\mathcal B_j(N)-p^{j(r-1)}\mathcal B_j(M)
 \in p^{\mu r-v_p(6)\mathbf1_{\mu=3}-j\ell}\Zp .
\]
\item Let $\Theta\in\Zp[x_1,\ldots,x_d]$ have constant term $1$ and factor over
a finite extension of $\Qp$ as a product of linear forms
$1+\sum_ib_{\nu i}x_i$ with integral coefficients. Let
$\mathbb L\subseteq\Z^d$ be a subgroup containing the support of $\Theta$, and
assume that the power sums
$\mathsf p(\mathbf a)=\sum_\nu\prod_i b_{\nu i}^{a_i}$ satisfy
$\mathsf p(p\mathbf a)=\mathsf p(\mathbf a)$ for all nonnegative
$\mathbf a\in\mathbb L$. Let $\mathbf u\in\mathbb L$ be nonzero with nonnegative
entries, fix a sign, and put
$E_j(n)=\CT\bigl((\pm\mathbf x^{-\mathbf u}\Theta)^n(\log\Theta)^j\bigr)$.
For odd $p$,
\[
 p^{jr}E_j(N)-p^{j(r-1)}E_j(M)\in p^{2r-j\ell'}\Zp,\qquad
 \ell'=\ell_p\bigl(m\max_iu_i\bigr).
\]
\end{enumerate}
\end{theorem}

Part~(i) is \cref{thm:direct-poly}, proved there for independent perturbations
of all binomial factors; variants with moving lower indices are
\cref{thm:dual-multivar}. Part~(ii) is \cref{thm:direct-central,thm:dual-central-all},
and part~(iii) is \cref{cor:vertex-linear-forms}, a consequence of the
transfer theorem for vertex moments, \cref{thm:vertex-transfer}. For $j=0$ and $p\ge5$,
part~(i) is the supercongruence of
\cite[Theorem~1.2]{OsburnSahuStraub2016} for the sums $S(n;a,b,0)$, and
part~(ii) with $b,c\ge1$, $a\ge2$ is \cite[Theorem~1.1]{OsburnSahu2013}; both
go back to the method of Coster. \Cref{thm:D-descent} extends these results in
three directions: to every Taylor coefficient $j\ge1$, with the explicit loss
$j\ell$; to the primes $2$ and $3$, with the explicit losses $v_p(12)$ and
$v_p(6)$; and, in part~(ii), to the patterns with $a+\min(b,c)=2$, which
include the rows $\rC$ and $\rE$. The identification of the first Taylor
coefficients with the logarithmic column, and of the second ones with $J_2$,
is a separate step, carried out row by row with explicit telescoping
certificates.

For the four type~I rows with $\lambda=2$ the defect in \cref{thm:vertical} can
be computed. For $p\ge5$ put
\[
 u_p=\frac{A(p)-A(1)}{p^2}\bmod p,\qquad
 \chi=\begin{cases}\chi_{-3}(p)&\text{for }\rB,\rC,\rF,\\
 \chi_{-4}(p)&\text{for }\rE,\end{cases}
\]
where $\chi_{-3}(p)=\pm1$ according as $p\equiv\pm1\pmod3$ and
$\chi_{-4}(p)=(-1)^{(p-1)/2}$.

\AppStmt
\begin{theorem}[Leading defect and sharpness]\label{thm:E-defect}
Let $\row\in\{\rB,\rC,\rE,\rF\}$ and $p\ge5$. Then $u_p$ is well defined, and
for all $r,m\ge1$:
\begin{enumerate}[label=\textup{(\roman*)}]
\item $A(pm)\equiv A(m)+p^2u_p\,m^2A(m-1)\pmod{p^3}$;
\item $p^{-2r}\bigl(A(N)-A(M)\bigr)\equiv u_p\chi^{r-1}m^2A(m-1)$ and
$p^{\ell-2r}\Delta_r(m)\equiv u_p\chi^{r-1}p^\ell\bigl(2mA(m-1)+m^2D(m-1)\bigr)$
modulo $p$;
\item in row $\rB$, if $u_p\ne0$ (for instance $p=5$) and $m=p^\ell+1$ with
$\ell\ge1$, then $v_p(\Delta_r(m))=2r-\ell$ for every $r\ge1$.
\end{enumerate}
\end{theorem}

Part~(i) is \cref{lem:ghostscalar}; it is uniform in the four rows and uses only
the constant $u_p$ extracted from the first block. Closed forms for $u_p$ in
terms of Bernoulli polynomials are given for $\rC$ in
\cite[Theorem~2.2]{Liu2024Bernoulli} and for $\rF$ in
\cite[Theorem~1.4]{MaoFranel2023}; no proof below depends on them. Part~(ii)
(\cref{thm:bf-leading-character,thm:ce-moment-extension}) extends the root
correction to every depth and to the logarithmic column, and in fact to all
logarithmic moments; the dependence on $r$ is through the character value
$\chi\equiv A(p-1)\pmod p$. Part~(iii) is \cref{cor:bf-sharp-all} and shows
that the loss $\ell$ in \cref{thm:vertical} is attained for every number of
leading digits.

The next theorem concerns the two responses at an arbitrary index. Write
$d_K=\operatorname{lcm}(1,\ldots,K)$, $d_0=1$.

\AppStmt
\begin{theorem}[Responses at arbitrary offsets]\label{thm:F-response}
Fix a row, a prime $p$ and $w\ge0$, and write $K=p^wk+l$ with $0\le k<p$ and
$0\le l<p^w$.
\begin{enumerate}[label=\textup{(\roman*)}]
\item In $\Zp[[Z]]$,
\[
 U_K(p^wZ)\equiv A(l)\,U_k(Z),\qquad
 p^{ew}W_K(p^wZ)\equiv A(l)\,A(p^w-1)\,W_k(Z)\pmod p .
\]
In particular $d_K^{\,j}J_j(K)\in\Z$ and $d_K^{\,e+j}[T^j]W_K(T)\in\Z$ for all
$j,K\ge0$.
\item For every offset $0\le K<p^r$ there are Taylor polynomials $U^\flat$ of
$U_K$ and $W^\flat$ of $W_K$, of degrees at most $3r$ and $4r$, such that
\[
 A(N+K)\equiv U^\flat(N)A(M)-W^\flat(N)\,\bz
\]
modulo $p^{\lambda r}$ for $p\ge5$ and modulo $p^{2r}$ for $p=3$, with the
analogous statement for $D$ and for $p=2$ given in \cref{thm:alloffsets}.
\end{enumerate}
\end{theorem}

Part~(i) is \cref{thm:jetden}. Specialized to $Z=0$, $w=1$ and $l=0$ it reads
$p^{e}W(pk)\equiv A(p-1)W(k)\pmod p$, which for the six type~I rows is the
congruence of \cite[Theorem~1]{Tsuruta2026} (there $A(p-1)\equiv\pm1$). The
present statement is unconditional: it requires neither $p\ge5$ nor a
restriction to indices below the first zero of $A$ modulo $p$, and it does not
use the hypothesis of that reference. It holds for all fifteen rows, for every
prime power scale $p^w$, for every final part $l$, and for all Taylor
coefficients; and it proves the denominator bound
$d_K^{\,e}W(K)\in\Z$, verified numerically for type~I in
\cite[Section~1]{Tsuruta2026}. Part~(ii) removes the restriction $k<p$ of
\cref{thm:digit-main} at the cost of finitely many Taylor terms and of the
boundary data at the upper scale.

\AppStmt
\begin{theorem}[Minimal linear dimensions]\label{thm:G-dimension}
For every row and every prime the minimal dimension of a linear digit scheme
for $A$ modulo $p^2$ and modulo $p^3$ is determined. For $p\ge5$ the minimum
modulo $p^3$ is four for the type~I rows and the Cooper rows and three for the
type~II rows with $\pd=0$, with five explicit exceptions at $p=5,7$; the
complete list, including $p=2,3$, is \cref{thm:digmin}.
\end{theorem}

\Cref{thm:G-dimension} complements the constructions of
\cite{Beukers2022}, which give upper bounds, and the two-coordinate
description modulo $p^2$ noted in \cite[Section~1]{Straub2024}: it shows which
of these descriptions are minimal, and that torsion in the module generated by
the digit sections must be kept.

\AppStmt
\begin{theorem}[The prime two]\label{thm:H-two}
Let $\epsilon_\row=-1$ for $\rB,(\delta),(\eta)$ and $\epsilon_\row=1$
otherwise, and put $\widetilde A(j)=\epsilon_\row^jA(j)$,
$\widetilde D(j)=\epsilon_\row^jD(j)$. For all fifteen rows, $r\ge1$, $m\ge0$
and $k\in\{0,1\}$,
\[
 \widetilde A(2^rm+k)\equiv\bigl(\widetilde A(k)+2^rm\widetilde D(k)\bigr)
 \widetilde A(2^{r-1}m)\pmod{2^{2r}} .
\]
\end{theorem}

\Cref{thm:H-two} is \cref{thm:dyadic}. For $k=0$ it extends
\cite[Theorem~1.1]{Straub2024}, which is stated for $p\ge3$, to $p=2$ with the
sign normalization suggested after that theorem; the three sign changes are
forced. Finally, \cref{sec:formal} identifies the integral formal Frobenius
matrices attached to the fifteen rows and their relation to the two-digit
truncation (\cref{prop:mirror,thm:formal-frobenius}).

\subsection{Method of proof}
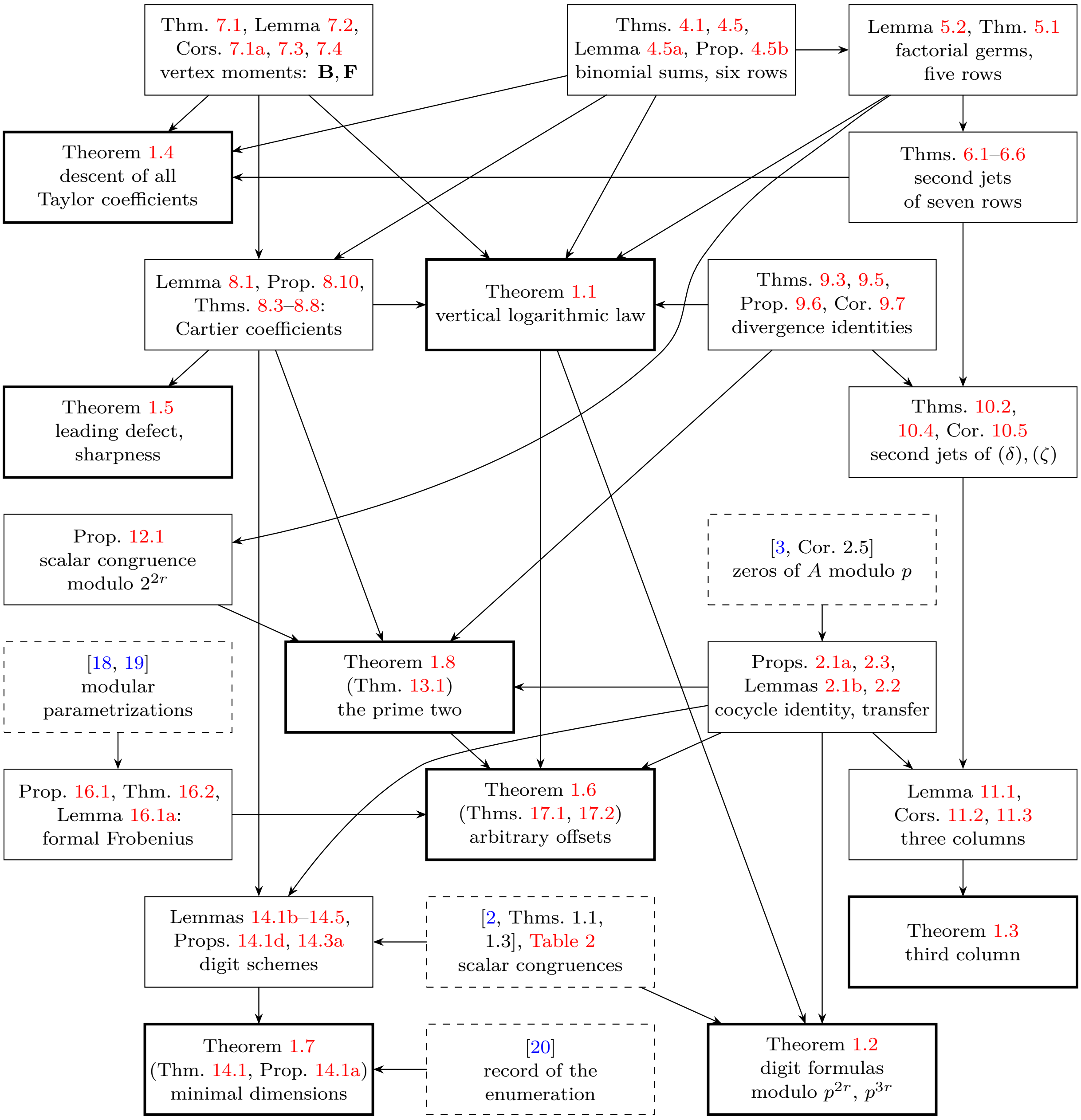
\begin{figure}[!tp]
\centering
\begin{tikzpicture}[
  res/.style={draw, rectangle, align=center, font=\scriptsize, inner sep=1.5pt,
    execute at begin node={\hyphenpenalty=10000\exhyphenpenalty=10000},
    text width=3.20cm, minimum width=3.40cm, minimum height=1.35cm},
  thm/.style={res, line width=1.1pt},
  ext/.style={res, dashed},
  dep/.style={-{Stealth[length=1.6mm,width=1.2mm]}, line width=0.45pt}]
\node[ext] (EXTG) at (12.193,8.271) {\cite[Cor.~2.5]{Gorodetsky2023}\\ zeros of $A$ modulo $p$};
\node[ext] (EXTS) at (7.993,2.570) {\cite[Thms.~1.1, 1.3]{Straub2024}, \cref{tab:scalar-sources}\\ scalar congruences};
\node[ext] (EXTC) at (1.693,6.370) {\cite{Cooper2012,Cooper2024}\\ modular parametrizations};
\node[ext] (EXTZ) at (7.993,0.670) {\cite{PinedaZenodo2026}\\ record of the enumeration};
\node[res] (TRC) at (12.193,6.370) {Props.~\ref{prop:cocycle}, \ref{prop:transfer}, Lemmas~\ref{lem:tail}, \ref{lem:preceding}\\ cocycle identity, transfer};
\node[res] (S4) at (10.093,15.870) {Thms.~\ref{thm:direct-poly}, \ref{thm:direct-central}, Lemma~\ref{lem:direct-gosper}, Prop.~\ref{prop:direct-identify}\\ binomial sums, six rows};
\node[res] (S5) at (14.293,15.870) {Lemma~\ref{lem:dual-normalization}, Thm.~\ref{thm:dual-vertical}\\ factorial germs, five rows};
\node[res] (S6) at (14.293,13.970) {Thms.~\ref{thm:dual-multivar}--\ref{thm:dual-18}\\ second jets of seven rows};
\node[res] (S7) at (3.793,15.870) {Thm.~\ref{thm:vertex-transfer}, Lemma~\ref{lem:vertex-BF}, Cors.~\ref{cor:vertex-linear-forms}, \ref{cor:vertex-BF}, \ref{cor:vertex-two}\\ vertex moments: $\rB,\rF$};
\node[res] (S8) at (3.793,12.070) {Lemma~\ref{lem:ghostscalar}, Prop.~\ref{prop:ternary-four},\\ Thms.~\ref{thm:bf-leading-character}--\ref{thm:ce-moment-extension}:\\ Cartier coefficients};
\node[res] (S9) at (12.193,12.070) {Thms.~\ref{thm:delta-signed-poly}, \ref{thm:zeta-signed-poly}, Prop.~\ref{prop:dz-two}, Cor.~\ref{cor:dz-two-scalar}\\ divergence identities};
\node[res] (S10) at (14.293,10.171) {Thms.~\ref{thm:delta-J2}, \ref{thm:zetasquare-descent}, Cor.~\ref{cor:zetasquare-jet}\\ second jets of $(\delta),(\zeta)$};
\node[res] (S11) at (14.293,4.470) {Lemma~\ref{lem:third-denominator}, Cors.~\ref{cor:dual-moments}, \ref{cor:dual-block}\\ three columns};
\node[res] (S12) at (1.693,8.271) {Prop.~\ref{prop:scalar-eleven-two}\\ scalar congruence modulo $2^{2r}$};
\node[res] (S14) at (3.793,2.570) {Lemmas~\ref{lem:dg-second}--\ref{lem:dgrestrict}, Props.~\ref{prop:dg-mu}, \ref{prop:dg-scheme}\\ digit schemes};
\node[res] (S16) at (1.693,4.470) {Prop.~\ref{prop:mirror}, Thm.~\ref{thm:formal-frobenius},\\ Lemma~\ref{lem:fundamental}:\\ formal Frobenius};
\node[thm] (T11) at (7.993,12.070) {Theorem~\ref{thm:vertical}\\ vertical logarithmic law};
\node[thm] (T12) at (12.193,0.670) {Theorem~\ref{thm:digit-main}\\ digit formulas modulo $p^{2r}$, $p^{3r}$};
\node[thm] (T13) at (14.293,2.570) {Theorem~\ref{thm:C-third}\\ third column};
\node[thm] (T14) at (1.693,13.970) {Theorem~\ref{thm:D-descent}\\ descent of all Taylor coefficients};
\node[thm] (T15) at (1.693,10.171) {Theorem~\ref{thm:E-defect}\\ leading defect, sharpness};
\node[thm] (T16) at (7.993,4.470) {Theorem~\ref{thm:F-response} (Thms.~\ref{thm:jetden}, \ref{thm:alloffsets})\\ arbitrary offsets};
\node[thm] (T17) at (3.793,0.670) {Theorem~\ref{thm:G-dimension} (Thm.~\ref{thm:digmin}, Prop.~\ref{prop:digmin-two})\\ minimal dimensions};
\node[thm] (T18) at (5.894,6.370) {Theorem~\ref{thm:H-two} (Thm.~\ref{thm:dyadic})\\ the prime two};
\draw[dep] (12.193,7.595) .. controls (12.193,7.483) and (12.193,7.366) .. (12.193,7.250) -- (12.193,7.044);%
\draw[dep] (6.297,2.570) .. controls (6.099,2.570) and (5.896,2.570) .. (5.695,2.570) -- (5.496,2.570);%
\draw[dep] (9.486,1.895) .. controls (9.823,1.742) and (10.183,1.579) .. (10.527,1.424) -- (10.705,1.343);%
\draw[dep] (1.693,5.695) .. controls (1.693,5.583) and (1.693,5.466) .. (1.693,5.350) -- (1.693,5.144);%
\draw[dep] (6.297,0.670) .. controls (6.099,0.670) and (5.896,0.670) .. (5.695,0.670) -- (5.496,0.670);%
\draw[dep] (12.940,5.695) .. controls (13.088,5.561) and (13.246,5.418) .. (13.399,5.280) -- (13.549,5.144);%
\draw[dep] (10.492,6.096) .. controls (8.864,5.823) and (6.600,5.418) .. (6.229,5.211) .. controls (5.453,4.778) and (4.785,4.008) .. (4.347,3.411) -- (4.229,3.247);%
\draw[dep] (12.193,5.694) .. controls (12.193,4.661) and (12.193,2.691) .. (12.193,1.549) -- (12.193,1.345);%
\draw[dep] (10.701,5.695) .. controls (10.364,5.542) and (10.003,5.380) .. (9.659,5.224) -- (9.481,5.144);%
\draw[dep] (10.488,6.370) .. controls (9.655,6.370) and (8.650,6.370) .. (7.792,6.370) -- (7.589,6.370);%
\draw[dep] (11.789,15.870) .. controls (11.988,15.870) and (12.191,15.870) .. (12.391,15.870) -- (12.591,15.870);%
\draw[dep] (8.981,15.200) .. controls (7.892,14.543) and (6.232,13.541) .. (5.084,12.849) -- (4.905,12.741);%
\draw[dep] (9.718,15.191) .. controls (9.368,14.559) and (8.846,13.614) .. (8.468,12.929) -- (8.365,12.744);%
\draw[dep] (8.393,15.486) .. controls (6.999,15.171) and (5.026,14.724) .. (3.582,14.398) -- (3.391,14.354);%
\draw[dep] (14.293,15.195) .. controls (14.293,15.083) and (14.293,14.966) .. (14.293,14.849) -- (14.293,14.643);%
\draw[dep] (13.212,15.197) .. controls (12.982,15.044) and (12.744,14.877) .. (12.530,14.711) .. controls (11.534,13.941) and (11.172,13.828) .. (10.430,12.811) .. controls (10.003,12.227) and (10.285,11.824) .. (9.757,11.329) .. controls (8.035,9.713) and (5.373,8.927) .. (3.584,8.562) -- (3.392,8.524);%
\draw[dep] (13.182,15.200) .. controls (12.092,14.543) and (10.432,13.541) .. (9.284,12.849) -- (9.104,12.741);%
\draw[dep] (14.293,13.291) .. controls (14.293,12.664) and (14.293,11.730) .. (14.293,11.047) -- (14.293,10.844);%
\draw[dep] (12.594,13.970) .. controls (10.252,13.970) and (6.044,13.970) .. (3.598,13.970) -- (3.396,13.970);%
\draw[dep] (3.793,15.191) .. controls (3.793,14.564) and (3.793,13.630) .. (3.793,12.947) -- (3.793,12.744);%
\draw[dep] (4.535,15.200) .. controls (5.250,14.552) and (6.334,13.572) .. (7.097,12.881) -- (7.245,12.747);%
\draw[dep] (3.047,15.195) .. controls (2.898,15.061) and (2.741,14.918) .. (2.588,14.780) -- (2.437,14.643);%
\draw[dep] (3.793,11.387) .. controls (3.793,9.696) and (3.793,5.316) .. (3.793,3.442) -- (3.793,3.247);%
\draw[dep] (5.490,12.070) .. controls (5.687,12.070) and (5.891,12.070) .. (6.091,12.070) -- (6.291,12.070);%
\draw[dep] (3.047,11.395) .. controls (2.898,11.261) and (2.741,11.118) .. (2.588,10.980) -- (2.437,10.844);%
\draw[dep] (4.042,11.394) .. controls (4.425,10.357) and (5.155,8.375) .. (5.575,7.235) -- (5.645,7.046);%
\draw[dep] (12.940,11.395) .. controls (13.088,11.261) and (13.246,11.118) .. (13.399,10.980) -- (13.549,10.844);%
\draw[dep] (10.497,12.070) .. controls (10.299,12.070) and (10.096,12.070) .. (9.895,12.070) -- (9.696,12.070);%
\draw[dep] (11.446,11.394) .. controls (10.281,10.340) and (8.036,8.309) .. (6.787,7.179) -- (6.640,7.046);%
\draw[dep] (14.293,9.494) .. controls (14.293,8.461) and (14.293,6.491) .. (14.293,5.349) -- (14.293,5.146);%
\draw[dep] (14.293,3.795) .. controls (14.293,3.683) and (14.293,3.566) .. (14.293,3.449) -- (14.293,3.243);%
\draw[dep] (3.186,7.595) .. controls (3.523,7.443) and (3.883,7.280) .. (4.227,7.124) -- (4.405,7.044);%
\draw[dep] (3.793,1.895) .. controls (3.793,1.783) and (3.793,1.665) .. (3.793,1.549) -- (3.793,1.343);%
\draw[dep] (3.398,4.470) .. controls (4.232,4.470) and (5.237,4.470) .. (6.095,4.470) -- (6.298,4.470);%
\draw[dep] (8.243,11.391) .. controls (8.969,9.423) and (11.071,3.717) .. (11.875,1.534) -- (11.945,1.346);%
\draw[dep] (7.993,11.396) .. controls (7.993,10.016) and (7.993,6.870) .. (7.993,5.339) -- (7.993,5.144);%
\draw[dep] (6.640,5.695) .. controls (6.788,5.561) and (6.945,5.418) .. (7.099,5.280) -- (7.250,5.144);%
\end{tikzpicture}
\caption{Dependencies among the results. An arrow from one box to another means that results of the first box are used in the proofs of the second. Thick frames mark the main theorems of \cref{sec:main}, and dashed frames mark results quoted from the literature and the computational record deposited with the manuscript. An arrow that follows from two others through an intermediate box is omitted unless it ends at a main theorem. Not drawn are Lemmas~\ref{lem:logsol}, \ref{lem:wronskian}, \ref{cor:D-denominators} and Lemmas~\ref{lem:translated-W}--\ref{lem:direct-vand}, which enter almost every proof; the certificates of Appendices~\ref{app:dz} and~\ref{app:expanded}, which belong to \cref{lem:direct-gosper,lem:dual-normalization} and to \eqref{eq:dz-certificate}; the use of \cref{lem:gamma-local} in the proof of \cref{lem:zeta-identify} and of the Lucas congruences of \cite{MalikStraub2016} in the proof of \cref{thm:jetden}; and \cref{cor:small-block,prop:transverse,prop:digmatrix}, which are not used in other proofs.}
\label{fig:dependencies}
\end{figure}

\Cref{fig:dependencies} shows which results enter the proof of each main
theorem and how the sections depend on one another; the following paragraphs
describe the steps. The proof of \cref{thm:digit-main,thm:C-third,thm:F-response} rests on an exact
identity between rational functions, the cocycle identity
\[
 U_{N+k}(T)=U_k(N+T)\,U_N(T)-W_k(N+T)\,\sR(N+T)\,U_{N-1}(T)
\]
of \cref{prop:cocycle}. It reduces every statement about a block of indices to
three inputs: a radial comparison of the jets at $N$ and $M$, a bound for the
boundary data, and a bound for the denominators of the Taylor coefficients of
the two responses. The radial comparison for the first jet is
\cref{thm:vertical}. Its proof uses four models. Deformed binomial sums treat
$\rA,\rC,\rD,\rE,(\gamma),s_{10}$ (\cref{sec:direct-six}); finite factorial
germs give $(\alpha),(\varepsilon),(\eta),s_7,s_{18}$ (\cref{sec:dual-five});
logarithmic moments at a vertex of a Laurent polynomial give $\rB,\rF$
(\cref{sec:vertex-transfer}) and, with one Cartier computation, the leading
defect for $\rB,\rC,\rE,\rF$ (\cref{sec:ghostscalar}); and for
$(\delta),(\zeta)$ two divergence identities recover the canonical
logarithmic solution, after which a signed multinomial table and a
triangular double sum are compared as polynomials (\cref{sec:dz}). In each
model the congruence is proved for a deformation with a free parameter, and
the identification of its Taylor coefficients with the jets of the recurrence
is a separate exact statement proved by a telescoping certificate. The third
column requires second Taylor coefficients; these are obtained in
\cref{sec:dual-extra,sec:delta-second,sec:zeta-rect} by averaging over several
translations of the summation index, which cancels the boundary terms of the
certificates. The denominators of the responses are controlled in
\cref{sec:alloffsets} through the integral triangular form of the
differential system.

\subsection*{Finite verifications}
Some steps of the proofs are finite computations in exact integer or rational
arithmetic. They are of three kinds.
\begin{enumerate}[label=\textup{(\alph*)}]
\item \emph{Telescoping identities.} A recurrence for a sum is proved by
exhibiting an explicit function, its \emph{certificate}, whose difference in
the summation variable is the required combination of summands. Such an
identity is an identity between explicit polynomials or rational functions,
its proof is their expansion, and the way in which the certificate was found
plays no role. For the six identities of \cref{lem:direct-gosper} and the five
identities of \cref{lem:dual-normalization} the expansions are written out in
\cref{app:expanded}, and \eqref{eq:vertex-cert} for $\rF$ is reduced in the
text to three identities between explicit Laurent polynomials. For the two
divergence identities \eqref{eq:dz-certificate} with the vectors of
\cref{app:dz} and the polynomial identity \eqref{eq:zeta-rect-poly}, all the
data are printed and the expansion is routine but long. This is the standard way of proving the
recurrences of these sequences: in \cite[end of Section~3]{Cooper2012},
\cite[Section~1]{Cooper2024} and \cite[proof of Proposition~3.3]{Gorodetsky2023}
they are obtained from implementations of creative telescoping, and the same
method is invoked for the formal derivatives in
\cite[Examples~4.1--4.2]{Straub2024}. Here every certificate is printed, so
that each identity can be checked independently of any implementation.
\item \emph{Finite tables}: the constant terms for $n\le2$ that give the
initial values in the proof of \cref{lem:delta-J2-id}, and the Cartier
coefficients at the prime $3$ in \cref{prop:ternary-four,lem:dgtern}. They are
obtained by
finitely many multiplications of explicit Laurent polynomials with integer
coefficients.
\item \emph{Finite linear algebra}: the pivots of the matrices
$\mathfrak N_p$, the two greatest common divisors that isolate the exceptional
pairs of a row and a prime in \cref{sec:dg-odd}, and the enumeration of
sections modulo $8$ in \cref{sec:dg-binary}. These enter only the exact values
of the minimal dimensions in \cref{thm:G-dimension}.
\end{enumerate}
No step uses floating-point arithmetic or a search without an a priori bound.
\Cref{thm:vertical,thm:digit-main,thm:C-third} depend on~(a) and on the
tables for $n\le2$ in~(b) only, and for them every identity and every table is
stated in the text with all its data; the program archived in
\cite{PinedaZenodo2026} repeats these verifications and tests the congruences
themselves on initial ranges of indices, but the proofs do not depend on it.
The enumeration of \cref{sec:dg-binary} is different: the text records only the
lengths of the two lists and the pivots, and the lists themselves, which are
the record of the computation behind the case $p=2$ of \cref{thm:digmin}, are
written out by that program and are included in the same archive.

\subsection{Notation and conventions}\label{sec:notation}
We write $\Z,\Q$ for the integers and the rational numbers, $\Zp,\Qp$ for the
$p$-adic integers and numbers, and $\Fp=\Z/p\Z$. The valuation is normalized by
$v_p(p)=1$, $v_p(0)=+\infty$. A congruence modulo $p^j$ between elements of
$\Qp$ means that the difference lies in $p^j\Zp$, also for $j\le0$; for
polynomials and power series it is meant coefficientwise. For $n\ge1$,
$\ell_p(n)=\lfloor\log_pn\rfloor$, and $\ell_p(0)=0$. The small-prime
corrections are always written as valuations of small integers:
\[
 v_p(12)=\begin{cases}2&p=2,\\1&p=3,\\0&p\ge5,\end{cases}\qquad
 v_p(6)=\mathbf1_{p\le3},\qquad v_p(2)=\mathbf1_{p=2},\qquad v_p(3)=\mathbf1_{p=3}.
\]
The symbol $\mathbf1_{E}$ is $1$ if the statement $E$ holds and $0$ otherwise;
$[T^j]$ denotes coefficient extraction; $\CT$ is the coefficient of the
monomial with all exponents zero; empty products are $1$ and empty sums are
$0$. $H_k=\sum_{i=1}^k1/i$ are the harmonic numbers, $H_0=0$. For $k\ge0$ and a
variable $X$, $\binom Xk=X(X-1)\cdots(X-k+1)/k!$; when both arguments vary, the
gamma quotient is specified explicitly, and a finite sum with a combinatorial
zero convention is distinguished from a meromorphic continuation. The central
binomial coefficient is $\cb(t)=\binom{2t}t$. Nilpotent parameters are always
denoted by $\xi$, in a ring $\Q[\xi]/(\xi^2)$ or $\Q[\xi]/(\xi^3)$ that is
specified each time. \Cref{tab:notation} lists the symbols that keep their
meaning throughout; all other symbols are local to the section or proof in
which they are introduced.
\begin{table}[ht]
\centering\small
\begin{tabularx}{\linewidth}{@{}lX@{}}\toprule
Symbol&Meaning\\\midrule
$p$, $r$, $q=p^r$&a prime, the depth, the corresponding scale\\
$m$, $N$, $M$, $\ell$&the leading integer, $N=p^rm$, $M=p^{r-1}m$, $\ell=\ell_p(m)$\\
$k$, $K$&an offset with $0\le k<p$; an offset with $0\le K<p^r$\\
$\row$; $e$, $\lambda$; $\pa,\pb,\pc,\pd$&a row of \cref{tab:rows}, its order,
exponent and parameters\\
$\sP$, $\sR$, $c_0,c_1,c_2$&the polynomials of the recurrence\\
$A$, $D$, $J_j$&the sequence, its logarithmic column, its $j$th jet\\
$T$; $[T^j]$&an indeterminate, the perturbation of the index; the coefficient
of $T^j$ at $T=0$\\
$U_k(T)$, $W_k(T)$, $W(k)$&the principal and boundary responses
(\cref{sec:rows})\\
$\bz,\bo,\bt$&the boundary data \eqref{eq:boundary-data} at the index $N-1$\\
$\Delta_r(m)$&the vertical defect $p^rD(N)-p^{r-1}D(M)$\\
$F$, $G$, $\theta$, $\mathcal L$&$\sum A(k)z^k$, $\sum D(k)z^k$, $z\,d/dz$, the
differential operator of the row\\
$\spol$, $\rho$, $\rho_j$, $\ft$&the leading coefficient of $\mathcal L$,
$\rho=1+\theta\ft=\sum\rho_jz^j$, $\ft=G/F$\\
$\Upsilon_\pm(Z,k)$&the unit products $\prod_{1\le j\le k,\ p\nmid j}(1\pm Z/j)$\\
$\sigma$, $\mathcal C$&the substitution of $p$th powers of the variables and the
Cartier operator\\
$d_K$&$\operatorname{lcm}(1,\ldots,K)$\\\bottomrule
\end{tabularx}
\caption{Symbols with a fixed meaning.}
\label{tab:notation}
\end{table}

\subsection{Organization}
\Cref{sec:propagation} contains the exact transfer and the proof of
\cref{thm:digit-main} assuming \cref{thm:vertical}.
\Crefrange{sec:common-arithmetic-D}{sec:dual-five} and
\crefrange{sec:vertex-transfer}{sec:dz}
prove \cref{thm:vertical,thm:D-descent,thm:E-defect}.
\Cref{sec:dual-extra,sec:second-two,sec:third-column} treat the second
jets and \cref{thm:C-third}. \Cref{sec:scalar-eleven-two,sec:synthesis}
assemble the results at the prime two and prove \cref{thm:H-two}.
\Cref{sec:digmin} proves \cref{thm:G-dimension}; \cref{sec:scope} discusses the
scope of the results; \cref{sec:formal} treats canonical coordinates and the
formal Frobenius matrices; and \cref{sec:alloffsets} proves
\cref{thm:F-response}. The integer certificates for the two order-three
operators of $(\delta)$ and $(\zeta)$ are in \cref{app:dz}, and the expanded
forms of the telescoping certificates are in \cref{app:expanded}.

\section{Logarithmic solutions and the exact transfer}\label{sec:propagation}
The jets and responses of \cref{sec:rows} are studied here without any congruence. The
logarithmic column is identified with the logarithmic solution of the
differential equation of the row, its denominators are bounded, and an exact
identity is proved that expresses the jets at an index $N+k$ through the jets
at $N$ and $N-1$. \Cref{thm:digit-main} is then deduced from
\cref{thm:vertical}.

\subsection{The logarithmic solution}
Let $\theta=z\,d/dz$ and consider the ring $\Q[[z]][\log z]$ with the derivation
$\theta$ extended by $\theta\log z=1$. Put
\[
 F(z)=\sum_{k\ge0}A(k)z^k,\qquad G(z)=\sum_{k\ge0}D(k)z^k,\qquad
 \mathcal L=\theta^e-z\,\sP(\theta)+z^2\,\sR(\theta+1).
\]
The following lemma records the precise sense in which $D$ is the
logarithmic column; it is the only place where the logarithm is used.

\InsStmt
\begin{lemma}[Logarithmic solution]\label{lem:logsol}
Let $f=\sum_{k\ge0}f_kz^k\in\Q[[z]]$, with $f_k=0$ for $k<0$. Then
\begin{align}
 \mathcal Lf&=\sum_{k\ge0}\Bigl(\sum_{i=0}^2c_i(k)f_{k-i}\Bigr)z^k,\label{eq:L-on-series}\\
 \mathcal L(f\log z)&=(\mathcal Lf)\log z
 +\sum_{k\ge0}\Bigl(\sum_{i=0}^2c'_i(k)f_{k-i}\Bigr)z^k .\label{eq:L-on-log}
\end{align}
Consequently $F$ is the unique solution of $\mathcal Ly=0$ in $1+z\Q[[z]]$, and
$G$ is the unique series in $z\Q[[z]]$ such that $\mathcal L(F\log z+G)=0$.
\end{lemma}
\begin{proof}
For a polynomial $Q$ one has $Q(\theta)z^k=Q(k)z^k$. Hence
\[
 \theta^ez^k=k^ez^k,\qquad z\,\sP(\theta)z^k=\sP(k)z^{k+1},\qquad
 z^2\,\sR(\theta+1)z^k=\sR(k+1)z^{k+2}.
\]
The coefficient of $z^k$ in $\mathcal Lf$ is therefore
$k^ef_k-\sP(k-1)f_{k-1}+\sR(k-1)f_{k-2}$, which is
$\sum_ic_i(k)f_{k-i}$ by the definition of $c_0,c_1,c_2$. This is
\eqref{eq:L-on-series}.

Next, $\theta(z^k\log z)=kz^k\log z+z^k$. If
$\theta^j(z^k\log z)=k^jz^k\log z+jk^{j-1}z^k$ for some $j\ge1$, then
\[
 \theta^{j+1}(z^k\log z)=k^{j+1}z^k\log z+k^jz^k+jk^{j}z^k
 =k^{j+1}z^k\log z+(j+1)k^jz^k .
\]
By induction and linearity,
$Q(\theta)(z^k\log z)=Q(k)z^k\log z+Q'(k)z^k$ for every polynomial $Q$.
Applying this to $Q(\theta)=\theta^e$, $\sP(\theta)$ and $\sR(\theta+1)$, and
multiplying the last two by $z$ and $z^2$, the terms containing $\log z$
reproduce $(\mathcal Lf)\log z$, and the coefficient of $z^k$ without logarithm is
\[
 ek^{e-1}f_k-\sP'(k-1)f_{k-1}+\sR'(k-1)f_{k-2}=\sum_{i=0}^2c_i'(k)f_{k-i}.
\]
This is \eqref{eq:L-on-log}.

By \eqref{eq:L-on-series}, $\mathcal Lf=0$ with $f_0=1$ is equivalent to
$k^ef_k=-c_1(k)f_{k-1}-c_2(k)f_{k-2}$ for $k\ge1$; the equation at $k=0$ is
$0\cdot f_0=0$. This is the recurrence of the row, so $f=F$. For a series
$g=\sum_{k\ge1}g_kz^k$, the two formulas give
\[
 \mathcal L(F\log z+g)=\sum_{k\ge0}\Bigl(\sum_{i=0}^2
 \bigl(c_i(k)g_{k-i}+c_i'(k)A(k-i)\bigr)\Bigr)z^k .
\]
At $k=0$ the coefficient is $c_0'(0)A(0)=e\cdot0^{e-1}=0$ because $e\ge2$.
For $k\ge1$ its vanishing is \eqref{eq:derrec}, which determines $g_k$
uniquely since $c_0(k)=k^e\ne0$. Finally \eqref{eq:derrec} is satisfied by
$D(k)=U_k'(0)$: differentiate \eqref{eq:Urec} at $T=0$ and use $U_0'=0$.
\end{proof}

At degree zero both $X^e$ and its derivative vanish at $X=0$; this is why the
normalization $D(0)=0$ is compatible with the equation and singles out one
logarithmic solution.

\subsection{The Wronskian and the denominators of the logarithmic column}
Put
\[
 \ft=G/F\in z\Q[[z]],\qquad \rho=1+\theta\ft=\sum_{j\ge0}\rho_jz^j,\qquad
 \spol(z)=\begin{cases}1-\pa z+\pc z^2,&e=2,\\1-2\pa z+\pc z^2,&e=3.\end{cases}
\]
The series $\spol$ is the coefficient of $\theta^e$ in $\mathcal L$, as the
expansions in the next proof show.

\InsStmt
\begin{lemma}[Wronskian formula]\label{lem:wronskian}
In $\Q[[z]]$,
\[
 \rho=\frac1{\spol F^2}\quad(e=2),\qquad
 \rho=\frac1{\sqrt{\spol}\,F}\quad(e=3),
\]
where $\sqrt{\spol}$ is the square root with constant term $1$.
\end{lemma}
\begin{proof}
\emph{Type I.} Expanding $\mathcal L=\theta^2-z(\pa\theta^2+\pa\theta+\pb)
+\pc z^2(\theta^2+2\theta+1)$ by powers of $\theta$ gives
\[
 \mathcal L=\spol\,\theta^2+(-\pa z+2\pc z^2)\,\theta+(-\pb z+\pc z^2)
 =\spol\,\theta^2+(\theta\spol)\,\theta+(-\pb z+\pc z^2).
\]
Let $f,h$ be two solutions of $\mathcal Ly=0$ in $\Q[[z]][\log z]$ and put
$\mathrm{Wr}=f\,\theta h-h\,\theta f$. Then
\[
 \theta\mathrm{Wr}=f\,\theta^2h-h\,\theta^2f
 =-\frac{\theta\spol}{\spol}\,(f\,\theta h-h\,\theta f),
\]
because the terms without derivative cancel. Thus
$\theta(\spol\mathrm{Wr})=0$ and $\spol\mathrm{Wr}$ is a constant. For
$f=F$, $h=F\log z+G$ one computes
\[
 \mathrm{Wr}=F(\theta F\log z+F+\theta G)-(F\log z+G)\theta F
 =F^2+F\theta G-G\theta F=F^2\bigl(1+\theta(G/F)\bigr)=F^2\rho .
\]
Hence $\spol F^2\rho$ is constant, and its constant term is $1$.

\emph{Type II.} Expanding
$(2\theta+1)(\pa\theta^2+\pa\theta+\pb)=2\pa\theta^3+3\pa\theta^2+(\pa+2\pb)\theta+\pb$
and $(\theta+1)(\pc(\theta+1)^2+\pd)=\pc\theta^3+3\pc\theta^2+(3\pc+\pd)\theta+(\pc+\pd)$
gives
\begin{equation}\label{eq:L-typeII}
 \mathcal L=\spol\,\theta^3+(-3\pa z+3\pc z^2)\theta^2
 +\bigl(-(\pa+2\pb)z+(3\pc+\pd)z^2\bigr)\theta+\bigl(-\pb z+(\pc+\pd)z^2\bigr).
\end{equation}
Put
\[
 P_*=\frac{\theta\spol}{2\spol},\qquad
 Q_*=\frac{q_0}{4\spol},\quad q_0=-2\pb z+(\pc+\pd)z^2,\qquad
 \mathcal L_2=\theta^2+P_*\theta+Q_* .
\]
We claim that $\spol$ times the symmetric square of $\mathcal L_2$ is
$\mathcal L$. Let $y_1,y_2$ be solutions of $\mathcal L_2y=0$ and put
$Y=y_1y_2$, $Z=(\theta y_1)(\theta y_2)$. The product rule and
$\theta^2y_i=-P_*\theta y_i-Q_*y_i$ give
\begin{align*}
 \theta^2Y&=2Z+y_1\theta^2y_2+y_2\theta^2y_1=2Z-P_*\theta Y-2Q_*Y,\\
 \theta Z&=(\theta^2y_1)(\theta y_2)+(\theta y_1)(\theta^2y_2)=-2P_*Z-Q_*\theta Y .
\end{align*}
Differentiating the first identity and inserting the second, and then
$2Z=\theta^2Y+P_*\theta Y+2Q_*Y$,
\begin{align*}
 \theta^3Y&=2\theta Z-(\theta P_*)\theta Y-P_*\theta^2Y-2(\theta Q_*)Y-2Q_*\theta Y\\
 &=-4P_*Z-4Q_*\theta Y-(\theta P_*)\theta Y-P_*\theta^2Y-2(\theta Q_*)Y\\
 &=-3P_*\theta^2Y-\bigl(\theta P_*+2P_*^2+4Q_*\bigr)\theta Y
 -\bigl(2\theta Q_*+4P_*Q_*\bigr)Y .
\end{align*}
The three coefficients, multiplied by $\spol$, are computed as follows:
\begin{align*}
 3\spol P_*&=\tfrac32\theta\spol=-3\pa z+3\pc z^2,\\
 \spol\bigl(\theta P_*+2P_*^2+4Q_*\bigr)
 &=\spol\Bigl(\frac{\theta^2\spol}{2\spol}-\frac{(\theta\spol)^2}{2\spol^2}
 +\frac{(\theta\spol)^2}{2\spol^2}\Bigr)+q_0
 =\tfrac12\theta^2\spol+q_0\\
 &=(-\pa z+2\pc z^2)+(-2\pb z+(\pc+\pd)z^2)=-(\pa+2\pb)z+(3\pc+\pd)z^2,\\
 \spol\bigl(2\theta Q_*+4P_*Q_*\bigr)
 &=\spol\Bigl(\frac{\theta q_0}{2\spol}-\frac{q_0\,\theta\spol}{2\spol^2}
 +\frac{q_0\,\theta\spol}{2\spol^2}\Bigr)=\tfrac12\theta q_0=-\pb z+(\pc+\pd)z^2 .
\end{align*}
Comparing with \eqref{eq:L-typeII} we find $\mathcal L(y_1y_2)=0$.

Since $P_*,Q_*\in z\Q[[z]]$, the coefficient of $z^k$ in $\mathcal L_2f$ is
$k^2f_k$ plus a combination of $f_0,\ldots,f_{k-1}$. Hence $\mathcal L_2$ has a
unique solution $f\in1+z\Q[[z]]$. In the same way
$\mathcal L_2(f\log z+g)=(\mathcal L_2f)\log z+2\theta f+P_*f+\mathcal L_2g$, and
since $2\theta f+P_*f$ has zero constant term there is a unique $g\in z\Q[[z]]$
with $\mathcal L_2(f\log z+g)=0$. Put $h=f\log z+g$. By the claim, $f^2$ and
$fh=f^2\log z+fg$ are solutions of $\mathcal L$. As $f^2\in1+z\Q[[z]]$ and
$fg\in z\Q[[z]]$, \cref{lem:logsol} gives $f^2=F$ and $fg=G$, so that
$\ft=g/f$. As in type~I,
$\theta(f\theta h-h\theta f)=-P_*(f\theta h-h\theta f)$, and
\[
 \theta\bigl(\sqrt{\spol}\,(f\theta h-h\theta f)\bigr)
 =\sqrt{\spol}\,\bigl(P_*-P_*\bigr)(f\theta h-h\theta f)=0 .
\]
Since $f\theta h-h\theta f=f^2(1+\theta(g/f))=F\rho$, the product
$\sqrt{\spol}\,F\rho$ is a constant, equal to $1$ at $z=0$.
\end{proof}

\OrigStmt{1}
\begin{lemma}[Denominators of the logarithmic column]\label{cor:D-denominators}
For every row, $\rho\in1+z\Z[[z]]$ and
\begin{equation}\label{eq:convolution}
 D(k)=\sum_{j=1}^k A(k-j)\,\frac{\rho_j}{j}\qquad(k\ge1).
\end{equation}
In particular $d_kD(k)\in\Z$, and $v_p(D(k))\ge-\ell_p(k)$ for every prime $p$.
\end{lemma}
\begin{proof}
For type~I, $\spol F^2\in1+z\Z[[z]]$, so its inverse $\rho$ has integral
coefficients. For type~II write $\sqrt{\spol}=\sum_{i\ge0}\varsigma_iz^i$. Then
$\varsigma_0=1$, $\varsigma_1=-\pa$ and $\varsigma_2=(\pc-\pa^2)/2$. The
integers $(\pc-\pa^2)/4$ are, in the order
$(\delta),(\zeta),(\alpha),(\eta),(\varepsilon),(\gamma),s_7,s_{10},s_{18}$,
\[ 8,\quad-27,\quad-9,\quad 1,\quad-32,\quad-72,\quad-49,\quad-25,\quad-1, \]
so $\varsigma_2\in2\Z$. For $j\ge3$ the coefficient of $z^j$ in
$(\sqrt{\spol})^2=\spol$ vanishes, that is,
\[
 2\varsigma_j=-2\varsigma_1\varsigma_{j-1}-\sum_{i=2}^{j-2}\varsigma_i\varsigma_{j-i}.
\]
If $\varsigma_i\in2\Z$ for $2\le i<j$, the right-hand side lies in $4\Z$, hence
$\varsigma_j\in2\Z$. By induction $\sqrt{\spol}\in1+z\Z[[z]]$, and
$\rho=(\sqrt{\spol}F)^{-1}\in1+z\Z[[z]]$ by \cref{lem:wronskian}.

Since $\theta\ft=\rho-1=\sum_{j\ge1}\rho_jz^j$ and $\ft$ has zero constant
term, $\ft=\sum_{j\ge1}\rho_jz^j/j$. Comparing coefficients in $G=F\ft$ gives
\eqref{eq:convolution}. Each denominator $j\le k$ divides $d_k$, and
$v_p(j)\le\ell_p(k)$.
\end{proof}

The bound of \cref{cor:D-denominators} is sharpened to all jets and to the
boundary response in \cref{thm:jetden}.

\subsection{The cocycle identity}
The next identity is the algebraic core of all digit formulas. It holds for
arbitrary parameters $\pa,\pb,\pc,\pd$, since it uses only the three-term shape
of the recurrence.

\InsStmt
\begin{proposition}[Cocycle identity]\label{prop:cocycle}
For all integers $N\ge0$ and $k\ge0$, as rational functions of $T$,
\begin{equation}\label{eq:cocycle}
 U_{N+k}(T)=U_k(N+T)\,U_N(T)-W_k(N+T)\,\sR(N+T)\,U_{N-1}(T).
\end{equation}
\end{proposition}
\begin{proof}
Denote the right-hand side by $X_k$. Since $U_0=1$ and $W_0=0$, $X_0=U_N(T)$.
Since $U_1(x)=\sP(x)/(1+x)^e$ and $W_1(x)=(1+x)^{-e}$,
\[
 (N+1+T)^eX_1=\sP(N+T)U_N(T)-\sR(N+T)U_{N-1}(T)=(N+1+T)^eU_{N+1}(T),
\]
the last equality being \eqref{eq:Urec} at the index $N+1\ge1$, where
$c_1(N+1+T)=-\sP(N+T)$ and $c_2(N+1+T)=\sR(N+T)$. Thus $X_1=U_{N+1}(T)$.
For $k\ge2$, both $U_k$ and $W_k$ satisfy \eqref{eq:Urec} at the index $k$;
substituting $N+T$ for $T$ shows that
$\sum_{i=0}^2c_i(N+k+T)X_{k-i}=0$. The same relation holds for $U_{N+k}(T)$ by
\eqref{eq:Urec} at the index $N+k$. As $c_0(N+k+T)=(N+k+T)^e$ is a nonzero
rational function, $X_{k-1}=U_{N+k-1}$ and $X_{k-2}=U_{N+k-2}$ imply
$X_k=U_{N+k}$. Induction on $k$ completes the proof.
\end{proof}

All functions in \eqref{eq:cocycle} are regular at $T=0$, because the
denominators of $U_k(N+T)$ and $W_k(N+T)$ are products of factors
$(N+i+T)^e$ with $1\le i\le k$. Expanding at $T=0$ and recalling the
boundary data \eqref{eq:boundary-data} we obtain the \emph{exact transfer}
\begin{equation}\label{eq:tr-all}
 \sum_{j\ge0}J_j(N+k)T^j=U_k(N+T)\sum_{j\ge0}J_j(N)T^j
 -W_k(N+T)\sum_{j\ge0}\mathfrak b_j(N)T^j
\end{equation}
in $\Q[[T]]$. Its coefficients of $T^0$ and $T^1$ are
\begin{align}
 A(N+k)&=U_k(N)A(N)-W_k(N)\,\bz,\label{eq:trA}\\
 D(N+k)&=U_k(N)D(N)+U_k'(N)A(N)
          -W_k(N)\,\bo-W_k'(N)\,\bz,\label{eq:trD}
\end{align}
valid for all integers $N,k\ge0$. In these formulas $U_k(N)$, $U_k'(N)$ are the
value and derivative at $T=N$ of the response computed at the origin; the
dependence on the large index $N$ is thereby separated from the dependence on
the short offset $k$.

\subsection{Truncation of the responses}
To use \eqref{eq:trA}--\eqref{eq:trD} modulo a power of $p$, the functions
$U_k,W_k$ are replaced by Taylor polynomials at the origin. For a function $f$
regular at $0$ and $h\ge0$ write $[f]_{<h}$ for its Taylor polynomial of
degree less than $h$.

\InsStmt
\begin{lemma}[Tail estimate]\label{lem:tail}
Let $p$ be a prime, $r,m\ge1$, $N=p^rm$, and let $0\le k<p^r$. Put
$w=\ell_p(k)$. For $f=U_k$ or $f=W_k$ and every $h\ge1$,
\begin{align}
 v_p\bigl(f(N)-[f]_{<h}(N)\bigr)&\ge h(r-w)-e\,v_p(k!),\notag\\
 v_p\bigl(p^rf'(N)-p^r[f]'_{<h}(N)\bigr)&\ge h(r-w)-e\,v_p(k!).\label{eq:longoffset}
\end{align}
For $k<p$ both bounds are $hr$, and all Taylor coefficients of $U_k,W_k$ are
$p$-adic integers.
\end{lemma}
\begin{proof}
Put $g(T)=\prod_{i=1}^k(i+T)^e\,f(T)$. We claim $g\in\Z[T]$. For $f=U_k$ this is
clear for $k=0$, and \eqref{eq:Urec} multiplied by $\prod_{i<k}(i+T)^e$ reads
\[
 \prod_{i\le k}(i+T)^eU_k=\sP(k-1+T)\prod_{i\le k-1}(i+T)^eU_{k-1}
 -\sR(k-1+T)(k-1+T)^e\prod_{i\le k-2}(i+T)^eU_{k-2},
\]
so the claim follows by induction on $k$. The same induction applies to $W_k$,
starting from $W_0=0$ and $(1+T)^eW_1=1$. Now
\[
 f(T)=g(T)\prod_{i=1}^ki^{-e}\Bigl(1+\frac Ti\Bigr)^{-e},\qquad
 \Bigl(1+\frac Ti\Bigr)^{-e}=\sum_{j\ge0}\binom{-e}j\frac{T^j}{i^j}.
\]
Since $v_p(i)\le w$ for $1\le i\le k$, the coefficient of $T^j$ in each factor
$(1+T/i)^{-e}$ has valuation at least $-jw$. This property is preserved by
products and by multiplication with $g\in\Z[T]$. Hence
\[
 v_p\bigl([T^j]f\bigr)\ge-e\,v_p(k!)-jw\qquad(j\ge0).
\]
The poles of $f$ lie at the points $-i$, $1\le i\le k$, and
$v_p(N)\ge r>w\ge v_p(i)$; so the Taylor series of $f$ converges $p$-adically
at $T=N$ to $f(N)$. The term of degree $j\ge h$ in $f(N)$ has valuation at
least $jr-jw-e\,v_p(k!)\ge h(r-w)-e\,v_p(k!)$, and the term of degree $j\ge h$
in $p^rf'(N)$, namely $p^r\,j\,[T^j]f\,N^{j-1}$, has valuation at least
$r+(j-1)r-jw-e\,v_p(k!)$, with the same lower bound. For $k<p$ one has
$w=v_p(k!)=0$.
\end{proof}

\Cref{lem:tail} loses the factor $e\,v_p(k!)$ for long offsets. This loss is
removed for $U_k$, and replaced by $ew$ for $W_k$, in \cref{thm:jetden}.

\subsection{The preceding index}
The boundary data $\bz,\bo$ of \eqref{eq:boundary-data} involve the index $N-1$,
all of whose last $r$ digits are $p-1$.

\OrigStmt{2}
\begin{lemma}[Boundary data]\label{lem:preceding}
For every row and every prime $p$,
\[
 \bz\in p^{2r}\Zp,\qquad p^r\bo\in p^{2r-\ell}\Zp.
\]
For type~II with $\pd=0$ one can replace $2r$ by $3r$ in both bounds.
\end{lemma}
\begin{proof}
By \cref{cor:D-denominators}, $v_p(D(N-1))\ge-\ell_p(N-1)\ge-(r+\ell)$, since
$N-1<p^{r+\ell+1}$. Hence
\begin{equation}\label{eq:DN-1}
 v_p\bigl(p^rD(N-1)\bigr)\ge-\ell .
\end{equation}
\emph{The rows with $\sR(x)=\pc x^e$}, that is, type~I and type~II with
$\pd=0$. Here
\[
 \bz=\pc N^eA(N-1),\qquad
 p^r\bo=\pc\,e\,N^{e-1}p^rA(N-1)+\pc N^e\,p^rD(N-1).
\]
Since $v_p(N)\ge r$ and $A(N-1)\in\Z$, the first expression has valuation at
least $er$ and, by \eqref{eq:DN-1}, the second at least $er-\ell$. This gives
$2r$ for $e=2$ and $3r$ for $e=3$.

\emph{The Cooper rows.} Here $\sR(x)=\pc x^3+\pd x$ and
\[
 \bz=(\pc N^3+\pd N)A(N-1),\qquad
 p^r\bo=p^r(3\pc N^2+\pd)A(N-1)+(\pc N^3+\pd N)\,p^rD(N-1).
\]
For these rows $A(p-1)\equiv0\pmod p$ for every prime $p$
\cite[Lemma~2.2, p.~5 of the corrected author version]{Straub2024}; for $p=2$ this is the parity of
$A(1)=\pb\in\{4,2,6\}$. By \cite[Corollary~2.5, p.~646]{Gorodetsky2023}, the
valuation $v_p(A(j))$ is at least the number of base-$p$ digits $j_i$ of $j$
with $A(j_i)\equiv0\pmod p$; the possible exception $(\eta)$ in that corollary
is not a Cooper row. Consequently
\begin{equation}\label{eq:cooper-digits}
 v_p(A(j))\ge s\qquad\text{whenever } j\ge0 \text{ and } j\equiv-1\pmod{p^s},
\end{equation}
because the last $s$ digits of such a $j$ are equal to $p-1$. In particular
$A(N-1)\in p^r\Zp$. Next we show
\begin{equation}\label{eq:cooper-D}
 v_p(D(N-1))\ge-\ell .
\end{equation}
In \eqref{eq:convolution} with $k=N-1$, consider the summand
$A(N-1-j)\rho_j/j$ and put $t=v_p(j)\le r+\ell$. Then
$N-1-j\equiv-1\pmod{p^{\min(r,t)}}$, so by \eqref{eq:cooper-digits} the summand
has valuation at least $\min(r,t)-t$, which is $0$ for $t\le r$ and at least
$r-(r+\ell)=-\ell$ for $t>r$. This proves \eqref{eq:cooper-D}. Therefore
\[
 v_p(\bz)\ge r+r,\qquad
 v_p\bigl(p^r(3\pc N^2+\pd)A(N-1)\bigr)\ge2r,\qquad
 v_p\bigl((\pc N^3+\pd N)p^rD(N-1)\bigr)\ge2r-\ell,
\]
which are the asserted bounds.
\end{proof}

\subsection{A transfer principle and the proof of Theorem 1.2}
The deduction of the digit formulas from radial inputs is formal. We state it
for arbitrary $p$-integral parameters, since it applies verbatim to any
solution of \eqref{eq:typeI} or \eqref{eq:typeII} for which the inputs are
available.

\AppStmt
\begin{proposition}[Transfer principle]\label{prop:transfer}
Let $p$ be a prime, let $\pa,\pb,\pc,\pd\in\Zp$, and let $A$, $D$, $U_k$, $W_k$
and $\bz,\bo$ be defined as in \cref{sec:main} for these parameters. Let
$r,m\ge1$, $N=p^rm$, $M=N/p$, $0\le k<p$, and let $h\ge1$,
$\beta\ge0$, $\ell'\ge0$ be integers. Assume
\begin{enumerate}[label=\textup{(\alph*)}]
\item $A(N),A(M)\in\Zp$ and $A(N)-A(M)\in p^{hr}\Zp$;
\item $\bz\in p^{\beta}\Zp$.
\end{enumerate}
Then
\begin{equation}\label{eq:transfer-A}
 A(N+k)\equiv[U_k]_{<h}(N)\,A(M)-W(k)\,\bz\pmod{p^{\min(hr,\beta+r)}} .
\end{equation}
Assume in addition
\begin{enumerate}[label=\textup{(\alph*)},resume]
\item $p^rD(N)-p^{r-1}D(M)\in p^{hr-\ell'}\Zp$ and $p^{r-1}D(M)\in p^{-\ell'}\Zp$;
\item $p^r\bo\in p^{\beta-\ell'}\Zp$.
\end{enumerate}
Then
\begin{equation}\label{eq:transfer-D}
 p^rD(N+k)\equiv[U_k]_{<h}(N)\,p^{r-1}D(M)+p^r[U_k]'_{<h}(N)\,A(M)
 -p^rW(k)\,\bo\pmod{p^{\min(hr,\beta+r)-\ell'}} .
\end{equation}
\end{proposition}
\begin{proof}
Since $k<p$ and the parameters are $p$-integral, \cref{lem:tail} applies with
$w=v_p(k!)=0$: the Taylor coefficients of $U_k$ and $W_k$ are in $\Zp$, and
\begin{equation}\label{eq:tails-first-digit}
\begin{aligned}
 U_k(N)-[U_k]_{<h}(N)&\in p^{hr}\Zp,&\quad
 p^rU_k'(N)-p^r[U_k]'_{<h}(N)&\in p^{hr}\Zp,\\
 W_k(N)-W(k)&\in p^{r}\Zp,&\quad p^rW_k'(N)&\in p^r\Zp .
\end{aligned}
\end{equation}
In \eqref{eq:trA} write
\begin{align*}
 &A(N+k)-[U_k]_{<h}(N)A(M)+W(k)\bz\\
 &\quad=\bigl(U_k(N)-[U_k]_{<h}(N)\bigr)A(N)
 +[U_k]_{<h}(N)\bigl(A(N)-A(M)\bigr)
 -\bigl(W_k(N)-W(k)\bigr)\bz .
\end{align*}
By \eqref{eq:tails-first-digit} and (a), (b), the three terms lie in
$p^{hr}\Zp$, $p^{hr}\Zp$ and $p^{r+\beta}\Zp$. This proves
\eqref{eq:transfer-A}. Next multiply \eqref{eq:trD} by $p^r$ and write
\begin{align*}
 &p^rD(N+k)-[U_k]_{<h}(N)p^{r-1}D(M)-p^r[U_k]'_{<h}(N)A(M)+p^rW(k)\bo\\
 &\quad=\bigl(U_k(N)-[U_k]_{<h}(N)\bigr)p^rD(N)
 +[U_k]_{<h}(N)\bigl(p^rD(N)-p^{r-1}D(M)\bigr)\\
 &\qquad+\bigl(p^rU_k'(N)-p^r[U_k]'_{<h}(N)\bigr)A(N)
 +p^r[U_k]'_{<h}(N)\bigl(A(N)-A(M)\bigr)\\
 &\qquad-\bigl(W_k(N)-W(k)\bigr)p^r\bo-p^rW_k'(N)\,\bz .
\end{align*}
By (c), $p^rD(N)\in p^{-\ell'}\Zp$. The six terms on the right therefore have
valuations at least
\[
 hr-\ell',\qquad hr-\ell',\qquad hr,\qquad r+hr,\qquad r+\beta-\ell',\qquad r+\beta,
\]
respectively, where the fourth uses that $p^r[U_k]'_{<h}(N)\in p^r\Zp$. This
proves \eqref{eq:transfer-D}.
\end{proof}

\begin{proof}[Proof of \cref{thm:digit-main} assuming \cref{thm:vertical}]
Let $\row$ be one of the fifteen rows. All its jets at indices below $p$ are
$p$-integral, and $A$ is integral.

\emph{Part (i).} Let $p$ be odd. Hypothesis (a) of \cref{prop:transfer} holds
with $h=2$ by \cite[Theorem~1.1]{Straub2024}, and (b) holds with $\beta=2r$ by
\cref{lem:preceding}. Since $[U_k]_{<2}(N)=A(k)+ND(k)=U^{(1)}$ and
$W(k)\bz\in p^{2r}\Zp$, \eqref{eq:transfer-A} is \eqref{eq:first-main}. This
part does not use the logarithmic law.

\emph{Part (ii).} Take $h=2$, $\beta=2r$ and $\ell'=\ell$, or
$\ell'=\ell+1$ for $s_{18}$ at $p=3$. Hypothesis (c) holds: by
\cref{thm:vertical}, $\Delta_r(m)\in p^{b_p(\row,r)-\ell}\Zp$ with
$b_p(\row,r)\ge2r$ for $p\ge5$ and, by \cref{tab:small-primes}, for $p=3$ outside
$s_{18}$ (note $3r-1\ge2r$), while $b_3(s_{18},r)=2r-1$; and
$v_p(p^{r-1}D(M))\ge r-1-\ell_p(M)=-\ell$ by \cref{cor:D-denominators}.
Hypothesis (d) is \cref{lem:preceding}. Since $[U_k]'_{<2}(N)=D(k)$ and
$p^rW(k)\bo\in p^{2r-\ell}\Zp$, \eqref{eq:transfer-D} is \eqref{eq:first-tan}.

\emph{Part (iii).} Let $\lambda=3$ and $p\ge5$. Take $h=3$, $\beta=2r$ and
$\ell'=\ell$. Hypothesis (a) is \eqref{eq:scalar-input}, (b) and (d) are
\cref{lem:preceding}, and (c) is \cref{thm:vertical} with
$b_p(\row,r)=3r$. Here $\min(hr,\beta+r)=3r$,
$[U_k]_{<3}(N)=U^{(2)}$ and $[U_k]'_{<3}(N)=D(k)+2NJ_2(k)$, so
\eqref{eq:transfer-A} and \eqref{eq:transfer-D} are \eqref{eq:second-A} and
\eqref{eq:second-D}. For type~II with $\pd=0$, \cref{lem:preceding} gives
$\bz\in p^{3r}\Zp$ and $p^r\bo\in p^{3r-\ell}\Zp$, so both boundary terms may be
dropped.

For $m=0$ all statements reduce to identities between jets at the index $k$.
\end{proof}

\AppStmt
\begin{example}[A longer offset]\label{ex:long-offset}
In row $\rA$, take $p=5$, $r=2$, $m=1$ and the offset $5$. The recurrence gives
$A(5)=2252$, $D(5)=42631/10$ and $A(30)=14999045536109527518717184$. The
difference $A(30)-(A(5)+25D(5))A(5)$ has $5$-adic valuation $2$; indeed
$A(30)\equiv309$ and $(A(5)+25D(5))A(5)\equiv284\pmod{625}$. Thus the range
$k<p$ cannot be replaced by $k<p^r$ in \eqref{eq:first-main}. The corrected
formula for such offsets is \cref{thm:alloffsets}.
\end{example}

\subsection{Recurrences of arbitrary order}
The block structure behind \cref{prop:cocycle,prop:transfer} is not special to
three-term recurrences. The following statement is the form needed when
several earlier indices enter; it is not used for the fifteen rows.

\AppStmt
\begin{proposition}[Blocks for recurrences of arbitrary order]\label{prop:general-order}
Let $a_0,\ldots,a_s\in\Zp[x]$ and let $(A(n))_{n\in\Z}$ be a sequence in $\Zp$
with $\sum_{i=0}^sa_i(n)A(n-i)=0$ for all $n$ in a range containing
$N+1,\ldots,N+K$, where $N=p^rm$. Assume that $a_0(i)$ is a $p$-adic unit for
$1\le i\le K$. Let $\mathsf L(T)$ be the lower triangular $K\times K$ matrix
with entries $\mathsf L(T)_{ij}=a_{i-j}(i+T)$ for $0\le i-j\le s$ and zero
otherwise. Then $\mathsf L(T)^{-1}=\sum_{j\ge0}\mathsf B_jT^j$ with
\[
 \mathsf B_0=\mathsf L(0)^{-1},\qquad
 \mathsf B_j=-\mathsf B_0\sum_{i=1}^j\bigl([T^i]\mathsf L(T)\bigr)\mathsf B_{j-i}
 \quad(j\ge1),
\]
all $\mathsf B_j$ have entries in $\Zp$, and for every $h\ge1$
\[
 \bigl(A(N+i)\bigr)_{1\le i\le K}\equiv
 \Bigl(\sum_{j<h}\mathsf B_jN^j\Bigr)\,\mathbf d\pmod{p^{hr}},\qquad
 \mathbf d_i=-\sum_{t=i}^{s}a_t(N+i)A(N+i-t),
\]
where $\mathbf d_i=0$ for $i>s$.
\end{proposition}
\begin{proof}
The recurrence at the indices $N+1,\ldots,N+K$ is the linear system
$\mathsf L(N)\,(A(N+i))_i=\mathbf d$: the terms with $N+i-t\ge N+1$ are on the
left and the others form $\mathbf d$. The matrix $\mathsf L(0)$ is lower
triangular with unit diagonal entries $a_0(i)$, hence invertible over $\Zp$,
and $\mathsf L(T)=\mathsf L(0)+T(\cdots)$ is invertible in $M_K(\Zp[[T]])$.
Equating coefficients in $\mathsf L(T)\sum_j\mathsf B_jT^j=I$ gives the
recursion for $\mathsf B_j$. Finally $\mathsf L(N)^{-1}=\sum_j\mathsf B_jN^j$
converges $p$-adically, the terms with $j\ge h$ lie in $p^{hr}M_K(\Zp)$, and
$\mathbf d$ is integral.
\end{proof}

The same construction works over any finite free $\Zp$-algebra, in particular
over the truncated polynomial rings $\Zp[\xi]/(\xi^j)$ used for the jets.

\section{Unit blocks and scaled binomial polynomials}
\label{sec:common-arithmetic-D}
This section collects the elementary $p$-adic estimates used in every descent
argument: power sums of reciprocals over the units of a block of length $p^s$,
the comparison of a binomial coefficient with the one obtained by dividing
both entries by $p$, and the integrality of binomial coefficients with a
scaled polynomial entry. No row of \cref{tab:rows} enters.

In this section and the next two, $p$ is any prime. For $r,m\ge1$ we keep the
notation
\begin{equation}\label{eq:NM-direct}
 N=p^rm,\qquad M=N/p=p^{r-1}m,\qquad \ell=\lfloor\log_p m\rfloor ,
\end{equation}
so that $p^{r+\ell}\le N<p^{r+\ell+1}$. For a polynomial over $\Qp$ in a family
$\mathbf T$ of variables, membership in $p^u\Zp[\mathbf T]$ means that every
coefficient lies in $p^u\Zp$, also when $u$ is negative. In all arguments the
power $p^{r+\ell}$ scales the perturbation of an index, while $p^r$ measures the
divisibility of the index itself.

\OrigStmt{1}
\begin{lemma}[Translated unit blocks]\label{lem:translated-W}
Let $s\ge1$ and let $I$ be an interval $(ap^s,bp^s]$ with integers $0\le a<b$.
Define $\mathsf h_j(I)=\sum_{i\in I,\ p\nmid i}i^{-j}$. Then
\begin{equation}\label{eq:translated-W}
 \mathsf h_2(I)\in p^{s-v_p(6)}\Zp,\qquad \mathsf h_1(I)\in p^{2s-v_p(12)}\Zp.
\end{equation}
\end{lemma}
\begin{proof}
\emph{Step 1: $\mathsf h_2$ on the block $I_0=(0,p^s]$.} Let $p\ge5$. For a
unit class $c$ modulo $p^s$ the class $c^{-2}$ is well defined, and
multiplication by $2$ permutes the unit classes. Hence
\[
 \mathsf h_2(I_0)\equiv\sum_c c^{-2}=\sum_c(2c)^{-2}\equiv\tfrac14\mathsf h_2(I_0)
 \pmod{p^s},
\]
so $\tfrac34\mathsf h_2(I_0)\in p^s\Zp$, and $\tfrac34$ is a unit. Let
$p\in\{2,3\}$; we show $\mathsf h_2((0,p^s])\in p^{s-1}\Zp$ by induction on $s$.
For $s=1$ this is integrality. For $s\ge2$ every integer $i\in(0,p^s)$ prime to
$p$ is uniquely $i=i_0+tp^{s-1}$ with $0<i_0<p^{s-1}$ prime to $p$ and
$0\le t<p$, and $i^{-2}\equiv i_0^{-2}\pmod{p^{s-1}}$. Summing over $t$ and
$i_0$,
\[
 \mathsf h_2((0,p^s])\equiv p\,\mathsf h_2((0,p^{s-1}])\pmod{p^{s-1}},
\]
and the right-hand side lies in $p\cdot p^{s-2}\Zp$ by the induction
hypothesis.

\emph{Step 2: $\mathsf h_1$ on $I_0$.} The substitution $i\mapsto p^s-i$ maps the
set of integers in $(0,p^s)$ prime to $p$ onto itself. Therefore
\[
 2\mathsf h_1(I_0)=\sum_{\substack{0<i<p^s\\p\nmid i}}
 \left(\frac1i+\frac1{p^s-i}\right)
 =\sum_{\substack{0<i<p^s\\p\nmid i}}\frac{p^s}{i(p^s-i)} .
\]
Since $1/(i(p^s-i))=-i^{-2}(1-p^s/i)^{-1}\equiv-i^{-2}\pmod{p^s}$, this gives
$2\mathsf h_1(I_0)\equiv-p^s\mathsf h_2(I_0)\pmod{p^{2s}}$. By Step~1,
$v_p(2\mathsf h_1(I_0))\ge2s-v_p(6)$, hence
$v_p(\mathsf h_1(I_0))\ge2s-v_p(6)-v_p(2)=2s-v_p(12)$.

\emph{Step 3: translation.} Let $c\ge0$ be an integer and $i\in(0,p^s)$ prime
to $p$. Then $(cp^s+i)^{-2}\equiv i^{-2}\pmod{p^s}$ and
\[
 \frac1{cp^s+i}=\frac1i-\frac{cp^s}{i^2}+\frac{(cp^s)^2}{i^2(cp^s+i)} .
\]
Summation over $i$ gives
$\mathsf h_2((cp^s,(c+1)p^s])\equiv\mathsf h_2(I_0)\pmod{p^s}$ and
\[
 \mathsf h_1((cp^s,(c+1)p^s])\equiv\mathsf h_1(I_0)-cp^s\mathsf h_2(I_0)
 \pmod{p^{2s}} .
\]
By Steps~1 and~2 both translated sums satisfy \eqref{eq:translated-W}. The
interval $I$ is the disjoint union of the $b-a$ blocks with $a\le c<b$.
\end{proof}

For $s\ge1$, an integer $k\ge1$ and either sign put
\begin{equation}\label{eq:unit-product}
 \Upsilon_\pm(Z,k)=\prod_{\substack{1\le j\le k\\p\nmid j}}\Bigl(1\pm\frac Zj\Bigr).
\end{equation}

\OrigStmt{2}
\begin{lemma}[Product comparison]\label{lem:JL-self}
Let $s\ge1$, let $k\ge1$ be an integer with $p^s\mid k$, and let
$Z\in p^u\Zp[\mathbf T]$ with $u\ge s$. For either sign,
\begin{equation}\label{eq:direct-U}
 \Upsilon_\pm(Z,k)\equiv1\pmod {p^{u+2s-v_p(12)}} .
\end{equation}
For every $k\ge1$ with $p\mid k$ one has the polynomial identities
\begin{align}
 \binom{Z+k}{k}&=\binom{Z/p+k/p}{k/p}\,\Upsilon_+(Z,k),\notag\\
 \binom Zk&=(-1)^{k-k/p}\binom{Z/p}{k/p}\,\Upsilon_-(Z,k).
 \label{eq:direct-pair}
\end{align}
For integers $0\le b\le a$ with $p^s\mid a$ and $p^s\mid b$,
\begin{equation}\label{eq:direct-Jweak}
 \binom ab=\binom{a/p}{b/p}\,(1+\delta),\qquad \delta\in p^{3s-v_p(12)}\Zp .
\end{equation}
If $p\ge5$ and $0<b<a$ are arbitrary integers, then
\begin{equation}\label{eq:JL-general}
 v_p\left(\frac{\binom{pa}{pb}}{\binom ab}-1\right)
 \ge 3+v_p(ab(a-b)).
\end{equation}
\end{lemma}
\begin{proof}
\emph{Proof of \eqref{eq:direct-U}.} The numbers $1/j$ with $1\le j\le k$,
$p\nmid j$, are $p$-adic integers. Let $\mathsf e_i$ be their elementary
symmetric polynomial of degree $i$. Then
\[
 \Upsilon_\pm(Z,k)=\sum_{i\ge0}(\pm Z)^i\mathsf e_i,\qquad
 \mathsf e_1=\mathsf h_1((0,k]),\qquad
 \mathsf e_2=\tfrac12\bigl(\mathsf h_1((0,k])^2-\mathsf h_2((0,k])\bigr).
\]
Since $p^s\mid k$, \cref{lem:translated-W} applies to $(0,k]$. It gives
$v_p(Z\mathsf e_1)\ge u+2s-v_p(12)$. Next
$v_p(\mathsf h_1^2)\ge4s-2v_p(12)\ge s-v_p(6)$, because
$3s\ge3\ge2v_p(12)-v_p(6)$, and $v_p(\mathsf h_2)\ge s-v_p(6)$; hence
\[
 v_p(\mathsf e_2)\ge s-v_p(6)-v_p(2)=s-v_p(12),\qquad
 v_p(Z^2\mathsf e_2)\ge2u+s-v_p(12)\ge u+2s-v_p(12).
\]
For $i\ge3$, $Z^i\mathsf e_i\in p^{3u}\Zp[\mathbf T]$ and $3u\ge u+2s$.

\emph{Proof of \eqref{eq:direct-pair}.} We have
$\binom{Z+k}k=\prod_{j=1}^k(1+Z/j)$. The factors with $p\nmid j$ give
$\Upsilon_+(Z,k)$; those with $j=pj'$, $1\le j'\le k/p$, are $1+(Z/p)/j'$, with
product $\binom{Z/p+k/p}{k/p}$. For the second identity,
\[
 \binom Zk=\frac Zk\prod_{j=1}^{k-1}\frac{Z-j}{j}
 =(-1)^{k-1}\frac Zk\prod_{j=1}^{k-1}\Bigl(1-\frac Zj\Bigr).
\]
The factors with $p\nmid j$ give $\Upsilon_-(Z,k)$, since $p\mid k$. The
factors with $j=pj'$, $1\le j'\le k/p-1$, together with $Z/k=(Z/p)/(k/p)$, give
$(-1)^{k/p-1}\binom{Z/p}{k/p}$ by the same formula applied to $(Z/p,k/p)$. The
sign is $(-1)^{k-1}(-1)^{k/p-1}=(-1)^{k-k/p}$.

\emph{Proof of \eqref{eq:direct-Jweak}.} For $b=0$ or $b=a$ both binomial
coefficients are $1$. For $0<b<a$ apply the first identity of
\eqref{eq:direct-pair} with the constant $Z=a-b\in p^s\Zp$ and $k=b$:
\[
 \binom ab=\binom{(a-b)+b}{b}=\binom{a/p}{b/p}\,\Upsilon_+(a-b,b),
\]
and $\Upsilon_+(a-b,b)\equiv1\pmod{p^{3s-v_p(12)}}$ by \eqref{eq:direct-U} with
$u=s$.

\emph{Proof of \eqref{eq:JL-general}.} Among the valuations of $pa$, $pb$ and
$p(a-b)$, which are all at least $1$, the two smallest coincide. Let $s$ be
this common value and $u\ge s$ the third one. Here $v_p(12)=0$. If
$v_p(pa)=u$, the second identity of \eqref{eq:direct-pair} with $Z=pa$, $k=pb$
gives
\[
 \binom{pa}{pb}=(-1)^{(p-1)b}\binom ab\Upsilon_-(pa,pb)=\binom ab\Upsilon_-(pa,pb),
\]
since $p$ is odd, and $\Upsilon_-(pa,pb)\equiv1\pmod{p^{u+2s}}$ by
\eqref{eq:direct-U}. If $v_p(p(a-b))=u$, the first identity with $Z=p(a-b)$,
$k=pb$ gives $\binom{pa}{pb}=\binom ab\Upsilon_+(p(a-b),pb)$, with the same
conclusion. If $v_p(pb)=u$, replace $b$ by $a-b$, which changes neither
binomial coefficient, and use the previous case. In all cases
$u+2s=v_p(pa)+v_p(pb)+v_p(p(a-b))=3+v_p(ab(a-b))$.
\end{proof}

\OrigStmt{3}
\begin{lemma}[Integral polynomial perturbations]\label{lem:direct-vand}
If $h\ge0$, $0\le k<p^{h+1}$ and $x\in\Z$, then
$\binom{x+p^h T}{k}\in\Zp[T]$.
\end{lemma}
\begin{proof}
In $\Q[X,Y][[z]]$ put $(1+z)^X=\sum_{k\ge0}\binom Xkz^k$. The identity
$(1+z)^X(1+z)^Y=(1+z)^{X+Y}$ holds for all nonnegative integers $X,Y$, hence
as an identity of polynomial coefficients. Its coefficient of $z^k$ at
$X=x$, $Y=p^hT$ is
\[
 \binom{x+p^h T}k=\sum_{j=0}^k\binom{x}{k-j}\binom{p^hT}j,\qquad
 \binom{p^hT}j=(-1)^{j-1}\frac{p^hT}j
 \prod_{i=1}^{j-1}\Bigl(1-\frac{p^hT}i\Bigr)\quad(j>0).
\]
The first factor $\binom x{k-j}$ is an integer, also for $x<0$, by
$\binom{-u}v=(-1)^v\binom{u+v-1}v$ for $u>0$. In the second factor all
denominators $i,j$ are at most $k<p^{h+1}$, so their valuations are at most
$h$ and $p^h/i$, $p^h/j$ are $p$-adic integers.
\end{proof}

For first-order specializations we use the ring of dual numbers
\begin{equation}\label{eq:dual-ring}
 R_p=\Zp[\xi]/(\xi^2).
\end{equation}
For integers $0\le v\le u$ and $c\in\Qp$, in $\Qp[\xi]/(\xi^2)$,
\begin{equation}\label{eq:dual-binomial-up}
 \binom{u+c\xi}v=\binom uv\prod_{i=0}^{v-1}\Bigl(1+\frac{c\xi}{u-i}\Bigr)
 =\binom uv\bigl(1+c\xi(H_u-H_{u-v})\bigr).
\end{equation}
When $c=p^hc'$ with $c'\in\Zp$ and $v<p^{h+1}$, the left-hand side lies in
$R_p$ by \cref{lem:direct-vand}; this integrality will be used also in
situations where a quotient of two such polynomials is not defined.
\section{A multivariate descent and six logarithmic applications}
\label{sec:direct-six}
The first descent theorem compares a finite sum of products of binomial
coefficients with polynomial upper entries at the scales $N$ and $M$, as a
congruence between polynomials. It contains \cref{thm:D-descent}\,(i), and
together with a second theorem for central binomial factors and with six
telescoping certificates it proves \cref{thm:vertical} for the rows
$\rA,\rC,\rD,\rE,(\gamma),s_{10}$.

\subsection{A coefficientwise polynomial congruence}
The summands are perturbed independently in each binomial factor; this costs
nothing in the proof and is needed later, when different factors are moved by
different amounts. For integers $a\ge2$, $b\ge0$ and $t\ge0$, and families of
variables $\mathbf X=(X_1,\ldots,X_a)$, $\mathbf Y=(Y_1,\ldots,Y_b)$, define
\[
 \mathcal P_t(\mathbf X,\mathbf Y)
 =\sum_{k=0}^t\ \prod_{i=1}^a\binom{X_i}{k}
                  \prod_{j=1}^b\binom{Y_j+k}{k}.
\]
For fixed integer centres $u_i,v_j\in\Z$, introduce independent indeterminates
$T_i,V_j$ and set
\[
 X_i=p^r u_i+p^{r+\ell} T_i,\qquad Y_j=p^r v_j+p^{r+\ell} V_j .
\]
The upper limit of summation is $N$ or $M$, independently of the centres.

\OrigStmt{1}
\begin{theorem}[Multivariate binomial descent]\label{thm:direct-poly}
For every prime $p$, all $r,m\ge1$ and all integer centres,
\begin{equation}\label{eq:direct-polynomial-law}
 \mathcal P_N(\mathbf X,\mathbf Y)
 -\mathcal P_M(\mathbf X/p,\mathbf Y/p)
 \in p^{3r-v_p(12)}\Zp[\mathbf T,\mathbf V].
\end{equation}
\end{theorem}
\begin{proof}
Put $\mathscr R=\Zp[\mathbf T,\mathbf V]$, so that $X_i,Y_j\in p^r\mathscr R$.

\emph{Integrality.} For $0\le k\le N$ we have $k<p^{r+\ell+1}$, hence
$\binom{X_i}k\in\mathscr R$ and $\binom{Y_j+k}k\in\mathscr R$ by
\cref{lem:direct-vand} with $h=r+\ell$ and the integers $p^ru_i$,
$p^rv_j+k$. For $0\le k\le M$ we have $k<p^{r+\ell}$, and the same lemma with
$h=r+\ell-1$ gives $\binom{X_i/p}k,\binom{Y_j/p+k}k\in\mathscr R$. More
generally, for $0\le i\le r$, every integer $x$ and every integer
$0\le t\le N/p^i$,
\begin{equation}\label{eq:level-integrality}
 \binom{X_j/p^i+x}{t}\in\mathscr R,\qquad\binom{Y_j/p^i+x}{t}\in\mathscr R,
\end{equation}
because $t<p^{r+\ell-i+1}$.

\emph{Paired indices.} Denote by $\mathsf u(k)$ the summand of
$\mathcal P_N(\mathbf X,\mathbf Y)$ at $k$ and by $\mathsf l(k')$ the summand of
$\mathcal P_M(\mathbf X/p,\mathbf Y/p)$ at $k'$. The indices $k=pk'$,
$0\le k'\le M$, are exactly the multiples of $p$ in $[0,N]$. For $k=0$,
$\mathsf u(0)=\mathsf l(0)=1$. Let $k=pk'>0$ and $s=\min(r,v_p(k))\ge1$. By
\eqref{eq:direct-pair},
\[
 \mathsf u(k)=\epsilon_k\,\mathsf l(k')\,\Pi_k,\qquad
 \epsilon_k=(-1)^{a(k-k')},\qquad
 \Pi_k=\prod_{i=1}^a\Upsilon_-(X_i,k)\prod_{j=1}^b\Upsilon_+(Y_j,k).
\]
By \eqref{eq:direct-U} with $u=r$, each factor of $\Pi_k$ is congruent to $1$
modulo $p^{r+2s-v_p(12)}$, and $r+2s-v_p(12)\ge1$; hence
$\Pi_k-1\in p^{r+2s-v_p(12)}\mathscr R$. Each factor $\binom{X_i/p}{k'}$ of
$\mathsf l(k')$ lies in $p^{r-s}\mathscr R$: for $s=r$ this is integrality, and
for $s<r$ we have $v_p(k)=s$ and
\[
 \binom{X_i/p}{k'}=\frac{X_i/p}{k'}\binom{X_i/p-1}{k'-1}
 =\frac{X_i}{k}\binom{X_i/p-1}{k'-1},
\]
where $X_i/k\in p^{r-s}\mathscr R$ and the binomial coefficient is in
$\mathscr R$ by \eqref{eq:level-integrality}. Thus
$\mathsf l(k')\in p^{a(r-s)}\mathscr R$. If $\epsilon_k=1$,
\[
 \mathsf u(k)-\mathsf l(k')=\mathsf l(k')(\Pi_k-1)\in
 p^{a(r-s)+r+2s-v_p(12)}\mathscr R=p^{3r-v_p(12)+(a-2)(r-s)}\mathscr R .
\]
Since $k-k'=(p-1)k'$, the sign $\epsilon_k$ is $-1$ only if $p=2$, $a$ is odd
and $k'$ is odd; then $a\ge3$, $s=1$, and
\[
 \mathsf u(k)-\mathsf l(k')=-\mathsf l(k')(\Pi_k-1)-2\,\mathsf l(k') .
\]
The first term is estimated as before, and
$2\,\mathsf l(k')\in2^{1+a(r-1)}\mathscr R\subseteq2^{3r-2}\mathscr R$, where
$3r-2=3r-v_2(12)$. Hence
\begin{equation}\label{eq:paired-total}
 \sum_{k'=0}^{M}\bigl(\mathsf u(pk')-\mathsf l(k')\bigr)\in p^{3r-v_p(12)}\mathscr R .
\end{equation}

\emph{Indices prime to $p$.} It remains to show that
$\sum_{1\le k\le N,\ p\nmid k}\mathsf u(k)\in p^{3r-v_p(12)}\mathscr R$. For
integers $t\ge0$ put
\[
 P_\pm(Z,t)=\prod_{j=1}^t\Bigl(1\pm\frac Zj\Bigr),\qquad
 P_+(Z,t)=\binom{Z+t}t,\qquad P_-(Z,t)=(-1)^t\binom{Z-1}t .
\]
For $k\ge1$ we have $\binom{X}k=\frac Xk\binom{X-1}{k-1}
=(-1)^{k-1}\frac XkP_-(X,k-1)$, hence
\[
 \mathsf u(k)=(-1)^{a(k-1)}\frac{\prod_i X_i}{k^a}
 \prod_{i=1}^a P_-(X_i,k-1)\prod_{j=1}^b P_+(Y_j,k).
\]
All polynomials $P_\pm$ occurring here lie in $\mathscr R$ by
\eqref{eq:level-integrality}, and $k$ is a unit. If $a\ge3$, then
$\prod_iX_i\in p^{ar}\mathscr R\subseteq p^{3r}\mathscr R$ and every term has
the required valuation. Let $a=2$. Then
$\sum_{p\nmid k}\mathsf u(k)=X_1X_2\,\Sigma^{\circ}$ with
\[
 \Sigma^{\circ}=\sum_{\substack{1\le k\le N\\p\nmid k}}
 k^{-2}\,P_-(X_1,k-1)P_-(X_2,k-1)\prod_{j=1}^bP_+(Y_j,k),
\]
and it suffices to prove $\Sigma^{\circ}\in p^{r-v_p(6)}\mathscr R$, since
$v_p(6)\le v_p(12)$.

For $1\le i\le r$ and integers $0\le t<N/p^i$ put
\[
 B_i(t)=\sum_{\substack{tp^i<k\le(t+1)p^i\\p\nmid k}} k^{-2},
 \qquad
 F_i(t)=\prod_{j=1}^{2}P_-(X_j/p^i,t)
           \prod_{j=1}^bP_+(Y_j/p^i,t).
\]
By \cref{lem:translated-W}, $B_i(t)\in p^{i-v_p(6)}\Zp$, and
$F_i(t)\in\mathscr R$ by \eqref{eq:level-integrality}. Separating the factors
with $p\mid j$ in the definition of $P_\pm$ gives, for every integer $u\ge0$,
\begin{equation}\label{eq:factor-separation}
 P_\pm(Z,u)=P_\pm\bigl(Z/p,\lfloor u/p\rfloor\bigr)
 \prod_{\substack{1\le j\le u\\p\nmid j}}\Bigl(1\pm\frac Zj\Bigr),
\end{equation}
and the last product is congruent to $1$ modulo $p^w$ whenever
$Z\in p^w\mathscr R$, $w\ge0$.

\emph{First regrouping.} Let $p\nmid k$ and $t=\lfloor k/p\rfloor
=\lfloor(k-1)/p\rfloor$. By \eqref{eq:factor-separation} with $w=r$,
\[
 P_-(X_j,k-1)\equiv P_-(X_j/p,t),\qquad P_+(Y_j,k)\equiv P_+(Y_j/p,t)
 \pmod{p^r\mathscr R},
\]
and all terms are in $\mathscr R$. The integers $k$ prime to $p$ with
$\lfloor k/p\rfloor=t$ are those counted in $B_1(t)$. Therefore
\[
 \Sigma^{\circ}\equiv\sum_{0\le t<N/p} B_1(t)F_1(t)\pmod {p^r\mathscr R}.
\]

\emph{Further regroupings.} Let $1\le i<r$ and $0\le t<N/p^i$. By
\eqref{eq:factor-separation} applied to $X_j/p^i,Y_j/p^i\in p^{r-i}\mathscr R$,
\[
 F_i(t)\equiv F_{i+1}(\lfloor t/p\rfloor)\pmod {p^{r-i}\mathscr R}.
\]
Multiplication by $B_i(t)\in p^{i-v_p(6)}\Zp$ gives an error in
$p^{r-v_p(6)}\mathscr R$. Since the intervals $(tp^i,(t+1)p^i]$ with
$t=pt'+d$, $0\le d<p$, partition $(t'p^{i+1},(t'+1)p^{i+1}]$, we have
$\sum_{d=0}^{p-1}B_i(pt'+d)=B_{i+1}(t')$, and
\[
 \sum_{0\le t<N/p^i}B_i(t)F_i(t)\equiv\sum_{0\le t'<N/p^{i+1}}B_{i+1}(t')F_{i+1}(t')
 \pmod{p^{r-v_p(6)}\mathscr R}.
\]
After $r-1$ such steps we reach $\sum_{t=0}^{m-1} B_r(t)F_r(t)$, which lies in
$p^{r-v_p(6)}\mathscr R$ because $B_r(t)\in p^{r-v_p(6)}\Zp$. Hence
$\Sigma^{\circ}\in p^{r-v_p(6)}\mathscr R$ and
$X_1X_2\Sigma^{\circ}\in p^{3r-v_p(6)}\mathscr R$. Together with
\eqref{eq:paired-total} this proves \eqref{eq:direct-polynomial-law}.
\end{proof}

We now specialize to the diagonal. Recall from \cref{sec:main} that
$J_{a,b;j}(n)$ is the coefficient of $z^j$ in
$\sum_{k=0}^n\binom{n+z}k^a\binom{n+z+k}k^b$. Set all centres equal to $m$ and
all variables equal to one variable $T$. Then every $X_i$ and $Y_j$ is
$N+p^{r+\ell}T$, every $X_i/p$ and $Y_j/p$ is $M+p^{r+\ell-1}T$, and
\[
 \mathcal P_N(\mathbf X,\mathbf Y)=\sum_{j\ge0}J_{a,b;j}(N)p^{j(r+\ell)}T^j,\qquad
 \mathcal P_M(\mathbf X/p,\mathbf Y/p)=\sum_{j\ge0}J_{a,b;j}(M)p^{j(r+\ell-1)}T^j .
\]
The coefficient of $T^j$ in \eqref{eq:direct-polynomial-law}, divided by
$p^{j\ell}$, is
\begin{equation}\label{eq:direct-alljets}
 p^{jr}J_{a,b;j}(N)-p^{j(r-1)}J_{a,b;j}(M)
 \in p^{3r-v_p(12)-j\ell}\Zp\qquad(j\ge0).
\end{equation}
This is \cref{thm:D-descent}\,(i). The numbers $J_{a,b;j}(n)$ are Taylor
coefficients of a specified finite sum; their identification with the jets of
a recurrence requires a separate argument, given at order one in
\cref{sec:direct-certificates}.

\OrigStmt{2}
\begin{corollary}[Power refinements]\label{thm:power-binomial-self}
For $b=0$ and $a\ge3$, \eqref{eq:direct-alljets} holds with $v_p(12)$
replaced by $0$ if $p=3$ and $3\mid a$, or if $p=2$ and $4\mid a$.
\end{corollary}
\begin{proof}
We follow the proof of \cref{thm:direct-poly} with all $X_i$ equal to
$X=N+p^{r+\ell}T$. The summands with $p\nmid k$ lie in $p^{ar}\mathscr R$,
$a\ge3$, without any loss. For a paired index the sign $\epsilon_k$ is $1$,
because $p=3$ is odd in the first case and $a$ is even in the second, and
$\Pi_k=\Upsilon_-(X,k)^a$. Write $\Upsilon_-(X,k)=1+p^wg$ with $g\in\mathscr R$
and $w=r+2s-v_p(12)\ge1$. In
\[
 (1+p^wg)^p=1+\sum_{i=1}^{p-1}\binom pip^{iw}g^i+p^{pw}g^p
\]
the terms of the sum are divisible by $p^{1+w}$, and $pw\ge w+1$. Hence
$(1+p^wg)^p\equiv1\pmod{p^{w+1}}$. For $p=3$ and $3\mid a$ this gives
$\Pi_k\equiv1\pmod{3^{r+2s}}$; for $p=2$ and $4\mid a$, applying it twice gives
$\Pi_k\equiv1\pmod{2^{r+2s}}$. In both cases
$\mathsf u(k)-\mathsf l(k')\in p^{a(r-s)+r+2s}\mathscr R\subseteq p^{3r}\mathscr R$.
\end{proof}

\OrigStmt{3}
\begin{corollary}[Symmetric squares at the prime two]\label{cor:direct-two}
For $p=2$, $a=b=2$ and every odd $j$, the exponent in
\eqref{eq:direct-alljets} improves to $3r-j\ell$.
\end{corollary}
\begin{proof}
Set all arguments equal to $X=N+2^{r+\ell}T$ and $\mathscr R=\Z_2[T]$. We show
that the odd-degree coefficients of
$\mathcal P_N(\mathbf X,\mathbf Y)-\mathcal P_M(\mathbf X/2,\mathbf Y/2)$ lie
in $2^{3r}\Z_2$.

\emph{Paired indices.} Here $\epsilon_k=1$ and
\[
 \Pi_k=\Upsilon_-(X,k)^2\Upsilon_+(X,k)^2=g_k^2,\qquad
 g_k=\prod_{\substack{1\le i\le k\\2\nmid i}}\Bigl(1-\frac{X^2}{i^2}\Bigr).
\]
The coefficient of $X^2$ in $g_k$ is $-\mathsf h_2((0,k])\in2^{s-1}\Z_2$ by
\cref{lem:translated-W}, and the terms of higher degree are in
$X^4\mathscr R\subseteq2^{4r}\mathscr R$. As $s\le r$, $g_k=1+g'$ with
$g'\in2^{2r+s-1}\mathscr R$, and
$g_k^2=1+2g'+g'^2\equiv1\pmod{2^{2r+s}}$. Since
$\mathsf l(k')\in2^{2(r-s)}\mathscr R$, we get
$\mathsf u(k)-\mathsf l(k')\in2^{4r-s}\mathscr R\subseteq2^{3r}\mathscr R$.

\emph{Odd indices.} Put $G_i(t)=P_-(X/2^i,t)P_+(X/2^i,t)\in\mathscr R$ for
$0\le i\le r$, so that $F_i(t)=G_i(t)^2$ for $i\ge1$, and the summand of
$\Sigma^{\circ}$ at an odd $k$ is $k^{-2}\bigl(P_-(X,k-1)P_+(X,k)\bigr)^2$. If
$g\equiv g_1\pmod{2^w\mathscr R}$ with $g,g_1\in\mathscr R$ and $w\ge1$, then
\[
 g^2-g_1^2=(g-g_1)\bigl((g-g_1)+2g_1\bigr)\in2^{w+1}\mathscr R .
\]
Applying this to the congruences of the two regrouping steps in the proof of
\cref{thm:direct-poly}, which hold for the unsquared products modulo $2^r$
and modulo $2^{r-i}$ with $r-i\ge1$, we get
\[
 \Sigma^{\circ}\equiv\sum_tB_1(t)F_1(t)\pmod{2^{r+1}},\qquad
 F_i(t)\equiv F_{i+1}(\lfloor t/2\rfloor)\pmod{2^{r-i+1}}\quad(1\le i<r).
\]
Since $B_i(t)\in2^{i-1}\Z_2$, every regrouping is now exact modulo
$2^r\mathscr R$, and
$X^2\Sigma^{\circ}\equiv\sum_{t=0}^{m-1}B_r(t)\,X^2F_r(t)\pmod{2^{3r}\mathscr R}$.
Finally $X^2F_r(t)=2^{2r}\bigl((X/2^r)G_r(t)\bigr)^2$ with
$(X/2^r)G_r(t)\in\Z_2[T]$. The square of a polynomial $\sum_ig_iT^i$ is
$\sum_ig_i^2T^{2i}+2\sum_{i<i'}g_ig_{i'}T^{i+i'}$, so its coefficients of odd
degree are even. With $B_r(t)\in2^{r-1}\Z_2$, the odd-degree coefficients of
$B_r(t)X^2F_r(t)$ lie in $2^{(r-1)+2r+1}\Z_2=2^{3r}\Z_2$. Division by
$2^{j\ell}$ as before gives the claim.
\end{proof}

\subsection{Central binomial factors}
The rows $\rC$ and $\rE$ involve the central binomial coefficients
$\cb(t)=\binom{2t}t$. Their $p$-adic valuation $\kappa_p(t)=v_p(\cb(t))$ is
controlled by carries, and the following lemma shows that the two central
factors of a summand compensate each other.

\OrigStmt{4}
\begin{lemma}[Complementary carries]\label{lem:complement-carries}
Let $0\le k\le n$ be integers with $p^w\mid n$, and put $s=\min(w,v_p(k))$. Then
\[
 v_p\binom nk\ge w-s,\qquad
 \kappa_p(k)+\kappa_p(n-k)\ge w-s .
\]
More precisely, for every $i$ with $s<i\le w$ at least one of the integers
$k$, $n-k$ has a residue modulo $p^i$ that is at least $p^i/2$. For $p=2$ and
$n>0$ the second bound improves to $w-s+1$.
\end{lemma}
\begin{proof}
For $k=0$ we have $s=w$ and both bounds are trivial. For $k>0$,
$\binom nk=\frac nk\binom{n-1}{k-1}$ has valuation at least $w-v_p(k)$, which
gives the first bound. Legendre's formula
$v_p(t!)=\sum_{i\ge1}\lfloor t/p^i\rfloor$ gives
\[
 \kappa_p(t)=\sum_{i\ge1}
 \left(\lfloor 2t/p^i\rfloor-2\lfloor t/p^i\rfloor\right),
\]
and the term with index $i$ is $1$ if the residue of $t$ modulo $p^i$ is at
least $p^i/2$, and $0$ otherwise. Let $s<i\le w$; then $s=v_p(k)<w$. The
residue $\varrho$ of $k$ modulo $p^i$ is nonzero, and since $p^i\mid n$ the
residue of $n-k$ is $p^i-\varrho$. One of $\varrho$, $p^i-\varrho$ is at least
$p^i/2$. This proves the second bound and its refinement.

Let $p=2$. Separating the odd and even factors of $(2t)!$ gives
$(2t)!=2^t\,t!\cdot\prod_{j=1}^t(2j-1)$, hence $\kappa_2(t)=t-v_2(t!)$ and
\[
 \kappa_2(k)+\kappa_2(n-k)=n-v_2(k!)-v_2((n-k)!)=\kappa_2(n)+v_2\binom nk .
\]
For $n>0$, $\cb(n)=2\binom{2n-1}{n-1}$ is even, and $v_2\binom nk\ge w-s$.
\end{proof}

For integers $a,b\ge1$ and $c\ge0$ define
\begin{align*}
 \varpi(n,k)&=\binom nk^a \cb(k)^b \cb(n-k)^c,\\
 h(n,k)&=a(H_n-H_{n-k})+2c(H_{2(n-k)}-H_{n-k}),\\
 \mathsf S_0(n)&=\sum_{k=0}^n \varpi(n,k),\qquad
 \mathsf S_1(n)=\sum_{k=0}^n \varpi(n,k)h(n,k).
\end{align*}
Thus $\mathsf S_0(n)$ and $\mathsf S_1(n)$ are the coefficients of $z^0$ and
$z^1$ of the deformed sum \eqref{eq:Dabc}: the logarithmic derivative at $z=0$
of $\binom{n+z}k$ is $H_n-H_{n-k}$, and that of
$\prod_{i\le2(n-k)}(1+2z/i)\prod_{i\le n-k}(1+z/i)^{-2}$ is
$2(H_{2(n-k)}-H_{n-k})$.

\OrigStmt{5}
\begin{theorem}[Central binomial descent]\label{thm:direct-central}
Assume $a+\min(b,c)\ge2$. Put $\mu=\min(3,a+\min(b,c))$, and let $\tau=0$ if
$\mu=2$ and $\tau=v_p(6)$ if $\mu=3$. For every prime $p$ and all $r,m\ge1$,
\begin{align}
 \mathsf S_0(N)-\mathsf S_0(M)&\in p^{\mu r-\tau}\Zp,\label{eq:central-scal}\\
 p^r\mathsf S_1(N)-p^{r-1}\mathsf S_1(M)&\in p^{\mu r-\tau-\ell}\Zp.
 \label{eq:central-tan}
\end{align}
\end{theorem}
\begin{proof}
We prove \eqref{eq:central-tan} after multiplication by $p^\ell$. For
$0\le k\le N$ put $s=\min(r,v_p(k))$ and $d=r-s$. If $c=0$, the index $k=0$
contributes $\varpi(N,0)=\varpi(M,0)=1$ and $h(N,0)=h(M,0)=0$; these
contributions cancel, and in this case $k=0$ is omitted from now on.

\emph{A bound for the weights.} We claim
\begin{equation}\label{eq:central-weight}
 v_p \varpi(N,k)\ge\mu d+v_p(2) .
\end{equation}
By \cref{lem:complement-carries} with $n=N$, $w=r$, the factor $\binom Nk^a$
has valuation at least $ad$, and
\[
 b\kappa_p(k)+c\kappa_p(N-k)\ge\min(b,c)\bigl(\kappa_p(k)+\kappa_p(N-k)\bigr)
 \ge\min(b,c)\,d .
\]
Hence $v_p\varpi(N,k)\ge(a+\min(b,c))d\ge\mu d$. Let $p=2$. If $c>0$, the
improved bound $\kappa_2(k)+\kappa_2(N-k)\ge d+1$ gives one more factor $2$.
If $c=0$, then $k>0$, $\mu\le a$, and $\cb(k)^b$ is even. This proves
\eqref{eq:central-weight}.

\emph{A bound for the weighted harmonic terms.} We claim
\begin{equation}\label{eq:central-harm}
 v_p\bigl(\varpi(N,k)\,p^{r+\ell} h(N,k)\bigr)\ge\mu d+v_p(2) .
\end{equation}
The denominators in $H_N-H_{N-k}$ are at most $N<p^{r+\ell+1}$, so
$p^{r+\ell}(H_N-H_{N-k})\in\Zp$. The denominators $i$ in
$H_{2(N-k)}-H_{N-k}$ satisfy $i\le2(N-k)<2p^{r+\ell+1}\le p^{r+\ell+2}$, and the
only possible one with $v_p(i)>r+\ell$ is $i=p^{r+\ell+1}$. If $c=0$ or
$2(N-k)<p^{r+\ell+1}$, then $p^{r+\ell}h(N,k)\in\Zp$ and \eqref{eq:central-harm}
follows from \eqref{eq:central-weight}. Assume $c>0$ and
$N-k<p^{r+\ell+1}\le2(N-k)$. For $p=2$ the term $2c/i$ still satisfies
$2^{r+\ell}\cdot2c/i\in\Z_2$, so $2^{r+\ell}h(N,k)\in\Z_2$. For odd $p$,
$p^{r+\ell+1}h(N,k)\in\Zp$, and one more factor $p$ is supplied by
$\cb(N-k)$: at the level $i=r+\ell+1$ the residue of $N-k$ modulo $p^i$ is
$N-k\ge p^i/2$, so this level contributes $1$ to $\kappa_p(N-k)$, in addition
to the contributions of the levels $s<i\le r$ counted in
\cref{lem:complement-carries}. If $\alpha$ and $\beta$ are the numbers of
levels in $(s,r]$ at which $k$, respectively $N-k$, contributes, then
$\alpha+\beta\ge d$ and
\[
 b\kappa_p(k)+c\kappa_p(N-k)\ge b\alpha+c(\beta+1)\ge\min(b,c)\,d+1 .
\]
Thus $v_p\varpi(N,k)\ge\mu d+1$ in this case, which proves
\eqref{eq:central-harm}.

\emph{Indices prime to $p$.} For $p\nmid k$ we have $s=0$, $d=r$, so
$\varpi(N,k)$ and $\varpi(N,k)p^{r+\ell}h(N,k)$ lie in $p^{\mu r}\Zp$.

\emph{Paired indices.} Let $k=pk'$ with $0\le k'\le M$, so that $s\ge1$. The
bounds \eqref{eq:central-weight} and \eqref{eq:central-harm} hold for
$\varpi(M,k')$ and $\varpi(M,k')p^{r+\ell-1}h(M,k')$ with the same $d$: the
proofs apply verbatim with $(r,s,r+\ell)$ replaced by $(r-1,s-1,r+\ell-1)$,
since $s-1=\min(r-1,v_p(k'))$ and $p^{r+\ell-1}\le M<p^{r+\ell}$. As $p^s$
divides $N$, $k$ and $N-k$, \eqref{eq:direct-Jweak} applies to
$\binom Nk$, $\binom{2k}k$ and $\binom{2(N-k)}{N-k}$, and gives
\[
 \varpi(N,k)=\varpi(M,k')(1+\omega_k),\qquad
 \omega_k\in p^{3s-v_p(12)}\Zp .
\]
In each harmonic interval the denominators divisible by $p$ are
$i=pi'$ with $i'$ in the corresponding interval for $(M,k')$. Hence
\begin{align*}
 H_N-H_{N-k}&=\tfrac1p(H_M-H_{M-k'})+\mathsf h_1((N-k,N]),\\
 H_{2(N-k)}-H_{N-k}&=\tfrac1p(H_{2(M-k')}-H_{M-k'})+\mathsf h_1((N-k,2(N-k)]),
\end{align*}
and therefore
\[
 p^{r+\ell} h(N,k)-p^{r+\ell-1}h(M,k')
 =p^{r+\ell}\bigl(a\mathsf h_1((N-k,N])+2c\mathsf h_1((N-k,2(N-k)])\bigr)
 \in p^{r+\ell+2s-v_p(12)}\Zp
\]
by \cref{lem:translated-W}, whose hypothesis holds because the endpoints are
divisible by $p^s$; an empty interval contributes zero. Write
$\varpi_+=\varpi(N,k)$, $\varpi_-=\varpi(M,k')$, $h_+=p^{r+\ell} h(N,k)$ and
$h_-=p^{r+\ell-1}h(M,k')$. Then
\[
 \varpi_+-\varpi_-=\omega_k \varpi_-,\qquad
 \varpi_+h_+-\varpi_-h_-=\omega_k \varpi_-h_-+\varpi_+(h_+-h_-).
\]
By the bounds above and $r+\ell\ge s$, each of the three terms on the right
has valuation at least
\[
 \mu d+v_p(2)+3s-v_p(12)=\mu r+(3-\mu)s-v_p(6)\ge\mu r-\tau ,
\]
where $s\ge1$ is used for $\mu=2$. Summation over all indices gives
$\mathsf S_0(N)-\mathsf S_0(M)\in p^{\mu r-\tau}\Zp$ and
$p^{r+\ell}\mathsf S_1(N)-p^{r+\ell-1}\mathsf S_1(M)\in p^{\mu r-\tau}\Zp$.
\end{proof}

\subsection{Finite certificates for the normalized first jets}
\label{sec:direct-certificates}
The sums of \cref{thm:direct-poly,thm:direct-central} are now identified with
the jets $A$ and $D$ of six rows. The identification does not differentiate an
infinite series: it uses a telescoping certificate for the finite sum, whose
boundary terms are shown to vanish to second order. This point matters for
the Ap\'ery numbers, where the interpolation in
\cite[Examples~4.1--4.2, pp.~9--11 of the author's version]{Straub2024}
satisfies an inhomogeneous recurrence in the $(\gamma)$ case.

Let $\cb(y)=\Gamma(2y+1)/\Gamma(y+1)^2$. This meromorphic function satisfies
\[
 \cb(y+1)=\frac{2(2y+1)}{y+1}\cb(y),\qquad \cb(t)=\binom{2t}t\quad(t\in\Z_{\ge0}),
\]
it is holomorphic at every integer, and it has a simple zero at every negative
integer, where $\Gamma(2y+1)$ has a simple pole and $\Gamma(y+1)^{-2}$ a double
zero. For an integer $t\ge0$ the functional equation gives
\begin{equation}\label{eq:cb-germ}
 \cb(t+z)=\binom{2t}t\bigl(1+2(H_{2t}-H_t)z\bigr)+O(z^2),
\end{equation}
because $\cb(z)=1+O(z^2)$ and
$\sum_{j=0}^{t-1}\bigl(\frac{2}{2j+1}-\frac1{j+1}\bigr)=2(H_{2t}-H_t)$.

Consider the following six summands, where $k\ge0$ is an integer and $x$ is a
variable:
\begin{align*}
 T_{a,b}(x,k)&=\binom xk^a\binom{x+k}k^b,\qquad
 (a,b)=(3,0),(2,1),(2,2),(4,0)
 \quad\text{for } \rA,\rD,(\gamma),s_{10},\\
 T_\rC(x,k)&=\binom xk^2\cb(k),\qquad
 T_\rE(x,k)=\binom xk \cb(k)\cb(x-k).
\end{align*}
The first five are polynomials in $x$; the last one is holomorphic near every
real integer. Write $y=x+1-k$. For each row define $\mathsf Q(x,0)=0$ and, for
$k\ge1$,
\begin{equation}\label{eq:direct-Q}
 \mathsf Q(x,k)=
 \begin{cases}
 \binom x{k-1}^a\binom{x+k-1}{k-1}^b\,G(x,k)&\text{for }T_{a,b},\\[2pt]
 \binom x{k-1}^2\,k\,\cb(k)\,(3k-4x-4)&\text{for }T_\rC,\\[2pt]
 \binom x{k-1}\,k\,\cb(k)\,\cb(x-k+1)\,
 \dfrac{4xk-4x^2-2x+2}{2(2x-2k+1)}&\text{for }T_\rE,
 \end{cases}
\end{equation}
where
\begin{align*}
 G_\rA&=-\bigl(4y^3+6xy^2+3x(x+1)y+x(x+1)^2\bigr)/x,\\
 G_\rD&=k^2+(6x+1)k-11x^2-15x-4,\\
 G_\gamma&=-4(2x+1)(-2k^2+3k+4x^2+4x),\\
 -x^3G_{10}&=(16x+4)y^5+(24x^2-10x-4)y^4+20x^3y^3\\
 &\qquad+10x^3(x+1)y^2+4x^3(x+1)^2 y+x^3(x+1)^3 .
\end{align*}
For every $k$ the function $\mathsf Q(x,k)$ is regular at every positive
integer $x$: the only poles are at $x=0$ for $\rA$ and $s_{10}$, and at
half-integers for $\rE$.

\InsStmt
\begin{lemma}[Telescoping identity]\label{lem:direct-gosper}
For each of the six rows, with its polynomials $\sP,\sR$ and order $e$, and
for every integer $k\ge0$,
\begin{equation}\label{eq:direct-gosper}
 \mathsf Q(x,k+1)-\mathsf Q(x,k)
 =(x+1)^eT(x+1,k)-\sP(x)T(x,k)+\sR(x)T(x-1,k)
\end{equation}
as an identity between meromorphic functions of $x$.
\end{lemma}
\begin{proof}
Fix $k\ge0$ and divide by $T(x,k)$. With
$f=(x+1)/y$, $g=(x-k)/x$, $j=(x-k)/(k+1)$,
$z_0=2(2k+1)/(k+1)$ and $z_1=(x-k)/(2(2x-2k-1))$, cancellation of consecutive
factors and the functional equation of $\cb$ give the ratios
$\mathsf r_+=T(x+1,k)/T(x,k)$, $\mathsf r_-=T(x-1,k)/T(x,k)$ and
$\mathsf r_\uparrow=T(x,k+1)/T(x,k)$:
\[
\begin{array}{c|ccc}
 T&\mathsf r_+&\mathsf r_-&\mathsf r_\uparrow\\\hline
 T_{a,b}&f^a((x+k+1)/(x+1))^b&g^a(x/(x+k))^b&
 j^a((x+k+1)/(k+1))^b\\
 T_\rC&f^2&g^2&j^2z_0\\
 T_\rE&2f(2y-1)/y&g z_1&j z_0 z_1
\end{array}
\]
Moreover $\binom xk\,k/y=\binom x{k-1}$, $\binom{x+k}k\,k/(x+k)=\binom{x+k-1}{k-1}$
and $\cb(x-k)/y=\cb(x-k+1)/(2(2x-2k+1))$, so that for $k\ge1$
\[
 \mathsf Q(x,k)=T(x,k)V(x,k),
\]
where
\[
 V=\frac{k^{a+b}G(x,k)}{y^a(x+k)^b},\qquad
 V_\rC=\frac{k^3(3k-4x-4)}{y^2},\qquad
 V_\rE=\frac{k^2(4xk-4x^2-2x+2)}{y^2}
\]
for the three types of summand,
and the same formula holds for $k=0$, where $V=0$. Hence
\eqref{eq:direct-gosper} is equivalent to the identity of rational functions
\[
 \mathsf r_\uparrow\,V(x,k+1)-V(x,k)=(x+1)^e\mathsf r_+-\sP(x)+\sR(x)\mathsf r_- .
\]
For $T_{a,b}$ one has $\mathsf r_\uparrow V(x,k+1)=G(x,k+1)$, and after multiplication by
$y^a(x+k)^b$ the identity becomes
\begin{align*}
 &y^a(x+k)^b\bigl(G(x,k+1)+\sP(x)\bigr)-k^{a+b}G(x,k)\\
 &\quad=(x+1)^{e+a-b}(x+k+1)^b(x+k)^b
 +\sR(x)(x-k)^a x^{b-a}y^a .
\end{align*}
For $\rC$ and $\rE$ substitution gives respectively
\begin{align*}
 2(2k+1)(3k-4x-1)-V_\rC
 &= \frac{(x+1)^4}{y^2}-(10x^2+10x+3)+9(x-k)^2,\\
 \frac{(2k+1)(4xk-4x^2+2x+2)}{2x-2k-1}-V_\rE
 &=\frac{2(x+1)^3(2y-1)}{y^2}-(12x^2+12x+4)
 +\frac{16x(x-k)^2}{2x-2k-1}.
\end{align*}
After clearing denominators, each of the six identities is an identity between
polynomials in $k$ whose coefficients are polynomials in $x$. Both sides are
equal to the polynomial $\mathscr C_\row(x,k)$ listed coefficient by coefficient in
\cref{app:expanded}.
\end{proof}

\InsStmt
\begin{proposition}[Identification of six first jets]\label{prop:direct-identify}
For each of the rows $\rA,\rD,(\gamma),s_{10},\rC,\rE$, with its summand $T$, and
for every integer $n\ge0$,
\[
 \sum_{k=0}^nT(n+z,k)\equiv A(n)+D(n)z\pmod{z^2}.
\]
\end{proposition}
\begin{proof}
Denote the left-hand side, reduced modulo $z^2$, by $S(n;z)$. For an integer
$n\ge0$ and $k>n$, $\binom{n+z}k$ has a simple zero at $z=0$. In $T_{a,b}$ and
$T_\rC$ it occurs with exponent at least $2$, and in $T_\rE$ it is multiplied
by $\cb(n-k+z)$, which also has a simple zero. Hence
\begin{equation}\label{eq:direct-vanish}
 T(n+z,k)=O(z^2)\qquad(k>n),
\end{equation}
and $S(n;z)\equiv\sum_{k=0}^KT(n+z,k)$ for every $K\ge n$. In the same way
$\mathsf Q(n+z,n+2)=O(z^2)$ for $n\ge1$, since it contains
$\binom{n+z}{n+1}^a$ with $a\ge2$, or $\binom{n+z}{n+1}\cb(z-1)$, multiplied
by a function regular at $z=0$.

Let $n\ge1$. Summing \eqref{eq:direct-gosper} over $0\le k\le n+1$ at
$x=n+z$ gives, by $\mathsf Q(x,0)=0$,
\[
 \mathsf Q(n+z,n+2)=\sum_{k=0}^{n+1}\Bigl((x+1)^eT(x+1,k)-\sP(x)T(x,k)
 +\sR(x)T(x-1,k)\Bigr)\Big|_{x=n+z}.
\]
By \eqref{eq:direct-vanish} at the three integers $n+1$, $n$, $n-1$ this reads
\[
 (n+1+z)^eS(n+1;z)-\sP(n+z)S(n;z)+\sR(n+z)S(n-1;z)\equiv0\pmod{z^2}.
\]
This is \eqref{eq:Urec} at the index $n+1\ge2$, read modulo $T^2$ with $T=z$,
and $(n+1+z)^e$ is invertible. Thus $S(n;z)$ and $U_n(z)\bmod z^2$ satisfy the
same recurrence for indices at least $2$. They agree at the indices $0$ and
$1$: $S(0;z)=1=U_0$, and the two terms $k=0,1$ of $S(1;z)$ give, in the
order $\rA,\rD,(\gamma),s_{10},\rC,\rE$,
\begin{align*}
 1+(1+z)^3&\equiv2+3z,& 1+(1+z)^2(2+z)&\equiv3+5z,& 1+(1+z)^2(2+z)^2&\equiv5+12z,\\
 1+(1+z)^4&\equiv2+4z,& 1+2(1+z)^2&\equiv3+4z,& \cb(1+z)+2(1+z)\cb(z)&\equiv4+4z,
\end{align*}
where $\cb(1+z)\equiv2+2z$ by \eqref{eq:cb-germ}. These are the pairs
$(A(1),D(1))$ of \eqref{eq:first-values}. Induction on $n$ gives
$S(n;z)\equiv U_n(z)\equiv A(n)+D(n)z$.
\end{proof}

\OrigStmt{6}
\begin{corollary}[Six vertical logarithmic laws]\label{cor:direct-six}
Write $\Delta_\row=p^rD_\row(N)-p^{r-1}D_\row(M)$ for the vertical defect of the
row $\row$. For all $m,r\ge1$ and all primes $p$,
\begin{align}
 \Delta_\rA&\in p^{3r-2\cdot\mathbf1_{p=2}-\ell}\Zp,\label{eq:DSC-A}\\
 \Delta_\rD&\in p^{3r-v_p(12)-\ell}\Zp,\label{eq:DSC-D-self}\\
 \Delta_\gamma&\in p^{3r-\mathbf1_{p=3}-\ell}\Zp,\label{eq:DSC-gamma-self}\\
 \Delta_{s_{10}}&\in p^{3r-\mathbf1_{p=3}-\ell}\Zp,\label{eq:DSC-s10-self}\\
 \Delta_\rC&\in p^{2r-\ell}\Zp,\label{eq:DSC-C}\\
 \Delta_\rE&\in p^{2r-\ell}\Zp.\label{eq:DSC-E}
\end{align}
In particular $\rD$ and $(\gamma)$, the two rows of Ap\'ery, have exponent
$3r$ for $m<p$ and $p\ge5$.
\end{corollary}
\begin{proof}
By \cref{prop:direct-identify} and \eqref{eq:dual-binomial-up}, for the four
rows with summand $T_{a,b}$,
\[
 D(n)=J_{a,b;1}(n)=\sum_{k=0}^n\binom nk^a\binom{n+k}k^b
 \bigl(a(H_n-H_{n-k})+b(H_{n+k}-H_n)\bigr).
\]
Apply \eqref{eq:direct-alljets} with $j=1$: this gives the exponent
$3r-v_p(12)-\ell$ in all four cases. \Cref{thm:power-binomial-self} removes
the loss at $p=3$ for $(a,b)=(3,0)$ and at $p=2$ for $(a,b)=(4,0)$, and
\cref{cor:direct-two} removes the loss at $p=2$ for $(a,b)=(2,2)$. For $\rC$
and $\rE$, \cref{prop:direct-identify}, \eqref{eq:dual-binomial-up} and
\eqref{eq:cb-germ} give $D(n)=\mathsf S_1(n)$ in the notation of
\cref{thm:direct-central}, with $(a,b,c)=(2,1,0)$ and $(1,1,1)$ respectively.
Both choices have $\mu=2$ and $\tau=0$, and \eqref{eq:central-tan} is the
assertion.
\end{proof}

\section{Five further vertical congruences from finite factorial germs}
\label{sec:dual-five}
The rows $s_7$, $(\varepsilon)$, $(\alpha)$, $s_{18}$ and $(\eta)$ are represented
by sums in which a binomial coefficient has a moving lower entry or an upper
entry that becomes negative. Such factors are continued by the gamma function;
a factor that vanishes at an integer index then contributes to the logarithmic
column through its slope, and a quotient of two poles contributes a rational
constant. For this reason all cancellations are carried out between
meromorphic functions before any Taylor coefficient is extracted. The scalar
supercongruences for $s_7$, $(\varepsilon)$, $s_{18}$ and $(\eta)$ are in
\cite[Theorems 1.2--1.3, (1.12)--(1.14), and Example 3.1,
(3.1)--(3.2)]{OsburnSahuStraub2016} for the primes indicated there, and for
the Domb numbers $(\alpha)$ in \cite[Theorem 1.1, $A=2$, $B=C=1$]{OsburnSahu2013}.
The following theorem is the corresponding statement for the logarithmic
column, at every prime.

\OrigStmt{1}
\begin{theorem}\label{thm:dual-vertical}
Let $p$ be a prime, $m,r\ge1$, $N=p^rm$, $M=N/p$ and
$\ell=\lfloor\log_p m\rfloor$. Then
\[
 v_p\bigl(p^rD(N)-p^{r-1}D(M)\bigr)\ge
 \begin{cases}
 3r-\ell-v_p(12) &\text{for }s_7,(\varepsilon),(\eta),\\
 3r-\ell-v_p(6) &\text{for }(\alpha),\\
 2r-\ell-\mathbf1_{p=3} &\text{for }s_{18}.
 \end{cases}
\]
\end{theorem}

The proof occupies this section: the five sums are identified with the jets
in \cref{lem:dual-normalization}; $(\alpha)$ follows from
\cref{thm:direct-central}; $s_7$ and $(\varepsilon)$ are treated in
\cref{prop:dual-moving}, $s_{18}$ in \cref{prop:dual-s18} and $(\eta)$ in
\cref{prop:dual-eta}.

\subsection{Gamma germs}
For complex $y,z$ put
\[
 \binom yz=\frac{\Gamma(1+y)}{\Gamma(1+z)\Gamma(1+y-z)} .
\]
This agrees with the polynomial $\binom yk$ of \cref{sec:notation} when $z=k$ is
a nonnegative integer, and $\cb(y)=\binom{2y}y$ is the function of
\cref{sec:direct-certificates}. Let $\gamma_{\rm E}=-\Gamma'(1)$. The local
expansions used below are collected in the next lemma.

\InsStmt
\begin{lemma}[Local expansions]\label{lem:gamma-local}
Let $h\ge0$ be an integer. As $u\to0$,
\begin{equation}\label{eq:gamma-pole}
 \Gamma(1+h+u)=h!\bigl(1+(H_h-\gamma_{\rm E})u+O(u^2)\bigr),\qquad
 \Gamma(-h+u)=\frac{(-1)^h}{h!\,u}\bigl(1+(H_h-\gamma_{\rm E})u+O(u^2)\bigr).
\end{equation}
Let $j,n\ge0$ be integers and $\mathsf V(j,x)=\binom jx$. As $t\to0$,
\begin{equation}\label{eq:V-local}
 \mathsf V(j,n+t)=
 \begin{cases}
 \binom jn\bigl(1+(H_{j-n}-H_n)t\bigr)+O(t^2),&j\ge n,\\[3pt]
 (-1)^{n-j}\dfrac{j!\,(n-j-1)!}{n!}\,t+O(t^2),&j<n .
 \end{cases}
\end{equation}
Let $\lambda\ge1$, $n\ge0$ and $i$ be integers, put
$\mathfrak W_\lambda(x,i)=\binom{(\lambda+1)x-i}{\lambda x}$ and
$c=(\lambda+1)n-i$. As $t\to0$,
\begin{equation}\label{eq:W-local}
 \mathfrak W_\lambda(n+t,i)=
 \begin{cases}
 \binom c{\lambda n}\bigl(1+((\lambda+1)H_c-\lambda H_{\lambda n}-H_{c-\lambda n})t\bigr)+O(t^2),
 &c\ge\lambda n,\\[4pt]
 (-1)^{\lambda n-c-1}\dfrac{c!\,(\lambda n-c-1)!}{(\lambda n)!}\,t+O(t^2),&0\le c<\lambda n,\\[6pt]
 \dfrac{(-1)^{\lambda n}}{\lambda+1}\dbinom{\lambda n+w}{\lambda n}
 \bigl(1+((\lambda+1)H_w-\lambda H_{\lambda n}-H_{\lambda n+w})t\bigr)+O(t^2),
 &c<0 ,
 \end{cases}
\end{equation}
where $w=-c-1$ in the last case.
In particular $\mathsf V(j,\cdot)$ and $\mathfrak W_\lambda(\cdot,i)$ are
holomorphic at every nonnegative integer.
\end{lemma}
\begin{proof}
From $\Gamma(1+u)=1-\gamma_{\rm E}u+O(u^2)$ and
$\Gamma(1+h+u)=\Gamma(1+u)\prod_{j=1}^h(j+u)$, with
$\prod_{j=1}^h(j+u)=h!(1+H_hu+O(u^2))$, we get the first expansion. From
$\Gamma(1+u)=\Gamma(-h+u)\,u\prod_{j=1}^h(u-j)$ and
$\prod_{j=1}^h(u-j)=(-1)^hh!(1-H_hu+O(u^2))$ we get the second.

For \eqref{eq:V-local} write
$\mathsf V(j,n+t)=j!/(\Gamma(1+n+t)\Gamma(1+j-n-t))$. If $j\ge n$, both gamma
factors are regular and the first expansion, at $u=t$ and $u=-t$, gives the
logarithmic derivative $-(H_n-\gamma_{\rm E})+(H_{j-n}-\gamma_{\rm E})$. If
$j<n$, apply the second expansion with $h=n-j-1$ and $u=-t$:
$1/\Gamma(-h-t)=(-1)^{h+1}h!\,t+O(t^2)$.

For \eqref{eq:W-local} write
\[
 \mathfrak W_\lambda(n+t,i)=
 \frac{\Gamma(1+c+(\lambda+1)t)}{\Gamma(1+\lambda n+\lambda t)\,\Gamma(1+c-\lambda n+t)} .
\]
If $c\ge\lambda n$ all three factors are regular and the first expansion
applies to each; the constants $\gamma_{\rm E}$ cancel because
$(\lambda+1)-\lambda-1=0$. If $0\le c<\lambda n$ only the last factor has a
pole, and $1/\Gamma(-h+t)=(-1)^hh!\,t+O(t^2)$ with $h=\lambda n-c-1$. If
$c=-w-1<0$, the numerator has a pole with $h=w$, $u=(\lambda+1)t$ and the last
denominator has a pole with $h=\lambda n+w$, $u=t$. Their quotient is
\[
 \frac{(-1)^w}{w!\,(\lambda+1)t}\cdot(-1)^{\lambda n+w}(\lambda n+w)!\,t
 \cdot\frac{1+(\lambda+1)(H_w-\gamma_{\rm E})t}{1+(H_{\lambda n+w}-\gamma_{\rm E})t}
 +O(t^2),
\]
and division by $(\lambda n)!(1+\lambda(H_{\lambda n}-\gamma_{\rm E})t)$ gives
the third case.
\end{proof}

The factor $1/(\lambda+1)$ in the third case of \eqref{eq:W-local} is the
quotient of the slopes of the two poles. It is the source of the rational
normalizers in the next lemma.

Let $\varphi$ be a function holomorphic at an integer $n$ whose value and
derivative at $n$ are rational, and let $c\in\Qp$. We write
\begin{equation}\label{eq:dual-evaluation}
 \varphi(n+c\xi)=\varphi(n)+c\,\varphi'(n)\,\xi\in\Qp[\xi]/(\xi^2).
\end{equation}
This evaluation is multiplicative, so every identity between functions
holomorphic near $n$ may be evaluated at $n+c\xi$ factor by factor.

\subsection{Identification of the finite sums}
For an integer $k\ge0$ and a variable $x$ define
\begin{align*}
 T_7(x,k)&=\binom{x}{k}^2\binom{x+k}{k}\binom{2k}{x},&
 T_{\varepsilon}(x,k)&=\binom{x}{k}^2\binom{2k}{x}^{\!2},\\
 T_{\alpha}(x,k)&=\binom{x}{k}^2 \cb(k) \cb(x-k),\\
 T_{18}(x,k)&=(-1)^k\binom{x}{k}\cb(k)\cb(x-k)
 \sum_{j=0}^1\binom{2x-3k-j}{x},\\
 T_{\eta}(x,k)&=(-1)^k\binom{x}{k}^{\!3}
 \sum_{j=0}^1\binom{4x-5k-j}{3x},
\end{align*}
and the normalizers $(w_7,w_\varepsilon,w_\alpha,w_{18},w_\eta)=(1,1,1,\tfrac23,\tfrac45)$.
By \cref{lem:gamma-local} and \cref{sec:direct-certificates}, every factor is
holomorphic at every nonnegative integer $x$.

\OrigStmt{2}
\begin{lemma}\label{lem:dual-normalization}
For $i\in\{7,\varepsilon,\alpha,18,\eta\}$ let $A_i,D_i$ be the sequence and
the logarithmic column of the corresponding row. For each integer $n\ge0$,
\[
 w_i\sum_{k=0}^n T_i(n+t,k)=A_i(n)+tD_i(n)+O(t^2).
\]
\end{lemma}
\begin{proof}
\emph{Step 1: vanishing above the diagonal.} Let $n\ge0$ and $k>n$. The
polynomial $\binom xk$ has a simple zero at $x=n$. It occurs with exponent at
least $2$ in $T_7,T_\varepsilon,T_\alpha,T_\eta$, and in $T_{18}$ it is
multiplied by $\cb(x-k)$, which has a simple zero at $x=n$. The remaining
factors are holomorphic at $x=n$. Hence
\begin{equation}\label{eq:dual-vanish}
 T_i(n+t,k)=O(t^2)\qquad(k>n).
\end{equation}

\emph{Step 2: the telescoping identity.} By
$\binom{y-1}z=\frac{y-z}y\binom yz$,
\begin{equation}\label{eq:dual-single}
 \sum_{j=0}^1\binom{2x-3k-j}x=\frac{3(x-2k)}{2x-3k}\binom{2x-3k}x,\qquad
 \sum_{j=0}^1\binom{4x-5k-j}{3x}=\frac{5(x-2k)}{4x-5k}\binom{4x-5k}{3x}.
\end{equation}
Thus each $T_i$ is a product of a rational function of $(x,k)$, a sign
$(\pm1)^k$ and gamma factors whose arguments are integral linear forms in
$(x,k)$. For fixed $k$ the functions $T_i(x\pm1,k)$, $T_i(x,k+1)$ and
$T_i(x,k)$ are meromorphic in $x$ and not identically zero, and by
$\Gamma(y+1)=y\Gamma(y)$ their quotients
\[
 R_{1,0}=\frac{T_i(x+1,k)}{T_i(x,k)},\qquad
 R_{-1,0}=\frac{T_i(x-1,k)}{T_i(x,k)},\qquad
 R_{0,1}=\frac{T_i(x,k+1)}{T_i(x,k)}
\]
are rational functions of $(x,k)$. They are listed for the five rows in
\cref{tab:dual-ratios} of \cref{app:expanded}; for instance, for $i=7$,
\begin{align*}
 R_{1,0}&=\frac{(2k-x)(x+k+1)}{(x+1-k)^2},&
 R_{-1,0}&=\frac{(x-k)^2}{(x+k)(2k+1-x)},\\
 R_{0,1}&=\frac{2(x-k)^2(2k+1)(x+k+1)}
 {(k+1)^2(2k+2-x)(2k+1-x)}.
\end{align*}
Define the rational functions
\begin{align*}
 Q_7&=\frac{k^2(2k-x)\Pi_7}{(x+k)(x+1-k)^2},&
 Q_{\varepsilon}&=\frac{(x-2k)^2\Pi_{\varepsilon}}{(x+1-k)^2},\\
 Q_{\alpha}&=\frac{-2k^3\Pi_{\alpha}}{(x+1-k)^3},&
 Q_{18}&=\frac{k^2(3k-2x)\Pi_{18}}{(k-x-1)^2(3k-x-1)(2k-x)},
\end{align*}
\[
 Q_{\eta}=\frac{-k^3(4x-5k)\Pi_{\eta}}
 {3(x-2k)(3x+1)(3x+2)(x+1-5k)(x+1-k)^3},
\]
where
\begin{align*}
 \Pi_7={}&(15x+7)k^2-(26x^2+39x+13)k+7x^3+18x^2+15x+4,\\
 \Pi_{\varepsilon}={}&(8x+4)k^2-(16x^2+24x+8)k+7x^3+17x^2+13x+3,\\
 \Pi_{\alpha}={}&-4k^3+(18x+12)k^2-(26x^2+37x+11)k
 +12x^3+26x^2+16x+2,\\
 \Pi_{18}={}&(12x^2-18x-12)k^2+(-28x^3-10x^2+28x+10)k\\
 &+16x^4+30x^3+10x^2-6x-2,\\
 \Pi_{\eta}={}&(3250x^2+3125x+625)k^4
 -(14300x^3+24150x^2+12750x+2000)k^3\\
 &+(23460x^4+57930x^3+50525x^2+18400x+2345)k^2\\
 &-(17006x^5+55906x^4+69460x^3+40310x^2+10834x+1084)k\\
 &+4597x^6+18999x^5+31052x^4+25270x^3+10533x^2+2051x+138.
\end{align*}
With the polynomials $\sP,\sR$ of the row, the identity of rational functions
\begin{equation}\label{eq:dual-certificate}
 R_{0,1}\,Q_i(x,k+1)-Q_i(x,k)
 =(x+1)^3 R_{1,0}-\sP(x)+\sR(x)R_{-1,0}
\end{equation}
holds for each $i$: after multiplication by the common denominator it is an
identity between polynomials in $(x,k)$, verified by expansion. Multiplying
\eqref{eq:dual-certificate} by $T_i(x,k)$ we obtain, for every integer
$k\ge0$, the identity of meromorphic functions of $x$
\begin{equation}\label{eq:dual-telescope}
 (x+1)^3T_i(x+1,k)-\sP(x)T_i(x,k)+\sR(x)T_i(x-1,k)
 =T_i(x,k+1)Q_i(x,k+1)-T_i(x,k)Q_i(x,k).
\end{equation}

\emph{Step 3: the recurrence.} Let $n\ge1$ and sum \eqref{eq:dual-telescope}
over $0\le k\le n+1$. The right-hand side telescopes, as a sum of
meromorphic functions, to
$T_i(x,n+2)Q_i(x,n+2)-T_i(x,0)Q_i(x,0)$. The denominators of $Q_i(x,n+2)$ are
products of the factors
\[
 x+n+2,\quad x-n-1,\quad 3n+5-x,\quad 2n+4-x,\quad x-2n-4,\quad 3x+1,\quad
 3x+2,\quad x-5n-9,
\]
none of which vanishes at $x=n$. Hence $Q_i(x,n+2)$ is regular at $x=n$ and
the upper boundary term is $O(t^2)$ at $x=n+t$ by \eqref{eq:dual-vanish}. The
lower boundary term vanishes identically for $i=7,\alpha,18,\eta$, because
$Q_i(x,0)=0$. For $i=\varepsilon$, $Q_\varepsilon(x,0)=x^2\Pi_\varepsilon(x,0)/(x+1)^2$
is regular at $x=n$ and $T_\varepsilon(x,0)=\mathsf V(0,x)^2=O(t^2)$ by
\eqref{eq:V-local}, since $n\ge1$. Put
$S_i(n;t)=\sum_{k=0}^nT_i(n+t,k)$. By \eqref{eq:dual-vanish} at the three
integers $n+1,n,n-1$, the left-hand side of the summed identity is
\[
 (n+1+t)^3S_i(n+1;t)-\sP(n+t)S_i(n;t)+\sR(n+t)S_i(n-1;t)+O(t^2).
\]
Therefore $S_i(n;t)$ satisfies, modulo $t^2$, the recurrence \eqref{eq:Urec}
at every index $n+1\ge2$, and so does $w_iS_i(n;t)$.

\emph{Step 4: the index $0$.} By \eqref{eq:V-local}, \eqref{eq:cb-germ} and
\eqref{eq:dual-single},
\begin{align*}
 T_7(t,0)&=\mathsf V(0,t)=1+O(t^2),& T_\varepsilon(t,0)&=\mathsf V(0,t)^2=1+O(t^2),\\
 T_\alpha(t,0)&=\cb(t)=1+O(t^2),& T_{18}(t,0)&=\tfrac32\cb(t)^2=\tfrac32+O(t^2),
\end{align*}
and $T_\eta(t,0)=\tfrac54\binom{4t}{3t}=\tfrac54+O(t^2)$, because the logarithmic
derivative of $\binom{4x}{3x}$ at $x=0$ is $4H_0-3H_0-H_0=0$. Hence
$w_iS_i(0;t)=1+O(t^2)=U_0$.

\emph{Step 5: the index $1$.} Put $x=1+t$. We use
$\binom x0=1$, $\binom x1=1+t$, $\binom{x+1}1=2+t$, and, from
\eqref{eq:V-local} and \eqref{eq:cb-germ},
\[
 \mathsf V(0,1+t)=-t+O(t^2),\quad \mathsf V(2,1+t)=2+O(t^2),\quad
 \cb(1+t)=2+2t+O(t^2),\quad \cb(t)=1+O(t^2).
\]
Modulo $t^2$ the two terms $k=0,1$ are as follows.
\begin{align*}
 T_7(x,0)&=\mathsf V(0,x)\equiv-t,&
 T_7(x,1)&=(1+t)^2(2+t)\mathsf V(2,x)\equiv4+10t,\\
 T_\varepsilon(x,0)&=\mathsf V(0,x)^2\equiv0,&
 T_\varepsilon(x,1)&=(1+t)^2\mathsf V(2,x)^2\equiv4+8t,\\
 T_\alpha(x,0)&=\cb(x)\equiv2+2t,&
 T_\alpha(x,1)&=(1+t)^2\cdot2\,\cb(t)\equiv2+4t .
\end{align*}
For $i=18$, \eqref{eq:dual-single} gives
$T_{18}(x,0)=\tfrac32\cb(x)^2\equiv6+12t$. For $k=1$ the rational factor
is $3(x-2)/(2x-3)=3(1-t)/(1-2t)\equiv3(1+t)$, and
\[
 \binom{2x-3}x=\frac{\Gamma(2t)}{\Gamma(2+t)\Gamma(t-1)}
 =\frac{t-1}{2(1+t)}\cdot\frac{\Gamma(1+2t)}{\Gamma(1+t)^2}\equiv-\tfrac12(1-2t),
\]
by $\Gamma(2t)=\Gamma(1+2t)/(2t)$ and $\Gamma(t-1)=\Gamma(1+t)/(t(t-1))$. Hence
$T_{18}(x,1)=-(1+t)\cdot2\cdot\cb(t)\cdot3(1+t)\cdot(-\tfrac12)(1-2t)\equiv3$.
For $i=\eta$, $T_\eta(x,0)=\tfrac54\binom{4x}{3x}$, and \eqref{eq:W-local} with
$\lambda=3$, $n=1$, $c=4$ gives
$\binom{4x}{3x}\equiv4(1+(4H_4-3H_3-H_1)t)=4+\tfrac{22}3t$. For $k=1$ the
rational factor is $5(x-2)/(4x-5)=5(1-t)/(1-4t)\equiv5(1+3t)$, and
\[
 \binom{4x-5}{3x}=\frac{\Gamma(4t)}{\Gamma(4+3t)\Gamma(t-3)}
 =\frac{(t-1)(t-2)(t-3)}{12(1+t)(2+3t)(1+3t)}\cdot
 \frac{\Gamma(1+4t)}{\Gamma(1+3t)\Gamma(1+t)}
 \equiv-\tfrac14\bigl(1-\tfrac{22}3t\bigr),
\]
because $(t-1)(t-2)(t-3)\equiv-6(1-\tfrac{11}6t)$ and
$12(1+t)(2+3t)(1+3t)\equiv24(1+\tfrac{11}2t)$. Hence
$T_\eta(x,1)=-(1+t)^3\cdot5(1+3t)\cdot(-\tfrac14)(1-\tfrac{22}3t)
\equiv\tfrac54(1-\tfrac43t)$. Collecting terms,
\[
\begin{array}{c|ccccc}
 i&7&\varepsilon&\alpha&18&\eta\\\hline
 w_iS_i(1;t)\bmod t^2&4+9t&4+8t&4+6t&\tfrac23(9+12t)=6+8t&\tfrac45(\tfrac{25}4+\tfrac{15}2t)=5+6t
\end{array}
\]
In each case this is $\pb+(\pa-\pb)t=A(1)+D(1)t$ by \eqref{eq:first-values} and
\cref{tab:rows}, that is, $U_1(t)$ modulo $t^2$.

\emph{Step 6.} The sequences $w_iS_i(n;t)$ and $U_n(t)$, read modulo $t^2$,
agree for $n=0,1$ and satisfy the same recurrence for indices at least $2$,
whose leading coefficient $(n+1+t)^3$ is invertible. They are equal for all
$n$.
\end{proof}

\AppStmt
\begin{corollary}\label{cor:dual-alpha}
\Cref{thm:dual-vertical} holds for $(\alpha)$.
\end{corollary}
\begin{proof}
By \cref{lem:dual-normalization}, \eqref{eq:dual-binomial-up} and
\eqref{eq:cb-germ}, $A_\alpha(n)=\mathsf S_0(n)$ and $D_\alpha(n)=\mathsf S_1(n)$ in
the notation of \cref{thm:direct-central} with $(a,b,c)=(2,1,1)$: the linear
coefficient of $\binom{n+t}k^2\cb(n+t-k)$ divided by its value is
$2(H_n-H_{n-k})+2(H_{2(n-k)}-H_{n-k})=h(n,k)$. Here $\mu=3$ and $\tau=v_p(6)$, so
\eqref{eq:central-tan} is the assertion.
\end{proof}

\subsection{Unit products and the moving lower index}
The rows $s_7$ and $(\varepsilon)$ contain the factor $\mathsf V(2k,x)=\binom{2k}x$,
whose lower entry moves with the index. We compare the sums at two levels over
the dual numbers $R_p=\Zp[\xi]/(\xi^2)$ of \eqref{eq:dual-ring}. For
$0\le\nu\le r$ put
\[
 n_\nu=p^\nu m,\qquad X_\nu=n_\nu+p^{\nu+\ell}\xi,
\]
so that $n_r=N$, $n_{r-1}=M$, $X_{\nu-1}=X_\nu/p$ and
$\nu+\ell=\lfloor\log_pn_\nu\rfloor$. By \cref{lem:dual-normalization} and
\eqref{eq:dual-evaluation},
\begin{equation}\label{eq:dual-level-sum}
 w_i\sum_{k=0}^{n_\nu}T_i(X_\nu,k)=A_i(n_\nu)+p^{\nu+\ell}D_i(n_\nu)\,\xi .
\end{equation}

\AppStmt
\begin{lemma}[The factor $\mathsf V$ at dual numbers]\label{lem:dual-V}
Let $0\le\nu\le r$.
\begin{enumerate}[label=\textup{(\roman*)}]
\item For integers $0\le b<n$, $v_p\bigl(n!/(b!\,(n-b-1)!)\bigr)\le\lfloor\log_pn\rfloor$.
\item For $0\le j\le2n_\nu$, $\mathsf V(j,X_\nu)\in R_p$.
\item For $\nu\ge1$ and every integer $j\ge0$,
\begin{equation}\label{eq:dual-V}
 \mathsf V(j,X_\nu)=\varsigma_\nu\,\mathsf V(\lfloor j/p\rfloor,X_{\nu-1})\,\Upsilon_-(X_\nu,j)^{-1},
 \qquad \varsigma_\nu=(-1)^{n_\nu-n_{\nu-1}} .
\end{equation}
Moreover $\varsigma_\nu=1$ unless $p=2$, $\nu=1$ and $m$ is odd.
\item If $Y\in p^\nu R_p$ and $j\ge0$, then $\Upsilon_\pm(Y,j)\in1+p^\nu R_p$. If
moreover $1\le s\le\nu$ and $p^s$ divides $j$ or $j+1$, then
\begin{equation}\label{eq:dual-unit-high}
 \Upsilon_\pm(Y,j)\in 1+p^{\nu+2s-v_p(12)}R_p .
\end{equation}
\end{enumerate}
\end{lemma}
\begin{proof}
(i) By Legendre's formula the valuation is
$\sum_{d\ge1}\bigl(\lfloor n/p^d\rfloor-\lfloor b/p^d\rfloor
-\lfloor(n-1-b)/p^d\rfloor\bigr)$. If $\beta,\beta'$ are the residues of $b$
and $n-1-b$ modulo $p^d$, the term with index $d$ is
$\lfloor(\beta+\beta'+1)/p^d\rfloor\in\{0,1\}$, and it is zero for $p^d>n$.

(ii) Let $n=n_\nu$ and $c=p^{\nu+\ell}$. If $j\ge n$, \eqref{eq:V-local} gives
$\mathsf V(j,X_\nu)=\binom jn\bigl(1+c(H_{j-n}-H_n)\xi\bigr)$, and the
denominators of $H_{j-n}-H_n$ are at most $\max(j-n,n)=n<p^{\nu+\ell+1}$. If
$j<n$, then $\mathsf V(j,X_\nu)=\pm c\,j!(n-j-1)!/n!\cdot\xi$, which is integral
by (i).

(iii) For every integer $j\ge0$,
$\Gamma(1+j-x)=\Gamma(1-x)\prod_{i=1}^j(i-x)$, hence
\[
 \mathsf V(j,x)=\mathsf V(0,x)\prod_{i=1}^j\Bigl(1-\frac xi\Bigr)^{-1},\qquad
 \mathsf V(0,x)=\frac1{\Gamma(1+x)\Gamma(1-x)}=\frac{\sin\pi x}{\pi x}.
\]
Separating the factors with $p\mid i$ gives the identity of meromorphic
functions
\[
 \mathsf V(j,x)=\frac{\mathsf V(0,x)}{\mathsf V(0,x/p)}\,
 \mathsf V(\lfloor j/p\rfloor,x/p)\,\Upsilon_-(x,j)^{-1},\qquad
 \frac{\mathsf V(0,x)}{\mathsf V(0,x/p)}=\frac{\sin\pi x}{p\sin(\pi x/p)} .
\]
All four factors are holomorphic near $x=n_\nu$, because $p\mid n_\nu$. At
$x=n_\nu+u$,
\[
 \frac{\sin\pi x}{p\sin(\pi x/p)}
 =(-1)^{n_\nu-n_{\nu-1}}\frac{\sin\pi u}{p\sin(\pi u/p)}=\varsigma_\nu\bigl(1+O(u^2)\bigr).
\]
Evaluation at $X_\nu$ by \eqref{eq:dual-evaluation} gives \eqref{eq:dual-V};
this includes the case in which both sides have constant term zero. Finally
$n_\nu-n_{\nu-1}=(p-1)p^{\nu-1}m$ is odd only if $p=2$, $\nu=1$ and $m$ is odd.

(iv) Each factor $1\pm Y/i$ with $p\nmid i$ lies in $1+p^\nu R_p$. For the
second statement note that $\Upsilon_\pm(Y,j)=\Upsilon_\pm(Y,j+1)$ when
$p\mid j+1$, and apply \eqref{eq:direct-U} to a polynomial
$Z\in p^\nu\Zp[T]$ that reduces to $Y$ modulo $T^2$ under $T\mapsto\xi$.
\end{proof}

\AppStmt
\begin{proposition}\label{prop:dual-moving}
Let $b\ge0$ and $c\ge1$ be integers and
$T(x,k)=\binom xk^2\binom{x+k}k^b\,\mathsf V(2k,x)^c$. For every prime $p$ and
all $r,m\ge1$,
\[
 \sum_{k=0}^NT(X_r,k)-\sum_{k=0}^MT(X_{r-1},k)\in p^{3r-v_p(12)}R_p .
\]
In particular \cref{thm:dual-vertical} holds for $s_7$ and $(\varepsilon)$.
\end{proposition}
\begin{proof}
The pairs $(b,c)=(1,1)$ and $(0,2)$ give $T_7$ and $T_\varepsilon$. For these
rows the coefficient of $\xi$ of the asserted relation is, by
\eqref{eq:dual-level-sum},
$p^{r+\ell}D(N)-p^{r+\ell-1}D(M)\in p^{3r-v_p(12)}\Zp$, and division by $p^\ell$
gives \cref{thm:dual-vertical}. We prove the relation in general.

\emph{Integrality.} For $0\le\nu\le r$ and $0\le k\le n_\nu$, the factors
$\binom{X_\nu}k$ and $\binom{X_\nu+k}k$ are in $R_p$ by \cref{lem:direct-vand},
since $k<p^{\nu+\ell+1}$, and $\mathsf V(2k,X_\nu)\in R_p$ by
\cref{lem:dual-V}\,(ii).

\emph{Paired indices.} Let $k=pk'$ with $1\le k'\le M$ and
$s=\min(r,v_p(k))$. By \eqref{eq:direct-pair}, evaluated at $X_r$, and by
\eqref{eq:dual-V} with $j=2k$,
\[
 T(X_r,k)=T(X_{r-1},k')\cdot\varsigma_r^{\,c}\,
 \Upsilon_-(X_r,k)^2\,\Upsilon_+(X_r,k)^b\,\Upsilon_-(X_r,2k)^{-c};
\]
the sign $(-1)^{k-k'}$ of \eqref{eq:direct-pair} occurs squared. By
\eqref{eq:dual-unit-high} the product of the unit products lies in
$1+p^{r+2s-v_p(12)}R_p$. As in the proof of \cref{thm:direct-poly},
$\binom{X_{r-1}}{k'}=\frac{X_r}{k}\binom{X_{r-1}-1}{k'-1}\in p^{r-s}R_p$, so
$T(X_{r-1},k')\in p^{2(r-s)}R_p$. If $\varsigma_r^{\,c}=1$,
\[
 T(X_r,k)-T(X_{r-1},k')\in p^{2(r-s)+r+2s-v_p(12)}R_p=p^{3r-v_p(12)}R_p .
\]
If $\varsigma_r^{\,c}=-1$, then $p=2$ and $r=1$ by \cref{lem:dual-V}\,(iii),
the multiplier lies in $-1+2R_2=1+2R_2$, and the difference lies in
$2R_2=2^{3r-v_2(12)}R_2$. For $k=0$ we have $T(x,0)=\mathsf V(0,x)^c$ and
$T(X_r,0)=\varsigma_r^{\,c}\,T(X_{r-1},0)$ by \eqref{eq:dual-V}; the difference is
zero or $-2T(X_{r-1},0)\in2R_2$, with the same conclusion.

\emph{Indices prime to $p$.} With the polynomials $P_\pm$ of the proof of
\cref{thm:direct-poly}, for $p\nmid k$,
\[
 T(X_r,k)=\frac{X_r^2}{k^2}\,B_0(k),\qquad
 B_0(k)=P_-(X_r,k-1)^2\,P_+(X_r,k)^b\,\mathsf V(2k,X_r)^c .
\]
Since $X_r^2\in p^{2r}R_p$, it suffices to prove
\begin{equation}\label{eq:dual-moving-goal}
 \sum_{\substack{1\le k\le N\\p\nmid k}}\frac{B_0(k)}{k^2}\in p^{r-v_p(12)}R_p .
\end{equation}
For $1\le t\le r$ put $i_t=\lfloor k/p^t\rfloor$, $j_t=\lfloor2k/p^t\rfloor$ and
\[
 B_t(k)=P_-(X_{r-t},i_t)^2\,P_+(X_{r-t},i_t)^b\,\mathsf V(j_t,X_{r-t})^c .
\]
All factors are in $R_p$, because $i_t\le n_{r-t}$ and $j_t\le2n_{r-t}$. We
claim
\begin{equation}\label{eq:dual-B-step}
 B_t(k)-B_{t+1}(k)\in p^{r-t}R_p\qquad(0\le t<r).
\end{equation}
Indeed, by \eqref{eq:factor-separation} and \cref{lem:dual-V}\,(iv), for
$Y=X_{r-t}\in p^{r-t}R_p$ and every $u\ge0$,
$P_\pm(Y,u)\equiv P_\pm(Y/p,\lfloor u/p\rfloor)\pmod{p^{r-t}}$; here
$\lfloor i_t/p\rfloor=i_{t+1}$, and for $t=0$,
$\lfloor(k-1)/p\rfloor=\lfloor k/p\rfloor=i_1$ because $p\nmid k$. By
\eqref{eq:dual-V}, $\mathsf V(j_t,X_{r-t})
=\varsigma_{r-t}\mathsf V(j_{t+1},X_{r-t-1})\Upsilon_-(X_{r-t},j_t)^{-1}$ with
$\varsigma_{r-t}\equiv1$ and $\Upsilon_-(X_{r-t},j_t)\equiv1$ modulo
$p^{r-t}$. Since all factors are in $R_p$, \eqref{eq:dual-B-step} follows.

Next we bound sums of $k^{-2}$ over half blocks. For $t\ge1$ and an integer
$c'\ge0$ let
\[
 \mathsf h'=\sum_{\substack{c'p^t<k<c'p^t+p^t/2\\p\nmid k}}k^{-2},\qquad
 \mathsf h''=\sum_{\substack{c'p^t+p^t/2\le k<(c'+1)p^t\\p\nmid k}}k^{-2}.
\]
We claim $\mathsf h',\mathsf h''\in p^{t-v_p(12)}\Zp$. For odd $p$ the map
$k\mapsto(2c'+1)p^t-k$ is a bijection between the two index sets and
preserves $k^{-2}$ modulo $p^t$; hence $\mathsf h'\equiv\mathsf h''\pmod{p^t}$,
while $\mathsf h'+\mathsf h''\in p^{t-v_p(6)}\Zp$ by \cref{lem:translated-W}. Thus
$2\mathsf h'\in p^{t-v_p(6)}\Zp$, and $v_p(6)=v_p(12)$. For $p=2$ and $t\ge2$,
each half is the set of odd integers in an interval
$(c''2^{t-1},(c''+1)2^{t-1}]$, and \cref{lem:translated-W} with $s=t-1$ gives
the valuation $t-2$; for $t=1$ the claim is integrality.

Let $1\le t\le r$. The integers $k$ prime to $p$ in $[1,N]$ are distributed
over the blocks $(c'p^t,(c'+1)p^t)$, $0\le c'<N/p^t$. On each half block the
pair $(i_t,j_t)$ is constant, equal to $(c',2c')$ or $(c',2c'+1)$, and it
determines $(i_{t+1},j_{t+1})$. Hence $B_t(k)$ and $B_{t+1}(k)$ are constant on
half blocks of level $t$, and by the claim and \eqref{eq:dual-B-step}
\[
 \sum_{p\nmid k}\frac{B_t(k)-B_{t+1}(k)}{k^2}\in p^{r-t}\,p^{t-v_p(12)}R_p
 \quad(1\le t<r),\qquad
 \sum_{p\nmid k}\frac{B_r(k)}{k^2}\in p^{r-v_p(12)}R_p .
\]
For $t=0$, \eqref{eq:dual-B-step} gives $(B_0(k)-B_1(k))/k^2\in p^rR_p$ term by
term. Summing the telescoping decomposition
$B_0=B_r+\sum_{t=0}^{r-1}(B_t-B_{t+1})$ proves \eqref{eq:dual-moving-goal}.
\end{proof}
\subsection{The two reflected terms for \texorpdfstring{$s_{18}$}{s18}}
For $s_{18}$ the last factor of the summand has an upper entry that becomes
negative, and the third case of \eqref{eq:W-local} applies. Write
$T_{18}(x,k)=\mathfrak J_{18}(x,k)\sum_{j=0}^1 \mathfrak W_1(x,3k+j)$ with
\[
 \mathfrak J_{18}(x,k)=(-1)^k\binom{x}{k}\cb(k)\cb(x-k),\qquad
 \mathfrak W_1(x,i)=\binom{2x-i}{x},
\]
in the notation of \cref{lem:gamma-local}, and keep the levels $n_\nu$,
$X_\nu$ of the preceding subsection.

\AppStmt
\begin{lemma}\label{lem:dual-18-parts}
Let $0\le\nu\le r$.
\begin{enumerate}[label=\textup{(\roman*)}]
\item For $0\le i\le3n_\nu+1$, $2\,\mathfrak W_1(X_\nu,i)\in R_p$.
\item For $0\le k\le n_\nu$ and $s=\min(\nu,v_p(k))$,
\begin{equation}\label{eq:dual-J18}
 \mathfrak J_{18}(X_\nu,k)\in p^{2(\nu-s)+v_p(2)}R_p.
\end{equation}
\item Let $\nu\ge1$, $k=pk'$ with $0\le k'\le n_{\nu-1}$, and
$s=\min(\nu,v_p(k))$. In $\Qp[\xi]/(\xi^2)$,
\begin{equation}\label{eq:dual-J18-pair}
 \mathfrak J_{18}(X_\nu,pk')=\mathfrak J_{18}(X_{\nu-1},k')\,(1+\epsilon),\qquad
 \epsilon\in p^{3s-v_p(12)}R_p .
\end{equation}
\item With $\nu,k',s$ as in \textup{(iii)} and $j\in\{0,1\}$,
\[
 \mathfrak W_1(X_\nu,3pk'+j)=\mathfrak W_1(X_{\nu-1},3k'+j)\,(1+\epsilon'),\qquad
 \epsilon'\in p^{3s-v_p(12)}R_p .
\]
\end{enumerate}
\end{lemma}
\begin{proof}
Put $n=n_\nu$ and $\vartheta=\nu+\ell$, so that $n<p^{\vartheta+1}$ and $X_\nu=n+p^\vartheta\xi$.

(i) Let $c=2n-i$ and use \eqref{eq:W-local} with $\lambda=1$.
If $c\ge n$, the value is $\binom cn$ and the logarithmic derivative is
$2H_c-H_n-H_{c-n}$. All denominators are at most $c\le2n<2p^{\vartheta+1}$, and the
only possible one of valuation greater than $\vartheta$ is $p^{\vartheta+1}$, in $H_c$. If it
occurs, then $c\ge p^{\vartheta+1}$ while $n<p^{\vartheta+1}$ and $c-n<p^{\vartheta+1}$, so
$\lfloor c/p^{\vartheta+1}\rfloor-\lfloor n/p^{\vartheta+1}\rfloor-\lfloor(c-n)/p^{\vartheta+1}\rfloor=1$
and $p\mid\binom cn$. Hence $p^\vartheta\binom cn(2H_c-H_n-H_{c-n})\in\Zp$.
If $0\le c<n$, the value is zero and the coefficient of $\xi$ is
$\pm p^\vartheta\,c!(n-c-1)!/n!$, which is integral by \cref{lem:dual-V}\,(i).
If $c=-w-1<0$, then $0\le w=i-2n-1\le n$, the value of $2\mathfrak W_1$ is
$(-1)^n\binom{n+w}n$, and the logarithmic derivative is
$2H_w-H_n-H_{n+w}$. The denominators are at most $n+w\le2n$, and the argument
of the first case applies to $\binom{n+w}n$.

(ii) The value of $\mathfrak J_{18}(x,k)$ at $x=n$ is $(-1)^k\varpi(n,k)$ and its
logarithmic derivative is $h(n,k)$, in the notation of
\cref{thm:direct-central} with $(a,b,c)=(1,1,1)$, for which $\mu=2$. The two
estimates \eqref{eq:central-weight} and \eqref{eq:central-harm}, proved there
for every $k$ when $c>0$ and valid at the level $\nu$ with $(r,r+\ell)$
replaced by $(\nu,\nu+\ell)$, are exactly \eqref{eq:dual-J18}.

(iii) The values at $n$ and $n/p$ are nonzero, so the quotient is defined. By
the proof of \cref{thm:direct-central},
$\varpi(n,k)=\varpi(n/p,k')(1+\omega_k)$ with
$\omega_k\in p^{3s-v_p(12)}\Zp$, and
$p^\vartheta h(n,k)-p^{\vartheta-1}h(n/p,k')\in p^{\vartheta+2s-v_p(12)}\Zp$ with $\vartheta\ge s$. The quotient of
the signs is $(-1)^{(p-1)k'}$, which is $-1$ only if $p=2$ and $k'$ is odd;
then $s=1$ and $-1\in1+2^{3s-v_2(12)}\Z_2$. Since the quotient of two elements
$\varphi_0(1+c_0\xi)$ and $\varphi_1(1+c_1\xi)$ is
$(\varphi_0/\varphi_1)(1+(c_0-c_1)\xi)$, this proves \eqref{eq:dual-J18-pair}.

(iv) For every integer $i\ge0$,
$\Gamma(1+2x)=\Gamma(1+2x-i)\prod_{i'=0}^{i-1}(2x-i')$ and
$\Gamma(1+x)=\Gamma(1+x-i)\prod_{i'=0}^{i-1}(x-i')$, hence
\[
 \mathfrak W_1(x,i)=\cb(x)\prod_{i'=0}^{i-1}\frac{x-i'}{2x-i'} .
\]
Let $i=3pk'+j$. The indices $i'=pi''$ divisible by $p$ are those with
$0\le i''\le3k'+j-1$, and their factors are $(x/p-i'')/(2x/p-i'')$. The other
indices are the integers prime to $p$ in $[1,3pk']$. Therefore
\[
 \mathfrak W_1(x,3pk'+j)=\frac{\cb(x)}{\cb(x/p)}\;\mathfrak W_1(x/p,3k'+j)\;
 \frac{\Upsilon_-(x,3pk')}{\Upsilon_-(2x,3pk')}
\]
as meromorphic functions; the first and third factors are holomorphic and
nonzero at $x=n$, because $p\mid n$. By \eqref{eq:dual-unit-high} the third
factor, evaluated at $X_\nu$, lies in $1+p^{\nu+2s-v_p(12)}R_p$. For the first
factor, \eqref{eq:direct-Jweak} gives
$\cb(n)/\cb(n/p)\in1+p^{3\nu-v_p(12)}\Zp$, and by \eqref{eq:cb-germ} the
difference of the scaled logarithmic derivatives is
\[
 2p^\vartheta(H_{2n}-H_n)-2p^{\vartheta-1}(H_{2n/p}-H_{n/p})=2p^\vartheta\mathsf h_1((n,2n])
 \in p^{\vartheta+2\nu-v_p(12)}\Zp
\]
by \cref{lem:translated-W}. Hence
$\cb(X_\nu)/\cb(X_{\nu-1})\in1+p^{3\nu-v_p(12)}R_p\subseteq1+p^{3s-v_p(12)}R_p$.
Evaluation of the displayed identity at $X_\nu$ gives (iv); as in
\cref{lem:dual-V}\,(iii), this is legitimate also when the value of
$\mathfrak W_1$ is zero.
\end{proof}

\AppStmt
\begin{proposition}\label{prop:dual-s18}
For every prime $p$ and all $r,m\ge1$,
\[
 2\sum_{k=0}^NT_{18}(X_r,k)-2\sum_{k=0}^MT_{18}(X_{r-1},k)\in p^{2r}R_p .
\]
Consequently \cref{thm:dual-vertical} holds for $s_{18}$, and the loss at
$p=3$ is necessary.
\end{proposition}
\begin{proof}
Each summand of the first sum is a sum over $j\in\{0,1\}$ of products
$\mathfrak J_{18}(X_r,k)\cdot2\mathfrak W_1(X_r,3k+j)$, with $3k+j\le3N+1$.
If $p\nmid k$, the first factor lies in $p^{2r+v_p(2)}R_p$ by
\eqref{eq:dual-J18} and the second in $R_p$ by
\cref{lem:dual-18-parts}\,(i). If $k=pk'$ and $s=\min(r,v_p(k))\ge1$, the
lower product
\[
 \mathsf l=\mathfrak J_{18}(X_{r-1},k')\cdot2\mathfrak W_1(X_{r-1},3k'+j)
\]
lies in $p^{2(r-s)+v_p(2)}R_p$ by \eqref{eq:dual-J18} at the level $r-1$,
where $\min(r-1,v_p(k'))=s-1$. By parts~(iii) and~(iv) of
\cref{lem:dual-18-parts} the upper product is
$\mathsf l\,(1+\epsilon)(1+\epsilon')$, so the difference lies in
\[
 p^{2(r-s)+v_p(2)+3s-v_p(12)}R_p=p^{2r+s-v_p(6)}R_p\subseteq p^{2r}R_p .
\]
This proves the displayed relation. By \eqref{eq:dual-level-sum} with
$w_{18}=\tfrac23$, one third of its coefficient of $\xi$ is
$p^{r+\ell}D(N)-p^{r+\ell-1}D(M)$, which therefore lies in
$p^{2r-v_p(3)}\Zp$; division by $p^\ell$ gives \cref{thm:dual-vertical}. For the
last assertion, the recurrence gives $D_{18}(1)=8$ and $D_{18}(3)=3416/3$, so
$v_3(3D_{18}(3)-D_{18}(1))=v_3(3408)=1$.
\end{proof}

\subsection{Reflection and the exceptional prime for \texorpdfstring{$(\eta)$}{eta}}
For $(\eta)$ the reflected terms are first combined exactly into a formula for
the logarithmic column that involves only ordinary binomial coefficients; the
price is a denominator $5$, which is then shown to cancel. For integers
$n\ge1$ and $0\le5k\le n$ put $g=n-5k$ and
\begin{align*}
 B_\eta(n,k)&=\binom{3n+g}{3n}+\binom{3n+g-1}{3n},&
 P_\eta(n,k)&=(-1)^k\binom nk^3 B_\eta(n,k),\\
 f_1(n,k)&=3(H_n-H_{n-k}),& f_2(n,k)&=3(H_{n-k}-H_k),
\end{align*}
where $\binom{3n-1}{3n}=0$. Thus $A_\eta(n)=\sum_{0\le5k\le n}P_\eta(n,k)$.

\AppStmt
\begin{lemma}[A reflected formula]\label{lem:dual-eta-paired}
For every $n\ge1$,
\begin{align}
 D_\eta(n)=\sum_{0\le5k\le n}
 \bigg[&P_\eta(n,k)\bigl(f_1(n,k)+\tfrac15f_2(n,k)\bigr)\notag\\
 &+3(-1)^k\binom nk^3
 \sum_{\substack{j=0,1\\j\le g}}
 \binom{3n+g-j}{3n} (H_{3n+g-j}-H_{3n})\bigg].
 \label{eq:dual-eta-paired}
\end{align}
\end{lemma}
\begin{proof}
By \cref{lem:dual-normalization}, $D_\eta(n)$ is the coefficient of $t$ in
$\tfrac45\sum_{k=0}^n\sum_{j=0}^1(-1)^k\binom{n+t}k^3\mathfrak W_3(n+t,5k+j)$.
For the term $(k,j)$ put $c=4n-5k-j$, and pair it with the term
$(n-k,1-j)$, for which $c$ is replaced by $3n-1-c$. This is an involution
without fixed points on the set of pairs $(k,j)$ with $0\le k\le n$,
$j\in\{0,1\}$.

If $0\le c<3n$, then also $0\le3n-1-c<3n$, and both terms are in the second
case of \eqref{eq:W-local}: their values vanish and their coefficients of $t$
are
\[
 (-1)^k\binom nk^3(-1)^{3n-c-1}\frac{c!\,(3n-c-1)!}{(3n)!},\qquad
 (-1)^{n-k}\binom nk^3(-1)^{c}\frac{(3n-1-c)!\,c!}{(3n)!}.
\]
The exponents $k+3n-c-1$ and $n-k+c$ differ by the odd number $2k+2n-2c-1$,
so the two coefficients cancel.

Otherwise exactly one member of the pair has $c\ge3n$; let it be $(k,j)$,
and write $c=3n+b$ with $b=g-j\ge0$. This happens precisely for
$0\le5k\le n$ and $j\le g$. Its partner has upper entry $3n-1-c=-b-1$ and is
in the third case with $w=b$. By \eqref{eq:W-local} with $\lambda=3$ and by
\eqref{eq:dual-binomial-up}, the two terms are
\begin{align*}
 &(-1)^k\binom nk^3\binom{3n+b}{3n}
 \bigl(1+(f_1(n,k)+4H_{3n+b}-3H_{3n}-H_b)t\bigr),\\
 &(-1)^{n-k}\binom nk^3\,\frac{(-1)^{3n}}4\binom{3n+b}{3n}
 \bigl(1+(3(H_n-H_k)+4H_b-3H_{3n}-H_{3n+b})t\bigr),
\end{align*}
modulo $t^2$, and $(-1)^{n-k}(-1)^{3n}=(-1)^k$. After multiplication by
$\tfrac45$ the two terms have the weights $\tfrac45$ and $\tfrac15$, with sum
$1$. The weighted logarithmic derivatives are
\begin{align*}
 \tfrac45(4H_{3n+b}-3H_{3n}-H_b)+\tfrac15(4H_b-3H_{3n}-H_{3n+b})&=3(H_{3n+b}-H_{3n}),\\
 \tfrac45\cdot3(H_n-H_{n-k})+\tfrac15\cdot3(H_n-H_k)&=f_1(n,k)+\tfrac15f_2(n,k).
\end{align*}
Summation over $j\le g$ and $k$ gives \eqref{eq:dual-eta-paired}; the
constant terms reproduce $A_\eta(n)=\sum_kP_\eta(n,k)$.
\end{proof}

\AppStmt
\begin{lemma}\label{lem:dual-eta-aux}
Let $n\ge1$ and $h=\lfloor\log_p n\rfloor$.
\begin{enumerate}[label=\textup{(\roman*)}]
\item For $0\le b\le n$,
\begin{equation}\label{eq:dual-eta-harmonic}
 p^h\binom{3n+b}{3n}(H_{3n+b}-H_{3n})\in\Zp .
\end{equation}
\item For $p=5$,
\begin{equation}\label{eq:dual-eta-aux}
 \sum_{0\le5k\le n} P_\eta(n,k)\,5^h(H_{n-k}-H_k)\equiv0\pmod5.
\end{equation}
\end{enumerate}
\end{lemma}
\begin{proof}
(i) Let $3n<i\le3n+b$ with $v_p(i)=d>h$. For every $t$ with $h<t\le d$ the
interval $(3n,3n+b]$ contains a multiple of $p^t$, while
$b\le n<p^{h+1}\le p^t$. Hence
$\lfloor(3n+b)/p^t\rfloor-\lfloor3n/p^t\rfloor-\lfloor b/p^t\rfloor=1$, and by
Legendre's formula $v_p\binom{3n+b}{3n}\ge d-h$. Thus every term
$p^h\binom{3n+b}{3n}/i$ is integral.

(ii) By \cref{cor:D-denominators}, $5^hD_\eta(n)\in\Z_5$. Multiply
\eqref{eq:dual-eta-paired} by $5^h$. The terms with $f_1$ are integral,
because the denominators of $H_n-H_{n-k}$ are at most $n<5^{h+1}$, and the
last terms are integral by (i) with $b=g-j\le n$. Hence
$\tfrac35\sum_kP_\eta(n,k)5^h(H_{n-k}-H_k)\in\Z_5$. The sum itself is a
$5$-adic integer, because all its denominators are at most $n$; hence it is
divisible by $5$.
\end{proof}

\AppStmt
\begin{proposition}\label{prop:dual-eta}
For every prime $p$ and all $r,m\ge1$,
$p^rD_\eta(N)-p^{r-1}D_\eta(M)\in p^{3r-\ell-v_p(12)}\Zp$.
\end{proposition}
\begin{proof}
\emph{Reduction to $p\nmid m$.} Let $m=p^vm_0$ with $p\nmid m_0$. The
statement for $(r+v,m_0)$ has exponent
$3(r+v)-(\ell-v)-v_p(12)$, since $\lfloor\log_pm_0\rfloor=\ell-v$; division by
$p^v$ gives the statement for $(r,m)$ with $3v$ to spare. Assume $p\nmid m$.
We prove
\begin{equation}\label{eq:dual-eta-goal}
 p^{r+\ell}D_\eta(N)-p^{r+\ell-1}D_\eta(M)\in p^{3r-v_p(12)}\Zp
\end{equation}
by inserting \eqref{eq:dual-eta-paired} at $n=N$ and $n=M$.

\emph{Paired indices.} Let $k=pk'$ with $0\le5k'\le M$, and
$s=\min(r,v_p(k))$, so that $s=r$ for $k=0$. Put $g=N-5k$ and $g'=g/p=M-5k'$.
By $\binom{y-1}z=\frac{y-z}y\binom yz$,
\[
 \binom{3N+g-1}{3N}=\frac g{3N+g}\binom{3N+g}{3N},\qquad
 B_\eta(N,k)=\frac{5(N-2k)}{4N-5k}\binom{4N-5k}{3N},
\]
and the two rational factors are unchanged when $(N,k)$ is replaced by
$(M,k')$. By \eqref{eq:direct-pair} with $Z=N$,
\[
 (-1)^k\binom Nk^3=(-1)^{k+3(k-k')}\binom M{k'}^3\Upsilon_-(N,k)^3
 =(-1)^{k'}\binom M{k'}^3\Upsilon_-(N,k)^3,
\]
and by the first identity of \eqref{eq:direct-pair} with $Z=3N$ and $g$ in
place of $k$,
$\binom{3N+g}{3N}=\binom{3M+g'}{3M}\Upsilon_+(3N,g)$. Since $p^s$ divides $k$
and $g$, \eqref{eq:direct-U} shows that each of the weights
\[
 \mathsf c_+=(-1)^k\binom Nk^3,\qquad
 \mathsf c_+\binom{3N+g-j}{3N}\ (j\le g),\qquad P_\eta(N,k)
\]
is the corresponding weight $\mathsf c_-=(-1)^{k'}\binom M{k'}^3$,
$\mathsf c_-\binom{3M+g'-j}{3M}$, $P_\eta(M,k')$ multiplied by an element of
$1+p^{r+2s-v_p(12)}\Zp$. Moreover $v_p(\mathsf c_\pm)\ge3(r-s)$ by
\cref{lem:complement-carries}.

Next we compare the scaled harmonic expressions. Removing the indices
divisible by $p$ as in the proof of \cref{thm:direct-central},
\begin{align*}
 p^{r+\ell}f_1(N,k)-p^{r+\ell-1}f_1(M,k')&=3p^{r+\ell}\mathsf h_1((N-k,N]),\\
 p^{r+\ell}f_2(N,k)-p^{r+\ell-1}f_2(M,k')&=\pm3p^{r+\ell}\mathsf h_1(I),\\
 p^{r+\ell}(H_{3N+g-j}-H_{3N})-p^{r+\ell-1}(H_{3M+g'-j}-H_{3M})&=p^{r+\ell}\mathsf h_1((3N,3N+g]),
\end{align*}
where $I$ is the interval between $k$ and $N-k$. In the last line, for $j=1$
the term $-1/(3N+g)$ on the upper level and the term $-1/(3M+g')$ on the lower
level cancel exactly after scaling. All endpoints are divisible by $p^s$, so
by \cref{lem:translated-W} the three differences lie in
$p^{r+\ell+2s-v_p(12)}\Zp$.

Each term of \eqref{eq:dual-eta-paired} is a product $\mathsf w\cdot\mathsf y$
of a weight and a harmonic expression, and
\[
 \mathsf w_+\mathsf y_+-\mathsf w_-\mathsf y_-=(\mathsf w_+-\mathsf w_-)\mathsf y_-
 +\mathsf w_+(\mathsf y_+-\mathsf y_-),
\]
where the subscript $+$ refers to $(N,k)$ with the scaling $p^{r+\ell}$ and
$-$ to $(M,k')$ with the scaling $p^{r+\ell-1}$. For the terms with $f_1$ and
$f_2$, $\mathsf y_-\in\Zp$ because the denominators are at most
$M<p^{r+\ell}$, and $\mathsf w_\pm=P_\eta\in p^{3(r-s)}\Zp$. For the last terms
we group the binomial coefficient with the harmonic expression:
$\binom{3M+g'-j}{3M}\mathsf y_-\in\Zp$ by \eqref{eq:dual-eta-harmonic} with
$n=M$, and the remaining weight is $3\mathsf c_-$. In all cases both parts of
the difference have valuation at least
\[
 3(r-s)+r+2s-v_p(12)=3r+(r-s)-v_p(12),
\]
before the division by $5$ in the term with $f_2$. For $p\ne5$ this proves
that the paired indices contribute an element of $p^{3r-v_p(12)}\Zp$ to
\eqref{eq:dual-eta-goal}. Let $p=5$. If $s<r$ there is one spare power of $5$.
If $s=r$, write $k=5^rv$; then the rational factor of $B_\eta$ is
$5(m-2v)/(4m-5v)\in5\Z_5$, because $5\nmid m$. Thus $P_\eta(N,k)$ and
$P_\eta(M,k')$ are divisible by $5$, which supplies the missing power in the
only term containing $\tfrac15$.

\emph{Indices prime to $p$.} Let $p\nmid k$, $1\le5k\le N$. Then
$v_p\binom Nk\ge r$ and $\mathsf c_+\in p^{3r}\Zp$. The terms with $f_1$ and,
by \eqref{eq:dual-eta-harmonic} with $n=N$, the last terms of
\eqref{eq:dual-eta-paired} scaled by $p^{r+\ell}$ lie in $p^{3r}\Zp$, and so
do the terms with $f_2$ if $p\ne5$. It remains to prove, for $p=5$,
\begin{equation}\label{eq:dual-eta-five}
 \sum_{\substack{1\le k\le M\\5\nmid k}}
 5^{-3r}P_\eta(N,k)\cdot5^{r+\ell}(H_{N-k}-H_k)\equiv0\pmod5 ,
\end{equation}
where $M=N/5$; both factors of each term are $5$-adic integers. Put
$h=r+\ell-1=\lfloor\log_5M\rfloor$ and write $k=5d+a$ with $1\le a\le4$.

(a) By $\binom Nk=\frac Nk\binom{N-1}{k-1}$ and Lucas' theorem for
$N-1=5(M-1)+4$, $k-1=5d+(a-1)$,
\[
 5^{-r}\binom Nk\equiv\frac ma\binom{M-1}d\binom4{a-1}
 \equiv(-1)^{a-1}\frac ma\binom{M-1}d\pmod5 .
\]
Since $a^{-3}\equiv a$ and $(-1)^k=(-1)^{d+a}$,
\[
 5^{-3r}(-1)^k\binom Nk^3
 \equiv -m^3(-1)^d\binom{M-1}d^3 a\pmod5 .
\]

(b) By Lucas' theorem for the pairs $(5(4M-k),5\cdot3M)$ and
$(5(4M-k-1)+4,5\cdot3M)$,
\[
 B_\eta(N,k)\equiv\binom{4M-5d-a}{3M}+\binom{4M-5d-a-1}{3M}\pmod5 .
\]

(c) In $5^{r+\ell}H_i$ the terms with denominators prime to $5$ are divisible
by $5^{r+\ell}$, so $5^{r+\ell}H_i\equiv5^{r+\ell-1}H_{\lfloor i/5\rfloor}$, and
\[
 5^{r+\ell}(H_{N-k}-H_k)\equiv 5^h(H_{M-d-1}-H_d)\pmod5 .
\]

If $M=1$, then $k=1$, $d=0$ and the last difference is zero. Let $M\ge2$. The
right-hand sides of (a) and (c) depend on $a$ only through the factor $a$.
Fix $d$ with $0\le5d<M$ and put $c=4M-5d\ge3M+1$. If $5d+a>M$, both binomial
coefficients in (b) vanish; so we may sum over all $1\le a\le4$:
\begin{align*}
 \sum_{a=1}^4a\left(\binom{c-a}{3M}+\binom{c-a-1}{3M}\right)
 &=[z^{3M}]\,(1+z)^{c-5}(2+z)\sum_{a=1}^4 a(1+z)^{4-a}\\
 &\equiv[z^{3M-3}]\,(1+z)^{c-5}(2+z)\pmod5 ,
\end{align*}
because $\sum_{a=1}^4a(1+z)^{4-a}=z^3+5z^2+10z+10$. Write $c-5=5q+i$ and
$3M-3=5q'+i'$ with $0\le i,i'\le4$, and use
$(1+z)^{c-5}\equiv(1+z^5)^q(1+z)^i$. For $M\equiv0,2,3,4\pmod5$ the pairs
$(i,i')$ are $(0,2),(3,3),(2,1),(1,4)$. In these cases $(1+z)^i(2+z)$ has
degree less than $5$, the coefficient above is $\binom q{q'}$ times the
coefficient of $z^{i'}$ in $(1+z)^i(2+z)$, and the latter is $0,5,5,0$
respectively. Hence \eqref{eq:dual-eta-five} holds term by term in $d$ unless
$M\equiv1\pmod5$.

Let $M=5b+1$ with $b\ge1$. By Lucas' theorem $\binom{M-1}d=\binom{5b}d$
vanishes modulo $5$ unless $d=5v$, in which case
$(-1)^d\binom{M-1}d^3\equiv(-1)^v\binom bv^3$; the condition $5d<M$ becomes
$0\le5v\le b$. Now $(i,i')=(4,0)$, $q=4b-5v-1$, $q'=3b$, and the
coefficients of $z^0$ and $z^5$ in $(1+z)^4(2+z)$ are $2$ and $1$. Hence the
sum over $a$ is congruent to
\[
 2\binom{4b-5v-1}{3b}+\binom{4b-5v-1}{3b-1}
 =\binom{4b-5v-1}{3b}+\binom{4b-5v}{3b}=B_\eta(b,v).
\]
Finally $M-d-1=5(b-v)$ and $d=5v$, so by the argument of (c)
\[
 5^h(H_{M-d-1}-H_d)\equiv 5^{h-1}(H_{b-v}-H_v)\pmod5,
 \qquad h-1=\lfloor\log_5 b\rfloor .
\]
Thus the left-hand side of \eqref{eq:dual-eta-five} is congruent to
\[
 -m^3\sum_{0\le5v\le b}P_\eta(b,v)\,5^{\lfloor\log_5b\rfloor}(H_{b-v}-H_v),
\]
which vanishes modulo $5$ by \eqref{eq:dual-eta-aux} with $n=b$. This proves
\eqref{eq:dual-eta-goal}, and division by $p^\ell$ completes the proof.
\end{proof}

\Cref{cor:dual-alpha,prop:dual-moving,prop:dual-s18,prop:dual-eta} together
prove \cref{thm:dual-vertical}.
\section{Coefficientwise comparisons for normalized factorial sums}
\label{sec:dual-extra}
The third column of \cref{thm:C-third} requires the second jets $J_2$ of the
nine type~II rows at the two scales $N$ and $M$. They are obtained from
congruences between complete polynomials or power series in the perturbation,
from which the second Taylor coefficient is extracted. In each case two points
have to be settled: the congruence, which follows the pattern of
\cref{thm:direct-poly,prop:dual-moving}, and the identification of the Taylor
coefficients of the finite sum with the jets of the recurrence, which now
requires the boundary terms of the certificate to vanish to third order. The
rows $(\alpha)$, $(\eta)$, $(\gamma)$, $(\varepsilon)$, $s_7$, $s_{10}$ and
$s_{18}$ are treated here; $(\delta)$ and $(\zeta)$ follow in
\cref{sec:delta-second}.

Throughout this section $p$ is any prime, $m,r\ge1$, and $N,M,\ell$ are as in
\eqref{eq:NM-direct}. For an integer $d\ge0$ write
\[
 P_d(t)=\prod_{i=1}^d\Bigl(1+\frac ti\Bigr)=P_+(t,d),\qquad P_d(-t)=P_-(t,d),
\]
in the notation of the proof of \cref{thm:direct-poly}.

\subsection{Normalized gamma quotients and translated telescoping}
All summands of this section are obtained from products of gamma functions by
dividing by a factor that does not depend on the summation index. The result
is a rational function of the perturbation, described by the next lemma.

\InsStmt
\begin{lemma}[Shifted factorials]\label{lem:shifted-factorial}
For an integer $d$ put $\mathsf r_d(t)=\Gamma(1+d+t)/\Gamma(1+t)$. Then
\begin{equation}\label{eq:shifted-factorial}
 \mathsf r_d(t)=d!\,P_d(t)\quad(d\ge0),\qquad
 \mathsf r_{-m-1}(t)=\frac{(-1)^m}{m!\;t\;P_m(-t)}\quad(m\ge0).
\end{equation}
For integers $n_1,n_2$ and numbers $\alpha,\beta$,
\begin{equation}\label{eq:normalized-binomial}
 \binom{n_1+\alpha z}{n_2+\beta z}\bigg/\binom{\alpha z}{\beta z}
 =\frac{\mathsf r_{n_1}(\alpha z)}{\mathsf r_{n_2}(\beta z)\,\mathsf r_{n_1-n_2}((\alpha-\beta)z)} .
\end{equation}
For every $d\ge0$, with $\Upsilon_+(t,0)=1$,
\begin{equation}\label{eq:P-separation}
 P_d(t)=P_{\lfloor d/p\rfloor}(t/p)\,\Upsilon_+(t,d),
\end{equation}
and $\Upsilon_+(t,d)=\Upsilon_+(t,d+1)$ if $p\mid d+1$.
\end{lemma}
\begin{proof}
For $d\ge0$, $\Gamma(1+d+t)=\Gamma(1+t)\prod_{i=1}^d(i+t)$. For $d=-m-1$,
$\Gamma(1+t)=\Gamma(-m+t)\,t\prod_{i=1}^m(t-i)$ and
$\prod_{i=1}^m(t-i)=(-1)^mm!\,P_m(-t)$. Formula
\eqref{eq:normalized-binomial} is the definition of the binomial coefficient
by gamma functions, each of the three gamma factors being divided by its
value at $n_1=n_2=0$. For \eqref{eq:P-separation} separate the factors with
$p\mid i$.
\end{proof}

\InsStmt
\begin{lemma}[Carry compensation]\label{lem:carry-compensation}
Let $h\ge0$ and let $0\le b\le w$ be integers with $b<p^{h+1}$ and
$w-b<p^{h+1}$. For every integer $c$,
$\binom wb\,P_w(c\,p^hT)\in\Zp[T]$. If moreover $w<p^{h+1}$, then
$P_w(c\,p^hT)\in\Zp[T]$ and $P_w(c\,p^hT)^{-1}\in\Zp[[T]]$.
\end{lemma}
\begin{proof}
A factor $1+cp^hT/i$ is integral unless $v_p(i)>h$. Since $w<2p^{h+1}$, the
only possible index with $v_p(i)>h$ is $i=p^{h+1}$, which occurs if and only
if $w\ge p^{h+1}$; its factor lies in $p^{-1}\Zp[T]$. In that case
$\lfloor w/p^{h+1}\rfloor-\lfloor b/p^{h+1}\rfloor-\lfloor(w-b)/p^{h+1}\rfloor=1$,
so $p\mid\binom wb$ by Legendre's formula.
\end{proof}

The identification of Taylor coefficients uses the certificates of
\cref{lem:direct-gosper,lem:dual-normalization} at summation indices
translated by a multiple of the perturbation.

\InsStmt
\begin{lemma}[Translated telescoping]\label{lem:translated-telescoping}
Let $T(x,\kappa)$ be a meromorphic function on $\mathbb C^2$ and let
$R_{1,0},R_{-1,0},R_{0,1},Q$ be rational functions of $(x,\kappa)$ such that
\[
 T(x\pm1,\kappa)=R_{\pm1,0}\,T(x,\kappa),\qquad T(x,\kappa+1)=R_{0,1}\,T(x,\kappa),
\]
and such that the certificate identity
$R_{0,1}Q(x,\kappa+1)-Q(x,\kappa)=(x+1)^3R_{1,0}-\sP(x)+\sR(x)R_{-1,0}$ holds.
Put
\[
 \mathcal L T(x,\kappa)=(x+1)^3T(x+1,\kappa)-\sP(x)T(x,\kappa)+\sR(x)T(x-1,\kappa).
\]
Then for every integer $K\ge0$, as meromorphic functions of $(x,y)$,
\begin{equation}\label{eq:translated-telescoping}
 \sum_{k=0}^{K}\mathcal LT(x,y+k)=T(x,y+K+1)\,Q(x,y+K+1)-T(x,y)\,Q(x,y).
\end{equation}
Consequently, if $n\ge0$ is an integer and $a$ a number such that each of the
functions $T(x+i,y+k)$ with $i\in\{-1,0,1\}$, $0\le k\le K$, and each of the two
products on the right of \eqref{eq:translated-telescoping}, restricts to a
meromorphic function of $z$ on the line $(x,y)=(n+z,az)$, then
\eqref{eq:translated-telescoping} holds between these restrictions.
\end{lemma}
\begin{proof}
Multiplying the certificate identity by $T(x,\kappa)$ gives
$\mathcal LT(x,\kappa)=T(x,\kappa+1)Q(x,\kappa+1)-T(x,\kappa)Q(x,\kappa)$ on
$\mathbb C^2$. Substituting $\kappa=y+k$ and summing over $0\le k\le K$ gives
\eqref{eq:translated-telescoping}; the intermediate products cancel as
meromorphic functions, whatever their poles. The restriction of meromorphic
functions to a line that is not contained in the polar set of any of them is
compatible with sums and products.
\end{proof}

The intermediate products $T(x,y+k)Q(x,y+k)$ may have poles along the line;
this is why the telescoping is performed in the two variables $(x,y)$ before
the restriction. In all applications $T$ is one of the summands of
\cref{sec:direct-six,sec:dual-five}, with every binomial coefficient defined
by gamma functions; the shift ratios are then the rational functions of
\cref{lem:direct-gosper} and \cref{tab:dual-ratios}, with $k$ replaced by
$\kappa$, by the functional equation of the gamma function.

\subsection{Moving lower indices}
The factor $\binom{2k}{x}$ of $s_7$ and $(\varepsilon)$ is first divided by a
factor that does not depend on the summation index. For integers $n\ge1$ and
$j\ge0$ define
\[
 \mathcal V_n(j,z)=\binom{j}{n+z}\bigg/\binom0z=\frac{\mathsf V(j,n+z)}{\mathsf V(0,z)} .
\]
By \eqref{eq:normalized-binomial} with $(n_1,n_2,\alpha,\beta)=(j,n,0,1)$ and
\eqref{eq:shifted-factorial},
\begin{equation}\label{eq:Vstar-forms}
 \mathcal V_n(j,z)=\frac{j!}{\mathsf r_n(z)\,\mathsf r_{j-n}(-z)}=
 \begin{cases}
 \displaystyle\binom jn\frac1{P_n(z)P_{j-n}(-z)},&j\ge n,\\[3mm]
 \displaystyle(-1)^{n-j}\frac{j!\,(n-j-1)!}{n!}\,z\,
 \frac{P_{n-j-1}(z)}{P_n(z)},&j<n.
 \end{cases}
\end{equation}
In particular, for $0\le j\le2n$,
\begin{equation}\label{eq:Vstar-integral}
 \mathcal V_n\bigl(j,p^{\lfloor\log_p n\rfloor}T\bigr)\in\Zp[[T]] :
\end{equation}
all products have length at most $n$, so they and their inverses are integral
by \cref{lem:carry-compensation}, and in the second case the factorial ratio
has valuation at least $-\lfloor\log_pn\rfloor$ by \cref{lem:dual-V}\,(i).

\InsStmt
\begin{lemma}\label{lem:Vstar-exact}
If $p\mid n$, then for every $j\ge0$
\begin{equation}\label{eq:Vstar-exact}
 \mathcal V_n(j,z)=(-1)^{n-n/p}\,
 \mathcal V_{n/p}(\lfloor j/p\rfloor,z/p)\,
 \Upsilon_-(n+z,j)^{-1}.
\end{equation}
\end{lemma}
\begin{proof}
By the proof of \cref{lem:dual-V}\,(iii),
$\mathsf V(j,x)=\frac{\mathsf V(0,x)}{\mathsf V(0,x/p)}\mathsf V(\lfloor j/p\rfloor,x/p)\Upsilon_-(x,j)^{-1}$
as meromorphic functions. Put $x=n+z$ and divide by $\mathsf V(0,z)$:
\[
 \mathcal V_n(j,z)=\frac{\mathsf V(0,n+z)}{\mathsf V(0,z)}\cdot
 \frac{\mathsf V(0,z/p)}{\mathsf V(0,(n+z)/p)}\cdot
 \mathcal V_{n/p}(\lfloor j/p\rfloor,z/p)\,\Upsilon_-(n+z,j)^{-1}.
\]
Since $\mathsf V(0,x)=\sin(\pi x)/(\pi x)$, the first quotient is
$(-1)^nz/(n+z)$ and the second is the inverse of $(-1)^{n/p}z/(n+z)$.
\end{proof}

Use the variables $\mathbf X,\mathbf Y$ of \cref{thm:direct-poly}, with
$a\ge2$, $b\ge0$. For a further integer $c\ge0$ choose
$d_1,\ldots,d_c\in\{1,2\}$ and independent variables $Z_1,\ldots,Z_c$, and
define
\[
 \mathcal S_n(\mathbf X,\mathbf Y,\mathbf Z)
 =\sum_{k=0}^n\
 \prod_{i=1}^a\binom{X_i}k
 \prod_{i=1}^b\binom{Y_i+k}k
 \prod_{i=1}^c\mathcal V_n(d_i k,Z_i).
\]
For the comparison set $Z_i=p^{r+\ell} T'_i$; recall that
$r+\ell=\lfloor\log_p N\rfloor$ and $r+\ell-1=\lfloor\log_pM\rfloor$.

\OrigStmt{1}
\begin{theorem}\label{thm:dual-multivar}
For every prime $p$ and all $r,m\ge1$,
\[
 \mathcal S_N(\mathbf X,\mathbf Y,\mathbf Z)
 -\mathcal S_M(\mathbf X/p,\mathbf Y/p,\mathbf Z/p)
 \in p^{3r-v_p(12)}\Zp[[\mathbf T,\mathbf V,\mathbf T']].
\]
\end{theorem}
\begin{proof}
Put $\mathscr R=\Zp[[\mathbf T,\mathbf V,\mathbf T']]$. All summands lie in
$\mathscr R$, by the integrality step of the proof of \cref{thm:direct-poly}
and by \eqref{eq:Vstar-integral}, since $d_ik\le2N$ at the upper level and
$d_ik'\le2M$ at the lower level. Denote the summands by $\mathsf u(k)$ and
$\mathsf l(k')$ as in that proof.

\emph{Paired indices.} Let $k=pk'$ with $1\le k'\le M$ and
$s=\min(r,v_p(k))$. By \eqref{eq:direct-pair} and \eqref{eq:Vstar-exact} with
$n=N$,
\begin{gather*}
 \mathsf u(k)=\epsilon\;\mathsf l(k')\;\Pi,\qquad
 \epsilon=(-1)^{a(k-k')+c(N-M)},\\
 \Pi=\prod_{i=1}^a\Upsilon_-(X_i,k)\prod_{i=1}^b\Upsilon_+(Y_i,k)
 \prod_{i=1}^c\Upsilon_-(N+Z_i,d_ik)^{-1} .
\end{gather*}
Each of $X_i$, $Y_i$, $N+Z_i$ lies in $p^r\mathscr R$, and $p^s$ divides $k$
and $d_ik$; by \eqref{eq:direct-U}, $\Pi\in1+p^{r+2s-v_p(12)}\mathscr R$. As in
the proof of \cref{thm:direct-poly}, $\mathsf l(k')\in p^{a(r-s)}\mathscr R$.
If $\epsilon=1$, then
$\mathsf u(k)-\mathsf l(k')\in p^{a(r-s)+r+2s-v_p(12)}\mathscr R
\subseteq p^{3r-v_p(12)}\mathscr R$. If $\epsilon=-1$, then $p=2$ and exactly one
of the following holds: $a$ is odd and $k'$ is odd, so that $a\ge3$ and $s=1$;
or $c(N-M)=cM$ is odd, so that $r=1=s$. In both cases
\[
 \mathsf u(k)-\mathsf l(k')=-\mathsf l(k')(\Pi-1)-2\,\mathsf l(k'),\qquad
 2\,\mathsf l(k')\in2^{1+a(r-s)}\mathscr R\subseteq2^{3r-2}\mathscr R,
\]
because $1+3(r-1)=3r-2$ in the first case and $1=3r-2$ in the second. For
$k=0$, $\mathsf u(0)=(-1)^{c(N-M)}\mathsf l(0)$ by \eqref{eq:Vstar-exact}, and the
difference is zero or $-2\,\mathsf l(0)$ with $r=1$.

\emph{Indices prime to $p$.} For $a\ge3$ the factor $\prod_iX_i/k^a$ gives the
valuation $ar\ge3r$. Let $a=2$. As in the proof of \cref{thm:direct-poly},
$\sum_{p\nmid k}\mathsf u(k)=X_1X_2\sum_{p\nmid k}B_0(k)/k^2$ with
\[
 B_0(k)=\prod_{i=1}^2P_-(X_i,k-1)\prod_{i=1}^bP_+(Y_i,k)
 \prod_{i=1}^c\mathcal V_N(d_ik,Z_i),
\]
and it suffices to show $\sum_{p\nmid k}B_0(k)/k^2\in p^{r-v_p(12)}\mathscr R$.
For $1\le t\le r$ put
\[
 B_t(k)=\prod_{i=1}^2 P_-(X_i/p^t,\lfloor k/p^t\rfloor)
 \prod_{i=1}^b P_+(Y_i/p^t,\lfloor k/p^t\rfloor)
 \prod_{i=1}^c \mathcal V_{N/p^t}
 (\lfloor d_i k/p^t\rfloor,Z_i/p^t)\in\mathscr R .
\]
For $0\le t<r$ we have $B_t(k)-B_{t+1}(k)\in p^{r-t}\mathscr R$. Indeed the
factors $P_\pm$ are compared by \eqref{eq:factor-separation}, with
$\lfloor(k-1)/p\rfloor=\lfloor k/p\rfloor$ for $t=0$; and
\eqref{eq:Vstar-exact} with $n=N/p^t$, which is divisible by $p$, expresses
$\mathcal V_{N/p^t}(j,Z_i/p^t)$ as
$\mathcal V_{N/p^{t+1}}(\lfloor j/p\rfloor,Z_i/p^{t+1})$ times a sign and the
inverse of a unit product in $1+p^{r-t}\mathscr R$. The sign is $-1$ only if
$p=2$ and $N/p^{t+1}$ is odd, that is, $t=r-1$, where $-1\equiv1\pmod{2^{r-t}}$.
For $t\ge1$ the functions $B_t$ and $B_{t+1}$ of $k$ depend only on
$\lfloor k/p^t\rfloor$ and $\lfloor2k/p^t\rfloor$; they are constant on the half
blocks of level $t$ considered in the proof of \cref{prop:dual-moving}, on
which the sum of $k^{-2}$ over the integers prime to $p$ lies in
$p^{t-v_p(12)}\Zp$. Hence
\[
 \sum_{p\nmid k}\frac{B_t(k)-B_{t+1}(k)}{k^2}\in p^{r-v_p(12)}\mathscr R\quad(1\le t<r),
 \qquad \sum_{p\nmid k}\frac{B_r(k)}{k^2}\in p^{r-v_p(12)}\mathscr R,
\]
while $(B_0(k)-B_1(k))/k^2\in p^r\mathscr R$ term by term. Summing the
telescoping decomposition of $B_0$ gives the claim, and $X_1X_2$ supplies
$2r$ further powers of $p$.
\end{proof}

On the diagonal, with all centres equal to $m$, all variables equal to $T$
and $d_i=2$, the summand of $\mathcal S_n$ at $z=p^{r+\ell}T$ is
$\binom{n+z}k^2\binom{n+z+k}k^b\mathsf V(2k,n+z)^c/\mathsf V(0,z)^c$. Since
$\mathsf V(0,z)=1+O(z^2)$, its sum over $k$ has the same value and first
coefficient as the sum of \cref{prop:dual-moving}; the higher coefficients
are those of the normalized sum.

\subsection{Central binomial coefficients}
The same normalization applies to a central binomial coefficient with a
moving argument. The result is \cref{thm:D-descent}\,(ii) for every Taylor
coefficient. For $n\ge0$ define
\begin{equation}\label{eq:K-germ}
 \mathcal K_n(z)=\frac{\cb(n+z)}{\cb(z)}
 =\frac{\mathsf r_{2n}(2z)}{\mathsf r_n(z)^2}
 =\cb(n)\frac{P_{2n}(2z)}{P_n(z)^2} .
\end{equation}
For integers $a,b\ge1$, $c\ge0$ with $a+\min(b,c)\ge2$ put
\[
 \mathcal D_n(z)=\sum_{k=0}^n\binom{n+z}k^a \cb(k)^b\,\mathcal K_{n-k}(z)^c .
\]
Thus $\mathcal D_n(z)$ is the deformed sum \eqref{eq:Dabc}, and
$\mathcal B_j(n)=[z^j]\mathcal D_n(z)$ as in \cref{sec:main}.

\InsStmt
\begin{lemma}\label{lem:K-ratio}
Let $n\ge0$ be divisible by $p^v$ with $v\ge1$, and let
$z\in p^{h}\Zp[T]$ with $h\ge v$. Then
\[
 \frac{\mathcal K_n(z)}{\mathcal K_{n/p}(z/p)}
 =\frac{\cb(n)}{\cb(n/p)}\cdot
 \frac{\Upsilon_+(2z,2n)}{\Upsilon_+(z,n)^2}
 \in 1+p^{3v-v_p(12)}\Zp[[T]] .
\]
\end{lemma}
\begin{proof}
The identity follows from \eqref{eq:K-germ} and \eqref{eq:P-separation}. For
$n=0$ both sides are $1$. For $n>0$, $\cb(n)/\cb(n/p)\in1+p^{3v-v_p(12)}\Zp$ by
\eqref{eq:direct-Jweak} applied to $\binom{2n}n$, and the two unit products
lie in $1+p^{h+2v-v_p(12)}\Zp[T]$ by \eqref{eq:direct-U}.
\end{proof}

\OrigStmt{2}
\begin{theorem}\label{thm:dual-central-all}
Let $\mu=\min(3,a+\min(b,c))$, and $\tau=v_p(6)$ for $\mu=3$, $\tau=0$ for
$\mu=2$. For every prime $p$ and all $r,m\ge1$,
\begin{align}
 \mathcal D_N(p^{r+\ell}T)-\mathcal D_M(p^{r+\ell-1}T)
 &\in p^{\mu r-\tau}\Zp[[T]],\label{eq:dual-central-all}\\
 p^{jr}\mathcal B_j(N)-p^{j(r-1)}\mathcal B_j(M)
 &\in p^{\mu r-\tau-j\ell}\Zp\qquad(j\ge0).\label{eq:dual-central-jets}
\end{align}
For $(a,b,c)=(2,1,1)$ one has $\mathcal D_n(z)\equiv U_n(z)\pmod{z^3}$ for the
row $(\alpha)$, that is, $\mathcal B_j=J_{j,\alpha}$ for $0\le j\le2$. In
particular
\[
 p^{2r}J_{2,\alpha}(N)-p^{2(r-1)}J_{2,\alpha}(M)
 \in p^{3r-v_p(6)-2\ell}\Zp .
\]
\end{theorem}
\begin{proof}
Put $z=p^{r+\ell}T$ and, for $0\le k\le N$, $s=\min(r,v_p(k))$, $d=r-s$ and
\[
 \sigma(N,k)=\binom{N+z}k^a\cb(k)^b\,\mathcal K_{N-k}(z)^c .
\]
If $c=0$ the terms with $k=0$ are equal to $1$ at both levels and are omitted.

\emph{A bound for the summands.} We claim
$\sigma(N,k)\in p^{\mu d+v_p(2)}\Zp[[T]]$. First, $\binom{N+z}k\in p^d\Zp[T]$: it
is integral by \cref{lem:direct-vand}, and for $d>0$ we have $v_p(k)=s$ and
$\binom{N+z}k=\frac{N+z}k\binom{N+z-1}{k-1}$ with $(N+z)/k\in p^{r-s}\Zp[T]$.
Second, let $l=N-k$. In $\mathcal K_l(z)=\cb(l)P_{2l}(2z)P_l(z)^{-2}$ the
factor $P_l(z)^{-2}$ is integral, because $l\le N<p^{r+\ell+1}$, and the only
possibly non-integral factor of $P_{2l}(2z)$ is the one with index
$i=p^{r+\ell+1}\le2l$, equal to $1+2T/p$. For $p=2$ it is integral. For odd
$p$ it lies in $p^{-1}\Zp[T]$, and in this case the level $r+\ell+1$
contributes $1$ to $\kappa_p(l)$, as in the proof of
\cref{thm:direct-central}. Let $\alpha$ and $\beta$ be the numbers of levels
$i\in(s,r]$ at which $k$, respectively $l$, has a residue modulo $p^i$ that is
at least $p^i/2$; by \cref{lem:complement-carries}, $\alpha+\beta\ge d$,
$\kappa_p(k)\ge\alpha$, and $\kappa_p(l)\ge\beta$, with $\kappa_p(l)\ge\beta+1$ in
the exceptional case. Hence $\cb(k)\in p^\alpha\Zp$ and
$\mathcal K_l(z)\in p^\beta\Zp[[T]]$ in all cases, and
\[
 \sigma(N,k)\in p^{ad+b\alpha+c\beta}\Zp[[T]]\subseteq p^{(a+\min(b,c))d}\Zp[[T]]
 \subseteq p^{\mu d}\Zp[[T]] .
\]
For $p=2$ there is no exceptional factor, $\mathcal K_l(z)\in\cb(l)\Z_2[[T]]$,
and the extra factor $2$ is obtained as in \eqref{eq:central-weight}: from
$\kappa_2(k)+\kappa_2(l)\ge d+1$ if $c>0$, and from the evenness of $\cb(k)$,
$k>0$, if $c=0$. The same bound holds for
$\sigma(M,k')=\binom{M+z/p}{k'}^a\cb(k')^b\mathcal K_{M-k'}(z/p)^c$ with $d$
unchanged, since $(r,s,r+\ell)$ is replaced by $(r-1,s-1,r+\ell-1)$.

\emph{Indices prime to $p$.} Here $d=r$ and
$\sigma(N,k)\in p^{\mu r}\Zp[[T]]$.

\emph{Paired indices.} Let $k=pk'$, so that $s\ge1$ and $p^s$ divides $k$ and
$l=N-k$. By \eqref{eq:direct-pair}, \eqref{eq:direct-Jweak} and
\cref{lem:K-ratio} with $v=s$ and $h=r+\ell\ge s$,
\begin{gather*}
 \frac{\binom{N+z}k}{\binom{M+z/p}{k'}}=(-1)^{k-k'}\Upsilon_-(N+z,k),\qquad
 \frac{\cb(k)}{\cb(k')}\in1+p^{3s-v_p(12)}\Zp,\\
 \frac{\mathcal K_l(z)}{\mathcal K_{l/p}(z/p)}\in1+p^{3s-v_p(12)}\Zp[[T]],
\end{gather*}
and $\Upsilon_-(N+z,k)\in1+p^{r+2s-v_p(12)}\Zp[T]$ by \eqref{eq:direct-U}. The
sign $(-1)^{a(k-k')}$ is $-1$ only if $p=2$ and $k'$ is odd; then $s=1$,
$3s-v_2(12)=1$ and $-1\in1+2\Z_2$. Therefore
$\sigma(N,k)=\sigma(M,k')(1+\epsilon)$ with
$\epsilon\in p^{3s-v_p(12)}\Zp[[T]]$, and
\[
 \sigma(N,k)-\sigma(M,k')\in p^{\mu d+v_p(2)+3s-v_p(12)}\Zp[[T]]
 =p^{\mu r+(3-\mu)s-v_p(6)}\Zp[[T]]\subseteq p^{\mu r-\tau}\Zp[[T]] .
\]
Summation proves \eqref{eq:dual-central-all}. The coefficient of $T^j$ is
$p^{j(r+\ell)}\mathcal B_j(N)-p^{j(r+\ell-1)}\mathcal B_j(M)$; division by
$p^{j\ell}$ gives \eqref{eq:dual-central-jets}.

\emph{Identification for $(\alpha)$.} Let $(a,b,c)=(2,1,1)$. Then
$\mathcal D_n(z)=\cb(z)^{-1}\sum_{k=0}^nT_\alpha(n+z,k)$ in the notation of
\cref{sec:dual-five}. We use \eqref{eq:dual-telescope} for integers $k\ge0$.
For $k>n$, $\binom{n+z}k^2=O(z^2)$ and $\cb(n-k+z)=O(z)$, so
$T_\alpha(n+z,k)=O(z^3)$. Let $n\ge1$ and sum \eqref{eq:dual-telescope} over
$0\le k\le n+1$ at $x=n+z$. The lower boundary term vanishes because
$Q_\alpha(x,0)=0$, and the upper boundary term
$T_\alpha(x,n+2)Q_\alpha(x,n+2)$ is $O(z^3)$, since the denominator
$(x-n-1)^3$ of $Q_\alpha(x,n+2)$ does not vanish at $x=n$. Dividing by
$\cb(z)$, which does not depend on $n$, we get
\[
 (n+1+z)^3\mathcal D_{n+1}(z)-\sP(n+z)\mathcal D_n(z)+\sR(n+z)\mathcal D_{n-1}(z)
 =O(z^3)\qquad(n\ge1).
\]
This is \eqref{eq:Urec} modulo $z^3$ at every index at least $2$. Moreover
$\mathcal D_0(z)=1$ and, by $\mathcal K_1(z)=2(1+2z)/(1+z)$,
\[
 \mathcal D_1(z)=\frac{2(1+2z)}{1+z}+2(1+z)^2
 =(2+2z-2z^2)+(2+4z+2z^2)+O(z^3)=4+6z+O(z^3),
\]
while $U_1(z)=(2z+1)(10z^2+10z+4)/(1+z)^3
=(4+18z+30z^2)(1-3z+6z^2)+O(z^3)=4+6z+O(z^3)$. Induction on $n$ gives
$\mathcal D_n\equiv U_n\pmod{z^3}$. The last assertion is
\eqref{eq:dual-central-jets} with $j=2$, $\mu=3$.
\end{proof}

\subsection{A second recurrence jet for \texorpdfstring{$(\eta)$}{eta}}
For $(\eta)$ the summand vanishes to third order above the diagonal, so the
sum of \cref{lem:dual-normalization}, divided by a factor independent of the
index, already has the correct second coefficient. The comparison is made at
the slightly larger scale determined by $3N$. Define
\[
 \mathcal R_\eta(y)=\binom{4y}{3y},\qquad
 \mathcal E_n(z)=\frac{4}{5\,\mathcal R_\eta(z)}\sum_{k=0}^{n}T_\eta(n+z,k),\qquad
 h_*=\lfloor\log_p(3N)\rfloor=r+\lfloor\log_p(3m)\rfloor ,
\]
so that $\lfloor\log_p(3M)\rfloor=h_*-1$.

\OrigStmt{3}
\begin{theorem}\label{thm:dual-eta-all}
For every $n\ge0$, $\mathcal E_n(z)\equiv U_n(z)\pmod{z^3}$ for the row $(\eta)$.
For every prime $p$ and all $r,m\ge1$,
\begin{align}
 \mathcal E_N(p^{h_*}T)-\mathcal E_M(p^{h_*-1}T)
 &\in p^{3r-v_p(12)-v_p(5)}\Zp[[T]],\label{eq:eta-all-orders}\\
 p^{2r}J_{2,\eta}(N)-p^{2(r-1)}J_{2,\eta}(M)
 &\in p^{3r-v_p(12)-v_p(5)-2\lfloor\log_p(3m)\rfloor}\Zp .\label{eq:eta-second-jet}
\end{align}
In particular the exponent in \eqref{eq:eta-second-jet} is $3r$ for $p\ge7$ and
$3m<p$.
\end{theorem}

\begin{proof}
\emph{Step 1: rational forms.} For integers $n\ge1$ and $c$ put
\[
 G_{n,c}(z)=\frac{4}{\mathcal R_\eta(z)}\binom{c+4z}{3n+3z}
 =\frac{4\,\mathsf r_c(4z)}{\mathsf r_{3n}(3z)\,\mathsf r_{c-3n}(z)},
\]
by \eqref{eq:normalized-binomial}, so that
\begin{equation}\label{eq:eta-E-sum}
 \mathcal E_n(z)=\frac15\sum_{k=0}^n\sum_{j=0}^1(-1)^k\binom{n+z}k^3
 G_{n,4n-5k-j}(z).
\end{equation}
Write $b=3n$. By \eqref{eq:shifted-factorial},
\begin{align*}
 c\ge b:\quad
 G_{n,c}(z)&=4\binom cb
 \frac{P_c(4z)}{P_b(3z)P_{c-b}(z)},\\
 0\le c<b:\quad
 G_{n,c}(z)&=4(-1)^v z\,\frac{c!\,v!}{b!}\,
 \frac{P_c(4z)P_v(-z)}{P_b(3z)},\qquad v=b-c-1,\\
 c=-a-1<0:\quad
 G_{n,c}(z)&=(-1)^b\binom{b+a}b
 \frac{P_{b+a}(-z)}{P_b(3z)P_a(-4z)} .
\end{align*}
In the last case the factors $\mathsf r_c(4z)$ and $\mathsf r_{c-b}(z)$ have
poles with slopes $4$ and $1$, whose quotient cancels the factor $4$. In
\eqref{eq:eta-E-sum} we have $-n-1\le c\le4n$; hence $c-b\le n$ in the first
case and $a\le n$ in the third.

\emph{Step 2: integrality.} Let $h=\lfloor\log_p(3n)\rfloor$. We claim
$G_{n,c}(p^hT)\in\Zp[[T]]$ for $-n-1\le c\le4n$. The products $P_b(3z)$,
$P_{c-b}(z)$ and $P_a(-4z)$ have length at most $3n<p^{h+1}$, so their inverses
are integral. In the second case $P_c(4z)$ and $P_v(-z)$ also have length less
than $3n$, and $z\,c!\,v!/b!$ is integral by \cref{lem:dual-V}\,(i), because
$c+v=b-1$. In the first and third cases the numerator has length $w=c$ or
$w=b+a$, and $b<p^{h+1}$, $w-b\le n<p^{h+1}$; \cref{lem:carry-compensation}
applies to $\binom wbP_w(4z)$ and to $\binom wbP_w(-z)$.

\emph{Step 3: indices prime to $p$.} Put $z=p^{h_*}T$ and $x=N+z$, so that
$x\in p^r\Zp[T]$. For $p\nmid k$, $\binom xk=\frac xk\binom{x-1}{k-1}\in p^r\Zp[T]$
by \cref{lem:direct-vand}, since $k-1<N<p^{h_*+1}$. With Step~2, each such
term of $5\mathcal E_N(z)$ lies in $p^{3r}\Zp[[T]]$.

\emph{Step 4: paired indices.} Let $k=pk'$ with $0\le k'\le M$ and
$s=\min(r,v_p(k))$. By \eqref{eq:direct-pair},
\[
 (-1)^k\binom xk^3=(-1)^{k+3(k-k')}\binom{x/p}{k'}^3\Upsilon_-(x,k)^3
 =(-1)^{k'}\binom{x/p}{k'}^3\Upsilon_-(x,k)^3,
\]
with $\Upsilon_-(x,k)\in1+p^{r+2s-v_p(12)}\Zp[T]$ and
$\binom{x/p}{k'}\in p^{r-s}\Zp[T]$. For the other factor let $i=5k+j$. From
$\Gamma(1+4x)=\Gamma(1+4x-i)\prod_{i'=0}^{i-1}(4x-i')$ and
$\Gamma(1+x)=\Gamma(1+x-i)\prod_{i'=0}^{i-1}(x-i')$ we get
$\binom{4x-i}{3x}=\mathcal R_\eta(x)\prod_{i'=0}^{i-1}\frac{x-i'}{4x-i'}$, hence
\[
 G_{N,4N-i}(z)=\frac{4\,\mathcal R_\eta(N+z)}{\mathcal R_\eta(z)}
 \prod_{i'=0}^{i-1}\frac{x-i'}{4x-i'},\qquad
 \frac{\mathcal R_\eta(N+z)}{\mathcal R_\eta(z)}
 =\binom{4N}{3N}\frac{P_{4N}(4z)}{P_{3N}(3z)P_N(z)} .
\]
The same formulas hold at the lower level with $(N,z,x,i)$ replaced by
$(M,z/p,x/p,5k'+j)$. By \eqref{eq:direct-Jweak} and \eqref{eq:P-separation},
\[
 \frac{\mathcal R_\eta(N+z)/\mathcal R_\eta(z)}{\mathcal R_\eta(M+z/p)/\mathcal R_\eta(z/p)}
 =\frac{\binom{4N}{3N}}{\binom{4M}{3M}}\cdot
 \frac{\Upsilon_+(4z,4N)}{\Upsilon_+(3z,3N)\Upsilon_+(z,N)}
 \in1+p^{3r-v_p(12)}\Zp[[T]] .
\]
In the product over $i'$, the indices $i'=pi''$ are those with
$0\le i''\le5k'+j-1$, and their factors are
$(x/p-i'')/(4x/p-i'')$; the other indices are the integers prime to $p$ in
$[1,5k]$, with product $\Upsilon_-(x,5k)/\Upsilon_-(4x,5k)\in1+p^{r+2s-v_p(12)}\Zp[[T]]$
by \eqref{eq:direct-U}. Hence
\[
 G_{N,4N-5k-j}(z)=G_{M,4M-5k'-j}(z/p)\,(1+\epsilon),\qquad
 \epsilon\in p^{r+2s-v_p(12)}\Zp[[T]] ;
\]
this is an identity between meromorphic functions of $z$ in which the
multiplier $1+\epsilon$ is holomorphic and nonzero at $z=0$, so it holds for
the power series also when $G$ has a zero at the origin. By Step~2 at the
level $M$, the lower term
$(-1)^{k'}\binom{x/p}{k'}^3G_{M,4M-5k'-j}(z/p)$ lies in $p^{3(r-s)}\Zp[[T]]$, and
the difference of the upper and lower terms lies in
$p^{3(r-s)+r+2s-v_p(12)}\Zp[[T]]\subseteq p^{3r-v_p(12)}\Zp[[T]]$. Summation and
division by $5$ give \eqref{eq:eta-all-orders}.

\emph{Step 5: identification.} We use \eqref{eq:dual-telescope} for
$T_\eta$ and integers $k\ge0$. For $k>n\ge0$, $\binom{n+z}k^3=O(z^3)$ and the
other factor is holomorphic, so $T_\eta(n+z,k)=O(z^3)$. Let $n\ge0$ and sum
\eqref{eq:dual-telescope} over $0\le k\le n+1$ at $x=n+z$. The lower boundary
term vanishes because $Q_\eta(x,0)=0$. The denominator of $Q_\eta(x,n+2)$ is
$3(x-2n-4)(3x+1)(3x+2)(x-5n-9)(x-n-1)^3$, which does not vanish at $x=n$, so
the upper boundary term is $O(z^3)$. For $n\ge1$ the terms $T_\eta(n-1+z,k)$
with $k\ge n$ are $O(z^3)$. For $n=0$ the terms $T_\eta(-1+z,k)$, $k=0,1$, are
regular at $z=0$: in $\binom{4x-5k-j}{3x}$ at $x=-1+z$ the numerator
$\Gamma(4z-3-5k-j)$ has a simple pole and the denominator
$\Gamma(3z-2)\Gamma(z-5k-j)$ a double pole; and they are multiplied by
$\sR(z)=125z^3$. Hence, with $S(n;z)=\sum_{k=0}^nT_\eta(n+z,k)$ and
$S(-1;z)=0$,
\[
 (n+1+z)^3S(n+1;z)-\sP(n+z)S(n;z)+\sR(n+z)S(n-1;z)=O(z^3)\qquad(n\ge0).
\]
Dividing by $\tfrac54\mathcal R_\eta(z)$, which does not depend on $n$, we see
that $\mathcal E_n(z)$ satisfies \eqref{eq:Urec} modulo $z^3$ at every index at
least $1$. By \eqref{eq:dual-single}, $T_\eta(z,0)=\tfrac54\mathcal R_\eta(z)$,
so $\mathcal E_0(z)=1=U_0$. Induction gives $\mathcal E_n\equiv U_n\pmod{z^3}$.

\emph{Step 6.} The coefficient of $T^2$ in \eqref{eq:eta-all-orders} is
$p^{2h_*}J_{2,\eta}(N)-p^{2(h_*-1)}J_{2,\eta}(M)$; division by
$p^{2(h_*-r)}$ gives \eqref{eq:eta-second-jet}. For $p\ge7$ and $3m<p$ all
losses vanish.
\end{proof}

\subsection{Translating the summation variable for the classical Ap\'ery numbers}
For $(\gamma)$ the summand $T_{2,2}(x,k)=\binom xk^2\binom{x+k}k^2$ has only a
double zero above the diagonal, which is not enough for the second
coefficient. If the summation index is translated by the perturbation, the
terms above the diagonal vanish identically. For integers $0\le l\le n$
define
\begin{align}
 \mathcal H_{n,l}(z)&=\frac{1}{\cb(z)}\binom{2n-l+2z}{n+z}
 =\frac{\mathsf r_{2n-l}(2z)}{\mathsf r_n(z)\,\mathsf r_{n-l}(z)}
 =\binom{2n-l}n
 \frac{P_{2n-l}(2z)}{P_n(z)P_{n-l}(z)},\label{eq:dual-gamma-germ}\\
 \mathcal G_n(z)&=\sum_{l=0}^n\binom{n+z}l^2\mathcal H_{n,l}(z)^2 .\notag
\end{align}
With all binomial coefficients defined by gamma functions,
$\binom{n+z}{j+z}=\binom{n+z}{n-j}$ and
$\binom{n+j+2z}{j+z}=\binom{n+j+2z}{n+z}$, so that for $l=n-j$
\begin{equation}\label{eq:gamma-translated}
 T_{2,2}(n+z,j+z)=\cb(z)^2\binom{n+z}{l}^2\mathcal H_{n,l}(z)^2\quad(0\le j\le n),
 \qquad T_{2,2}(n+z,j+z)=0\quad(j>n);
\end{equation}
the second statement holds because $1/\Gamma(1+n-j)=0$ for $j>n$.

\OrigStmt{4}
\begin{theorem}\label{thm:dual-gamma-all}
For every $n\ge0$, $\mathcal G_n(z)\equiv U_n(z)\pmod{z^3}$ for the row
$(\gamma)$. For every prime $p$ and all $r,m\ge1$,
\begin{align}
 \mathcal G_N(p^{r+\ell}T)-\mathcal G_M(p^{r+\ell-1}T)
 &\in p^{3r-v_p(6)}\Zp[[T]],\label{eq:dual-gamma-all}\\
 p^{2r}J_{2,\gamma}(N)-p^{2(r-1)}J_{2,\gamma}(M)
 &\in p^{3r-v_p(6)-2\ell}\Zp.\label{eq:gamma-second-jet}
\end{align}
\end{theorem}

\begin{proof}
\emph{Step 1: identification.} Apply \cref{lem:translated-telescoping} to
\[
 T(x,\kappa)=T_{2,2}(x,\kappa)
 =\frac{\Gamma(1+x+\kappa)^2}{\Gamma(1+\kappa)^4\,\Gamma(1+x-\kappa)^2},\qquad
 Q(x,\kappa)=\frac{\kappa^4G_\gamma(x,\kappa)}{(x+1-\kappa)^2(x+\kappa)^2},
\]
with the ratios and the certificate identity of the proof of
\cref{lem:direct-gosper} for $(a,b)=(2,2)$. Let $n\ge1$, $K=n+1$, and restrict
to the line $(x,y)=(n+z,z)$. The functions $T(x+i,y+k)$ are holomorphic near
this line, since $x+y+k+i\ge0$ there; by \eqref{eq:gamma-translated} their
restrictions vanish for $k>n+i$, and otherwise they are $\cb(z)^2$ times the
summands of $\mathcal G_{n+i}(z)$. Thus the left-hand side of
\eqref{eq:translated-telescoping} restricts to
\[
 \cb(z)^2\Bigl((n+1+z)^3\mathcal G_{n+1}(z)-\sP(n+z)\mathcal G_n(z)
 +\sR(n+z)\mathcal G_{n-1}(z)\Bigr),
\]
without any discarded term. On the right, $Q(x,y+n+2)$ is holomorphic at
$(n,0)$, its denominator being $(x-y-n-1)^2(x+y+n+2)^2$, and
$T(x,y+n+2)$ vanishes on the line; so the upper boundary term restricts to
zero. The lower boundary term restricts to
\[
 T(n+z,z)\,Q(n+z,z)=T(n+z,z)\,\frac{z^4G_\gamma(n+z,z)}{(n+1)^2(n+2z)^2}=O(z^4),
\]
because $n\ge1$. Dividing by $\cb(z)^2=1+O(z^2)$ we obtain \eqref{eq:Urec}
modulo $z^3$ for $\mathcal G_n$ at every index at least $2$. The initial
values are $\mathcal G_0(z)=\mathcal H_{0,0}(z)^2=1$ and, by
$\mathcal H_{1,0}=2(1+2z)/(1+z)$, $\mathcal H_{1,1}=(1+2z)/(1+z)$,
\[
 \mathcal G_1(z)=\frac{4(1+2z)^2}{(1+z)^2}+(1+2z)^2
 =(4+8z-4z^2)+(1+4z+4z^2)+O(z^3)=5+12z+O(z^3).
\]
On the other hand
$U_1(z)=(2z+1)(17z^2+17z+5)/(1+z)^3=(5+27z+51z^2)(1-3z+6z^2)+O(z^3)=5+12z+O(z^3)$.
Induction gives $\mathcal G_n\equiv U_n\pmod{z^3}$.

\emph{Step 2: integrality and exact descent.} For $n\ge1$ and
$0\le l\le n$, $\mathcal H_{n,l}(p^{\ell_p(n)}T)\in\Zp[[T]]$: the denominators have
length at most $n$, and \cref{lem:carry-compensation} applies to
$\binom{2n-l}nP_{2n-l}(2z)$ with $w=2n-l$, $b=n$. Let $p\mid n$ and $x=n+z$.
As in the proof of \cref{lem:dual-18-parts}\,(iv),
$\binom{2x-l}x=\cb(x)\prod_{i=0}^{l-1}\frac{x-i}{2x-i}$, hence
$\mathcal H_{n,l}(z)=\mathcal K_n(z)\prod_{i=0}^{l-1}\frac{x-i}{2x-i}$. The
indices divisible by $p$ are $i=pi'$ with $0\le i'<l'$, where
$l'=\lceil l/p\rceil$. Separating them gives
\begin{equation}\label{eq:dual-ceiling}
 \mathcal H_{n,l}(z)=
 \mathcal H_{n/p,l'}(z/p)\,
 \frac{\mathcal K_n(z)}{\mathcal K_{n/p}(z/p)}\,
 \frac{\Upsilon_-(x,l-1)}{\Upsilon_-(2x,l-1)},
\end{equation}
where the last quotient is $1$ for $l=0$.

\emph{Step 3: paired indices.} Let $n=N$, $z=p^{r+\ell}T$, $x=N+z$, and let
$l=pl'$ with $0\le l'\le M$, $s=\min(r,v_p(l))$. Then
$\Upsilon_-(\cdot,l-1)=\Upsilon_-(\cdot,l)$, and by \eqref{eq:dual-ceiling},
\cref{lem:K-ratio} with $v=r$, \eqref{eq:direct-pair} and \eqref{eq:direct-U},
\[
 \binom xl\mathcal H_{N,l}(z)=\pm\binom{x/p}{l'}\mathcal H_{M,l'}(z/p)\,(1+\epsilon),
 \qquad\epsilon\in p^{r+2s-v_p(12)}\Zp[[T]] .
\]
The summand is the square of this product. Since
$(1+\epsilon)^2-1=2\epsilon+\epsilon^2$ and $r+2s-v_p(12)\ge1$, the squared
multiplier lies in $1+p^{r+2s-v_p(12)+v_p(2)}\Zp[[T]]=1+p^{r+2s-v_p(6)}\Zp[[T]]$.
The lower summand lies in $p^{2(r-s)}\Zp[[T]]$, because
$\binom{x/p}{l'}\in p^{r-s}\Zp[T]$. Hence the difference of the paired summands
lies in $p^{2(r-s)+r+2s-v_p(6)}\Zp[[T]]=p^{3r-v_p(6)}\Zp[[T]]$.

\emph{Step 4: indices prime to $p$.} For $p\nmid l$,
$\binom xl^2=\frac{x^2}{l^2}P_-(x,l-1)^2$. For $0\le t\le r$ put
\[
 \pi_t(l)=P_-\bigl(x/p^t,\lfloor(l-1)/p^t\rfloor\bigr)\,
 \mathcal H_{N/p^t,\lceil l/p^t\rceil}(z/p^t),\qquad B_t(l)=\pi_t(l)^2,
\]
so that the summand is $x^2B_0(l)/l^2$. All $\pi_t(l)$ are in $\Zp[[T]]$ by
Step~2. For $t<r$, \eqref{eq:factor-separation}, \eqref{eq:dual-ceiling} with
$n=N/p^t$, and \cref{lem:K-ratio} with $v=r-t$, where
$3(r-t)-v_p(12)\ge r-t$, give $\pi_t(l)=\pi_{t+1}(l)(1+\epsilon_t)$ with
$\epsilon_t\in p^{r-t}\Zp[[T]]$; here
$\lceil\lceil l/p^t\rceil/p\rceil=\lceil l/p^{t+1}\rceil$. Hence
$B_t(l)-B_{t+1}(l)\in p^{r-t+v_p(2)}\Zp[[T]]$. For $t\ge1$ the indices
$\lfloor(l-1)/p^t\rfloor$ and $\lceil l/p^t\rceil$ are constant on each block
$jp^t<l\le(j+1)p^t$, with values $j$ and $j+1$; the sum of $l^{-2}$ over the
integers prime to $p$ of such a block lies in $p^{t-v_p(6)}\Zp$ by
\cref{lem:translated-W}. Therefore
\[
 \sum_{p\nmid l}\frac{B_0(l)}{l^2}
 =\sum_{p\nmid l}\frac{B_r(l)}{l^2}+\sum_{t=0}^{r-1}\sum_{p\nmid l}
 \frac{B_t(l)-B_{t+1}(l)}{l^2}\in p^{r-v_p(6)}\Zp[[T]],
\]
and multiplication by $x^2\in p^{2r}\Zp[T]$ gives $p^{3r-v_p(6)}\Zp[[T]]$. With
Step~3 this proves \eqref{eq:dual-gamma-all}. Extraction of $T^2$ and division
by $p^{2\ell}$ give \eqref{eq:gamma-second-jet}, by Step~1.
\end{proof}

\subsection{Three more second jets by cancellation between translations}
\label{sec:dual-shift}
For $s_7$, $(\varepsilon)$ and $s_{10}$ a single normalized sum has the correct
value and first coefficient, but not the correct second coefficient: the
boundary terms of its certificate have order exactly two. Three translations
of the summation index are combined with weights chosen so that these
boundary terms cancel.

For integers $n\ge0$, $k\ge0$, $j\ge0$, a shift $a\in\{0,1,2\}$ and a variable
$z$ define, with all binomial coefficients given by gamma functions,
\begin{align*}
 \mathfrak B_a(n,k;z)&=\binom{n+z}{k+az}\bigg/\binom z{az}
 =\frac{\mathsf r_n(z)}{\mathsf r_k(az)\,\mathsf r_{n-k}((1-a)z)},\\
 \mathfrak C_a(n,k;z)&=\binom{n+k+(1+a)z}{k+az}\bigg/\binom{(1+a)z}{az}
 =\frac{\mathsf r_{n+k}((1+a)z)}{\mathsf r_k(az)\,\mathsf r_n(z)},\\
 \mathfrak V_a(n,j;z)&=\binom{j+2az}{n+z}\bigg/\binom{2az}z
 =\frac{\mathsf r_j(2az)}{\mathsf r_n(z)\,\mathsf r_{j-n}((2a-1)z)} ,
\end{align*}
by \eqref{eq:normalized-binomial}. These are the three binomial factors of the
summands of $s_7$, $(\varepsilon)$ and $s_{10}$ at $x=n+z$ and at the translated
index $\kappa=k+az$, divided by their values at $n=k=j=0$. By
\eqref{eq:shifted-factorial}, for $0\le k\le n$,
\begin{equation}\label{eq:BC-forms}
 \mathfrak B_a(n,k;z)=\binom nk\frac{P_n(z)}{P_k(az)P_{n-k}((1-a)z)},\qquad
 \mathfrak C_a(n,k;z)=\binom{n+k}k
 \frac{P_{n+k}((1+a)z)}{P_k(az)P_n(z)},
\end{equation}
the second formula being valid for all $k\ge0$, and
\begin{equation}\label{eq:V-forms}
 \mathfrak V_a(n,j;z)=
 \begin{cases}
 \displaystyle\binom jn\frac{P_j(2az)}{P_n(z)P_{j-n}((2a-1)z)},&j\ge n,\\[3mm]
 \displaystyle(-1)^{n-j-1}(2a-1)\,z\,\frac{j!\,(n-j-1)!}{n!}\,
 \frac{P_j(2az)P_{n-j-1}((1-2a)z)}{P_n(z)},&j<n ,
 \end{cases}
\end{equation}
while for $k>n$
\begin{equation}\label{eq:B-above}
 \mathfrak B_a(n,k;z)=(-1)^{k-n-1}(1-a)\,z\,\frac{n!\,(k-n-1)!}{k!}\,
 \frac{P_n(z)P_{k-n-1}((a-1)z)}{P_k(az)} .
\end{equation}
For each of the three rows let $\tau_{\row,a}(n,k;z)$ be the product
indicated in the following table, with $\mathfrak V_a=\mathfrak V_a(n,2k;z)$,
and put
\[
 S_{\row,a}(n;z)=\sum_{k=0}^n\tau_{\row,a}(n,k;z),\qquad
 S_\row(n;z)=\sum_{a=0}^2w_{\row,a}S_{\row,a}(n;z).
\]
\[
\begin{array}{c|c|ccc|c}
 \row&\tau_{\row,a}&w_{\row,0}&w_{\row,1}&w_{\row,2}&\mathsf n_\row\\\hline
 (\varepsilon)&\mathfrak B_a^2 \mathfrak V_a^2&1/8&1&-1/8&8\\
 s_7&\mathfrak B_a^2 \mathfrak C_a \mathfrak V_a&1/7&1&-1/7&7\\
 s_{10}&\mathfrak B_a^4&23/20&0&-3/20&20
\end{array}
\]
In each row the weights have sum $1$.

\OrigStmt{5}
\begin{theorem}\label{thm:dual-shift}
For these three rows and every $n\ge0$, $S_\row(n;z)\equiv U_n(z)\pmod{z^3}$,
that is, $[z^j]S_\row(n;z)=J_{j,\row}(n)$ for $0\le j\le2$. For every prime
$p$, all $r,m\ge1$ and each $a\in\{0,1,2\}$,
\begin{equation}\label{eq:dual-shift-each}
 S_{\row,a}(N;p^{r+\ell}T)-S_{\row,a}(M;p^{r+\ell-1}T)
 \in p^{3r-v_p(12)}\Zp[[T]] .
\end{equation}
Consequently
\begin{align}
 S_\row(N;p^{r+\ell}T)-S_\row(M;p^{r+\ell-1}T)
 &\in p^{3r-v_p(12)-v_p(\mathsf n_\row)}\Zp[[T]],\label{eq:dual-shift-all}\\
 p^{2r}J_{2,\row}(N)-p^{2(r-1)}J_{2,\row}(M)
 &\in p^{3r-v_p(12)-v_p(\mathsf n_\row)-2\ell}\Zp .\label{eq:dual-shift-jet}
\end{align}
\end{theorem}
\begin{proof}
\emph{Step 1: the recurrence modulo $z^3$.} Let $T(x,\kappa)$ be
$T_\varepsilon(x,\kappa)$, $T_7(x,\kappa)$ or $T_{4,0}(x,\kappa)=\binom x\kappa^4$,
with gamma functions throughout, and let $Q$ be $Q_\varepsilon$, $Q_7$ of
\cref{lem:dual-normalization}, respectively
$Q_{10}(x,\kappa)=\kappa^4G_{10}(x,\kappa)/(x+1-\kappa)^4$ of
\cref{lem:direct-gosper}. Explicitly
\[
 T_\varepsilon=\frac{\Gamma(1+2\kappa)^2}{\Gamma(1+\kappa)^2\Gamma(1+x-\kappa)^2\Gamma(1+2\kappa-x)^2},
 \qquad
 T_7=\frac{\Gamma(1+x+\kappa)\,\Gamma(1+2\kappa)}{\Gamma(1+\kappa)^3\Gamma(1+x-\kappa)^2\Gamma(1+2\kappa-x)},
\]
and $T_{4,0}=\Gamma(1+x)^4/(\Gamma(1+\kappa)^4\Gamma(1+x-\kappa)^4)$; all three are
holomorphic near every point $(x,\kappa)=(n',k)$ with integers $n',k\ge0$. Fix
$n\ge1$ and $a$, and apply \cref{lem:translated-telescoping} with $K=n+1$ on
the line $(x,y)=(n+z,az)$. Let $\mathsf N_a(z)$ be the product of the
normalizers $\binom z{az}$, $\binom{(1+a)z}{az}$, $\binom{2az}z$, with the
exponents with which $\mathfrak B_a,\mathfrak C_a,\mathfrak V_a$ occur in
$\tau_{\row,a}$; it is holomorphic with value $1$ at $z=0$, does not depend on
$n$ or $k$, and
\[
 T(n'+z,k+az)=\mathsf N_a(z)\,\tau_{\row,a}(n',k;z)\qquad(n'\in\{n-1,n,n+1\},\ k\ge0),
\]
where $\tau_{\row,a}(n',k;z)$ is defined for all $k\ge0$ by the gamma
quotients. Dividing \eqref{eq:translated-telescoping} by $\mathsf N_a(z)$ we
get
\begin{equation}\label{eq:shift-recurrence-raw}
\begin{aligned}
 &(n+1+z)^3S_{\row,a}(n+1;z)-\sP(n+z)S_{\row,a}(n;z)+\sR(n+z)S_{\row,a}(n-1;z)\\
 &\quad=\sP(n+z)\,\tau_{\row,a}(n,n+1;z)
 -\sR(n+z)\bigl(\tau_{\row,a}(n-1,n;z)+\tau_{\row,a}(n-1,n+1;z)\bigr)\\
 &\qquad+\tau_{\row,a}(n,n+2;z)\,Q(n+z,n+2+az)-\tau_{\row,a}(n,0;z)\,Q(n+z,az),
\end{aligned}
\end{equation}
where the first line on the right collects the terms of the left-hand side of
\eqref{eq:translated-telescoping} with $k$ above the diagonal. We compute the
right-hand side modulo $z^3$.

\emph{Terms above the diagonal.} Let $k>n'$. By \eqref{eq:B-above},
$\mathfrak B_a(n',k;z)=(1-a)\beta_{n',k}\,z+O(z^2)$ with
$\beta_{n',k}=(-1)^{k-n'-1}n'!(k-n'-1)!/k!$ independent of $a$. By
\eqref{eq:BC-forms} and \eqref{eq:V-forms} with $j=2k>n'$, the factors
$\mathfrak C_a(n',k;z)$ and $\mathfrak V_a(n',2k;z)$ are regular with the values
$\binom{n'+k}k$ and $\binom{2k}{n'}$, independent of $a$. Hence
\[
 \tau_{\row,a}(n',k;z)=
 \begin{cases}
 (1-a)^2c_{n',k}\,z^2+O(z^3),&\row=(\varepsilon),s_7,\\
 O(z^4),&\row=s_{10},
 \end{cases}
\]
with $c_{n',k}$ independent of $a$. The denominators of
$Q_\varepsilon(x,\kappa)$, $Q_7(x,\kappa)$, $Q_{10}(x,\kappa)$ are
$(x+1-\kappa)^2$, $(x+\kappa)(x+1-\kappa)^2$ and $x^3(x+1-\kappa)^4$; at
$(x,\kappa)=(n,n+2)$ they do not vanish. So $Q(n+z,n+2+az)$ is regular at
$z=0$, and the upper boundary term has the same form as the terms above the
diagonal.

\emph{The lower boundary term.} For $s_{10}$,
$Q_{10}(n+z,az)=a^4z^4G_{10}(n+z,az)/(n+1+(1-a)z)^4=O(z^4)$. For $s_7$,
$Q_7(x,\kappa)$ contains the factor $\kappa^2=a^2z^2$ and is otherwise regular
at $(n,0)$, while $\mathfrak V_a(n,0;z)=O(z)$ by \eqref{eq:V-forms}; the term is
$O(z^3)$. For $(\varepsilon)$, $Q_\varepsilon(n+z,az)$ is regular with value
$n^2\Pi_\varepsilon(n,0)/(n+1)^2$, $\mathfrak B_a(n,0;0)=1$, and
$\mathfrak V_a(n,0;z)=(-1)^{n-1}(2a-1)z/n+O(z^2)$; the term is
$(2a-1)^2c'_n\,z^2+O(z^3)$ with $c'_n$ independent of $a$.

\emph{Cancellation.} Altogether the right-hand side of
\eqref{eq:shift-recurrence-raw} is $O(z^3)$ for $s_{10}$, is
$(1-a)^2c''_nz^2+O(z^3)$ for $s_7$, and is
$\bigl((1-a)^2c''_n-(2a-1)^2c'_n\bigr)z^2+O(z^3)$ for $(\varepsilon)$, with
$c'_n,c''_n$ independent of $a$. The weights satisfy
\[
 \sum_aw_{\row,a}(1-a)^2=w_{\row,0}+w_{\row,2}=0\quad(\row=(\varepsilon),s_7),\qquad
 \sum_aw_{\varepsilon,a}(2a-1)^2=\tfrac18+1-\tfrac98=0 .
\]
Therefore $S_\row(n;z)$ satisfies \eqref{eq:Urec} modulo $z^3$ at every index
at least $2$.

\emph{Step 2: initial values.} For $n=0$ all three factors are $1$, so
$S_{\row,a}(0;z)=1$ and $S_\row(0;z)=1=U_0$. For $n=1$, \eqref{eq:BC-forms} and
\eqref{eq:V-forms} give
\[
\begin{array}{c|cc}
 &k=0&k=1\\\hline
 \mathfrak B_a(1,k;z)&\dfrac{1+z}{1+(1-a)z}&\dfrac{1+z}{1+az}\\[3mm]
 \mathfrak C_a(1,k;z)&\dfrac{1+(1+a)z}{1+z}&
 \dfrac{(1+(1+a)z)(2+(1+a)z)}{(1+az)(1+z)}\\[3mm]
 \mathfrak V_a(1,2k;z)&\dfrac{(2a-1)z}{1+z}&
 \dfrac{(1+2az)(2+2az)}{(1+z)(1+(2a-1)z)}
\end{array}
\]
Modulo $z^3$ the summands of $S_{\row,a}(1;z)$ are therefore as follows. For
$s_{10}$,
\[
 \Bigl(\frac{1+z}{1+(1-a)z}\Bigr)^4+\Bigl(\frac{1+z}{1+az}\Bigr)^4
 \equiv2+4z+(6-20a+20a^2)z^2 ,
\]
because $(1+z)^4(1+cz)^{-4}\equiv1+(4-4c)z+(6-16c+10c^2)z^2$ for $c=a$ and
$c=1-a$. For $(\varepsilon)$ the term $k=0$ is $(2a-1)^2z^2$ and the term
$k=1$ is
\[
 \frac{4(1+2az)^2}{(1+(2a-1)z)^2}\equiv4+8z+(12-16a)z^2 ,
\]
with sum $4+8z+(13-20a+4a^2)z^2$. For $s_7$ the term $k=0$ is
$(2a-1)z\,(1+(1+a)z)(1+(1-a)z)^{-2}\equiv(2a-1)z+(2a-1)(3a-1)z^2$ and the term
$k=1$ is
\[
 \frac{2(1+(1+a)z)(2+(1+a)z)(1+2az)}{(1+az)^2(1+(2a-1)z)}
 \equiv4+(10-2a)z+(12-18a+2a^2)z^2 ,
\]
with sum $4+9z+(13-23a+8a^2)z^2$. The weighted coefficients of $z^2$ are
\[
 \tfrac{13}8-3+\tfrac{11}8=0,\qquad \tfrac{13}7-2+\tfrac17=0,\qquad
 \tfrac{23}{20}\cdot6-\tfrac3{20}\cdot46=0
\]
for $(\varepsilon)$, $s_7$, $s_{10}$. Hence $S_\row(1;z)\equiv4+8z$, $4+9z$,
$2+4z$ respectively. For every type~II row
$U_1(z)=(2z+1)(\pa z^2+\pa z+\pb)(1+z)^{-3}
\equiv\pb+(\pa-\pb)z+\bigl(3\pa-3(\pa+2\pb)+6\pb\bigr)z^2=\pb+(\pa-\pb)z$, which
agrees with these values by \cref{tab:rows}. By Step~1 and induction,
$S_\row(n;z)\equiv U_n(z)\pmod{z^3}$ for all $n$.

\emph{Step 3: integrality.} Let $n\ge1$, $h=\ell_p(n)$ and $z=p^hT$. For
$0\le k\le n$ all products in $\mathfrak B_a$ have length at most $n$; by
\cref{lem:carry-compensation}, $\mathfrak B_a(n,k;z)\in\binom nk\Zp[[T]]$. For
$0\le k\le n$, $\mathfrak C_a(n,k;z)\in\Zp[[T]]$ by the same lemma applied to
$\binom{n+k}kP_{n+k}((1+a)z)$. For $n\le j\le2n$,
$\mathfrak V_a(n,j;z)\in\Zp[[T]]$ by the lemma applied to $\binom jnP_j(2az)$. For
$j<n$ all lengths in \eqref{eq:V-forms} are at most $n$ and
$z\,j!(n-j-1)!/n!$ is integral by \cref{lem:dual-V}\,(i).

\emph{Step 4: paired indices.} Let $z=p^{r+\ell}T$, $k=pk'$ with
$0\le k'\le M$, and $s=\min(r,v_p(k))$. All lengths occurring in
\eqref{eq:BC-forms} and \eqref{eq:V-forms} for $(n,k,j)=(N,k,2k)$ are divisible
by $p^s$, except the length $N-2k-1$ in the second case of
\eqref{eq:V-forms}, for which $N-2k$ is divisible by $p^s$ and
$\lfloor(N-2k-1)/p\rfloor=M-2k'-1$. By \eqref{eq:P-separation} each product
$P_d(ct)$ is the corresponding product at the lower level times a unit
product in $1+p^{r+\ell+2s-v_p(12)}\Zp[[T]]$, by \eqref{eq:direct-U}. For the
scalar factors, \eqref{eq:direct-pair} gives
\begin{gather*}
 \binom Nk=(-1)^{k-k'}\binom M{k'}\Upsilon_-(N,k),\quad
 \binom{N+k}k=\binom{M+k'}{k'}\Upsilon_+(N,k),\\
 \binom{2k}N=\binom{2k'}M\Upsilon_+(N,2k-N)
\end{gather*}
for $2k\ge N$, with unit products in $1+p^{r+2s-v_p(12)}\Zp$. For $2k<N$ the
scalar factor of \eqref{eq:V-forms} is
$(-1)^{N-1}(2a-1)\frac zN\binom{N-1}{2k}^{-1}(-1)^{2k}$, where $z/N$ is the same at
both levels and
$\binom{N-1}{2k}=P_-(N,2k)=P_-(M,2k')\Upsilon_-(N,2k)$; the sign
$(-1)^{N-M}$ is $-1$ only if $p=2$ and $r=1$. Since $\mathfrak B_a$ occurs with
an even exponent, we conclude
\[
 \tau_{\row,a}(N,k;z)=\pm\,\tau_{\row,a}(M,k';z/p)\,(1+\epsilon),\qquad
 \epsilon\in p^{r+2s-v_p(12)}\Zp[[T]],
\]
where the sign is $-1$ only if $p=2$, $r=1$. By Step~3 the lower term lies in
$\binom M{k'}^2\Zp[[T]]\subseteq p^{2(r-s)}\Zp[[T]]$. Hence the difference of
the paired terms lies in $p^{2(r-s)+r+2s-v_p(12)}\Zp[[T]]=p^{3r-v_p(12)}\Zp[[T]]$;
in the case of a negative sign the additional term is twice an integral
series and $3r-v_2(12)=1$.

\emph{Step 5: indices prime to $p$.} Let $p\nmid k$, $1\le k\le N$. For
$s_{10}$, $\mathfrak B_a(N,k;z)^4\in\binom Nk^4\Zp[[T]]\subseteq p^{4r}\Zp[[T]]$. For the
other two rows we use
$\binom{n+z}{k+az}=\frac{n+z}{k+az}\binom{n-1+z}{k-1+az}$, that is,
\[
 \mathfrak B_a(N,k;z)^2=\frac{(N+z)^2}{k^2}\,\Bigl(1+\frac{az}k\Bigr)^{-2}
 \mathfrak B_a(N-1,k-1;z)^2 .
\]
Let $(b,c)=(0,2)$ for $(\varepsilon)$ and $(1,1)$ for $s_7$. For $0\le t\le r$
put $n_t=N/p^t$, $z_t=z/p^t$, $i_t=\lfloor k/p^t\rfloor$,
$j_t=\lfloor2k/p^t\rfloor$, $u_t=\lfloor(k-1)/p^t\rfloor$, and
\[
 B_t(k)=\mathfrak B_a(n_t-1,u_t;z_t)^2\,
 \mathfrak C_a(n_t,i_t;z_t)^b\, \mathfrak V_a(n_t,j_t;z_t)^c ,
\]
so that $\tau_{\row,a}(N,k;z)=\frac{(N+z)^2}{k^2}(1+az/k)^{-2}B_0(k)$. Each
$B_t(k)$ lies in $\Zp[[T]]$ by Step~3, since $u_t\le n_t-1$, $i_t\le n_t$,
$j_t\le2n_t$ and $z_t=p^{\ell_p(n_t)}T$. We claim
\begin{equation}\label{eq:shift-level-step}
 B_t(k)-B_{t+1}(k)\in p^{r-t}\Zp[[T]]\qquad(0\le t<r).
\end{equation}
Since $z_t\in p^{r-t}\Zp[T]$ and $n_t\in p^{r-t}\Z$, every product $P_d(cz_t)$
and every scalar factor $P_\pm(n_t,d)$ is congruent modulo $p^{r-t}$ to the
same expression with $(z_t,n_t,d)$ replaced by
$(z_{t+1},n_{t+1},\lfloor d/p\rfloor)$, by \eqref{eq:P-separation} and
\eqref{eq:factor-separation}. It remains to check that the lengths descend
correctly. Because $p\mid n_t$, we have
$\lfloor(n_t-1)/p\rfloor=n_{t+1}-1$, $\lfloor(n_t+i_t)/p\rfloor=n_{t+1}+i_{t+1}$,
$\lfloor(j_t-n_t)/p\rfloor=j_{t+1}-n_{t+1}$, and, writing $n_t-1=p(n_{t+1}-1)+(p-1)$,
\[
 \lfloor(n_t-1-u_t)/p\rfloor=n_{t+1}-1-u_{t+1},\qquad
 \lfloor(n_t-1-j_t)/p\rfloor=n_{t+1}-1-j_{t+1}\quad(j_t<n_t).
\]
Moreover $j_t\ge n_t$ implies $j_{t+1}\ge n_{t+1}$ and $j_t<n_t$ implies
$j_{t+1}<n_{t+1}$, so the two cases of \eqref{eq:V-forms} are preserved. The
scalar factors are $\binom{n_t-1}{u_t}=\pm P_-(n_t,u_t)$,
$\binom{n_t+i_t}{i_t}=P_+(n_t,i_t)$,
$\binom{j_t}{n_t}=P_+(n_t,j_t-n_t)$ and, for $j_t<n_t$,
$\pm(2a-1)\frac{z}{N}P_-(n_t,j_t)^{-1}$; in the last case
$P_-(n_t,j_t)^{-1}=P_-(n_{t+1},j_{t+1})^{-1}\Upsilon_-(n_t,j_t)^{-1}$ and
$\frac zNP_-(n_{t+1},j_{t+1})^{-1}$ is integral. The signs are
$(-1)^{u_t}$, which is squared, and $(-1)^{n_t-1}$, which changes from the
level $t$ to the level $t+1$ only if $p=2$ and $t=r-1$, where
$-1\equiv1\pmod{2^{r-t}}$. This proves \eqref{eq:shift-level-step}.

For $t\ge1$ we have $u_t=i_t$, and $B_t(k)$, $B_{t+1}(k)$ depend only on
$(i_t,j_t)$; they are constant on the half blocks of level $t$, on which the
sum of $k^{-2}$ over the integers prime to $p$ lies in $p^{t-v_p(12)}\Zp$ by
the proof of \cref{prop:dual-moving}. As in that proof,
\[
 \sum_{p\nmid k}\frac{B_0(k)}{k^2}\Bigl(1+\frac{az}k\Bigr)^{-2}\in p^{r-v_p(12)}\Zp[[T]] :
\]
the factor $(1+az/k)^{-2}$ is congruent to $1$ modulo $p^{r}$ and $B_0(k)$ is
integral, so it may be removed, and then
$B_0=B_r+\sum_{t<r}(B_t-B_{t+1})$ is summed level by level. Multiplication by
$(N+z)^2\in p^{2r}\Zp[T]$ gives $p^{3r-v_p(12)}\Zp[[T]]$.

\emph{Step 6.} Steps~4 and~5 prove \eqref{eq:dual-shift-each}. The weights have
denominators dividing $\mathsf n_\row$, which gives
\eqref{eq:dual-shift-all}; extraction of $T^2$, division by $p^{2\ell}$ and
Step~2 give \eqref{eq:dual-shift-jet}.
\end{proof}

\InsStmt
\begin{remark}[Indeterminate shift]\label{rem:shift-indeterminate}
In Steps~3--5 the shift $a$ enters only through the slopes $az$, $(1-a)z$,
$(1+a)z$, $2az$, $(2a-1)z$ and the scalar factor $2a-1$. If the functions
$\mathfrak B_a,\mathfrak C_a,\mathfrak V_a$ are defined by
\eqref{eq:BC-forms}--\eqref{eq:V-forms} with $a$ an indeterminate, these steps
apply verbatim over $\Zp[a]$ in place of $\Zp$: the products $P_d(cz)$ with
$c\in\Z[a]$ and their inverses are integral under the same conditions on
their lengths, and \eqref{eq:direct-U} holds for polynomials in any family of
variables. Hence \eqref{eq:dual-shift-each} holds in $\Zp[a][[T]]$. The
coefficient of $T^j$ of $S_{\row,a}(n;p^hT)$ is then a polynomial in $a$ of
degree at most $j$, because $a$ occurs only in the products $az$, $2az$.
\end{remark}

\subsection{Translated reflection for the remaining Cooper row}
\label{sec:dual-18}
The same device applies to $s_{18}$, with the reflected binomial coefficient of
\cref{prop:dual-s18} translated in three ways. For $a\in\{0,1,2\}$ write
\[
 u=2-3a,\qquad v=u-1=1-3a,\qquad (w_0,w_1,w_2)=\tfrac1{54}(5,-16,1) ,
\]
so that $u$ and $v$ never vanish. For integers $n\ge0$ and $c$ define
\[
 L_a(n,c;z)=u\binom{c+uz}{n+z}\bigg/\binom{uz}z
 =\frac{u\,\mathsf r_c(uz)}{\mathsf r_n(z)\,\mathsf r_{c-n}(vz)} ,
\]
and, with $\mathfrak B_a$ and $\mathcal K$ as above,
\begin{align*}
 I_a(n,k;z)&=(-1)^k \mathfrak B_a(n,k;z)\,\mathcal K_k(az)\,
                       \mathcal K_{n-k}((1-a)z),\\
 S_{18,a}(n;z)&=\sum_{k=0}^n I_a(n,k;z)\sum_{j=0}^1
                     L_a(n,2n-3k-j;z),\qquad
 S_{18}(n;z)=\sum_{a=0}^2 w_a S_{18,a}(n;z).
\end{align*}
Here $\mathcal K_{n-k}(t)=\cb(n-k+t)/\cb(t)$ also for $k>n$. These are the
factors of $T_{18}(x,\kappa)$ at $x=n+z$, $\kappa=k+az$, divided by their values
at $n=k=0$: indeed $2x-3\kappa-j=c+uz$ and $x-3\kappa-j=(c-n)+vz$ for
$c=2n-3k-j$. By \eqref{eq:shifted-factorial},
\begin{equation}\label{eq:L-forms}
\begin{aligned}
 c\ge n:\quad
 L_a(n,c;z)&=u\binom cn\frac{P_c(uz)}{P_n(z)P_{c-n}(vz)},\\
 0\le c<n:\quad
 L_a(n,c;z)&=uv(-1)^d z\,\frac{c!\,d!}{n!}\,
 \frac{P_c(uz)P_d(-vz)}{P_n(z)},\qquad d=n-c-1,\\
 c=-b-1<0:\quad
 L_a(n,c;z)&=v(-1)^n\binom{n+b}n
 \frac{P_{n+b}(-vz)}{P_n(z)P_b(-uz)}.
\end{aligned}
\end{equation}

\OrigStmt{6}
\begin{theorem}\label{thm:dual-18}
For every $n\ge0$, $S_{18}(n;z)\equiv U_n(z)\pmod{z^3}$ for the row $s_{18}$.
For every prime $p$, all $r,m\ge1$ and each $a$,
\begin{equation}\label{eq:dual-18-each}
 S_{18,a}(N;p^{r+\ell}T)-S_{18,a}(M;p^{r+\ell-1}T)\in p^{2r}\Zp[[T]] .
\end{equation}
Consequently
\begin{align}
 S_{18}(N;p^{r+\ell}T)-S_{18}(M;p^{r+\ell-1}T)
 &\in p^{2r-v_p(54)}\Zp[[T]],\label{eq:dual-18-all}\\
 p^{2r}J_{2,s_{18}}(N)-p^{2(r-1)}J_{2,s_{18}}(M)
 &\in p^{2r-v_p(54)-2\ell}\Zp.\label{eq:dual-18-jet}
\end{align}
\end{theorem}
\begin{proof}
\emph{Step 1: the recurrence modulo $z^3$.} Let
$T^\flat(x,\kappa)=\binom x\kappa\cb(\kappa)\cb(x-\kappa)\sum_{j=0}^1\binom{2x-3\kappa-j}x$,
so that $T_{18}(x,k)=(-1)^kT^\flat(x,k)$ for integers $k$. The ratios of
\cref{tab:dual-ratios} for $s_{18}$ satisfy
$T^\flat(x\pm1,\kappa)=R_{\pm1,0}T^\flat(x,\kappa)$ and
$T^\flat(x,\kappa+1)=-R_{0,1}T^\flat(x,\kappa)$. Hence the functions
$(-1)^kT^\flat(x,y+k)$, $k\ge0$, satisfy the hypotheses used in the proof of
\cref{lem:translated-telescoping}, and \eqref{eq:translated-telescoping}
holds for them with $Q=Q_{18}$. Fix $n\ge1$ and $a$, and restrict to the line
$(x,y)=(n+z,az)$, on which
\begin{gather*}
 u\,(-1)^kT^\flat(n'+z,k+az)=\mathsf N_a(z)\,I_a(n',k;z)\sum_{j=0}^1L_a(n',2n'-3k-j;z),\\
 \mathsf N_a(z)=\binom z{az}\cb(az)\cb((1-a)z)\binom{uz}z ,
\end{gather*}
for $n'\in\{n-1,n,n+1\}$ and $k\ge0$. The factor $\mathsf N_a(z)$ is
holomorphic with value $1$ at $z=0$, and all functions restrict to meromorphic
functions of $z$ because $u,v\ne0$: by \eqref{eq:L-forms} each $L_a$ is
regular at $z=0$. As in \eqref{eq:shift-recurrence-raw}, the quantity
\[
 (n+1+z)^3S_{18,a}(n+1;z)-\sP(n+z)S_{18,a}(n;z)+\sR(n+z)S_{18,a}(n-1;z)
\]
is a combination, with coefficients regular at $z=0$ and independent of $a$
modulo $z$, of the terms above the diagonal and of the two boundary terms.

Let $k>n'$. Then $\mathfrak B_a(n',k;z)=(1-a)\beta_{n',k}z+O(z^2)$ by
\eqref{eq:B-above}, and
$\mathcal K_{n'-k}((1-a)z)=\gamma_{k-n'}(1-a)z+O(z^2)$, where
$\cb(-i+t)=\gamma_it+O(t^2)$ is the simple zero of $\cb$ at $-i$. Moreover
$c=2n'-3k-j<0$, so by the third case of \eqref{eq:L-forms} the value of
$L_a(n',c;z)$ at $z=0$ is $v(-1)^{n'}\binom{n'+b}{n'}$. Hence every term above the
diagonal has the form $v(1-a)^2c_{n',k}z^2+O(z^3)$ with $c_{n',k}$ independent
of $a$. The denominator of $Q_{18}(x,\kappa)$ is
$(\kappa-x-1)^2(3\kappa-x-1)(2\kappa-x)$, which at $(n,n+2)$ equals
$(2n+5)(n+4)$; so the upper boundary term has the same form. At the lower
boundary, $Q_{18}(n+z,az)$ contains the factor $\kappa^2=a^2z^2$ and is
otherwise regular at $(n,0)$, since $n\ge1$; and at $k=0$ both values
$c=2n-j$ are at least $n$, so $I_a(n,0;0)\sum_jL_a(n,2n-j;0)
=u\,\cb(n)\bigl(\binom{2n}n+\binom{2n-1}n\bigr)$. The lower boundary term is
therefore $ua^2c'_nz^2+O(z^3)$ with $c'_n$ independent of $a$. Since
\[
 54\sum_a w_a\,u\,a^2=5\cdot2\cdot0+(-16)(-1)+1\cdot(-4)\cdot4=0,\qquad
 54\sum_a w_a\,v\,(1-a)^2=5+0+1\cdot(-5)=0,
\]
$S_{18}(n;z)$ satisfies \eqref{eq:Urec} modulo $z^3$ at every index at least
$2$.

\emph{Step 2: initial values.} For $n=0$, $I_a(0,0;z)=1$,
$L_a(0,0;z)=u$ and $L_a(0,-1;z)=v$ by \eqref{eq:L-forms}, so
$S_{18,a}(0;z)=u+v=3-6a$. The values of $54w_a(u+v)$ are $15,48,-9$, with sum
$54$; hence $S_{18}(0;z)=1$. For $n=1$, by
$\mathcal K_1(t)=2(1+2t)/(1+t)$ and \eqref{eq:L-forms}, the terms $k=0$ and
$k=1$ of $S_{18,a}(1;z)$ are
\begin{align*}
 &\frac{2u(1+2(1-a)z)(1+uz)}{(1+(1-a)z)^2}
       \left(1+\frac{2+uz}{1+vz}\right),\qquad
 \frac{2v(1+2az)(1-vz)}{(1+az)^2}
       \left(1+\frac{2-vz}{1-uz}\right).
\end{align*}
Expanding modulo $z^3$ for the three shifts gives
\[
\begin{array}{c|ccc}
 a&0&1&2\\\hline
 S_{18,a}(1;z)&18+24z-6z^2&-18-24z+6z^2&-54-72z+126z^2
\end{array}
\]
that is, $S_{18,a}(1;z)\equiv(u+v)\bigl(6+8z-2(3a^2-3a+1)z^2\bigr)$. Hence
$S_{18}(1;z)\equiv6+8z-\tfrac2{54}(15+48-9\cdot7)z^2=6+8z$, which is
$U_1(z)$ modulo $z^3$ for $s_{18}$. Induction gives the first assertion.

\emph{Step 3: integrality.} Let $n\ge1$, $h=\ell_p(n)$, $z=p^hT$. In
$S_{18,a}(n;z)$ we have $-n-1\le c\le2n$. In the first and third cases of
\eqref{eq:L-forms}, \cref{lem:carry-compensation} applies to
$\binom cnP_c(uz)$ and $\binom{n+b}nP_{n+b}(-vz)$, since $c-n\le n$ and
$b\le n$; in the second case all lengths are less than $n$ and $z\,c!\,d!/n!$
is integral by \cref{lem:dual-V}\,(i). Thus $L_a(n,c;z)\in\Zp[[T]]$. For
$0\le k\le N$, $s=\min(r,v_p(k))$ and $z=p^{r+\ell}T$,
\begin{equation}\label{eq:I-weight}
 I_a(N,k;z)\in p^{2(r-s)+v_p(2)}\Zp[[T]] :
\end{equation}
$\mathfrak B_a(N,k;z)\in\binom Nk\Zp[[T]]$ gives $r-s$ powers, and
$\mathcal K_k(az)\mathcal K_{N-k}((1-a)z)\in p^{r-s+v_p(2)}\Zp[[T]]$ by the
argument for the summands in the proof of \cref{thm:dual-central-all}, applied
to each of the two factors with the slopes $az$ and $(1-a)z$.

\emph{Step 4: comparison.} For $p\nmid k$, \eqref{eq:I-weight} and Step~3
give $p^{2r}\Zp[[T]]$. Let $k=pk'$ with $0\le k'\le M$. By
\eqref{eq:direct-pair}, \eqref{eq:P-separation} and \cref{lem:K-ratio},
\[
 I_a(N,k;z)=I_a(M,k';z/p)\,(1+\epsilon),\qquad \epsilon\in p^{3s-v_p(12)}\Zp[[T]] ;
\]
the sign $(-1)^{k-k'}$ of $\binom Nk$ cancels the change of $(-1)^k$. For the
last factor let $i=3k+j$. As in the proof of \cref{thm:dual-eta-all},
\[
 L_a(N,2N-i;z)=
 u\binom{2N}N\frac{P_{2N}(uz)}{P_N(z)P_N(vz)}
 \prod_{i'=0}^{i-1}\frac{N+vz-i'}{2N+uz-i'} .
\]
The first three factors compare with those at the level $M$ with precision
$3r-v_p(12)$, by \eqref{eq:direct-Jweak} and \eqref{eq:direct-U}. In the product
the indices divisible by $p$ reproduce the product at the lower level, and the
remaining indices give
$\Upsilon_-(N+vz,3k)/\Upsilon_-(2N+uz,3k)\in1+p^{r+2s-v_p(12)}\Zp[[T]]$. Hence
$L_a(N,2N-3k-j;z)=L_a(M,2M-3k'-j;z/p)(1+\epsilon')$ with
$\epsilon'\in p^{3s-v_p(12)}\Zp[[T]]$, the multiplier being holomorphic and
nonzero at $z=0$. By \eqref{eq:I-weight} at the level $M$, the difference of
the paired terms lies in
$p^{2(r-s)+v_p(2)+3s-v_p(12)}\Zp[[T]]=p^{2r+s-v_p(6)}\Zp[[T]]\subseteq p^{2r}\Zp[[T]]$.
This proves \eqref{eq:dual-18-each}; the weights have denominator $54$, which
gives \eqref{eq:dual-18-all}, and extraction of $T^2$ gives
\eqref{eq:dual-18-jet}.
\end{proof}

\AppStmt
\begin{remark}\label{rem:shift-18}
As in \cref{rem:shift-indeterminate}, Steps~3 and~4 hold with $a$ an
indeterminate, $u=2-3a$ and $v=1-3a$, over $\Zp[a]$, if $I_a$ and $L_a$ are
defined by \eqref{eq:BC-forms}, \eqref{eq:K-germ} and \eqref{eq:L-forms}. The
coefficient of $T^j$ of $S_{18,a}(n;p^hT)$ is a polynomial in $a$ of degree at
most $j+1$, the additional degree coming from the outer factors $u$, $v$ and
$uv$ in \eqref{eq:L-forms}.
\end{remark}
\section{Logarithmic moments at a vertex and vertical congruences}
\label{sec:vertex-transfer}

The choice of vertex matters for a logarithmic coefficient.  We first
give a criterion for moments attached to a specified vertex, then identify
the first moment with the normalized recurrence derivative in two cases.
The identification is an identity over $\Q$ and requires no congruence.

\subsection{A transfer theorem for all moments}
The next theorem is \cref{thm:D-descent}\,(iii) in a slightly more general form.
It compares, at the scales $N$ and $M$, the constant terms of powers of a
Laurent polynomial weighted by powers of the logarithm of its numerator. The
hypothesis is a divisibility property on a lattice, which is verified in the
next subsection for products of linear forms.

Let $p$ be odd and $\mathbf{x}=(x_1,\ldots,x_d)$. Write
$\mathbf{x}^{\mathbf a}=\prod_i x_i^{a_i}$,
$\mathbf{x}^p=(x_1^p,\ldots,x_d^p)$, and
$t(\mathbf a)=\min_i v_p(a_i)$ for $\mathbf a\ne\mathbf0$, with
$v_p(0)=+\infty$.  Let $\mathbb L\subseteq\Z^d$ be an additive subgroup.
Take $\mathbf u\in\mathbb L\cap\Z_{\ge0}^d$ nonzero,
$\epsilon_0\in\{1,-1\}$, and a power series
$\Theta\in\Zp[[\mathbf{x}]]$ supported on $\mathbb L$ with constant term $1$.
All series with negative exponents below have a finite lower bound in
each coordinate. Denote extraction of the constant monomial by $\CT$.
Set
\begin{align}
 \Lambda&=\epsilon_0\mathbf{x}^{-\mathbf u}\Theta,\qquad
 \Xi=\log \Theta,\qquad
 L=\Xi-\frac1p\Xi(\mathbf{x}^p), \label{eq:vertex-data}\\
 E_j(n)&=\CT\bigl(\Lambda^n \Xi^j\bigr)
 =\epsilon_0^n[\mathbf{x}^{n\mathbf u}]\Theta^n \Xi^j
 \qquad(n,j\in\Z_{\ge0}).\label{eq:vertex-moments}
\end{align}
Here $\Xi^0=1$ and $E=E_1$.  The logarithm is the formal expansion at
$\Theta=1$. In particular the monomial prefactor does not enter $\Xi$.
For each $i$, the Euler operator $\partial_i^*=x_i\partial/\partial x_i$
gives $\partial_i^*\Xi=(\partial_i^*\Theta)/\Theta\in\Zp[[\mathbf x]]$. Thus
\begin{equation}
 v_p([\mathbf{x}^{\mathbf a}]\Xi)\ge -t(\mathbf a)\qquad(\mathbf a\ne0).
 \label{eq:vertex-log-den}
\end{equation}
Also $\Theta^p/\Theta(\mathbf{x}^p)=1+pV$ with
$V\in\Zp[[\mathbf x]]$ of zero constant term, by reduction modulo $p$.
Consequently
\[
 L=\frac1p\log(1+pV)
   =\sum_{i\ge1}\frac{(-1)^{i-1}p^{i-1}}{i}V^i
   \in\Zp[[\mathbf x]],
\]
since $v_p(i)\le i-1$. These identities are coefficientwise finite.

\OrigStmt{1}
\begin{theorem}[Vertical transfer for vertex moments]
\label{thm:vertex-transfer}
Assume
\begin{equation}
 v_p([\mathbf{x}^{p\mathbf a}]L)\ge 1+t(\mathbf a)
 \quad\text{for all }\mathbf a\in
 (\mathbb L\cap\Z_{\ge0}^d)\setminus\{\mathbf0\}.
 \label{eq:vertex-grid}
\end{equation}
For $r,m\ge1$ put $q=p^r$, $N=qm$, $M=N/p$ and
$\ell=\lfloor\log_p(m\max_i u_i)\rfloor$. Then for every integer $j\ge0$,
\begin{equation}
 q^j E_j(N)-(q/p)^j E_j(M)\in p^{2r-j\ell}\Zp .
 \label{eq:vertex-all}
\end{equation}
The assertion includes nonpositive exponents, interpreted as fractional
ideals in $\Qp$.
\end{theorem}

\begin{proof}
Write $Y=(q/p)\Xi$ and use a superscript $\sigma$ for substitution
$\mathbf x\mapsto\mathbf x^p$. Since $\epsilon_0^p=\epsilon_0$,
\[
 \Lambda^N=(\Lambda^\sigma)^M\exp(NL),\qquad
 q\Xi=Y^\sigma+qL.
\]
The desired difference is therefore
\begin{equation}
 \CT\left((\Lambda^\sigma)^M
 \left\{\exp(NL)(Y^\sigma+qL)^j-(Y^\sigma)^j\right\}\right).
 \label{eq:vertex-moment-diff}
\end{equation}
In particular the unscaled first-moment difference is
\begin{equation}
 pE(N)-E(M)=
 \CT\left((\Lambda^\sigma)^M
 \left\{pL\exp(NL)+\Xi^\sigma(\exp(NL)-1)\right\}\right).
 \label{eq:vertex-difference}
\end{equation}

Only coefficients of $Y$ in the box
$0\le b_i\le Mu_i$ can occur in \eqref{eq:vertex-moment-diff}.
Indeed, after removing $\mathbf x^{-N\mathbf u}$ every other exponent is
nonnegative. For nonzero $\mathbf b$ in that box,
$p^{t(\mathbf b)}\le M\max_i u_i$, whence
$t(\mathbf b)\le r-1+\ell$. By \eqref{eq:vertex-log-den} these
coefficients of $Y$ have valuation at least $-\ell$, and those of
$Y^h$ in the same box have valuation at least $-h\ell$.

For the terms containing one copy of $L$ we need a finer estimate.
For $h\ge0$ and $0\ne\mathbf a\ge0$ put
$\tau_h(\mathbf a)=[\mathbf x^{-\mathbf a}]\Lambda^M Y^h$.
The coefficient vanishes if any $a_i>Mu_i$. Otherwise choose $i$ with
$v_p(a_i)=t(\mathbf a)$. Applying $\partial_i^*$ gives the exact equality
\begin{align*}
 -a_i \tau_h(\mathbf a)
 &= [\mathbf x^{-\mathbf a}]\,\Lambda^M
 \left( M(\partial_i^*\Xi-u_i)Y^h+
 h(q/p)(\partial_i^*\Xi)Y^{h-1}\right),
\end{align*}
where the second summand is omitted if $h=0$.
The first summand has valuation at least $r-1-h\ell$ and the second at
least $r-1-(h-1)\ell$.  All coefficient products still lie in the same
box after the monomial is removed. Division by $a_i$ yields
\begin{equation}
 v_p(\tau_h(\mathbf a))\ge r-1-t(\mathbf a)-h\ell .
 \label{eq:vertex-Euler-bound}
\end{equation}

In the expansion of \eqref{eq:vertex-moment-diff}, the term with no $L$
cancels. The two possible terms with precisely one $L$ have coefficients
$N$ and $jq$ and powers $h=j$ and $h=j-1$ of $Y^\sigma$,
respectively. The second term is absent when $j=0$. For each we use
\[
 \CT((\Lambda^M Y^h)^\sigma L)
 =\sum_{\substack{\mathbf a\in\mathbb L,\ \mathbf a\ge0\\
                   0<\sum_i a_i,\ a_i\le Mu_i}}
 \tau_h(\mathbf a)[\mathbf x^{p\mathbf a}]L .
\]
The support restriction follows from $\mathbf u\in\mathbb L$ and the support
of $\Theta$ and $\Xi$. The zero vector contributes nothing because $L(0)=0$.
Combining \eqref{eq:vertex-grid} and \eqref{eq:vertex-Euler-bound},
the valuation after multiplication by $N$ or $jq$ is at least
\[
 r+(r-1-t(\mathbf a)-h\ell)+(1+t(\mathbf a))=2r-h\ell
 \ge 2r-j\ell .
\]

For the remaining terms, take $a$ copies of $L$ from the exponential
and $b$ from the binomial, where $0\le b\le j$ and $a+b\ge2$.
The numerical coefficient is $\binom jb N^a q^b/a!$. Its valuation
is at least $(a+b)r-v_p(a!)\ge2r$. Indeed, $v_p(a!)=0$ if $a\le2$,
and for $a\ge3$ the count of multiples of $p^k$ in $a!$ gives
$v_p(a!)=\sum_{k\ge1}\lfloor a/p^k\rfloor<a/(p-1)$, hence
$v_p(a!)\le a-2$ and $ar-v_p(a!)\ge ar-(a-2)=2r+(a-2)(r-1)\ge2r$.
The remaining factors are integral except possibly
$(Y^\sigma)^{j-b}$, which costs at most $(j-b)\ell$. This proves
\eqref{eq:vertex-all}.
\end{proof}

\subsection{Divisibility on the grid for products of linear forms}
The hypothesis of \cref{thm:vertex-transfer} is now verified for polynomials
that split into linear forms whose power sums are invariant under the
Frobenius substitution.

Recall that $v_p(3)=\mathbf1_{p=3}$ and that $p$ is odd, so $v_p(12)=v_p(3)$. For
integers $c_1\ge c_2\ge0$ both divisible by $p^t$, \eqref{eq:direct-Jweak} with
$s=t+1$, $a=pc_1$ and $b=pc_2$ gives
\begin{equation}
 \frac{\binom{pc_1}{pc_2}}{\binom{c_1}{c_2}}
 \in1+p^{3(t+1)-v_p(3)}\Zp .
 \label{eq:vertex-binomial}
\end{equation}

For $\mathbf a\in\Z_{\ge0}^d\setminus\{\mathbf0\}$ let
$|\mathbf a|=\sum_i a_i$, $t=t(\mathbf a)$, and
$C(\mathbf a)=|\mathbf a|!/\prod_i a_i!$.
Writing the multinomial as a product of binomials with all arguments
divisible by $p^t$ in \eqref{eq:vertex-binomial}, we have
\[
 C(p\mathbf a)/C(\mathbf a)\in1+p^{3(t+1)-v_p(3)}\Zp .
\]
For $i$ with $v_p(a_i)=t$, the number
$a_i C(\mathbf a)/|\mathbf a|$ is an integer, since it is the multinomial
with $a_i$ decreased by one. It follows that
\begin{equation}
 v_p\left(\frac{C(p\mathbf a)-C(\mathbf a)}{p|\mathbf a|}\right)
 \ge 3(t+1)-v_p(3)-1-t=2+2t-v_p(3) .
 \label{eq:vertex-multinom}
\end{equation}

For clarity, if $\Theta=\prod_{\nu}(1+\sum_i b_{\nu i}x_i)$ is a finite
product in a characteristic-zero extension, put
$\mathsf p(\mathbf a)=\sum_\nu\prod_i b_{\nu i}^{a_i}$, with $0^0=1$.
The multinomial theorem gives
\[
 [\mathbf x^{\mathbf a}]\Xi
 =(-1)^{|\mathbf a|-1}\mathsf p(\mathbf a)\frac{C(\mathbf a)}{|\mathbf a|}.
\]
Whenever $\mathsf p(p\mathbf a)=\mathsf p(\mathbf a)\in\Zp$, oddness of $p$ gives
\begin{equation}
 [\mathbf x^{p\mathbf a}]L
 =(-1)^{|\mathbf a|-1} \mathsf p(\mathbf a)
   \frac{C(p\mathbf a)-C(\mathbf a)}{p|\mathbf a|}.
 \label{eq:vertex-linear}
\end{equation}
It suffices that the equality of the two power sums hold on the support
subgroup used in \eqref{eq:vertex-grid}. The formulas also apply after
a substitution $x_i\mapsto x_i^e$ with $p\nmid e$. In that case a
coefficient at $p\mathbf a$ vanishes unless $e\mid a_i$ for all $i$,
and $t(\mathbf a/e)=t(\mathbf a)$ on the support.

\InsStmt
\begin{corollary}[Products of linear forms]\label{cor:vertex-linear-forms}
Let $p$ be odd and let $\Theta\in\Zp[\mathbf x]$ have constant term $1$ and
factor over a finite extension of $\Qp$ as
$\Theta=\prod_\nu(1+\sum_ib_{\nu i}x_i)$ with integral $b_{\nu i}$. Let
$\mathbb L\subseteq\Z^d$ be a subgroup containing the support of $\Theta$ such
that $\mathsf p(p\mathbf a)=\mathsf p(\mathbf a)$ for all
$\mathbf a\in\mathbb L\cap\Z_{\ge0}^d$. Then
\[
 v_p([\mathbf x^{p\mathbf a}]L)\ge2+2t(\mathbf a)-v_p(3)\ge1+t(\mathbf a)
 \qquad(\mathbf a\in(\mathbb L\cap\Z_{\ge0}^d)\setminus\{\mathbf0\}),
\]
so that \eqref{eq:vertex-grid} holds, and \eqref{eq:vertex-all} holds for every
nonzero $\mathbf u\in\mathbb L\cap\Z_{\ge0}^d$ and either sign $\epsilon_0$.
This is \cref{thm:D-descent}\,(iii).
\end{corollary}
\begin{proof}
The number $\mathsf p(\mathbf a)$ lies in $\Qp$, because it is a rational
multiple of a coefficient of $\Xi$, and it is integral over $\Zp$; hence
$\mathsf p(\mathbf a)\in\Zp$. The bound follows from
\eqref{eq:vertex-linear} and \eqref{eq:vertex-multinom}, and
$2+2t-v_p(3)\ge1+t$. Now apply \cref{thm:vertex-transfer}.
\end{proof}

\subsection{Identification of the derivatives for the two complements}
The rows $\rB$ and $\rF$ are constant terms of powers of Laurent polynomials
whose numerators split into linear forms. Their logarithmic columns are
identified with first logarithmic moments at a vertex by an exact divergence
identity.

In two variables use $\mathbf u=(1,1)$, $\epsilon_0=-1$, and
\begin{align}
 \Theta_\rB&=1+x^3+y^3-3xy,\nonumber\\
 \Theta_\rF&=(1+x+y)\bigl((1+x+y)^2-4(x+y+xy)\bigr).
 \label{eq:vertex-BF-polys}
\end{align}
For either subscript $\row\in\{\rB,\rF\}$ write $\Lambda_\row=-\Theta_\row/(xy)$.
The logarithmic moments are always taken at the vertex with
constant monomial $1$ in $\Theta_\row$.

\OrigStmt{2}
\begin{lemma}[Canonical first moments]
\label{lem:vertex-BF}
For $\row\in\{\rB,\rF\}$ and every $n\ge0$,
\[
 A_\row(n)=\CT\Lambda_\row^n,\qquad
 D_\row(n)=\CT\bigl(\Lambda_\row^n\log \Theta_\row\bigr) .
\]
\end{lemma}

\begin{proof}
Work over $\Q[\xi]/(\xi^2)$, and for a power series $\Theta$ with constant term
$1$ and an integer $n$ put $\Theta^{n+\xi}=\Theta^n(1+\xi\log \Theta)$. The
assertion is that
\begin{equation}\label{eq:vertex-goal}
 \mathsf v_n:=(-1)^n[x^ny^n]\Theta_\row^{n+\xi}=\CT\bigl(\Lambda_\row^n\Theta_\row^{\xi}\bigr)
 \quad\text{equals}\quad U_n(\xi)=A_\row(n)+D_\row(n)\xi .
\end{equation}

\emph{Step 1: a complementary source.} Write
$\Theta_\row=\Phi_\row-\kappa_\row xy$ with
\[
 \Phi_\rB=1+x^3+y^3,\quad \kappa_\rB=3,\qquad
 \Phi_\rF=(1-x-y)(1+x-y)(1-x+y),\quad \kappa_\rF=8 .
\]
For $\rF$ this follows from \eqref{eq:vertex-BF-polys}: with $s=x+y$ both
$\Theta_\rF$ and $\Phi_\rF-8xy$ are equal to $(1+s)(1-s)^2-4xy(1+s)$. Put
$\mathsf u_n=[x^ny^n]\Phi_\row^{n+\xi}$ and $\mathsf u_n=\mathsf v_n=0$ for $n<0$.
The binomial series
$(\Phi-\kappa xy)^{n+\xi}=\sum_{l\ge0}\binom{n+\xi}l(-\kappa xy)^l\Phi^{n-l+\xi}$
gives
\begin{equation}
 \mathsf v_n=\sum_{j=0}^n(-1)^j \kappa_\row^{n-j}
              \binom{n+\xi}{n-j}\mathsf u_j .
 \label{eq:vertex-complement}
\end{equation}
For a variable $z$ put $h=1-\kappa_\row z$, $w=-z/h$,
$\mathsf U(w)=\sum_{n\ge0}\mathsf u_n w^n$ and
$\mathsf V(z)=\sum_{n\ge0}\mathsf v_n z^n$. Summing \eqref{eq:vertex-complement}
over $n=j+l$ at fixed $j$, by
$\sum_{l\ge0}\binom{j+l+\xi}{l}(\kappa z)^l=h^{-1-j-\xi}$, we get
\begin{equation}\label{eq:vertex-pullback}
 \mathsf V(z)=h^{-1-\xi}\,\mathsf U(w).
\end{equation}

\emph{Step 2: the source for $\rB$.} Only the coefficients $\mathsf u_{3k}$ are
nonzero, and the multinomial theorem gives
\[
 \mathsf u_{3k}=\frac{\prod_{i=0}^{2k-1}(3k+\xi-i)}{(k!)^2},\qquad
 \frac{\mathsf u_{3k}}{\mathsf u_{3k-3}}
 =\frac{(3k+\xi)(3k+\xi-1)(3k+\xi-2)}{k^2(k+\xi)}\quad(k\ge1).
\]
Since $(3k+\xi)^3=27k^2(k+\xi)$ in the dual numbers and $3k+\xi$ is a unit,
$(3k+\xi)^2\mathsf u_{3k}=27(3k+\xi-1)(3k+\xi-2)\mathsf u_{3k-3}$. With
$\vartheta_w=w\,d/dw+\xi$, so that $\vartheta_ww^n=(n+\xi)w^n$, this reads
\begin{equation}
 \bigl(\vartheta_w^2-27w^3(\vartheta_w+1)(\vartheta_w+2)\bigr)\mathsf U=0 ;
 \label{eq:vertex-source-B}
\end{equation}
the coefficient of $w^0$ is $\xi^2\mathsf u_0=0$.

\emph{Step 3: the source for $\rF$.} Take homogeneous variables
$x_1,x_2,x_3$ and set
\[
 X=x_1x_2x_3,\qquad
 \Phi^{\natural}=\prod_{i=1}^3(2x_i-x_1-x_2-x_3),\qquad \Omega=\Phi^{\natural}/X,
\]
so that $\Phi^{\natural}(x,y,1)=\Phi_\rF(x,y)$. For an indeterminate $v$ and
each permutation $(i,j,k)$ of $(1,2,3)$ put
\begin{align*}
 Q_i=\frac{x_1+x_2+x_3}{6X}
 \bigl(&2(v+1)x_i^2-(5v+3)x_i(x_j+x_k)\\
       &-(v+1)(x_j^2+x_k^2)+(10v+6)x_jx_k\bigr).
\end{align*}
The expression is symmetric in $j,k$, and $\sum_i Q_i=0$: the coefficients
of $x_1^2$ and of $x_1x_2$ in the sum of the three brackets are
$2(v+1)-2(v+1)=0$ and $-2(5v+3)+(10v+6)=0$. With
$\partial_i^*=x_i\partial/\partial x_i$ we claim
\begin{equation}
 \Omega\sum_i\partial_i^*Q_i+v\sum_i Q_i\partial_i^*\Omega
 =(v+1)^2\Omega^2-(7v(v+1)+2)\Omega-8v^2.
 \label{eq:vertex-cert}
\end{equation}
Write $Q_i=Q_{i,0}+vQ_{i,1}$. By
$\Phi^{\natural}=(x_1+x_2+x_3)^3-4(x_1+x_2+x_3)\sum_{i<j}x_i x_j+8X$,
expansion of the Laurent polynomials gives
\begin{align*}
 \sum_i\partial_i^*Q_{i,0}&=\Omega-2,\\
 \Omega\sum_i\partial_i^*Q_{i,1}+\sum_i Q_{i,0}\partial_i^*\Omega&=2\Omega^2-7\Omega,\\
 \sum_iQ_{i,1}\partial_i^*\Omega&=\Omega^2-7\Omega-8,
\end{align*}
After multiplication of the first line by $\Omega$, these are the
coefficients of $v^0$, $v^1$ and $v^2$ on the two sides of
\eqref{eq:vertex-cert}.

Now let $n\ge1$ and $v=n-1+\xi$, and set $x_3=1$, $(x_1,x_2)=(x,y)$. The
functions $Q_i$ and $\Omega$ are homogeneous of degree zero, so by Euler's
relation $\partial_3^*=-\partial_1^*-\partial_2^*$ on them after
dehomogenization, and $\Omega=\Phi_\rF/(xy)$ gives
$\partial_i^*\Phi_\rF/\Phi_\rF=\partial_i^*\Omega/\Omega+1$ for $i=1,2$. Hence
$\partial_i^*(\Omega^{n-1}\Phi_\rF^\xi)
=\Omega^{n-1}\Phi_\rF^\xi\,(v\,\partial_i^*\Omega/\Omega+\xi)$, and
\[
 \sum_{i=1}^2\partial_i^*
 \left(\Omega^{n-1}\Phi_\rF^\xi(Q_i-Q_3)\right)
 =\Omega^{n-1}\Phi_\rF^\xi
 \left(\sum_{i=1}^3\partial_i^*Q_i+
 v\sum_{i=1}^3Q_i\frac{\partial_i^*\Omega}{\Omega}
 +\xi(Q_1+Q_2-2Q_3)\right).
\]
The left-hand side is a sum of Euler derivatives of Laurent series and has
constant term zero. In the last term the factor $\xi$ allows us to replace
$\Phi_\rF^\xi$ by $1$ and $v$ by $n-1$; the three numbers
$\CT(\Omega^{n-1}Q_i|_{v=n-1})$ are equal, because $\Omega$ is symmetric, a
permutation of the variables permutes the $Q_i$, and the constant term of a
function of degree zero is the same before and after setting $x_3=1$. Hence
the last term has constant term zero. Inserting \eqref{eq:vertex-cert} and
$\CT(\Omega^n\Phi_\rF^\xi)=\mathsf u_n$ we obtain
\[
 (n+\xi)^2\mathsf u_n-
 \bigl(7(n-1+\xi)(n+\xi)+2\bigr)\mathsf u_{n-1}
 -8(n-1+\xi)^2\mathsf u_{n-2}=0\qquad(n\ge1),
\]
where for $n=1$ the last coefficient is $8\xi^2=0$. Equivalently
\begin{equation}
 \bigl(\vartheta_w^2-w(7\vartheta_w^2+7\vartheta_w+2)-8w^2(\vartheta_w+1)^2\bigr)\mathsf U=0 .
 \label{eq:vertex-source-F}
\end{equation}

\emph{Step 4: pullback.} Put $\vartheta=z\,d/dz+\xi$, $b_0=\kappa_\row z$, so
that $h=1-b_0$, and $\mathsf G=h\vartheta-b_0$. Since
$(z/w)\,dw/dz=1/h$, we have $w\,d/dw=h\,z\,d/dz$, and for every series $g(z)$
\[
 \vartheta_w\bigl(h^{1+\xi}g\bigr)
 =h^{1+\xi}\bigl(h\,z g'+\xi g-(1+\xi)b_0g\bigr)=h^{1+\xi}\,\mathsf Gg .
\]
By \eqref{eq:vertex-pullback}, $\mathsf U(w)=h^{1+\xi}\mathsf V(z)$, so every
polynomial in $\vartheta_w$ applied to $\mathsf U$ is $h^{1+\xi}$ times the
same polynomial in $\mathsf G$ applied to $\mathsf V$. The commutation rules
$\vartheta h=h\vartheta-b_0$ and $\vartheta b_0=b_0\vartheta+b_0$ give
\begin{align*}
 \mathsf G^2&=h^2\vartheta^2-3hb_0 \vartheta+2b_0^2-b_0,\\
 (\mathsf G+1)(\mathsf G+2)&=h^2(\vartheta+1)(\vartheta+2),\\
 (\mathsf G+1)^2&=h^2\vartheta^2+(2h^2-hb_0)\vartheta+h^2-hb_0.
\end{align*}
With $w=-z/h$, equations \eqref{eq:vertex-source-B} and
\eqref{eq:vertex-source-F}, multiplied by $h$, become
\[
 \bigl(h\mathsf G^2+27z^3(\vartheta+1)(\vartheta+2)\bigr)\mathsf V=0,\qquad
 \bigl(h\mathsf G^2+z(7\mathsf G^2+7\mathsf G+2)-8z^2(\mathsf G+1)^2/h\bigr)\mathsf V=0 .
\]
Substituting the three operator formulas, with $h=1-3z$ and $h=1-8z$
respectively, gives the following coefficients, the powers of $\vartheta$
standing on the right.
\[
\begin{array}{c|rrr}
 \text{Row} & \vartheta^2 & \vartheta & 1\\ \hline
 \rB &1-9z+27z^2&-9z+54z^2&-3z+27z^2\\
 \rF &1-17z+72z^2&-17z+144z^2&-6z+72z^2
\end{array}
\]
For instance, for $\rB$ the three coefficients are
$h^3+27z^3$, $-3h^2b_0+81z^3$ and $h(2b_0^2-b_0)+54z^3$. In both rows the
operator is $\vartheta^2-z(\pa \vartheta^2+\pa \vartheta+\pb)+\pc z^2(\vartheta+1)^2$
with the parameters of \cref{tab:rows}. Its coefficient of $z^n$ applied to
$\mathsf V$ is
\[
 (n+\xi)^2\mathsf v_n-\sP(n-1+\xi)\mathsf v_{n-1}+\sR(n-1+\xi)\mathsf v_{n-2}=0
 \qquad(n\ge1),
\]
which is \eqref{eq:Urec} at $T=\xi$. Since $\mathsf v_0=1=U_0$ and $(n+\xi)^2$
is invertible for $n\ge1$, induction gives \eqref{eq:vertex-goal}.
\end{proof}

\OrigStmt{3}
\begin{corollary}[Vertical logarithmic congruence for $\rB$ and $\rF$]
\label{cor:vertex-BF}
For $\row=\rB,\rF$, every odd prime $p$, and all $r,m\ge1$,
\[
 p^rD_\row(p^r m)-p^{r-1}D_\row(p^{r-1}m)
 \in p^{2r-\lfloor\log_p m\rfloor}\Zp .
\]
In particular the radial congruence holds with exponent $2r$ for
$1\le m<p$.
\end{corollary}

\begin{proof}
For $\rB$ take
$\mathbb L=\{(i,j)\in\Z^2:i\equiv j\pmod3\}$.
It contains $(1,1)$ and the support of $\Theta_\rB$. If $\omega$ is a primitive
cube root of unity then
\[
 \Theta_\rB=\prod_{\nu=0}^2(1+\omega^\nu x+\omega^{-\nu}y).
\]
For $(i,j)\in\mathbb L$ the power sums for $(i,j)$ and $(pi,pj)$ are
both $3$, including when $p=3$. Thus \eqref{eq:vertex-linear} applies
on precisely the subgroup required in \eqref{eq:vertex-grid}.
For $\rF$ take $\mathbb L=\Z^2$ and substitute $x=u^2,\ y=v^2$. Then
\[
 \Theta_\rF(u^2,v^2)=(1+u^2+v^2)
 \prod_{\alpha,\beta\in\{\pm1\}}(1+\alpha u+\beta v).
\]
Taking logarithms and extracting the coefficient of $u^{2a_1}v^{2a_2}$ gives, for
$\mathbf a=(a_1,a_2)\ne\mathbf0$ and $\Xi=\log\Theta_\rF$,
\[
 [\mathbf x^{\mathbf a}]\Xi=(-1)^{|\mathbf a|-1}\frac{C(\mathbf a)}{|\mathbf a|}
 -4\,\frac{C(2\mathbf a)}{2|\mathbf a|},
\]
because $\sum_{\alpha,\beta}\alpha^{2a_1}\beta^{2a_2}=4$ and
$(-1)^{2|\mathbf a|-1}=-1$. Since $p$ is odd, the definition
\eqref{eq:vertex-data} of $L$ gives
\[
 [\mathbf x^{p\mathbf a}]L=(-1)^{|\mathbf a|-1}
 \frac{C(p\mathbf a)-C(\mathbf a)}{p|\mathbf a|}
 -4\,\frac{C(2p\mathbf a)-C(2\mathbf a)}{2p|\mathbf a|} .
\]
By \eqref{eq:vertex-multinom}, applied to $\mathbf a$ and to $2\mathbf a$, where
$t(2\mathbf a)=t(\mathbf a)$, both terms have valuation at least
$2+2t(\mathbf a)-v_p(3)$.
Consequently \eqref{eq:vertex-multinom} and \eqref{eq:vertex-linear}
give in both cases, for $\mathbf a\in\mathbb L\setminus\{0\}$ nonnegative,
\begin{equation}
 v_p([\mathbf x^{p\mathbf a}]L)\ge 2+2t(\mathbf a)-v_p(3) .
 \label{eq:vertex-BF-strong}
\end{equation}
Since $2+2t-v_p(3)\ge1+t$,
the hypotheses of \cref{thm:vertex-transfer} hold.
Apply that theorem at $j=1$ and use \cref{lem:vertex-BF}.
\end{proof}

The same argument gives \eqref{eq:vertex-all} for every $j$ for these
models. The proof identifies only $E_0$ and $E_1$ with the recurrence
data. At higher orders the extra term in the divergence calculation
need no longer vanish.

\subsection{The same moments at the prime two}
\label{sec:vertex-two}
At $p=2$ the argument of \cref{thm:vertex-transfer} loses one power of two. The
resulting bound is recorded here and is sharpened in \cref{sec:dyadic-BF}.

\OrigStmt{4}
\begin{corollary}\label{cor:vertex-two}
For the two models $\rB,\rF$ of \eqref{eq:vertex-BF-polys}, let $r,m\ge1$,
$N=2^rm$, $M=N/2$ and $\ell=\lfloor\log_2 m\rfloor$. Then for $j\ge0$
\[
 2^{rj}E_j(N)-2^{(r-1)j}E_j(M)
 \in 2^{2r-1-j\ell}\mathbb Z_2 .
\]
In particular $2^rD_\row(N)-2^{r-1}D_\row(M)$ has valuation at least
$2r-1-\ell$ for $\row=\rB,\rF$.
\end{corollary}
\begin{proof}
Define $\Xi,L$ by \eqref{eq:vertex-data} at $p=2$. The formal logarithm
still gives $L\in\mathbb Z_2[[x,y]]$ because $i-1-v_2(i)\ge0$ for
$i\ge1$. We first show
\begin{equation}\label{eq:vertex-two-grid}
 v_2([\mathbf x^{2\mathbf a}]L)\ge t(\mathbf a)
 \qquad (0\ne\mathbf a\in\Z_{\ge0}^2).
\end{equation}
Integrality settles $t=t(\mathbf a)=0$. For $t\ge1$ put $D_0=a_1+a_2$.
The sum $D_0$ is even, so the logarithmic signs for $D_0$ and $2D_0$
coincide. By \eqref{eq:direct-Jweak} with $s=t+1$,
\[
 \frac{C(2\mathbf a)}{C(\mathbf a)}
 \in 1+2^{3(t+1)-2}\mathbb Z_2 .
\]
As in \eqref{eq:vertex-multinom},
$v_2(C(\mathbf a)/D_0)\ge-t$, so the difference of the two
multinomials divided by $2D_0$ has valuation at least $2t$.
For $\rB$ the power sums in \eqref{eq:vertex-linear} agree because
$3\mid a_1-a_2$ if and only if $3\mid2(a_1-a_2)$. Hence that same
coefficient formula applies. For $\rF$, the substitution $(x,y)=(u^2,v^2)$
sends the coefficient sought to the one at $4\mathbf a$ in the
new variables, since the substitution commutes with squaring.
The factor $1+u^2+v^2$ contributes exactly the comparison at
$\mathbf a$ for $1+x+y$. For each factor $1+\alpha u+\beta v$ the
comparison is at $2\mathbf a$, whose coordinates are even. Thus the
powers of the signs agree and the valuation is at least $2(t+1)$.
This proves \eqref{eq:vertex-two-grid} without inverting the substitution
on any other coefficient.

Put $q=2^r$, $Y=(q/2)\Xi$ and write $\sigma$ for squaring the variables.
The minus sign in $\Lambda=-\Theta/(xy)$ gives
$\Lambda^N=(-1)^M(\Lambda^\sigma)^M\exp(NL)$.
Hence the difference in the statement is $(-1)^M$ times
\eqref{eq:vertex-moment-diff}, plus
\[
 \bigl((-1)^M-1\bigr)\CT(\Lambda^M Y^j).
\]
This extra term is zero for even $M$. For odd $M$ we have $r=1$,
and the box bound for $Y$ in the proof of \cref{thm:vertex-transfer}
gives valuation at least $1-j\ell$ for that term.

In \eqref{eq:vertex-moment-diff} only indices at most $N$ in each
coordinate occur after removing $(xy)^{-N}$. In particular $L$ has
zero constant term, so the exponential truncates there after degree
$2N$ in $L$. For $Y^\sigma$ only indices of $Y$ up to $M$ in each
coordinate are needed. Thus \eqref{eq:vertex-Euler-bound} applies
unchanged. The terms linear in $L$ have valuation at least
$r+(r-1-t-h\ell)+t=2r-1-h\ell$ by \eqref{eq:vertex-two-grid},
where $h=j$ or $j-1$ as before. For $a+b\ge2$ the numerical coefficient
has valuation at least $(a+b)r-v_2(a!)\ge2r-1$, using
$v_2(a!)\le a-1$ when $a\ge1$ and $v_2(0!)=0$. This proves the
claim after allowing the loss $(j-b)\ell$ from $Y^{j-b}$.
The first moment is identified by \cref{lem:vertex-BF}.
\end{proof}

\section{Two Cartier coefficients for the four type I rows with exponent two}
\label{sec:ghostscalar}

For the rows $\rB,\rC,\rE,\rF$ and $p\ge5$ the vertical congruences have the
exponent $2r$ when $m<p$ (\cref{thm:direct-poly,cor:vertex-BF}). The present
section computes the term of order $p^{2r}$. It is governed by two numbers
attached to the row and the prime: the constant
$u_p=(A(p)-A(1))/p^2\bmod p$ and the value $\chi\equiv A(p-1)\pmod p$ of a
quadratic character. The outcome is \cref{thm:E-defect}: the root law
\eqref{eq:ghost-root}, its extension to every depth and to every logarithmic
moment (\cref{thm:bf-leading-character,thm:ce-moment-extension}), and the
sharpness of the loss $\ell$ (\cref{cor:bf-sharp-all}). The polynomial
refinement of \cref{thm:vertex-polynomial} is then used at the primes $2$ and
$3$, where it gives the exact exceptions of \cref{cor:dyadic-BF-derivative} and
the additional power of $3$ of \cref{prop:ternary-four}. For the scalar
sequences at depth one, closed forms of $u_p$ are available for $\rC$ and $\rF$
in \cite[Theorem~2.2]{Liu2024Bernoulli} and \cite[Theorem~1.4]{MaoFranel2023};
the statements below concern all depths, the logarithmic column and all
moments, and do not use those closed forms.

\subsection*{The Cartier operator}
Let $p$ be a prime. All Laurent series in $x,y$ below have exponents bounded
below in each coordinate, so that products are defined. For such a series
$P=\sum_{i,j}b_{ij}x^iy^j$ put
\[
 P^\sigma=P(x^p,y^p),\qquad
 \mathcal C(P)=\sum_{i,j}b_{pi,pj}\,x^iy^j .
\]
The operator $\mathcal C$ keeps the monomials whose two exponents are divisible
by $p$ and divides these exponents by $p$. A monomial
$x^{pa+i}y^{pb+j}$ has both exponents divisible by $p$ exactly when
$x^iy^j$ has, and then $(pa+i)/p=a+i/p$ and $(pb+j)/p=b+j/p$. Hence, for all
$P,R$,
\begin{equation}\label{eq:cartier-rules}
 \mathcal C(P^\sigma R)=P\,\mathcal C(R),\qquad
 \CT\,\mathcal C(R)=\CT R,\qquad
 \CT(P^\sigma R)=\CT\bigl(P\,\mathcal C(R)\bigr).
\end{equation}
The third rule follows from the first two. The operator is additive and maps
series with coefficients in $p^c\Zp$ to such series, so it preserves
coefficientwise congruences. If $P$ has coefficients in $\Zp$, then
\begin{equation}\label{eq:frobenius-cong}
 P^{p^R}\equiv P^{\sigma^R}\pmod p\qquad(R\ge0),
\end{equation}
by induction on $R$ from the case $R=1$, which is the multinomial theorem
together with $b^p\equiv b\pmod p$ for $b\in\Zp$. Over the ring of integers
$\mathfrak o$ of an unramified extension of $\Qp$ the same holds after
the Frobenius automorphism is applied to the coefficients on the right.

\subsection*{The four models}
The rows $\rB,\rF$ are treated with the polynomials of
\eqref{eq:vertex-BF-polys}. For $\rC,\rE$ we use two further polynomials with
constant term $1$. Put $\mathsf f(x,y)=1+x+y-xy$ and
\begin{equation}\label{eq:four-models}
\begin{aligned}
 \Theta_\rB&=1+x^3+y^3-3xy, &\epsilon_0&=-1,\\
 \Theta_\rF&=(1+x+y)\bigl((1+x+y)^2-4(x+y+xy)\bigr), &\epsilon_0&=-1,\\
 \Theta_\rC&=(1+x+xy)(1+y+xy), &\epsilon_0&=1,\\
 \Theta_\rE&=(1-xy)^2-(x+y)^2=\mathsf f(x,y)\,\mathsf f(-x,-y), &\epsilon_0&=-1,
\end{aligned}
\qquad \Lambda_\row=\epsilon_0\,\frac{\Theta_\row}{xy}.
\end{equation}
These are the data \eqref{eq:vertex-data} with $d=2$, $\mathbf u=(1,1)$, and
with $\mathbb L=\{(i,j):i\equiv j\bmod 3\}$ for $\rB$ and $\mathbb L=\Z^2$ for
the other three rows. Multiplying out,
\begin{equation}\label{eq:four-expanded}
\begin{aligned}
 \Theta_\rF&=1-x-y-x^2-y^2-6xy+x^3+y^3-x^2y-xy^2,\\
 \Theta_\rC&=1+x+y+3xy+x^2y+xy^2+x^2y^2,\qquad
 \Theta_\rE=1-x^2-y^2-4xy+x^2y^2,
\end{aligned}
\end{equation}
and therefore
\begin{equation}\label{eq:four-laurent}
\begin{aligned}
 \Lambda_\rB&=3-\frac1{xy}-\frac{x^2}y-\frac{y^2}x,&
 \Lambda_\rC&=3+\frac1{xy}+\frac1x+\frac1y+x+y+xy,\\
 \Lambda_\rE&=4-\frac1{xy}+\frac xy+\frac yx-xy,&
 \Lambda_\rF&=6-\frac1{xy}+\frac1x+\frac1y+\frac xy+\frac yx+x+y
              -\frac{x^2}y-\frac{y^2}x .
\end{aligned}
\end{equation}
Up to the monomial substitutions $(x,y)\mapsto(x,xy)$ for $\rC$ and
$(x,y)\mapsto(x^2,y^2)$ for $\rF$, which do not change constant terms, these
are the Laurent polynomials of \cite[Proposition~3.3, p.~648]{Gorodetsky2023}.
We verify directly that $A_\row(n)=\CT\Lambda_\row^n$. For $\rB,\rF$ this is
\cref{lem:vertex-BF}. For $\rC$, the multinomial theorem gives
\[
 (1+x+xy)^n=\sum_{a+b+c=n}\binom n{a,b,c}x^{b+c}y^{c},\qquad
 (1+y+xy)^n=\sum_{a'+b'+c'=n}\binom n{a',b',c'}x^{c'}y^{b'+c'} ,
\]
where $a,a'$ count the factors contributing $1$. The product of two terms
is a multiple of $x^ny^n$ exactly when $b+c+c'=n=c+b'+c'$, that is, when
$c'=a$ and $b'=b$, and then $a'=c$. Hence
\begin{equation}\label{eq:ce-C-sum}
 \CT\Lambda_\rC^n=\sum_{a+b+c=n}\binom n{a,b,c}^2
 =\sum_{k=0}^n\binom nk^2\sum_{b=0}^k\binom kb^2
 =\sum_{k=0}^n\binom nk^2\cb(k)=A_\rC(n),
\end{equation}
where $k=b+c$ and $\binom n{a,b,c}=\binom nk\binom kb$. For $\rE$ put
$s_1=x/y$ and $s_2=-xy$. The exponent map $(i,j)\mapsto(i+j,j-i)$ of the
substitution $s_1^is_2^j=(-1)^jx^{i+j}y^{j-i}$ is injective, so the constant
term in $x,y$ of a Laurent polynomial in $s_1,s_2$ is its constant term in
$s_1,s_2$. From \eqref{eq:four-laurent},
$\Lambda_\rE=(2+s_1+s_1^{-1})+(2+s_2+s_2^{-1})$, and
$\CT(2+s+s^{-1})^k=\CT\bigl(s^{-k}(1+s)^{2k}\bigr)=\cb(k)$. Therefore
\[
 \CT\Lambda_\rE^n=\sum_{k=0}^n\binom nk\cb(k)\cb(n-k)=A_\rE(n).
\]

For each model let $\Xi=\log\Theta$ and $L=\Xi-p^{-1}\Xi^\sigma$ as in
\eqref{eq:vertex-data}, let $E_j(n)=\CT(\Lambda^n\Xi^j)$ be the moments
\eqref{eq:vertex-moments}, and put
\begin{equation}\label{eq:ghost-g}
 g_p=\frac{\Theta^p-\Theta^\sigma}{p\,\Theta^\sigma},\qquad
 Q_p=\frac{\Lambda^p-\Lambda^\sigma}{p},\qquad
 L=\frac1p\log(1+pg_p)=\sum_{i\ge1}\frac{(-1)^{i-1}p^{i-1}}{i}\,g_p^{\,i}.
\end{equation}
By \eqref{eq:frobenius-cong}, $g_p$ is a power series with coefficients in $\Zp$
and zero constant term, and $Q_p$ is a Laurent polynomial with integer
coefficients. If $p$ is odd then $\epsilon_0^p=\epsilon_0$ and
$(xy)^{-p}=((xy)^{-1})^\sigma$, so that
\begin{equation}\label{eq:ghost-Qg}
 \frac{\Lambda^p}{\Lambda^\sigma}=\frac{\Theta^p}{\Theta^\sigma}=1+pg_p,
 \qquad Q_p=\Lambda^\sigma g_p,\qquad
 L\equiv g_p\pmod p\qquad(p\ \text{odd}).
\end{equation}
The last congruence holds because $i-1-v_p(i)\ge1$ for $i\ge2$ when $p$ is odd.
Here and below $1/\Lambda=\epsilon_0xy/\Theta$ is expanded as a power series.

\OrigStmt{1}
\begin{lemma}[Cartier images at first and second order]\label{lem:ghostscalar}
Let $p\ge5$ and let $\Lambda$ be one of the four Laurent polynomials
\eqref{eq:four-laurent}, with $A(n)=\CT\Lambda^n$. Then $p^2$ divides
$A(p)-A(1)$, and with
\[
 u_p=\frac{A(p)-A(1)}{p^2}\in\Z
\]
one has
\begin{align}
 \mathcal C(Q_p)&\equiv p\,u_p\pmod {p^2},
 &\mathcal C(Q_p^2)&\equiv 2u_p\Lambda\pmod p.
 \label{eq:ghostscalar}
\end{align}
Consequently, for every integer $m\ge1$,
\begin{equation}\label{eq:ghost-root}
 A(pm)\equiv A(m)+p^2u_p\, m^2 A(m-1)\pmod {p^3}.
\end{equation}
\end{lemma}

In all later congruences modulo $p$ only the residue of $u_p$ matters, and the
same letter denotes this residue in $\Fp$.

\begin{proof}
The proof has six steps. Steps~1 and~2 are general; Steps~3 to~6 verify their
hypotheses for the four rows.

\emph{Step 1: the nonconstant coefficients of $\mathcal C(Q_p)$ vanish modulo
$p^2$.} We show that for every $(i,j)\ne(0,0)$ the coefficient of
$x^{pi}y^{pj}$ in $\Lambda^p-\Lambda^\sigma$ is divisible by $p^3$; for
$\rB,\rC,\rE$ it is zero.

\emph{Row $\rC$.} By \eqref{eq:four-laurent} every exponent $(i,j)$ of
$\Lambda_\rC$ lies in the hexagon
$\mathsf H=\{|i|\le1,\ |j|\le1,\ |i-j|\le1\}$, whose lattice points are the
origin and the six points $\pm(1,0),\pm(0,1),\pm(1,1)$, and each of these six
monomials has coefficient $1$. An exponent of $\Lambda_\rC^p$ is a sum of $p$
points of $\mathsf H$; if it is $p\mathbf v$ with $\mathbf v\ne0$, then
$\mathbf v$ is one of the six points. Let $\mathbf v=(1,0)$ and let
$(i_k,j_k)\in\mathsf H$, $1\le k\le p$, have sum $(p,0)$. Then $i_k=1$ for all
$k$, hence $j_k\in\{0,1\}$ and $\sum_kj_k=0$ forces $j_k=0$. For
$\mathbf v=(1,1)$ one gets $i_k=j_k=1$ in the same way, and the remaining four
points follow from the symmetries $(i,j)\mapsto(j,i)$ and
$(i,j)\mapsto(-i,-j)$ of $\mathsf H$. Thus
$[\mathbf x^{p\mathbf v}]\Lambda_\rC^p=1=[\mathbf x^{p\mathbf v}]\Lambda_\rC^\sigma$.

\emph{Row $\rE$.} The exponents of $\Lambda_\rE$ are $(0,0)$ and
$(\pm1,\pm1)$ with all four choices of sign; the coefficients at the four
corners are $\pm1$. An exponent $(pi,pj)$ of $\Lambda_\rE^p$ has
$|i|,|j|\le1$ and $pi\equiv pj\pmod2$, hence $i\equiv j\pmod 2$ because $p$ is
odd. If $(i,j)\ne(0,0)$ this leaves the four corners, and a sum of $p$
exponents of $\Lambda_\rE$ equals $p(i,j)$ with $|i|=|j|=1$ only if every
summand equals $(i,j)$. The coefficient $c=\pm1$ of the corner satisfies
$c^p=c$, so the two coefficients agree again.

\emph{Rows $\rB,\rF$.} Here $\Lambda^p-\Lambda^\sigma
=-(xy)^{-p}(\Theta^p-\Theta^\sigma)$ and $\Theta$ has total degree $3$. A
monomial $x^ay^b$ of $\Theta^p-\Theta^\sigma$ contributes to the grid exactly
when $a=pa'$, $b=pb'$ with $a',b'\ge0$ and $a'+b'\le3$, and the exponent after
$\mathcal C$ is $(a'-1,b'-1)$. Let
$\widetilde\Theta(x,y,z)=z^3\Theta(x/z,y/z)$. From \eqref{eq:four-models},
\[
 \widetilde\Theta_\rB=x^3+y^3+z^3-3xyz,\qquad
 \widetilde\Theta_\rF=(x+y+z)^3-4(x+y+z)(xy+yz+zx),
\]
and both are symmetric in $x,y,z$. The coefficient of $x^{pa'}y^{pb'}$ in
$\Theta^p-\Theta^\sigma$ is the coefficient of $x^{pa'}y^{pb'}z^{pc'}$,
$c'=3-a'-b'$, in $\widetilde\Theta^p-\widetilde\Theta^\sigma$, and by symmetry
it depends only on the multiset $\{a',b',c'\}$. Apart from $\{1,1,1\}$,
which is the constant term of $\mathcal C(Q_p)$, the multisets are
$\{3,0,0\}$ and $\{2,1,0\}$; we take $(a',b',c')=(3,0,0)$ and $(2,1,0)$. Since
$c'=0$, only the monomials without $z$ contribute, that is, the binary form
$\Theta_3(x,y)=\widetilde\Theta(x,y,0)$:
\[
 [x^{pa'}y^{pb'}](\Theta^p-\Theta^\sigma)
 =[x^{pa'}y^{pb'}](\Theta_3^p-\Theta_3^\sigma),\qquad
 \Theta_{3,\rB}=x^3+y^3,\quad \Theta_{3,\rF}=(x+y)(x-y)^2.
\]
In both cases the coefficient of $x^3$ in $\Theta_3$ is $1$, so the coefficient
of $x^{3p}$ in the difference is $1-1=0$. For $\rB$,
$(x^3+y^3)^p$ contains only the monomials $x^{3i}y^{3(p-i)}$, and
$3i=2p$ is impossible because $3\nmid p$; the coefficient of $x^{2p}y^p$ is $0$.
For $\rF$ put $f(X)=\Theta_{3,\rF}(1,X)=(1+X)(1-X)^2=(1-X)(1-X^2)$. The
coefficient in question is $[X^p]\bigl(f(X)^p-f(X^p)\bigr)$, and
$[X^p]f(X^p)=-1$. Expanding the two factors,
\[
 [X^p]f(X)^p=\sum_{b=0}^{(p-1)/2}
 (-1)^{p-2b}\binom p{p-2b}\cdot(-1)^b\binom pb
 =-1+\sum_{b=1}^{(p-1)/2}(-1)^{p-b}\binom p{p-2b}\binom pb .
\]
For $1\le a<p$ one has $\binom pa=\frac pa\binom{p-1}{a-1}$ and
$\binom{p-1}{a-1}\equiv(-1)^{a-1}\pmod p$, so that
$\frac1p\binom pa\equiv(-1)^{a-1}/a\pmod p$. With $a=p-2b$ and $a=b$,
\[
 \frac1{p^2}\sum_{b=1}^{(p-1)/2}(-1)^{p-b}\binom p{p-2b}\binom pb
 \equiv\sum_{b=1}^{(p-1)/2}\frac{(-1)^{(p-b)+(p-2b-1)+(b-1)}}{b(p-2b)}
 \equiv-\frac12\sum_{b=1}^{(p-1)/2}\frac1{b^2}\pmod p,
\]
because the exponent of $-1$ is even and $p-2b\equiv-2b$. Finally
$2\sum_{b=1}^{(p-1)/2}b^{-2}\equiv\sum_{b=1}^{p-1}b^{-2}=\mathsf h_2((0,p])
\equiv0\pmod p$ by pairing $b$ with $p-b$ and by \cref{lem:translated-W} with
$s=1$ and $p\ge5$. Hence the coefficient of $x^{2p}y^p$ in
$\Theta_\rF^p-\Theta_\rF^\sigma$ is divisible by $p^3$. This proves the claim
of Step~1. Dividing by $p$, there is an integer $c$ with
\begin{equation}\label{eq:ghost-constant}
 \mathcal C(Q_p)\equiv c\pmod{p^2},\qquad
 c=\CT\mathcal C(Q_p)=\CT Q_p=\frac{A(p)-A(1)}p ,
\end{equation}
where \eqref{eq:cartier-rules} and $\CT\Lambda^\sigma=\CT\Lambda$ were used.

\emph{Step 2: a product formula.} Let $\mathfrak o$ be $\Zp$, or
$\Zp[\omega]$ with $\omega$ a primitive cube root of unity; since $p\ne3$ this
ring is unramified over $\Zp$ and $p^c\mathfrak o\cap\Qp=p^c\Zp$. Suppose that
\[
 \Lambda=M_0\prod_{i\in I}f_i ,
\]
where $M_0$ is a monomial with coefficient $\pm1$, the $f_i$ are Laurent
polynomials over $\mathfrak o$, and there is a permutation $\pi$ of the finite
set $I$ such that, with $\tilde f_i=f_{\pi(i)}$, the quotients
\begin{equation}
 w_i=\frac{f_i^p-\tilde f_i^{\,\sigma}}p\quad\text{have coefficients in }\mathfrak o,
 \qquad
 \mathcal C(w_i)=0,\qquad
 \mathcal C(w_i^2)\equiv0\pmod p .
 \label{eq:ghost-factor}
\end{equation}
Since $p$ is odd, $M_0^p=M_0^\sigma$, and since $\pi$ is a permutation,
$\prod_i\tilde f_i=\prod_if_i$. Expanding
$\Lambda^p=M_0^\sigma\prod_i(\tilde f_i^{\,\sigma}+pw_i)$ by the number of
factors $pw_i$,
\[
 \Lambda^p=\Lambda^\sigma+pM_0^\sigma\sum_iw_i\prod_{k\ne i}\tilde f_k^{\,\sigma}
 +p^2M_0^\sigma\sum_{i<j}w_iw_j\prod_{k\ne i,j}\tilde f_k^{\,\sigma}
 +p^3(\cdots),
\]
with integral coefficients in the omitted term. Hence
\begin{equation}\label{eq:ghost-Q-expansion}
 Q_p\equiv M_0^\sigma
 \left(\sum_i w_i\prod_{k\ne i}\tilde f_k^{\,\sigma}
 +p\sum_{i<j}w_iw_j\prod_{k\ne i,j}\tilde f_k^{\,\sigma}\right)
 \pmod {p^2}.
\end{equation}
Put
\[
 \Omega=M_0\sum_{i<j}\mathcal C(w_iw_j)\prod_{k\ne i,j}\tilde f_k .
\]
Apply $\mathcal C$ to \eqref{eq:ghost-Q-expansion} and use the first rule of
\eqref{eq:cartier-rules}. The terms of the first sum become
$M_0\,\mathcal C(w_i)\prod_{k\ne i}\tilde f_k=0$, and the second sum becomes
$p\,\Omega$:
\begin{equation}\label{eq:ghost-first}
 \mathcal C(Q_p)\equiv p\,\Omega\pmod{p^2}.
\end{equation}
Modulo $p$ only the first sum of \eqref{eq:ghost-Q-expansion} remains, and
\[
 Q_p^2\equiv(M_0^2)^\sigma\sum_{i,j}w_iw_j
 \Bigl(\prod_{k\ne i}\tilde f_k\prod_{k\ne j}\tilde f_k\Bigr)^{\sigma}
 \pmod p .
\]
After applying $\mathcal C$ the diagonal terms contain
$\mathcal C(w_i^2)\equiv0$. For $i\ne j$,
$\prod_{k\ne i}\tilde f_k\prod_{k\ne j}\tilde f_k
 =\bigl(\prod_k\tilde f_k\bigr)\prod_{k\ne i,j}\tilde f_k$, and
$M_0\prod_k\tilde f_k=\Lambda$. Each unordered pair occurs twice, so
\begin{equation}\label{eq:ghost-second}
 \mathcal C(Q_p^2)\equiv 2\Lambda\,\Omega\pmod p .
\end{equation}
Comparing \eqref{eq:ghost-first} with \eqref{eq:ghost-constant} gives
$p\,\Omega\equiv c\pmod{p^2\mathfrak o}$ coefficientwise. The constant term
shows $c\in p\mathfrak o\cap\Z=p\Z$, that is,
$p^2\mid A(p)-A(1)$ and $c=pu_p$; dividing by $p$, the Laurent polynomial
$\Omega$ is congruent to the constant $u_p$ modulo $p\mathfrak o$. Inserting
this in \eqref{eq:ghost-first} and \eqref{eq:ghost-second} gives
\eqref{eq:ghostscalar}; both sides have rational integer coefficients, so the
congruences hold modulo $p^2\Z$ and $p\Z$.

\emph{Step 3: trinomial factors satisfy \eqref{eq:ghost-factor}.} Let
$\mathsf m_1,\mathsf m_2$ be Laurent monomials with coefficient $1$ whose
exponent vectors $\mathbf e_1,\mathbf e_2$ satisfy
$p\nmid\det(\mathbf e_1,\mathbf e_2)$, let $b_0,b_1,b_2\in\mathfrak o$, and put
\[
 f=b_0+b_1\mathsf m_1+b_2\mathsf m_2,\qquad
 \tilde f=b_0^p+b_1^p\mathsf m_1+b_2^p\mathsf m_2,\qquad
 w=\frac{f^p-\tilde f^{\,\sigma}}p .
\]
By the multinomial theorem
$f^p=\sum_{i+j+k=p}\binom p{i,j,k}b_0^ib_1^jb_2^k\mathsf m_1^j\mathsf m_2^k$, and
$\tilde f^{\,\sigma}$ consists of the three terms with
$(i,j,k)\in\{(p,0,0),(0,p,0),(0,0,p)\}$. All other multinomial coefficients are
divisible by $p$, so
\[
 w=\sum_{\substack{i+j+k=p\\ i,j,k<p}}\frac1p\binom p{i,j,k}
 b_0^ib_1^jb_2^k\,\mathsf m_1^j\mathsf m_2^k
\]
has coefficients in $\mathfrak o$. The exponent of $\mathsf m_1^j\mathsf m_2^k$
is $j\mathbf e_1+k\mathbf e_2$; different pairs $(j,k)$ give different
exponents, and the exponent lies in $p\Z^2$ exactly when $p\mid j$ and
$p\mid k$, because multiplication by the adjugate matrix gives
$\det(\mathbf e_1,\mathbf e_2)\,(j,k)\in p\Z^2$. For $0\le j,k$ and
$j+k\le p$ this forces $(i,j,k)$ to be one of the three excluded triples. Hence
$\mathcal C(w)=0$.

In $w^2$ take two triples $(i,j,k)$, $(i',j',k')$ of the sum. Their product is
on the grid exactly when $p\mid j+j'$ and $p\mid k+k'$, and then
$p\mid i+i'$ as well. The three sums are nonnegative with total $2p$, and
$i+i'=2p$ would force $i=i'=p$; in the same way no sum equals $2p$. Hence
exactly one of the three sums is $0$ and the other two equal $p$. If
$k+k'=0$, then $k=k'=0$, the triples are $(i,p-i,0)$ and $(p-i,i,0)$ with
$0<i<p$, and the total contribution to the coefficient of $\mathsf m_1^p$ is
\[
 b_0^pb_1^p\sum_{i=1}^{p-1}\Bigl(\frac1p\binom pi\Bigr)^2
 \equiv b_0^pb_1^p\sum_{i=1}^{p-1}\frac1{i^2}
 =b_0^pb_1^p\,\mathsf h_2((0,p])\equiv0\pmod p,
\]
as in Step~1. The cases $j+j'=0$ and $i+i'=0$ are the same computation with
the prefactors $b_0^pb_2^p$ and $b_1^pb_2^p$, at the monomials $\mathsf m_2^p$
and $\mathsf m_1^p\mathsf m_2^p$. Hence $\mathcal C(w^2)\equiv0\pmod p$.

\emph{Step 4: the rows $\rB$ and $\rC$.} For $\rC$ take $\mathfrak o=\Zp$,
$M_0=(xy)^{-1}$, $f_1=1+x+xy$, $f_2=1+y+xy$ and $\pi$ the identity. The pairs
of exponent vectors are $((1,0),(1,1))$ and $((0,1),(1,1))$, of determinant
$\pm1$, and all coefficients are $1$, so $\tilde f_i=f_i$ and Step~3 applies.
For $\rB$ take $\mathfrak o=\Zp[\omega]$, $M_0=-(xy)^{-1}$ and
$f_\nu=1+\omega^\nu x+\omega^{-\nu}y$ for $\nu\in\Z/3$; their product is
$\Theta_\rB$, as in the proof of \cref{cor:vertex-BF}. The $p$th powers of the
coefficients of $f_\nu$ are the coefficients of $f_{p\nu}$, and
$\pi(\nu)=p\nu$ is a permutation of $\Z/3$ because $3\nmid p$. Step~3 applies
with determinant $1$.

\emph{Step 5: the row $\rF$.} Let $\iota$ be the substitution
$P\mapsto P(x^2,y^2)$. It is injective and multiplicative, preserves constant
terms, and commutes with $\sigma$ and with $\mathcal C$, because for odd $p$
an integer $a$ is divisible by $p$ exactly when $2a$ is. Consequently
$Q_p(\iota\Lambda)=\iota Q_p(\Lambda)$, and \eqref{eq:ghostscalar} for
$\iota\Lambda_\rF$ is equivalent to \eqref{eq:ghostscalar} for $\Lambda_\rF$;
also \eqref{eq:ghost-constant} holds for $\iota\Lambda_\rF$ with the same $c$.
Now
\[
 \iota\Theta_\rF=(1+x^2+y^2)\prod_{\alpha,\beta\in\{1,-1\}}(1+\alpha x+\beta y),
\]
since the product over $\alpha,\beta$ equals
$\bigl((1+x)^2-y^2\bigr)\bigl((1-x)^2-y^2\bigr)=(1+x^2-y^2)^2-4x^2
=(1-x^2-y^2)^2-4x^2y^2$. Step~2 is applied to
$\iota\Lambda_\rF=-(xy)^{-2}\,\iota\Theta_\rF$ with these five factors,
$\mathfrak o=\Zp$ and $\pi$ the identity: the coefficients $\pm1$ are fixed by
$p$th powers, and the determinants are $4$ and $\alpha\beta$, all prime to $p$.

\emph{Step 6: the row $\rE$.} Take $M_0=-(xy)^{-1}$, $f_1=\mathsf f$,
$f_2=\mathsf f(-x,-y)$, $\mathfrak o=\Zp$ and $\pi$ the identity; these factors
are not trinomials, and \eqref{eq:ghost-factor} is verified directly. The
exponents of $\mathsf f=1+x+y-xy$ are the four points of $\{0,1\}^2$, those of
$\mathsf f^p$ lie in $[0,p]^2$, and the only grid points are the four corners
$p\mathbf v$, $\mathbf v\in\{0,1\}^2$. A corner arises only by choosing the
monomial with exponent $\mathbf v$ in all $p$ factors, so the corner
coefficients of $\mathsf f^p$ are $1,1,1,(-1)^p=-1$, the same as those of
$\mathsf f^\sigma=1+x^p+y^p-x^py^p$. Thus $w=(\mathsf f^p-\mathsf f^\sigma)/p$,
which is integral by \eqref{eq:frobenius-cong}, vanishes at the four corners,
and $\mathcal C(w)=0$.

The grid points of $w^2$ are $(pa,pb)$ with $a,b\in\{0,1,2\}$; the coefficient
is the sum of the products $[\mathbf x^{\mathbf e}]w\,[\mathbf x^{\mathbf e'}]w$
over $\mathbf e+\mathbf e'=(pa,pb)$ with $\mathbf e,\mathbf e'\in[0,p]^2$.
\begin{itemize}
\item If $a,b\in\{0,2\}$, each coordinate of $\mathbf e$ and $\mathbf e'$ is
forced to be $0$ or $p$, so both are corners, where $w$ vanishes. The
coefficient is $0$.
\item If $(a,b)=(1,0)$, both exponents lie on the edge $y^0$. The terms of
$\mathsf f^p$ without $y$ are those of $(1+x)^p$, so the part of $w$ on this
edge is $\sum_{i=1}^{p-1}\frac1p\binom pi x^i$, and the coefficient of $x^p$ in
its square is $\sum_{i=1}^{p-1}(\frac1p\binom pi)^2\equiv0\pmod p$ as in
Step~3. For $(a,b)=(1,2)$ the relevant part of $\mathsf f^p$ is
$y^p(1-x)^p$, for $(0,1)$ it is $(1+y)^p$, and for $(2,1)$ it is
$x^p(1-y)^p$; the same sum occurs, multiplied by $(-1)^p$ in the second and
fourth cases.
\item If $(a,b)=(1,1)$, then
$p^2[x^py^p]w^2=[x^py^p]\bigl(\mathsf f^{2p}-2\mathsf f^p\mathsf f^\sigma
+(\mathsf f^\sigma)^2\bigr)$. Writing $\mathsf f=(1+x)+y(1-x)$,
\[
 [y^p]\mathsf f^{2p}=\binom{2p}p(1+x)^p(1-x)^p=\binom{2p}p(1-x^2)^p,
\]
which has no term $x^p$ because $p$ is odd. In $\mathsf f^p\mathsf f^\sigma$
and in $(\mathsf f^\sigma)^2$ the monomial $x^py^p$ arises only from pairs of
complementary corners $p\mathbf v$, $p((1,1)-\mathbf v)$, and with the corner
coefficients $c_{00}=c_{10}=c_{01}=1$, $c_{11}=-1$ the sum of the four
products is $c_{00}c_{11}+c_{10}c_{01}+c_{01}c_{10}+c_{11}c_{00}=0$. The
coefficient is $0$.
\end{itemize}
Hence $\mathcal C(w^2)\equiv0\pmod p$. The substitution
$(x,y)\mapsto(-x,-y)$ commutes with $\sigma$ for odd $p$, sends $w$ to the
corresponding quotient of $\mathsf f(-x,-y)$, and multiplies the coefficient
of $x^{pa}y^{pb}$ by $(-1)^{a+b}$. So \eqref{eq:ghost-factor} holds for both
factors. This completes the proof of \eqref{eq:ghostscalar} for the four
rows.

\emph{The root law.} Let $m\ge1$ and expand
$\Lambda^{pm}=(\Lambda^\sigma+pQ_p)^m$ by the binomial theorem. The terms
with at least three factors $pQ_p$ are divisible by $p^3$. By the third rule of
\eqref{eq:cartier-rules} and \eqref{eq:ghostscalar},
\begin{align*}
 pm\,\CT\bigl((\Lambda^{m-1})^\sigma Q_p\bigr)
 &=pm\,\CT\bigl(\Lambda^{m-1}\mathcal C(Q_p)\bigr)
 \equiv p^2u_p\,m\,A(m-1)\pmod{p^3},\\
 p^2\binom m2\CT\bigl((\Lambda^{m-2})^\sigma Q_p^2\bigr)
 &=p^2\binom m2\CT\bigl(\Lambda^{m-2}\mathcal C(Q_p^2)\bigr)
 \equiv p^2u_p\,m(m-1)\,A(m-1)\pmod{p^3},
\end{align*}
the second line being absent for $m=1$. Since $\CT(\Lambda^m)^\sigma=A(m)$ and
$m+m(m-1)=m^2$, the sum is \eqref{eq:ghost-root}.
\end{proof}

\subsection{The leading defect of every logarithmic moment}
\label{sec:bf-character}

The second identity of \eqref{eq:ghostscalar} is now iterated along the
Frobenius tower. The iteration needs the action of $\mathcal C$ on $1/\Lambda$,
which is multiplication by the residue of $A(p-1)$; this residue is a quadratic
character of $p$. Throughout this subsection $p\ge5$, and for the four rows we
put
\begin{equation}\label{eq:bf-chi}
 \chi=\begin{cases}
 \chi_{-3}(p)=\begin{cases}1,&p\equiv1\pmod3,\\-1,&p\equiv2\pmod3,\end{cases}
 &\row=\rB,\rC,\rF,\\[3mm]
 \chi_{-4}(p)=(-1)^{(p-1)/2},&\row=\rE .
 \end{cases}
\end{equation}

\OrigStmt{2}
\begin{lemma}\label{lem:bf-inverse-eigen}
Let $p\ge5$ and let $\Lambda$ be one of the four models
\eqref{eq:four-models}. Then $A(p-1)\equiv\chi\pmod p$, and in the expansion
at $(0,0)$,
\[
 \mathcal C(1/\Lambda)\equiv\chi/\Lambda\pmod p,\qquad
 \mathcal C^r(L^2)\equiv 2u_p\chi^{r-1}/\Lambda\pmod p
 \quad(r\ge1).
\]
\end{lemma}

\begin{proof}
For $\rB,\rF$ the congruence $A(p-1)\equiv\chi_{-3}(p)$ is
\cite[Corollary~3.1, p.~12 of the preprint]{Sun2018}; we give a proof for all
four rows in the present variables.

\emph{Step 1: $\mathcal C(\Lambda^{p-1})=A(p-1)$.} For $\rB,\rF$ every exponent
$(i,j)$ of $\Lambda^{p-1}=(xy)^{-(p-1)}\Theta^{p-1}$ satisfies
$i,j\ge-(p-1)$ and $i+j\le3(p-1)-2(p-1)=p-1$. If $p\mid i$ and $p\mid j$, the
first inequalities give $i,j\ge0$ and the last gives $i=j=0$. For $\rC,\rE$
the exponents of $\Lambda$ lie in $[-1,1]^2$ by \eqref{eq:four-laurent}, those
of $\Lambda^{p-1}$ in $[-(p-1),p-1]^2$, and the only grid point is again the
origin. Hence $\mathcal C(\Lambda^{p-1})=\CT\Lambda^{p-1}=A(p-1)$.

\emph{Step 2: the residue of $A(p-1)$ for $\rB,\rC,\rF$.} Consider the cubic
forms $\widetilde\Theta_\row=(x+y+z)\Psi_\row$ with
\[
 \Psi_\rB=x^2+y^2+z^2-xy-yz-zx,\qquad
 \Psi_\rF=(x+y+z)^2-4(xy+yz+zx),\qquad
 \Psi_\rC=xy+yz+zx .
\]
For $\rB,\rF$ these are the homogenizations used in the proof of
\cref{lem:ghostscalar}, and $A(p-1)=[(xy)^{p-1}]\Theta^{p-1}
=[(xyz)^{p-1}]\widetilde\Theta^{\,p-1}$ because $\widetilde\Theta^{\,p-1}$ is
homogeneous of degree $3(p-1)$. For $\rC$ the substitution $y\mapsto y/x$ has
the injective exponent map $(i,j)\mapsto(i-j,j)$, hence preserves constant
terms, and
\[
 \Lambda_\rC(x,y/x)=\frac{(1+x+y)(1+y/x+y)}{y}
 =(1+x+y)\Bigl(1+\frac1x+\frac1y\Bigr)
 =\frac{(1+x+y)(xy+x+y)}{xy},
\]
so that again $A_\rC(p-1)=[(xy)^{p-1}]\bigl((1+x+y)(xy+x+y)\bigr)^{p-1}
=[(xyz)^{p-1}]\widetilde\Theta_\rC^{\,p-1}$.

Let $\mathfrak A=\Fp[x,y,z]/(x^p,y^p,z^p)$, graded by total degree. Its
component of degree $3(p-1)$ is spanned by $(xyz)^{p-1}$, the only monomial of
that degree with all exponents at most $p-1$. The endomorphism $\phi$ of
$\Fp[x,y,z]$ fixing $x,y$ and sending $z$ to $z-x-y$ preserves the ideal,
because $\phi(z^p)=(z-x-y)^p=z^p-x^p-y^p$; it induces a graded endomorphism of
$\mathfrak A$. In $\mathfrak A$,
\[
 \phi\bigl((xyz)^{p-1}\bigr)=(xy)^{p-1}(z-x-y)^{p-1}=(xyz)^{p-1},
\]
since every other term of the binomial expansion contains $x^p$ or $y^p$. Thus
$\phi$ is the identity on the component of degree $3(p-1)$, and for a form $F$
of that degree the coefficient of $(xyz)^{p-1}$ in $F$ and in $\phi(F)$ agree
in $\Fp$. Take $F=\widetilde\Theta^{\,p-1}$. Then
$\phi(\widetilde\Theta)=z\,\Psi(x,y,z-x-y)$ and
\[
 \phi(F)=z^{p-1}\,\Psi(x,y,z-x-y)^{p-1}.
\]
In $\mathfrak A$ the factor $z^{p-1}$ annihilates every multiple of $z$, so
only $\Psi(x,y,-x-y)^{p-1}$ contributes. A direct substitution gives
\[
 \Psi_\row(x,y,-x-y)=\mathsf k\,(x^2+xy+y^2),\qquad
 \mathsf k=3,\ 4,\ -1\quad\text{for}\quad\row=\rB,\ \rF,\ \rC ;
\]
for instance $\Psi_\rB(x,y,-x-y)=x^2+y^2+(x+y)^2-xy+(x+y)^2=3(x^2+xy+y^2)$ and
$\Psi_\rC(x,y,-x-y)=xy-(x+y)^2$. Since $\mathsf k^{p-1}=1$ in $\Fp$,
\[
 A(p-1)\equiv[(xy)^{p-1}](x^2+xy+y^2)^{p-1}
 =[X^{p-1}](1+X+X^2)^{p-1}\pmod p .
\]
Finally $(1+X+X^2)^{p-1}=(1+X+X^2)^p(1-X)/(1-X^3)
\equiv(1+X^p+X^{2p})(1-X)\sum_{i\ge0}X^{3i}\pmod p$, and the coefficient of
$X^{p-1}$ in $(1-X)\sum_iX^{3i}$ is $1$ if $3\mid p-1$ and $-1$ if
$3\mid p-2$. Hence $A(p-1)\equiv\chi_{-3}(p)$.

\emph{Step 3: the residue of $A(p-1)$ for $\rE$.} Here
$A_\rE(p-1)=[x^{p-1}y^{p-1}]\Theta_\rE^{p-1}$. By \eqref{eq:frobenius-cong},
$\Theta^{p-1}\equiv\Theta^\sigma/\Theta\pmod p$, and every monomial of
$\Theta^\sigma$ other than $1$ has an exponent at least $p$. Hence
$A_\rE(p-1)\equiv[x^{p-1}y^{p-1}]\Theta_\rE^{-1}\pmod p$. Put
$\varpi(x)=(1-x)/(1+x)$. Then
$\mathsf f(x,y)=(1+x)\bigl(1+y\varpi(x)\bigr)$ and
$\mathsf f(-x,-y)=(1-x)\bigl(1-y/\varpi(x)\bigr)$, so
\begin{gather*}
 \Theta_\rE=(1-x^2)(1+y\varpi)(1-y/\varpi),\\
 [y^{n}]\frac1{(1+y\varpi)(1-y/\varpi)}
 =\sum_{i=0}^n(-\varpi)^i\varpi^{-(n-i)}
 =\varpi^{-n}\,\frac{1-(-\varpi^2)^{n+1}}{1+\varpi^2}.
\end{gather*}
For $n=p-1$, which is even, this equals
$(\varpi^{-p}+\varpi^{p})/(\varpi^{-1}+\varpi)$. Now
$\varpi^{\pm p}\equiv\bigl((1-x^p)/(1+x^p)\bigr)^{\pm1}\equiv1$ modulo
$(p,x^p)$, and $(1-x^2)(\varpi+\varpi^{-1})=(1-x)^2+(1+x)^2=2(1+x^2)$. Hence
\[
 [y^{p-1}]\Theta_\rE^{-1}\equiv\frac{2}{2(1+x^2)}=\frac1{1+x^2}
 \pmod{(p,x^p)},\qquad
 A_\rE(p-1)\equiv[x^{p-1}]\frac1{1+x^2}=(-1)^{(p-1)/2}.
\]

\emph{Step 4: the two Cartier congruences.} By \eqref{eq:frobenius-cong},
$1/\Lambda\equiv\Lambda^{p-1}/\Lambda^\sigma\pmod p$ as Laurent series, and by
\eqref{eq:cartier-rules} and Steps~1 to~3,
\[
 \mathcal C(1/\Lambda)\equiv\mathcal C(\Lambda^{p-1})/\Lambda
 =A(p-1)/\Lambda\equiv\chi/\Lambda\pmod p .
\]
By \eqref{eq:ghost-Qg}, $L\equiv g_p=Q_p/\Lambda^\sigma\pmod p$ with integral
series on both sides, so $L^2\equiv Q_p^2/(\Lambda^\sigma)^2$ and, by
\cref{lem:ghostscalar},
\[
 \mathcal C(L^2)\equiv\frac{\mathcal C(Q_p^2)}{\Lambda^2}
 \equiv\frac{2u_p\Lambda}{\Lambda^2}=\frac{2u_p}{\Lambda}\pmod p .
\]
Applying the first congruence $r-1$ more times gives the second.
\end{proof}

For $j\ge0$ use the moments $E_j$ of \eqref{eq:vertex-moments},
and put $E_{-1}=E_{-2}=0$. For $r,m\ge1$ define
\begin{align}
 \Delta_{r,j}(m)&=p^{rj}E_j(p^rm)-p^{(r-1)j}E_j(p^{r-1}m),
                 \label{eq:bf-delta-j}\\
 \mathscr{B}_j(m)&=m^2E_j(m-1)+2jmE_{j-1}(m-1)+j(j-1)E_{j-2}(m-1).
                 \label{eq:bf-profile-j}
\end{align}
In particular $\mathscr{B}_0(m)=m^2A(m-1)$, and for the rows with $E_1=D$ one
has $\Delta_{r,1}(m)=\Delta_r(m)$ and
$\mathscr{B}_1(m)=m^2D(m-1)+2m A(m-1)$. With $\ell=\lfloor\log_pm\rfloor$ the
number $p^{j\ell}\mathscr B_j(m)$ is a $p$-adic integer: $E_h(m-1)$ involves
only the coefficients of $\Xi^h$ at exponents in $[0,m-1]^2$, and by
\eqref{eq:vertex-log-den} each coefficient of $\Xi$ there has valuation at
least $-\ell$.

\OrigStmt{3}
\begin{theorem}\label{thm:bf-leading-character}
Let $p\ge5$ and $\row\in\{\rB,\rF\}$. For all $j\ge0$, $r,m\ge1$, and
$\ell=\lfloor\log_p m\rfloor$,
\begin{align}
 p^{j\ell-2r}\Delta_{r,j}(m)
 &\equiv u_p\chi^{r-1}p^{j\ell} \mathscr{B}_j(m)\pmod p,
     \label{eq:bf-leading-character}\\
 \Delta_{r+1,j}(m)-\chi p^2\Delta_{r,j}(m)
 &\in p^{2r+3-j\ell}\mathbb Z_p .
     \label{eq:bf-character-proved}
\end{align}
\end{theorem}

\begin{proof}
Let $q=p^r$, $R=r-1$, $N=qm$, $M=p^Rm$ and $Y=p^R\Xi$, as in the proof of
\cref{thm:vertex-transfer}. We recall three facts from that proof, valid here
because \eqref{eq:vertex-grid} holds by \cref{cor:vertex-BF}.
\begin{enumerate}[label=\textup{(\alph*)}]
\item $\Delta_{r,j}(m)$ is the constant term \eqref{eq:vertex-moment-diff}.
\item In every constant term $\CT\bigl((\Lambda^MY^h)^\sigma S\bigr)$ with a
power series $S$, only the coefficients of $Y^h$ at exponents in the box
$[0,M]^2$ occur; these have valuation at least $-h\ell$.
\item For $h\ge0$ and $0\ne\mathbf a\ge0$ the coefficient
$\tau_h(\mathbf a)=[\mathbf x^{-\mathbf a}]\Lambda^MY^h$ satisfies
\eqref{eq:vertex-Euler-bound}, that is,
$v_p(\tau_h(\mathbf a))\ge r-1-t(\mathbf a)-h\ell$.
\end{enumerate}

\emph{Step 1: expansion.} In \eqref{eq:vertex-moment-diff} expand
$\exp(NL)=\sum_{k\ge0}N^kL^k/k!$ and
$(Y^\sigma+qL)^j=\sum_{i=0}^j\binom jiq^iL^i(Y^\sigma)^{j-i}$. The term
$i=k=0$ cancels against $(Y^\sigma)^j$, and
\begin{equation}\label{eq:bf-exp-expanded}
 \Delta_{r,j}(m)=
 \sum_{\substack{0\le i\le j,\ k\ge0\\i+k\ge1}}
 \binom ji\frac{q^i N^k}{k!}
 \operatorname{CT}\bigl((\Lambda^M Y^{j-i})^\sigma L^{i+k}\bigr).
\end{equation}
The sum is finite: $L$ has zero constant term, so $L^{i+k}$ has no monomial of
total degree below $i+k$, while $(\Lambda^M)^\sigma$ has no exponent below
$-N$ in either coordinate; only $i+k\le2N$ contributes.

\emph{Step 2: the terms with $i+k\ge3$.} By (b) and the integrality of $L$ and
$\Lambda$, the term $(i,k)$ has valuation at least
$(i+k)r-v_p(k!)-(j-i)\ell$. We claim that
$(i+k-2)r-v_p(k!)\ge1$ when $i+k\ge3$. If $i+k=3$ then $k\le3<p$ and
$v_p(k!)=0$. If $d=i+k\ge4$, Legendre's formula gives
$v_p(k!)\le(k-1)/(p-1)\le(d-1)/4\le d-3$, and $(d-2)r\ge d-2$. Hence these
terms lie in $p^{2r+1-j\ell}\Zp$.

\emph{Step 3: the terms with $i+k=1$.} They are
$N\,\CT\bigl((\Lambda^MY^j)^\sigma L\bigr)$ and, for $j\ge1$,
$jq\,\CT\bigl((\Lambda^MY^{j-1})^\sigma L\bigr)$. For $h\in\{j,j-1\}$ the
third rule of \eqref{eq:cartier-rules} gives
\[
 \CT\bigl((\Lambda^MY^h)^\sigma L\bigr)
 =\sum_{\mathbf a}\tau_h(\mathbf a)\,[\mathbf x^{p\mathbf a}]L,
\]
where $\mathbf a$ runs over the nonzero elements of
$\mathbb L\cap[0,M]^2$: the series $\Lambda^MY^h$ is supported on $\mathbb L$,
and $L(0,0)=0$. By (c) and \eqref{eq:vertex-BF-strong}, with $v_p(3)=0$, each
summand has valuation at least
\[
 \bigl(r-1-t(\mathbf a)-h\ell\bigr)+\bigl(2+2t(\mathbf a)\bigr)
 \ \ge\ r+1-j\ell .
\]
The prefactors $N$ and $jq$ contribute at least $r$ more. Hence these terms
also lie in $p^{2r+1-j\ell}\Zp$.

\emph{Step 4: the terms with $i+k=2$.} They are $(i,k)=(0,2),(1,1),(2,0)$ with
the coefficients $N^2/2$, $jqN$ and $\binom j2q^2$. Dividing by $q^2$ and
applying \eqref{eq:cartier-rules} once, Steps~2 and~3 give
\begin{align}
 p^{j\ell-2r}\Delta_{r,j}(m)
 \equiv p^{j\ell}\operatorname{CT}\left[\Lambda^M\,\mathcal C(L^2)
 \left(\frac{m^2}2Y^j+jmY^{j-1}+\binom j2Y^{j-2}\right)\right]
 \pmod p ,\label{eq:bf-two-terms}
\end{align}
where a term with a negative power of $Y$ has coefficient zero and is omitted.

\emph{Step 5: reduction of the right-hand side.} Let $0\le h\le j$ and write
$p^{j\ell}Y^h=p^{(j-h)\ell}(p^\ell Y)^h$. Iterating $\Xi=p^{-1}\Xi^\sigma+L$
gives the exact formula
\begin{equation}\label{eq:bf-telescope}
 p^R\Xi=\Xi^{\sigma^R}+\sum_{i=0}^{R-1}p^{R-i}L^{\sigma^i},
 \qquad\text{hence}\qquad
 p^\ell Y=p^\ell \Xi^{\sigma^R}
        +p\sum_{i=0}^{R-1}p^{R+\ell-i-1}L^{\sigma^i}.
\end{equation}
A coefficient of $p^\ell\Xi^{\sigma^R}$ at $(a,b)\in[0,M]^2$ vanishes unless
$p^R\mid a,b$, and then it is $p^\ell$ times the coefficient of $\Xi$ at
$(a,b)/p^R\in[0,m]^2$, which has valuation at least $-\ell$ by
\eqref{eq:vertex-log-den} and $m<p^{\ell+1}$. Hence on the box $[0,M]^2$ both
$p^\ell Y$ and $p^\ell\Xi^{\sigma^R}$ are integral and congruent modulo $p$.
The coefficients of a product of power series at exponents in the box depend
only on the coefficients of the factors in the box; therefore
$(p^\ell Y)^h\equiv\bigl((p^\ell\Xi)^h\bigr)^{\sigma^R}\pmod p$ on the box.
Moreover $\Theta^M\equiv(\Theta^m)^{\sigma^R}\pmod p$ by
\eqref{eq:frobenius-cong}, and $\epsilon_0^M=\epsilon_0^m$. Since
$\CT\bigl(\Lambda^M\mathcal C(L^2)Y^h\bigr)
=\epsilon_0^M[x^My^M]\bigl(\Theta^M\mathcal C(L^2)Y^h\bigr)$ involves only
box coefficients, and $\mathcal C(L^2)$ is integral,
\begin{align*}
 p^{j\ell}\CT\bigl(\Lambda^M\mathcal C(L^2)Y^h\bigr)
 &\equiv p^{(j-h)\ell}
 \CT\Bigl(\bigl(\Lambda^m(p^\ell\Xi)^h\bigr)^{\sigma^R}\mathcal C(L^2)\Bigr)\\
 &=p^{j\ell}\CT\bigl(\Lambda^m\,\Xi^h\,\mathcal C^{r}(L^2)\bigr)\pmod p,
\end{align*}
by $R$ further applications of \eqref{eq:cartier-rules}. By
\cref{lem:bf-inverse-eigen}, $\mathcal C^r(L^2)=2u_p\chi^{r-1}/\Lambda+pS$ with
an integral power series $S$, and $p^{j\ell}\Xi^h$ is integral on $[0,m]^2$.
Hence
\[
 p^{j\ell}\CT\bigl(\Lambda^M\mathcal C(L^2)Y^h\bigr)
 \equiv2u_p\chi^{r-1}p^{j\ell}\CT\bigl(\Lambda^{m-1}\Xi^h\bigr)
 =2u_p\chi^{r-1}p^{j\ell}E_h(m-1)\pmod p .
\]
Inserting this for $h=j,j-1,j-2$ in \eqref{eq:bf-two-terms},
\[
 p^{j\ell-2r}\Delta_{r,j}(m)\equiv
 2u_p\chi^{r-1}p^{j\ell}\Bigl(\frac{m^2}2E_j(m-1)+jmE_{j-1}(m-1)
 +\binom j2E_{j-2}(m-1)\Bigr)\pmod p,
\]
which is \eqref{eq:bf-leading-character} by \eqref{eq:bf-profile-j}.

\emph{Step 6: the second assertion.} By \eqref{eq:bf-leading-character} at
depths $r+1$ and $r$ there are $c,c'\in\Zp$ with
$\Delta_{r+1,j}(m)=p^{2r+2-j\ell}(u_p\chi^{r}p^{j\ell}\mathscr B_j(m)+pc)$ and
$\Delta_{r,j}(m)=p^{2r-j\ell}(u_p\chi^{r-1}p^{j\ell}\mathscr B_j(m)+pc')$.
Subtracting $\chi p^2$ times the second from the first leaves
$p^{2r+3-j\ell}(c-\chi c')$, which is \eqref{eq:bf-character-proved}.
\end{proof}

\InsStmt
\begin{remark}[Inputs of the proof]\label{rem:bf-inputs}
The proof of \cref{thm:bf-leading-character} used the following properties of
the data $(\Theta,\epsilon_0,\mathbb L)$ with $\mathbf u=(1,1)$, and nothing
else about the rows $\rB,\rF$:
\begin{enumerate}[label=\textup{(V\arabic*)}]
\item\label{it:V-grid} $\Theta\in\Z[x,y]$ has constant term $1$ and is
supported on $\mathbb L\ni(1,1)$, and
$v_p([\mathbf x^{p\mathbf a}]L)\ge2+2t(\mathbf a)-v_p(3)$ for all nonzero
$\mathbf a\in\mathbb L\cap\Z_{\ge0}^2$, which is \eqref{eq:vertex-BF-strong};
\item\label{it:V-eigen} the two congruences of \cref{lem:bf-inverse-eigen}.
\end{enumerate}
\end{remark}

For the derivative, \eqref{eq:bf-leading-character} with $j=1$ and
\cref{lem:vertex-BF} give
\begin{equation}\label{eq:bf-first-profile}
 p^{\ell-2r}\bigl(p^r D(p^rm)-p^{r-1}D(p^{r-1}m)\bigr)
 \equiv u_p\chi^{r-1}p^\ell
 \bigl(2m A(m-1)+m^2D(m-1)\bigr)\pmod p .
\end{equation}
For $m=1$ one has $\ell=0$, $A(0)=1$ and $D(0)=0$, so the normalized
logarithmic defect is $2u_p\chi^{r-1}$ modulo $p$. Thus, whenever
$u_p\not\equiv0$, the exponent $2r$ is attained at every depth for the
vertical logarithmic congruence. If $u_p\equiv0$, every moment gains at least
one power of $p$ after allowing for the leading digits.

\OrigStmt{4}
\begin{corollary}[Sharp loss for every number of leading digits]
\label{cor:bf-sharp-all}
Take row $\rB$, a prime $p\ge5$ with $u_p\not\equiv0\pmod p$, and
integers $r,\ell\ge1$. For $1\le j<p$ put $m=jp^\ell+1$.
Then $\lfloor\log_p m\rfloor=\ell$ and
\[
 p^{j\ell-2r}\Delta_{r,j}(m)
 \equiv 3^j u_p\chi^{r-1}\pmod p,\qquad
 v_p(\Delta_{r,j}(m))=2r-j\ell.
\]
In particular for $p=5$, $j=1$, $m=5^\ell+1$ the logarithmic
valuation $v_5(\Delta_r(m))$ is exactly $2r-\ell$ for every $r,\ell\ge1$.
\end{corollary}
\begin{proof}
Since $j\le p-1$ and $\ell\ge1$, we have
$p^\ell\le m\le(p-1)p^\ell+1<p^{\ell+1}$, so $\lfloor\log_pm\rfloor=\ell$.

\emph{Step 1: the moments at $m-1=jp^\ell$.} Let $h\ge0$. By
\eqref{eq:vertex-all}, applied at depth $i$ with the leading integer $j<p$
(for which the loss is $\lfloor\log_pj\rfloor=0$),
\[
 p^{ih}E_h(p^ij)-p^{(i-1)h}E_h(p^{i-1}j)\in p^{2i}\Zp\subseteq p^2\Zp
 \qquad(1\le i\le\ell).
\]
Summing over $i$ gives $p^{h\ell}E_h(p^\ell j)\equiv E_h(j)\pmod{p^2}$.
Moreover $E_h(j)\in\Zp$, because $j<p$ and by \eqref{eq:vertex-log-den} the
coefficients of $\Xi$ at exponents in $[0,j]^2$ are $p$-integral.

\emph{Step 2: the profile.} In
$p^{j\ell}\mathscr B_j(m)=m^2p^{j\ell}E_j(jp^\ell)
+2jm\,p^{\ell}\cdot p^{(j-1)\ell}E_{j-1}(jp^\ell)
+j(j-1)p^{2\ell}\cdot p^{(j-2)\ell}E_{j-2}(jp^\ell)$,
Step~1 shows that the last two terms are divisible by $p^\ell$, hence by $p$,
and that the first is congruent to $m^2E_j(j)\equiv E_j(j)$, since
$m\equiv1\pmod p$. Thus $p^{j\ell}\mathscr B_j(m)\equiv E_j(j)\pmod p$.

\emph{Step 3: the value $E_j(j)$.} Since
$\Theta_\rB-1=x^3+y^3-3xy$ has no terms of total degree below $2$ and its part
of degree $2$ is $-3xy$, the series $\Xi=\log\Theta_\rB$ has the same property,
and $\Xi^j=(-3xy)^j+{}$terms of total degree greater than $2j$. The monomial
$x^jy^j$ has total degree $2j$, and $\Theta_\rB^j$ has constant term $1$.
Therefore
\[
 E_j(j)=(-1)^j[x^jy^j]\Theta_\rB^j\,\Xi^j=(-1)^j(-3)^j=3^j.
\]
Substituting into \eqref{eq:bf-leading-character} gives the congruence, and
$3^ju_p\chi^{r-1}$ is a unit modulo $p$, which gives the valuation.

\emph{Step 4: the prime $5$.} From
$A_\rB(n)=\CT\Lambda_\rB^n$ and \eqref{eq:four-laurent},
$A_\rB(1)=3$ and
$A_\rB(5)=3^5-\binom53\cdot3!\cdot3^2=243-540=-297$, the second term counting
the choices of one factor for each of the three nonconstant monomials, whose
product is $-1$. Hence $u_5=(-297-3)/25=-12\equiv3\pmod5$, and with
$\chi_{-3}(5)=-1$ the normalized first defect is
$3\cdot3\cdot(-1)^{r-1}\equiv4(-1)^{r-1}\pmod5$.
\end{proof}

\subsection{A polynomial refinement of the moment congruences}
\label{sec:vertex-polynomial}

The congruences for the individual moments are the coefficients of one
congruence between polynomials. Working with the polynomial has two
advantages: the factorials $j!$ are gained, which matters already for $j=p$,
and at the primes $2$ and $3$ the polynomial can be followed through the
Frobenius tower, which is done in the next subsections. Let $\Lambda=
\epsilon_0\Theta/(xy)$ be one of the models \eqref{eq:four-models}. Since
$\Xi$ has zero constant term, $\Theta^T=\exp(T\Xi)=\sum_{j\ge0}T^j\Xi^j/j!$ is
a power series in $x,y$ whose coefficient at a monomial of total degree $n$ is
a polynomial in $T$ of degree at most $n$. For $n\ge0$ define
\begin{equation}\label{eq:vertex-M}
 \mathcal M_n(T)=\CT\bigl(\Lambda^n\Theta^T\bigr)
 =\epsilon_0^n[x^ny^n]\Theta^{n+T}
 =\sum_{j=0}^{2n}\frac{E_j(n)}{j!}T^j\in\Q[T].
\end{equation}
For integers $m\ge1$, $R\ge0$ and $\ell=\lfloor\log_pm\rfloor$ put
\begin{equation}\label{eq:vertex-BR}
 Z=m+p^\ell T,\qquad
 B_R=\Lambda^{p^Rm}\,\Theta^{p^{R+\ell}T}
 =\epsilon_0^{p^Rm}(xy)^{-p^Rm}\,\Theta^{p^RZ},
 \qquad \CT B_R=\mathcal M_{p^Rm}(p^{R+\ell}T).
\end{equation}
An exponent $(-a,-b)$ with $a,b\ge0$ is called \emph{nonpositive}. In a
constant term $\CT(B_RS)$ with a power series $S$ only the nonpositive
exponents of $B_R$ occur.

\OrigStmt{5}
\begin{theorem}\label{thm:vertex-polynomial}
Let $\row\in\{\rB,\rF\}$ and let $p$ be any prime. Take $r,m\ge1$,
$\ell=\lfloor\log_p m\rfloor$, $N=p^rm$, $M=N/p$, and put
\[
 \mathcal R_{r,m}(T)=
 \mathcal M_N(p^{r+\ell}T)-\mathcal M_M(p^{r-1+\ell}T).
\]
Then, coefficientwise,
\begin{align}
 \mathcal R_{r,m}(T)&\in p^{2r-v_p(2)}\Zp[T],
 \label{eq:vertex-polynomial}\\
 p^{-2r}\mathcal R_{r,m}(T)
 &\equiv u_p\chi^{r-1}(m+p^\ell T)^2
             \mathcal M_{m-1}(p^\ell T)\pmod p\qquad(p\ge5),
 \label{eq:vertex-poly-leading}
\end{align}
with $\chi=\chi_{-3}(p)$ as in \eqref{eq:bf-chi}. In particular, for every
$j\ge0$,
\[
 v_p\bigl(\Delta_{r,j}(m)\bigr)
 \ge 2r-v_p(2)-j\ell+v_p(j!),
\]
which improves \eqref{eq:vertex-all} and \cref{cor:vertex-two} by $v_p(j!)$.
\end{theorem}

\begin{proof}
\emph{Step 1: integrality on a box.} We claim that for every integer $c\ge0$
\begin{equation}
 [x^ay^b]\,\Theta^{p^cT}\in\Zp[T]\qquad(0\le a,b<p^{c+1}).
 \label{eq:vertex-power-integral}
\end{equation}
Two general facts are used. First, let $\alpha,\beta$ be integral over $\Zp$,
let $d,e\in\Z$, and let $X$ be a variable. The binomial series, applied twice,
gives
\[
 (1+\alpha x+\beta y)^X
 =\sum_{a\ge0}\binom Xa(\alpha x)^a(1+\beta y)^{X-a}
 =\sum_{a,b\ge0}\binom Xa\binom{X-a}b\alpha^a\beta^b\,x^ay^b .
\]
At $X=d+ep^cT$ and $a,b<p^{c+1}$ both binomial coefficients lie in $\Zp[T]$
by \cref{lem:direct-vand}, applied with $eT$ in place of $T$. Second, if two
power series have integral coefficients at all exponents of the box
$[0,p^{c+1})^2$, so has their product, because a coefficient of the product in
the box involves only coefficients of the factors in the box.

For $\rB$ we have $\Theta_\rB=\prod_{\nu=0}^2(1+\omega^\nu x+\omega^{-\nu}y)$,
hence $\Theta_\rB^{p^cT}$ is the product of the three series
$(1+\omega^\nu x+\omega^{-\nu}y)^{p^cT}$. Their box coefficients are integral
over $\Zp[T]$ by the two facts, so the box coefficients of the product are
polynomials with rational coefficients that are integral over $\Zp$, hence in
$\Zp$; this includes $p=3$. For $\rF$ write $\Theta_\rF=(1+x+y)\,\mathsf W$
with $\mathsf W=(1+x+y)^2-4(x+y+xy)=(1-x-y)^2-4xy$. The first factor is covered
by the first fact. For the second,
\[
 \mathsf W^{p^cT}=(1-x-y)^{2p^cT}\Bigl(1-\frac{4xy}{(1-x-y)^2}\Bigr)^{p^cT}
 =\sum_{k\ge0}\binom{p^cT}k(-4xy)^k(1-x-y)^{2p^cT-2k}.
\]
A coefficient at $x^ay^b$ in the box involves only $k\le\min(a,b)<p^{c+1}$,
for which $\binom{p^cT}k\in\Zp[T]$, and the coefficient of $x^{a-k}y^{b-k}$ in
$(1-x-y)^{-2k+2p^cT}$, which is integral by the first fact with $d=-2k$,
$e=2$. This proves \eqref{eq:vertex-power-integral}. Two consequences:
$\mathcal M_{m-1}(p^\ell T)=\epsilon_0^{m-1}[x^{m-1}y^{m-1}]
\Theta^{m-1}\Theta^{p^\ell T}\in\Zp[T]$ because $m-1<p^{\ell+1}$; and
\begin{equation}\label{eq:vertex-B-integral}
 [x^{-a}y^{-b}]B_R=\epsilon_0^{p^Rm}[x^{p^Rm-a}y^{p^Rm-b}]
 \bigl(\Theta^{p^Rm}\,\Theta^{p^{R+\ell}T}\bigr)\in\Zp[T]
 \qquad(a,b\ge0),
\end{equation}
because $p^Rm<p^{R+\ell+1}$: the nonpositive coefficients of $B_R$ are
integral.

\emph{Step 2: an exact expansion.} Let $R=r-1$, so that $M=p^Rm$. From
$p\,\Xi=\Xi^\sigma+pL$,
\[
 \Theta^{p^{r}Z}=\exp\bigl(p^RZ\,(\Xi^\sigma+pL)\bigr)
 =\bigl(\Theta^{p^RZ}\bigr)^\sigma\exp(p^rZL).
\]
Multiplying by $\epsilon_0^N(xy)^{-N}$ and comparing with
$B_R^\sigma=\epsilon_0^M(xy)^{-N}(\Theta^{p^RZ})^\sigma$,
\[
 B_r=\epsilon_1\,B_R^\sigma\exp(p^rZL),\qquad
 \epsilon_1=\epsilon_0^{N-M}=(-1)^{N-M}.
\]
Taking constant terms and using $\CT B_R^\sigma=\CT B_R$,
\begin{equation}
 \mathcal R_{r,m}(T)
 =\epsilon_1\CT\bigl(B_R^\sigma(\exp(p^r ZL)-1)\bigr)
       +(\epsilon_1-1)\CT B_R .
 \label{eq:vertex-poly-expansion}
\end{equation}
The series $L$ has zero constant term and $B_R^\sigma$ has no exponent below
$-N$, so only the powers $L^k$ with $k\le2N$ contribute. By the third rule of
\eqref{eq:cartier-rules},
\begin{equation}\label{eq:vertex-poly-terms}
 \mathcal R_{r,m}(T)
 =\epsilon_1\sum_{k=1}^{2N}\frac{p^{rk}Z^k}{k!}\,
 \CT\bigl(B_R\,\mathcal C(L^k)\bigr)+(\epsilon_1-1)\CT B_R .
\end{equation}
The sign $\epsilon_1$ is $1$ unless $p=2$ and $M$ is odd, that is, unless
$p=2$, $r=1$ and $m$ is odd; in that case the last term is
$-2\,\CT B_0\in2\Z_2[T]$ by \eqref{eq:vertex-B-integral}.

\emph{Step 3: an Euler bound.} For $0\ne\mathbf a=(a_1,a_2)\ge0$ choose $i$
with $v_p(a_i)=t(\mathbf a)$. From \eqref{eq:vertex-BR},
$\partial_i^*B_R=B_R\,(p^RZ\,\partial_i^*\Xi-p^Rm)$, and comparing the
coefficients of $\mathbf x^{-\mathbf a}$,
\begin{equation}\label{eq:vertex-poly-euler}
 -a_i\,[\mathbf x^{-\mathbf a}]B_R
 =p^R\,[\mathbf x^{-\mathbf a}]\bigl(B_R\,(Z\,\partial_i^*\Xi-m)\bigr).
\end{equation}
The series $\partial_i^*\Xi=(\partial_i^*\Theta)/\Theta$ has integral
coefficients, so the right-hand side involves only nonpositive coefficients of
$B_R$ and lies in $p^R\Zp[T]$ by \eqref{eq:vertex-B-integral}. Hence
$[\mathbf x^{-\mathbf a}]B_R\in p^{R-t(\mathbf a)}\Zp[T]$.

\emph{Step 4: proof of \eqref{eq:vertex-polynomial}.} The term $k=1$ of
\eqref{eq:vertex-poly-terms} is
$\epsilon_1p^rZ\sum_{\mathbf a}[\mathbf x^{-\mathbf a}]B_R\,
[\mathbf x^{p\mathbf a}]L$, the sum being over the nonzero
$\mathbf a\in\mathbb L\cap\Z^2_{\ge0}$, since $B_R$ is supported on $\mathbb L$.
By Step~3 and by \eqref{eq:vertex-BF-strong} for odd $p$, respectively
\eqref{eq:vertex-two-grid} for $p=2$, each summand has valuation at least
\[
 r+\bigl(R-t(\mathbf a)\bigr)+
 \begin{cases}
 2+2t(\mathbf a)-v_p(3),&p\ \text{odd},\\
 t(\mathbf a),&p=2,
 \end{cases}
 \qquad\ge\qquad
 \begin{cases}
 2r+1-v_p(3),&p\ \text{odd},\\
 2r-1,&p=2 .
 \end{cases}
\]
For $k\ge2$ the constant term $\CT(B_R\mathcal C(L^k))$ is integral, and the
factor $p^{rk}/k!$ has valuation $kr-v_p(k!)$. For $k=2$ this is $2r-v_p(2)$.
For $k\ge3$, Legendre's formula gives $v_p(k!)\le(k-1)/(p-1)$. If $p=2$,
$kr-(k-1)\ge2r-1$ because $(k-2)(r-1)\ge0$. If $p$ is odd,
$kr-(k-1)/2\ge2r$ because $(k-2)r\ge k-2\ge(k-1)/2$. If $p\ge5$,
\begin{equation}\label{eq:vertex-poly-cubic}
 kr-v_p(k!)\ge kr-\frac{k-1}4\ge2r+\frac{3k-7}4>2r\qquad(k\ge3),
\end{equation}
so these terms have valuation at least $2r+1$. Together with the remark on
$\epsilon_1$ in Step~2 this proves \eqref{eq:vertex-polynomial}, and for
$p\ge5$ it shows
\begin{equation}\label{eq:vertex-poly-quadratic}
 p^{-2r}\mathcal R_{r,m}(T)
 \equiv\frac{Z^2}{2}\CT\bigl(B_R\,\mathcal C(L^2)\bigr)\pmod p .
\end{equation}

\emph{Step 5: reduction of $B_R$ along the tower.} Let $p$ be odd. We claim
that, at nonpositive exponents,
\begin{equation}\label{eq:vertex-B-tower}
 B_R\equiv B_0^{\sigma^R}\pmod p,\qquad B_0=\Lambda^m\Theta^{p^\ell T}.
\end{equation}
Indeed, by \eqref{eq:bf-telescope},
\[
 \Theta^{p^{R+\ell}T}=\exp\bigl(p^\ell T\cdot p^R\Xi\bigr)
 =\bigl(\Theta^{p^\ell T}\bigr)^{\sigma^R}
 \prod_{i=0}^{R-1}\exp\left(p^{R+\ell-i}T\, L^{\sigma^i}\right).
\]
Each exponential has the form $\exp(p^cTS)$ with $c\ge1$ and an integral
series $S$ without constant term; its coefficients are polynomials in $T$
over $\Zp$, and it is congruent to $1$ modulo $p$, because
$ck-v_p(k!)\ge k-(k-1)/(p-1)\ge1$ for $k\ge1$. A coefficient of
$(\Theta^{p^\ell T})^{\sigma^R}$ at $(a,b)\in[0,M]^2$ vanishes unless
$p^R\mid a,b$, and then it is the coefficient of $\Theta^{p^\ell T}$ at
$(a,b)/p^R\in[0,m]^2$, which lies in $\Zp[T]$ by
\eqref{eq:vertex-power-integral} since $m<p^{\ell+1}$. Hence
$\Theta^{p^{R+\ell}T}\equiv(\Theta^{p^\ell T})^{\sigma^R}$ modulo $p$ on the
box $[0,M]^2$. Also $\Theta^M\equiv(\Theta^m)^{\sigma^R}$ by
\eqref{eq:frobenius-cong}, $\epsilon_0^M=\epsilon_0^m$, and
$(xy)^{-M}=((xy)^{-m})^{\sigma^R}$. This proves \eqref{eq:vertex-B-tower}.

\emph{Step 6: proof of \eqref{eq:vertex-poly-leading}.} Let $p\ge5$. By
\eqref{eq:vertex-B-tower}, \eqref{eq:cartier-rules} applied $R$ times, and
\cref{lem:bf-inverse-eigen},
\[
 \CT\bigl(B_R\,\mathcal C(L^2)\bigr)
 \equiv\CT\bigl(B_0^{\sigma^R}\mathcal C(L^2)\bigr)
 =\CT\bigl(B_0\,\mathcal C^{r}(L^2)\bigr)
 \equiv2u_p\chi^{r-1}\CT\bigl(B_0/\Lambda\bigr)\pmod p .
\]
Since $B_0/\Lambda=\Lambda^{m-1}\Theta^{p^\ell T}$ has the constant term
$\mathcal M_{m-1}(p^\ell T)$, \eqref{eq:vertex-poly-quadratic} becomes
\eqref{eq:vertex-poly-leading}.

\emph{Step 7: the coefficients.} By \eqref{eq:vertex-M},
$[T^j]\mathcal M_n(p^cT)=p^{cj}E_j(n)/j!$, hence
\begin{equation}\label{eq:vertex-poly-coeff}
 [T^j]\mathcal R_{r,m}(T)
 =\frac{p^{j\ell}}{j!}\bigl(p^{rj}E_j(N)-p^{(r-1)j}E_j(M)\bigr)
 =\frac{p^{j\ell}}{j!}\Delta_{r,j}(m),
\end{equation}
and \eqref{eq:vertex-polynomial} gives the last assertion.
\end{proof}

The coefficient of $T^j$ in the right-hand side of
\eqref{eq:vertex-poly-leading} is $u_p\chi^{r-1}p^{j\ell}\mathscr B_j(m)/j!$,
by \eqref{eq:vertex-M} and \eqref{eq:bf-profile-j}. Thus
\eqref{eq:vertex-poly-leading} contains \eqref{eq:bf-leading-character} and
sharpens it by the factor $j!$.

\InsStmt
\begin{remark}[Inputs of the proof]\label{rem:poly-inputs}
Besides \ref{it:V-grid} and \ref{it:V-eigen} of \cref{rem:bf-inputs}, the
proof of \cref{thm:vertex-polynomial} used only the box integrality
\begin{enumerate}[label=\textup{(V\arabic*)},start=3]
\item\label{it:V-box} $[x^ay^b]\Theta^{p^cT}\in\Zp[T]$ for all $c\ge0$ and
$0\le a,b<p^{c+1}$,
\end{enumerate}
and, at $p=2$, the bound \eqref{eq:vertex-two-grid}. More precisely,
\eqref{eq:vertex-polynomial} for an odd prime follows from \ref{it:V-grid} and
\ref{it:V-box}, and \eqref{eq:vertex-poly-leading} from
\ref{it:V-grid}, \ref{it:V-eigen} and \ref{it:V-box}.
\end{remark}

\subsection{The dyadic scalar sign and the extra power at higher levels}
\label{sec:dyadic-BF}

At $p=2$ the bound \eqref{eq:vertex-polynomial} loses one power of $2$. The
loss has two sources: the sign $\epsilon_1$ of \eqref{eq:vertex-poly-expansion}
and the weaker grid bound \eqref{eq:vertex-two-grid}. Both are removed here.
The sign disappears when the monomial prefactor is taken positive, and the
linear and quadratic terms of \eqref{eq:vertex-poly-terms}, each of which is
only divisible by $2^{2r-1}$, cancel modulo $2^{2r}$. In this subsection
$p=2$, $\row=\rB$ or $\rF$, $\sigma$ is the squaring of the variables,
$\mathcal C$ is the corresponding Cartier operator, and
\[
 \Lambda^+=\frac{\Theta}{xy}=-\Lambda,\qquad
 \mathcal M^+_n(T)=\CT\bigl((\Lambda^+)^n\Theta^T\bigr)
 =[x^ny^n]\Theta^{n+T}=(-1)^n\mathcal M_n(T).
\]
For $r,m\ge1$ let $N=2^rm$, $M=N/2$, $\ell=\lfloor\log_2 m\rfloor$,
$Z=m+2^\ell T$, and
\[
 \mathcal R^+_{r,m}(T)=
 \mathcal M^+_N(2^{r+\ell}T)-\mathcal M^+_M(2^{r-1+\ell}T),\qquad
 B^+_R=(\Lambda^+)^{2^Rm}\,\Theta^{2^{R+\ell}T}=(xy)^{-2^Rm}\,\Theta^{2^RZ}
 \quad(R\ge0).
\]
Thus $B^+_R=\pm B_R$, and $\mathcal R^+_{r,m}=\CT B^+_r-\CT B^+_{r-1}$.

\OrigStmt{6}
\begin{theorem}\label{thm:dyadic-BF}
Let $p=2$ and $\row\in\{\rB,\rF\}$. For $r,m\ge1$ one has
$\mathcal R^+_{r,m}(T)\in2^{2r}\mathbb Z_2[T]$, except at
$(r,m)=(1,1)$, where
\[
 \mathcal R^+_{1,1}(T)\equiv2(T+T^2)\pmod4 .
\]
In particular the sequences $A^*(n)=(-1)^n A_\rB(n)$ and
$A^*(n)=A_\rF(n)$ satisfy
\[
 A^*(2^rm)\equiv A^*(2^{r-1}m)\pmod{2^{2r}}
 \qquad(r\ge1,\ m\ge0).
\]
For $r\ge2$ one has $\mathcal R_{r,m}=\mathcal R^+_{r,m}$, so the polynomial
conclusion holds for the original $\mathcal M_n$ of both rows as well.
\end{theorem}

\begin{proof}
\emph{Step 1: the series $g_2$ and three congruences.} Let
$g_2=(\Theta^2-\Theta^\sigma)/(2\Theta^\sigma)$ and $L=\Xi-\frac12\Xi^\sigma$
as in \eqref{eq:ghost-g}, and put $\varkappa=\mathcal C(L)$. Separate the
monomials of $\Theta$ by the parities of their exponents:
\[
 \Theta=\Theta_{00}^\sigma+x\,\Theta_{10}^\sigma+y\,\Theta_{01}^\sigma
        +xy\,\Theta_{11}^\sigma .
\]
In $\Theta^2$ a product of two of the four parts lies on the grid of even
exponents exactly when the two parts coincide. Hence
\begin{equation}\label{eq:dyadic-parity}
 \mathcal C(\Theta^2)=\Theta_{00}^2+x\,\Theta_{10}^2+y\,\Theta_{01}^2
 +xy\,\Theta_{11}^2 .
\end{equation}
By \eqref{eq:four-models} and \eqref{eq:four-expanded} the four polynomials
$(\Theta_{00},\Theta_{10},\Theta_{01},\Theta_{11})$ are $(1,x,y,-3)$ for $\rB$
and $(1-x-y,\ x-y-1,\ y-x-1,\ -6)$ for $\rF$. For $\rB$,
\eqref{eq:dyadic-parity} gives $\mathcal C(\Theta^2)=1+x^3+y^3+9xy=\Theta+12xy$.
For $\rF$,
\begin{align*}
 \mathcal C(\Theta^2)&=(1-x-y)^2+x(x-y-1)^2+y(y-x-1)^2+36xy\\
 &=1-x-y-x^2-y^2+x^3+y^3-x^2y-xy^2+(2+2+2+36)xy=\Theta+48xy .
\end{align*}
Since $\mathcal C(\Theta^\sigma)=\Theta$ and
$\mathcal C(P/\Theta^\sigma)=\mathcal C(P)/\Theta$ by
\eqref{eq:cartier-rules},
\begin{equation}\label{eq:dyadic-Cg}
 \mathcal C(g_2)=\frac1\Theta\,\mathcal C\Bigl(\frac{\Theta^2-\Theta^\sigma}2\Bigr)
 =\frac{6xy}{\Theta}\ \ (\rB),\qquad\frac{24xy}{\Theta}\ \ (\rF);
 \qquad\text{in particular }\ \mathcal C(g_2)\equiv0\pmod2 .
\end{equation}
For an integral power series $S$ one has $S^2\equiv S^\sigma\pmod2$, hence
$\mathcal C(S^2)\equiv S\pmod2$. In the series
$L=\sum_{i\ge1}(-1)^{i-1}2^{i-1}g_2^{\,i}/i$ the terms with $i\ge3$ vanish
modulo $2$ because $i-1-v_2(i)\ge1$. Therefore
\begin{equation}
 L\equiv g_2+g_2^2,\qquad \varkappa\equiv \mathcal C(g_2)+g_2\equiv g_2,\qquad
 \mathcal C(L^2)\equiv L\pmod2 .
 \label{eq:dyadic-G}
\end{equation}
By \eqref{eq:dyadic-Cg}, the coefficients of $g_2$ at exponents with two even
coordinates are even; we say that $g_2$ has no even exponent modulo $2$. For
a nonzero vector $\mathbf a\ge0$ with two even coordinates, that is, with
$t(\mathbf a)\ge1$,
\begin{equation}
 v_2([\mathbf x^{\mathbf a}]\varkappa)=v_2([\mathbf x^{2\mathbf a}]L)
 \ge 2t(\mathbf a).
 \label{eq:dyadic-even}
\end{equation}
This is what the proof of \eqref{eq:vertex-two-grid} establishes for
$t(\mathbf a)\ge1$, before the bound is weakened to $t(\mathbf a)$: for $\rB$
the coefficient is $-\mathsf p(\mathbf a)\,(C(2\mathbf a)-C(\mathbf a))/(2|\mathbf a|)$,
of valuation at least $2t$, and for $\rF$ it is a sum of one such term and
four terms of valuation at least $2t+2$.

\emph{Step 2: the expansion and the Euler bound.} As in Step~2 of the proof of
\cref{thm:vertex-polynomial}, now without any sign,
$B^+_r=(B^+_{r-1})^\sigma\exp(2^rZL)$. With $R=r-1$,
\begin{equation}
 \mathcal R^+_{r,m}(T)=\CT\left((B^+_R)^\sigma
                        (\exp(2^rZL)-1)\right)
 =\sum_{k=1}^{2N}\frac{2^{rk}Z^k}{k!}\,\CT\bigl(B^+_R\,\mathcal C(L^k)\bigr).
 \label{eq:dyadic-master}
\end{equation}
The nonpositive coefficients of $B^+_R$ lie in $\Z_2[T]$ by
\eqref{eq:vertex-B-integral}, and \eqref{eq:vertex-poly-euler} reads
\begin{equation}\label{eq:dyadic-euler}
 -a_i[\mathbf x^{-\mathbf a}]B^+_R
 =2^R [\mathbf x^{-\mathbf a}]\bigl(B^+_R\,(Z\,\partial_i^*\Xi-m)\bigr),
 \qquad [\mathbf x^{-\mathbf a}]B^+_R\in2^{R-t(\mathbf a)}\Z_2[T],
\end{equation}
for $0\ne\mathbf a\ge0$ and $i$ with $v_2(a_i)=t(\mathbf a)$.

\emph{Step 3: the case $r\ge2$; even support.} Let $R=r-1\ge1$. We claim
that, modulo $2$, the nonpositive coefficients of $B^+_R$ vanish outside the
exponents with two even coordinates:
\begin{equation}\label{eq:dyadic-support}
 [\mathbf x^{-\mathbf a}]B^+_R\equiv0\pmod2\qquad
 \text{if }\mathbf a\ge0\text{ has an odd coordinate.}
\end{equation}
Indeed $M=2^Rm$ is even, $(xy)^{-M}=((xy)^{-M/2})^\sigma$,
$\Theta^M\equiv(\Theta^{M/2})^\sigma\pmod2$, and
\[
 \Theta^{2^{R+\ell}T}
  =\bigl(\Theta^{2^{R-1+\ell}T}\bigr)^\sigma
       \exp(2^{R+\ell}TL).
\]
The exponential is congruent to $1$ modulo $2$ because $R+\ell\ge1$ and
$v_2(k!)\le k-1$ for $k\ge1$. The first factor is integral on $[0,M]^2$: its
coefficient at an even exponent is the coefficient of $\Theta^{2^{R-1+\ell}T}$
at an exponent in $[0,M/2]^2$, and $M/2<2^{R+\ell}$, so
\eqref{eq:vertex-power-integral} applies with $c=R-1+\ell$. Hence, at
nonpositive exponents, $B^+_R\equiv(B^+_{R-1})^\sigma\pmod2$, which proves
\eqref{eq:dyadic-support}.

\emph{Step 4: the case $r\ge2$; the cancellation.} We claim
\begin{equation}
 2^{-R}\CT(B^+_R\varkappa)\equiv Z\,\CT(B^+_RL)\pmod2 ,
 \label{eq:dyadic-cancel}
\end{equation}
the left-hand side being in $\Z_2[T]$. Write
$\CT(B^+_R\varkappa)=\sum_{\mathbf a\ne0}[\mathbf x^{-\mathbf a}]B^+_R\,
[\mathbf x^{\mathbf a}]\varkappa$. If $t(\mathbf a)\ge1$, the summand has
valuation at least $(R-t(\mathbf a))+2t(\mathbf a)\ge R+1$ by
\eqref{eq:dyadic-euler} and \eqref{eq:dyadic-even}, and contributes $0$
modulo $2$ after division by $2^R$. Let $t(\mathbf a)=0$ and choose $i$ with
$a_i$ odd. By \eqref{eq:dyadic-euler},
\[
 2^{-R}[\mathbf x^{-\mathbf a}]B^+_R
 =-a_i^{-1}[\mathbf x^{-\mathbf a}]\bigl(B^+_R\,(Z\,\partial_i^*\Xi-m)\bigr)
 \equiv[\mathbf x^{-\mathbf a}]\bigl(B^+_R\,(Z\,\partial_i^*\Xi-m)\bigr)\pmod2 .
\]
The term $m[\mathbf x^{-\mathbf a}]B^+_R$ is even by
\eqref{eq:dyadic-support}. From $\Xi=L+\frac12\Xi^\sigma$ and
$\partial_i^*(S^\sigma)=2(\partial_i^*S)^\sigma$,
\[
 \partial_i^* \Xi=\partial_i^* L+(\partial_i^* \Xi)^\sigma .
\]
The product $B^+_R\,(\partial_i^*\Xi)^\sigma$ has an even coefficient at
$\mathbf x^{-\mathbf a}$, since it involves the coefficients of $B^+_R$ at
$-\mathbf a-2\mathbf b$, which has an odd coordinate. In
\[
 [\mathbf x^{-\mathbf a}](B^+_R\,\partial_i^*L)
 =\sum_{\mathbf b\ge0}[\mathbf x^{-\mathbf a-\mathbf b}]B^+_R\cdot
 b_i\,[\mathbf x^{\mathbf b}]L
\]
only the $\mathbf b$ with $\mathbf a+\mathbf b$ even contribute modulo $2$,
by \eqref{eq:dyadic-support}; for these $b_i\equiv a_i\equiv1\pmod 2$, and
the sum is congruent to $[\mathbf x^{-\mathbf a}](B^+_RL)$. Altogether
\[
 2^{-R}[\mathbf x^{-\mathbf a}]B^+_R
 \equiv Z\,[\mathbf x^{-\mathbf a}](B^+_RL)\pmod2
 \qquad(t(\mathbf a)=0).
\]
Multiply by $[\mathbf x^{\mathbf a}]\varkappa\equiv[\mathbf x^{\mathbf a}]g_2$
and sum over the $\mathbf a$ with $t(\mathbf a)=0$. Since $g_2$ has no even
exponent modulo $2$ and no constant term, the restriction on $\mathbf a$ can
be dropped, and
\[
 2^{-R}\CT(B^+_R\varkappa)\equiv Z\,\CT(B^+_RL\,g_2)\pmod2 .
\]
By \eqref{eq:dyadic-G}, $Lg_2\equiv g_2^2+g_2^3$ and $L\equiv g_2+g_2^2$.
Modulo $2$ the series $g_2^2\equiv g_2^\sigma$ has only even exponents, and
$g_2$ has none; hence $g_2^3\equiv g_2^\sigma g_2$ has no even exponent, and by
\eqref{eq:dyadic-support} both $\CT(B^+_Rg_2^3)$ and $\CT(B^+_Rg_2)$ are even.
Consequently $\CT(B^+_RLg_2)\equiv\CT(B^+_Rg_2^2)\equiv\CT(B^+_RL)$, which
proves \eqref{eq:dyadic-cancel}.

\emph{Step 5: the case $r\ge2$; conclusion.} In \eqref{eq:dyadic-master} the
terms with $k\ge3$ lie in $2^{2r}\Z_2[T]$, because
$kr-v_2(k!)\ge kr-(k-1)\ge2r$: this is $(k-2)r\ge k-1$, which holds for
$r\ge2$ and $k\ge3$. The terms $k=1,2$ are
\[
 2^rZ\,\CT(B^+_R\varkappa)+2^{2r-1}Z^2\,\CT\bigl(B^+_R\,\mathcal C(L^2)\bigr)
 =2^{2r-1}\Bigl(Z\cdot2^{-R}\CT(B^+_R\varkappa)
 +Z^2\,\CT\bigl(B^+_R\,\mathcal C(L^2)\bigr)\Bigr).
\]
By \eqref{eq:dyadic-cancel} and $\mathcal C(L^2)\equiv L$ the bracket is
congruent to $2Z^2\,\CT(B^+_RL)\equiv0$ modulo $2$. Hence
$\mathcal R^+_{r,m}\in2^{2r}\Z_2[T]$ for $r\ge2$.

\emph{Step 6: the case $r=1$, $m\ge2$.} Now $R=0$ and
$\mathcal R^+_{1,m}=\CT\bigl((B^+_0)^\sigma(\exp(2ZL)-1)\bigr)$. The series
\[
 \frac{\exp(2ZL)-1}2=\sum_{k\ge1}\frac{2^{k-1}}{k!}Z^kL^k
\]
has coefficients in $\Z_2[T]$, since $v_2(k!)\le k-1$. As $m\ge2$ we have
$\ell\ge1$, so $Z\equiv m$ and $Z^k\equiv m^k\equiv m$ modulo $2\Z_2[T]$ for
$k\ge1$. Therefore
\[
 \frac{\exp(2ZL)-1}{2}\equiv m\sum_{k\ge1}\frac{2^{k-1}}{k!}L^k
 =m\,\frac{\exp(2L)-1}{2}=m\,g_2\pmod2,
\]
because $\exp(2L)=1+2g_2$. By \eqref{eq:cartier-rules} and
\eqref{eq:dyadic-Cg},
$\frac12\mathcal R^+_{1,m}\equiv m\,\CT\bigl(B^+_0\,\mathcal C(g_2)\bigr)
\equiv0\pmod2$, that is, $\mathcal R^+_{1,m}\in4\Z_2[T]$.

\emph{Step 7: the case $r=m=1$.} Here $\ell=0$, $Z=1+T$, $N=2$ and
$B^+_0=(xy)^{-1}\Theta^{1+T}$, so that
$\CT(B^+_0S)=[xy](\Theta^{1+T}S)$ involves only the coefficients of $S$ in
the box $[0,1]^2$, and the coefficients of $\Theta^{1+T}$ in that box lie in
$\Z_2[T]$ by \eqref{eq:vertex-power-integral} with $c=0$. By
\eqref{eq:dyadic-master},
\[
 \tfrac12\mathcal R^+_{1,1}
 =\sum_{k=1}^4\frac{2^{k-1}}{k!}Z^k\,\CT\bigl(B^+_0\,\mathcal C(L^k)\bigr),
 \qquad\frac{2^{k-1}}{k!}=1,\ 1,\ \tfrac23,\ \tfrac13 .
\]
The term $k=3$ is even. For $k=4$, $\mathcal C(L^4)\equiv L^2\equiv L^\sigma$
modulo $2$; since $L$ has no constant term, $L^\sigma$ has no monomial in the
box $[0,1]^2$, and the term is even. For $k=2$,
$\mathcal C(L^2)\equiv L\equiv g_2+g_2^\sigma$, and $g_2^\sigma$ has no
monomial in the box, so $\mathcal C(L^2)\equiv g_2$ on the box. For $k=1$,
$\varkappa\equiv g_2$. Hence
\begin{equation}\label{eq:dyadic-unit}
 \tfrac12\mathcal R^+_{1,1}(T)\equiv(Z+Z^2)\,[xy]\bigl(\Theta^{1+T}g_2\bigr)
 \pmod2 .
\end{equation}
On the box $[0,1]^2$ we have $\Theta^\sigma\equiv1$ exactly, so $g_2$ agrees
there with $(\Theta^2-1)/2$. From \eqref{eq:four-models} and
\eqref{eq:four-expanded}, on the box,
\[
 \Theta_\rB^2=1-6xy,\quad g_2=-3xy;\qquad
 \Theta_\rF^2=1-2x-2y-10xy,\quad g_2=-x-y-5xy .
\]
For $\rB$ this gives $[xy](\Theta^{1+T}g_2)=-3\equiv1$. For $\rF$, the
linear coefficients of $\Theta_\rF^{1+T}$ are $-(1+T)$, and
$[xy](\Theta^{1+T}g_2)=(1+T)+(1+T)-5\equiv1\pmod2$. In both cases
\eqref{eq:dyadic-unit} is $Z+Z^2=(1+T)(2+T)\equiv T+T^2$, which is the
exceptional formula.

\emph{Step 8: the scalar sequences.} At $T=0$ the exceptional polynomial
vanishes modulo $4$, so for all $r,m\ge1$
\[
 \mathcal M^+_N(0)-\mathcal M^+_M(0)=(-1)^NA(N)-(-1)^MA(M)\in2^{2r}\Z_2 ,
\]
and for $m=0$ the two terms are equal. This is the assertion for $\rB$. For
$\rF$ it remains to remove the signs. By \eqref{eq:four-laurent} the only
exponent of $\Lambda_\rF$ with two even coordinates is $(0,0)$, with
coefficient $6$. For odd $n$, \eqref{eq:frobenius-cong} gives
$\Lambda_\rF^n\equiv\Lambda_\rF\,(\Lambda_\rF^{(n-1)/2})^\sigma\pmod2$, and
by \eqref{eq:cartier-rules}
$A_\rF(n)\equiv\CT\bigl(\mathcal C(\Lambda_\rF)\Lambda_\rF^{(n-1)/2}\bigr)
=6A_\rF((n-1)/2)\equiv0\pmod2$. The signs $(-1)^N,(-1)^M$ differ from $1$
only if $M$ is odd, which forces $r=1$; then $N$ is even and
$A_\rF(N)-A_\rF(M)=\bigl(A_\rF(N)+A_\rF(M)\bigr)-2A_\rF(M)$, where the
bracket is divisible by $4$ by the displayed relation and $2A_\rF(M)$ is
divisible by $4$. Finally, for $r\ge2$ both $N$ and $M$ are even, so
$\mathcal M_N=\mathcal M^+_N$, $\mathcal M_M=\mathcal M^+_M$ and
$\mathcal R_{r,m}=\mathcal R^+_{r,m}$.
\end{proof}

\InsStmt
\begin{remark}[Inputs of the proof]\label{rem:dyadic-inputs}
Steps~1 to~7 used the following properties of $\Theta$, and nothing else:
the box integrality \ref{it:V-box} at $p=2$; the congruence
$\mathcal C\bigl((\Theta^2-\Theta^\sigma)/2\bigr)\equiv0\pmod2$; and the bound
\eqref{eq:dyadic-even}. For any $\Theta\in\Z[x,y]$ with constant term $1$
having these properties, $\mathcal R^+_{r,m}\in2^{2r}\Z_2[T]$ for
$(r,m)\ne(1,1)$, and \eqref{eq:dyadic-unit} holds.
\end{remark}

\OrigStmt{7}
\begin{corollary}[Exact dyadic exceptions in the original signs]
\label{cor:dyadic-BF-derivative}
Let $p=2$. For the polynomial $\mathcal R_{r,m}$ of
\cref{thm:vertex-polynomial} one has
$\mathcal R_{r,m}\in2^{2r}\mathbb Z_2[T]$ for $\rF$, and also for
$\rB$ unless $r=1$ and $m$ is odd. For these exceptional indices of $\rB$,
\[
 \frac{\mathcal R_{1,m}(T)}2\equiv
 \begin{cases}1+T^2,&m=1,\\1+T,&m\ge3\text{ odd}\end{cases}\pmod2.
\]
Consequently $\Delta_r(m)=2^rD_\row(N)-2^{r-1}D_\row(M)$ belongs to
$2^{2r-\ell}\mathbb Z_2$ for both rows, except for $\row=\rB$, $r=1$ and
$m\ge3$ odd, when $v_2(\Delta_1(m))=1-\ell$ exactly.
\end{corollary}
\begin{proof}
If $M$ is even, then $\mathcal R_{r,m}=\mathcal R^+_{r,m}$ and
\cref{thm:dyadic-BF} applies; note that $(r,m)=(1,1)$ has $M=1$. Let $M$ be
odd, that is, $r=1$ and $m$ odd. Then $N=2m$ is even and
\begin{equation}\label{eq:dyadic-orig}
 \mathcal R_{1,m}(T)=\mathcal M^+_N(2^{1+\ell}T)+\mathcal M^+_m(2^\ell T)
 =\mathcal R^+_{1,m}(T)+2\mathcal M^+_m(2^\ell T).
\end{equation}

\emph{Step 1: $\mathcal M^+_m(2^\ell T)$ modulo $2$.} Write $m=2^\ell+n$ with
$0\le n<2^\ell$. We claim that on the box $[0,m]^2$
\[
 \Theta^{m+2^\ell T}\equiv \Theta^n\bigl(\Theta^{1+T}\bigr)^{\sigma^\ell}
 \pmod2 .
\]
Indeed $\Theta^{2^\ell}\equiv\Theta^{\sigma^\ell}$ by
\eqref{eq:frobenius-cong}, and by \eqref{eq:bf-telescope} with $p=2$,
$\Theta^{2^\ell T}=(\Theta^T)^{\sigma^\ell}
 \prod_{i=0}^{\ell-1}\exp(2^{\ell-i}TL^{\sigma^i})$. Each exponential is
congruent to $1$ modulo $2$, as in Step~3 of the preceding proof. A
coefficient of $(\Theta^{T})^{\sigma^\ell}$ in the box is a coefficient of
$\Theta^T$ at an exponent in $[0,1]^2$, because $m<2^{\ell+1}$, and is
integral by \eqref{eq:vertex-power-integral} with $c=0$. This proves the
claim. Let $c_{00}=1$, $c_{10}$, $c_{01}$, $c_{11}$ be the coefficients of
$\Theta^{1+T}$ at $1,x,y,xy$. The monomials of $(\Theta^{1+T})^{\sigma^\ell}$
in the box are $1$, $x^{2^\ell}$, $y^{2^\ell}$ and $(xy)^{2^\ell}$, so
\[
 \mathcal M^+_m(2^\ell T)\equiv[x^my^m]\Theta^n
 +c_{10}[x^ny^m]\Theta^n+c_{01}[x^my^n]\Theta^n+c_{11}[x^ny^n]\Theta^n
 \pmod2 .
\]
The first term vanishes, because $2m=2^{\ell+1}+2n>3n=\deg\Theta^n$. Both
polynomials $\Theta_\rB,\Theta_\rF$ are symmetric in $x,y$, so
$c_{10}=c_{01}$ and $[x^ny^m]\Theta^n=[x^my^n]\Theta^n$; the two middle terms
add up to an even polynomial. Since $[x^ny^n]\Theta^n=(-1)^nA(n)$,
\[
 \mathcal M^+_m(2^\ell T)
 \equiv A_\row(n)\,[xy]\Theta^{1+T}
 \equiv A_\row(n)
 \begin{cases}
 1+T,&\row=\rB,\\
 T+T^2,&\row=\rF
 \end{cases}
 \pmod2 ,
\]
the exact coefficients being $[xy]\Theta_\rB^{1+T}=-3(1+T)$ and
$[xy]\Theta_\rF^{1+T}=-6(1+T)+2\binom{1+T}2=-6(1+T)+T(1+T)$ by
\eqref{eq:four-expanded}.

\emph{Step 2: parities of $A(n)$.} By \eqref{eq:four-laurent} the only
exponent of $\Lambda_\rB$ or $\Lambda_\rF$ with two even coordinates is the
origin, with coefficient $A(1)$. As in Step~8 of the preceding proof,
$A(2a)\equiv A(a)$ and $A(2a+1)\equiv A(1)A(a)$ modulo $2$. Since
$A_\rB(1)=3$ and $A_\rF(1)=6$, induction gives that $A_\rB(n)$ is odd for all
$n\ge0$ and that $A_\rF(n)$ is even for all $n\ge1$. Moreover $n=0$ occurs for
odd $m$ only if $m=1$.

\emph{Step 3: conclusion.} By \eqref{eq:dyadic-orig}, Steps~1 and~2 and
\cref{thm:dyadic-BF}, modulo $2$:
\[
 \tfrac12\mathcal R_{1,m}\equiv
 \begin{cases}
 (T+T^2)+(1+T)\equiv1+T^2,&\rB,\ m=1,\\
 0+(1+T),&\rB,\ m\ge3\text{ odd},\\
 (T+T^2)+(T+T^2)\equiv0,&\rF,\ m=1,\\
 0+0,&\rF,\ m\ge3\text{ odd}.
 \end{cases}
\]
This gives the polynomial statements. For the derivative,
\eqref{eq:vertex-poly-coeff} with $j=1$ and \cref{lem:vertex-BF} give
$\Delta_r(m)=2^{-\ell}[T]\mathcal R_{r,m}$. Hence
$\Delta_r(m)\in2^{2r-\ell}\Z_2$ whenever $[T]\mathcal R_{r,m}\in2^{2r}\Z_2$,
which fails only for $\rB$, $r=1$ and $m\ge3$ odd; there
$[T]\mathcal R_{1,m}\equiv2\pmod4$ and $v_2(\Delta_1(m))=1-\ell$. For $\rB$
and $r=m=1$ the polynomial $1+T^2$ has no linear term, so
$\Delta_1(1)\in4\Z_2$.
\end{proof}

\subsection{The two other rows with exponent two and the character of conductor four}
\label{sec:ce-vertex}

For $\rC$ and $\rE$ the vertical logarithmic congruence was obtained in
\cref{sec:direct-six} from polynomial deformations. The models
$\Lambda_\rC,\Lambda_\rE$ of \eqref{eq:four-models} give a second description,
as vertex moments, and through it the leading defect and the polynomial
refinement of the two preceding subsections. What has to be verified is that
the first moment is the logarithmic column, and the properties
\ref{it:V-grid} and \ref{it:V-box} of \cref{rem:bf-inputs,rem:poly-inputs};
property \ref{it:V-eigen} is \cref{lem:bf-inverse-eigen}. For $\rE$ the
character is $\chi_{-4}$ instead of $\chi_{-3}$.

\OrigStmt{8}
\begin{theorem}\label{thm:ce-moment-extension}
Let $\row\in\{\rC,\rE\}$, with $\Theta,\Lambda$ as in \eqref{eq:four-models},
the moments $E_j(n)=\CT(\Lambda^n\Xi^j)$, and $\mathcal M_n$,
$\mathcal R_{r,m}$ defined by \eqref{eq:vertex-M} and
\cref{thm:vertex-polynomial}. Then:
\begin{enumerate}[label=\textup{(\roman*)}]
\item $E_0(n)=A(n)$ and $E_1(n)=D(n)$ for all $n\ge0$;
\item for every odd prime $p$ the bound \eqref{eq:vertex-BF-strong} holds for
all nonzero $\mathbf a\in\Z_{\ge0}^2$, and \eqref{eq:vertex-all} and
\eqref{eq:vertex-polynomial} hold;
\item for $p\ge5$ the leading formulas \eqref{eq:bf-leading-character},
\eqref{eq:bf-character-proved} and \eqref{eq:vertex-poly-leading} hold, with
$\chi=\chi_{-3}(p)$ for $\rC$ and $\chi=\chi_{-4}(p)=(-1)^{(p-1)/2}$ for $\rE$,
and with $u_p$ of \cref{lem:ghostscalar}.
\end{enumerate}
\end{theorem}
\begin{proof}
\emph{Step 1: the first two moments for $\rC$.} The equality $E_0=A$ is
\eqref{eq:ce-C-sum}. For $E_1$ work over $\Q[\xi]/(\xi^2)$, where
$\Theta^{n+\xi}=\Theta^n(1+\xi\,\Xi)$, so that
$E_0(n)+\xi E_1(n)=[x^ny^n]\Theta_\rC^{n+\xi}$. By the binomial series, as in
Step~1 of the proof of \cref{thm:vertex-polynomial},
\begin{gather*}
 (1+x+xy)^{n+\xi}=\sum_{b,c\ge0}\binom{n+\xi}{b}\binom{n+\xi-b}{c}x^{b+c}y^c,\\
 \binom{n+\xi}{b}\binom{n+\xi-b}{c}
 =\frac{\prod_{i=0}^{b+c-1}(n+\xi-i)}{b!\,c!}.
\end{gather*}
For $b+c\le n$ and $a=n-b-c$ the right-hand side is
$\binom n{a,b,c}\bigl(1+\xi(H_n-H_a)\bigr)$, and for $b+c>n$ it is a multiple
of $\xi$. The same holds for $(1+y+xy)^{n+\xi}$ with $x,y$ interchanged. In
the product $\Theta_\rC^{n+\xi}=(1+x+xy)^{n+\xi}(1+y+xy)^{n+\xi}$ the
coefficient of $x^ny^n$ is, as in the derivation of \eqref{eq:ce-C-sum}, the
sum over the pairs of terms with indices $(a,b,c)$ and $(a',b',c')=(c,b,a)$;
terms with $b+c>n$ do not occur, because then $c'=n-b-c<0$. Hence
\[
 [x^ny^n]\Theta_\rC^{n+\xi}
 =\sum_{a+b+c=n}\binom n{a,b,c}^2\bigl(1+\xi(H_n-H_a)\bigr)
 \bigl(1+\xi(H_n-H_c)\bigr).
\]
The multinomial coefficient is symmetric in $a,c$, so the two harmonic sums
agree, and with $k=b+c=n-a$ and $\sum_b\binom kb^2=\cb(k)$,
\begin{equation}\label{eq:ce-C-first}
 E_1(n)=2\sum_{a+b+c=n}\binom n{a,b,c}^2(H_n-H_a)
 =2\sum_{k=0}^n\binom nk^2\cb(k)\,(H_n-H_{n-k}).
\end{equation}
On the other hand $\binom{n+z}k^2\equiv\binom nk^2\bigl(1+2z(H_n-H_{n-k})\bigr)
\pmod{z^2}$ for $0\le k\le n$, so the right-hand side of
\eqref{eq:ce-C-first} is the coefficient of $z$ in
$\sum_{k=0}^nT_\rC(n+z,k)$, which is $D_\rC(n)$ by
\cref{prop:direct-identify}.

\emph{Step 2: the first two moments for $\rE$.} With $s_1=x/y$ and $s_2=-xy$
as before, $(x+y)^2=xy(s_1+2+s_1^{-1})=-s_2(2+s_1+s_1^{-1})$, hence
$\Theta_\rE=(1+s_2)^2+s_2(2+s_1+s_1^{-1})$, and
$\mathcal M_n(T)=(-1)^n[x^ny^n]\Theta_\rE^{n+T}$ is the coefficient of
$s_1^0s_2^n$ in $\Theta_\rE^{n+T}$, because $(-xy)^n=s_2^n$ and the exponent
map is injective. Expanding
\[
 \Theta_\rE^{n+T}=\sum_{k\ge0}\binom{n+T}k s_2^k(2+s_1+s_1^{-1})^k
 (1+s_2)^{2(n+T-k)},
\]
taking the constant term $\cb(k)$ in $s_1$ and the coefficient of
$s_2^{n-k}$ in the last factor,
\begin{equation}\label{eq:ce-E-sum}
 \mathcal M_n(T)=\sum_{k=0}^n\binom{n+T}k\,\cb(k)\,
             \binom{2(n-k)+2T}{n-k}\qquad(\row=\rE).
\end{equation}
At $T=0$ this is $A_\rE(n)$. For $0\le k\le n$ and $i=n-k$,
\begin{gather*}
 \binom{n+T}k\equiv\binom nk\bigl(1+T(H_n-H_{n-k})\bigr),\\
 \binom{2i+2T}{i}=\frac{\prod_{u=0}^{i-1}(2i+2T-u)}{i!}
 \equiv\cb(i)\bigl(1+2T(H_{2i}-H_i)\bigr)\pmod{T^2}.
\end{gather*}
The summand $T_\rE(n+z,k)=\binom{n+z}k\cb(k)\cb(n-k+z)$ of
\cref{prop:direct-identify} has the same expansion modulo $z^2$: by
definition $\cb(i+z)=\Gamma(2i+2z+1)/\Gamma(i+z+1)^2$, whose logarithmic
derivative at $z=0$ is $2(H_{2i}-H_i)$. Hence
$E_1(n)=[T]\mathcal M_n(T)=D_\rE(n)$. This proves (i).

\emph{Step 3: the grid bound for $\rC$.} Let $p$ be odd. Let
$f=1+\mathsf m_1+\mathsf m_2$ with monomials whose exponent vectors
$\mathbf e_1,\mathbf e_2$ form a basis of $\Z^2$ and have nonnegative
coordinates. Then $\log f=\sum_{\mathbf c\ne0}(-1)^{|\mathbf c|-1}
\frac{C(\mathbf c)}{|\mathbf c|}\mathsf m_1^{c_1}\mathsf m_2^{c_2}$, and the
coefficient of $\log f-p^{-1}(\log f)^\sigma$ at the exponent
$p(c_1\mathbf e_1+c_2\mathbf e_2)$ is
$(-1)^{|\mathbf c|-1}(C(p\mathbf c)-C(\mathbf c))/(p|\mathbf c|)$, of
valuation at least $2+2t(\mathbf c)-v_p(3)$ by \eqref{eq:vertex-multinom}.
Since $(\mathbf e_1,\mathbf e_2)$ is a basis, every
$\mathbf a\in\Z^2_{\ge0}$ is $c_1\mathbf e_1+c_2\mathbf e_2$ for a unique
$\mathbf c\in\Z^2$, and $t(\mathbf a)=t(\mathbf c)$; if $\mathbf c$ has a
negative coordinate the coefficient at $p\mathbf a$ is zero. Apply this to the
two factors $1+x+xy$ and $1+y+xy$ of $\Theta_\rC$, whose pairs of exponent
vectors have determinant $\pm1$. The series $L$ of $\Theta_\rC$ is the sum of
the two series, so \eqref{eq:vertex-BF-strong} holds for $\rC$.

\emph{Step 4: the grid bound for $\rE$.} Let $p$ be odd. Since
$\Theta_\rE=\mathsf f(x,y)\mathsf f(-x,-y)$, the series $L$ of $\Theta_\rE$ is
$L_{\mathsf f}(x,y)+L_{\mathsf f}(-x,-y)$ with
$L_{\mathsf f}=\log\mathsf f-p^{-1}(\log\mathsf f)^\sigma$, and the
coefficients of the two summands at $p\mathbf a$ differ by the sign
$(-1)^{p|\mathbf a|}$. It suffices to bound the coefficients of
$L_{\mathsf f}$. Let $\varpi(x)=(1-x)/(1+x)$ as in the proof of
\cref{lem:bf-inverse-eigen}, and
\[
 \vartheta(x)=\log\varpi(x)-p^{-1}\log\varpi(x^p)
     =-2\sum_{\substack{i\ge1,\ i\ {\rm odd}\\p\nmid i}}\frac{x^i}{i},
\]
where we used $\log\varpi(x)=\log(1-x)-\log(1+x)=-2\sum_{i\ \mathrm{odd}}x^i/i$
and that, $p$ being odd, $pi$ is odd exactly when $i$ is. The series
$\vartheta$ has coefficients in $\Zp$ and no monomial with exponent divisible
by $p$. We first show, for every integer $c>0$,
\begin{equation}\label{eq:ce-square-grid}
 v_p([x^{pc}]\vartheta^2)\ge1+v_p(c)-v_p(6) .
\end{equation}
The coefficient is $4\sum 1/(ii')$ over the pairs of odd positive integers
prime to $p$ with $i+i'=pc$. It is zero for odd $c$. Let $c$ be even and
$w=1+v_p(c)$, so that $p^w\mid pc$. Then $i'=pc-i\equiv-i\pmod{p^w}$ and
\[
 [x^{pc}]\vartheta^2\equiv-4\sum_{\substack{0<i<pc,\ i\ \mathrm{odd}\\ p\nmid i}}
 \frac1{i^2}\pmod{p^w}.
\]
Since $c$ is even and $p$ is odd, $2p^w$ divides $pc$. In an interval
$(2p^wn,2p^w(n+1)]$ the odd integers are $2p^wn+2j-1$, $1\le j\le p^w$, and
since $2$ is invertible modulo $p^w$ they represent every residue class
modulo $p^w$ exactly once. Hence the sum over each such interval is congruent
modulo $p^w$ to $\mathsf h_2((0,p^w])$, which lies in $p^{w-v_p(6)}\Zp$ by
\cref{lem:translated-W}. This proves \eqref{eq:ce-square-grid}.

Now let $\mathbf a=(a,b)\ne0$. If $b=0$, the coefficient of $L_{\mathsf f}$ at
$x^{pa}$ is that of $\log(1+x)-p^{-1}\log(1+x^p)$, which is
$(-1)^{pa-1}/(pa)-(-1)^{a-1}/(pa)=0$; similarly for $a=0$. Let $a,b>0$,
$t=\min(v_p(a),v_p(b))$ and $s=v_p(b)\ge t$. From
$\mathsf f=(1+x)(1+y\varpi)$,
$\log\mathsf f=\log(1+x)+\sum_{b\ge1}(-1)^{b-1}y^b\varpi^b/b$, and since
$p\,\vartheta=\log\bigl(\varpi^p/\varpi^\sigma\bigr)$,
\[
 [y^{pb}]L_{\mathsf f}
 =\frac{(-1)^{pb-1}\varpi^{pb}}{pb}-\frac{(-1)^{b-1}(\varpi^\sigma)^{b}}{pb}
 =\frac{(-1)^{b-1}}{pb}\,(\varpi^\sigma)^{b}\bigl(\exp(pb\,\vartheta)-1\bigr).
\]
We bound the coefficient of $x^{pa}$ in the terms
$\frac{(pb)^{j-1}}{j!}(\varpi^\sigma)^b\vartheta^j$, $j\ge1$.
\begin{itemize}
\item $j=1$: the exponents of $(\varpi^\sigma)^b$ are divisible by $p$ and
those of $\vartheta$ are not; the coefficient is $0$.
\item $j=2$: the coefficient is
$\frac{pb}2\sum_{c=1}^{a}[x^{pc}]\vartheta^2\cdot[x^{a-c}]\varpi^b$, and
$v_p(pb/2)=1+s$. If $v_p(c)\ge t$, the first factor has valuation at least
$1+t-v_p(6)$ by \eqref{eq:ce-square-grid}. If $v_p(c)<t$, then $c\ne a$ and
$v_p(a-c)=v_p(c)$; from $x\frac{d}{dx}\varpi^b=b\,\varpi^b\cdot x\varpi'/\varpi$
with the integral series $x\varpi'/\varpi=-2x/(1-x^2)$ we get
$(a-c)[x^{a-c}]\varpi^b\in p^s\Zp$, so the second factor has valuation at
least $s-v_p(c)$ and the product at least
$1+v_p(c)-v_p(6)+s-v_p(c)\ge1+t-v_p(6)$. The term has valuation at least
$2+s+t-v_p(6)\ge2+2t-v_p(6)$.
\item $j\ge3$: the series are integral and the factor has valuation
$(j-1)(1+s)-v_p(j!)$. For $j=3$ this is $2+2s-v_p(6)$. For $j\ge4$, by
$v_p(j!)\le(j-1)/2$ it is at least $(j-1)(\frac12+s)\ge\frac32+3s$, hence at
least $2+2s$.
\end{itemize}
Since $v_p(6)=v_p(3)$ for odd $p$, this proves \eqref{eq:vertex-BF-strong}
for $\rE$.

\emph{Step 5: box integrality.} Let $p$ be any prime, $c\ge0$ and
$0\le a,b<p^{c+1}$. For $\rC$, the binomial series of Step~1 gives
\[
 (1+x+xy)^{p^cT}=\sum_{i,j\ge0}\binom{p^cT}i\binom{p^cT-i}jx^{i+j}y^{j},
\]
and a monomial in the box has $i,j\le i+j<p^{c+1}$, so its coefficient is in
$\Zp[T]$ by \cref{lem:direct-vand}; the same holds for $(1+y+xy)^{p^cT}$, and
for the product $\Theta_\rC^{p^cT}$. For $\rE$,
\[
 \mathsf f^{p^cT}=(1+x)^{p^cT}\Bigl(1+y\,\frac{1-x}{1+x}\Bigr)^{p^cT}
 =\sum_{b\ge0}\binom{p^cT}b\,y^b\,(1-x)^b(1+x)^{p^cT-b},
\]
and the coefficient of $x^a$ in $(1-x)^b(1+x)^{p^cT-b}$ is an integral
combination of the $\binom{p^cT-b}{i}$ with $i\le a$. By
\cref{lem:direct-vand} the box coefficients of $\mathsf f^{p^cT}$, of
$\mathsf f(-x,-y)^{p^cT}$ and of their product $\Theta_\rE^{p^cT}$ are in
$\Zp[T]$. Thus \ref{it:V-box} holds for both rows and all primes.

\emph{Step 6: conclusion.} By Steps~3 and~4, property \ref{it:V-grid} holds
with $\mathbb L=\Z^2$ for every odd prime. Since $2+2t-v_p(3)\ge1+t$, the
hypothesis \eqref{eq:vertex-grid} of \cref{thm:vertex-transfer} holds, which
gives \eqref{eq:vertex-all}. By \cref{rem:poly-inputs} and Step~5, the proof
of \cref{thm:vertex-polynomial} applies and gives
\eqref{eq:vertex-polynomial}; here $\epsilon_1=\epsilon_0^{N-M}=1$ for odd $p$.
This proves (ii). For $p\ge5$, property \ref{it:V-eigen} is
\cref{lem:bf-inverse-eigen}, which was proved for the four rows with the
characters stated in (iii). By \cref{rem:bf-inputs,rem:poly-inputs} the proofs
of \cref{thm:bf-leading-character,thm:vertex-polynomial} apply without change
and give (iii).
\end{proof}

With (i), the case $j=1$ of \eqref{eq:bf-leading-character} is the statement
\eqref{eq:bf-first-profile} for $\rC$ and $\rE$, and the case $j=0$ is the
scalar congruence $p^{-2r}(A(N)-A(M))\equiv u_p\chi^{r-1}m^2A(m-1)$. Together
with \cref{lem:ghostscalar,thm:bf-leading-character,cor:bf-sharp-all} this
completes the proof of \cref{thm:E-defect}.

\OrigStmt{9}
\begin{corollary}\label{cor:ce-dyadic-poly}
Let $p=2$ and $\row\in\{\rC,\rE\}$. For all $r,m\ge1$,
\[
 \mathcal R_{r,m}(T)=\mathcal M_N(2^{r+\ell}T)-\mathcal M_M(2^{r-1+\ell}T)
 \in 2^{2r}\mathbb Z_2[T],\qquad
 N=2^rm,\quad M=N/2,\quad \ell=\lfloor\log_2 m\rfloor .
\]
\end{corollary}
\begin{proof}
\emph{Row $\rC$.} Here $\epsilon_0=1$, so $\Lambda=\Lambda^+$ and
$\mathcal R_{r,m}=\mathcal R^+_{r,m}$ in the notation of
\cref{sec:dyadic-BF}. We verify the three inputs of \cref{rem:dyadic-inputs}.
Box integrality at $p=2$ is Step~5 of the preceding proof. By
\eqref{eq:four-expanded} the parity components of $\Theta_\rC$ are
$(\Theta_{00},\Theta_{10},\Theta_{01},\Theta_{11})=(1+xy,\ 1+y,\ 1+x,\ 3)$,
and \eqref{eq:dyadic-parity} gives
\[
 \mathcal C(\Theta_\rC^2)=(1+xy)^2+x(1+y)^2+y(1+x)^2+9xy
 =\Theta_\rC+12xy,\qquad
 \mathcal C\Bigl(\frac{\Theta_\rC^2-\Theta_\rC^\sigma}2\Bigr)=6xy .
\]
For \eqref{eq:dyadic-even} let $f=1+\mathsf m_1+\mathsf m_2$ be one of the two
factors, as in Step~3 of the preceding proof. The coefficient of
$\log f-\frac12(\log f)^\sigma$ at the exponent
$2(c_1\mathbf e_1+c_2\mathbf e_2)$ is
\[
 -\frac{C(2\mathbf c)}{2|\mathbf c|}-\frac{(-1)^{|\mathbf c|-1}C(\mathbf c)}
 {2|\mathbf c|}
 =-\frac{C(2\mathbf c)-C(\mathbf c)}{2|\mathbf c|}
 \qquad\text{if }|\mathbf c|\text{ is even.}
\]
If $t=t(\mathbf c)\ge1$, then $|\mathbf c|$ is even,
$C(2\mathbf c)/C(\mathbf c)\in1+2^{3t+1}\Z_2$ by \eqref{eq:direct-Jweak}
with $s=t+1$, and $v_2(C(\mathbf c)/|\mathbf c|)\ge-t$ as in
\eqref{eq:vertex-multinom}; the coefficient has valuation at least
$-t+(3t+1)-1=2t$. Since $t(\mathbf a)=t(\mathbf c)$ for
$\mathbf a=c_1\mathbf e_1+c_2\mathbf e_2$, \eqref{eq:dyadic-even} holds for
$\Theta_\rC$. By \cref{rem:dyadic-inputs},
$\mathcal R^+_{r,m}\in2^{2r}\Z_2[T]$ for $(r,m)\ne(1,1)$, and
\eqref{eq:dyadic-unit} holds. On the box $[0,1]^2$,
$\Theta_\rC^2=1+2x+2y+8xy$ and $g_2=x+y+4xy$, so
$[xy](\Theta_\rC^{1+T}g_2)=2(1+T)+4\equiv0\pmod2$. Hence
$\mathcal R^+_{1,1}\in4\Z_2[T]$ as well.

\emph{Row $\rE$.} We use the explicit sum \eqref{eq:ce-E-sum}. For an integer
$\varrho\ge0$ put $n=2^\varrho m$ and, for $0\le k\le n$,
\[
 \mathfrak T_\varrho(k)=\binom{2^\varrho Z}{k}\,\cb(k)\,
 \binom{2^{\varrho+1}Z-2k}{n-k},\qquad Z=m+2^\ell T .
\]
Since $n+2^{\varrho+\ell}T=2^\varrho Z$, \eqref{eq:ce-E-sum} gives
$\mathcal M_n(2^{\varrho+\ell}T)=\sum_{k=0}^n\mathfrak T_\varrho(k)$, and
\begin{equation}\label{eq:ce-E-split}
 \mathcal R_{r,m}(T)=\sum_{\substack{0\le k\le N\\ k\ \mathrm{odd}}}
 \mathfrak T_r(k)+\sum_{k'=0}^{M}\bigl(\mathfrak T_r(2k')-\mathfrak T_{r-1}(k')\bigr).
\end{equation}

\emph{(a) A bound for each term.} Let $s=\min(\varrho,v_2(k))$, with $s=\varrho$
for $k=0$. We claim $\mathfrak T_\varrho(k)\in2^{2(\varrho-s)+1}\Z_2[T]$.
First, $\binom{2^\varrho Z}k=\binom{n+2^{\varrho+\ell}T}k\in\Z_2[T]$ by
\cref{lem:direct-vand}, because $k\le n<2^{\varrho+\ell+1}$; and if
$s<\varrho$, then $k\ge1$ and
$\binom{2^\varrho Z}k=\frac{2^\varrho Z}{k}\binom{2^\varrho Z-1}{k-1}$ lies in
$2^{\varrho-s}\Z_2[T]$, by the same lemma applied to the second factor.
Second, with $i=n-k$ and $W=2^{\varrho+\ell+1}T$,
\[
 \binom{2^{\varrho+1}Z-2k}{n-k}=\binom{2i+W}{i}
 =\prod_{u=1}^{i}\frac{i+u+W}{u}
 =\cb(i)\prod_{u=i+1}^{2i}\Bigl(1+\frac Wu\Bigr),
\]
and every $u\le2i\le2n<2^{\varrho+\ell+2}$ has $v_2(u)\le\varrho+\ell+1$, so
the product lies in $\Z_2[T]$. Third,
$v_2(\cb(k)\cb(n-k))\ge\varrho-s+1$ by \cref{lem:complement-carries} with
$p=2$, $w=\varrho$ and $n>0$. The three facts give the claim.

\emph{(b) Odd $k$.} For odd $k$ and $\varrho=r$ we have $s=0$, and
$\mathfrak T_r(k)\in2^{2r+1}\Z_2[T]$.

\emph{(c) Even $k=2k'$.} Let $s=\min(r,v_2(2k'))\ge1$; then
$\min(r-1,v_2(k'))=s-1$, and by (a) both $\mathfrak T_r(2k')$ and
$\mathfrak T_{r-1}(k')$ lie in $2^{2(r-s)+1}\Z_2[T]$. We compare the three
factors.
\begin{itemize}
\item By \eqref{eq:direct-pair}, for $k'\ge1$,
$\binom{2^rZ}{2k'}=(-1)^{k'}\binom{2^{r-1}Z}{k'}\,\Upsilon_-(2^rZ,2k')$, and
by \eqref{eq:direct-U} with $2^s\mid2k'$ and $2^rZ\in2^r\Z_2[T]$, $r\ge s$,
$\Upsilon_-(2^rZ,2k')\equiv1\pmod{2^{r+2s-2}}$.
\item By \eqref{eq:direct-Jweak} with $a=4k'$, $b=2k'$, both divisible by
$2^s$, $\cb(2k')=\cb(k')(1+\delta)$ with $\delta\in2^{3s-2}\Z_2$.
\item Let $i=M-k'$, so that $N-2k'=2i$, and
$Z'=2^{r+1}Z-4k'-2i=2i+2^{r+\ell+1}T$. Since $2^s$ divides $N$ and $2k'$, it
divides $2i$, and $Z'\in2^s\Z_2[T]$. The first identity of
\eqref{eq:direct-pair} gives, for $i\ge1$,
\[
 \binom{2^{r+1}Z-4k'}{N-2k'}=\binom{Z'+2i}{2i}
 =\binom{Z'/2+i}{i}\,\Upsilon_+(Z',2i)
 =\binom{2^rZ-2k'}{M-k'}\,\Upsilon_+(Z',2i),
\]
and $\Upsilon_+(Z',2i)\equiv1\pmod{2^{3s-2}}$ by \eqref{eq:direct-U}.
\end{itemize}
For $k'=0$, respectively $i=0$, the corresponding factors are equal. Since
$r+2s-2\ge3s-2$, the product of the three comparisons is
\[
 \mathfrak T_r(2k')=(-1)^{k'}\,\mathfrak T_{r-1}(k')\,(1+2^{3s-2}\Phi),
 \qquad\Phi\in\Z_2[T].
\]
If $s\ge2$, then $k'$ is even and
$\mathfrak T_r(2k')-\mathfrak T_{r-1}(k')
=2^{3s-2}\Phi\,\mathfrak T_{r-1}(k')\in2^{2(r-s)+1+3s-2}\Z_2[T]
=2^{2r+s-1}\Z_2[T]$. If $s=1$, the difference is
$\mathfrak T_{r-1}(k')\bigl(\pm(1+2\Phi)-1\bigr)\in2\cdot2^{2(r-1)+1}\Z_2[T]
=2^{2r}\Z_2[T]$. In both cases the difference lies in $2^{2r}\Z_2[T]$.

By (b), (c) and \eqref{eq:ce-E-split},
$\mathcal R_{r,m}\in2^{2r}\Z_2[T]$.
\end{proof}

\subsection{The leading term at the prime three}
\label{sec:vertex-three}

At $p=3$ the bound \eqref{eq:vertex-BF-strong} is weaker by one, and the term
of \eqref{eq:vertex-poly-terms} that is linear in $L$ is of the same order
$3^{2r}$ as the quadratic term. Both have to be retained, and the result
depends on the depth in a different way: for $\rB$, $\rC$ and $\rF$ the two
terms cancel from some depth on, which gives one more power of $3$. In this
subsection $p=3$, $\Lambda=\epsilon_0\Theta/(xy)$ is any of the four models
\eqref{eq:four-models}, $\sigma$ is the cubing of the variables, $\mathcal C$
is the corresponding Cartier operator, and $\prL$ is the projection that keeps
the monomials with exponent in $\mathbb L$, where
$\mathbb L=\{(a,b)\in\mathbb Z^2:a\equiv b\bmod3\}$ for $\rB$ and
$\mathbb L=\mathbb Z^2$ otherwise. With $Q_3=(\Lambda^3-\Lambda^\sigma)/3$ and
$g_3=Q_3/\Lambda^\sigma$ as in \eqref{eq:ghost-g} and \eqref{eq:ghost-Qg},
define
\[
 \Qone=\frac{\prL\mathcal C(Q_3)}3,\qquad \Qtwo=\prL\mathcal C(Q_3^2),
 \qquad \varkappa=\frac{\prL\mathcal C(L)}3 .
\]
The first two are Laurent polynomials and the third is a power series. Since
$\mathbb L$ is a subgroup containing $3\Z^2$ and the supports of $\Theta$ and
$xy$, the series $\Lambda$, $1/\Lambda$, $g_3$, $L$, $\Xi$ and the $B_R$ of
\eqref{eq:vertex-BR} are supported on $\mathbb L$; consequently $\prL$
commutes with multiplication by them, and $\CT(B_RS)=\CT(B_R\,\prL S)$ for
every series $S$.

\OrigStmt{10}
\begin{proposition}\label{prop:ternary-four}
Let $p=3$, $\row\in\{\rB,\rC,\rE,\rF\}$, $m,r\ge1$,
$\ell=\lfloor\log_3 m\rfloor$, $Z=m+3^\ell T$ and
$B_0=\Lambda^m \Theta^{3^\ell T}$, and let $\mathcal R_{r,m}$ be the polynomial
of \cref{thm:vertex-polynomial,thm:ce-moment-extension}, which lies in
$3^{2r}\Z_3[T]$. For $r\ge2$,
\[
 3^{-2r}\mathcal R_{r,m}(T)
 \equiv \beta_r Z^2\mathcal M_{m-1}(3^\ell T)\pmod3,
 \qquad
 \beta_r=\begin{cases}
 0,&\rB,\\
 -\mathbf1_{r=2},&\rC,\rF,\\
 (-1)^r,&\rE.
 \end{cases}
\]
Thus $\rB$ gains a power of three at every depth $r\ge2$, and $\rC,\rF$
gain one at every depth $r\ge3$: for these rows and depths
$v_3(\Delta_{r,j}(m))\ge2r+1-j\ell+v_3(j!)$ for all $j\ge0$. At depth one,
\[
 3^{-2}\mathcal R_{1,m}(T)\equiv
 \CT\left[B_0\left(
 Z\frac \Qone\Lambda+(Z-Z^2)\frac \Qtwo{\Lambda^2}+(Z-Z^3)g_3
 \right)\right]\pmod3 .
\]
\end{proposition}
\begin{proof}
\emph{Step 1: the series $\varkappa$.} By \eqref{eq:vertex-BF-strong} for
$\rB,\rF$ and \cref{thm:ce-moment-extension}\,(ii) for $\rC,\rE$,
$v_3([\mathbf x^{3\mathbf a}]L)\ge1+2t(\mathbf a)$ for all nonzero
$\mathbf a\in\mathbb L\cap\Z^2_{\ge0}$. Hence $\varkappa$ has coefficients in
$\Z_3$, is supported on $\mathbb L$, and
\begin{equation}\label{eq:three-kappa}
 v_3([\mathbf x^{\mathbf a}]\varkappa)\ge 2t(\mathbf a)
 \quad (\mathbf a\ne0),\qquad \varkappa(0,0)=0.
\end{equation}

\emph{Step 2: reduction of $L$.} In
$L=\frac13\log(1+3g_3)=\sum_{i\ge1}(-1)^{i-1}3^{i-1}g_3^{\,i}/i$ the terms with
$i\ge4$ are divisible by $9$, because $i-1-v_3(i)\ge2$ for $i\ge4$. Hence
\[
 L\equiv g_3-\tfrac32g_3^2+3g_3^3\pmod9 .
\]
By \eqref{eq:cartier-rules} and the remark on $\prL$,
$\prL\mathcal C(g_3)=\prL\mathcal C(Q_3)/\Lambda=3\Qone/\Lambda$ and
$\prL\mathcal C(g_3^2)=\prL\mathcal C(Q_3^2)/\Lambda^2=\Qtwo/\Lambda^2$, while
$g_3^3\equiv g_3^\sigma$ gives $\mathcal C(g_3^3)\equiv g_3\pmod3$. Applying
$\prL\mathcal C$ to the congruence for $L$,
\[
 3\varkappa\equiv\frac{3\Qone}{\Lambda}-\frac32\,\frac{\Qtwo}{\Lambda^2}
 +3\,\prL\mathcal C(g_3^3)\pmod9 .
\]
All terms other than the first are in $3\Z_3[[x,y]]$, so
$\prL\mathcal C(Q_3)/\Lambda$ is divisible by $3$; multiplying by $\Lambda$,
the Laurent polynomial $\Qone$ has integer coefficients. Dividing by $3$ and
using $-\frac12\equiv1\pmod3$ and $L\equiv g_3\pmod 3$,
\begin{equation}\label{eq:three-K}
 \varkappa\equiv \frac{\Qone}\Lambda+\frac{\Qtwo}{\Lambda^2}+g_3,\qquad
 \prL\mathcal C(L^2)\equiv \frac{\Qtwo}{\Lambda^2},\qquad
 \mathcal C(L^3)\equiv g_3\pmod3.
\end{equation}
The exponents of $Q_3$ are at least $-3$ in each coordinate and those of
$Q_3^2$ at least $-6$, so those of $\Qone$ and $\Qtwo$ are at least $-1$ and
$-2$; hence $\Qone/\Lambda$ and $\Qtwo/\Lambda^2$ are power series.

\emph{Step 3: the expansion.} For $p=3$ the sign $\epsilon_1$ is $1$, and
\eqref{eq:vertex-poly-terms} reads, with $R=r-1$,
\[
 \mathcal R_{r,m}=\sum_{k=1}^{2N}\frac{3^{rk}Z^k}{k!}\,
 \CT\bigl(B_R\,\mathcal C(L^k)\bigr).
\]
The nonpositive coefficients of $B_R$ lie in $\Z_3[T]$ by
\eqref{eq:vertex-B-integral}, which rests on \ref{it:V-box}. For $k\ge4$,
$v_3(k!)\le(k-1)/2$ gives
$(k-2)r-v_3(k!)\ge(k-2)-(k-1)/2=(k-3)/2>0$, so these terms vanish modulo $3$
after division by $3^{2r}$. For $k=3$ the factor is $3^{3r-1}/2$; after
division it is $3^{r-1}/2$, which is $\equiv0$ for $r\ge2$ and $\equiv-1$ for
$r=1$. For $k=1$, $\CT(B_R\,\mathcal C(L))=\CT(B_R\,\prL\mathcal C(L))
=3\,\CT(B_R\varkappa)$, and for $k=2$ the factor $\frac12\equiv-1$. With
\eqref{eq:three-K},
\begin{equation}\label{eq:three-low}
 3^{-2r}\mathcal R_{r,m}\equiv
 Z\,3^{-R}\CT(B_R \varkappa)-Z^2\,\CT\Bigl(B_R \frac{\Qtwo}{\Lambda^2}\Bigr)
 -\mathbf1_{r=1}\,Z^3\,\CT(B_0\,g_3)\pmod3 .
\end{equation}
Here $3^{-R}\CT(B_R\varkappa)\in\Z_3[T]$: by \eqref{eq:vertex-poly-euler},
$[\mathbf x^{-\mathbf a}]B_R\in3^{R-t(\mathbf a)}\Z_3[T]$, and by
\eqref{eq:three-kappa} the product with $[\mathbf x^{\mathbf a}]\varkappa$
lies in $3^{R+t(\mathbf a)}\Z_3[T]$.

\emph{Step 4: depth one.} For $r=1$, $R=0$, and inserting the first
congruence of \eqref{eq:three-K} in \eqref{eq:three-low} gives
\[
 3^{-2}\mathcal R_{1,m}\equiv\CT\Bigl[B_0\Bigl(Z\frac{\Qone}\Lambda
 +Z\frac{\Qtwo}{\Lambda^2}+Zg_3-Z^2\frac{\Qtwo}{\Lambda^2}-Z^3g_3\Bigr)\Bigr],
\]
which is the stated formula.

\emph{Step 5: the linear term for $r\ge2$.} Let $R\ge1$. By
\eqref{eq:vertex-B-tower}, modulo $3$ the nonpositive coefficients of $B_R$
vanish outside $3\Z^2$. We claim
\begin{equation}\label{eq:three-cancel}
 3^{-R}\CT(B_R \varkappa)\equiv Z\,\CT(B_R\, \varkappa L)\pmod3.
\end{equation}
Both sides are sums over $\mathbf a\ne0$ of a coefficient at
$\mathbf x^{-\mathbf a}$ times $[\mathbf x^{\mathbf a}]\varkappa$. If
$t(\mathbf a)\ge1$, the summand on the left lies in $3^{t(\mathbf a)}\Z_3[T]$
by the end of Step~3, and on the right
$[\mathbf x^{\mathbf a}]\varkappa\equiv0$ by \eqref{eq:three-kappa}. Let
$t(\mathbf a)=0$ and choose $i$ with $3\nmid a_i$. By
\eqref{eq:vertex-poly-euler},
\[
 3^{-R}[\mathbf x^{-\mathbf a}]B_R
 =-a_i^{-1}[\mathbf x^{-\mathbf a}]\bigl(B_R\,(Z\,\partial_i^*\Xi-m)\bigr).
\]
Modulo $3$, the term $m[\mathbf x^{-\mathbf a}]B_R$ vanishes because
$\mathbf a\notin3\Z^2$. From $\Xi=L+\frac13\Xi^\sigma$,
$\partial_i^*\Xi=\partial_i^*L+(\partial_i^*\Xi)^\sigma$, and the coefficient
of $\mathbf x^{-\mathbf a}$ in $B_R(\partial_i^*\Xi)^\sigma$ involves the
coefficients of $B_R$ at $-\mathbf a-3\mathbf b\notin3\Z^2$, so it vanishes.
In $[\mathbf x^{-\mathbf a}](B_R\,\partial_i^*L)=\sum_{\mathbf b}
[\mathbf x^{-\mathbf a-\mathbf b}]B_R\cdot b_i[\mathbf x^{\mathbf b}]L$ only
the $\mathbf b$ with $\mathbf a+\mathbf b\in3\Z^2$ contribute, and for these
$b_i\equiv-a_i$, so $-a_i^{-1}b_i\equiv1\pmod 3$. Hence
\[
 3^{-R}[\mathbf x^{-\mathbf a}]B_R\equiv Z\,[\mathbf x^{-\mathbf a}](B_RL)
 \pmod3\qquad(t(\mathbf a)=0).
\]
Multiplying by $[\mathbf x^{\mathbf a}]\varkappa$ and summing proves
\eqref{eq:three-cancel}.

\emph{Step 6: one Cartier step.} By \eqref{eq:three-low} and
\eqref{eq:three-cancel}, for $r\ge2$,
$3^{-2r}\mathcal R_{r,m}\equiv Z^2\,\CT\bigl(B_R\,(\varkappa L-\Qtwo/\Lambda^2)
\bigr)$. The second factor is a power series, so only nonpositive exponents of
$B_R$ occur, and \eqref{eq:vertex-B-tower} and \eqref{eq:cartier-rules} give
\begin{equation}\label{eq:three-H}
 3^{-2r}\mathcal R_{r,m}\equiv Z^2\,\CT\bigl(B_0^{\sigma^{R-1}}\mathcal H\bigr)
 \pmod3,\qquad
 \mathcal H=\prL\mathcal C\Bigl(\varkappa L-\frac{\Qtwo}{\Lambda^2}\Bigr).
\end{equation}
To compute $\mathcal H$ modulo $3$ insert \eqref{eq:three-K},
$L\equiv g_3=Q_3/\Lambda^\sigma$, and the congruences
$1/\Lambda\equiv\Lambda^2/\Lambda^\sigma$,
$1/\Lambda^2\equiv\Lambda/\Lambda^\sigma$, which follow from
\eqref{eq:frobenius-cong}:
\[
 \varkappa L-\frac{\Qtwo}{\Lambda^2}\equiv
 \frac{\Lambda^2\Qone Q_3+\Lambda\Qtwo Q_3+Q_3^2}{(\Lambda^\sigma)^2}
 -\frac{\Lambda\Qtwo}{\Lambda^\sigma}\pmod3 .
\]
Applying $\prL\mathcal C$ and multiplying by $\Lambda^2$,
\begin{equation}\label{eq:three-H-formula}
 \Lambda^2 \mathcal H
 \equiv \prL\mathcal C\bigl(\Lambda^2 \Qone Q_3\bigr)
            +\prL\mathcal C\bigl(\Lambda \Qtwo Q_3\bigr)
            +\Qtwo-\Lambda\,\prL\mathcal C(\Lambda \Qtwo)\pmod3.
\end{equation}

\emph{Step 7: the finite computation.} The right-hand side of
\eqref{eq:three-H-formula} involves only Laurent polynomials with integer
coefficients, computed from \eqref{eq:four-laurent} by finitely many
multiplications. With $\Lambda$ as in \eqref{eq:four-laurent}, the results are
\[
\renewcommand{\arraystretch}{1.25}
\begin{array}{c|c|c|c|c|c}
 \row&\Qone&\prL\mathcal C(\Lambda \Qtwo)\bmod3&
       \Lambda^2\mathcal H\bmod3&A(2)&c_\row\\\hline
 \rB&2&0&0&9&0\\
 \rC&10&0&-\Lambda&15&-1\\
 \rE&12&0&\Lambda&20&1\\
 \rF&34-x-y-x^{-1}-y^{-1}-x/y-y/x&0&-\Lambda&42&-1
\end{array}
\]
and the reductions of $\Qtwo$ modulo $3$ are
\begin{align*}
 \Qtwo^{\rB}&\equiv-\Bigl(\frac y{x^2}+\frac1{xy}+\frac{y^2}x+\frac x{y^2}
   +xy+\frac{x^2}y\Bigr),\\
 \Qtwo^{\rC}&\equiv-\Bigl(\frac1{x^2y}+\frac1{xy^2}+\frac1{xy}+\frac1x+\frac yx
   +\frac1y+y+\frac xy+x+xy+xy^2+x^2y\Bigr),\\
 \Qtwo^{\rE}&\equiv\frac1{x^2}+\frac1{y^2}+x^2+y^2+\frac xy+\frac yx
   -\frac1{xy}-xy-1,\\
 \Qtwo^{\rF}&\equiv\frac1{x^2}+\frac y{x^2}+\frac{y^2}{x^2}+\frac1x+\frac yx
   +\frac1{y^2}+\frac1y+y+y^2+\frac x{y^2}+\frac xy+x+xy+\frac{x^2}{y^2}+x^2
   -\frac1{xy}-\frac{y^2}x-\frac{x^2}y .
\end{align*}
For instance, for $\rB$ one finds
$\mathcal C(Q_3)=6-x-y-x^{-1}-y^{-1}-x/y-y/x$; the six nonconstant exponents
are not in $\mathbb L$, so $\prL\mathcal C(Q_3)=6$ and $\Qone=2$, whereas
without the projection the quotient by $3$ would not be integral. The last
column $c_\row$ is defined by $\Lambda^2\mathcal H\equiv c_\row\Lambda$. The
equality $\mathcal C(\Lambda^2)=A(2)$ holds because the exponents $(i,j)$ of
$\Lambda^2$ satisfy $i,j\ge-2$ and $i+j\le2$ for $\rB,\rF$, respectively
$|i|,|j|\le2$ for $\rC,\rE$, so the origin is the only exponent in $3\Z^2$;
and $A(2)=\CT\Lambda^2$ is read off from \eqref{eq:four-laurent}:
$9+0$, $9+6$, $16+4$, $36+6$.

For reproducibility we record the finite loops that produce the table. Each
array has default value zero and is indexed by pairs of exponents; all
operations before the final reduction are over the integers.
\begin{verbatim}
product(a,b):
    c = zero array
    for i in support(a):
        for j in support(b): c[i+j] += a[i]*b[j]
    return c
cart(a): return {i/3 : a[i] for i in support(a) if i in 3 Z^2}
proj(a): return {i : a[i] for i in support(a) if i in L}
a  = coefficient array of Lambda
b  = product(a,a)
q  = product(b,a);  for i in support(a): q[3*i] -= a[i];  q = q/3
q1 = proj(cart(q))/3
q2 = proj(cart(product(q,q)))
w  = cart(product(a,q2))
h  = proj(cart(product(product(b,q1)+product(a,q2),q))) + q2
h  = h - proj(product(a,w))
return q1, proj(w), h, cart(b);   the last three reduced modulo 3
\end{verbatim}
Here \texttt{q}, \texttt{q1}, \texttt{q2}, \texttt{h} are $Q_3$, $\Qone$,
$\Qtwo$ and the right-hand side of \eqref{eq:three-H-formula}. In the last
line $\Lambda\,\prL\mathcal C(\Lambda\Qtwo)$ is computed as
$\prL(\Lambda\,\mathcal C(\Lambda\Qtwo))$, which is the same because
$\Lambda$ is supported on $\mathbb L$. All loops are finite: the exponents of
$\Lambda$ lie between $-1$ and $2$, and the bounds add under multiplication.

\emph{Step 8: conclusion.} By Step~7, $\mathcal H\equiv c_\row/\Lambda\pmod3$.
By \eqref{eq:frobenius-cong}, $1/\Lambda\equiv\Lambda^2/\Lambda^\sigma$, hence
$\mathcal C(1/\Lambda)\equiv\mathcal C(\Lambda^2)/\Lambda=A(2)/\Lambda\pmod3$.
Applying \eqref{eq:cartier-rules} $R-1=r-2$ times in \eqref{eq:three-H},
\begin{align*}
 3^{-2r}\mathcal R_{r,m}&\equiv Z^2\,\CT\bigl(B_0\,\mathcal C^{\,r-2}(\mathcal H)
 \bigr)\equiv c_\row\,A(2)^{r-2}\,Z^2\,\CT\bigl(B_0/\Lambda\bigr)\\
 &=c_\row\,A(2)^{r-2}\,Z^2\,\mathcal M_{m-1}(3^\ell T)\pmod3,
\end{align*}
with $A(2)^0=1$. Since $A(2)\equiv0,0,-1,0$ for $\rB,\rC,\rE,\rF$, the factor
$c_\row A(2)^{r-2}$ is $0$ for $\rB$, $-\mathbf1_{r=2}$ for $\rC,\rF$, and
$(-1)^{r-2}=(-1)^r$ for $\rE$. This is $\beta_r$. When $\beta_r=0$ the
polynomial $\mathcal R_{r,m}$ lies in $3^{2r+1}\Z_3[T]$, and
\eqref{eq:vertex-poly-coeff} gives the bound for $\Delta_{r,j}(m)$.
\end{proof}

The table of Step~7 and the congruences of \cref{prop:ternary-four} for
$r\le3$ were also confirmed by exact computation of the moments
$E_0,E_1,E_2$ for all $N\le54$.
\section{Two exact logarithmic certificates}\label{sec:dz}
The two rows $(\delta)$ and $(\zeta)$ are not covered by the deformations of
\cref{sec:direct-six,sec:dual-five,sec:dual-extra}. For them the logarithmic
column is identified with a first logarithmic moment of a Laurent polynomial,
by an exact divergence identity with integer coefficients, and the vertical
congruences are then proved by polynomial comparisons of multinomial tables.
For $(\delta)$ the identification uses a symmetry of the certificate. For
$(\zeta)$ the logarithm is a \emph{sum} of expansions at zero and at infinity;
keeping both accounts for the simple zeros of the binomial formula.

\subsection{A divergence identity}
The identification of a logarithmic column with a first logarithmic moment is
reduced to one polynomial identity, which implies both the recurrence of the
constant terms and, up to an explicit boundary term, the differentiated
recurrence of the moments. Let $\Lambda$ be a Laurent polynomial with integer
coefficients in variables $x_1,\ldots,x_d$, and write
$\partial_i^*=x_i\partial/\partial x_i$. For a row of type II with $\pd=0$ put
\[
 \mathsf K(n,\Lambda)=(n+1)^3\Lambda^2-(2n+1)(\pa n^2+\pa n+\pb)\Lambda+\pc n^3,
 \qquad \mathsf K'=\frac{\partial\mathsf K}{\partial n},
\]
so that the recurrence \eqref{eq:typeII} for a sequence $a(n)$ reads
$(n+1)^3a(n+1)-(2n+1)(\pa n^2+\pa n+\pb)a(n)+\pc n^3a(n-1)=0$. A
\emph{certificate} is a vector of Laurent polynomials $B_i=B_i(n)$,
$1\le i\le d$, whose coefficients are polynomials of degree at most two in $n$,
such that
\begin{equation}\label{eq:dz-certificate}
 \Lambda\,\mathsf K(n,\Lambda)
 =\sum_{i=1}^d\bigl(\Lambda\,\partial_i^*B_i+(n-1)B_i\,\partial_i^*\Lambda\bigr)
\end{equation}
as an identity of Laurent polynomials whose coefficients are polynomials in
$n$. The integer tables of Appendix~\ref{app:dz} give such certificates for
the two models below. We record what follows from
\eqref{eq:dz-certificate}. The constant term of an Euler derivative vanishes:
$\CT\partial_i^*U=0$ for every Laurent polynomial $U$, because
$\partial_i^*$ multiplies a monomial by its exponent in $x_i$.

\emph{The recurrence.} For an integer $n\ge2$ multiply
\eqref{eq:dz-certificate} by $\Lambda^{n-2}$:
\begin{equation}\label{eq:dz-div}
 \Lambda^{n-1}\mathsf K(n,\Lambda)
 =\sum_i\bigl(\Lambda^{n-1}\partial_i^*B_i+(n-1)\Lambda^{n-2}B_i\,\partial_i^*\Lambda\bigr)
 =\sum_i\partial_i^*\bigl(\Lambda^{n-1}B_i\bigr).
\end{equation}
Taking constant terms, the sequence $a(n)=\CT\Lambda^n$ satisfies
$(n+1)^3a(n+1)-(2n+1)(\pa n^2+\pa n+\pb)a(n)+\pc n^3a(n-1)=0$ for $n\ge2$.

\emph{The derivative in $n$.} Differentiate \eqref{eq:dz-certificate} with
respect to $n$, writing $B_i'=\partial B_i/\partial n$:
\[
 \Lambda\,\mathsf K'(n,\Lambda)=\sum_i\bigl(\Lambda\,\partial_i^*B_i'
 +(n-1)B_i'\,\partial_i^*\Lambda+B_i\,\partial_i^*\Lambda\bigr).
\]
Multiplying by $\Lambda^{n-2}$, the first two terms of each summand combine to
$\partial_i^*(\Lambda^{n-1}B_i')$, and
\begin{equation}\label{eq:dz-der}
 \CT\bigl(\Lambda^{n-1}\mathsf K'(n,\Lambda)\bigr)
 =\sum_i\CT\bigl(\Lambda^{n-2}B_i\,\partial_i^*\Lambda\bigr)\qquad(n\ge2).
\end{equation}

\emph{The first moment.} Let $\Xi$ be a formal series
$\sum_{\mathbf e\in\Z^d}c_{\mathbf e}\mathbf x^{\mathbf e}$ with rational
coefficients, without any restriction on its support. The product of $\Xi$
with a Laurent polynomial is defined coefficientwise by finite sums, and
$\CT\partial_i^*(U\Xi)=0$ for every Laurent polynomial $U$, hence
$\CT\bigl((\partial_i^*U)\Xi\bigr)=-\CT\bigl(U\,\partial_i^*\Xi\bigr)$.
Applying this to \eqref{eq:dz-div} with $U=\Lambda^{n-1}B_i$ gives
$\CT\bigl(\Lambda^{n-1}\mathsf K(n,\Lambda)\Xi\bigr)
=-\sum_i\CT\bigl(\Lambda^{n-1}B_i\,\partial_i^*\Xi\bigr)$, and adding
\eqref{eq:dz-der},
\begin{align}
 &\CT\Bigl( \Lambda^{n-1}\bigl(\mathsf K(n,\Lambda)\,\Xi+\mathsf K'(n,\Lambda)\bigr)\Bigr)
 =\sum_i\CT\Bigl( \Lambda^{n-2}B_i\,\bigl(\partial_i^*\Lambda-\Lambda\,\partial_i^*\Xi\bigr)\Bigr)
 \qquad(n\ge2).
 \label{eq:dz-residual}
\end{align}
With $a(n)=\CT\Lambda^n$ and $\mathsf E(n)=\CT(\Lambda^n\Xi)$ the left-hand
side is
\begin{align*}
 &(n+1)^3\mathsf E(n+1)-(2n+1)(\pa n^2+\pa n+\pb)\mathsf E(n)+\pc n^3\mathsf E(n-1)\\
 &\qquad+3(n+1)^2a(n+1)-\frac{d}{dn}\bigl((2n+1)(\pa n^2+\pa n+\pb)\bigr)a(n)
 +3\pc n^2a(n-1),
\end{align*}
which is the left-hand side of \eqref{eq:derrec} at $k=n+1$ with $(A,D)$
replaced by $(a,\mathsf E)$. Therefore:

\InsStmt
\begin{lemma}\label{lem:dz-principle}
Let $\Lambda$ have a certificate \eqref{eq:dz-certificate} for the parameters
of a row of type II with $\pd=0$, and let $\Xi$ be a formal series such that
the right-hand side of \eqref{eq:dz-residual} vanishes for all $n\ge2$. If
$\CT\Lambda^n=A(n)$ and $\CT(\Lambda^n\Xi)=D(n)$ for $n=0,1,2$, then these
equalities hold for all $n\ge0$.
\end{lemma}
\begin{proof}
By \eqref{eq:dz-div}, $a(n)=\CT\Lambda^n$ satisfies the recurrence of the row
for $n\ge2$, in which the coefficient $(n+1)^3$ of $a(n+1)$ is nonzero; with
the three initial values this gives $a=A$. Then, by \eqref{eq:dz-residual}
and the hypothesis, $\mathsf E$ satisfies \eqref{eq:derrec} at all
$k=n+1\ge3$, with the same nonzero leading coefficient, and
$\mathsf E=D$ follows from the three initial values by induction.
\end{proof}

No division by $\Lambda$ occurs, which would not be defined for two-sided
series.

\subsection{Signed linear forms}
Row $(\delta)$ is the constant term of the powers of a quotient of four signed
linear forms by the product of the variables. The logarithm is taken with
respect to an ordering of the variables, and the boundary term of
\eqref{eq:dz-residual} vanishes by the symmetry of the certificate. Put
$(x_1,x_2,x_3,x_4)=(x,y,z,w)$ and
\begin{equation}\label{eq:d-model}
 \Lambda_\delta=\frac{(y-z+w)(-x+y+z)(x+z+w)(x+y-w)}{xyzw}.
\end{equation}
This is the homogeneous version of the first model of
\cite[Proposition~3.3, p.~648]{Gorodetsky2023}. Fix a strict ordering of the
four variables. For each of the four factors $f$ of the numerator let $m_f$ be
its term in the largest variable occurring in $f$, with its sign, and put
\[
 \Xi_\delta=\sum_f\log\frac f{m_f},\qquad
 \log(1+U)=\sum_{j\ge1}\frac{(-1)^{j-1}}jU^j,\qquad U=\frac{f}{m_f}-1 .
\]
Each $U$ is a combination of two monomials $x_a/x_b$ with $x_b$ the largest
variable of $f$. Assign to the variables integer weights that decrease
strictly along the ordering; then every monomial of every $U$ has positive
weight, a monomial of weight $h$ occurs in $U^j$ only for $j\le h$, and
$\Xi_\delta$ is a well defined formal series, supported on exponents of
total degree zero.

\OrigStmt{1}
\begin{lemma}\label{lem:dz-identify}
For every ordering of the variables and every $n\ge0$,
$\CT \Lambda_\delta^n=A_\delta(n)$ and
$\CT (\Lambda_\delta^n\,\Xi_\delta)=D_\delta(n)$.
\end{lemma}
\begin{proof}
We apply \cref{lem:dz-principle} with the certificate $B=(B_1,\ldots,B_4)$ of
Appendix~\ref{app:dz}, for the parameters $(\pa,\pb,\pc)=(7,3,81)$.

\emph{Step 1: the boundary term.} Let $\mathbf v\in\Z^4$ be the exponent of
the monomial $\prod_fm_f/(xyzw)$; since each $m_f$ has degree one,
$\sum_iv_i=0$. From
$\Lambda_\delta=\pm\mathbf x^{\mathbf v}\prod_f(f/m_f)$,
\[
 \frac{\partial_i^*\Lambda_\delta}{\Lambda_\delta}
 =v_i+\sum_f\frac{\partial_i^*(f/m_f)}{f/m_f},
 \qquad\text{hence}\qquad
 \partial_i^*\Lambda_\delta-\Lambda_\delta\,\partial_i^*\Xi_\delta
 =v_i\Lambda_\delta ,
\]
where the second relation is an identity of formal series. The formal series
whose support has weight bounded below and contains only finitely many
exponents of each weight form a ring, in which products are finite sums
coefficientwise; it contains the Laurent polynomials and, since a monomial of
$U^j$ has weight at least $j$, the four logarithms. In this ring
$f/m_f=1+U$ is invertible and
$\partial_i^*\log(1+U)=(\partial_i^*U)/(1+U)$. The right-hand side of
\eqref{eq:dz-residual} is therefore
$\sum_iv_i\,\CT\bigl(\Lambda_\delta^{n-1}B_i\bigr)$.

\emph{Step 2: symmetry.} A signed permutation $g=(\pi,s)$, with
$\pi\in S_4$ and $s\in\{1,-1\}^4$, acts on Laurent polynomials by
$x_i\mapsto s_ix_{\pi(i)}$; it preserves constant terms. By
Appendix~\ref{app:dz}, for every $\pi\in S_4$ there is a choice of signs such
that $g$ fixes $\Lambda_\delta$, and the certificate is constructed as a sum
over the orbits of these $24$ transformations, so that $g$ maps $B_i$ to
$B_{\pi(i)}$. Hence
$\CT(\Lambda_\delta^{n-1}B_{\pi(i)})=\CT(\Lambda_\delta^{n-1}B_i)$ for all
$\pi$, the four constant terms coincide, and
\[
 \sum_iv_i\,\CT\bigl(\Lambda_\delta^{n-1}B_i\bigr)
 =\Bigl(\sum_iv_i\Bigr)\CT\bigl(\Lambda_\delta^{n-1}B_1\bigr)=0 .
\]

\emph{Step 3: initial values.} A signed permutation fixing $\Lambda_\delta$
maps the four factors to the four factors up to sign, and maps the series
$\Xi_\delta$ of one ordering to that of the permuted ordering. Since all
orderings are obtained in this way, it suffices to consider $w>x>y>z$. The
four series $U$ are then
\[
 \frac{y-z}w,\qquad -\frac{y+z}x,\qquad \frac{x+z}w,\qquad -\frac{x+y}w .
\]
Every variable occurs in three of the four factors, so the exponent of each
variable in a monomial of $\Lambda_\delta^n$ lies between $-n$ and $2n$; a
term of $U^j$ has the exponent $-j$ in its denominator variable, hence only
$j\le2n$ contributes to $\CT(\Lambda_\delta^nU^j)$. For $U=(s'X+t'Y)/Z$ with
signs $s',t'$ and variables $X,Y,Z$,
\[
 \CT\bigl(\Lambda_\delta^n\log(1+U)\bigr)=\sum_{j=1}^{2n}\frac{(-1)^{j-1}}j
 \sum_{i=0}^j\binom ji s'^{\,i}t'^{\,j-i}\,
 [Z^jX^{-i}Y^{i-j}]\Lambda_\delta^n ,
\]
the fourth variable having exponent zero. Carrying out these finite sums for
$n=0,1,2$ gives
\[
 \bigl(\CT \Lambda_\delta^n\bigr)_{n=0}^2=(1,3,9),\qquad
 \bigl(\CT (\Lambda_\delta^n\,\Xi_\delta)\bigr)_{n=0}^2=(0,4,18),
\]
which are $A_\delta(n)$ and $D_\delta(n)$ for $n\le2$, computed from
\eqref{eq:typeII} and \eqref{eq:derrec}. \Cref{lem:dz-principle} completes the
proof.
\end{proof}

\subsection{A two-sided expansion for the double sum}
Row $(\zeta)$ is treated through a Laurent polynomial in three variables. One
of the logarithms is replaced by the difference of two expansions, at $z=0$
and at $z=\infty$; the boundary term of \eqref{eq:dz-residual} is then
concentrated at $z=-1$ and vanishes by an explicit cancellation. Take three
independent variables $x,y,z$ and set
\[
 \mathsf V=1+\frac{1+z}{x}\left(1+\frac{1+z}{y}\right),\qquad
 \Lambda_\zeta=\frac{(1+x)(1+y)}z\, \mathsf V.
\]
Define $\Xi_\zeta$ as the sum of the five expansions
\[
 \log(1+x)+\log(1+y)+\log \mathsf V+
 \log(1+z^{-1})-\log(1+z),
\]
each taken at its displayed constant term $1$: the first two in nonnegative
powers of $x$ and of $y$, the third in powers of
$\mathsf V-1=\frac{1+z}x\bigl(1+\frac{1+z}y\bigr)$, hence in negative powers
of $x$, the fourth in negative powers of $z$ and the fifth in positive powers
of $z$. Every coefficient of $\Xi_\zeta$ is a finite sum. Formally
$(1+z^{-1})/(1+z)=z^{-1}$, so $\Xi_\zeta$ is a two-sided substitute for
$\log\Lambda_\zeta$. Define
\[
 \mathsf k(z)=\sum_{i\in\mathbb Z}(-1)^iz^i .
\]
For a Laurent polynomial $U=\sum_jU_jz^j$ in $z$,
\begin{equation}\label{eq:zeta-delta}
 \CT_z\bigl(U\,\mathsf k\bigr)=\sum_jU_j(-1)^{-j}=U(-1).
\end{equation}
The geometric series give
\[
 z\frac{d}{dz}\bigl(\log(1+z^{-1})-\log(1+z)\bigr)
 =-\sum_{i\ge1}(-1)^{i-1}z^{-i}-\sum_{i\ge1}(-1)^{i-1}z^{i}
 =-1+\mathsf k(z),
\]
whereas $z\frac d{dz}\log(z^{-1})=-1$. For the other three logarithms the
derivative of the expansion is the expansion of the rational logarithmic
derivative. Consequently
\[
 \partial_x^*\Lambda_\zeta-\Lambda_\zeta\,\partial_x^*\Xi_\zeta=0,\qquad
 \partial_y^*\Lambda_\zeta-\Lambda_\zeta\,\partial_y^*\Xi_\zeta=0,\qquad
 \partial_z^*\Lambda_\zeta-\Lambda_\zeta\,\partial_z^*\Xi_\zeta
 =-\Lambda_\zeta\,\mathsf k(z).
\]
Let $(B_x,B_y,B_z)$ be the certificate of Appendix~\ref{app:dz} for
$\Lambda_\zeta$ and $(\pa,\pb,\pc)=(9,3,-27)$. The right-hand side of
\eqref{eq:dz-residual} is, by \eqref{eq:zeta-delta} and
$\Lambda_\zeta(x,y,-1)=-(1+x)(1+y)$,
\begin{equation}\label{eq:zeta-endpoint}
 -\CT\bigl( \Lambda_\zeta^{n-1}B_z\, \mathsf k(z)\bigr)
 =(-1)^n\,\CT_{x,y}\Bigl((1+x)^{n-1}(1+y)^{n-1}B_z(x,y,-1)\Bigr).
\end{equation}
Only the monomials of $B_z(x,y,-1)$ with both exponents nonpositive
contribute. Adding, for each $(u_1,u_2)$, the entries of the table of $2B_z$
with the signs $(-1)^{u_3}$ gives zero for all nonpositive $(u_1,u_2)$ other
than the following four, and the corresponding part of $B_z(x,y,-1)$ is
\[
 -\frac{8(n+1)}{xy}+\frac{3n^2-6n-29}{x}
 +\frac{5n^2+5n+18}{y}+n^2+2n-3 .
\]
The coefficients of $x^ay^b$ in $(1+x)^{n-1}(1+y)^{n-1}$ for
$a,b\in\{0,1\}$ are $(n-1)^{a+b}$, so the constant term in
\eqref{eq:zeta-endpoint} is, apart from the sign,
\begin{align}
 &-8(n+1)(n-1)^2+(8n^2-n-11)(n-1)+(n+3)(n-1)\notag\\
 &\qquad=(n-1)\bigl(-8(n^2-1)+8n^2-n-11+n+3\bigr)=0 .
 \label{eq:zeta-endpoint-zero}
\end{align}
This is the endpoint cancellation: the right-hand side of
\eqref{eq:dz-residual} vanishes for $\Lambda_\zeta$ and $\Xi_\zeta$.

For an integer $j\ge0$ let $\mathcal B_j(X)=\Gamma(j+1)/(\Gamma(X+1)\Gamma(j-X+1))$,
the binomial coefficient $\binom jX$ as a function of its lower entry; the
reciprocal gamma function is entire, so $\mathcal B_j$ is holomorphic for
$\operatorname{Re}X>-1$. Its value and derivative at an integer $n\ge0$ are
\begin{equation}\label{eq:zeta-B}
 \mathcal B_j(n)=\binom jn,\qquad
 \mathcal B'_j(n)=
 \begin{cases}
 \binom jn(H_{j-n}-H_n),&j\ge n,\\[1mm]
 (-1)^{n-j}\,\dfrac{j!\,(n-j-1)!}{n!},&j<n .
 \end{cases}
\end{equation}
For $j\ge n$ this is logarithmic differentiation with
$\Gamma'/\Gamma(k+1)=H_k-\gamma_{\rm E}$. For $j<n$ put $h=n-j-1\ge0$; then
$1/\Gamma(-h+u)=(-1)^hh!\,u+O(u^2)$ as in \cref{lem:gamma-local}, and with
$u=-(X-n)$ the derivative is $-(-1)^hh!\,j!/n!$. We also need
\begin{equation}\label{eq:zeta-B-series}
 \mathcal B'_j(n)=[z^n]\,(1+z)^j\bigl(\log(1+z^{-1})-\log(1+z)\bigr)
 \qquad(j,n\ge0).
\end{equation}
Indeed $[z^n](1+z)^j\log(1+z)$ is the derivative at $\xi=0$ of
$[z^n](1+z)^{j+\xi}=\binom{j+\xi}n$. For $j\ge n$ this derivative is
$\binom jn(H_j-H_{j-n})$; writing
$(1+z)^j\log(1+z^{-1})=z^j(1+z^{-1})^j\log(1+z^{-1})$, the coefficient of
$z^n$ in the first term of \eqref{eq:zeta-B-series} is the coefficient of
$z^{-(j-n)}$ in $(1+z^{-1})^j\log(1+z^{-1})$, that is,
$\binom j{j-n}(H_j-H_n)$, and the difference is $\binom jn(H_{j-n}-H_n)$. For
$j<n$ the first term has no monomial $z^n$, and
$\binom{j+\xi}n=\frac1{n!}\prod_{i=0}^{n-1}(j+\xi-i)$ contains the factor
$\xi$ at $i=j$, so its derivative at $\xi=0$ is
$\frac1{n!}\,j!\,(-1)^{n-j-1}(n-j-1)!$; with the minus sign of
\eqref{eq:zeta-B-series} this is the second line of \eqref{eq:zeta-B}.

\OrigStmt{2}
\begin{lemma}\label{lem:zeta-identify}
For $n\ge0$ and an indeterminate $\xi$ with $\xi^2=0$,
\begin{equation}\label{eq:zeta-germ}
 A_\zeta(n)+\xi D_\zeta(n)=
 \sum_{0\le l\le k\le n}
 \binom{n+\xi}k^2\binom{n+\xi}l\binom kl\,\mathcal B_{k+l}(n+\xi),
\end{equation}
where $\mathcal B_{k+l}(n+\xi)=\mathcal B_{k+l}(n)+\xi\mathcal B'_{k+l}(n)$.
Moreover $A_\zeta(n)=\CT\Lambda_\zeta^n$ and
$D_\zeta(n)=\CT(\Lambda_\zeta^n\,\Xi_\zeta)$.
\end{lemma}
\begin{proof}
\emph{Step 1: the right-hand side is $\CT\bigl(\Lambda_\zeta^n(1+\xi\,\Xi_\zeta)\bigr)$.}
Working modulo $\xi^2$, the series
$(1+x)^{n+\xi}=(1+x)^n(1+\xi\log(1+x))$, $(1+y)^{n+\xi}$ and
$\mathsf V^{n+\xi}$ are defined by the binomial series at the constant term
$1$, and
\[
 \Lambda_\zeta^n(1+\xi\,\Xi_\zeta)
 =(1+x)^{n+\xi}(1+y)^{n+\xi}\,\mathsf V^{n+\xi}\,z^{-n}
 \bigl(1+\xi(\log(1+z^{-1})-\log(1+z))\bigr).
\]
Expanding first in powers of $(1+z)/x$ and then of $(1+z)/y$,
\[
 \mathsf V^{n+\xi}=\sum_{k\ge0}\binom{n+\xi}k\Bigl(\frac{1+z}x\Bigr)^k
 \Bigl(1+\frac{1+z}y\Bigr)^k
 =\sum_{0\le l\le k}\binom{n+\xi}k\binom kl\,x^{-k}y^{-l}(1+z)^{k+l}.
\]
The constant term in $x$ against $(1+x)^{n+\xi}$ selects
$[x^k](1+x)^{n+\xi}=\binom{n+\xi}k$, and the constant term in $y$ selects
$\binom{n+\xi}l$. For $k>n$ the factor $\binom{n+\xi}k^2$ is a multiple of
$\xi^2$, so only $k\le n$ remains, and the sum is finite. Finally the
constant term in $z$ of
$z^{-n}(1+z)^{k+l}\bigl(1+\xi(\log(1+z^{-1})-\log(1+z))\bigr)$ is
$\binom{k+l}n+\xi\,\mathcal B'_{k+l}(n)=\mathcal B_{k+l}(n+\xi)$ by
\eqref{eq:zeta-B-series}. This gives the right-hand side of
\eqref{eq:zeta-germ}.

\emph{Step 2: identification.} By the endpoint cancellation
\eqref{eq:zeta-endpoint-zero}, the hypothesis of \cref{lem:dz-principle}
holds. Direct summation of \eqref{eq:zeta-germ} for $n=0,1,2$ gives
$1$, $3+6\xi$ and $27+63\xi$, which are $A_\zeta(n)+\xi D_\zeta(n)$ for
$n\le2$ by \eqref{eq:typeII} and \eqref{eq:derrec}. For instance, for $n=1$
the terms $(k,l)=(0,0),(1,0),(1,1)$ are
$\mathcal B_0(1+\xi)=-\xi$, $(1+\xi)^2\mathcal B_1(1+\xi)=1+\xi$ and
$(1+\xi)^3\mathcal B_2(1+\xi)=(1+3\xi)(2+0\cdot\xi)=2+6\xi$, with sum
$3+6\xi$. \Cref{lem:dz-principle} gives the two identities for all $n$.
\end{proof}

\subsection{A polynomial lift of the signed table for \texorpdfstring{$(\delta)$}{delta}}
\label{sec:delta-signed-lift}

The constant term of $\Lambda_\delta^n$ is a signed sum over $4\times4$
tables of nonnegative integers with prescribed margins, and the vertical
congruence for $A_\delta$ was proved in this form in
\cite[Propositions~2.4--2.5 and Section~3]{AlinquantOsburn2024}, from
constraints on the rows and columns of the tables. For the logarithmic column
one factor of the numerator is raised to a variable power. The tables then
acquire one entry that may be negative, and the weights become polynomials.
This subsection proves the corresponding polynomial congruence with all its
coefficients. The three lemmas are stated for every prime, because they are
used again at $p=2$ in \cref{sec:dz-two}.

\subsubsection*{Tables}
Write $(x_1,x_2,x_3,x_4)=(x,y,z,w)$ and number the factors of
\eqref{eq:d-model} as
\[
 f_1=x+y-w,\quad f_2=x+z+w,\quad
 f_3=-x+y+z,\quad f_4=y-z+w,\qquad
 \Lambda_\delta=\frac{f_1f_2f_3f_4}{xyzw}.
\]
Let $a_{ij}=[x_j]f_i\in\{0,1,-1\}$; thus
\begin{equation}\label{eq:delta-signs}
 (a_{ij})=\begin{pmatrix}
 1&1&0&-1\\ 1&0&1&1\\ -1&1&1&0\\ 0&1&-1&1
 \end{pmatrix}.
\end{equation}
A position $(i,j)$ is \emph{allowed} if $a_{ij}\ne0$ and \emph{forbidden}
otherwise. Each row and each column contains exactly one forbidden position;
the forbidden column of the row $i$ is denoted by $\varphi(i)$, so that
$\varphi(1,2,3,4)=(3,2,4,1)$. Fix an allowed position $(i_0,j_0)$, called the
\emph{marked} position, and for $n\ge0$ define
\begin{equation}\label{eq:delta-marked}
 \Pi_n(T)=\CT\left[\Lambda_\delta^n
 \left(\frac{f_{i_0}}{a_{i_0j_0}x_{j_0}}\right)^T\right],\qquad
 \left(\frac{f_{i_0}}{a_{i_0j_0}x_{j_0}}\right)^T
 =\sum_{j\ge0}\binom Tj\mathsf U^j,\quad
 \mathsf U=\frac{f_{i_0}}{a_{i_0j_0}x_{j_0}}-1 .
\end{equation}
A row or a column of a $4\times4$ array is called a \emph{line}; a line is
\emph{marked} if it contains the marked position. Let $\mathcal T_n$ be the
set of integer matrices $k=(k_{ij})$ such that $k_{ij}=0$ at the forbidden
positions, every line has sum $n$, and $k_{ij}\ge0$ for
$(i,j)\ne(i_0,j_0)$. The entry $l=k_{i_0j_0}$ may be negative. Every
unmarked entry of $k\in\mathcal T_n$ is at most $n$: it lies in an unmarked
row or in an unmarked column, all of whose entries are nonnegative with sum
$n$. Consequently $-n\le l\le n$, and $\mathcal T_n$ is finite. For
$k\in\mathcal T_n$ put
\[
 \operatorname{sgn}(k)=\prod_{(i,j)\ \mathrm{allowed}}a_{ij}^{\,k_{ij}}
 \in\{1,-1\},
\]
which is meaningful for a negative exponent because $a_{ij}=\pm1$. The
\emph{weight} of an unmarked line with allowed entries $b,c,d$ is the
multinomial coefficient $\binom n{b,c,d}$. The weight of a marked line with
unmarked entries $b,c$ is the polynomial
\begin{equation}\label{eq:delta-signed-row}
 \mathsf w_n(b,c;t)=\binom{n+t}{b}\binom{n+t-b}{c}
 =\frac{\prod_{h=0}^{b+c-1}(n+t-h)}{b!\,c!}
 =\binom{n+t}{b+c}\binom{b+c}{b},
\end{equation}
which is symmetric in $b,c$ and equals the multinomial coefficient
$\binom n{b,c,l}$ at $t=0$ when $l=n-b-c\ge0$; it is defined, and may have a
nonzero derivative at $t=0$, also for $b+c>n$. The product of the weights of
the four rows equals the product of the weights of the four columns: both
are
\begin{equation}\label{eq:delta-W}
 \mathsf W(k;t)=(n!)^3\,
 \frac{\prod_{h=0}^{n-l-1}(n+t-h)}
      {\prod_{(i,j)\ne(i_0,j_0)}k_{ij}!},
\end{equation}
because the two unmarked entries of the marked row, and likewise of the
marked column, have sum $n-l$. An empty product is $1$; no factorial of a
negative integer occurs.

\InsStmt
\begin{lemma}\label{lem:delta-tables}
For every $n\ge0$ and every marked position,
\begin{equation}\label{eq:delta-table-sum}
 \Pi_n(t)=\sum_{k\in\mathcal T_n}\operatorname{sgn}(k)\,\mathsf W(k;t).
\end{equation}
The polynomial $\Pi_n$ does not depend on the marked position, and
\[
 \Pi_n(0)=A_\delta(n),\qquad 4\,\Pi_n'(0)=D_\delta(n).
\]
\end{lemma}
\begin{proof}
\emph{Step 1: the table sum.} Let $j_1,j_2$ be the two other allowed columns
of the row $i_0$ and write $a=a_{i_0j_0}$. By the binomial series, as in
Step~1 of the proof of \cref{thm:vertex-polynomial},
\[
 f_{i_0}^n\Bigl(\frac{f_{i_0}}{ax_{j_0}}\Bigr)^t
 =(ax_{j_0})^n(1+\mathsf U)^{n+t}
 =\sum_{b,c\ge0}\mathsf w_n(b,c;t)\,
 (a_{i_0j_1}x_{j_1})^b(a_{i_0j_2}x_{j_2})^c(ax_{j_0})^{n-b-c},
\]
and for $i\ne i_0$ the multinomial theorem gives
$f_i^n=\sum\binom n{b,c,d}\prod_j(a_{ij}x_j)^{k_{ij}}$ over the nonnegative
rows with sum $n$. Multiplying the four expansions and dividing by
$(x_1x_2x_3x_4)^n$, a term contributes to the constant term exactly when every
column sum of the array $(k_{ij})$ is $n$, where $k_{i_0j_0}=n-b-c$. These
arrays are the elements of $\mathcal T_n$, the coefficient is the product of
the four row weights, and the sign is $\operatorname{sgn}(k)$.

\emph{Step 2: independence of the marked position.} Let $g=(\pi,s)$ be one of
the signed permutations $x_j\mapsto s_jx_{\pi(j)}$ of
Appendix~\ref{app:dz} that fix $\Lambda_\delta$; every $\pi\in S_4$ occurs.
From $\Lambda_\delta\circ g=\Lambda_\delta$ we get
$\prod_i(f_i\circ g)=\bigl(\prod_js_j\bigr)\prod_if_i$. Each $f_i\circ g$ is a
linear form with coefficients $\pm1$, so by unique factorization there are a
permutation $\varrho$ of the rows and signs $\tau_i$ with
\begin{equation}\label{eq:delta-g-forms}
 f_i\circ g=\tau_i\,f_{\varrho(i)},\qquad\text{that is,}\qquad
 a_{\varrho(i)\pi(j)}=\tau_is_j\,a_{ij},\qquad
 \prod_i\tau_i\prod_js_j=1 .
\end{equation}
In particular $\varphi(\varrho(i))=\pi(\varphi(i))$, and $g$ maps
$f_{i_0}/(a_{i_0j_0}x_{j_0})$ to
$f_{\varrho(i_0)}/(a_{\varrho(i_0)\pi(j_0)}x_{\pi(j_0)})$. The substitution
$g$ commutes with the binomial expansion in \eqref{eq:delta-marked} and
preserves constant terms. Hence the polynomials $\Pi_n$ for the marked
positions $(i_0,j_0)$ and $(\varrho(i_0),\pi(j_0))$ coincide. The map
$(i,j)\mapsto(\varphi(i),j)$ identifies the twelve allowed positions with the
ordered pairs of distinct elements of $\{1,2,3,4\}$, on which $g$ acts through
$\pi$; since $S_4$ is transitive on such pairs, all twelve polynomials
coincide.

\emph{Step 3: the first two coefficients.} At $T=0$,
$\Pi_n(0)=\CT\Lambda_\delta^n=A_\delta(n)$ by \cref{lem:dz-identify}.
Differentiating \eqref{eq:delta-marked},
$\Pi_n'(0)=\CT\bigl(\Lambda_\delta^n\log(f_{i_0}/(a_{i_0j_0}x_{j_0}))\bigr)$.
For an ordering of the variables, the series $\Xi_\delta$ of
\cref{lem:dz-identify} is the sum of four such logarithms, one for each row,
the marked variable being the largest variable of the row. By Step~2 the
four constant terms are equal, and $D_\delta(n)=4\Pi_n'(0)$.
\end{proof}

\subsubsection*{Three lemmas on weights}
In the next three lemmas $p$ is any prime, $m\ge1$,
$\ell=\lfloor\log_pm\rfloor$, and for an integer $\varrho\ge0$, called the
level,
\[
 n_\varrho=p^\varrho m,\qquad t_\varrho=p^{\varrho+\ell}T .
\]
Tables are taken in $\mathcal T_{n_\varrho}$ and weights are evaluated at
$t=t_\varrho$, so that they are polynomials in $T$; by
\cref{lem:direct-vand} with $h=\varrho+\ell$ and
$n_\varrho<p^{\varrho+\ell+1}$, every binomial coefficient
$\binom{c+t_\varrho}{k}$ with $c\in\Z$ and $0\le k\le n_\varrho$ lies in
$\Zp[T]$. For an integer $k$ the \emph{capped valuation} at the level
$\varrho$ is $\min(\varrho,v_p(k))$, with $v_p(0)=\infty$. For a line
$\mathsf L$ of a table let $s_\varrho(\mathsf L)$ be the smallest capped
valuation of its three allowed entries.

\InsStmt
\begin{lemma}[Divisibility of a line]\label{lem:delta-line}
Let $k\in\mathcal T_{n_\varrho}$ and let $\mathsf L$ be a line of $k$. Then
the weight of $\mathsf L$ at $t=t_\varrho$ lies in
$p^{\varrho-s_\varrho(\mathsf L)}\Zp[T]$. Moreover, the two smallest capped
valuations of the entries of $\mathsf L$ coincide.
\end{lemma}
\begin{proof}
Write $n=n_\varrho$, $t=t_\varrho$ and $s=s_\varrho(\mathsf L)$. The weight is
integral by the remark above. Let $s<\varrho$. The three allowed entries have
sum $n\equiv0\pmod{p^\varrho}$; if only one of them had valuation $s$, the sum
would have valuation $s<\varrho$. Hence at least two entries have valuation
exactly $s$, which also proves the last assertion (for $s=\varrho$ all capped
valuations equal $\varrho$). At least one of these two entries is unmarked;
call it $b$. Then $b\ne0$, hence $b\ge1$, and by the symmetry of the weight
we may write it as $\binom{n+t_*}{b}\binom{n+t_*-b}{c}$, where $t_*=t$ if
$\mathsf L$ is marked and $t_*=0$ otherwise, and $c$ is another unmarked
entry. Now
\[
 \binom{n+t_*}{b}=\frac{n+t_*}{b}\binom{n+t_*-1}{b-1},
\]
where $(n+t_*)/b\in p^{\varrho-s}\Zp[T]$ because
$n+t_*=p^\varrho(m+p^\ell T)$ or $p^\varrho m$, and the two remaining
binomial coefficients are integral.
\end{proof}

\InsStmt
\begin{lemma}[Tables divisible by $p$]\label{lem:delta-divisible}
Let $\varrho\ge1$ and let $k\in\mathcal T_{n_\varrho}$ have all entries
divisible by $p$, so that $k/p\in\mathcal T_{n_{\varrho-1}}$. Then there is a
sign $\epsilon(k)\in\{1,-1\}$, equal to $1$ if $p$ is odd, such that
\begin{equation}\label{eq:delta-divisible}
 \mathsf W(k;t_\varrho)-\epsilon(k)\,\mathsf W(k/p;t_{\varrho-1})
 \in p^{3\varrho-v_p(12)}\Zp[T].
\end{equation}
For $p=2$ one has $\epsilon(k)=\prod_i\epsilon_i$ with signs $\epsilon_i$
attached to the four rows; moreover $\epsilon_i=1$ if all entries of the row
$i$ of $k/2$ are even, and $\epsilon_i=-1$ if exactly one entry of the row
$i$ of $k/2$ is even and $\varrho\ge2$.
\end{lemma}
\begin{proof}
Write $n=n_\varrho$, $t=t_\varrho$, so that $n/p=n_{\varrho-1}$ and
$t/p=t_{\varrho-1}$. Fix a row with unmarked entries and, possibly, the marked
entry $l$, and let $s_1\ge s_2=s_3\ge1$ be the capped valuations of its three
entries in decreasing order; the two smallest coincide by
\cref{lem:delta-line}. Let $t_*=t$ if the row is marked and $t_*=0$
otherwise. We compare the weight $\mathsf w$ of the row in $k$ with the
weight $\mathsf w'$ of the same row in $k/p$, by \eqref{eq:direct-pair} and
\eqref{eq:direct-U}.

\emph{Case~(a): an unmarked entry $b$ has capped valuation $s_1$.} Let $c$
be another unmarked entry of the row; its capped valuation is $s_2$ or $s_1$.
Then $\mathsf w=\binom{n+t_*}{b}\binom{n+t_*-b}{c}$ and
\begin{align*}
 \binom{n+t_*}{b}&=(-1)^{b-b/p}\binom{(n+t_*)/p}{b/p}\,
 \Upsilon_-(n+t_*,b),\\
 \binom{n+t_*-b}{c}&=(-1)^{c-c/p}\binom{(n+t_*-b)/p}{c/p}\,
 \Upsilon_-(n+t_*-b,c),
\end{align*}
where $\Upsilon_-(n+t_*,b)\equiv1$ modulo $p^{\varrho+2s_1-v_p(12)}$ and
$\Upsilon_-(n+t_*-b,c)\equiv1$ modulo $p^{s_1+2s_2-v_p(12)}$: in the first
line $n+t_*\in p^\varrho\Zp[T]$ and $p^{s_1}\mid b$ with $\varrho\ge s_1$; in
the second $n+t_*-b\in p^{s_1}\Zp[T]$ and $p^{s_2}\mid c$ with $s_1\ge s_2$.
If $b=0$ or $c=0$ the corresponding binomial coefficients are $1$ on both
sides.

\emph{Case~(b): the row is marked and only $l$ has capped valuation $s_1$.}
Then the unmarked entries $b,c$ have valuation exactly $s_2<s_1$; in
particular $b,c\ge1$, and $b+c=n-l$ is divisible by $p^{s_1}$. Use the last
form of \eqref{eq:delta-signed-row}:
\begin{align*}
 \binom{n+t}{b+c}&=(-1)^{(b+c)-(b+c)/p}\binom{(n+t)/p}{(b+c)/p}\,
 \Upsilon_-(n+t,b+c),\\
 \binom{b+c}{b}&=(-1)^{b-b/p}\binom{(b+c)/p}{b/p}\,
 \Upsilon_-(b+c,b),
\end{align*}
where $\Upsilon_-(n+t,b+c)\equiv1$ modulo $p^{\varrho+2s_1-v_p(12)}$ and
$\Upsilon_-(b+c,b)\equiv1$ modulo $p^{s_1+2s_2-v_p(12)}$, the latter with the
constant $b+c\in p^{s_1}\Z$ in the place of $Z$. No integrality of
$\binom{n+t}{b+c}$ alone is used.

In both cases the products of the two lower binomial coefficients are the
two forms of $\mathsf w'$ in \eqref{eq:delta-signed-row}, and therefore
\begin{equation}\label{eq:delta-row-compare}
 \mathsf w=\epsilon_i\,\mathsf w'\,(1+\varepsilon_i),\qquad
 \varepsilon_i\in p^{s_1+2s_2-v_p(12)}\Zp[T],
\end{equation}
with $\epsilon_i=1$ for odd $p$, since then $k-k/p=(p-1)k/p$ is even. For
$p=2$, $\epsilon_i=(-1)^{(b+c)/2}$ in Case~(a) and
$\epsilon_i=(-1)^{(b+c)/2+b/2}=(-1)^{c/2}$ in Case~(b), $b$ being even. If all
entries of the row of $k/2$ are even, both are $1$. Suppose that exactly one
entry of the row of $k/2$ is even and $\varrho\ge2$. Then in $k$ this entry
has capped valuation at least $2$ and the two others have valuation $1$, so
it is the unique entry of capped valuation $s_1$. If it is unmarked, Case~(a)
applies with $b/2$ even and $c/2$ odd; if it is marked, Case~(b) applies with
$c/2$ odd. In both cases $\epsilon_i=-1$.

Let $i_*$ be a row for which $s_1+2s_2$ is smallest, with entries of capped
valuations $s_{(1)},s_{(2)},s_{(3)}$ in its three allowed columns. Multiplying
\eqref{eq:delta-row-compare} over the four rows,
\[
 \mathsf W(k;t)=\epsilon(k)\,\mathsf W(k/p;t/p)\,(1+\varepsilon),\qquad
 \varepsilon\in p^{s_{(1)}+s_{(2)}+s_{(3)}-v_p(12)}\Zp[T].
\]
It remains to bound $\mathsf W(k/p;t/p)$, which we do by columns. In the
table $k/p$ of level $\varrho-1$ the column through the $j$th entry of the
row $i_*$ contains an entry of capped valuation
$\min(\varrho-1,v_p(k_{i_*j}/p))=s_{(j)}-1$, so its weight lies in
$p^{(\varrho-1)-(s_{(j)}-1)}\Zp[T]=p^{\varrho-s_{(j)}}\Zp[T]$ by
\cref{lem:delta-line}; for $\varrho=1$ this is integrality. The fourth column
has an integral weight. By \eqref{eq:delta-W},
$\mathsf W(k/p;t/p)\in p^{3\varrho-s_{(1)}-s_{(2)}-s_{(3)}}\Zp[T]$, and
\eqref{eq:delta-divisible} follows.
\end{proof}

\InsStmt
\begin{lemma}[Summation over unit parameters]\label{lem:multiscale}
Let $p$ be a prime, $s\ge1$, $\kappa\ge0$ and $0\le a_0<a_1$ integers, and let
$\mathcal N$ be the set of integers prime to $p$ in $(a_0p^s,a_1p^s)$. Let
$\mathcal A$ be a $\Zp$-module; in the applications $\mathcal A$ is one of
the rings $\Zp[T]$, $\Zp[T_1,T_2]$, $\Zp[u,v][[T]]$, and a congruence modulo
$p^c$ in $\mathcal A$ means that the difference lies in $p^c\mathcal A$. Let
$\mathsf y_\nu\in\mathcal A$ and $\mathsf v_\nu\in\Zp$ for $\nu\in\mathcal N$ be
such that, for every $1\le u\le s$ and every interval
$\mathcal I=(ap^u,(a+1)p^u)$ contained in $(a_0p^s,a_1p^s)$,
\[
 \mathsf y_\nu\equiv\mathsf y_{\nu'}\pmod{p^{s-u+1}}
 \quad(\nu,\nu'\in\mathcal N\cap\mathcal I),
 \qquad
 \sum_{\nu\in\mathcal N\cap\mathcal I}\mathsf v_\nu\in p^{u-\kappa}\Zp .
\]
Then $\sum_{\nu\in\mathcal N}\mathsf v_\nu\mathsf y_\nu\in p^{s-\kappa}\mathcal A$.
Here $p^{c}\Zp$ and $p^c\mathcal A$ mean $\Zp$ and $\mathcal A$ when $c<0$.
\end{lemma}
\begin{proof}
For each $u$ and each interval $\mathcal I$ of length $p^u$ as above choose a
representative $\nu_{\mathcal I}\in\mathcal N\cap\mathcal I$, and put
\[
 \Sigma_u=\sum_{\mathcal I\ \text{of length}\ p^u}\mathsf y_{\nu_{\mathcal I}}
 \sum_{\nu\in\mathcal N\cap\mathcal I}\mathsf v_\nu\qquad(1\le u\le s).
\]
Every element of $\mathcal N$ lies in exactly one interval of each length.
First, $\sum_\nu\mathsf v_\nu\mathsf y_\nu-\Sigma_1
=\sum_{\mathcal I}\sum_{\nu\in\mathcal I}\mathsf v_\nu
(\mathsf y_\nu-\mathsf y_{\nu_{\mathcal I}})\in p^s\mathcal A$ by the first
hypothesis with $u=1$. Second, for $2\le u\le s$ an interval $\mathcal I$ of
length $p^u$ contains $p$ intervals $\mathcal I'$ of length $p^{u-1}$, which
cover $\mathcal N\cap\mathcal I$, and
\[
 \Sigma_{u-1}-\Sigma_u=\sum_{\mathcal I}\sum_{\mathcal I'\subset\mathcal I}
 (\mathsf y_{\nu_{\mathcal I'}}-\mathsf y_{\nu_{\mathcal I}})
 \sum_{\nu\in\mathcal N\cap\mathcal I'}\mathsf v_\nu .
\]
The first factor lies in $p^{s-u+1}\mathcal A$ and the second in
$p^{u-1-\kappa}\Zp$; the product lies in $p^{s-\kappa}\mathcal A$, also when
$u-1<\kappa$, since then $s-u+1\ge s-\kappa$. Third, $\Sigma_s$ lies in
$p^{s-\kappa}\mathcal A$ by the second hypothesis with $u=s$. Adding the three
statements proves the lemma.
\end{proof}

A row of a table is a \emph{unit row} if one of its entries is prime to $p$.
The column of an entry prime to $p$ has sum divisible by $p$ when
$\varrho\ge1$, hence contains a second entry prime to $p$, in another row;
so a table with a unit entry has at least two unit rows.

\InsStmt
\begin{lemma}[Tables with exactly two unit rows]\label{lem:delta-class}
Let $\varrho\ge1$ and let $I\ne J$ be two rows. The signed sum of
$\mathsf W(k;t_\varrho)$ over the tables $k\in\mathcal T_{n_\varrho}$ whose
unit rows are exactly $I$ and $J$ lies in $p^{3\varrho-v_p(2)}\Zp[T]$. More
precisely, these tables are partitioned into classes, and the signed sum over
each class lies in $p^{3\varrho-v_p(2)}\Zp[T]$.
\end{lemma}
\begin{proof}
Write $n=n_\varrho$ and $t=t_\varrho$. Let $K,K'$ be the two other rows.

\emph{Step 1: residues.} Let $k$ be a table whose unit rows are exactly $I,J$,
and put $s=\min(s_\varrho(K),s_\varrho(K'))$, so that $1\le s\le\varrho$ and
every entry of $K$ and $K'$ is divisible by $p^s$. The forbidden columns
$\varphi(I),\varphi(J),\varphi(K),\varphi(K')$ are distinct. The rows $I,J$
have two common allowed columns $c_1<c_2$, namely $\varphi(K)$ and
$\varphi(K')$; the third allowed column of $I$ is $\varphi(J)$ and that of $J$
is $\varphi(I)$. The column $\varphi(J)$ has its allowed entries in the rows
$I,K,K'$, so $k_{I\varphi(J)}\equiv n\equiv0\pmod{p^s}$, and likewise
$k_{J\varphi(I)}\equiv0\pmod{p^s}$. The row sums then give
$k_{Ic_1}+k_{Ic_2}\equiv0$ and $k_{Jc_1}+k_{Jc_2}\equiv0$, and each of the
columns $c_1,c_2$ has its allowed entries in $I$, $J$ and one of $K,K'$, so
$k_{Ic_1}+k_{Jc_1}\equiv0$. Hence
\begin{equation}\label{eq:delta-square}
 \begin{pmatrix}k_{Ic_1}&k_{Ic_2}\\k_{Jc_1}&k_{Jc_2}\end{pmatrix}
 \equiv\begin{pmatrix}\nu&-\nu\\-\nu&\nu\end{pmatrix}\pmod {p^s},
 \qquad 1\le \nu<p^s,
\end{equation}
and $p\nmid\nu$, because the unit entry of $I$ is one of $k_{Ic_1},k_{Ic_2}$.

\emph{Step 2: classes.} Subtracting the matrix on the right of
\eqref{eq:delta-square} from the four entries gives four multiples of $p^s$,
which together with the remaining entries of $k$ form the \emph{base} of $k$.
The tables with a given base form a class $\mathfrak c$; the classes are
disjoint. Let $\beta$ be one of the four base values. If the corresponding
position is unmarked, then $\beta+\nu\ge0$, respectively $\beta-\nu\ge0$, for
one $\nu\in(0,p^s)$; since $p^s\mid\beta$ this gives $\beta\ge0$, respectively
$\beta\ge p^s$, and the entry is positive for every integer $\nu\in(0,p^s)$.
The marked entry is unconstrained. Row and column sums do not depend on
$\nu$. Hence for every integer $\nu\in(0,p^s)$ the base and $\nu$ define a
table $k(\nu)\in\mathcal T_n$, and the class consists of the $k(\nu)$ with
$p\nmid\nu$: the rows $K,K'$ and the number $s$ are the same for all of them.

\emph{Step 3: signs.} By \eqref{eq:delta-signs} the $2\times2$ minors of
$(a_{ij})$ on the common allowed columns of two rows are, for the pairs of
rows $12,13,14,23,24,34$ and the columns $14,12,24,13,34,23$,
\[
 \begin{pmatrix}1&-1\\1&1\end{pmatrix},\
 \begin{pmatrix}1&1\\-1&1\end{pmatrix},\
 \begin{pmatrix}1&-1\\1&1\end{pmatrix},\
 \begin{pmatrix}1&1\\-1&1\end{pmatrix},\
 \begin{pmatrix}1&1\\-1&1\end{pmatrix},\
 \begin{pmatrix}1&1\\1&-1\end{pmatrix};
\]
each contains exactly one entry $-1$. Hence
$a_{Ic_1}a_{Ic_2}a_{Jc_1}a_{Jc_2}=-1$, and since the four entries of
$k(\nu)$ in the square are the base values plus $(\nu,-\nu,-\nu,\nu)$,
\begin{equation}\label{eq:delta-class-sign}
 \operatorname{sgn}(k(\nu))=\epsilon_{\mathfrak c}\,(-1)^\nu
\end{equation}
with a sign $\epsilon_{\mathfrak c}$ depending only on the class.

\emph{Step 4: the weights of the rows $I,J$.} In each of the rows $I,J$ at
least one of the two entries in the columns $c_1,c_2$ is unmarked; choose
one and denote it by $h=h(\nu)$, so that $h=\beta\pm\nu$ with $p^s\mid\beta$
and $1\le h\le n$. Let $h'$ be the other entry of the row in the square and
$g$ its third entry, which does not depend on $\nu$ and is divisible by
$p^s$. As a function of $h$ the weight $\omega(h)$ of the row is
\[
 \frac{n!}{h!\,(\mathsf S-h)!\,g!},\qquad
 \frac{\prod_{i=0}^{\mathsf S-1}(n+t-i)}{h!\,(\mathsf S-h)!},\qquad
 \frac{\prod_{i=0}^{h+g-1}(n+t-i)}{h!\,g!},
\]
according as the row is unmarked, marked at $g$, or marked at $h'$; here
$\mathsf S=n-g$ in the first two cases and $\mathsf S=n+t-g$ in the third.
In all cases $\mathsf S\in p^s\Zp[T]$ does not depend on $\nu$, and
\begin{equation}\label{eq:delta-fibre-step}
 (h+1)\,\omega(h+1)=(\mathsf S-h)\,\omega(h),
\end{equation}
for $0\le h<\mathsf S$ in the first two cases and for all $h\ge0$ in the
third. Let $t_*=t$ if the row is marked and $t_*=0$ otherwise, and put
\[
 \mathsf y(h)=\frac{h\,\omega(h)}{n+t_*}
 =\binom{n+t_*-1}{h-1}\binom{n+t_*-h}{c},
\]
where $c$ is another unmarked entry of the row; thus
$\mathsf y(h)\in\Zp[T]$ at every table, and \eqref{eq:delta-fibre-step}
becomes $h\,\mathsf y(h+1)=(\mathsf S-h)\,\mathsf y(h)$, that is,
\begin{equation}\label{eq:delta-fibre-y}
 (-1)^{h+1}\mathsf y(h+1)=\Bigl(1-\frac{\mathsf S}h\Bigr)(-1)^h\mathsf y(h).
\end{equation}
Let $1\le u\le s$ and let $h_1<h_2$ be two values of $h$ lying strictly
between two consecutive multiples of $p^u$. For $h_1\le h<h_2$ we have
$v_p(h)\le u-1$, hence $\mathsf S/h\in p^{s-u+1}\Zp[T]$, and iterating
\eqref{eq:delta-fibre-y},
\begin{equation}\label{eq:delta-fibre-local}
 (-1)^{h_2}\mathsf y(h_2)\equiv(-1)^{h_1}\mathsf y(h_1)\pmod{p^{s-u+1}}.
\end{equation}
The intermediate values of $h$ correspond to the tables $k(\nu)$ with
intermediate $\nu$, which need not be prime to $p$; only the polynomial
identity \eqref{eq:delta-fibre-y} is used for them, and it holds also when
the marked entry changes sign.

\emph{Step 5: local constancy on the class.} For $p\nmid\nu$ put
$\mathsf y_\nu=\mathsf y_I(h_I(\nu))\,\mathsf y_J(h_J(\nu))$. Let $\nu,\nu'$
be prime to $p$ and in the same interval $(ap^u,(a+1)p^u)$ with
$1\le u\le s$. Since $h_I=\beta_I\pm\nu$ with $p^u\mid\beta_I$, the values
$h_I(\nu),h_I(\nu')$ lie strictly between two consecutive multiples of
$p^u$, and similarly for $J$. The sum $h_I(\nu)+h_J(\nu)$ is
$\beta_I+\beta_J$ or $\beta_I+\beta_J\pm2\nu$, of constant parity. By
\eqref{eq:delta-fibre-local} for both rows,
\begin{equation}\label{eq:delta-y-local}
 \mathsf y_\nu\equiv\mathsf y_{\nu'}\pmod{p^{s-u+1}} .
\end{equation}

\emph{Step 6: summation.} The rows $K,K'$ have weights independent of $\nu$,
with product in $p^{\varrho-s}\Zp[T]$ by \cref{lem:delta-line}. By
\eqref{eq:delta-class-sign} the signed sum over the class is
\[
 \epsilon_{\mathfrak c}\,\omega_K\omega_{K'}\,(n+t_I)(n+t_J)
 \sum_{\substack{0<\nu<p^s\\p\nmid\nu}}\mathsf v_\nu\,\mathsf y_\nu,
 \qquad
 \mathsf v_\nu=\frac{(-1)^\nu}{h_I(\nu)h_J(\nu)}\in\Zp,
\]
where $t_I,t_J\in\{0,t\}$ and $(n+t_I)(n+t_J)\in p^{2\varrho}\Zp[T]$. Since
$h_I(\nu)h_J(\nu)\equiv\pm\nu^2\pmod{p^s}$ with a sign independent of $\nu$,
on an interval $(ap^u,(a+1)p^u)$ with $1\le u\le s$
\[
 \sum_\nu\mathsf v_\nu\equiv\pm\sum_\nu\frac{(-1)^\nu}{\nu^2}\pmod{p^u},
\]
the sums being over the $\nu$ prime to $p$ in the interval. If $p$ is odd,
pair $\nu=ap^u+i$ with $\nu^*=(a+1)p^u-i$: the sum $\nu+\nu^*$ is odd and
$\nu^*\equiv-\nu\pmod{p^u}$, so the two terms cancel modulo $p^u$, and the sum
lies in $p^u\Zp$. If $p=2$, then $(-1)^\nu=-1$ and the sum lies in
$2^{u-1}\Z_2$ by \cref{lem:translated-W}. In both cases the sum lies in
$p^{u-v_p(2)}\Zp$. By \eqref{eq:delta-y-local} and
\cref{lem:multiscale}, with $\kappa=v_p(2)$,
$\sum_\nu\mathsf v_\nu\mathsf y_\nu\in p^{s-v_p(2)}\Zp[T]$. The class sum
therefore lies in $p^{(\varrho-s)+2\varrho+s-v_p(2)}\Zp[T]$.
\end{proof}

\InsStmt
\begin{remark}[Two marked positions]\label{rem:delta-two-marks}
In \cref{sec:delta-second} the three lemmas on tables are applied to tables
with two marked positions. Let $\mathfrak a\ne\mathfrak b$ be two allowed
positions that do not lie on a common line, and let $c_\ast\ge1$ be an
integer. For $n\ge0$ let $\mathcal T_n^{\mathfrak a\mathfrak b}$ be the set of
integer matrices $k$ that vanish at the forbidden positions, have all line
sums equal to $n$, and satisfy $k_{ij}\ge0$ for
$(i,j)\notin\{\mathfrak a,\mathfrak b\}$; suppose that for every $n$ every
unmarked entry of every $k\in\mathcal T_n^{\mathfrak a\mathfrak b}$ is at most
$c_\ast n$. Attach a variable $t_{\mathfrak m}$ to each mark
$\mathfrak m\in\{\mathfrak a,\mathfrak b\}$ and let $l_{\mathfrak m}$ be the
entry at $\mathfrak m$. The weight of an unmarked line is the multinomial
coefficient of its entries, the weight of the line through $\mathfrak m$ with
unmarked entries $b,c$ is $\mathsf w_n(b,c;t_{\mathfrak m})$, and the product
of the four row weights equals the product of the four column weights: both
are
\begin{equation}\label{eq:delta-W-two}
 \mathsf W(k;t_{\mathfrak a},t_{\mathfrak b})=(n!)^2\,
 \frac{\prod_{\mathfrak m\in\{\mathfrak a,\mathfrak b\}}
       \prod_{h=0}^{n-l_{\mathfrak m}-1}(n+t_{\mathfrak m}-h)}
      {\prod_{(i,j)\notin\{\mathfrak a,\mathfrak b\}}k_{ij}!},
\end{equation}
because the unmarked entries of the row through $\mathfrak m$, and likewise
of the column through $\mathfrak m$, have sum $n-l_{\mathfrak m}$. At the level
$\varrho$ put
\[
 \ell_\ast=\lfloor\log_p(c_\ast m)\rfloor,\qquad
 t_{\mathfrak m,\varrho}=p^{\varrho+\ell_\ast}T_{\mathfrak m},
\]
so that $c_\ast n_\varrho<p^{\varrho+\ell_\ast+1}$ and, by
\cref{lem:direct-vand}, every binomial coefficient
$\binom{c+t_{\mathfrak m,\varrho}}{k}$ with $c\in\Z$ and
$0\le k\le c_\ast n_\varrho$ lies in $\Zp[T_{\mathfrak a},T_{\mathfrak b}]$.

With these conventions the statements of
\cref{lem:delta-line,lem:delta-divisible,lem:delta-class} hold for the tables of
$\mathcal T^{\mathfrak a\mathfrak b}_{n_\varrho}$, with
$\Zp[T_{\mathfrak a},T_{\mathfrak b}]$ in the place of $\Zp[T]$; in the proofs
$t_*$ is the variable of the mark of the line under consideration, or $0$ if
the line is unmarked, and \eqref{eq:delta-W-two} replaces \eqref{eq:delta-W}.
The proofs are unchanged, because they use the marked position only through
the following facts: a line contains at most one marked entry, so that of
two entries of a line at least one is unmarked; the unmarked entries are
nonnegative, and they are small enough for the binomial coefficients above
to be integral; the marked entries are not constrained; the weight of a table
is the product of its row weights and also the product of its column weights;
and $n_\varrho+t_*\in p^\varrho\Zp[T_{\mathfrak a},T_{\mathfrak b}]$. In Step~4
of the proof of \cref{lem:delta-class} the bound $h\le n$ becomes
$h\le c_\ast n$, which is all that the integrality of $\mathsf y(h)$ requires,
and \cref{lem:multiscale} is applied with
$\mathcal A=\Zp[T_{\mathfrak a},T_{\mathfrak b}]$.
\end{remark}

\OrigStmt{3}
\begin{theorem}\label{thm:delta-signed-poly}
Let $p$ be odd, $r,m\ge1$, $N=p^rm$, $M=N/p$ and
$\ell=\lfloor\log_p m\rfloor$. Then
\begin{equation}\label{eq:delta-signed-poly}
 \Pi_N(p^{r+\ell} T)-\Pi_M(p^{r+\ell-1}T)
 \in p^{3r-v_p(12)}\mathbb Z_p[T] .
\end{equation}
Consequently
\begin{equation}\label{eq:delta-strong-log}
 p^rD_\delta(N)-p^{r-1}D_\delta(M)
 \in p^{3r-v_p(12)-\ell}\mathbb Z_p .
\end{equation}
\end{theorem}

\begin{proof}
Apply the three lemmas with $\varrho=r$, so that $n_r=N$, $t_r=p^{r+\ell}T$,
$n_{r-1}=M$ and $t_{r-1}=p^{r+\ell-1}T$. By \eqref{eq:delta-table-sum},
$\Pi_N(t_r)$ is the signed sum of $\mathsf W(k;t_r)$ over
$k\in\mathcal T_N$. Split $\mathcal T_N$ into three parts.

\emph{(a) Tables with all entries divisible by $p$.} Division by $p$ is a
bijection of these tables onto $\mathcal T_M$, including the tables with
$l<0$, and $\operatorname{sgn}(k)=\operatorname{sgn}(k/p)$ because
$(-1)^{k_{ij}}=(-1)^{k_{ij}/p}$ for odd $p$. By \cref{lem:delta-divisible}
with $\epsilon(k)=1$, the signed sum of $\mathsf W(k;t_r)$ over these tables
differs from $\sum_{k'\in\mathcal T_M}\operatorname{sgn}(k')\mathsf W(k';t_{r-1})
=\Pi_M(t_{r-1})$ by an element of $p^{3r-v_p(12)}\Zp[T]$.

\emph{(b) Tables with at least three unit rows.} By \cref{lem:delta-line} each
unit row has a weight in $p^r\Zp[T]$, so $\mathsf W(k;t_r)\in p^{3r}\Zp[T]$.

\emph{(c) Tables with exactly two unit rows.} By \cref{lem:delta-class}, for
each of the six pairs of rows the signed sum lies in $p^{3r}\Zp[T]$.

Since a table with a unit entry has at least two unit rows, the three parts
exhaust $\mathcal T_N$, and \eqref{eq:delta-signed-poly} follows. The
coefficient of $T$ in \eqref{eq:delta-signed-poly} is
$p^{r+\ell}\Pi_N'(0)-p^{r+\ell-1}\Pi_M'(0)$; multiplying by $4$, which is a
unit, and using $D_\delta(n)=4\Pi_n'(0)$ from \cref{lem:delta-tables} gives
$p^\ell\bigl(p^rD_\delta(N)-p^{r-1}D_\delta(M)\bigr)\in p^{3r-v_p(12)}\Zp$.
\end{proof}

\subsection{A polynomial lift for \texorpdfstring{$(\zeta)$}{zeta} by translating the summation index}
\label{sec:zeta-residue}

In \eqref{eq:zeta-germ} the lower entry of $\mathcal B_{k+l}$ moves with the
deformation, and the terms with a simple zero contribute to the derivative.
Before valuations are estimated the summation index is translated along the
deformation; the summand becomes a product of polynomial binomial
coefficients with fixed lower entries, and the terms with a simple zero move
to a different part of the summation region. For $n\ge0$ define
\begin{align}
 \mathsf Z_n(t)&=\sum_{0\le a\le l\le n} \Phi(n+t;a,l),\label{eq:zeta-polynomial}\\
 \Phi(X;a,l)&=\binom Xa^2\binom Xl\binom{X-a}l
                       \binom{X+l-a}{l-a}.\notag
\end{align}
All lower entries are nonnegative integers, so $\Phi(X;a,l)\in\Q[X]$. The
full triangle $0\le a\le l\le n$ is used, including the pairs with $a+l>n$.

\OrigStmt{4}
\begin{lemma}\label{lem:zeta-residue}
For $n\ge0$, one has $\mathsf Z_n(0)=A_\zeta(n)$ and
$\mathsf Z'_n(0)=D_\zeta(n)$.
\end{lemma}
\begin{proof}
\emph{Step 1: a germ in two variables.} Fix $0\le l\le n$. For $(X,Y)$ near
$(n,k)$ with an integer $0\le k\le n$ put
\[
 f_l(X,Y)=\binom XY^2\binom Yl\binom{Y+l}X ,\qquad
 \binom uv=\frac{\Gamma(u+1)}{\Gamma(v+1)\Gamma(u-v+1)},
\]
with the entire function $1/\Gamma$. The three numerators $\Gamma(X+1)$,
$\Gamma(Y+1)$, $\Gamma(Y+l+1)$ are holomorphic near $(n,k)$, so $f_l$ is
holomorphic there. At $Y=k$ we have
$f_l(X,k)=\binom Xk^2\binom kl\,\mathcal B_{k+l}(X)$, and by
\eqref{eq:zeta-germ}, in which the summands with $k<l$ vanish because
$\binom kl=0$,
\begin{equation}\label{eq:zeta-germ-f}
 A_\zeta(n)+\xi D_\zeta(n)=\sum_{l=0}^n\binom{n+\xi}l
 \sum_{k=0}^nf_l(n+\xi,k)\qquad(\xi^2=0).
\end{equation}

\emph{Step 2: a residue identity.} We claim
\begin{equation}\label{eq:zeta-sum-res}
 \sum_{k=0}^n \partial_Y f_l(n,k)=0 .
\end{equation}
At $X=n$ the factors $\binom Yl$ and $\binom{Y+l}n$ are polynomials in $Y$,
of degrees $l$ and $n$, and $\binom nY=\mathcal B_n(Y)$. Consider the rational
function
\[
 R_l(Y)=
 \frac{(n!)^2\binom Yl\binom{Y+l}n}
      {\prod_{j=0}^n(Y-j)^2} .
\]
Its numerator has degree $n+l\le2n$ and its denominator degree $2n+2$, so
$R_l(Y)=O(Y^{-2})$ at infinity and the sum of its residues vanishes. Its
poles are at $Y=k$, $0\le k\le n$, of order at most two, and since
$\prod_{j\ne k}(k-j)^2=(k!\,(n-k)!)^2$,
\[
 h^2 R_l(k+h)=\binom nk^2
 \prod_{\substack{0\le j\le n\\j\ne k}}
 \left(1+\frac{h}{k-j}\right)^{-2}
 \binom{k+h}l\binom{k+h+l}n .
\]
The product over $j$ is $1+2(H_{n-k}-H_k)h+O(h^2)$, because
$\sum_{j\ne k}1/(k-j)=H_k-H_{n-k}$. By \eqref{eq:zeta-B},
$\mathcal B_n(k+h)^2=\binom nk^2\bigl(1+2(H_{n-k}-H_k)h+O(h^2)\bigr)$ as
well. Hence $h^2R_l(k+h)$ and
$f_l(n,k+h)=\mathcal B_n(k+h)^2\binom{k+h}l\binom{k+h+l}n$ agree up to
$O(h^2)$, whether or not the two polynomial factors vanish at $h=0$, and the
residue of $R_l$ at $k$, which is the coefficient of $h$ in $h^2R_l(k+h)$,
equals $\partial_Yf_l(n,k)$. This proves \eqref{eq:zeta-sum-res}.

\emph{Step 3: translation.} By Taylor's formula at $(n,k)$,
$f_l(n+t,k+t)-f_l(n+t,k)=t\,\partial_Yf_l(n,k)+O(t^2)$. Summing over $k$
and using \eqref{eq:zeta-sum-res},
\[
 \sum_{k=0}^nf_l(n+t,k+t)=\sum_{k=0}^nf_l(n+t,k)+O(t^2).
\]
The left-hand side consists of polynomials:
$\binom{n+t}{k+t}=\Gamma(n+t+1)/(\Gamma(k+t+1)\Gamma(n-k+1))
=\binom{n+t}{n-k}$, the factor $\binom{k+t}l$ is a polynomial, and
\[
 \binom{k+l+t}{n+t}=\frac{\Gamma(k+l+t+1)}{\Gamma(n+t+1)\,\Gamma(k+l-n+1)}
 =\begin{cases}\binom{k+l+t}{k+l-n},&k+l\ge n,\\ 0,&k+l<n,\end{cases}
\]
because $1/\Gamma$ vanishes at the integers $\le0$. With $a=n-k$ the
condition $k+l\ge n$ is $a\le l$, and
\[
 \binom{n+t}l\,f_l(n+t,k+t)
 =\binom{n+t}a^2\binom{n+t}l\binom{n+t-a}l\binom{n+t+l-a}{l-a}
 =\Phi(n+t;a,l).
\]
Multiplying the displayed relation by $\binom{n+t}l$, summing over $l$ and
comparing with \eqref{eq:zeta-germ-f} gives
$\mathsf Z_n(t)=A_\zeta(n)+D_\zeta(n)t+O(t^2)$. The terms with $k<l$, that is
$a+l>n$, vanish at $t=0$ but have a nonzero derivative in general.
\end{proof}

\OrigStmt{5}
\begin{theorem}\label{thm:zeta-signed-poly}
Let $p$ be a prime, $r,m\ge1$, $N=p^rm$, $M=N/p$ and
$\ell=\lfloor\log_p m\rfloor$. Then
\begin{align}
 \mathsf Z_N(p^{r+\ell}T)-\mathsf Z_M(p^{r+\ell-1}T)&\in p^{3r-v_p(12)}\mathbb Z_p[T],
       \label{eq:zeta-polynomial-law}\\
 p^rD_\zeta(N)-p^{r-1}D_\zeta(M)&\in
       p^{3r-v_p(12)-\ell}\mathbb Z_p .\label{eq:zeta-strong-log}
\end{align}
\end{theorem}
\begin{proof}
Put $t=p^{r+\ell}T$ and $X=N+t\in p^r\Zp[T]$, so that
$X/p=M+p^{r+\ell-1}T$. All lower entries below are at most $N<p^{r+\ell+1}$,
and by \cref{lem:direct-vand} every binomial coefficient $\binom{X+c}{k}$
with $c\in\Z$, $0\le k\le N$, lies in $\Zp[T]$.

\emph{Step 1: a symmetric form.} Since
$\binom Xa\binom{X-a}l=\prod_{i=0}^{a+l-1}(X-i)/(a!\,l!)
=\binom Xl\binom{X-l}a$, for either order $(d,h)$ of the pair $(a,l)$, and
with $b=l-a$,
\begin{equation}\label{eq:zeta-dh}
 \Phi(X;a,l)=\binom Xd^2\binom Xh\binom{X-d}h\binom{X+b}b .
\end{equation}
Choose the order so that the capped valuations satisfy
$u=\min(r,v_p(d))\ge s=\min(r,v_p(h))$.

\emph{Step 2: a bound for every term.} We have $\binom Xd\in p^{r-u}\Zp[T]$:
if $u<r$ then $d\ge1$ and $\binom Xd=\frac Xd\binom{X-1}{d-1}$. Likewise
$\binom Xh\in p^{r-s}\Zp[T]$, and $\binom{X-d}h\in p^{u-s}\Zp[T]$, because
$X-d\in p^u\Zp[T]$ and, if $s<u$, $\binom{X-d}h=\frac{X-d}h\binom{X-d-1}{h-1}$.
Hence
\begin{equation}\label{eq:zeta-dh-v}
 \Phi(X;a,l)\in p^{2(r-u)+(r-s)+(u-s)}\Zp[T]=p^{3r-u-2s}\mathbb Z_p[T].
\end{equation}

\emph{Step 3: the pairs with $s\ge1$.} These are the pairs with $p\mid a$ and
$p\mid l$, and $(a,l)\mapsto(a/p,l/p)$ maps them bijectively onto the triangle
$0\le a'\le l'\le M$. By Step~2 at the level $r-1$, with the capped
valuations $u-1,s-1$ of $d/p,h/p$,
$\Phi(X/p;a/p,l/p)\in p^{3(r-1)-(u-1)-2(s-1)}\Zp[T]=p^{3r-u-2s}\Zp[T]$. Compare
the factors of \eqref{eq:zeta-dh} with those of $\Phi(X/p;a/p,l/p)$ by
\eqref{eq:direct-pair} and \eqref{eq:direct-U}:
\begin{align*}
 \binom Xd&=(-1)^{d-d/p}\binom{X/p}{d/p}\Upsilon_-(X,d),&
 \Upsilon_-(X,d)&\equiv1\pmod{p^{r+2u-v_p(12)}},\\
 \binom Xh&=(-1)^{h-h/p}\binom{X/p}{h/p}\Upsilon_-(X,h),&
 \Upsilon_-(X,h)&\equiv1\pmod{p^{r+2s-v_p(12)}},\\
 \binom{X-d}h&=(-1)^{h-h/p}\binom{(X-d)/p}{h/p}\Upsilon_-(X-d,h),&
 \Upsilon_-(X-d,h)&\equiv1\pmod{p^{u+2s-v_p(12)}},\\
 \binom{X+b}b&=\binom{X/p+b/p}{b/p}\Upsilon_+(X,b),&
 \Upsilon_+(X,b)&\equiv1\pmod{p^{r+2s-v_p(12)}},
\end{align*}
where $p^s\mid b$ because $b=\pm(d-h)$; when a lower entry is $0$ the two
binomial coefficients are equal to $1$. The first factor occurs squared and
the second and third have the same sign, so the total sign is $1$ for every
prime. Since $r\ge u\ge s$, the product of the five comparison factors is
congruent to $1$ modulo $p^{u+2s-v_p(12)}$, and
\[
 \Phi(X;a,l)-\Phi(X/p;a/p,l/p)\in p^{3r-u-2s}\cdot p^{u+2s-v_p(12)}\Zp[T]
 =p^{3r-v_p(12)}\Zp[T].
\]
The sum of $\Phi(X/p;a',l')$ over the lower triangle is
$\mathsf Z_M(p^{r+\ell-1}T)$.

\emph{Step 4: the pairs with $s=u=0$.} By \eqref{eq:zeta-dh-v} each term lies
in $p^{3r}\Zp[T]$.

\emph{Step 5: the pairs with $s=0<u$.} Here $h$ is prime to $p$ and $d$ is
not. Fix $d$, with $u=\min(r,v_p(d))\ge1$, and fix whether $h=a$ or $h=l$. In
the first case $d=l$ and $h$ runs over the integers prime to $p$ in $(0,d)$;
in the second $d=a$ and $h$ runs over those in $(d,N)$. Both intervals have
endpoints divisible by $p^u$. Writing $\binom Xh=\frac Xh\binom{X-1}{h-1}$ and
$\binom{X-d}h=\frac{X-d}h\binom{X-d-1}{h-1}$ in \eqref{eq:zeta-dh},
\begin{align}
 \Phi(X;a,l)&=\binom Xd^2 X(X-d)\,\frac{\mathsf y_h}{h^2},\notag\\
 \mathsf y_h&=\binom{X-1}{h-1}\binom{X-d-1}{h-1}
                      \binom{X+|d-h|}{|d-h|}\in\Zp[T].
 \label{eq:zeta-Bh}
\end{align}
The prefactor $\binom Xd^2X(X-d)$ lies in
$p^{2(r-u)+r+u}\Zp[T]=p^{3r-u}\Zp[T]$. Let $1\le v\le u$ and let $h<h'$ be
prime to $p$ in the same interval $(cp^v,(c+1)p^v)$ of the range. We claim
\begin{equation}\label{eq:zeta-local-B}
 \mathsf y_h\equiv \mathsf y_{h'}\pmod {p^{u-v+1}} .
\end{equation}
For an integer $i$ with $cp^v<i<(c+1)p^v$ we have $v_p(i)\le v-1$. For the
product $\mathsf E_i$ of the first two binomial coefficients of
$\mathsf y_i$,
\[
 \mathsf E_{i+1}=\frac{X-i}{i}\cdot\frac{X-d-i}{i}\,\mathsf E_i
 =\Bigl(1-\frac Xi\Bigr)\Bigl(1-\frac{X-d}i\Bigr)\mathsf E_i,
\]
and both quotients lie in $p^{u-v+1}\Zp[T]$, since $X\in p^r\Zp[T]$ and
$X-d\in p^u\Zp[T]$; hence $\mathsf E_{h'}\equiv\mathsf E_h$. For the third,
$\binom{X+b}b=\prod_{j=1}^b(1+X/j)$. As $i$ runs from $h$ to $h'$ the index
$b=|d-i|$ runs monotonically between two values lying strictly between
consecutive multiples of $p^v$, because $p^v\mid d$; starting from the
smaller value of $b$, each further factor $1+X/j$ has $v_p(j)\le v-1$ and is
congruent to $1$ modulo $p^{r-v+1}$. Since $\mathsf E_h$ and the binomial
coefficients are integral, \eqref{eq:zeta-local-B} follows.

By \cref{lem:translated-W} with $s=v$, the sum of $h^{-2}$ over the $h$ prime
to $p$ in $(cp^v,(c+1)p^v)$ lies in $p^{v-v_p(6)}\Zp$. \Cref{lem:multiscale},
with $u$ in the place of $s$, $\mathsf v_h=h^{-2}$ and $\kappa=v_p(6)$, gives
$\sum_h\mathsf y_h/h^2\in p^{u-v_p(6)}\Zp[T]$, the sum being over the range
of $h$. Multiplying by the prefactor, the sum of $\Phi(X;a,l)$ over the pairs
with the given $d$ and the given role of $h$ lies in $p^{3r-v_p(6)}\Zp[T]$.

\emph{Step 6: conclusion.} Every pair $(a,l)$ occurs in exactly one of
Steps~3, 4, 5. Since $v_p(6)\le v_p(12)$, the three steps give
\eqref{eq:zeta-polynomial-law}. Its coefficient of $T$ is
$p^{r+\ell}\mathsf Z_N'(0)-p^{r+\ell-1}\mathsf Z_M'(0)$, and
\cref{lem:zeta-residue} gives \eqref{eq:zeta-strong-log} after division by
$p^\ell$.
\end{proof}

\subsection{The prime two for the two polynomial lifts}
\label{sec:dz-two}
For $(\zeta)$ the prime $2$ is included in \cref{thm:zeta-signed-poly},
because the signs of the falling products occur in pairs. For the signed
table the signs of \eqref{eq:direct-pair} and the signs of the four linear
forms interact, and one power of $2$ is lost in the classes of
\cref{lem:delta-class}; the exact outcome is as follows. Recall
$g_2(r)=\max(2r-1,3r-3)$.

\OrigStmt{6}
\begin{proposition}\label{prop:dz-two}
Let $r,m\ge1$, $N=2^rm$, $M=N/2$ and $\ell=\lfloor\log_2 m\rfloor$. Then
\begin{align}
 \mathsf Z_N(2^{r+\ell}T)-\mathsf Z_M(2^{r+\ell-1}T)&\in 2^{3r-2}\mathbb Z_2[T],
      \label{eq:zeta-two-poly}\\
 \Pi_N(2^{r+\ell}T)-\Pi_M(2^{r+\ell-1}T)&\in 2^{g_2(r)}\mathbb Z_2[T] .
      \label{eq:delta-two-poly}
\end{align}
Consequently
\begin{align}
 2^rD_\zeta(N)-2^{r-1}D_\zeta(M)&\in 2^{3r-2-\ell}\mathbb Z_2,
        \label{eq:zeta-two}\\
 2^rD_\delta(N)-2^{r-1}D_\delta(M)&\in 2^{g_2(r)+2-\ell}\mathbb Z_2 .
        \label{eq:delta-two}
\end{align}
\end{proposition}

\begin{proof}
The two statements for $(\zeta)$ are \cref{thm:zeta-signed-poly} at $p=2$,
where $v_2(12)=2$. For $(\delta)$ we use
\cref{lem:delta-line,lem:delta-divisible,lem:delta-class} with $p=2$ and
$\varrho=r$, so that $t_r=2^{r+\ell}T$ and $t_{r-1}=2^{r+\ell-1}T$. A row of a
table is \emph{odd} if it has an odd entry. By \eqref{eq:delta-table-sum},
$\Pi_N(t_r)$ is the signed sum of $\mathsf W(k;t_r)$ over $\mathcal T_N$.

\emph{Step 1: tables with an odd entry.} Such a table has at least two odd
rows. If it has at least three, $\mathsf W(k;t_r)\in2^{3r}\Z_2[T]$ by
\cref{lem:delta-line}. The signed sum over the tables with exactly two odd
rows lies in $2^{3r-1}\Z_2[T]$ by \cref{lem:delta-class}.

\emph{Step 2: tables with all entries even.} For such a table
$\operatorname{sgn}(k)=1$, and $k'=k/2$ runs over $\mathcal T_M$. Put
\[
 \mathsf V(k')=\operatorname{sgn}(k')\,\mathsf W(k';t_{r-1}),\qquad
 \hat\epsilon(k')=\epsilon(2k')\operatorname{sgn}(k')\in\{1,-1\},
\]
with the sign $\epsilon$ of \cref{lem:delta-divisible}. Since
$\epsilon(k)\mathsf W(k';t_{r-1})=\hat\epsilon(k')\mathsf V(k')$, that lemma
gives $\operatorname{sgn}(k)\mathsf W(k;t_r)-\hat\epsilon(k')\mathsf V(k')
\in2^{3r-2}\Z_2[T]$. Summing, and using
$\Pi_M(t_{r-1})=\sum_{k'}\mathsf V(k')$ together with Step~1,
\begin{equation}\label{eq:delta-two-reduction}
 \Pi_N(t_r)-\Pi_M(t_{r-1})\equiv
 \sum_{k'\in\mathcal T_M}\bigl(\hat\epsilon(k')-1\bigr)\mathsf V(k')
 \pmod{2^{3r-2}} .
\end{equation}

\emph{Step 3: the bound $2r-1$.} Each $\mathsf V(k')$ is integral and
$\hat\epsilon(k')-1\in\{0,-2\}$, which gives the exponent $1=2r-1$ for $r=1$.
Let $r\ge2$, so that $M$ is even. If all entries of $k'$ are even, then
$\operatorname{sgn}(k')=1$ and all $\epsilon_i=1$ in
\cref{lem:delta-divisible}, hence $\hat\epsilon(k')=1$ and the term vanishes.
Otherwise $k'$ has at least two odd rows, each with a weight in
$2^{r-1}\Z_2[T]$ by \cref{lem:delta-line} at the level $r-1$, and
$(\hat\epsilon(k')-1)\mathsf V(k')\in2^{2r-1}\Z_2[T]$.

\emph{Step 4: the bound $3r-3$ for $r\ge2$.} If $k'$ has at least three odd
rows, then $\mathsf V(k')\in2^{3(r-1)}\Z_2[T]$ and the term lies in
$2^{3r-2}\Z_2[T]$. Let $k'$ have exactly two odd rows $I,J$. By
\eqref{eq:delta-square} at the level $r-1\ge1$, in each of these rows the two
entries in the common columns $c_1,c_2$ are odd and the third entry is even,
while all entries of the two other rows are even. By
\cref{lem:delta-divisible} with $\varrho=r\ge2$, $\epsilon_I=\epsilon_J=-1$
and the two other signs are $1$, so $\epsilon(2k')=1$. The sign of $k'$ is
the product of the $a_{ij}$ over its odd entries, that is,
$a_{Ic_1}a_{Ic_2}a_{Jc_1}a_{Jc_2}=-1$ by Step~3 of the proof of
\cref{lem:delta-class}. Hence $\hat\epsilon(k')=-1$ for every such table, and
their contribution to \eqref{eq:delta-two-reduction} is
\[
 -2\sum_{\{I,J\}}\ \sum_{\substack{k'\in\mathcal T_M\\
 \text{odd rows exactly }I,J}}\mathsf V(k') .
\]
By \cref{lem:delta-class} at the level $r-1$ each inner sum lies in
$2^{3(r-1)-1}\Z_2[T]$, and the contribution lies in $2^{3r-3}\Z_2[T]$.

\emph{Step 5: conclusion.} By Steps~3 and~4 the right-hand side of
\eqref{eq:delta-two-reduction} lies in $2^{g_2(r)}\Z_2[T]$, and
$g_2(r)\le3r-2$. This proves \eqref{eq:delta-two-poly}. Its coefficient of
$T$ is $2^{r+\ell}\Pi_N'(0)-2^{r+\ell-1}\Pi_M'(0)$, and
$D_\delta(n)=4\Pi_n'(0)$ by \cref{lem:delta-tables}; multiplying by $4$ and
dividing by $2^\ell$ gives \eqref{eq:delta-two}, with two further powers of
$2$.
\end{proof}

\OrigStmt{7}
\begin{corollary}\label{cor:dz-two-scalar}
Put $\widetilde A_\delta(n)=(-1)^n A_\delta(n)$ and
$\widetilde A_\zeta(n)=A_\zeta(n)$. For $\row\in\{(\delta),(\zeta)\}$ and
$m,r\ge1$,
\[
 \widetilde A_\row(2^rm)-\widetilde A_\row(2^{r-1}m)
 \in 2^{\max(2r,3r-2)}\mathbb Z .
\]
\end{corollary}
\begin{proof}
Let $N=2^rm$ and $M=N/2$. Note that $\max(2r,3r-2)$ is $2$ for $r=1$ and
$3r-2$ for $r\ge2$.

\emph{Row $(\delta)$, $r\ge2$.} Both indices are even, so the signs are $1$,
and $A_\delta(N)-A_\delta(M)=\Pi_N(0)-\Pi_M(0)$ is the value at $T=0$ of
\eqref{eq:delta-two-reduction}. In Step~4 of the preceding proof all
contributions lie in $2^{3r-2}\Z_2[T]$ except
$-2\sum_{\{I,J\}}\mathsf S_{IJ}$, where $\mathsf S_{IJ}$ is the signed sum of
$\mathsf W(k';t_{r-1})$ over the tables $k'\in\mathcal T_M$ with odd rows
exactly $I,J$, and $\mathsf S_{IJ}\in2^{3r-4}\Z_2[T]$. We show that at $T=0$
the six numbers $\mathsf S_{IJ}(0)$ coincide; their sum is then
$6\,\mathsf S_{12}(0)\in2^{3r-3}\Z_2$, and the contribution lies in
$2^{3r-2}\Z_2$. At $t=0$ the weight \eqref{eq:delta-W} vanishes when $l<0$,
because the product in the numerator contains the factor $n-n$, and for
$l\ge0$ it is $(n!)^4/\prod_{i,j}k_{ij}!$, which is symmetric in all entries.
Let $g=(\pi,s)$ be a signed permutation fixing $\Lambda_\delta$, with
$\varrho$ and $\tau_i$ as in \eqref{eq:delta-g-forms}, and for a nonnegative
table $k$ define $gk$ by $(gk)_{\varrho(i)\pi(j)}=k_{ij}$. Then $gk$ is a
nonnegative table with the same margins and the same weight at $t=0$, and by
\eqref{eq:delta-g-forms}
\[
 \operatorname{sgn}(gk)=\prod_{i,j}(\tau_is_ja_{ij})^{k_{ij}}
 =\operatorname{sgn}(k)\Bigl(\prod_i\tau_i\prod_js_j\Bigr)^{M}
 =\operatorname{sgn}(k),
\]
all margins being $M$. The odd rows of $gk$ are the images under $\varrho$ of
those of $k$. Since $\varphi\circ\varrho=\pi\circ\varphi$ and every
$\pi\in S_4$ occurs, every permutation $\varrho$ of the rows occurs, and the
pairs $\{I,J\}$ form one orbit. Hence the $\mathsf S_{IJ}(0)$ coincide.

\emph{Row $(\delta)$, $r=1$.} We have to prove
$A_\delta(2m)\equiv(-1)^mA_\delta(m)\pmod4$. Use the binomial expression
\cite[equation~(1.1)]{AlinquantOsburn2024}
\[
 A_\delta(n)=\sum_{0\le3k\le n}(-1)^k3^{n-3k}
       \binom n{3k}\binom{n+k}k\,\frac{(3k)!}{k!^3}.
\]
Let $s_2(j)$ be the sum of the binary digits of $j$. Since
$v_2(j!)=j-s_2(j)$ and $s_2(3k)=s_2(k+2k)\le2s_2(k)$,
\[
 v_2\left(\frac{(3k)!}{k!^3}\right)
 =3s_2(k)-s_2(3k)\ge s_2(k) .
\]
Hence the terms with $s_2(k)\ge2$ vanish modulo $4$, and for $k=2^i$ the
factorial ratio has valuation $3-s_2(3\cdot2^i)=1$, so the term is $2$ or $0$
modulo $4$ according to the parity of $\binom n{3k}\binom{n+k}k$. Let $n=2m$.
For $k=1$ the term vanishes modulo $4$ because
$\binom{2m}3=\frac{2m}3\binom{2m-1}2$ is even. For $k=2^i$ with $i\ge1$,
$(1+x)^{2c}\equiv(1+x^2)^c\pmod2$ gives
$\binom{2m}{3\cdot2^i}\equiv\binom m{3\cdot2^{i-1}}$ and
$\binom{2m+2^i}{2^i}\equiv\binom{m+2^{i-1}}{2^{i-1}}$ modulo $2$, and
$3\cdot2^i\le2m$ exactly when $3\cdot2^{i-1}\le m$. Thus the term of index
$2^i$ at $2m$ is congruent modulo $4$ to the term of index $2^{i-1}$ at $m$,
which is $0$ or $2$ and is not changed modulo $4$ by the factor $(-1)^m$.
For $k=0$, $3^{2m}\equiv1\equiv(-1)^m3^m\pmod4$. Summing over $k$ gives the
claim.

\emph{Row $(\zeta)$.} For $r\ge2$ the statement is the value at $T=0$ of
\eqref{eq:zeta-two-poly}, by \cref{lem:zeta-residue}. Let $r=1$, so $N=2m$.
By \eqref{eq:zeta-dh-v} with $r=1$, a term $\Phi(2m;a,l)$ with an odd index
has $s=0$ and $u\le1$, hence is divisible by $4$. For even indices,
$\Phi(2m;2a',2l')$ is the product of the five binomial coefficients
\[
 \binom{2m}{2a'}^2\binom{2m}{2l'}\binom{2m-2a'}{2l'}
 \binom{2m+2l'-2a'}{2l'-2a'},
\]
each congruent modulo $4$ to the coefficient with halved entries by the first
congruence of \eqref{eq:scalar-two-step}. Hence
$\Phi(2m;2a',2l')\equiv\Phi(m;a',l')\pmod4$, and summation gives
$A_\zeta(2m)\equiv A_\zeta(m)\pmod4$.
\end{proof}
\section{Second Hasse coefficients from two moving positions}
\label{sec:second-two}
The third logarithmic column requires the second jets $J_2$ of the rows. For
the rows of \cref{sec:dual-extra} these are second Taylor coefficients of one
deformed binomial sum. For $(\delta)$ and $(\zeta)$ the deformations of
\cref{sec:dz} identify only $A$ and $D$: for example
$\mathsf Z_1(t)=3+6t+7t^2+O(t^3)$, whereas $J_{2,\zeta}(1)=0$. In this section $J_2$
is written, for each of the two rows, as a rational combination of second
order coefficients of deformations in which \emph{two} positions of the
summation move independently: two marked entries of the signed table for
$(\delta)$, and the two indices of the double sum for $(\zeta)$. Each of
these deformations satisfies a congruence with all its coefficients, of the
same shape and with the same exponent as in \cref{sec:dz}, and the passage to
$J_2$ costs a bounded power of $2$ and of $3$. The results are
\cref{thm:delta-J2} and \cref{cor:zetasquare-jet}; they are the inputs for
$(\delta)$ and $(\zeta)$ in \cref{sec:third-column}.

\subsection{Two marked positions and the second jet of \texorpdfstring{$(\delta)$}{delta}}
\label{sec:delta-second}
The second jet of $(\delta)$ is the constant term of $\Lambda_\delta^n$
against a quadratic expression in the twelve logarithms of
\cref{lem:delta-tables}. Only three kinds of products of two logarithms
occur in it. The identification is proved from the certificate of
\cref{sec:dz}, and each of the three products is a second coefficient of a
polynomial attached to tables with one or two marked positions, to which the
lemmas of \cref{sec:delta-signed-lift} apply through
\cref{rem:delta-two-marks}.

\subsubsection*{Positions, logarithms and their products}
In this subsection $\Lambda=\Lambda_\delta$, and the four factors of its
numerator are labelled by the variable that does not occur in them: with
$f_i$ and $\varphi$ as in \cref{sec:delta-signed-lift}, put
$\mathsf F_i=f_{\varphi^{-1}(i)}$ and $\hat a_{ij}=[x_j]\mathsf F_i$, that is,
\begin{equation}\label{eq:delta-F}
 \begin{aligned}
 \mathsf F_1&=x_2-x_3+x_4,& \mathsf F_2&=x_1+x_3+x_4,\\
 \mathsf F_3&=x_1+x_2-x_4,& \mathsf F_4&=-x_1+x_2+x_3,
 \end{aligned}
 \qquad
 (\hat a_{ij})=\begin{pmatrix}
 0&1&-1&1\\ 1&0&1&1\\ 1&1&0&-1\\ -1&1&1&0
 \end{pmatrix}.
\end{equation}
Thus $\Lambda=\mathsf F_1\mathsf F_2\mathsf F_3\mathsf F_4/(x_1x_2x_3x_4)$,
$\hat a_{ii}=0$ and $\hat a_{ij}=\pm1$ for $i\ne j$. A \emph{position} is an
ordered pair $\mathfrak a=(i,j)$ of distinct elements of $\{1,2,3,4\}$; it is
the allowed position $(\varphi^{-1}(i),j)$ of \cref{sec:delta-signed-lift},
and with the present labelling of the rows the forbidden positions of a table
are the diagonal ones. For a position $\mathfrak a=(i,j)$ let $v,w$ be the two
remaining indices and put
\begin{equation}\label{eq:delta-q}
 \mathsf q_{\mathfrak a}=\frac{\mathsf F_i}{\hat a_{ij}x_j}=1+\mathsf U_{\mathfrak a},
 \qquad
 \mathsf U_{\mathfrak a}=\frac{\hat a_{iv}x_v+\hat a_{iw}x_w}{\hat a_{ij}x_j},
 \qquad
 \Xi_{\mathfrak a}=\log\mathsf q_{\mathfrak a}
 =\sum_{h\ge1}\frac{(-1)^{h-1}}h\,\mathsf U_{\mathfrak a}^h .
\end{equation}
Let $\mathbf e_1,\ldots,\mathbf e_4$ be the coordinate vectors of $\Z^4$. Since
\begin{equation}\label{eq:delta-U-power}
 \mathsf U_{\mathfrak a}^h=\sum_{d=0}^h\binom hd
 (\hat a_{iv}\hat a_{ij})^d(\hat a_{iw}\hat a_{ij})^{h-d}\,
 x_v^{d}x_w^{h-d}x_j^{-h},
\end{equation}
the exponents $d\mathbf e_v+(h-d)\mathbf e_w-h\mathbf e_j$ with $h\ge1$,
$0\le d\le h$ are pairwise distinct, and $\Xi_{\mathfrak a}$ is a formal
series: it is the logarithm of $\mathsf q_{\mathfrak a}$ in the ring of power
series in $x_v/x_j$ and $x_w/x_j$.

As in \cref{sec:dz}, a formal series is a sum
$\sum_{\mathbf e\in\Z^4}c_{\mathbf e}\mathbf x^{\mathbf e}$ with no restriction
on its support. Two formal series $\Xi=\sum c_{\mathbf e}\mathbf x^{\mathbf e}$
and $\Xi'=\sum c'_{\mathbf e}\mathbf x^{\mathbf e}$ are \emph{multipliable} if
for every $\mathbf e$ there are only finitely many pairs
$(\mathbf e',\mathbf e'')$ with $\mathbf e'+\mathbf e''=\mathbf e$ and
$c_{\mathbf e'}c'_{\mathbf e''}\ne0$; the product $\Xi\Xi'$ is then defined
coefficientwise. All sums being finite, the following rules hold for
multipliable $\Xi,\Xi'$ and every Laurent polynomial $U$: the series $U\Xi$
and $\Xi'$ are multipliable and $(U\Xi)\Xi'=U(\Xi\Xi')$; the series
$\partial_d^*\Xi$ and $\Xi'$ are multipliable and
\begin{equation}\label{eq:delta-formal-rules}
 \partial_d^*(\Xi\Xi')=(\partial_d^*\Xi)\Xi'+\Xi\,\partial_d^*\Xi',
 \qquad \CT\partial_d^*(\Xi\Xi')=0 ,
\end{equation}
because $\partial_d^*$ multiplies $\mathbf x^{\mathbf e}$ by $e_d$ and
exponents add under multiplication.

A pair of positions $(\mathfrak a,\mathfrak b)$ is called \emph{identical}
if $\mathfrak a=\mathfrak b$, \emph{reversed} if $\mathfrak a=(s,y)$ and
$\mathfrak b=(y,s)$, and a \emph{path} if $\mathfrak a=(s,y)$ and
$\mathfrak b=(y,u)$ with $s,y,u$ distinct. Thus $(\mathfrak a,\mathfrak b)$ is
reversed if and only if $(\mathfrak b,\mathfrak a)$ is, whereas for a path the
order matters.

\InsStmt
\begin{lemma}[Products of two logarithms]\label{lem:delta-products}
Let $(\mathfrak a,\mathfrak b)$ be identical, reversed or a path. Then any
formal series supported on the exponents of
$\mathsf U_{\mathfrak a}^h$, $h\ge0$, and any formal series supported on the
exponents of $\mathsf U_{\mathfrak b}^{h'}$, $h'\ge0$, are multipliable; in
particular $\Xi_{\mathfrak a}\Xi_{\mathfrak b}$ is defined. For $n\ge0$ the
moment
\begin{equation}\label{eq:delta-moment}
 \mu_n^{\mathfrak a\mathfrak b}(h,h')
 =\CT\bigl(\Lambda^n\,\mathsf U_{\mathfrak a}^h\,\mathsf U_{\mathfrak b}^{h'}\bigr)
 \qquad(h,h'\ge0)
\end{equation}
vanishes unless $h+h'\le2n$ in the identical case, $h\le2n$ and $h'\le2n$ in
the reversed case, and $h\le2n$, $h'\le2n+h$ in the path case. Consequently
\begin{equation}\label{eq:delta-loglog}
 \CT\bigl(\Lambda^n\,\Xi_{\mathfrak a}\Xi_{\mathfrak b}\bigr)
 =\sum_{h,h'\ge1}\frac{(-1)^{h+h'}}{hh'}\,\mu_n^{\mathfrak a\mathfrak b}(h,h')
\end{equation}
is a finite sum. The moments \eqref{eq:delta-moment}, hence also the numbers
\eqref{eq:delta-loglog}, depend only on $n,h,h'$ and on the kind of the pair
$(\mathfrak a,\mathfrak b)$.
\end{lemma}
The three values of \eqref{eq:delta-loglog} are denoted by
\[
 S_n^{\mathrm{id}},\qquad S_n^{\mathrm{rev}},\qquad S_n^{\mathrm{path}}
\]
for identical pairs, reversed pairs and paths, respectively.

\begin{proof}
\emph{Step 1: supports.} By \eqref{eq:delta-U-power}, the monomials of
$\mathsf U_{(i,j)}^h$ have the exponent $-h$ in $x_j$, nonnegative exponents
with sum $h$ in the two variables other than $x_i,x_j$, and exponent $0$ in
$x_i$. Let $\mathbf e$ be the exponent of a product of a monomial of
$\mathsf U_{\mathfrak a}^h$ and a monomial of $\mathsf U_{\mathfrak b}^{h'}$.

\emph{Identical pair $\mathfrak a=\mathfrak b=(i,j)$.} Here $e_j=-(h+h')$.
Hence $\mathbf e$ determines $h+h'$; there are finitely many such $(h,h')$,
and for each of them finitely many pairs of monomials.

\emph{Reversed pair $\mathfrak a=(s,y)$, $\mathfrak b=(y,s)$.} The variable
$x_y$ does not occur in $\mathsf U_{\mathfrak b}$ and $x_s$ does not occur in
$\mathsf U_{\mathfrak a}$, so $e_y=-h$ and $e_s=-h'$. Hence $\mathbf e$
determines $(h,h')$.

\emph{Path $\mathfrak a=(s,y)$, $\mathfrak b=(y,u)$.} Let $w$ be the fourth
index. The monomials of $\mathsf U_{\mathfrak a}^h$ are
$x_u^{d}x_w^{h-d}x_y^{-h}$ with $0\le d\le h$, and those of
$\mathsf U_{\mathfrak b}^{h'}$ are $x_s^{d'}x_w^{h'-d'}x_u^{-h'}$ with
$0\le d'\le h'$. Hence $e_y=-h$, $e_u=d-h'$ and $e_s=d'$: the exponent
$\mathbf e$ determines $h$, then $h'=d-e_u$ for each of the $h+1$ values of
$d$, and then $d'$.

In all cases only finitely many pairs of monomials have a product with a
given exponent, which is the first assertion.

\emph{Step 2: the range of the moments.} Every variable occurs in exactly
three of the four factors $\mathsf F_i$. Hence the exponent of each variable
in a monomial of $(\mathsf F_1\mathsf F_2\mathsf F_3\mathsf F_4)^n$ lies between
$0$ and $3n$, and in a monomial of $\Lambda^n$ between $-n$ and $2n$. A
monomial with exponent $\mathbf e$ contributes to
\eqref{eq:delta-moment} only if $\mathbf x^{-\mathbf e}$ occurs in
$\Lambda^n$, which requires $e_k\ge-2n$ for all $k$. By Step~1 this gives
$h+h'\le2n$ in the identical case and $h,h'\le2n$ in the reversed case. In
the path case it gives $h\le2n$ and $h'=d-e_u\le h+2n$. Formula
\eqref{eq:delta-loglog} is the definition of the product, by Step~1, and the
sum is finite.

\emph{Step 3: independence of the representative.} Let $g=(\pi,s)$ be a
signed permutation $x_j\mapsto s_jx_{\pi(j)}$ fixing $\Lambda$, as in the proof
of \cref{lem:delta-tables}. By \eqref{eq:delta-g-forms} it maps each factor of
the numerator to a factor up to sign, and the variable $x_{\pi(i)}$ does not
occur in $\mathsf F_i\circ g$; hence $\mathsf F_i\circ g=\pm\mathsf F_{\pi(i)}$.
Therefore, for a position $\mathfrak a=(i,j)$,
\[
 \mathsf q_{\mathfrak a}\circ g=c\,\frac{\mathsf F_{\pi(i)}}{x_{\pi(j)}},
 \qquad c\in\{1,-1\},
\]
while $\mathsf q_{\mathfrak a}\circ g=1+\mathsf U_{\mathfrak a}\circ g$ and
$\mathsf U_{\mathfrak a}\circ g$ is a combination of the two monomials
$x_{\pi(v)}/x_{\pi(j)}$ and $x_{\pi(w)}/x_{\pi(j)}$. Comparing the constant
terms gives $c\,\hat a_{\pi(i)\pi(j)}=1$, that is,
\[
 \mathsf q_{\mathfrak a}\circ g=\mathsf q_{\pi\mathfrak a},\qquad
 \mathsf U_{\mathfrak a}\circ g=\mathsf U_{\pi\mathfrak a},\qquad
 \pi\mathfrak a=(\pi(i),\pi(j)).
\]
The substitution $g$ preserves products and constant terms of Laurent
polynomials, so
$\mu_n^{\mathfrak a\mathfrak b}(h,h')=\mu_n^{\pi\mathfrak a,\pi\mathfrak b}(h,h')$.
Every $\pi\in S_4$ occurs, and $S_4$ acts transitively on the ordered pairs
and on the ordered triples of distinct indices, that is, on the identical
pairs, on the reversed pairs and on the paths.
\end{proof}

\subsubsection*{Euler derivatives}
The quadratic expression is built from a symmetric matrix on the set of the
twelve positions. For positions $\mathfrak a,\mathfrak b$ put
\[
 \psi_{\mathfrak a\mathfrak b}=
 \begin{cases}
 1,&\mathfrak a=\mathfrak b,\\
 -1,&(\mathfrak a,\mathfrak b)\text{ is reversed},\\
 1,&(\mathfrak a,\mathfrak b)\text{ or }(\mathfrak b,\mathfrak a)\text{ is a path},\\
 0,&\text{otherwise}.
 \end{cases}
\]
For a fixed $\mathfrak b=(s,y)$ the positions $\mathfrak a$ with
$\psi_{\mathfrak a\mathfrak b}\ne0$ are therefore
\begin{equation}\label{eq:delta-psi-list}
 (s,y)\ [1],\qquad (y,s)\ [-1],\qquad (y,u)\ [1],\qquad (u,s)\ [1]
 \qquad(u\notin\{s,y\}),
\end{equation}
with the value of $\psi_{\mathfrak a\mathfrak b}$ in brackets: $(s,y),(y,u)$ is
the path through $s,y,u$ and $(u,s),(s,y)$ is the path through $u,s,y$. There
are $12$ identical pairs, $12$ reversed pairs and, counting both orders,
$12\cdot4=48$ pairs forming a path. Define the formal series
\begin{equation}\label{eq:delta-Xi12}
 \Xi^{(1)}=\frac13\sum_{\mathfrak a}\Xi_{\mathfrak a},\qquad
 \Xi^{(2)}=\frac16\sum_{\mathfrak a,\mathfrak b}
 \psi_{\mathfrak a\mathfrak b}\,\Xi_{\mathfrak a}\Xi_{\mathfrak b},
\end{equation}
where all products are defined by \cref{lem:delta-products}.

\InsStmt
\begin{lemma}\label{lem:delta-two-Euler}
For every position $\mathfrak a=(i,j)$ and every $d\in\{1,2,3,4\}$ the product
$\Lambda\,\partial_d^*\Xi_{\mathfrak a}$ is a Laurent polynomial, namely
\begin{equation}\label{eq:delta-log-Euler}
 \Lambda\,\partial_d^*\Xi_{\mathfrak a}
 =\frac{\Lambda}{\mathsf F_i}\,\partial_d^*\mathsf F_i-\mathbf1_{j=d}\,\Lambda .
\end{equation}
Moreover
\begin{equation}\label{eq:delta-two-Euler}
 \Lambda\,\partial_d^*\Xi^{(1)}=\partial_d^*\Lambda,\qquad
 \Lambda\,\partial_d^*\Xi^{(2)}=\Xi^{(1)}\,\partial_d^*\Lambda .
\end{equation}
\end{lemma}
\begin{proof}
\emph{Step 1: one logarithm.} Let $\mathfrak R_j$ be the set of formal
series on whose support the exponent $e_j$ of $x_j$ is bounded above and
takes each value only finitely often. A product of two such series involves
finitely many terms for each exponent and lies again in $\mathfrak R_j$, so
$\mathfrak R_j$ is a ring; it contains the Laurent polynomials and
$\mathsf U_{\mathfrak a}^h$ for all $h$, with $e_j=-h$ on the $h+1$ monomials
of $\mathsf U_{\mathfrak a}^h$. The Euler derivatives are derivations of
$\mathfrak R_j$. In $\mathfrak R_j$ the element $\mathsf q_{\mathfrak a}=1+\mathsf U_{\mathfrak a}$ is
invertible, and differentiating \eqref{eq:delta-q} termwise gives
$\partial_d^*\Xi_{\mathfrak a}=\sum_{h\ge1}(-1)^{h-1}\mathsf U_{\mathfrak a}^{h-1}
\partial_d^*\mathsf U_{\mathfrak a}$, that is,
$\mathsf q_{\mathfrak a}\,\partial_d^*\Xi_{\mathfrak a}
=\partial_d^*\mathsf q_{\mathfrak a}$. From
$\mathsf F_i=\hat a_{ij}x_j\,\mathsf q_{\mathfrak a}$ and
$\partial_d^*x_j=\mathbf1_{j=d}x_j$,
\[
 \partial_d^*\mathsf F_i
 =\hat a_{ij}x_j\bigl(\mathbf1_{j=d}\,\mathsf q_{\mathfrak a}
  +\partial_d^*\mathsf q_{\mathfrak a}\bigr)
 =\mathbf1_{j=d}\,\mathsf F_i+\mathsf F_i\,\partial_d^*\Xi_{\mathfrak a}.
\]
Multiplying by the Laurent polynomial
$\Lambda/\mathsf F_i=\prod_{k\ne i}\mathsf F_k/(x_1x_2x_3x_4)$ gives
\eqref{eq:delta-log-Euler}.

\emph{Step 2: the derivative of $\Lambda$.} By the product rule, and since
$\partial_d^*(x_1x_2x_3x_4)^{-1}=-(x_1x_2x_3x_4)^{-1}$,
\begin{equation}\label{eq:delta-Lambda-Euler}
 \partial_d^*\Lambda=\sum_{i=1}^4\frac{\Lambda}{\mathsf F_i}\,
 \partial_d^*\mathsf F_i-\Lambda .
\end{equation}

\emph{Step 3: margins.} Fix $\mathfrak b=(s,y)$ and consider the array
$(\psi_{(i,j),\mathfrak b})_{i\ne j}$. By \eqref{eq:delta-psi-list} its
nonzero entries are $1$ at $(s,y)$, $-1$ at $(y,s)$, and $1$ at $(y,u)$ and
at $(u,s)$ for the two indices $u\notin\{s,y\}$. Its row sums are: $1$ for
the row $s$; $-1+1+1=1$ for the row $y$; and $1$ for each row
$u\notin\{s,y\}$. Its column sums are: $1$ for the column $y$; $-1+1+1=1$ for
the column $s$; and $1$ for each column $u\notin\{s,y\}$. Summing
\eqref{eq:delta-log-Euler} with these weights and using
\eqref{eq:delta-Lambda-Euler},
\begin{equation}\label{eq:delta-psi-Euler}
 \sum_{\mathfrak a}\psi_{\mathfrak a\mathfrak b}\,
 \Lambda\,\partial_d^*\Xi_{\mathfrak a}
 =\sum_{i=1}^4\frac{\Lambda}{\mathsf F_i}\,\partial_d^*\mathsf F_i-\Lambda
 =\partial_d^*\Lambda
 \qquad\text{for every position }\mathfrak b .
\end{equation}
Likewise every row and every column of the array of all positions contains
three positions, so that
$\sum_{\mathfrak a}\Lambda\,\partial_d^*\Xi_{\mathfrak a}
=3\sum_i(\Lambda/\mathsf F_i)\partial_d^*\mathsf F_i-3\Lambda=3\,\partial_d^*\Lambda$,
which is the first relation of \eqref{eq:delta-two-Euler}.

\emph{Step 4: the quadratic series.} By \eqref{eq:delta-formal-rules} and the
symmetry of $\psi$,
\[
 \Lambda\,\partial_d^*\Xi^{(2)}
 =\frac16\sum_{\mathfrak a,\mathfrak b}\psi_{\mathfrak a\mathfrak b}
 \bigl((\Lambda\,\partial_d^*\Xi_{\mathfrak a})\,\Xi_{\mathfrak b}
 +\Xi_{\mathfrak a}\,(\Lambda\,\partial_d^*\Xi_{\mathfrak b})\bigr)
 =\frac13\sum_{\mathfrak b}\Bigl(\sum_{\mathfrak a}\psi_{\mathfrak a\mathfrak b}\,
 \Lambda\,\partial_d^*\Xi_{\mathfrak a}\Bigr)\Xi_{\mathfrak b},
\]
where each $\Lambda\,\partial_d^*\Xi_{\mathfrak a}$ is a Laurent polynomial by
Step~1. By \eqref{eq:delta-psi-Euler} the right-hand side is
$\frac13\sum_{\mathfrak b}(\partial_d^*\Lambda)\,\Xi_{\mathfrak b}
=\Xi^{(1)}\partial_d^*\Lambda$.
\end{proof}

\subsubsection*{The second jet as a constant term}
The relations \eqref{eq:delta-two-Euler} say that
$1+t\,\Xi^{(1)}+t^2\,\Xi^{(2)}$ behaves under Euler derivatives as the power
$\Lambda^t$ would, up to terms of order $t^3$. Inserted in the certificate of
\cref{sec:dz}, this gives the recurrence of the responses to second order.

\OrigStmt{1}
\begin{lemma}\label{lem:delta-J2-id}
In row $(\delta)$, for every $n\ge0$,
\[
 \CT\bigl(\Lambda^n\,\Xi^{(1)}\bigr)=D_\delta(n),\qquad
 J_2(n)=\CT\bigl(\Lambda^n\,\Xi^{(2)}\bigr)
 =2\bigl(S_n^{\mathrm{id}}-S_n^{\mathrm{rev}}+4S_n^{\mathrm{path}}\bigr).
\]
\end{lemma}
\begin{proof}
\emph{Step 1: the first two coefficients and the combination.} For every
position $\mathfrak a$, $\CT(\Lambda^n\Xi_{\mathfrak a})=\Pi_n'(0)$ by
Step~3 of the proof of \cref{lem:delta-tables}, and $D_\delta(n)=4\Pi_n'(0)$.
Since there are twelve positions,
$\CT(\Lambda^n\Xi^{(1)})=\tfrac{12}3\Pi_n'(0)=D_\delta(n)$. By
\cref{lem:delta-products} and the count following
\eqref{eq:delta-psi-list},
\[
 \CT\bigl(\Lambda^n\,\Xi^{(2)}\bigr)
 =\tfrac16\bigl(12\,S_n^{\mathrm{id}}-12\,S_n^{\mathrm{rev}}
 +48\,S_n^{\mathrm{path}}\bigr)
 =2\bigl(S_n^{\mathrm{id}}-S_n^{\mathrm{rev}}+4S_n^{\mathrm{path}}\bigr).
\]
It remains to prove that this number is $J_2(n)$.

\emph{Step 2: the recurrence to second order.} Let $t$ be a variable with
$t^3=0$; formal series with coefficients in $\Q[t]/(t^3)$ obey the same
rules. Put
\[
 \mathsf X=1+t\,\Xi^{(1)}+t^2\,\Xi^{(2)},\qquad
 \Lambda\,\partial_d^*\mathsf X
 =t\,\partial_d^*\Lambda+t^2\,\Xi^{(1)}\partial_d^*\Lambda
 =t\,\mathsf X\,\partial_d^*\Lambda ,
\]
by \eqref{eq:delta-two-Euler} and $t^3=0$. Let $B_1,\ldots,B_4$ be the
certificate of Appendix~\ref{app:dz} for $\Lambda$, with
$(\pa,\pb,\pc)=(7,3,81)$. The identity \eqref{eq:dz-certificate} is an
identity of polynomials in $n$, so it holds with $n+t$ in the place of $n$;
write $B_d=B_d(n+t)$. For an integer $n\ge2$ multiply it by $\Lambda^{n-2}$ and
then by $\mathsf X$:
\[
 \Lambda^{n-1}\mathsf K(n+t,\Lambda)\,\mathsf X
 =\sum_{d=1}^4\bigl(\Lambda^{n-1}(\partial_d^*B_d)
 +(n+t-1)\Lambda^{n-2}B_d\,\partial_d^*\Lambda\bigr)\mathsf X .
\]
On the other hand, by the product rule,
\begin{align*}
 \partial_d^*\bigl(\Lambda^{n-1}B_d\,\mathsf X\bigr)
 &=\bigl((n-1)\Lambda^{n-2}B_d\,\partial_d^*\Lambda
   +\Lambda^{n-1}\partial_d^*B_d\bigr)\mathsf X
   +\Lambda^{n-2}B_d\,(\Lambda\,\partial_d^*\mathsf X)\\
 &=\bigl(\Lambda^{n-1}(\partial_d^*B_d)
 +(n+t-1)\Lambda^{n-2}B_d\,\partial_d^*\Lambda\bigr)\mathsf X .
\end{align*}
Hence
$\Lambda^{n-1}\mathsf K(n+t,\Lambda)\mathsf X
=\sum_d\partial_d^*(\Lambda^{n-1}B_d\mathsf X)$, and the constant term of the
left-hand side vanishes. With
$\mathsf u(n)=\CT(\Lambda^n\mathsf X)\in\Q[t]/(t^3)$ this reads
\[
 (n+1+t)^3\,\mathsf u(n+1)-\sP(n+t)\,\mathsf u(n)+\sR(n+t)\,\mathsf u(n-1)=0
 \qquad(n\ge2),
\]
where $\sP(x)=(2x+1)(7x^2+7x+3)$ and $\sR(x)=81x^3$. This is \eqref{eq:Urec}
at $k=n+1\ge3$ and $T=t$, reduced modulo $t^3$, and its leading coefficient
$(k+t)^3$ is invertible. Therefore, if $\mathsf u(k)\equiv U_k(t)\pmod{t^3}$
for $k=1,2$, then the same holds for all $k\ge1$, and comparing the
coefficients of $t^2$ gives $J_2(k)=\CT(\Lambda^k\Xi^{(2)})$; for $k=0$ both
sides are $0$, by \cref{lem:delta-products} with $n=0$.

\emph{Step 3: the responses for $k=1,2$.} By \eqref{eq:Urec}, modulo $t^3$,
\begin{align*}
 U_1(t)&=\frac{\sP(t)}{(1+t)^3}=(3+13t+21t^2)(1-3t+6t^2)=3+4t,\\
 U_2(t)&=\frac{\sP(1+t)U_1(t)-\sR(1+t)}{(2+t)^3}
 =\frac{(51+97t+63t^2)(3+4t)-81(1+3t+3t^2)}{8(1+t/2)^3}\\
 &=\bigl(9+\tfrac{63}2t+\tfrac{167}4t^2\bigr)
   \bigl(1-\tfrac32t+\tfrac32t^2\bigr)=9+18t+8t^2 .
\end{align*}
Thus $J_2(1)=0$ and $J_2(2)=8$, while $\mathsf u(k)$ has the constant term
$A_\delta(k)$ and the linear coefficient $D_\delta(k)$ by Step~1, in agreement
with $A_\delta(1)=3$, $D_\delta(1)=4$, $A_\delta(2)=9$, $D_\delta(2)=18$.

\emph{Step 4: the three sums for $n=1,2$.} We evaluate
\eqref{eq:delta-loglog} for the identical pair $\mathfrak a=\mathfrak b=(1,2)$,
the reversed pair $(1,2),(2,1)$ and the path $(1,2),(2,3)$, for which, by
\eqref{eq:delta-F},
\[
 \mathsf U_{(1,2)}=\frac{x_4-x_3}{x_2},\qquad
 \mathsf U_{(2,1)}=\frac{x_3+x_4}{x_1},\qquad
 \mathsf U_{(2,3)}=\frac{x_1+x_4}{x_3}.
\]
Each moment \eqref{eq:delta-moment} is the coefficient of one monomial in the
polynomial
$(\mathsf F_1\mathsf F_2\mathsf F_3\mathsf F_4)^n$ times the numerators of the
two powers. For example, $\mu_1^{\mathrm{id}}(1,1)$ is the coefficient of
$x_1x_2^3x_3x_4$ in $\mathsf F_1\mathsf F_2\mathsf F_3\mathsf F_4(x_4-x_3)^2$;
the factor $x_2^3$ can only come from
$\mathsf F_1,\mathsf F_3,\mathsf F_4$, with coefficient $1$, after which $x_1$
comes from $\mathsf F_2$ and $x_3x_4$ from $(x_4-x_3)^2$, with coefficient
$-2$. In the identical case the moment depends only on $j=h+h'$. Within the
ranges of \cref{lem:delta-products} the nonzero moments with $h,h'\ge1$ are
the following.
\[
\begin{array}{l|l}
 n=1,\ \text{identical}& j=2:\ -2\\
 n=1,\ \text{reversed}& \text{none}\\
 n=1,\ \text{path}& (h,h')=(2,2):\ 2\\\hline
 n=2,\ \text{identical}& j=2:\ -12;\qquad j=4:\ 6\\
 n=2,\ \text{reversed}& (h,h')\in\{1,2\}^2:\ 4\\
 n=2,\ \text{path}& (1,1),(1,2),(2,1):\ -2;\quad (2,2):\ 22;\quad
                   (2,4),(4,2):\ -12;\quad (4,4):\ 6
\end{array}
\]
With $\lambda_h=(-1)^{h-1}/h$, so that
$(\lambda_1,\lambda_2,\lambda_3,\lambda_4)=(1,-\tfrac12,\tfrac13,-\tfrac14)$,
formula \eqref{eq:delta-loglog} gives
\begin{align*}
 S_1^{\mathrm{id}}&=\lambda_1^2(-2)=-2,\qquad
 S_1^{\mathrm{rev}}=0,\qquad
 S_1^{\mathrm{path}}=\lambda_2^2\cdot2=\tfrac12,\\
 S_2^{\mathrm{id}}&=\lambda_1^2(-12)+(2\lambda_1\lambda_3+\lambda_2^2)\cdot6
 =-12+\tfrac{11}2=-\tfrac{13}2,\qquad
 S_2^{\mathrm{rev}}=4(\lambda_1+\lambda_2)^2=1,\\
 S_2^{\mathrm{path}}&=-2(\lambda_1^2+2\lambda_1\lambda_2)+22\lambda_2^2
 -24\lambda_2\lambda_4+6\lambda_4^2
 =0+\tfrac{11}2-3+\tfrac38=\tfrac{23}8 .
\end{align*}
Therefore
$2(S_1^{\mathrm{id}}-S_1^{\mathrm{rev}}+4S_1^{\mathrm{path}})=2(-2-0+2)=0=J_2(1)$
and
$2(S_2^{\mathrm{id}}-S_2^{\mathrm{rev}}+4S_2^{\mathrm{path}})
=2(-\tfrac{13}2-1+\tfrac{23}2)=8=J_2(2)$. Together with Steps~1 and~3 this
gives $\mathsf u(k)\equiv U_k(t)\pmod{t^3}$ for $k=1,2$, and Step~2 completes
the proof.
\end{proof}

\subsubsection*{Polynomials with two marked positions}
The sums $S_n^{\mathrm{rev}}$ and $S_n^{\mathrm{path}}$ are mixed second
coefficients of polynomials in two variables, defined like $\Pi_n$ with two
factors raised to independent powers. Let $(\mathfrak a,\mathfrak b)$ be a
reversed pair or a path. For $n\ge0$ put
\begin{equation}\label{eq:delta-two-poly-def}
 \Pi_n^{\mathfrak a\mathfrak b}(T_1,T_2)
 =\sum_{h,h'\ge0}\binom{T_1}h\binom{T_2}{h'}\,
 \mu_n^{\mathfrak a\mathfrak b}(h,h')\in\Q[T_1,T_2],
\end{equation}
a finite sum by \cref{lem:delta-products}. It is the constant term of
$\Lambda^n\,\mathsf q_{\mathfrak a}^{T_1}\mathsf q_{\mathfrak b}^{T_2}$, where
$\mathsf q^{T}=\sum_{h\ge0}\binom Th\mathsf U^h$ for
$\mathsf q=1+\mathsf U$. By the last assertion of \cref{lem:delta-products}
it depends only on the kind of the pair, and we write
$\Pi_n^{\mathrm{rev}}$ and $\Pi_n^{\mathrm{path}}$. Since the coefficient of
$T$ in $\binom Th$ is $(-1)^{h-1}/h$ for $h\ge1$ and $0$ for $h=0$,
comparison with \eqref{eq:delta-loglog} gives
\begin{equation}\label{eq:delta-mixed}
 [T_1T_2]\,\Pi_n^{\mathrm{rev}}=S_n^{\mathrm{rev}},\qquad
 [T_1T_2]\,\Pi_n^{\mathrm{path}}=S_n^{\mathrm{path}},\qquad
 2\,[T^2]\,\Pi_n=S_n^{\mathrm{id}} .
\end{equation}
For the third relation, $\Pi_n(T)=\sum_{j\ge0}\binom Tj\CT(\Lambda^n\mathsf U_{\mathfrak a}^j)$
by \eqref{eq:delta-marked}, for any position $\mathfrak a$, and
$\sum_j\binom Tj\mathsf U^j=\exp(T\log(1+\mathsf U))$ in $\Q[T][[\mathsf U]]$;
hence $2[T^2]\binom Tj$ is the coefficient of $\mathsf U^j$ in
$\log(1+\mathsf U)^2$, which is the coefficient with which
$\CT(\Lambda^n\mathsf U_{\mathfrak a}^j)$ enters
$\CT(\Lambda^n\Xi_{\mathfrak a}^2)$.

\InsStmt
\begin{lemma}[Tables with two marks]\label{lem:delta-two-tables}
Let $\mathfrak a=(s,y)$ and $\mathfrak b=(y,u)$, where either $u=s$
\textup{(}reversed pair, $c_\ast=1$\textup{)} or $u\notin\{s,y\}$
\textup{(}path, $c_\ast=2$\textup{)}. For $n\ge0$ let
$\mathcal T_n^{\mathfrak a\mathfrak b}$ be the set of integer $4\times4$
matrices $k$ with zero diagonal, with all row sums and all column sums equal
to $n$, and with $k_{ij}\ge0$ for all $(i,j)\notin\{\mathfrak a,\mathfrak b\}$.
\begin{enumerate}[label=\textup{(\roman*)}]
\item The positions $\mathfrak a$ and $\mathfrak b$ do not lie in the same row
or in the same column. For $k\in\mathcal T_n^{\mathfrak a\mathfrak b}$ the
two marked entries lie in $[-n,n]$ and the unmarked entries in
$[0,c_\ast n]$. In particular $\mathcal T_n^{\mathfrak a\mathfrak b}$ is
finite.
\item With $\operatorname{sgn}(k)=\prod_{i\ne j}\hat a_{ij}^{\,k_{ij}}$ and
the weight \eqref{eq:delta-W-two}, in which $t_{\mathfrak a}=t_1$ and
$t_{\mathfrak b}=t_2$,
\begin{equation}\label{eq:delta-two-table-sum}
 \Pi_n^{\mathfrak a\mathfrak b}(t_1,t_2)
 =\sum_{k\in\mathcal T_n^{\mathfrak a\mathfrak b}}
 \operatorname{sgn}(k)\,\mathsf W(k;t_1,t_2).
\end{equation}
\end{enumerate}
\end{lemma}
\begin{proof}
(i) The marks lie in the rows $s\ne y$ and in the columns $y\ne u$. Call a
row or a column \emph{unmarked} if it contains neither mark; all entries of
an unmarked line are nonnegative with sum $n$, hence lie in $[0,n]$. The
unmarked rows are the two rows other than $s,y$ and the unmarked columns are
the two columns other than $y,u$. The column $y$ has its off-diagonal entries
in the rows other than $y$: the mark $k_{sy}$ and two entries in unmarked
rows. Hence $k_{sy}=n-(\text{two numbers of }[0,n])\in[-n,n]$. The row $y$ has
its off-diagonal entries in the columns other than $y$: the mark $k_{yu}$ and
two entries in unmarked columns, so $k_{yu}\in[-n,n]$ as well. An unmarked
position that lies in a marked row and in a marked column is one of
$(s,y),(s,u),(y,y),(y,u)$, hence it is $(s,u)$, and only if $u\ne s$. Thus in
the reversed case every unmarked entry lies in an unmarked line and is at
most $n$. In the path case the same holds except for $k_{su}$, and the sum of
the row $s$ gives $k_{su}\le n-k_{sy}\le2n$.

(ii) Let $v,w$ be the two indices other than $s,y$. By the binomial series
in $\mathfrak R_y$, as in Step~1 of the proof of \cref{lem:delta-tables},
\[
 \mathsf F_s^n\,\mathsf q_{\mathfrak a}^{t_1}
 =(\hat a_{sy}x_y)^n(1+\mathsf U_{\mathfrak a})^{n+t_1}
 =\sum_{b,c\ge0}\mathsf w_n(b,c;t_1)\,
 (\hat a_{sv}x_v)^b(\hat a_{sw}x_w)^c(\hat a_{sy}x_y)^{n-b-c}:
\]
here $(1+\mathsf U)^n(1+\mathsf U)^{t_1}=\sum_j\binom{n+t_1}j\mathsf U^j$ by
the Vandermonde identity, $\mathsf U_{\mathfrak a}^j$ is expanded by
\eqref{eq:delta-U-power}, $\binom{n+t_1}{b+c}\binom{b+c}b=\mathsf w_n(b,c;t_1)$
by \eqref{eq:delta-signed-row}, and $\hat a_{sy}^{\,-(b+c)}=\hat a_{sy}^{\,b+c}$.
In the same way $\mathsf F_y^n\,\mathsf q_{\mathfrak b}^{t_2}$ is a sum over
$b',c'\ge0$ of $\mathsf w_n(b',c';t_2)$ times the monomial with the exponents
$b',c'$ in the two variables other than $x_y,x_u$ and $n-b'-c'$ in $x_u$,
with the corresponding signs. For $i\notin\{s,y\}$ the multinomial theorem
gives $\mathsf F_i^n=\sum\binom n{b,c,d}\prod_j(\hat a_{ij}x_j)^{k_{ij}}$ over
the nonnegative rows with sum $n$. The first two series are multipliable by
\cref{lem:delta-products}, and by the rules for multipliable series
\[
 \Lambda^n\,\mathsf q_{\mathfrak a}^{t_1}\mathsf q_{\mathfrak b}^{t_2}
 =(x_1x_2x_3x_4)^{-n}\prod_{i\notin\{s,y\}}\mathsf F_i^n\cdot
 \bigl(\mathsf F_s^n\,\mathsf q_{\mathfrak a}^{t_1}\bigr)
 \bigl(\mathsf F_y^n\,\mathsf q_{\mathfrak b}^{t_2}\bigr).
\]
A choice of one term in each of the four expansions is an integer matrix
$k$ with zero diagonal and row sums $n$, nonnegative outside the two marks;
its monomial is $\prod_jx_j^{\kappa_j-n}$ with $\kappa_j$ the sum of the
column $j$. It contributes to the constant term exactly when all column
sums are $n$, that is, when $k\in\mathcal T_n^{\mathfrak a\mathfrak b}$; its
coefficient is the product of the four row weights, which is
$\mathsf W(k;t_1,t_2)$, times $\operatorname{sgn}(k)$. The constant term of
the left-hand side is $\Pi_n^{\mathfrak a\mathfrak b}(t_1,t_2)$ by
\eqref{eq:delta-two-poly-def}.
\end{proof}

\OrigStmt{2}
\begin{theorem}\label{thm:delta-J2}
Let $p$ be a prime, $m,r\ge1$, $N=p^rm$, $M=N/p$ and
$\ell=\lfloor\log_pm\rfloor$. Put $g_p(r)=3r-v_p(12)$ for odd $p$, and
$g_2(r)=\max(2r-1,3r-3)$ as in \cref{sec:dz-two}. Let
$(\mathfrak a,\mathfrak b)$ be a reversed pair with $c_\ast=1$, or a path
with $c_\ast=2$, and put $\ell_\ast=\lfloor\log_p(c_\ast m)\rfloor$. Then
\begin{equation}\label{eq:delta-two-mark}
 \Pi_N^{\mathfrak a\mathfrak b}\bigl(p^{r+\ell_\ast}T_1,p^{r+\ell_\ast}T_2\bigr)
 -\Pi_M^{\mathfrak a\mathfrak b}\bigl(p^{r+\ell_\ast-1}T_1,p^{r+\ell_\ast-1}T_2\bigr)
 \in p^{g_p(r)}\,\Zp[T_1,T_2].
\end{equation}
For the second jet of $(\delta)$ one has
\begin{equation}\label{eq:delta-J2}
 v_p\bigl(p^{2r}J_2(N)-p^{2r-2}J_2(M)\bigr)\ge
 \begin{cases}
  3r-v_p(12)-2\lfloor\log_p(2m)\rfloor, &p\text{ odd},\\[2pt]
  g_2(r)+1-2\lfloor\log_2 m\rfloor, &p=2 .
 \end{cases}
\end{equation}
\end{theorem}
\begin{proof}
\emph{Step 1: the table lemmas apply.} By \cref{lem:delta-two-tables}(i) the
set $\mathcal T_n^{\mathfrak a\mathfrak b}$ satisfies the hypotheses of
\cref{rem:delta-two-marks} with the constant $c_\ast$; the labelling of the
rows plays no role there. Hence
\cref{lem:delta-line,lem:delta-divisible,lem:delta-class} hold for these
tables at the levels $\varrho=r$ and $\varrho=r-1$, where $n_r=N$,
$n_{r-1}=M$, and the weights are evaluated at
\[
 \mathbf t_r=(p^{r+\ell_\ast}T_1,p^{r+\ell_\ast}T_2),\qquad
 \mathbf t_{r-1}=(p^{r+\ell_\ast-1}T_1,p^{r+\ell_\ast-1}T_2).
\]
By \eqref{eq:delta-two-table-sum}, $\Pi_N^{\mathfrak a\mathfrak b}(\mathbf t_r)$
is the signed sum of $\mathsf W(k;\mathbf t_r)$ over
$k\in\mathcal T_N^{\mathfrak a\mathfrak b}$, and
$\Pi_M^{\mathfrak a\mathfrak b}(\mathbf t_{r-1})$ is the signed sum of
$\mathsf W(k';\mathbf t_{r-1})$ over $k'\in\mathcal T_M^{\mathfrak a\mathfrak b}$.
As in \cref{sec:delta-signed-lift}, a row is a unit row if it has an entry
prime to $p$, and a table with such an entry has at least two unit rows,
because all column sums are divisible by $p$.

\emph{Step 2: odd $p$.} Split $\mathcal T_N^{\mathfrak a\mathfrak b}$ into
three parts, as in the proof of \cref{thm:delta-signed-poly}.

\emph{(a) All entries divisible by $p$.} Division by $p$ is a bijection of
these tables onto $\mathcal T_M^{\mathfrak a\mathfrak b}$, including the
tables with negative marked entries, and
$\operatorname{sgn}(k)=\operatorname{sgn}(k/p)$ because $p$ is odd. By
\cref{lem:delta-divisible} with $\epsilon(k)=1$,
$\mathsf W(k;\mathbf t_r)-\mathsf W(k/p;\mathbf t_{r-1})\in p^{3r-v_p(12)}\Zp[T_1,T_2]$,
so the signed sum over these tables differs from
$\Pi_M^{\mathfrak a\mathfrak b}(\mathbf t_{r-1})$ by an element of
$p^{3r-v_p(12)}\Zp[T_1,T_2]$.

\emph{(b) At least three unit rows.} Each unit row has a weight in
$p^r\Zp[T_1,T_2]$ by \cref{lem:delta-line}, so
$\mathsf W(k;\mathbf t_r)\in p^{3r}\Zp[T_1,T_2]$.

\emph{(c) Exactly two unit rows.} For each of the six pairs of rows the
signed sum over these tables lies in $p^{3r}\Zp[T_1,T_2]$ by
\cref{lem:delta-class}.

The three parts exhaust $\mathcal T_N^{\mathfrak a\mathfrak b}$, which proves
\eqref{eq:delta-two-mark} for odd $p$.

\emph{Step 3: $p=2$.} We follow Steps~1--5 of the proof of
\cref{prop:dz-two}; a row is \emph{odd} if it has an odd entry. First, a
table of $\mathcal T_N^{\mathfrak a\mathfrak b}$ with an odd entry has at
least two odd rows; if it has at least three, its weight lies in
$2^{3r}\Z_2[T_1,T_2]$ by \cref{lem:delta-line}, and the signed sum over the
tables with exactly two odd rows lies in $2^{3r-1}\Z_2[T_1,T_2]$ by
\cref{lem:delta-class}. Second, a table $k$ with all entries even has
$\operatorname{sgn}(k)=1$, and $k'=k/2$ runs over
$\mathcal T_M^{\mathfrak a\mathfrak b}$. With
\[
 \mathsf V(k')=\operatorname{sgn}(k')\,\mathsf W(k';\mathbf t_{r-1}),\qquad
 \hat\epsilon(k')=\epsilon(2k')\operatorname{sgn}(k')\in\{1,-1\},
\]
\cref{lem:delta-divisible} gives
$\operatorname{sgn}(k)\mathsf W(k;\mathbf t_r)-\hat\epsilon(k')\mathsf V(k')
\in2^{3r-2}\Z_2[T_1,T_2]$, and therefore
\begin{equation}\label{eq:delta-two-mark-reduction}
 \Pi_N^{\mathfrak a\mathfrak b}(\mathbf t_r)
 -\Pi_M^{\mathfrak a\mathfrak b}(\mathbf t_{r-1})
 \equiv\sum_{k'\in\mathcal T_M^{\mathfrak a\mathfrak b}}
 \bigl(\hat\epsilon(k')-1\bigr)\mathsf V(k')\pmod{2^{3r-2}} .
\end{equation}
Third, each $\mathsf V(k')$ is integral and
$\hat\epsilon(k')-1\in\{0,-2\}$, which gives the exponent $1=g_2(1)$ for
$r=1$. Let $r\ge2$, so that $M$ is even. If all entries of $k'$ are even, then
$\operatorname{sgn}(k')=1$ and all $\epsilon_i=1$ in
\cref{lem:delta-divisible}, so the term vanishes. Otherwise $k'$ has at
least two odd rows, each with a weight in $2^{r-1}\Z_2[T_1,T_2]$ by
\cref{lem:delta-line} at the level $r-1$, and the term lies in
$2^{2r-1}\Z_2[T_1,T_2]$. Fourth, if $k'$ has at least three odd rows the
term lies in $2^{3(r-1)+1}\Z_2[T_1,T_2]$. Let $k'$ have exactly two odd rows
$I,J$. By \eqref{eq:delta-square} at the level $r-1\ge1$, in each of these
rows the two entries in the common allowed columns are odd and the third
entry is even, and all entries of the two other rows are even. By
\cref{lem:delta-divisible} with $\varrho=r\ge2$, the signs of the rows $I,J$
are $-1$ and the two others are $1$, so $\epsilon(2k')=1$; and
$\operatorname{sgn}(k')$ is the product of the four coefficients
$\hat a_{ij}$ at the odd entries, which is $-1$ by Step~3 of the proof of
\cref{lem:delta-class}. Hence $\hat\epsilon(k')=-1$ for all these tables, and
their contribution to \eqref{eq:delta-two-mark-reduction} is $-2$ times the
sum, over the six pairs $\{I,J\}$, of the signed sums of
$\mathsf W(k';\mathbf t_{r-1})$ over the tables with odd rows exactly $I,J$.
By \cref{lem:delta-class} at the level $r-1$ each of these sums lies in
$2^{3(r-1)-1}\Z_2[T_1,T_2]$, and the contribution lies in
$2^{3r-3}\Z_2[T_1,T_2]$. Altogether the right-hand side of
\eqref{eq:delta-two-mark-reduction} lies in $2^{g_2(r)}\Z_2[T_1,T_2]$, and
$g_2(r)\le3r-2$. This proves \eqref{eq:delta-two-mark} for $p=2$.

\emph{Step 4: the second jet.} For a sequence $X_n$ write
$\nabla X=p^{2r}X_N-p^{2r-2}X_M$. By \cref{lem:delta-J2-id} and
\eqref{eq:delta-mixed},
\[
 J_2(n)=4\,[T^2]\,\Pi_n-2\,[T_1T_2]\,\Pi_n^{\mathrm{rev}}
 +8\,[T_1T_2]\,\Pi_n^{\mathrm{path}} .
\]
The coefficient of $T^2$ in \eqref{eq:delta-signed-poly} for odd $p$, and in
\eqref{eq:delta-two-poly} for $p=2$, is
$p^{2\ell}\,\nabla[T^2]\Pi\in p^{g_p(r)}\Zp$. The coefficient of $T_1T_2$ in
\eqref{eq:delta-two-mark} is $p^{2\ell_\ast}\nabla[T_1T_2]\Pi^{\mathfrak a\mathfrak b}
\in p^{g_p(r)}\Zp$, where $\ell_\ast=\ell$ for the reversed pair and
$\ell_\ast=\ell'=\lfloor\log_p(2m)\rfloor\ge\ell$ for the path. Hence
\[
 \nabla[T^2]\Pi\in p^{g_p(r)-2\ell}\Zp,\qquad
 \nabla S^{\mathrm{rev}}\in p^{g_p(r)-2\ell}\Zp,\qquad
 \nabla S^{\mathrm{path}}\in p^{g_p(r)-2\ell'}\Zp .
\]
For odd $p$ all three lie in $p^{g_p(r)-2\ell'}\Zp$, and so does
$\nabla J_2$. For $p=2$ we have $\ell'=\ell+1$, and the three terms
$4\nabla[T^2]\Pi$, $2\nabla S^{\mathrm{rev}}$, $8\nabla S^{\mathrm{path}}$ lie
in $2^{g_2(r)+2-2\ell}\Z_2$, $2^{g_2(r)+1-2\ell}\Z_2$ and
$2^{g_2(r)+3-2(\ell+1)}\Z_2$, respectively. This proves \eqref{eq:delta-J2}.
\end{proof}

\subsection{The second coefficient for \texorpdfstring{$(\zeta)$}{zeta} on a square}
\label{sec:zeta-rect}
The triangle sum $\mathsf Z_n$ of \cref{sec:zeta-residue} does not give the
second jet: $\mathsf Z_1(t)=3+6t+7t^2+O(t^3)$, whereas $J_{2,\zeta}(1)=0$. Here the
summation is extended to the whole square $0\le a,l\le n$ and both indices
are translated along the deformation, with slopes $u$ and $v$. A telescoping
certificate in two summation variables shows that the square sums satisfy
the recurrence of the responses up to boundary terms of the second order;
these terms are quadratic forms in the slopes that belong to an explicit
space of dimension three, and an average over six pairs of slopes annihilates
this space.

We use the shifted factorials of \cref{lem:shifted-factorial} with an
arbitrary integer index: $\mathsf r_j(z)=\Gamma(1+j+z)/\Gamma(1+z)$, so that
\begin{equation}\label{eq:r-step}
 \begin{gathered}
 \mathsf r_{j+1}(z)=(j+1+z)\,\mathsf r_j(z)\quad(j\in\Z),\\
 \mathsf r_j(z)=\prod_{i=1}^j(i+z)\quad(j\ge0),\qquad
 \frac1{\mathsf r_j(z)}=\prod_{i=j+1}^{0}(i+z)\quad(j<0).
 \end{gathered}
\end{equation}
For $j<0$ the reciprocal $1/\mathsf r_j(z)$ is a polynomial with a simple
zero at $z=0$. Let $u,v$ be integers or indeterminates. For $n\ge0$ and
$0\le a,l\le n$ put
\begin{align}
 \Phi_{u,v}(n;a,l;t)
 &=\frac{\mathsf r_n(t)^2\,\mathsf r_{n+l-a}((1+v-u)t)}
 {\mathsf r_a(ut)^2\,\mathsf r_l(vt)^2\,\mathsf r_{n-a}((1-u)t)\,
  \mathsf r_{n-l}((1-v)t)}\notag\\
 &\hspace{9mm}\cdot
 \frac{1}{\mathsf r_{n-a-l}((1-u-v)t)\,\mathsf r_{l-a}((v-u)t)},\notag\\
 \mathsf Z_{u,v;n}(t)&=\sum_{a,l=0}^n \Phi_{u,v}(n;a,l;t).
 \label{eq:zeta-rect}
\end{align}
In the square the indices $n$, $n+l-a$, $a$, $l$, $n-a$, $n-l$ are
nonnegative, and the two indices $n-a-l$ and $l-a$, which may be negative,
occur in the denominator. Hence every summand is a power series in $t$, the
coefficient of $t^j$ being a polynomial in $u,v$ of total degree at most $j$,
because each slope occurs only in the products $ut$ and $vt$. At $u=v=0$
the factor $1/\mathsf r_{l-a}(0)$ vanishes for $a>l$, and for $a\le l$ the
summand is $\Phi(n+t;a,l)$ in the notation of \eqref{eq:zeta-polynomial},
since $\binom{n+t-c}{k}=\mathsf r_{n-c}(t)/(k!\,\mathsf r_{n-c-k}(t))$ for
integers $c$ and $k\ge0$. Thus $\mathsf Z_{0,0;n}=\mathsf Z_n$.

For a function $F$ of the slopes put
\begin{equation}\label{eq:zeta-average}
 \langle F\rangle=\tfrac1{12}\bigl(F(0,0)+2F(1,0)+10F(0,1)+2F(1,1)
 -F(2,0)-2F(0,2)\bigr),
\end{equation}
so that
\begin{equation}\label{eq:zeta-average-values}
 \langle1\rangle=1,\quad\langle u\rangle=\tfrac16,\quad
 \langle v\rangle=\tfrac23,\quad\langle u^2\rangle=0,\quad
 \langle uv\rangle=\tfrac16,\quad\langle v^2\rangle=\tfrac13 ,
\end{equation}
and define $\widehat{\mathsf Z}_n(t)=\langle\mathsf Z_{u,v;n}(t)\rangle$.

\OrigStmt{3}
\begin{lemma}\label{lem:zeta-rect}
For every $n\ge0$ one has
$\widehat{\mathsf Z}_n(t)=A_\zeta(n)+D_\zeta(n)t+J_{2,\zeta}(n)t^2+O(t^3)$.
\end{lemma}
\begin{proof}
\emph{Step 1: the certificate.} For complex variables $X,Y_1,Y_2$ put
\begin{align*}
 f(X,Y_1,Y_2)&=\frac{\Gamma(1+X)^2\,\Gamma(1+X+Y_2-Y_1)}
 {\Gamma(1+Y_1)^2\,\Gamma(1+Y_2)^2\,\Gamma(1+X-Y_1)\,\Gamma(1+X-Y_2)}\\
 &\hspace{9mm}\cdot\frac1{\Gamma(1+X-Y_1-Y_2)\,\Gamma(1+Y_2-Y_1)},
\end{align*}
a meromorphic function, and, in this proof only,
\[
 h=X+1,\qquad \mathsf x_1=h-Y_1,\qquad \mathsf x_2=h-Y_2,\qquad
 \mathsf x_{12}=h-Y_1-Y_2,\qquad \mathsf g=X+Y_2-Y_1 .
\]
Let $\mathsf C_1,\mathsf C_2\in\Z[X,Y_1,Y_2]$ be the polynomials with the
following coefficients in $Y_1,Y_2$; unlisted coefficients are zero.
\[
\begin{array}{c|rr}
 (i,j)&[Y_1^iY_2^j]\,\mathsf C_1 &[Y_1^iY_2^j]\,\mathsf C_2\\\hline
 (0,0)&-9h^3(8h-15)&-4h^2(11h^2+12h+20)\\
 (0,1)&h^2(205h-114)&4h(3h+1)(13h+20)\\
 (0,2)&-h(49h+177)&-22h(14h+11)\\
 (0,3)&-192(h-1)&192h\\
 (1,0)&9h^2(11h-30)&160h\\
 (1,1)&-h(389h-249)&-4(107h+20)\\
 (1,2)&3(83h-5)&2(150h+121)\\
 (1,3)&192&-192\\
 (2,0)&h(17h+135)&4(56h-11)\\
 (2,1)&139h-135&-4(61h+23)\\
 (2,2)&-200&200\\
 (3,0)&-44h&44(h-1)\\
 (3,1)&44&-44
\end{array}
\]
Put
\[
 \mathcal F_1=\frac{Y_1^2\,\mathsf C_1}{\mathsf x_1\mathsf x_2\mathsf x_{12}}\,f,
 \qquad
 \mathcal F_2=\frac{Y_2^2(Y_2-Y_1)\,\mathsf C_2}
 {\mathsf x_1\mathsf x_2\mathsf x_{12}\,\mathsf g}\,f .
\]
We claim that
\begin{align}
 &(X+1)^3 f(X+1,Y_1,Y_2)-(2X+1)(9X^2+9X+3)f(X,Y_1,Y_2)
            -27X^3 f(X-1,Y_1,Y_2)\notag\\
 &\qquad=\bigl(\mathcal F_1(X,Y_1+1,Y_2)-\mathcal F_1(X,Y_1,Y_2)\bigr)
 +\bigl(\mathcal F_2(X,Y_1,Y_2+1)-\mathcal F_2(X,Y_1,Y_2)\bigr) .
 \label{eq:zeta-rect-cert}
\end{align}
By the functional equation of the gamma function, the quotients of $f$ at
$(X+1,Y_1,Y_2)$, $(X-1,Y_1,Y_2)$, $(X,Y_1+1,Y_2)$, $(X,Y_1,Y_2+1)$ by
$f(X,Y_1,Y_2)$ are, respectively,
\[
 \frac{h^2(\mathsf g+1)}{\mathsf x_1\mathsf x_2\mathsf x_{12}},\quad
 \frac{(\mathsf x_1-1)(\mathsf x_2-1)(\mathsf x_{12}-1)}{X^2\,\mathsf g},\quad
 \frac{(\mathsf x_1-1)(\mathsf x_{12}-1)(Y_2-Y_1)}{(Y_1+1)^2\,\mathsf g},\quad
 \frac{(\mathsf x_2-1)(\mathsf x_{12}-1)(\mathsf g+1)}{(Y_2+1)^2(Y_2+1-Y_1)}.
\]
The shift $Y_1\mapsto Y_1+1$ replaces $\mathsf x_1,\mathsf x_{12},\mathsf g$
by $\mathsf x_1-1,\mathsf x_{12}-1,\mathsf g-1$, and $Y_2\mapsto Y_2+1$
replaces $\mathsf x_2,\mathsf x_{12},\mathsf g$ by
$\mathsf x_2-1,\mathsf x_{12}-1,\mathsf g+1$. Therefore
\[
 \mathcal F_1(X,Y_1+1,Y_2)
 =\frac{(Y_2-Y_1)\,\mathsf C_1(X,Y_1+1,Y_2)}{\mathsf x_2\,\mathsf g}\,f,\qquad
 \mathcal F_2(X,Y_1,Y_2+1)=\frac{\mathsf C_2(X,Y_1,Y_2+1)}{\mathsf x_1}\,f,
\]
and after multiplication by
$\mathsf x_1\mathsf x_2\mathsf x_{12}\,\mathsf g/f$ the claim
\eqref{eq:zeta-rect-cert} becomes the polynomial identity
\begin{align}
 &h^5(\mathsf g+1)\mathsf g
 -(2X+1)(9X^2+9X+3)\,\mathsf x_1\mathsf x_2\mathsf x_{12}\,\mathsf g
 -27X(\mathsf x_1-1)(\mathsf x_2-1)(\mathsf x_{12}-1)\,
  \mathsf x_1\mathsf x_2\mathsf x_{12}\notag\\
 &\quad=(Y_2-Y_1)\,\mathsf x_1\mathsf x_{12}\,\mathsf C_1(X,Y_1+1,Y_2)
        -Y_1^2\,\mathsf g\,\mathsf C_1(X,Y_1,Y_2)\notag\\
 &\qquad\quad+\mathsf x_2\mathsf x_{12}\,\mathsf g\,\mathsf C_2(X,Y_1,Y_2+1)
        -Y_2^2(Y_2-Y_1)\,\mathsf C_2(X,Y_1,Y_2).
 \label{eq:zeta-rect-poly}
\end{align}
Both sides are polynomials in $X,Y_1,Y_2$ with integer coefficients, and
expanding them with the table gives the same $85$ monomials on the two
sides.

\emph{Step 2: germs at integer points.} Let $i\ge0$ and $a,l\ge0$ be integers
and let $t,y_1,y_2$ be independent variables. The function $f(t,y_1,y_2)$ is
holomorphic near the origin with the value $1$ there, and by the definition
of $\mathsf r_j$,
\begin{align}
 \phi_i(a,l)&=\frac{f(i+t,a+y_1,l+y_2)}{f(t,y_1,y_2)}\notag\\
 &=\frac{\mathsf r_i(t)^2\,\mathsf r_{i+l-a}(t+y_2-y_1)}
 {\mathsf r_a(y_1)^2\,\mathsf r_l(y_2)^2\,\mathsf r_{i-a}(t-y_1)\,
  \mathsf r_{i-l}(t-y_2)\,\mathsf r_{i-a-l}(t-y_1-y_2)\,
  \mathsf r_{l-a}(y_2-y_1)} ,\label{eq:zeta-phi}
\end{align}
a rational function of $(t,y_1,y_2)$, with
$\Phi_{u,v}(n;a,l;t)=\phi_n(a,l)\big|_{y_1=ut,\,y_2=vt}$ for $0\le a,l\le n$.
Call a rational function a \emph{unit} if it is regular and nonzero at the
origin. By \eqref{eq:r-step}, $\mathsf r_j(z)$ is a unit for $j\ge0$, and
$z\,\mathsf r_j(z)$ is a unit for $j<0$. Hence, with an exponent such as
$[i<a]$ meaning $1$ if $i<a$ and $0$ otherwise,
\begin{equation}\label{eq:zeta-order}
 \phi_i(a,l)=(\text{unit})\cdot
 \frac{(t-y_1)^{[i<a]}\,(t-y_2)^{[i<l]}\,(t-y_1-y_2)^{[i<a+l]}\,
       (y_2-y_1)^{[l<a]}}{(t+y_2-y_1)^{[i+l<a]}} .
\end{equation}

Let $F$ be a rational function such that $(t+y_2-y_1)F$ is regular at the
origin. Then
$F(\lambda t,\lambda y_1,\lambda y_2)=\sum_{j\ge-1}\lambda^jF^{[j]}$, where
$F^{[j]}$ is a homogeneous rational function of degree $j$ whose denominator
divides $t+y_2-y_1$. The maps $F\mapsto F^{[j]}$ are linear; if $F$ is regular
at the origin, $F^{[j]}$ is the homogeneous component of degree $j$ of its
Taylor series; and if $F^{[j]}=0$ for $j<j_0$ and $E$ is regular at the
origin, then $(EF)^{[j]}=0$ for $j<j_0$ and $(EF)^{[j_0]}=E(0)F^{[j_0]}$. We
say that $F$ has \emph{order at least two} if $F^{[j]}=0$ for $j<2$, and call
$F^{[2]}$ its \emph{quadratic part}. Put
\begin{equation}\label{eq:zeta-quad-span}
 \begin{aligned}
 e_1&=y_1^2,& e_2&=(t-y_2)(t-y_1-y_2),\\
 e_3&=\frac{(y_2-y_1)(t-y_1)(t-y_1-y_2)}{t+y_2-y_1},&
 e_4&=\frac{(y_2-y_1)\,y_2^2}{t+y_2-y_1}.
 \end{aligned}
\end{equation}

\emph{Step 3: summation.} Let $n\ge1$. Evaluate \eqref{eq:zeta-rect-cert} at
$(X,Y_1,Y_2)=(n+t,a+y_1,l+y_2)$, divide by $f(t,y_1,y_2)$ and sum over
$0\le a,l\le n+1$. With
$\mathcal F_k[a,l]=\mathcal F_k(n+t,a+y_1,l+y_2)/f(t,y_1,y_2)$, $k=1,2$, and
$\sP(x)=(2x+1)(9x^2+9x+3)$, the right-hand side telescopes:
\begin{align}
 &\sum_{a,l=0}^{n+1}\Bigl((n+1+t)^3\phi_{n+1}(a,l)-\sP(n+t)\,\phi_n(a,l)
 -27(n+t)^3\phi_{n-1}(a,l)\Bigr)\notag\\
 &\qquad=\sum_{l=0}^{n+1}\bigl(\mathcal F_1[n+2,l]-\mathcal F_1[0,l]\bigr)
 +\sum_{a=0}^{n+1}\bigl(\mathcal F_2[a,n+2]-\mathcal F_2[a,0]\bigr).
 \label{eq:zeta-rect-sum}
\end{align}
Let $\mathsf Z_i(t,y_1,y_2)=\sum_{a,l=0}^i\phi_i(a,l)$; by
\eqref{eq:zeta-order} its summands are regular at the origin, because
$i+l\ge a$ in the square, and
$\mathsf Z_i(t,ut,vt)=\mathsf Z_{u,v;i}(t)$. Moving the terms of the left-hand
side of \eqref{eq:zeta-rect-sum} outside the square $[0,i]^2$ of their centre
$i$ to the right,
\begin{align}
 \mathcal X_n&:=(n+1+t)^3\mathsf Z_{n+1}-\sP(n+t)\,\mathsf Z_n
 -27(n+t)^3\mathsf Z_{n-1}\notag\\
 &=\sP(n+t)\!\!\sum_{\substack{0\le a,l\le n+1\\ \max(a,l)>n}}\!\!\phi_n(a,l)
 +27(n+t)^3\!\!\!\sum_{\substack{0\le a,l\le n+1\\ \max(a,l)>n-1}}\!\!\!\phi_{n-1}(a,l)
 \notag\\
 &\quad+\sum_{l=0}^{n+1}\bigl(\mathcal F_1[n+2,l]-\mathcal F_1[0,l]\bigr)
 +\sum_{a=0}^{n+1}\bigl(\mathcal F_2[a,n+2]-\mathcal F_2[a,0]\bigr).
 \label{eq:zeta-residual}
\end{align}
We show that every term on the right has order at least two, with a
quadratic part in the span of $e_1,e_2,e_3,e_4$.

\emph{Step 4: the terms outside the squares.} Let $i\in\{n,n-1\}$ and
$0\le a,l\le n+1$ with $\max(a,l)>i$. We use \eqref{eq:zeta-order}.
\begin{itemize}
\item $a\le i<l$. Then $i<l$ and $i<a+l$, while $i\ge a$, $l>a$ and
$i+l\ge a$. Hence $\phi_i(a,l)=(\text{unit})\,(t-y_2)(t-y_1-y_2)$, with
quadratic part in $\Q e_2$.
\item $a>i$ and $l\ge a$. Then $i<a$, $i<l$, $i<a+l$, and $i+l\ge a$; there
are three zeros and no pole, and $\phi_i(a,l)^{[j]}=0$ for $j\le2$.
\item $a>i$ and $l<a$. Then $i<a$, $i<a+l$ and $l<a$ give the three zeros
$(t-y_1)(t-y_1-y_2)(y_2-y_1)$, a fourth zero $t-y_2$ occurs if $i<l$, and
there is a simple pole if $i+l<a$. Hence $\phi_i(a,l)$ has order at least
two, and its quadratic part lies in $\Q e_3$; it is zero unless there are
exactly three zeros and the pole.
\end{itemize}
The coefficients $\sP(n+t)$ and $27(n+t)^3$ are regular at the origin.

\emph{Step 5: the boundary terms.} By \eqref{eq:r-step},
$\mathsf x_1=n+1-a+t-y_1$ satisfies
$\mathsf x_1\,\mathsf r_{n-a}(t-y_1)=\mathsf r_{n+1-a}(t-y_1)$, and similarly
for $\mathsf x_2$, $\mathsf x_{12}$, while
$\mathsf r_{n+l-a}(t+y_2-y_1)/\mathsf g=\mathsf r_{n+l-a-1}(t+y_2-y_1)$. Hence
$\mathcal F_1[a,l]=Y_1^2\,\mathsf C_1\,\phi_n'(a,l)$ and
$\mathcal F_2[a,l]=Y_2^2(Y_2-Y_1)\,\mathsf C_2\,\phi_n''(a,l)$, where
$Y_1=a+y_1$, $Y_2=l+y_2$, the polynomials $\mathsf C_k$ are evaluated at
$(n+t,a+y_1,l+y_2)$, and
\begin{align*}
 \phi_n'(a,l)&=(\text{unit})\cdot
 \frac{(t-y_1)^{[n+1<a]}(t-y_2)^{[n+1<l]}(t-y_1-y_2)^{[n+1<a+l]}
       (y_2-y_1)^{[l<a]}}{(t+y_2-y_1)^{[n+l<a]}},\\
 \phi_n''(a,l)&=(\text{unit})\cdot
 \frac{(t-y_1)^{[n+1<a]}(t-y_2)^{[n+1<l]}(t-y_1-y_2)^{[n+1<a+l]}
       (y_2-y_1)^{[l<a]}}{(t+y_2-y_1)^{[n+l-1<a]}} .
\end{align*}
\begin{itemize}
\item $\mathcal F_1[0,l]$, $0\le l\le n+1$. Here $Y_1^2=y_1^2$ and
$\phi_n'(0,l)$ is a unit. The term is $y_1^2$ times a regular function;
its quadratic part lies in $\Q e_1$.
\item $\mathcal F_1[n+2,l]$, $0\le l\le n+1$. Here $\phi_n'(n+2,l)$ has the
three zeros $(t-y_1)(t-y_1-y_2)(y_2-y_1)$, no zero $t-y_2$, and a pole exactly
when $l\le1$. The quadratic part lies in $\Q e_3$.
\item $\mathcal F_2[a,n+2]$, $0\le a\le n+1$. Here $\phi_n''(a,n+2)$ has the two
zeros $(t-y_2)(t-y_1-y_2)$, no other zero, and no pole because
$n+l-1=2n+1\ge a$. The quadratic part lies in $\Q e_2$.
\item $\mathcal F_2[a,0]$, $0\le a\le n+1$. Here $Y_2^2=y_2^2$ and
$Y_2-Y_1=y_2-y_1-a$. For $a=0$ the term is $y_2^2(y_2-y_1)$ times a regular
function, since $n-1\ge0$; its quadratic part is zero. For $a\ge1$ the only
zero of $\phi_n''(a,0)$ is $y_2-y_1$, and there is a pole exactly when
$a\ge n$; the term is $y_2^2(y_2-y_1)$ times a unit for $1\le a<n$, and
$y_2^2(y_2-y_1)/(t+y_2-y_1)$ times a regular function for $a\in\{n,n+1\}$,
with quadratic part in $\Q e_4$.
\end{itemize}

\emph{Step 6: the quadratic part of $\mathcal X_n$.} By Steps~4 and~5,
$\mathcal X_n^{[j]}=0$ for $j<2$ and
$\mathcal X_n^{[2]}=c_1e_1+c_2e_2+c_3e_3+c_4e_4$ with rational numbers $c_k$
depending on $n$. On the other hand $\mathcal X_n$ is regular at the origin,
by its definition in \eqref{eq:zeta-residual}, so $\mathcal X_n^{[2]}$ is a
polynomial. Thus $t+y_2-y_1$ divides
$(y_2-y_1)\bigl(c_3(t-y_1)(t-y_1-y_2)+c_4y_2^2\bigr)$, hence the second
factor, which at $y_1=t+y_2$ equals $(2c_3+c_4)y_2^2$. Therefore
$c_4=-2c_3$, and from
$(t-y_1)(t-y_1-y_2)-2y_2^2=(t+y_2-y_1)(t-y_1-2y_2)$,
\begin{equation}\label{eq:zeta-quad-poly}
 \mathcal X_n^{[2]}=c_1\,y_1^2+c_2\,(t-y_2)(t-y_1-y_2)
 +c_3\,(y_2-y_1)(t-y_1-2y_2).
\end{equation}

\emph{Step 7: the average.} Substituting $y_1=ut$, $y_2=vt$ in the Taylor
series of $\mathcal X_n$ and using \eqref{eq:zeta-quad-poly},
\begin{align*}
 &(n+1+t)^3\mathsf Z_{u,v;n+1}(t)-\sP(n+t)\,\mathsf Z_{u,v;n}(t)
 -27(n+t)^3\mathsf Z_{u,v;n-1}(t)\\
 &\qquad=\bigl(c_1u^2+c_2(1-v)(1-u-v)+c_3(v-u)(1-u-2v)\bigr)t^2+O(t^3).
\end{align*}
By \eqref{eq:zeta-average-values},
\[
 \langle u^2\rangle=0,\qquad
 \langle1-u-2v+uv+v^2\rangle=1-\tfrac16-\tfrac43+\tfrac16+\tfrac13=0,\qquad
 \langle v-u+u^2+uv-2v^2\rangle=\tfrac23-\tfrac16+\tfrac16-\tfrac23=0 .
\]
Hence, for every $n\ge1$,
\[
 (n+1+t)^3\,\widehat{\mathsf Z}_{n+1}(t)-\sP(n+t)\,\widehat{\mathsf Z}_n(t)
 -27(n+t)^3\,\widehat{\mathsf Z}_{n-1}(t)=O(t^3),
\]
which is \eqref{eq:Urec} for the row $(\zeta)$ at $k=n+1\ge2$, modulo $t^3$:
there $\sR(x)=-27x^3$.

\emph{Step 8: the initial values.} For $n=0$ the only summand is $1$, so
$\widehat{\mathsf Z}_0=1=U_0$. For $n=1$ put $p_c=1+ct$ and $z=1+v-u$; by
\eqref{eq:r-step}, $\mathsf r_1(x)=1+x$, $\mathsf r_2(x)=(1+x)(2+x)$ and
$1/\mathsf r_{-1}(x)=x$, and the four summands of \eqref{eq:zeta-rect} are,
modulo $t^3$,
\begin{align*}
 \Phi_{u,v}(1;0,0;t)&=\frac{(1+t)^2p_z}{p_{1-u}\,p_{1-v}\,p_{1-u-v}}
 =1+(u+3v)t+(u^2+5uv+5v^2-u-3v)t^2,\\
 \Phi_{u,v}(1;0,1;t)&=\frac{(1+t)^2p_z(2+zt)}{p_v^2\,p_{1-u}\,p_{v-u}}
 =2+(5+u-3v)t+(4+3u-10v+u^2-uv+4v^2)t^2,\\
 \Phi_{u,v}(1;1,0;t)&=\frac{(1+t)^2(v-u)t}{p_u^2\,p_{1-v}}
 =(v-u)t+(v-u)(1-2u+v)t^2,\\
 \Phi_{u,v}(1;1,1;t)&=\frac{(1+t)^2p_z(1-u-v)t}{p_u^2\,p_v^2}
 =(1-u-v)t+(1-u-v)(3-3u-v)t^2 ,
\end{align*}
by $p_c^{-1}=1-ct+c^2t^2+O(t^3)$. Adding them,
\[
 \mathsf Z_{u,v;1}(t)=3+6t+(7-5u-16v+7u^2+5uv+11v^2)t^2+O(t^3),
\]
and the average of the quadratic coefficient is
$7-\tfrac56-\tfrac{32}3+0+\tfrac56+\tfrac{11}3=0$; at the six pairs of slopes
of \eqref{eq:zeta-average} this coefficient takes the values
$7,9,2,9,25,19$. Hence $\widehat{\mathsf Z}_1(t)=3+6t+O(t^3)$, which is
$U_1(t)=\sP(t)/(1+t)^3=(3+15t+27t^2)(1-3t+6t^2)=3+6t$ modulo $t^3$.

\emph{Step 9: conclusion.} By Steps~7 and~8 the series
$\widehat{\mathsf Z}_k(t)$ and $U_k(t)$ agree modulo $t^3$ for $k=0,1$ and
satisfy the same recurrence modulo $t^3$ for $k\ge2$, with the invertible
leading coefficient $(k+t)^3$. Hence they agree modulo $t^3$ for all $k$,
which is the assertion, by the definition of the jets.
\end{proof}

\subsection{Descent with both indices moving}
\label{sec:zetasquare-descent}
The square sums satisfy the same congruence as the triangle sum of
\cref{thm:zeta-signed-poly}, with all coefficients and uniformly in the
slopes. The proof follows the steps of that theorem. The new points are the
dependence on the slopes and the summands with $a>l$ or $a+l>n$, which
vanish at $t=0$ and contain a shifted factorial with a negative index.

\OrigStmt{4}
\begin{theorem}\label{thm:zetasquare-descent}
Let $u,v$ be indeterminates. For every prime $p$ and $r,m\ge1$, with
$N=p^rm$, $M=N/p$ and $\ell=\lfloor\log_pm\rfloor$, the square sums of
\eqref{eq:zeta-rect} satisfy
\begin{equation}\label{eq:zetasquare-descent}
 \mathsf Z_{u,v;N}(p^{r+\ell} T)-\mathsf Z_{u,v;M}(p^{r+\ell-1}T)
 \in p^{3r-v_p(12)}\,\mathbb Z_p[u,v][[T]].
\end{equation}
\end{theorem}
\begin{proof}
Write $\mathcal A=\Zp[u,v][[T]]$ and $t=p^{r+\ell}T$. A \emph{slope} is an
element of $\Z[u,v]$; the slopes that occur are $1$, $u$, $v$, $1-u$, $1-v$,
$1-u-v$, $v-u$ and $1+v-u$. For an integer $c$ let
$\bar c=\min(r,v_p(c))$ be its capped valuation, with $\bar0=r$. As in
\cref{sec:dual-extra}, $P_j(z)=\prod_{i=1}^j(1+z/i)$ for $j\ge0$, so that
$\mathsf r_j(z)=j!\,P_j(z)$.

\emph{Step 1: normalized binomial coefficients.} For $0\le j\le N$ and a slope
$\gamma$, every index $i\le j$ satisfies $v_p(i)\le r+\ell$, because
$N<p^{r+\ell+1}$; hence $\gamma t/i\in T\,\Zp[u,v][T]$ and
\begin{equation}\label{eq:zsq-unit}
 P_j(\gamma t)\in1+T\mathcal A\qquad(0\le j\le N),
\end{equation}
a unit of $\mathcal A$. For integers $c,h\ge0$ and slopes $\alpha,\beta$ put
\begin{equation}\label{eq:zsq-bracket}
 [c,h]_{\alpha,\beta}
 =\frac{\mathsf r_c(\alpha t)}{\mathsf r_h(\beta t)\,
  \mathsf r_{c-h}((\alpha-\beta)t)} ,
\end{equation}
which by \eqref{eq:normalized-binomial} is the quotient
$\binom{c+\alpha t}{h+\beta t}/\binom{\alpha t}{\beta t}$. By
\eqref{eq:r-step},
\begin{equation}\label{eq:zsq-step}
 [c,h+1]_{\alpha,\beta}
 =\frac{c-h+(\alpha-\beta)t}{h+1+\beta t}\;[c,h]_{\alpha,\beta}
 \qquad(h\ge0).
\end{equation}
If $h\le c$, then
$[c,h]_{\alpha,\beta}=\binom ch\,P_c(\alpha t)/\bigl(P_h(\beta t)P_{c-h}((\alpha-\beta)t)\bigr)$.
If $h>c$, then by \eqref{eq:shifted-factorial} with $m=h-c-1$,
$1/\mathsf r_{c-h}(z)=(-1)^{h-c-1}(h-c-1)!\,z\,P_{h-c-1}(-z)$, and since
$h!/(c!\,(h-c-1)!)=h\binom{h-1}c$,
\begin{equation}\label{eq:zsq-negative}
 [c,h]_{\alpha,\beta}=(-1)^{h-c-1}\,
 \frac{(\alpha-\beta)\,t}{h\binom{h-1}c}\cdot
 \frac{P_c(\alpha t)\,P_{h-c-1}(-(\alpha-\beta)t)}{P_h(\beta t)}
 \qquad(0\le c<h).
\end{equation}

\emph{Step 2: a factorization.} Let $0\le a,l\le N$ and $b=l-a$. Let $(d,h)$
be either $(a,l)$ or $(l,a)$, and let $(u_d,u_h)$ be $(u,v)$ or $(v,u)$
accordingly, so that $u_d$ is the slope of the index $d$. Then
\begin{equation}\label{eq:zsq-factor}
 \begin{gathered}
 \Phi_{u,v}(N;a,l;t)=
 [N,d]_{1,u_d}^{\,2}\;
 [N,h]_{1,u_h}\;
 [N-d,h]_{1-u_d,u_h}\;\mathcal W_N(a,l),\\
 \mathcal W_N(a,l)=\frac{\mathsf r_{N+b}((1+v-u)t)}
 {\mathsf r_b((v-u)t)\,\mathsf r_N(t)} .
 \end{gathered}
\end{equation}
Indeed, for $(d,h)=(a,l)$ the first four factors are
\[
 \frac{\mathsf r_N(t)^2}{\mathsf r_a(ut)^2\mathsf r_{N-a}((1-u)t)^2}\cdot
 \frac{\mathsf r_N(t)}{\mathsf r_l(vt)\,\mathsf r_{N-l}((1-v)t)}\cdot
 \frac{\mathsf r_{N-a}((1-u)t)}{\mathsf r_l(vt)\,\mathsf r_{N-a-l}((1-u-v)t)},
\]
and multiplying by $\mathcal W_N(a,l)$ gives the summand of
\eqref{eq:zeta-rect}; for $(d,h)=(l,a)$ the roles of $(a,u)$ and $(l,v)$ are
exchanged in these three quotients, with the same product. For $b\ge0$,
$\mathcal W_N(a,l)=[N+b,b]_{1+v-u,\,v-u}$, and for $b<0$,
$\mathcal W_N(a,l)=[N+b,N]_{1+v-u,\,1}$ with $0\le N+b<N$.

\emph{Step 3: integrality and size.} Let $\alpha,\beta$ be slopes. We claim:
\begin{enumerate}[label=\textup{(\alph*)}]
\item if $1\le h\le c\le N$, then
$[c,h]_{\alpha,\beta}\in p^{\max(0,\bar c-v_p(h))}\mathcal A$;
\item if $0\le c<h\le N$, then
$[c,h]_{\alpha,\beta}\in p^{\max(0,\bar c-v_p(h))}\,T\mathcal A$;
\item $\mathcal W_N(a,l)\in\mathcal A$ for all $0\le a,l\le N$.
\end{enumerate}
For (a), the quotient of the $P$'s is a unit by \eqref{eq:zsq-unit}, and
$\binom ch=\frac ch\binom{c-1}{h-1}$ has valuation at least $v_p(c)-v_p(h)$.
For (b), the quotient of the $P$'s in \eqref{eq:zsq-negative} is a unit, and
we must show $v_p\bigl(h\binom{h-1}c\bigr)\le r+\ell-\max(0,\bar c-v_p(h))$.
By Legendre's formula,
$v_p\binom xy=\sum_{i\ge1}\bigl(\lfloor x/p^i\rfloor-\lfloor y/p^i\rfloor
-\lfloor(x-y)/p^i\rfloor\bigr)$, where each term is $0$ or $1$, and the term
of index $i$ vanishes if $p^i\mid y$ or if $x<p^i$. For $\binom{h-1}c$ the
terms with $i\le\bar c$ vanish and so do those with $i>r+\ell$, since
$h-1<p^{r+\ell+1}$; hence $v_p\binom{h-1}c\le r+\ell-\bar c$ and
$v_p\bigl(h\binom{h-1}c\bigr)\le r+\ell-(\bar c-v_p(h))$. Moreover
$h\binom{h-1}c=(h-c)\binom h{h-c}$, and for $\binom h{h-c}$ the terms with
$i\le v_p(h-c)$ and those with $i>r+\ell$ vanish, where
$v_p(h-c)\le r+\ell$ because $0<h-c\le N$; hence
$v_p\bigl(h\binom{h-1}c\bigr)\le r+\ell$. This proves (b). For (c) with
$b<0$ apply (b) to $[N+b,N]_{1+v-u,1}$. For $b\ge0$,
\[
 \mathcal W_N(a,l)=\binom{N+b}b\,P_{N+b}((1+v-u)t)\cdot
 \frac1{P_b((v-u)t)\,P_N(t)},
\]
where the last quotient is a unit by \eqref{eq:zsq-unit}, since $b\le N$,
and the product of the first two factors lies in $\Zp[u,v][T]$ by the proof
of \cref{lem:carry-compensation}, applied with $h=r+\ell$ and $w=N+b$: that
proof uses only that the slope has integral coefficients, and
$b<p^{r+\ell+1}$, $w-b=N<p^{r+\ell+1}$.

Now order the pair so that $w:=\bar d\ge s:=\bar h$. By (a),
$[N,d]_{1,u_d}\in p^{r-w}\mathcal A$ and $[N,h]_{1,u_h}\in p^{r-s}\mathcal A$:
if $d\ge1$ then $\max(0,r-v_p(d))=r-w$, and if $d=0$ the factor is $1$ and
$w=r$. For the third factor, $c=N-d$ satisfies $0\le c\le N$ and
$\bar c\ge w$; if $h=0$ the factor is $1$ and $s=w=r$, and if $h\ge1$ then
(a) or (b) gives the exponent $\max(0,\bar c-v_p(h))\ge w-s$. With (c),
\begin{equation}\label{eq:zsq-val}
 \Phi_{u,v}(N;a,l;t)\in p^{2(r-w)+(r-s)+(w-s)}\mathcal A
 =p^{3r-w-2s}\mathcal A .
\end{equation}
Nothing in Steps~1--3 requires $r\ge1$: they hold with $(r,N,t)$ replaced by
$(r-1,M,t/p)$, since $M<p^{r+\ell}$.

\emph{Step 4: both indices divisible by $p$.} For an integer $j$ divisible by
$p$ put
\[
 \mathsf r_j^{\times}(z)=\prod_{\substack{1\le i\le j\\p\nmid i}}(i+z)\quad(j\ge0),
 \qquad
 \mathsf r_j^{\times}(z)=\prod_{\substack{j<i<0\\p\nmid i}}(i+z)^{-1}\quad(j<0).
\]
Separating the indices divisible by $p$ in \eqref{eq:r-step} gives
$\mathsf r_j(z)=p^{j/p}\,\mathsf r_{j/p}(z/p)\,\mathsf r_j^{\times}(z)$ for both
signs of $j$, and
\begin{equation}\label{eq:zsq-unit-ratio}
 \frac{\mathsf r_j^{\times}(z)}{\mathsf r_j^{\times}(0)}=
 \begin{cases}
 \Upsilon_+(z,j),&j>0,\\ 1,&j=0,\\ \Upsilon_-(z,|j|)^{-1},&j<0,
 \end{cases}
\end{equation}
where for $j<0$ the index $i$ is replaced by $-i$ and the endpoint $|j|$,
which is divisible by $p$, is included in the range of $\Upsilon_-$ without
change. Consequently, if $p\mid c$ and $p\mid k$ with $c,k\ge0$, the powers
of $p$ cancel in \eqref{eq:zsq-bracket} and
\begin{equation}\label{eq:zsq-descend}
 [c,k]_{\alpha,\beta}=[c/p,k/p]_{\alpha,\beta}\big|_{t\mapsto t/p}\cdot
 \frac{\mathsf r_c^{\times}(0)}{\mathsf r_k^{\times}(0)\,\mathsf r_{c-k}^{\times}(0)}
 \cdot\frac{\mathsf r_c^{\times}(\alpha t)/\mathsf r_c^{\times}(0)}
 {\bigl(\mathsf r_k^{\times}(\beta t)/\mathsf r_k^{\times}(0)\bigr)
  \bigl(\mathsf r_{c-k}^{\times}((\alpha-\beta)t)/\mathsf r_{c-k}^{\times}(0)\bigr)} .
\end{equation}
The middle factor is
\begin{equation}\label{eq:zsq-zero-slope}
 \frac{\mathsf r_c^{\times}(0)}{\mathsf r_k^{\times}(0)\,\mathsf r_{c-k}^{\times}(0)}
 =\prod_{\substack{1\le j\le k\\p\nmid j}}\frac{c-j}{j}
 =(-1)^{k-k/p}\,\Upsilon_-(c,k)
\end{equation}
both for $k\le c$ and for $k>c$. Indeed, the numbers $c-j$ with
$1\le j\le k$, $p\nmid j$ are the integers prime to $p$ in the interval
$(c-k,c)$, and there are $k-k/p$ of them. If $k\le c$, their product is
$\mathsf r_c^{\times}(0)/\mathsf r_{c-k}^{\times}(0)$. If $k>c$, those in
$(0,c)$ have the product $\mathsf r_c^{\times}(0)$ and those in $(c-k,0)$
have the product $1/\mathsf r_{c-k}^{\times}(0)$. In the same way
\begin{equation}\label{eq:zsq-zero-slope-b}
 \frac{\mathsf r_{N+b}^{\times}(0)}{\mathsf r_b^{\times}(0)\,\mathsf r_N^{\times}(0)}
 =\Upsilon_+(N,b)\quad(b\ge0),\qquad
 \frac{\mathsf r_{N+b}^{\times}(0)}{\mathsf r_b^{\times}(0)\,\mathsf r_N^{\times}(0)}
 =\Upsilon_-(N,-b)^{-1}\quad(b<0),
\end{equation}
because for $b\ge0$ the left-hand side is
$\prod_{1\le j\le b,\,p\nmid j}(N+j)/j$, and for $b<0$ it is
$\prod_{1\le j\le-b,\,p\nmid j}(-j)/(N-j)$.

Let now $p\mid a$ and $p\mid l$, and order the pair so that
$w=\bar d\ge s=\bar h\ge1$. All the indices $N$, $d$, $N-d$, $h$, $N-d-h$,
$b$, $N+b$ are divisible by $p^s$, and $N$, $d$, $N-d$ by $p^w$. Apply
\eqref{eq:zsq-descend} to the first four factors of \eqref{eq:zsq-factor},
and the analogous separation to $\mathcal W_N(a,l)$. By \eqref{eq:direct-U}
with $Z=\pm\gamma t\in p^{r+\ell}\Zp[u,v][T]$ and \eqref{eq:zsq-unit-ratio},
every quotient $\mathsf r_j^{\times}(\gamma t)/\mathsf r_j^{\times}(0)$ that
occurs is congruent to $1$ modulo $p^{r+\ell+2s-v_p(12)}$ in $\mathcal A$. By
\eqref{eq:direct-U} with integer $Z$, \eqref{eq:zsq-zero-slope} and
\eqref{eq:zsq-zero-slope-b},
\begin{align*}
 \Upsilon_-(N,d)&\equiv1\pmod{p^{r+2w-v_p(12)}},&
 \Upsilon_-(N,h)&\equiv1\pmod{p^{r+2s-v_p(12)}},\\
 \Upsilon_-(N-d,h)&\equiv1\pmod{p^{w+2s-v_p(12)}},&
 \Upsilon_\pm(N,|b|)&\equiv1\pmod{p^{r+2s-v_p(12)}},
\end{align*}
where factors with a zero lower index are equal to $1$. The sign
$(-1)^{d-d/p}$ occurs twice, in the square, and the sign $(-1)^{h-h/p}$
occurs twice, in the second and the third factor. Since $r+\ell\ge r\ge w\ge s$,
all the exponents are at least $w+2s-v_p(12)\ge1$, and we obtain
\[
 \Phi_{u,v}(N;a,l;t)=\Phi_{u,v}(M;a/p,l/p;t/p)\,(1+\varepsilon),\qquad
 \varepsilon\in p^{w+2s-v_p(12)}\mathcal A .
\]
The capped valuations of $d/p,h/p$ at the level $r-1$ are $w-1,s-1$, so by
\eqref{eq:zsq-val} at that level
$\Phi_{u,v}(M;a/p,l/p;t/p)\in p^{3(r-1)-(w-1)-2(s-1)}\mathcal A
=p^{3r-w-2s}\mathcal A$. Hence
\[
 \Phi_{u,v}(N;a,l;t)-\Phi_{u,v}(M;a/p,l/p;t/p)\in p^{3r-v_p(12)}\mathcal A .
\]
The map $(a,l)\mapsto(a/p,l/p)$ is a bijection of these pairs onto the square
$0\le a',l'\le M$, and the sum of $\Phi_{u,v}(M;a',l';t/p)$ over that square is
$\mathsf Z_{u,v;M}(p^{r+\ell-1}T)$.

\emph{Step 5: both indices prime to $p$.} Then $w=s=0$ and each summand lies
in $p^{3r}\mathcal A$ by \eqref{eq:zsq-val}.

\emph{Step 6: exactly one index prime to $p$.} Let $d$ be the index divisible
by $p$ and $h$ the other one, so that $w=\bar d\ge1$ and $s=0$. Fix $d$ and
fix whether $d=a$ or $d=l$; then $h$ runs over the set $\mathcal N$ of the
integers prime to $p$ in $(0,N)$, and $N$ is a multiple of $p^w$. For every
integer $0<i<N$ put
\[
 \mathsf y_i=p^{-(r+w)}\,i^2\;[N,i]_{1,u_h}\,[N-d,i]_{1-u_d,u_h}\,\mathcal W_N,
\]
where $\mathcal W_N$ is taken at the pair with $h=i$. For $i=h\in\mathcal N$,
Step~3 gives $[N,h]_{1,u_h}\in p^r\mathcal A$ and
$[N-d,h]_{1-u_d,u_h}\in p^w\mathcal A$, so $\mathsf y_h\in\mathcal A$, and by
\eqref{eq:zsq-factor}
\[
 \Phi_{u,v}(N;a,l;t)=\mathsf c_d\,\frac{\mathsf y_h}{h^2},\qquad
 \mathsf c_d=p^{r+w}\,[N,d]_{1,u_d}^{\,2}\in p^{3r-w}\mathcal A .
\]
Let $1\le j\le w$ and let $i,i+1$ lie strictly between two consecutive
multiples of $p^j$, so that $v_p(i),v_p(i+1)\le j-1$. Put $X=N+t$,
$X'=N-d+(1-u_d)t$ and $H_i=i+u_ht$. By \eqref{eq:zsq-step},
\[
 \frac{(i+1)^2\,[N,i+1]_{1,u_h}[N-d,i+1]_{1-u_d,u_h}}
      {i^2\,[N,i]_{1,u_h}[N-d,i]_{1-u_d,u_h}}
 =\Bigl(1-\frac X{H_i}\Bigr)\Bigl(1-\frac{X'}{H_i}\Bigr)
 \left(\frac{1+u_ht/i}{1+u_ht/(i+1)}\right)^{2}.
\]
Here $u_ht/i$ and $u_ht/(i+1)$ lie in $p^{r+\ell-j+1}T\,\Zp[u,v][T]$, so
$H_i=i(1+u_ht/i)$ with a unit in the bracket; $X\in p^r\Zp[T]$ and
$X'\in p^w\Zp[u,v][T]$, so $X/H_i\in p^{r-j+1}\mathcal A$ and
$X'/H_i\in p^{w-j+1}\mathcal A$. The right-hand side is therefore congruent to
$1$ modulo $p^{w-j+1}$. For the last factor, \eqref{eq:r-step} gives
\[
 \frac{\mathsf r_{N+b+1}((1+v-u)t)\,\mathsf r_b((v-u)t)}
      {\mathsf r_{N+b}((1+v-u)t)\,\mathsf r_{b+1}((v-u)t)}
 =1+\frac{N+t}{b+1+(v-u)t}
\]
for every integer $b$. If $h=l$, then $b=i-d$ increases by $1$ with $i$, and
the quotient of $\mathcal W_N$ at $i+1$ by $\mathcal W_N$ at $i$ is
$1+(N+t)/(i+1-d+(v-u)t)$; if $h=a$, then $b=d-i$ decreases, and the quotient
is $\bigl(1+(N+t)/(d-i+(v-u)t)\bigr)^{-1}$. Since $p^j\mid d$, the integers
$i+1-d$ and $d-i$ are nonzero of valuation at most $j-1$, and both quotients
are congruent to $1$ modulo $p^{r-j+1}$. Altogether
\[
 \mathsf y_{i+1}=(1+\varepsilon_i)\,\mathsf y_i,\qquad
 \varepsilon_i\in p^{w-j+1}\mathcal A ,
\]
as an identity in $\mathcal A[1/p]$; it follows from the functional equation
\eqref{eq:r-step} alone, so it holds also when a factor of $\mathsf y_i$
vanishes at $t=0$. Iterating from $h$ to $h'$, for $h<h'$ in $\mathcal N$ and
in the same interval $(cp^j,(c+1)p^j)$,
\[
 \mathsf y_{h'}\equiv\mathsf y_h\pmod{p^{w-j+1}}\qquad(1\le j\le w),
\]
because $\mathsf y_h\in\mathcal A$. By \cref{lem:translated-W}, the sum of
$h^{-2}$ over the $h\in\mathcal N$ of such an interval lies in
$p^{j-v_p(6)}\Zp$. \Cref{lem:multiscale}, with $w$ in the place of $s$,
$\mathsf v_h=h^{-2}$ and $\kappa=v_p(6)$, gives
$\sum_{h\in\mathcal N}\mathsf y_h/h^2\in p^{w-v_p(6)}\mathcal A$. Multiplying by
$\mathsf c_d$, the sum of $\Phi_{u,v}(N;a,l;t)$ over the pairs with the given
$d$ and the given role of $d$ lies in $p^{3r-v_p(6)}\mathcal A$.

\emph{Step 7: conclusion.} Every pair $(a,l)$ of the square occurs in exactly
one of Steps~4, 5, 6, and $v_p(6)\le v_p(12)$. This proves
\eqref{eq:zetasquare-descent}.
\end{proof}

\OrigStmt{5}
\begin{corollary}\label{cor:zetasquare-jet}
For all primes $p$ and $r,m\ge1$, with the same notation,
\[
 p^{2r}J_{2,\zeta}(N)-p^{2(r-1)}J_{2,\zeta}(M)
 \in p^{3r-v_p(12)-v_p(6)-2\ell}\,\mathbb Z_p .
\]
\end{corollary}
\begin{proof}
Let $\mathsf z_n(u,v)$ be the coefficient of $t^2$ in $\mathsf Z_{u,v;n}(t)$;
it is a polynomial in $u,v$ of total degree at most $2$, as noted after
\eqref{eq:zeta-rect}. The coefficient of $T^2$ in
\eqref{eq:zetasquare-descent} is
\[
 p^{2(r+\ell)}\,\mathsf z_N(u,v)-p^{2(r+\ell-1)}\,\mathsf z_M(u,v)
 \in p^{3r-v_p(12)}\,\Zp[u,v].
\]
The average \eqref{eq:zeta-average} is a linear form on the polynomials of
degree at most $2$, and by \eqref{eq:zeta-average-values} its values on the
basis $1,u,v,u^2,uv,v^2$ are $1,\tfrac16,\tfrac23,0,\tfrac16,\tfrac13$, which
lie in $\tfrac16\Z$. Hence it maps $p^c\Zp[u,v]$ into $p^{c-v_p(6)}\Zp$ on
these polynomials. By \cref{lem:zeta-rect},
$\langle\mathsf z_n\rangle=J_{2,\zeta}(n)$, and therefore
\[
 p^{2\ell}\bigl(p^{2r}J_{2,\zeta}(N)-p^{2(r-1)}J_{2,\zeta}(M)\bigr)
 \in p^{3r-v_p(12)-v_p(6)}\,\Zp .
\]
\end{proof}
\section{A digit formula for the third logarithmic column}
\label{sec:third-column}
The second jets obtained in \cref{sec:dual-extra,sec:delta-second} are combined
here with the cocycle identity. The result is \cref{cor:dual-block}, which
contains \cref{thm:C-third} and gives its modulus for every prime and every
leading integer $m$.

For a fixed row write
\[
 \mathcal J(i,y)=A(i)+yD(i)+y^2J_2(i).
\]
For a prime $p$ and $r,m\ge1$ let $q=p^r$, $N=qm$, $M=N/p$ and
$\ell=\ell_p(m)$, and put $Y=N+q\xi$ in the ring $\Qp[\xi]/(\xi^3)$. Since
$\mathcal J(i,q\xi)$ is the image of $U_i(q\xi)$ in this ring, the cocycle
identity \eqref{eq:cocycle} at $T=q\xi$ gives, for every $k\ge0$,
\begin{equation}\label{eq:third-transfer}
 \mathcal J(N+k,q\xi)
 =U_k(Y)\,\mathcal J(N,q\xi)
 -W_k(Y)\,\sR(Y)\,\mathcal J(N-1,q\xi);
\end{equation}
the functions $U_k$ and $W_k$ are regular at $N$, so their values at $Y$ are
defined by Taylor expansion. Let $\bz,\bo,\bt$ be the boundary data
\eqref{eq:boundary-data}; thus
\[
 \bt=\sR(N)J_2(N-1)+\sR'(N)D(N-1)+\tfrac12\sR''(N)A(N-1).
\]
The coefficient of $\xi^2$ in \eqref{eq:third-transfer}, divided by $q^2$, is
the coefficient of $\xi^2$ in \eqref{eq:tr-all}:
\begin{align}
 J_2(N+k)={}&U_k(N)J_2(N)+U'_k(N)D(N)+\tfrac12U''_k(N)A(N)\notag\\
 &-W_k(N)\,\bt-W'_k(N)\,\bo-\tfrac12W''_k(N)\,\bz .
 \label{eq:third-exact}
\end{align}

\OrigStmt{1}
\begin{lemma}\label{lem:third-denominator}
For every type II row and every prime $p$,
\[
 v_p(J_2(i))\ge -2\ell_p(i)-v_p(2)\qquad(i\ge0).
\]
\end{lemma}
\begin{proof}
We use the notation of the proof of \cref{lem:wronskian} for type~II: the
operator $\mathcal L_2$ has the solutions $f$ and $h=f\log z+g$, with
$f^2=F$, $fg=G$ and $g/f=\ft$, and the product of two solutions of
$\mathcal L_2$ is a solution of $\mathcal L$. Hence
\[
 \tfrac12h^2=\tfrac12F(\log z)^2+G\log z+\tfrac12F\ft^2
\]
is a solution of $\mathcal L$. On the other hand, for a polynomial $Q$ and
$i\ge0$, the induction of \cref{lem:logsol} gives
\[
 Q(\theta)\bigl(z^i\tfrac12(\log z)^2\bigr)
 =Q(i)z^i\tfrac12(\log z)^2+Q'(i)z^i\log z+\tfrac12Q''(i)z^i .
\]
Therefore, for a series $G_2=\sum_{i\ge1}g_iz^i$, the part of
$\mathcal L\bigl(\tfrac12F(\log z)^2+G\log z+G_2\bigr)$ without logarithm has the
coefficients
\[
 \sum_{j=0}^2\Bigl(c_j(i)g_{i-j}+c_j'(i)D(i-j)+\tfrac12c_j''(i)A(i-j)\Bigr)
 \qquad(i\ge0).
\]
For $i=0$ this is $\tfrac12c_0''(0)=0$, because $c_0(x)=x^3$. For $i\ge1$ its
vanishing is the recurrence \eqref{eq:jetrec} with $j=2$, which determines
$g_i$ uniquely and is satisfied by $g_i=J_2(i)$. Consequently
$\sum_iJ_2(i)z^i=\tfrac12F\ft^2$. Since $\ft=\sum_{a\ge1}\rho_az^a/a$ with
$\rho_a\in\Z$ by \cref{cor:D-denominators},
\[
 J_2(i)=\frac12\sum_{\substack{a,b\ge1\\ a+b\le i}}
 A(i-a-b)\frac{\rho_a\rho_b}{ab} .
\]
Each denominator $ab$ has valuation at most $2\ell_p(i)$, and the factor
$\tfrac12$ gives the correction at $p=2$. The loss is removed for every row
in \cref{thm:jetden}.
\end{proof}

\subsection{A dyadic refinement for translated coefficients}
\label{sec:dual-moments}
At $p=2$ the bounds for the second jets obtained above are collected in one
statement.

\OrigStmt{2}
\begin{corollary}\label{cor:dual-moments}
At $p=2$, for $j=0,1,2$, write
$\nabla_j=p^{jr}J_{j,\row}(N)-p^{j(r-1)}J_{j,\row}(M)$.
Then
\[
 v_2(\nabla_j)\ge
 \begin{cases}
 3r-4-j\ell,&\row=(\varepsilon),\\
 3r-3-j\ell,&\row=s_{10},\\
 2r-j\ell,&\row=s_{18}.
 \end{cases}
\]
\end{corollary}
\begin{proof}
Let $\row$ be $(\varepsilon)$ or $s_{10}$. By \cref{rem:shift-indeterminate}, with
the shift $a$ an indeterminate, the difference
$S_{\row,a}(N;2^{r+\ell}T)-S_{\row,a}(M;2^{r+\ell-1}T)$ lies in
$2^{3r-2}\Z_2[a][[T]]$, and its coefficient of $T^j$ is a polynomial
$\sum_{i\le j}c_{j,i}a^i$ with $c_{j,i}\in2^{3r-2}\Z_2$. The weighted sum over
$a\in\{0,1,2\}$ is $\sum_{i\le j}c_{j,i}\mu_i$ with the moments
$\mu_i=\sum_aw_{\row,a}a^i$. For $s_{18}$ the same holds by \cref{rem:shift-18},
with $2^{2r}$ in place of $2^{3r-2}$ and polynomials of degree at most $j+1$.
The moments are
\[
 \begin{array}{c|rrrr}
 &\mu_0&\mu_1&\mu_2&\mu_3\\\hline
 (\varepsilon)&1&3/4&1/2&\\
 s_{10}&1&-3/10&-3/5&\\
 s_{18}&-5/27&-7/27&-2/9&-4/27
 \end{array}
\]
For $j\le2$ only the displayed moments occur. Their $2$-adic valuations are at
least $-2$ for $(\varepsilon)$, at least $-1$ for $s_{10}$, and nonnegative for
$s_{18}$. Hence the coefficient of $T^j$ of
$S_\row(N;2^{r+\ell}T)-S_\row(M;2^{r+\ell-1}T)$ lies in $2^{3r-4}\Z_2$,
$2^{3r-3}\Z_2$ and $2^{2r}\Z_2$, respectively. By
\cref{thm:dual-shift,thm:dual-18} this coefficient is $2^{j\ell}\nabla_j$.
\end{proof}

\subsection{The simultaneous comparison for all nine rows}
All inputs are now combined into the digit formula for the three columns of
the nine type~II rows.

Let $0\le k<p$. Put $g_2(r)=\max(2r-1,3r-3)$.
Define the precision $b^{(3)}$ by
\begin{equation}\label{eq:third-bounds}
 b^{(3)}=\begin{cases}
 3r-v_p(6)-2\ell,&\row=(\alpha),(\gamma),\\
 3r-v_p(12)-2\ell_p(2m),&\row=(\delta),\ p\ne2,\\
 g_2(r)+1-2\ell,&\row=(\delta),\ p=2,\\
 3r-v_p(12)-v_p(4)-2\ell,&\row=(\varepsilon),\\
 3r-v_p(12)-v_p(6)-2\ell,&\row=(\zeta),\\
 3r-v_p(12)-v_p(5)-2\ell_p(3m),&\row=(\eta),\\
 3r-v_p(12)-v_p(7)-2\ell,&\row=s_7,\\
 3r-v_p(12)-v_p(10)-2\ell,&\row=s_{10},\\
 2r-v_p(27)-2\ell,&\row=s_{18}.
 \end{cases}
\end{equation}
For $p\ge5$ the only constant losses are one power at $p=5$
for $(\eta),s_{10}$ and at $p=7$ for $s_7$.
Keep the preceding-index contribution
\[
 \mathcal T_k(\xi)=W_k(N+q\xi)\sR(N+q\xi)\mathcal J(N-1,q\xi).
\]

\OrigStmt{3}
\begin{corollary}\label{cor:dual-block}
For every type II row and every prime the three coefficients satisfy
\begin{equation}\label{eq:third-digit}
 \mathcal J(N+k,q\xi)+\mathcal T_k(\xi)
 \equiv\mathcal J(k,N+q\xi)\,\mathcal J(M,(q/p)\xi)
 \pmod{p^{b^{(3)}}} .
\end{equation}
For $(\row,p,r,m)=((\delta),2,1,1)$ only the constant coefficient
has the smaller modulus $2$ in place of $4$.
For all six rows with $\pd=0$ one may omit $\mathcal T_k$.

Explicitly, the coefficient of $\xi^2$ satisfies, with no exception,
\begin{align*}
 q^2J_2(N+k)\equiv{}&
 (A(k)+ND(k)+N^2J_2(k))\,p^{2(r-1)}J_2(M)\\
 &+q(D(k)+2NJ_2(k))\,p^{r-1}D(M)+q^2J_2(k)A(M)\\
 &-q^2\bigl(W_k(N)\,\bt+W'_k(N)\,\bo+\tfrac12W''_k(N)\,\bz\bigr)
 \pmod{p^{b^{(3)}}} .
\end{align*}
The last line may likewise be omitted for the six rows with $\pd=0$.
\end{corollary}
\begin{proof}
Write $\nabla_j=q^jJ_j(N)-(q/p)^jJ_j(M)$ for $0\le j\le2$.
We first show that all three differences belong to $p^{b^{(3)}}\Zp$,
with the indicated exception.

For $(\alpha)$ use \eqref{eq:dual-central-all} with exponents
$(2,1,1)$, and for $(\gamma)$ use \eqref{eq:dual-gamma-all}.
The coefficient of $T^j$ in each comparison is $p^{j\ell}\nabla_j$,
so $v_p(\nabla_j)\ge3r-v_p(6)-j\ell$. For $(\eta)$ the corresponding
coefficient in \eqref{eq:eta-all-orders} is
$p^{j\ell_p(3m)}\nabla_j$, yielding
$3r-v_p(12)-v_p(5)-j\ell_p(3m)$.
For $(\varepsilon),s_7,s_{10}$ the comparison
\eqref{eq:dual-shift-all} gives
$3r-v_p(12)-v_p(\mathsf n_\row)-j\ell$ with $\mathsf n_\row=8,7,20$, respectively.
For $s_{18}$ use $2r-v_p(54)-j\ell$ from \eqref{eq:dual-18-all}.
At $p=2$ apply \cref{cor:dual-moments} to replace $8,20,54$
in these bounds by $4,10,27$, respectively. Since $j\le2$, each
result suffices for \eqref{eq:third-bounds}.

For $(\zeta)$ the constant and linear comparisons follow from
\eqref{eq:zeta-polynomial-law}, \eqref{eq:zeta-strong-log} and
\eqref{eq:zeta-two-poly}, \eqref{eq:zeta-two}, with exponents
$3r-v_p(12)$ and $3r-v_p(12)-\ell$. For the quadratic coefficient use
\cref{cor:zetasquare-jet}. For $(\delta)$ at odd primes the same
two lower exponents follow from \eqref{eq:delta-signed-poly}
and \eqref{eq:delta-strong-log}. At every prime the quadratic
comparison for $(\delta)$ is \cref{thm:delta-J2}.

For $(\delta)$ at $2$, \eqref{eq:delta-two} gives
$v_2(\nabla_1)\ge g_2(r)+2-\ell\ge b^{(3)}$. If $r\ge2$ then $N,M$
are both even. Hence the signs in \cref{cor:dz-two-scalar} are
positive and the scalar exponent is at least
$\max(2r,3r-2)=g_2(r)+1$. When $r=1$ and $m\ge2$, we have
$b^{(3)}=2-2\ell\le0$, so integrality suffices. Finally $r=m=1$
gives $\nabla_0=A_\delta(2)-A_\delta(1)=9-3=6$.
Thus at $k=0$ the exception is necessary.

To propagate these estimates put $\ell=\ell_p(m)$ as above.
Since $\ell_p(N)=r+\ell$, $\ell_p(N-1)\le r+\ell$ and
$\ell_p(M)=r-1+\ell$, the coefficients of
$\mathcal J(N,q\xi)$, $\mathcal J(N-1,q\xi)$ and
$\mathcal J(M,(q/p)\xi)$ have valuation at least $-2\ell-v_p(2)$
by \cref{cor:D-denominators,lem:third-denominator}.
Since $k<p$, both transfer series at zero have integral coefficients
and $Y\in p^r\Zp[\xi]/(\xi^3)$. In particular
\[
 U_k(Y)-\mathcal J(k,Y)=\sum_{i\ge3}J_i(k)Y^i
 \in p^{3r}\Zp[\xi]/(\xi^3).
\]
The error after replacing $U_k(Y)$ by $\mathcal J(k,Y)$ in
\eqref{eq:third-transfer} therefore has valuation at least
$3r-2\ell-v_p(2)$ coefficientwise. For $\pd=0$ the full preceding
term has the same bound because $\sR(Y)=\pc Y^3$. For the three Cooper
rows we keep $\mathcal T_k$ exactly.
This precision dominates $b^{(3)}$ throughout \eqref{eq:third-bounds}.
In particular $g_2(r)+1=\max(2r,3r-2)\le3r-1$ and
$2r\le3r-1$ for $r\ge1$.

It remains to multiply $\sum_{j=0}^2\nabla_j\xi^j$ by
\[
 \mathcal J(k,Y)=A(k)+ND(k)+N^2J_2(k)
       +q\bigl(D(k)+2NJ_2(k)\bigr)\xi+q^2J_2(k)\xi^2 .
\]
All coefficients are integral and the positive-degree coefficients
are divisible by $q$. Thus even in the exceptional case the product
of $\nabla_0=6$ with either positive-degree coefficient belongs to
$4\Z_2$. This proves \eqref{eq:third-digit}. Extracting $\xi^2$
and using \eqref{eq:third-exact} gives the displayed congruence for $J_2$.
\end{proof}

\begin{proof}[Proof of \cref{thm:C-third}]
Let $p\ge11$ and $1\le3m<p$. Then $\ell=\ell_p(2m)=\ell_p(3m)=0$, and the
integers $4,5,6,7,10,12,27$ are prime to $p$. Hence the exponent
\eqref{eq:third-bounds} is $3r$ for the eight rows with $\lambda=3$ and $2r$ for
$s_{18}$, that is, $b^{(3)}=\lambda r$, and \eqref{eq:third-digit} is
\eqref{eq:third-simple} because
$\mathcal T_k(\xi)=W_k(Y)\sR(Y)\mathcal J(N-1,p^r\xi)$. The term
$\mathcal T_k$ can be omitted for $\pd=0$ by \cref{cor:dual-block}.
\end{proof}

\section{The dyadic scalar normalization for eleven rows}
\label{sec:scalar-eleven-two}

\Cref{thm:H-two} requires the scalar congruence modulo $2^{2r}$, with the
correct sign, for every row. For the eleven rows listed below it follows from
the polynomial congruences of \cref{sec:direct-six,sec:dual-five} when
$r\ge2$, and from two elementary congruences modulo $4$ when $r=1$; the
remaining rows $\rB,\rF,(\delta),(\zeta)$ are covered by
\cref{thm:dyadic-BF,cor:dz-two-scalar}. Consider the eleven rows
\[
 \row\in\{\rA,\rC,\rD,\rE,(\alpha),(\gamma),(\varepsilon),(\eta),
s_7,s_{10},s_{18}\}.
\]
Put $\widetilde A_\row(n)=A_\row(n)$ except that
$\widetilde A_\eta(n)=(-1)^n A_\eta(n)$. The binomial sums used below are the
constant terms of the identifications already proved: by
\cref{prop:direct-identify} at $z=0$, \eqref{eq:dual-level-sum} at $\xi=0$,
and the definition of $P_\eta$ before \cref{lem:dual-eta-paired},
\begin{equation}\label{eq:scalar-sums}
\begin{aligned}
 A_\rA(n)&=\sum_k\binom nk^3,&
 A_\rD(n)&=\sum_k\binom nk^2\binom{n+k}k,\\
 A_\gamma(n)&=\sum_k\binom nk^2\binom{n+k}k^2,&
 A_{s_{10}}(n)&=\sum_k\binom nk^4,\\
 A_{s_7}(n)&=\sum_k\binom nk^2\binom{n+k}k\binom{2k}n,&
 A_\varepsilon(n)&=\sum_k\binom nk^2\binom{2k}n^2,
\end{aligned}
\end{equation}
\begin{equation}\label{eq:scalar-sum-eta}
 A_\eta(n)=\sum_{0\le5k\le n}(-1)^k\binom nk^3
 \left(\binom{4n-5k}{3n}+\binom{4n-5k-1}{3n}\right)\qquad(n\ge1),
\end{equation}
where the sums without indicated range are over $0\le k\le n$ and all
binomial coefficients are the ordinary ones, equal to zero when the lower
entry exceeds the upper one.

\OrigStmt{1}
\begin{proposition}\label{prop:scalar-eleven-two}
For each of these eleven rows and integers $r\ge1$, $m\ge0$,
\[
 \widetilde A_\row(2^rm)\equiv\widetilde A_\row(2^{r-1}m)
 \pmod {2^{2r}} .
\]
\end{proposition}
\begin{proof}
The case $m=0$ is immediate. Let $m\ge1$, $p=2$, $N=2^rm$ and $M=N/2$.

\emph{Step 1: the rows $\rC$, $\rE$, $(\alpha)$, $s_{18}$, for all $r\ge1$.}
For $\rC,\rE,(\alpha)$ the sequence is $\mathsf S_0$ of
\cref{thm:direct-central} with $(a,b,c)=(2,1,0)$, $(1,1,1)$ and $(2,1,1)$,
respectively. In the notation of that theorem $\mu=2,2,3$ and
$\tau=0,0,v_2(6)=1$, so \eqref{eq:central-scal} gives the exponents
$2r$, $2r$ and $3r-1\ge2r$. For $s_{18}$ take the coefficient of $\xi^0$ in
\cref{prop:dual-s18}: by \eqref{eq:dual-level-sum} with $w_{18}=\frac23$ it
is $3\bigl(A_{s_{18}}(N)-A_{s_{18}}(M)\bigr)\in2^{2r}\Z_2$, and $3$ is a
$2$-adic unit.

\emph{Step 2: the rows $\rA$, $\rD$, $(\gamma)$, $s_{10}$, $s_7$,
$(\varepsilon)$, for $r\ge2$.} For the first four rows specialize
\eqref{eq:direct-polynomial-law} to the centres $u_i=v_j=m$ and to
$\mathbf T=\mathbf V=0$, with $(a,b)=(3,0),(2,1),(2,2),(4,0)$. Then
$X_i=Y_j=N$, $X_i/p=Y_j/p=M$, and by \eqref{eq:scalar-sums} the left-hand
side is $A(N)-A(M)$; it lies in $2^{3r-v_2(12)}\Z_2=2^{3r-2}\Z_2$. For $s_7$
and $(\varepsilon)$ the coefficient of $\xi^0$ in \cref{prop:dual-moving},
with $(b,c)=(1,1)$ and $(0,2)$, is $A(N)-A(M)\in2^{3r-2}\Z_2$ by
\eqref{eq:dual-level-sum}. Since $3r-2\ge2r$ for $r\ge2$, this proves the
proposition for these six rows and $r\ge2$.

\emph{Step 3: the row $(\eta)$, a paired comparison.} For $n\ge1$ and
$0\le5k\le n$ write the summand of \eqref{eq:scalar-sum-eta} as
\begin{gather*}
 \mathsf p(n,k)=(-1)^k\binom nk^3\,\beta(n,k),\\
 \beta(n,k)=\binom{4n-5k}{3n}+\binom{4n-5k-1}{3n}
 =\Bigl(1+\frac{n-5k}{4n-5k}\Bigr)\binom{4n-5k}{3n},
\end{gather*}
where $\binom{y-1}z=\frac{y-z}y\binom yz$ was used with $y=4n-5k\ge3n>0$. We
claim that for all $r\ge1$
\begin{equation}\label{eq:scalar-eta}
 A_\eta(N)-A_\eta(M)\in2^{3r-2}\Z_2 .
\end{equation}
If $k$ is odd, then $v_2\binom Nk\ge r$ by \cref{lem:complement-carries}, and
$\mathsf p(N,k)\in2^{3r}\Z_2$. Let $k=2k'$; then $5k\le N$ exactly when
$5k'\le M$, so the even indices of the upper sum correspond to all indices of
the lower sum. Put $s=\min(r,v_2(k))\ge1$. By \eqref{eq:direct-pair} and
\eqref{eq:direct-U}, with $2^s\mid k$ and $N\in2^r\Z$,
\[
 \binom Nk=(-1)^{k'}\binom M{k'}\,\Upsilon_-(N,k),\qquad
 \Upsilon_-(N,k)\in1+2^{r+2s-2}\Z_2 .
\]
The integers $4N-5k$ and $3N$ are divisible by $2^s$, so by
\eqref{eq:direct-Jweak}
\[
 \binom{4N-5k}{3N}=\binom{4M-5k'}{3M}(1+\delta),\qquad
 \delta\in2^{3s-2}\Z_2,
\]
and $(N-5k)/(4N-5k)=(M-5k')/(4M-5k')$. Hence
$\beta(N,k)=\beta(M,k')(1+\delta)$, and since $(-1)^k=1$ and
$((-1)^{k'})^3=(-1)^{k'}$,
\[
 \mathsf p(N,k)=\mathsf p(M,k')\,\Upsilon_-(N,k)^3(1+\delta),\qquad
 \Upsilon_-(N,k)^3(1+\delta)\in1+2^{3s-2}\Z_2,
\]
because $r+2s-2\ge3s-2$. Moreover $\min(r-1,v_2(k'))=s-1$, so
$v_2\binom M{k'}\ge(r-1)-(s-1)=r-s$ by \cref{lem:complement-carries}, and
$\mathsf p(M,k')\in2^{3(r-s)}\Z_2$. Therefore
$\mathsf p(N,2k')-\mathsf p(M,k')\in2^{3(r-s)+3s-2}\Z_2=2^{3r-2}\Z_2$, and
summation proves \eqref{eq:scalar-eta}. For $r\ge2$ both $N$ and $M$ are
even, so $\widetilde A_\eta=A_\eta$ at these indices, and $3r-2\ge2r$. This
proves the proposition for $(\eta)$ and $r\ge2$.

\emph{Step 4: two congruences modulo $4$.} For integers $u\ge v\ge0$ and
$u\ge1$,
\begin{align}
 \binom{2u}{2v}&\equiv\binom uv\pmod4,\notag\\
 \binom{2u-1}{2v}&\equiv(-1)^{v(u+1)}\binom{u-1}{v}\pmod4 .
 \label{eq:scalar-two-step}
\end{align}
For the first, expand $(1+x)^{2u}=\bigl((1+x^2)+2x\bigr)^u
=\sum_i\binom ui(2x)^i(1+x^2)^{u-i}$. The terms with $i\ge2$ vanish modulo
$4$, the term $i=1$ has only odd powers of $x$, and the coefficient of
$x^{2v}$ in the term $i=0$ is $\binom uv$. The same argument shows that the
first congruence also holds for $u=0$ and for $v>u$, both sides being then
$0$ or $1$ simultaneously. For the second,
\[
 \binom{2u-1}{2v}=\prod_{i=1}^{2v}\frac{2u-i}{i}
 =\prod_{i=1}^{2v}\Bigl(1-\frac{2u}i\Bigr),
\]
the number of factors being even. The factors with even $i=2i'$ give
$\prod_{i'=1}^v(1-u/i')=(-1)^v\binom{u-1}v$. For odd $i$ the number $1/i$ is
an odd $2$-adic integer, so $1-2u/i\equiv1-2u\equiv(-1)^u\pmod4$, and there
are $v$ such factors. The product is congruent to
$(-1)^{v+uv}\binom{u-1}v$.

\emph{Step 5: the six rows of Step~2 for $r=1$.} Now $N=2m$ and $M=m$. In
each sum of \eqref{eq:scalar-sums} for
$\rA,\rD,(\gamma),s_{10},s_7,(\varepsilon)$ the summand contains
$\binom{2m}k^2$, which is divisible by $4$ for odd $k$ by
\cref{lem:complement-carries}. For $k=2l$, $0\le l\le m$, every binomial
coefficient of the summand at $(2m,2l)$ has both entries equal to twice the
entries of the corresponding coefficient at $(m,l)$:
\[
 \binom{2m}{2l}\equiv\binom ml,\qquad
 \binom{2m+2l}{2l}\equiv\binom{m+l}l,\qquad
 \binom{4l}{2m}\equiv\binom{2l}m\pmod4,
\]
by the first congruence of \eqref{eq:scalar-two-step}, the third also when
$2l<m$. Multiplying these congruences, the summand at $(2m,2l)$ is congruent
modulo $4$ to the summand at $(m,l)$, and summation over $l$ gives
$A(2m)\equiv A(m)\pmod4$.

\emph{Step 6: the row $(\eta)$ for $r=1$.} We have to show
$A_\eta(2m)\equiv(-1)^mA_\eta(m)\pmod4$. For odd $k$,
$\mathsf p(2m,k)\equiv0\pmod8$. Let $k=2l$ with $5l\le m$, and put
$u=4m-5l$ and $v=3m$, so that $u\ge v\ge1$. By \eqref{eq:scalar-two-step},
\[
 \mathsf p(2m,2l)=\binom{2m}{2l}^3\left(\binom{2u}{2v}+\binom{2u-1}{2v}\right)
 \equiv\binom ml^3\left(\binom uv+(-1)^{v(u+1)}\binom{u-1}v\right)\pmod4,
\]
while $(-1)^m\mathsf p(m,l)=(-1)^{m+l}\binom ml^3
\bigl(\binom uv+\binom{u-1}v\bigr)$. We compare the two right-hand sides in
three cases.
\begin{itemize}
\item $m$ even and $l$ odd. Then $\binom ml=\frac ml\binom{m-1}{l-1}$ is even,
its cube is divisible by $8$, and both expressions vanish modulo $4$.
\item $m$ and $l$ of the same parity. Then $(-1)^{m+l}=1$. If both are even,
$v=3m$ is even; if both are odd, $u=4m-5l$ is odd. In either case
$v(u+1)$ is even and the two expressions coincide.
\item $m$ odd and $l$ even. Then $(-1)^{m+l}=-1$, $u$ is even and $v$ is odd,
so $(-1)^{v(u+1)}=-1$. The difference of the two expressions is
$2\binom ml^3\binom uv$, and $\binom uv=\frac uv\binom{u-1}{v-1}$ is even
because $u$ is even and $v$ is odd. The difference is divisible by $4$.
\end{itemize}
Hence $\mathsf p(2m,2l)\equiv(-1)^m\mathsf p(m,l)\pmod4$ for all $l$, and
summation gives $A_\eta(2m)\equiv(-1)^mA_\eta(m)\pmod4$, that is,
$\widetilde A_\eta(2m)\equiv\widetilde A_\eta(m)\pmod4$.
\end{proof}

\section{Consequences for the two columns and for the prime two}\label{sec:synthesis}
The results of the preceding sections are now assembled. First
\cref{thm:vertical} is deduced row by row, which completes the proof of
\cref{thm:digit-main}; then the sign normalization at the prime two
(\cref{thm:H-two}) and the quadratic terms at the primes two and three are
treated.

\begin{proof}[Proof of \cref{thm:vertical}]
\Cref{tab:vertical-sources} lists, for each row, the exponent $b$ such that
$\Delta_r(m)\in p^{b-\ell}\Zp$ has been proved, and the result that proves it.
The exponents agree with $\lambda r$ for $p\ge5$ and with
\cref{tab:small-primes} for $p=2,3$: recall $v_3(12)=v_3(6)=1$, $v_2(12)=2$ and
$v_2(6)=1$. For $(\delta)$ at $p=2$, $g_2(r)+2=\max(2r+1,3r-1)$ with
$g_2(r)=\max(2r-1,3r-3)$. For $\rB$ at $p=2$ the exponent $2r$ holds except
when $r=1$ and $m\ge3$ is odd, where the valuation is exactly $1-\ell$; the
exponent $2r-1$ holds in all cases.
\begin{table}[ht]
\centering\small
\begin{tabularx}{\linewidth}{@{}llllX@{}}\toprule
Row&$p\ge5$&$p=3$&$p=2$&Source\\\midrule
$\rA$&$3r$&$3r$&$3r-2$&\eqref{eq:DSC-A}\\
$\rD$&$3r$&$3r-1$&$3r-2$&\eqref{eq:DSC-D-self}\\
$(\gamma)$, $s_{10}$&$3r$&$3r-1$&$3r$&\eqref{eq:DSC-gamma-self}, \eqref{eq:DSC-s10-self}\\
$\rC$, $\rE$&$2r$&$2r$&$2r$&\eqref{eq:DSC-C}, \eqref{eq:DSC-E}\\
$s_7$, $(\varepsilon)$, $(\eta)$&$3r$&$3r-1$&$3r-2$&\cref{thm:dual-vertical}\\
$(\alpha)$&$3r$&$3r-1$&$3r-1$&\cref{thm:dual-vertical}\\
$s_{18}$&$2r$&$2r-1$&$2r$&\cref{thm:dual-vertical}\\
$\rB$&$2r$&$2r$&$2r-1$&\cref{cor:vertex-BF} for odd $p$; \cref{cor:vertex-two,cor:dyadic-BF-derivative} for $p=2$\\
$\rF$&$2r$&$2r$&$2r$&\cref{cor:vertex-BF} for odd $p$; \cref{cor:dyadic-BF-derivative} for $p=2$\\
$(\zeta)$&$3r$&$3r-1$&$3r-2$&\eqref{eq:zeta-strong-log} for odd $p$; \eqref{eq:zeta-two} for $p=2$\\
$(\delta)$&$3r$&$3r-1$&$g_2(r)+2$&\eqref{eq:delta-strong-log} for odd $p$; \eqref{eq:delta-two} for $p=2$\\\bottomrule
\end{tabularx}
\caption{The exponents of \cref{thm:vertical} and their sources.}
\label{tab:vertical-sources}
\end{table}
\end{proof}

With \cref{thm:vertical} established, the proof of \cref{thm:digit-main} given
in \cref{sec:propagation} is complete. In particular the two columns have the
common exponent $2r$ for $p\ge5$ and $1\le m<p$. This exponent is sharp already
at $k=0$: by \eqref{eq:bf-leading-character} for row $\rB$, $p=5$ and $m=1$,
the quotients $5^{-2r}(A(N)-A(M))$ and $5^{-2r}\Delta_r(1)$ are congruent to
$3(-1)^{r-1}$ and $6(-1)^{r-1}$ modulo $5$. The loss $\ell$ for $m\ge p$ is
attained by \cref{cor:bf-sharp-all}.
\subsection{The sign in the binary case}
For every row let $\epsilon_\row=-1$ for $\rB,(\delta),(\eta)$ and
$\epsilon_\row=1$ otherwise. Set $\widetilde A_\row(j)=\epsilon_\row^j A_\row(j)$
and $\widetilde D_\row(j)=\epsilon_\row^jD_\row(j)$. The sign convention in the
following result is the one suggested after Theorem~1.1 in
\cite[p.~2 of the corrected author version]{Straub2024}.
\OrigStmt{1}
\begin{theorem}\label{thm:dyadic}
For $r\ge1$, $m\ge0$, all fifteen rows and $k=0,1$,
\[
 \widetilde A_\row(2^rm+k)
 \equiv\bigl(\widetilde A_\row(k)+2^rm\widetilde D_\row(k)\bigr)
       \widetilde A_\row(2^{r-1}m)\pmod{2^{2r}}.
\]
\end{theorem}
\begin{proof}
Let $\epsilon=\epsilon_\row$. Multiplying the recurrence \eqref{eq:typeI} or
\eqref{eq:typeII} at the index $n$ by $\epsilon^{n+1}$ shows that
$\widetilde A$ satisfies the recurrence with parameters
$(\epsilon\pa,\epsilon\pb,\pc,\pd)$: the middle term acquires the factor
$\epsilon$ and the last term the factor $\epsilon^2=1$. The same substitution
in \eqref{eq:Urec} shows that the two responses for the new parameters are
$\epsilon^kU_k(T)$ and $\epsilon^{k-1}W_k(T)$. Hence the logarithmic column of
the new recurrence is $\widetilde D$, and its boundary datum
$\sR(N)\widetilde A(N-1)$ is $\pm\bz$.

For $m=0$ the congruence is an identity. Let $m\ge1$, $N=2^rm$ and $M=N/2$.
We apply \cref{prop:transfer} to the new parameters with $p=2$, $h=2$ and
$\beta=2r$. Hypothesis (a), the congruence
$\widetilde A(N)\equiv\widetilde A(M)\pmod{2^{2r}}$, is
\cref{prop:scalar-eleven-two} for eleven rows, \cref{thm:dyadic-BF} for
$\rB,\rF$ and \cref{cor:dz-two-scalar} for $(\delta),(\zeta)$. Hypothesis (b)
is \cref{lem:preceding}. Since $\min(hr,\beta+r)=2r$ and the boundary term
$W(k)\,\bz$ lies in $2^{2r}\Z_2$, \eqref{eq:transfer-A} is the assertion.
\end{proof}
These three sign changes are forced for the specified positive
normalization if one insists on the scalar congruence for all $r,n$.
For $\rB,(\delta),(\eta)$ the pairs $(A(1),A(2))$ are $(3,9),(3,9),(5,35)$.
In each pair $A(2)-A(1)$ has valuation one at two.
The vertical theorem earlier uses the original derivatives throughout.

\subsection{The logarithmic binary law and the quadratic terms at two and three}
\label{sec:small-block}

Let $p\in\{2,3\}$, $q=p^r$, $r,m\ge1$, $N=qm$, $M=N/p$,
$\ell=\ell_p(m)$ and $0\le k<p$. Define
\[
 \sigma_\row=\begin{cases}\epsilon_\row,&p=2,\\1,&p=3,\end{cases}
 \quad A^*_M=\sigma_\row^M A(M),\qquad D^*_M=\sigma_\row^M(q/p)D(M).
\]
In particular $\sigma_\row^N=1$. We use the original coefficients $A,D,J_2$
at the small index, and the original boundary data $\bz,\bo$ of \cref{thm:digit-main}.

\OrigStmt{2}
\begin{corollary}\label{cor:small-block}
For $p=2$ and all fifteen rows one has
\begin{equation}\label{eq:dyadic-tangent}
 qD(N+k)\equiv (A(k)+ND(k))D^*_M+qD(k)A^*_M
 \pmod {2^{2r-\ell-\mathbf1_{r=1}}}.
\end{equation}
For either prime and all ten rows with $\lambda=3$, set
$h=3r-v_p(12)$ and, as in \cref{sec:main}, $U^{(2)}=A(k)+ND(k)+N^2J_2(k)$. Then
\begin{align}
 A(N+k)&\equiv U^{(2)} A^*_M-W(k)\,\bz\pmod {p^h},
 \label{eq:small-quadratic-A}\\
 qD(N+k)&\equiv U^{(2)} D^*_M+q(D(k)+2NJ_2(k))A^*_M
           -qW(k)\,\bo\pmod {p^{h-\ell}}.
 \label{eq:small-quadratic-D}
\end{align}
For type II with $\pd=0$ the preceding-index terms can be deleted.
For row $\rA$ at $3$, and row $s_{10}$ at $2$, both quadratic formulas
hold with $h=3r$.  For $(\alpha)$ at $2$ they hold with $h=3r-1$.
\end{corollary}

\begin{proof}
We first record the scalar and tangent comparisons at $N$.
For the ten cubic-exponent rows the following results, at degree zero
in the indicated deformations, give
$A(N)-A(M)\in p^{3r-v_p(12)}\Zp$.
\begin{itemize}
\item for $\rA,\rD,(\gamma),s_{10}$ use \eqref{eq:direct-polynomial-law},
and for $s_7,(\varepsilon)$ use \cref{thm:dual-multivar}.
\item for $(\alpha)$ use \eqref{eq:central-scal}, and for $(\eta)$
use \eqref{eq:eta-all-orders}, where $v_p(5)=0$.
\item for $(\delta),(\zeta)$ at $3$ use
\eqref{eq:delta-signed-poly} and \eqref{eq:zeta-polynomial-law}.
At $2$ use \cref{cor:dz-two-scalar} directly in the signed form
$A(N)-A^*_M\in2^{3r-2}\Z_2$.
\end{itemize}
For $(\eta)$ at $2$ the change to $A^*_M$ can affect the comparison
only when $r=1$ and $m$ is odd. In that case $3r-2=1$ and
$2A(M)\in2\Z_2$. This proves $A(N)-A^*_M\in p^h\Zp$ in all ten cases.
The stronger scalar assertions follow from
\cref{thm:power-binomial-self} at degree zero and
\eqref{eq:central-scal} for $(\alpha)$.

By \cref{thm:vertical}, $qD(N)-(q/p)D(M)\in p^{h-\ell}\Zp$,
including the stated improvements. If $\sigma_\row^M=-1$ then $p=2$,
$r=1$, and the only affected cubic-exponent rows are $(\delta),(\eta)$.
Now $h=1$ and $2D(M)\in2^{1-\ell}\Z_2$ by
\cref{cor:D-denominators}, proving the comparison with $D^*_M$.
For \eqref{eq:dyadic-tangent}, at $r=1$ all fifteen rows have the
required $1-\ell$ bound before and after any change of sign, by the
same reasoning.  At $r\ge2$ both indices are even. All rows other
than $\rB,\rF$ have $b_2(\row,r)\ge2r$ in \cref{thm:vertical}.
For $\rB,\rF$ the coefficient of $T$ in \cref{thm:dyadic-BF}, divided
by $2^\ell$, gives the same conclusion. The scalar comparison for
this first-order assertion is \cref{thm:dyadic} at $k=0$.

In \eqref{eq:trA}--\eqref{eq:trD} all functions are taken
in the original signs. Since $k<p$, \cref{lem:tail} with three Taylor terms gives
\[
 U_k(N)\equiv U^{(2)},\qquad qU_k'(N)\equiv q(D(k)+2NJ_2(k))
 \pmod {p^{3r}}.
\]
Also $W_k(N)-W(k)\in p^r\Zp$ and $W'_k(N)\in\Zp$.
By \cref{lem:preceding}, replacing $W_k(N)$ by $W(k)$ costs errors
in $p^{3r}\Zp$ against $\bz$ and $p^{3r-\ell}\Zp$ against $q\bo$.
The remaining term $qW'_k(N)\,\bz$ belongs to $p^{3r}\Zp$.
Since $A^*_M$ is integral and $v_p(D^*_M)\ge-\ell$, the two root
substitutions just proved yield \eqref{eq:small-quadratic-A}
and \eqref{eq:small-quadratic-D}.  The stronger bounds of
\cref{lem:preceding} justify deletion for $e=3,\pd=0$.
Truncation at degree one instead and deletion of both preceding-index
terms at precision $2r-\ell$ yield \eqref{eq:dyadic-tangent}, with
the stated loss at $r=1$ from the root substitution.  Its loss is
necessary since in row $\rA$, $D(1)=3$ and $D(2)=33/2$, so
$v_2(2D(2)-D(1))=1$.

Equivalently, multiply each binary formula by $\epsilon_\row^k$ to use
the signed sequence throughout. The signed $W_k(T)$ is
$\epsilon_\row^{k-1}W_k(T)$ by its two initial data and its recurrence.
The signed boundary data are $\epsilon_\row^{N-1}\bz,\epsilon_\row^{N-1}\bo$,
so each product has factor $\epsilon_\row^{N+k-2}=\epsilon_\row^k$.
This explains why no additional sign appears at the preceding index.
\end{proof}

\section{Linear digit schemes and their exact dimensions at third precision}
\label{sec:digmin}
The digit formulas of \cref{thm:digit-main} express $A(pn+k)$ modulo $p^2$ and
$p^3$ through finitely many sequences evaluated at $n$. The least number of
sequences needed, in the sense of linear representations, is determined here
for every row and every prime; this proves \cref{thm:G-dimension}. The
constructions of \cite{Beukers2022} produce linear representations and hence
upper bounds, and a description with two coordinates modulo $p^2$ was noted
in \cite[Section~1]{Straub2024}. The statements below give the exact minimum.
The lower bounds require the module generated by the digit sections of $A$
over $\Z/p^{a_0}\Z$ together with its torsion: reducing all states modulo $p$
would remove exactly the coordinates whose necessity is in question.

\subsection{Linear schemes and the two statements}
This subsection fixes the notion of dimension, states the two results, and
records the two inputs from the earlier sections that are used throughout:
the Lucas property and the transfer to second order.

For a prime $p$ and an integer $a_0\ge1$ put $\mathcal O=\Z/p^{a_0}\Z$. A
\emph{linear scheme of dimension $d$} for $A$ modulo $p^{a_0}$ consists of
vectors $\mathbf s(n)\in\mathcal O^d$ for $n\ge0$, matrices
$\mathbf M_k\in\mathcal O^{d\times d}$ for $0\le k<p$, and a row vector
$\mathbf o\in\mathcal O^{1\times d}$ such that, for all $n\ge0$ and
$0\le k<p$,
\begin{equation}\label{dg:scheme-def}
 \mathbf s(pn+k)=\mathbf M_k\,\mathbf s(n),\qquad
 A(n)\equiv\mathbf o\,\mathbf s(n)\pmod{p^{a_0}} .
\end{equation}
In particular $\mathbf M_0\mathbf s(0)=\mathbf s(0)$, and for
$n=\sum_{i=0}^{c}n_ip^i$ with digits $0\le n_i<p$, induction on the number of
digits gives
$A(n)\equiv\mathbf o\,\mathbf M_{n_0}\mathbf M_{n_1}\cdots\mathbf M_{n_c}\,\mathbf s(0)$.
The component sequences of $\mathbf s$ may be linearly dependent and the
output $\mathbf o$ is arbitrary. The \emph{minimal dimension} of $A$ modulo
$p^{a_0}$ is the least $d$ for which such a scheme exists.

\OrigStmt{1}
\begin{theorem}[Minimal dimensions modulo prime cubes]\label{thm:digmin}
The minimal dimension of $A$ modulo $p^3$ is as follows.
\begin{enumerate}[label=\textup{(\roman*)}]
\item For $p\ge5$ it is $4$ for the six type~I rows and for the three Cooper
rows $s_7,s_{10},s_{18}$, and $3$ for the six type~II rows with $\pd=0$, with
precisely the following exceptions.
\[
\begin{array}{c|l|c}
p&\text{row}&\text{minimal dimension}\\ \hline
5&\rC&3\\
5&\rD,\ (\eta),\ s_{10}&2\\
7&s_7&3
\end{array}
\]
\item For $p=3$ it is $2$ for $\rA,\rB,(\delta),(\zeta),(\eta),s_7$ and $3$
for the other nine rows.
\item For $p=2$ it is $1$ for $\rE,(\alpha),s_{10},s_{18}$, it is $3$ for
$\rB,\rD$, and it is $2$ for the other nine rows.
\end{enumerate}
\end{theorem}

\InsStmt
\begin{proposition}[Minimal dimensions at precision two]\label{prop:digmin-two}
\leavevmode
\begin{enumerate}[label=\textup{(\roman*)}]
\item For an odd prime $p$ the minimal dimension of $A$ modulo $p^2$ is $1$ if
$D(k)\equiv0\pmod p$ for all $0\le k<p$, or if $A(i)\equiv0\pmod p$ for all
$1\le i<p$; otherwise it is $2$.
\item Consequently it is $2$ for all fifteen rows when $p\ge7$; for $p=5$ it
is $1$ for $\rD$ and $(\eta)$ and $2$ for the other thirteen rows; for $p=3$
it is $2$ for $\rD,\rE,(\varepsilon),s_{10}$ and $1$ for the other eleven
rows.
\item The minimal dimension modulo $4$ is $2$ for
$\rB,\rD,(\delta),(\eta)$ and $1$ for the other eleven rows.
\end{enumerate}
\end{proposition}

\Cref{thm:digmin} is proved in
\crefrange{sec:dg-modules}{sec:dg-binary},
and \cref{prop:digmin-two} in \cref{sec:dg-two}. For $p\ge5$ the upper bound
is an explicit scheme: besides the three coordinates $A(n)$, $pnA(n)$,
$p^2n^2A(n)$ coming from the jets, the correction of the root $A(pn)$ and the
term at the preceding index $pn-1$ are both multiples of one sequence
$p^2\mathfrak f(n)A(n-1)$, also for the Cooper rows. The lower bounds are
computations with finite modules in which the torsion is kept.

Two properties of the rows are used repeatedly. The first is the \emph{Lucas
property} \cite[Theorem~3.1]{MalikStraub2016}: for every row and every prime,
\begin{equation}\label{dg:lucas}
 A(pn+k)\equiv A(n)\,A(k)\pmod p\qquad(n\ge0,\ 0\le k<p),
\end{equation}
so that $A(pn-1)\equiv A(n-1)A(p-1)\pmod p$ for $n\ge1$. For binomial
coefficients, Lucas' theorem states
$\binom{pu+i}{pv+j}\equiv\binom uv\binom ij\pmod p$ for $u,v\ge0$ and
$0\le i,j<p$; it follows from
$(1+x)^{pu+i}\equiv(1+x^p)^u(1+x)^i\pmod p$ by comparing the coefficients of
$x^{pv+j}$, since $x^j$ is the only power of $x$ from the last factor that
can contribute. Throughout this section $\binom uv=0$ unless $0\le v\le u$.
The second property is the transfer to second order.

\InsStmt
\begin{lemma}[Second-order propagation]\label{lem:dg-second}
For every row, every prime $p$, every $0\le k<p$ and every $n\ge0$, the jets
$A(k),D(k),J_2(k)$ and $W(k)$ are $p$-adic integers,
$\sR(pn)A(pn-1)\in p^2\Z$, and
\begin{equation}\label{dg:second}
 A(pn+k)\equiv\bigl(A(k)+pn\,D(k)+p^2n^2J_2(k)\bigr)A(pn)
 -W(k)\,\sR(pn)\,A(pn-1)\pmod{p^3}.
\end{equation}
\end{lemma}
\begin{proof}
By \eqref{eq:Urec} and induction on $k$, the products
$U_k(T)\prod_{i=1}^k(i+T)^e$ and $W_k(T)\prod_{i=1}^k(i+T)^e$ are polynomials
with integer coefficients. For $k<p$ the constant term $(k!)^e$ of the
denominator is prime to $p$, so $U_k,W_k\in\Zp[[T]]$; hence
$J_j(k)\in\Zp$ for all $j$ and $W(k)=W_k(0)\in\Zp$. Moreover, for
$x\in p\Zp$ the denominator is a unit at $T=x$ and the value of the rational
function is the sum of its Taylor series. Therefore
\[
 U_k(pn)\equiv A(k)+pn\,D(k)+p^2n^2J_2(k)\pmod{p^3},\qquad
 W_k(pn)\equiv W(k)\pmod p .
\]
The cocycle identity \eqref{eq:cocycle} at $N=pn$ and $T=0$ reads
$A(pn+k)=U_k(pn)A(pn)-W_k(pn)\sR(pn)A(pn-1)$. For $n\ge1$ the number
$\sR(pn)A(pn-1)$ is the boundary datum $\bz$ at $N=pn$, which lies in
$p^2\Zp$ by \cref{lem:preceding} with $r=1$; for $n=0$ it is $0$ because
$\sR(0)=0$. Inserting the two congruences gives \eqref{dg:second}.
\end{proof}

We also use the first-level congruence \eqref{eq:straub-GL}, valid for all
odd primes and all rows:
$A(pn+k)\equiv(A(k)+pnD(k))A(n)\pmod{p^2}$ for $0\le k<p$.

\subsection{Generators of finite modules and the module of sections}
\label{sec:dg-modules}
The minimal dimension is the minimal number of generators of the module
spanned by the digit sections of the sequence. Torsion elements of this
module contribute to it, and the number of generators is read off from a
diagonal form in which the pivots divisible by $p$ are kept.

Let $\mathcal O=\Z/p^{a_0}\Z$. Every nonzero element of $\mathcal O$ is
$p^v\epsilon$ with a unit $\epsilon$ and a unique $0\le v<a_0$, its
\emph{valuation}. For a finitely generated $\mathcal O$-module $\mathfrak M$
let $\operatorname{gen}(\mathfrak M)$ be its least number of generators, and
put $\mathfrak M[p]=\{x\in\mathfrak M:px=0\}$.

\InsStmt
\begin{lemma}[Diagonal forms]\label{lem:dg-modules}
\leavevmode
\begin{enumerate}[label=\textup{(\roman*)}]
\item For every matrix $X$ over $\mathcal O$ there are invertible matrices
$P,Q$ such that $PXQ$ is diagonal with diagonal entries
$p^{v_1},\ldots,p^{v_g},0,\ldots,0$, where $0\le v_1\le\cdots\le v_g<a_0$.
The numbers $v_i$ are the \emph{pivot valuations} of $X$. The module spanned
by the rows of $X$ is isomorphic to
$\bigoplus_{i=1}^g\mathcal O/(p^{a_0-v_i})$.
\item Every finitely generated $\mathcal O$-module $\mathfrak M$ is isomorphic
to $\bigoplus_{i=1}^g\mathcal O/(p^{b_i})$ with $1\le b_i\le a_0$, and
\[
 \operatorname{gen}(\mathfrak M)=g=\dim_{\Fp}\mathfrak M/p\mathfrak M
 =\dim_{\Fp}\mathfrak M[p].
\]
In particular the row module of $X$ needs exactly as many generators as $X$
has pivots, including the pivots divisible by $p$.
\item If $\mathfrak M'$ is a submodule or a quotient of $\mathfrak M$, then
$\operatorname{gen}(\mathfrak M')\le\operatorname{gen}(\mathfrak M)$, and
$\operatorname{gen}(\mathfrak M_1\oplus\mathfrak M_2)
=\operatorname{gen}(\mathfrak M_1)+\operatorname{gen}(\mathfrak M_2)$.
\end{enumerate}
\end{lemma}
\begin{proof}
(i) Let $X\ne0$. Choose a nonzero entry of least valuation $v$, bring it to
the position $(1,1)$ by permuting rows and columns, and multiply the first
row by the inverse of its unit part, so that the entry becomes $p^v$. Every
entry of the first row and of the first column is a multiple of $p^v$, by the
choice of $v$; subtracting multiples of the first row from the other rows,
and of the first column from the other columns, clears them. The remaining
block consists of combinations of entries of valuation at least $v$. Iterate
on this block until it is zero. All operations are invertible, so the result
is $PXQ$ with $P,Q$ invertible, and the valuations are recorded in increasing
order. The row module of $PXQ$ is the image of the row module of $X$ under
the automorphism $y\mapsto yQ$ of the free module, because $P$ only changes
the generators. The row module of the diagonal matrix is
$\bigoplus_ip^{v_i}\mathcal O$, and $p^{v}\mathcal O\cong\mathcal O/(p^{a_0-v})$.

(ii) The module $\mathfrak M$ is finite. Choose generators $x_1,\ldots,x_c$;
the relations among them form a submodule of $\mathcal O^c$, which is finite,
hence spanned by the rows of a matrix $X$ with $c$ columns, and
$\mathfrak M\cong\mathcal O^c/(\text{rows of }X)$. With $P,Q$ as in (i) and
the change of basis $Q$ of $\mathcal O^c$, the quotient is
$\bigoplus_{i\le c}\mathcal O/(d_i)$, where $d_i$ are the diagonal entries of
$PXQ$, completed by zeros. Omitting the summands with $d_i$ a unit gives the
decomposition, with $b_i=v_i$ if $d_i=p^{v_i}$, $v_i\ge1$, and $b_i=a_0$ if
$d_i=0$. For a summand, $(\mathcal O/(p^b))/p\cong\Fp$ and
$(\mathcal O/(p^b))[p]=p^{b-1}\mathcal O/(p^b)\cong\Fp$. Hence both dimensions
are $g$. The $g$ cyclic generators generate $\mathfrak M$, and any set of
generators maps onto a spanning set of the $\Fp$-vector space
$\mathfrak M/p\mathfrak M$, so it has at least $g$ elements. The last
assertion follows from (i), since $a_0-v_i\ge1$.

(iii) If $\mathfrak M'\subset\mathfrak M$, then
$\mathfrak M'[p]\subset\mathfrak M[p]$, and (ii) gives the inequality. The
images of generators of $\mathfrak M$ generate a quotient. For a direct sum,
$(\mathfrak M_1\oplus\mathfrak M_2)/p
=\mathfrak M_1/p\oplus\mathfrak M_2/p$.
\end{proof}

For a sequence $g:\Z_{\ge0}\to\mathcal O$ and $0\le k<p$ define the
\emph{section} $\mathfrak d_kg$ by $(\mathfrak d_kg)(n)=g(pn+k)$. Thus
$(\mathfrak d_{i_1}\cdots\mathfrak d_{i_l}A)(n)=A(p^ln+c)$ with
$c=i_l+pi_{l-1}+\cdots+p^{l-1}i_1$, and every sequence $n\mapsto A(p^ln+c)$
with $0\le c<p^l$ arises in this way. Let $\mathfrak K$ be the
$\mathcal O$-module of sequences spanned by $A$ modulo $p^{a_0}$ and all its
iterated sections.

\InsStmt
\begin{proposition}\label{prop:dg-mu}
A linear scheme of dimension $d$ for $A$ modulo $p^{a_0}$ exists if and only
if $\mathfrak K$ is generated by $d$ elements. Hence, when $\mathfrak K$ is
finitely generated,
\begin{equation}\label{dg:mu}
 \min\{d:\text{a linear scheme of dimension }d\text{ exists}\}
 =\operatorname{gen}(\mathfrak K).
\end{equation}
Moreover, if a scheme of dimension $d$ exists, then for all
$g_1,\ldots,g_a\in\mathfrak K$ and all $n_1,\ldots,n_b\ge0$ the matrix
$(g_i(n_j))_{i,j}$ has at most $d$ pivots.
\end{proposition}
\begin{proof}
Let $(\mathbf s,\mathbf M_k,\mathbf o)$ be a scheme of dimension $d$ and let
$\mathfrak S$ be the module spanned by the $d$ component sequences
$\mathbf s_1,\ldots,\mathbf s_d$. By \eqref{dg:scheme-def},
$A=\sum_i\mathbf o_i\mathbf s_i\in\mathfrak S$ and
$\mathfrak d_k\mathbf s_i=\sum_j(\mathbf M_k)_{ij}\mathbf s_j\in\mathfrak S$, so
$\mathfrak S$ is stable under all sections and contains $\mathfrak K$. By
\cref{lem:dg-modules}(iii),
$\operatorname{gen}(\mathfrak K)\le\operatorname{gen}(\mathfrak S)\le d$.
Conversely, let $\mathbf s_1,\ldots,\mathbf s_d$ generate $\mathfrak K$. Each
$\mathfrak d_k\mathbf s_i$ lies in $\mathfrak K$, since $\mathfrak K$ is
stable under sections; writing it as a combination
$\sum_j(\mathbf M_k)_{ij}\mathbf s_j$ defines the row $i$ of $\mathbf M_k$,
and writing $A=\sum_i\mathbf o_i\mathbf s_i$ defines $\mathbf o$. Then
\eqref{dg:scheme-def} holds. For the last assertion, the row module of
$(g_i(n_j))$ is the image of the submodule of $\mathfrak K$ spanned by the
$g_i$ under the evaluation map $g\mapsto(g(n_j))_j$; by
\cref{lem:dg-modules}(iii) it needs at most
$\operatorname{gen}(\mathfrak K)\le d$ generators, and by
\cref{lem:dg-modules}(ii) this number is the number of pivots.
\end{proof}

\subsection{The root and the preceding value in the Cooper rows}
\label{sec:dg-cooper}
For the Cooper rows the correction of the root $A(pn)$ modulo $p^3$ and the
value at the preceding index $pn-1$ modulo $p^2$ are computed from the
binomial sums. In both cases the result is an explicit polynomial in $n$
times $A(n-1)$.

In this subsection $p\ge5$ and $\bar p=(p-1)/2$. Recall
$\cb(j)=\binom{2j}j$ and, from \cref{sec:dual-five},
\[
 \mathfrak J_{18}(n,k)=(-1)^k\binom nk\cb(k)\cb(n-k),\qquad
 \mathfrak W_1(n,i)=\binom{2n-i}n .
\]
We use the binomial sums of
\cite[eqs.~(1.6)--(1.7), p.~504]{OsburnSahuStraub2016} and
\cite[eqs.~(3), (16), pp.~1 and 3 of the author copy]{Cooper2012}:
\begin{align}
 s_7(n)&=\sum_{k=0}^n\binom nk^2\binom{n+k}{k}\binom{2k}{n},
 \qquad s_{10}(n)=\sum_{k=0}^n\binom nk^4,\label{dg:short}\\
 s_{18}(n)&=\sum_{k=0}^{n}\mathfrak J_{18}(n,k)\,\mathfrak W_{18}(n,k),
 \qquad
 \mathfrak W_{18}(n,k)=\mathfrak W_1(n,3k+1)+\mathfrak W_1(n,3k).\label{dg:long}
\end{align}
In \eqref{dg:long} the terms with $3k>n$ vanish, because then
$2n-3k<n$; the sum is therefore the sum over $0\le3k\le n$ of the references.
Put
\[
 \upsilon_p=\sum_{1\le i<p/3}\frac1{i^2}\in\Fp ,
\]
and recall that $\chi_{-3}(p)=1$ if $p\equiv1\pmod3$ and $\chi_{-3}(p)=-1$ if
$p\equiv2\pmod3$.

\OrigStmt{2}
\begin{lemma}[The root of $s_{18}$]\label{lem:dgroot}
Let $p\ge5$. For every $n\ge0$, with $s_{18}(-1)=0$,
\[
 s_{18}(pn)\equiv s_{18}(n)+
 \tfrac43\,p^2\,\upsilon_p\,n(4n-1)\,s_{18}(n-1)\pmod{p^3}.
\]
\end{lemma}
\begin{proof}
For $n=0$ both sides are $1$. Let $n\ge1$. We split the sum
\eqref{dg:long} for $s_{18}(pn)$ according to the residue of $k$ modulo $p$.

\emph{Step 1: the terms with $k=pj$, $0\le j\le n$.} By
\eqref{eq:JL-general}, $\binom{pa}{pb}=\binom ab(1+p^3c)$ with $c\in\Zp$ for
all $0\le b\le a$, the quotient being $1$ when $b\in\{0,a\}$. Applied to the
three factors of $\mathfrak J_{18}$, with $(-1)^{pj}=(-1)^j$, this gives
$\mathfrak J_{18}(pn,pj)=\mathfrak J_{18}(n,j)(1+p^3c)$. Let $d=2n-3j$. If
$d<n$ then $\mathfrak W_{18}(pn,pj)=0=\mathfrak W_{18}(n,j)$. Let $d\ge n$.
Then $\mathfrak W_1(pn,3pj)=\binom{pd}{pn}=\binom dn(1+p^3c)$, and
\begin{align*}
 \mathfrak W_1(pn,3pj+1)&=\binom{pd-1}{pn}=\binom{pd}{pn}-\binom{pd-1}{pn-1}
 =\Bigl(1-\frac nd\Bigr)\binom{pd}{pn}\\
 &=\frac{d-n}d\binom dn(1+p^3c)=\binom{d-1}n(1+p^3c),
\end{align*}
with the same $c$; here $d$ need not be prime to $p$, and no division by $d$
remains, since $\frac{d-n}d\binom dn=\binom{d-1}n$ is an integer. Hence the
terms with $p\mid k$ contribute
$\sum_j\mathfrak J_{18}(n,j)\mathfrak W_{18}(n,j)=s_{18}(n)$ modulo $p^3$.

\emph{Step 2: two congruences for central binomial coefficients.} For
$1\le i\le\bar p$ and an integer $c\ge1$,
\begin{equation}\label{dg:carry}
 \cb(pc+i)\equiv \cb(c)\cb(i)\pmod p,\qquad
 \frac{\cb(pc-i)}p\equiv-\frac{c\,\cb(c)}{i\,\cb(i)}\pmod p.
\end{equation}
The first congruence, which holds also for $c=0$, is Lucas' theorem for
$\binom{p\cdot2c+2i}{pc+i}$, because $2i<p$. For the second,
\[
 \cb(pc-i)=\cb(pc)\,\frac{\prod_{a=0}^{i-1}(pc-a)^2}
                          {\prod_{a=0}^{2i-1}(2pc-a)},
\]
by $\cb(m-i)/\cb(m)=\bigl(m!/(m-i)!\bigr)^2\big/\bigl((2m)!/(2m-2i)!\bigr)$.
The factors with $a=0$ give $(pc)^2/(2pc)=pc/2$. The remaining factors are
units, since $2i-1<p$, and their quotient is congruent modulo $p$ to
$(i-1)!^2/\bigl(-(2i-1)!\bigr)=-2/(i\,\cb(i))$, because
$i\,\cb(i)=2\,(2i-1)!/(i-1)!^2$. With $\cb(pc)\equiv\cb(c)\pmod p$ this gives
the second congruence.

\emph{Step 3: the terms with $p\nmid k$.} Every such $k$ in $[0,pn]$ is
uniquely $k=pj+i$ or $k=p(j+1)-i$ with $0\le j<n$ and $1\le i\le\bar p$. Fix
$j$ and $i$ and put $n_1=n-j\ge1$ and $d=2n-3j$. From
$\binom{pn}k=\frac{pn}k\binom{pn-1}{k-1}$, Lucas' theorem and
$\binom{p-1}{c}\equiv(-1)^c\pmod p$,
\begin{align*}
 \frac1p\binom{pn}{pj+i}&\equiv\frac ni\,(-1)^{i-1}\binom{n-1}j
 =\frac{(-1)^{i-1}n_1}i\binom nj,\\
 \frac1p\binom{pn}{p(j+1)-i}&\equiv\frac n{-i}\,(-1)^{p-i-1}\binom{n-1}j
 =\frac{(-1)^{i-1}(j+1)}i\binom n{j+1}\pmod p,
\end{align*}
where $n\binom{n-1}j=n_1\binom nj=(j+1)\binom n{j+1}$ and $p-i-1\equiv i\pmod2$.
Combining with \eqref{dg:carry}: for $k=pj+i$ we have $(-1)^k=(-1)^{j+i}$,
$\cb(k)\equiv\cb(j)\cb(i)$ and $\cb(pn-k)=\cb(pn_1-i)$; for $k=p(j+1)-i$ we
have $(-1)^k=(-1)^{j+1+i}$, $\cb(k)=\cb(p(j+1)-i)$ and
$\cb(pn-k)=\cb(p(n_1-1)+i)\equiv\cb(n_1-1)\cb(i)$. The signs combine to
$(-1)^j$ and $(-1)^{j+1}$, respectively, and
\begin{equation}\label{dg:J18-pair}
 \frac{\mathfrak J_{18}(pn,pj+i)}{p^2}\equiv\frac{n_1^2}{i^2}\,\mathfrak J_{18}(n,j),
 \qquad
 \frac{\mathfrak J_{18}(pn,p(j+1)-i)}{p^2}\equiv\frac{(j+1)^2}{i^2}\,
 \mathfrak J_{18}(n,j+1)\pmod p.
\end{equation}
Thus only the values of $\mathfrak W_{18}$ modulo $p$ are needed.

\emph{Step 4: the factors $\mathfrak W_{18}$ modulo $p$.} For an integer
$m\ge0$, Lucas' theorem gives $\binom m{pn}\equiv\binom{\lfloor m/p\rfloor}n$.
For $k=pj+i$ the upper entries of the two binomial coefficients of
$\mathfrak W_{18}(pn,k)$ are $pd-3i-1$ and $pd-3i$, and for $k=p(j+1)-i$
they are $p(d-3)+3i-1$ and $p(d-3)+3i$. Since $1\le i\le\bar p$ we have
$0<3i<2p$ and $p\nmid3i$. If $3i<p$, then
\[
 \Bigl\lfloor\frac{pd-3i-1}p\Bigr\rfloor=\Bigl\lfloor\frac{pd-3i}p\Bigr\rfloor=d-1,
 \qquad
 \Bigl\lfloor\frac{p(d-3)+3i-1}p\Bigr\rfloor
 =\Bigl\lfloor\frac{p(d-3)+3i}p\Bigr\rfloor=d-3,
\]
and if $3i>p$ all four quotients are $d-2$. Hence, modulo $p$,
\begin{equation}\label{dg:W18-pair}
 \bigl(\mathfrak W_{18}(pn,pj+i),\ \mathfrak W_{18}(pn,p(j+1)-i)\bigr)\equiv
 \begin{cases}
 \bigl(2\binom{d-1}n,\ 2\binom{d-3}n\bigr),&3i<p,\\[3pt]
 \bigl(2\binom{d-2}n,\ 2\binom{d-2}n\bigr),&3i>p .
 \end{cases}
\end{equation}
When an upper entry is negative the binomial coefficient is $0$ by
convention, and so is the right-hand side, the corresponding quotient being
smaller than $n$.

\emph{Step 5: summation over $i$.} Inversion permutes the nonzero residues,
so $\sum_{i=1}^{p-1}i^{-2}\equiv\sum_{i=1}^{p-1}i^2=p(p-1)(2p-1)/6\equiv0\pmod p$
for $p\ge5$; pairing $i$ with $p-i$ gives
$\sum_{i=1}^{\bar p}i^{-2}\equiv0$, hence
$\sum_{p/3<i\le\bar p}i^{-2}\equiv-\upsilon_p$. By \eqref{dg:J18-pair},
\eqref{dg:W18-pair} and Pascal's rule, the terms of $s_{18}(pn)$ with
$pj<k<p(j+1)$ sum, after division by $p^2$, to
\begin{align*}
 &2\upsilon_p\Bigl[n_1^2\,\mathfrak J_{18}(n,j)
 \Bigl(\binom{d-1}n-\binom{d-2}n\Bigr)
 +(j+1)^2\,\mathfrak J_{18}(n,j+1)
 \Bigl(\binom{d-3}n-\binom{d-2}n\Bigr)\Bigr]\\
 &\qquad=2\upsilon_p\Bigl[n_1^2\,\mathfrak J_{18}(n,j)\binom{d-2}{n-1}
 -(j+1)^2\,\mathfrak J_{18}(n,j+1)\binom{d-3}{n-1}\Bigr]\pmod p .
\end{align*}
If $d<2$ all four binomial coefficients vanish, since $n\ge1$.

\emph{Step 6: reduction to $s_{18}(n-1)$.} From
$\cb(c)/\cb(c-1)=2(2c-1)/c$ and $\binom nj/\binom{n-1}j=n/n_1$,
$\binom n{j+1}/\binom{n-1}j=n/(j+1)$,
\[
 n_1^2\,\mathfrak J_{18}(n,j)=2n(2n_1-1)\,\mathfrak J_{18}(n-1,j),\qquad
 -(j+1)^2\,\mathfrak J_{18}(n,j+1)=2n(2j+1)\,\mathfrak J_{18}(n-1,j),
\]
as identities between integers. Put $\beta_1=\binom{d-2}{n-1}$ and
$\beta_2=\binom{d-3}{n-1}$. Then
\[
 3\bigl((2n_1-1)\beta_1+(2j+1)\beta_2\bigr)-(4n-1)(\beta_1+\beta_2)
 =2\bigl((n-3j-1)\beta_1-(d-2)\beta_2\bigr)=0 ,
\]
because $3(2n_1-1)-(4n-1)=2(n-3j-1)$, $3(2j+1)-(4n-1)=-2(d-2)$, and
$(d-2-(n-1))\binom{d-2}{n-1}=(d-2)\binom{d-3}{n-1}$, both sides of the last
identity being $0$ when $d=2$. This is an identity over the integers. Hence
the contribution of Step~5 is
\[
 \tfrac43\,\upsilon_p\,n(4n-1)\,\mathfrak J_{18}(n-1,j)\,(\beta_1+\beta_2),
 \qquad
 \beta_1+\beta_2=\mathfrak W_{18}(n-1,j).
\]
Summing over $0\le j\le n-1$ gives
$\tfrac43\upsilon_pn(4n-1)s_{18}(n-1)$ by \eqref{dg:long}. Together with
Step~1 this proves the lemma.
\end{proof}

\OrigStmt{3}
\begin{lemma}[The three boundary polynomials]\label{lem:dgbound}
Let $p\ge5$. For every $n\ge1$,
\begin{equation}\label{dg:bound}
\begin{aligned}
 s_7(pn-1)&\equiv p\,(1-3n)\,s_7(n-1),\qquad
 s_{10}(pn-1)\equiv p\,(1-4n)\,s_{10}(n-1),\\
 s_{18}(pn-1)&\equiv p\,\chi_{-3}(p)\,(1-4n)\,s_{18}(n-1)\pmod{p^2}.
\end{aligned}
\end{equation}
\end{lemma}
\begin{proof}
\emph{Step 1: reduction to $n=1,2$.} Let $A$ be one of the three sequences
and suppose that $A(p-1)\equiv p\,c\,(1-g)$ and
$A(2p-1)\equiv p\,c\,(1-2g)A(1)$ modulo $p^2$ for some $c,g\in\Zp$. Then
\eqref{dg:bound} holds for all $n$ with the factor $c\,(1-gn)$. Indeed,
\eqref{eq:straub-GL} at the index $p(n-1)+(p-1)$ gives
\[
 \frac{A(pn-1)}p\equiv\Bigl(\frac{A(p-1)}p+(n-1)D(p-1)\Bigr)A(n-1)\pmod p,
\]
where $D(p-1)\in\Zp$ by \cref{lem:dg-second}. The bracket is an affine
function of $n$ modulo $p$. At $n=1$ it is $c(1-g)$, and at $n=2$ it is
$c(1-2g)$, because $A(1)\in\{4,2,6\}$ is prime to $p$. Two affine functions
that agree at two points distinct modulo $p$ coincide.

\emph{Step 2: $s_7$.} Let $m=pn-1$ and write $k=pj+i$ with $0\le j<n$,
$0\le i<p$. By Lucas' theorem,
$\binom mk\equiv\binom{n-1}j\binom{p-1}i\equiv(-1)^i\binom{n-1}j$, so
$\binom mk^2\equiv\binom{n-1}j^2\pmod p$. For $i=0$,
$\binom{m+k}k=\binom{p(n+j-1)+p-1}{pj}\equiv\binom{n+j-1}j\pmod p$ and
\[
 \binom{2pj}{pn-1}=\frac{pn}{2pj-pn+1}\binom{2pj}{pn}
 \equiv pn\binom{2j}n\pmod{p^2}.
\]
For $i\ge1$,
\[
 \binom{pn-1+k}k=\frac{pn}k\binom{pn-1+k}{k-1}
 \equiv\frac{pn}i\binom{n+j}j\pmod{p^2},
\]
by Lucas' theorem for $\binom{p(n+j)+i-1}{pj+i-1}$, and $\binom{2k}{pn-1}$ is
needed modulo $p$ only. The lower entry has the last digit $p-1$. If $2i<p$
the upper entry $2k=p\cdot2j+2i$ has the last digit $2i$, and if $2i>p$ it
has the last digit $2i-p\le p-2$. Hence $\binom{2k}{pn-1}\equiv0$ unless
$2i=p-1$, in which case it is $\binom{2j}{n-1}$ and $1/i\equiv-2$.
Therefore
\[
 \frac{s_7(pn-1)}p\equiv n\sum_{j=0}^{n-1}\binom{n-1}j^2
 \left[\binom{n+j-1}j\binom{2j}n-
 2\binom{n+j}j\binom{2j}{n-1}\right]\pmod p.
\]
For $n=1$ the sum is $0-2=-2$. For $n=2$ the term $j=0$ vanishes and the term
$j=1$ is $2-12=-10$, so the right-hand side is $-20$. Since $s_7(1)=4$, these
are $p(1-3)$ and $p(1-6)s_7(1)$, and Step~1 applies with $(c,g)=(1,3)$.

\emph{Step 3: $s_{10}$.} For $0\le j<n$ and $0\le i<p$,
\[
 \binom{pn-1}{pj+i}=\binom{pn-1}{pj}\prod_{a=1}^i\frac{pn-pj-a}{pj+a}
 =(-1)^i\binom{pn-1}{pj}\prod_{a=1}^i\Bigl(1-\frac{pn}{pj+a}\Bigr).
\]
With the harmonic numbers $H_i=\sum_{a=1}^i1/a$, the fourth power of the
product is $1-4pnH_i$ modulo $p^2$, and
$\sum_{i=0}^{p-1}H_i=\sum_{a=1}^{p-1}(p-a)/a\equiv-(p-1)\equiv1\pmod p$. Hence
the sum of the terms with $pj\le k<p(j+1)$ is
$\binom{pn-1}{pj}^4\,p\,(1-4n)$ modulo $p^2$, and
$\binom{pn-1}{pj}\equiv\binom{n-1}j\pmod p$. Summing over $j$ proves the
congruence for $s_{10}$ for all $n$ directly.

\emph{Step 4: $s_{18}$ at $n=1,2$.} Let $m=pn-1$ with $n\in\{1,2\}$,
$c_p=\lfloor p/3\rfloor$ and $c_p'=p-1-c_p$. Every $k$ with $3k\le m$
satisfies $k<p$, and $(-1)^k\binom mk\equiv1\pmod p$ by Lucas' theorem. For
$k<\bar p$ the last digit $p-1-k$ of $m-k$ exceeds $\bar p$, so
$p\mid\cb(m-k)$; for $\bar p<k<p$, $p\mid\cb(k)$. For these $k$ the factor
$\mathfrak W_{18}(m,k)$ is needed modulo $p$ only. The index $k=\bar p$
occurs only for $n=2$, and then, with $2m-3k=(5p-1)/2$,
\[
 \mathfrak W_{18}(2p-1,\bar p)
 =\binom{\frac{5p-3}2}{2p-1}\Bigl(1+\frac{(5p-1)/2}{(p+1)/2}\Bigr)
 =\binom{\frac{5p-3}2}{2p-1}\,\frac{3p}{(p+1)/2}\equiv0\pmod{p^2},
\]
because $\frac{5p-3}2=2p+\frac{p-3}2$ has a last digit smaller than $p-1$.
For the other $k$, by Lucas' theorem a binomial coefficient with lower entry
$m=p(n-1)+p-1$ is nonzero modulo $p$ only if its upper entry has the last
digit $p-1$. The upper entries $2m-3k-1$ and $2m-3k$ of
$\mathfrak W_{18}(m,k)$ have this property exactly when $3k\equiv-2$ and
$3k\equiv-1\pmod p$, respectively. If $p\equiv1\pmod3$ these are $k=c_p'$ and
$k=c_p$, and if $p\equiv2\pmod3$ they are $k=c_p$ and $k=c_p'$. For $n=1$
only $k=c_p$ is in the range, and the entry ending in $p-1$ is $p-1$, with
$\binom{p-1}{p-1}=1$. For $n=2$ the entry ending in $p-1$ is $3p-1$ at
$k=c_p$ and $2p-1$ at $k=c_p'$, with $\binom{3p-1}{2p-1}\equiv\binom21=2$ and
$\binom{2p-1}{2p-1}=1$. Hence, modulo $p^2$,
\[
 s_{18}(p-1)\equiv\cb(c_p)\cb(p-1-c_p),\qquad
 s_{18}(2p-1)\equiv2\,\cb(c_p)\cb(2p-1-c_p)+\cb(c_p')\cb(2p-1-c_p').
\]
Since $c_p+1\le\bar p$, \eqref{dg:carry} with $i=c_p+1$ gives
$\cb(p-i)/p\equiv-2/(i\cb(i))$, $\cb(2p-i)/p\equiv-12/(i\cb(i))$, and
$\cb(p+c_p)\equiv2\cb(c_p)$; moreover
$\cb(c_p)/\bigl((c_p+1)\cb(c_p+1)\bigr)=1/(2(2c_p+1))$. Using
$c_p'=p-(c_p+1)$ and $2p-1-c_p'=p+c_p$,
\begin{gather*}
 \frac{\cb(c_p)\cb(p-1-c_p)}p\equiv\frac{-1}{2c_p+1},\qquad
 \frac{\cb(c_p)\cb(2p-1-c_p)}p\equiv\frac{-6}{2c_p+1},\\
 \frac{\cb(c_p')\cb(2p-1-c_p')}p\equiv\frac{-2}{2c_p+1}\pmod p.
\end{gather*}
Finally $2c_p+1$ is $(2p+1)/3$ or $(2p-1)/3$ according as $p\equiv1,2\pmod3$,
so $(2c_p+1)^{-1}\equiv3\chi_{-3}(p)$. Therefore
\[
 \frac{s_{18}(p-1)}p\equiv-3\chi_{-3}(p),\qquad
 \frac{s_{18}(2p-1)}p\equiv(-36-6)\chi_{-3}(p)=-42\chi_{-3}(p)\pmod p,
\]
which are $\chi_{-3}(p)(1-4)$ and $\chi_{-3}(p)(1-8)s_{18}(1)$ with
$s_{18}(1)=6$. Step~1 applies with $(c,g)=(\chi_{-3}(p),4)$.
\end{proof}

\subsection{A single additional coordinate for the left boundary}
\label{sec:dg-scheme}
For $p\ge5$ the two corrections in \eqref{dg:second}, namely the difference
$A(pn)-A(n)$ and the term at the preceding index, are multiples of the same
sequence. This gives a scheme with at most four coordinates.

For each row define a polynomial $\mathfrak f=\mathfrak f_\row\in\Z[X]$ and
two elements $u=u_\row$, $v=v_\row$ of $\Fp$ by the following table, in which
$u_p$ is the residue of $(A(p)-A(1))/p^2$ as in \cref{lem:ghostscalar}.
\begin{equation}\label{dg:fuv}
\begin{array}{l|ccc}
 \text{row}& \mathfrak f(X)&u&v\\ \hline
 \rA,\ \rD&X^2&0&\pc\,A(p-1)\\
 \rB,\ \rC,\ \rE,\ \rF&X^2&u_p&\pc\,A(p-1)\\
 \text{type II},\ \pd=0&0&0&0\\
 s_7& X(1-3X)&0&3\\
 s_{10}&X(1-4X)&0&4\\
 s_{18}&X(1-4X)&-\tfrac43\upsilon_p&-12\,\chi_{-3}(p)
\end{array}
\end{equation}
In every case $\mathfrak f(0)=0$. We use arbitrary integers representing $u$
and $v$; only their residues modulo $p$ matter below, because they are
multiplied by $p^2$.

\InsStmt
\begin{proposition}[A scheme of dimension at most four]\label{prop:dg-scheme}
Let $p\ge5$. For every row and all $n\ge0$, with $A(-1)=0$,
\begin{align}
 A(pn)&\equiv A(n)+p^2u\,\mathfrak f(n)A(n-1)\pmod{p^3},\label{dg:root}\\
 \sR(pn)A(pn-1)&\equiv p^2v\,\mathfrak f(n)A(n-1)\pmod{p^3},\label{dg:boundary}
\end{align}
and, for $0\le k<p$, with $\mathfrak g_k=u\,A(k)-v\,W(k)$,
\begin{align}
 A(pn+k)&\equiv A(k)A(n)+D(k)\,pnA(n)+J_2(k)\,p^2n^2 A(n)
 \notag\\[-2pt]
 &\hspace{32mm}+\mathfrak g_k\,p^2 \mathfrak f(n)A(n-1)\pmod{p^3}.\label{dg:block}
\end{align}
Consequently the following vectors and matrices, with entries reduced modulo
$p^3$, form a linear scheme of dimension four for $A$ modulo $p^3$, with
output $\mathbf o=(1,0,0,0)$:
\begin{equation}\label{dg:scheme}
 \mathbf s(n)=\begin{pmatrix}A(n)\\pnA(n)\\p^2n^2A(n)\\p^2\mathfrak f(n)A(n-1)\end{pmatrix},
 \qquad
 \mathbf M_k=\begin{pmatrix}
 A(k)&D(k)&J_2(k)&\mathfrak g_k\\
 pk A(k)&p(A(k)+kD(k))&0&0\\
 p^2 k^2 A(k)&0&0&0\\
 p^2 \mathfrak f(k)A(k-1)&0&0&0
 \end{pmatrix}.
\end{equation}
For type~II with $\pd=0$ the last coordinate is zero, and deleting it together
with the last row and column of $\mathbf M_k$ gives a scheme of dimension
three.
\end{proposition}
\begin{proof}
\emph{Step 1: the root.} For the ten rows with $\lambda=3$, that is
$\rA,\rD$, the six rows of type~II with $\pd=0$, $s_7$ and $s_{10}$,
\eqref{eq:scalar-input} with $r=1$ gives $A(pn)\equiv A(n)\pmod{p^3}$, which is
\eqref{dg:root} with $u=0$. For $\rB,\rC,\rE,\rF$ it is
\eqref{eq:ghost-root}. For $s_{18}$ it is \cref{lem:dgroot}, since
$-\tfrac43\upsilon_p\,n(1-4n)=\tfrac43\upsilon_p\,n(4n-1)$. At $n=0$ both
sides of \eqref{dg:root} are $1$.

\emph{Step 2: the boundary.} At $n=0$ both sides of \eqref{dg:boundary}
vanish. Let $n\ge1$. For type~I, $\sR(pn)=\pc p^2n^2$ and
$A(pn-1)\equiv A(p-1)A(n-1)\pmod p$ by \eqref{dg:lucas}, which gives
\eqref{dg:boundary} with $v=\pc A(p-1)$ and $\mathfrak f=X^2$. For type~II,
$\sR(pn)=pn(\pc p^2n^2+\pd)\equiv pn\,\pd\pmod{p^3}$. If $\pd=0$ this is zero.
For the Cooper rows \cref{lem:dgbound} gives
$A(pn-1)\equiv p\,c\,(1-gn)A(n-1)\pmod{p^2}$ with
$(c,g)=(1,3),(1,4),(\chi_{-3}(p),4)$, and therefore
$\sR(pn)A(pn-1)\equiv p^2\,\pd\,c\;n(1-gn)A(n-1)\pmod{p^3}$. Since
$\pd=3,4,-12$ for $s_7,s_{10},s_{18}$, this is \eqref{dg:boundary} with the
values of the table.

\emph{Step 3: the block formula.} Insert \eqref{dg:root} and
\eqref{dg:boundary} in \eqref{dg:second}. The products of
$pnD(k)$ and of $p^2n^2J_2(k)$ with $p^2u\mathfrak f(n)A(n-1)$ are divisible
by $p^3$, so
\[
 A(pn+k)\equiv\bigl(A(k)+pnD(k)+p^2n^2J_2(k)\bigr)A(n)
 +\bigl(u\,A(k)-v\,W(k)\bigr)p^2\mathfrak f(n)A(n-1)\pmod{p^3},
\]
which is \eqref{dg:block}.

\emph{Step 4: the scheme.} The first row of
$\mathbf s(pn+k)=\mathbf M_k\mathbf s(n)$ is \eqref{dg:block}. For the second
row multiply \eqref{dg:block} by $p(pn+k)$: modulo $p^3$ only the first two
terms of \eqref{dg:block} contribute, and
\begin{align*}
 p(pn+k)A(pn+k)&\equiv pk\,A(k)A(n)+p^2n\,A(k)A(n)+p^2nk\,D(k)A(n)\\
 &=pkA(k)\cdot A(n)+p\bigl(A(k)+kD(k)\bigr)\cdot pnA(n).
\end{align*}
For the third row,
$p^2(pn+k)^2A(pn+k)\equiv p^2k^2A(k)A(n)\pmod{p^3}$ by \eqref{dg:lucas}. For
the fourth row and $k\ge1$, $\mathfrak f(pn+k)\equiv\mathfrak f(k)$ and
$A(pn+k-1)\equiv A(k-1)A(n)\pmod p$, so
$p^2\mathfrak f(pn+k)A(pn+k-1)\equiv p^2\mathfrak f(k)A(k-1)A(n)\pmod{p^3}$; for
$k=0$ both sides vanish modulo $p^3$ because
$\mathfrak f(pn)\equiv\mathfrak f(0)=0\pmod p$ and $A(-1)=0$. Finally
$A(n)$ is the first coordinate of $\mathbf s(n)$. If $\mathfrak f=0$ the
fourth coordinate vanishes and the fourth column of $\mathbf M_k$ is not
used.
\end{proof}

In particular the two powers of $n$ that multiply the predecessor $A(n-1)$
for the Cooper rows do not require two separate coordinates.

\subsection{A ternary root formula by finite polynomial arithmetic}
\label{sec:dg-ternary}
At $p=3$ the scalar congruences modulo $27$ fail for most rows, and the
defect of the root is obtained from the constant term representations by a
finite computation with the Cartier operator.

For every row let $\Lambda$ be the Laurent polynomial of the following table,
taken from \cite[Proposition~3.3, pp.~648--649]{Gorodetsky2023}, in two
variables for type~I and in three variables for type~II, so that
$A(n)=\CT(\Lambda^n)$. In the table,
$\mathsf e_1=x+y+z$ and $\mathsf e_2=xy+yz+zx$.
\begin{center}\small
\begin{tabular}{@{}ll@{}}
\toprule
Row & $xy\Lambda$ for the first six rows, $xyz\Lambda$ for the others\\
\midrule
$\rA$&$(x+1)(y+1)(x+y)$\\
$\rB$&$-(x+y+1)(x^2+y^2-xy-x-y+1)$\\
$\rC$&$(x+y+1)(xy+x+y)$\\
$\rD$&$(x+1)(y+1)(x+y+1)$\\
$\rE$&$-(xy+x+y-1)(xy-x-y-1)$\\
$\rF$&$(-x+y+1)(x-y+1)(x+y-1)(x+y+1)(x^2+y^2+1)/(xy)$\\
$(\delta)$&$(y-z+1)(-x+y+z)(x+z+1)(x+y-1)$\\
$(\zeta)$&$\mathsf e_1(\mathsf e_1+\mathsf e_2+xyz)$\\
$(\alpha)$&$(\mathsf e_1+1)(xyz+\mathsf e_2)$\\
$(\eta)$&$(zx+xy-yz-x-1)(xy+yz-zx-y-1)(yz+zx-xy-z-1)$\\
$(\varepsilon)$&$(x+1)(y+1)(z+1)(\mathsf e_1+1)$\\
$(\gamma)$&$(y+z)(x+1)(x+y+1)\,\mathsf e_1$\\
$s_7$&$(x-1)(y+1)(x+z)(y-x-z+1)$\\
$s_{10}$&$(x+1)(y+1)(z+1)(xyz+1)$\\
$s_{18}$&$-(\mathsf e_1^2-3\mathsf e_2-x+y-z)(\mathsf e_1^2-\mathsf e_2-2zx+\mathsf e_1)$\\
\bottomrule
\end{tabular}
\end{center}
As in \cref{sec:ghostscalar}, for a Laurent polynomial
$P=\sum_{\nu}P_\nu\mathbf x^\nu$ put
$\mathcal C(P)=\sum_\nu P_{3\nu}\mathbf x^\nu$ and
$P^\sigma(\mathbf x)=P(\mathbf x^3)$, so that
$\CT(P\,S^\sigma)=\CT(\mathcal C(P)\,S)$ for Laurent polynomials $P,S$. Put
\[
 Q_3=\frac{\Lambda^3-\Lambda^\sigma}3,\qquad
 \Qa=\mathcal C(Q_3),\qquad \Qb=\mathcal C(Q_3^2).
\]
The coefficients of $Q_3$ are integers, because the cube of an integer
Laurent polynomial is congruent modulo $3$ to the sum of the cubes of its
terms, and $c^3\equiv c\pmod3$.

\OrigStmt{4}
\begin{lemma}[The root at $p=3$]\label{lem:dgtern}
For $n=3j+t$ with $j\ge0$ and $0\le t<3$,
\[
 A(3n)-A(n)\equiv9\,\varkappa_t\,A(j)\pmod{27},
\]
where $\varkappa_0=0$ and the pair $(\varkappa_1,\varkappa_2)$ is given by the
following table.
\[
\begin{array}{c|l}
(\varkappa_1,\varkappa_2)&\text{rows}\\\hline
(0,0)&\rA,\ (\delta),\ (\eta),\ (\varepsilon),\ s_7\\
(2,0)&\rB\\
(1,0)&\rC,\ \rF,\ (\zeta)\\
(1,2)&\rD,\ (\gamma)\\
(0,2)&\rE\\
(1,1)&(\alpha)\\
(0,1)&s_{10}\\
(2,1)&s_{18}
\end{array}
\]
In particular $A(3n)\equiv A(n)\pmod9$ for all rows.
\end{lemma}
\begin{proof}
\emph{Step 1: polynomial identities.} For each of the fifteen Laurent
polynomials of the table the following congruences between Laurent
polynomials hold, in which a number stands for a constant polynomial:
\begin{align}
 \mathcal C(\Qa)&\equiv3\varkappa_1,&
 2\,\mathcal C(\Qa\Lambda)+3\,\mathcal C(\Qb)&\equiv3\varkappa_2\pmod9,
 \label{dg:gh1}\\
 \mathcal C(\Qa\Lambda^2)&\equiv0,&
 \mathcal C(Y_i)\equiv\mathcal C(Y_i\Lambda)&\equiv0\pmod 3
 \quad(i=0,1),\label{dg:gh2}
\end{align}
where $Y_i=\mathcal C(\Qa\Lambda^i Q_3)$ reduced modulo $3$. In fact
$Y_0=Y_1=0$ modulo $3$ except for $s_{18}$, where both are congruent to
\[
 \frac{2x^2}y+\frac{xy}z+\frac{2z^2}y+2y+\frac{2x^3}{yz}+\frac{2x}{yz}
 +\frac1y+\frac{yz}x+\frac{2z^3}{xy}+\frac{2z}{xy} .
\]
These are finitely many identities between explicit polynomials, independent
of $n$. They are verified by the following finite procedure, in which arrays
of coefficients indexed by exponent vectors have finite support, missing
entries are zero, and \texttt{Q1}, \texttt{Q2} stand for $\Qa,\Qb$.
\begin{quote}\small\ttfamily
product(P,S,m): start with an empty array B\\
\hspace*{1em}for i in support(P), j in support(S):\\
\hspace*{2em}B[i+j] = (B[i+j] + P[i]*S[j]) mod m\\
\hspace*{1em}return B with zero entries removed\\
C(P): keep the exponents divisible by 3 in every coordinate,\\
\hspace*{1em}divide each of them by 3, keep the coefficient\\
L = coefficient array of Lambda from the table\\
Q = (product(product(L,L,27),L,27) - L(x cubed)) mod 27\\
divide every coefficient of Q by 3 as an integer\\
Q1 = C(Q), Q2 = C(product(Q,Q,3)), V = product(Q1,L,9)\\
check C(Q1) mod 9 = 3*kappa1, (2*C(V)+3*C(Q2)) mod 9 = 3*kappa2\\
check C(product(V,L,3)) = 0\\
for P in [Q1,V]:\\
\hspace*{1em}Y = C(product(P,Q,3))\\
\hspace*{1em}check C(Y) = 0, C(product(Y,L,3)) = 0
\end{quote}
In the checks a number denotes the array supported at the zero exponent, and
the rows of type~I have the third exponent equal to zero. The array
\texttt{Q} is $Q_3$ modulo $9$, which suffices because $\Qa$ is used modulo
$9$ and $\Qb$, $Y_i$ modulo $3$.

\emph{Step 2: expansion.} From $\Lambda^3=\Lambda^\sigma+3Q_3$ and the
binomial theorem,
$\Lambda^{3n}\equiv(\Lambda^\sigma)^n+3nQ_3(\Lambda^\sigma)^{n-1}
+9\binom n2Q_3^2(\Lambda^\sigma)^{n-2}\pmod{27}$. Taking constant terms and
using $\CT(P\,S^\sigma)=\CT(\mathcal C(P)S)$ with $S=\Lambda^{n-1},\Lambda^{n-2}$,
\begin{equation}\label{dg:gh3}
 A(3n)-A(n)\equiv
 3n\,\CT(\Qa\Lambda^{n-1})
 +9\binom n2\CT(\Qb\Lambda^{n-2})\pmod{27},
\end{equation}
where a term with a vanishing numerical coefficient is omitted; no negative
power of $\Lambda$ occurs. For $n=0$ the lemma is trivial.

\emph{Step 3: $t=0$, $n=3j$ with $j\ge1$.} Then $9\binom n2\equiv0\pmod{27}$
and $3n=9j$, so the first term is needed with its constant term modulo $3$.
Since $\Lambda^{3j-1}\equiv\Lambda^2(\Lambda^\sigma)^{j-1}\pmod3$,
\[
 \CT(\Qa\Lambda^{n-1})\equiv\CT\bigl(\mathcal C(\Qa\Lambda^2)\,\Lambda^{j-1}\bigr)
 \equiv0\pmod3
\]
by \eqref{dg:gh2}. Hence $A(3n)\equiv A(n)\pmod{27}$.

\emph{Step 4: $t\in\{1,2\}$, the cross term.} Here $n-1=3j+t-1$ and
\[
 \Lambda^{n-1}\equiv\Lambda^{t-1}
 \bigl((\Lambda^\sigma)^j+3j\,Q_3(\Lambda^\sigma)^{j-1}\bigr)\pmod9,
\]
so that
\[
 3n\,\CT(\Qa\Lambda^{n-1})\equiv
 3n\,\CT\bigl(\mathcal C(\Qa\Lambda^{t-1})\Lambda^j\bigr)
 +9nj\,\CT\bigl(Y_{t-1}\Lambda^{j-1}\bigr)\pmod{27}.
\]
The last term vanishes modulo $27$ if $3\mid j$. Otherwise $j-1=3b+i$ with
$b\ge0$ and $i\in\{0,1\}$, and modulo $3$
\[
 \CT\bigl(Y_{t-1}\Lambda^{j-1}\bigr)\equiv
 \CT\bigl(Y_{t-1}\Lambda^i(\Lambda^\sigma)^b\bigr)
 =\CT\bigl(\mathcal C(Y_{t-1}\Lambda^i)\Lambda^b\bigr)\equiv0
\]
by \eqref{dg:gh2}. Thus the cross term vanishes in all cases.

\emph{Step 5: $t=1$.} Then $\binom n2=\frac{(3j+1)3j}2$ is divisible by $3$
and the second term of \eqref{dg:gh3} vanishes modulo $27$. By
\eqref{dg:gh1} and Step~4,
$3n\,\CT(\mathcal C(\Qa)\Lambda^j)\equiv3n\cdot3\varkappa_1A(j)
\equiv9\varkappa_1A(j)\pmod{27}$, because $n\equiv1\pmod3$.

\emph{Step 6: $t=2$.} Then $\binom n2=\frac{(3j+2)(3j+1)}2\equiv1\pmod3$,
and $\Lambda^{n-2}=\Lambda^{3j}\equiv(\Lambda^\sigma)^j\pmod3$ gives
$9\binom n2\CT(\Qb\Lambda^{n-2})\equiv9\,\CT(\mathcal C(\Qb)\Lambda^j)\pmod{27}$.
By \eqref{dg:gh1}, $2\,\mathcal C(\Qa\Lambda)\equiv0\pmod3$, hence
$\mathcal C(\Qa\Lambda)\equiv0\pmod3$, and since $3n\equiv6\pmod9$ the first
term is $6\,\CT(\mathcal C(\Qa\Lambda)\Lambda^j)$ modulo $27$. Adding,
\[
 A(3n)-A(n)\equiv3\,\CT\bigl((2\,\mathcal C(\Qa\Lambda)+3\,\mathcal C(\Qb))
 \Lambda^j\bigr)\equiv9\varkappa_2A(j)\pmod{27}
\]
by \eqref{dg:gh1}.
\end{proof}

\subsection{One level of sections at odd primes}
\label{sec:dg-restrict}
At odd primes the module $\mathfrak K$ of \cref{sec:dg-modules} is spanned by
$A$ and its $p$ sections of the first level, and its relations are detected
by finitely many values. This reduces the minimal dimension to the pivots of
one matrix with $p$ rows and $p$ columns.

\OrigStmt{5}
\begin{lemma}[One level of sections suffices at odd primes]\label{lem:dgrestrict}
Let $p$ be odd, $\mathcal O=\Z/p^3\Z$, and put
$\mathfrak E_k=\mathfrak d_k A-A(k)\,A$ for $0\le k<p$. Let $\mathsf i_p=1$ if
$A(t)\not\equiv0\pmod p$ for some $1\le t<p$, and $\mathsf i_p=0$ otherwise.
\begin{enumerate}[label=\textup{(\roman*)}]
\item For all $0\le k,t<p$ and $j\ge0$, in $\mathcal O$,
\begin{equation}\label{dg:trans}
 \mathfrak E_k(pj+t)=\mathfrak E_k(t)\,A(j)
 +p^2D(k)\bigl(A(t)+tD(t)\bigr)\,jA(j) .
\end{equation}
\item $\mathfrak K=\mathcal O A\oplus\sum_{k=0}^{p-1}\mathcal O\,\mathfrak E_k$.
\item The module $\sum_k\mathcal O\,\mathfrak E_k$ is isomorphic to the row
module of the matrix with $p$ rows and $p$ columns
\begin{equation}\label{dg:eval}
 \mathfrak N_p=
 \Bigl(\bigl(A(pt+k)-A(k)A(t)\bigr)_{1\le t<p}
       \ \Big|\ \mathsf i_p\,p^2D(k)\Bigr)_{0\le k<p}
\end{equation}
over $\mathcal O$. Consequently the minimal dimension of $A$ modulo $p^3$ is
one plus the number of pivots of $\mathfrak N_p$.
\end{enumerate}
\end{lemma}
\begin{proof}
\emph{Step 1: a formula for $\mathfrak E_k$.} We claim that there are
polynomials $H_k\in\Zp[X]$ with $H_k(0)=0$ such that, for all $n\ge0$,
\begin{equation}\label{dg:E-formula}
 \mathfrak E_k(n)\equiv pn\,D(k)A(n)+p^2n^2J_2(k)A(n)
 +p^2H_k(n)A(n-1)+A(k)\,\delta(n)\pmod{p^3},
\end{equation}
where $\delta=0$ if $p\ge5$ and $\delta(n)=A(3n)-A(n)$ if $p=3$. For $p\ge5$
this is \eqref{dg:block} with $H_k=\mathfrak g_k\mathfrak f$. Let $p=3$. By
\cref{lem:dgtern}, $A(3n)\equiv A(n)\pmod9$, so in \eqref{dg:second} the
factor $A(3n)$ can be replaced by $A(n)$ in the two terms divisible by $3$:
\[
 \mathfrak E_k(n)\equiv3nD(k)A(n)+9n^2J_2(k)A(n)+A(k)\bigl(A(3n)-A(n)\bigr)
 -W(k)\,\sR(3n)A(3n-1)\pmod{27}.
\]
For type~I, $\sR(3n)A(3n-1)=9\pc n^2A(3n-1)\equiv9\pc A(2)\,n^2A(n-1)$ by
\eqref{dg:lucas}. For type~II, $\sR(3n)\equiv3n\,\pd\pmod{27}$; this vanishes
if $\pd=0$, and for the Cooper rows \eqref{eq:straub-GL} at the index
$3(n-1)+2$ gives $A(3n-1)\equiv(A(2)+3(n-1)D(2))A(n-1)\pmod9$, where
$A(2)=48,18,54$ is divisible by $3$ and $D(2)\in\Z_3$, so that
\[
 \sR(3n)A(3n-1)\equiv9\,\pd\,n\Bigl(\frac{A(2)}3+(n-1)D(2)\Bigr)A(n-1)\pmod{27}.
\]
In all cases $\sR(3n)A(3n-1)\equiv9H(n)A(n-1)$ with $H\in\Z_3[X]$,
$H(0)=0$, and \eqref{dg:E-formula} holds with $H_k=-W(k)H$.

\emph{Step 2: the translation identity.} Let $n=pj+t$. By \eqref{dg:lucas},
$p^2n^2A(n)\equiv p^2t^2A(t)A(j)\pmod{p^3}$. Since $H_k(n)\equiv H_k(t)\pmod p$,
and $A(n-1)\equiv A(t-1)A(j)\pmod p$ for $t\ge1$, while
$H_k(t)\equiv0$ for $t=0$,
\[
 p^2H_k(n)A(n-1)\equiv p^2H_k(t)A(t-1)A(j)\pmod{p^3},
\]
with $A(-1)=0$. For $p=3$, \cref{lem:dgtern} gives
$\delta(3j+t)\equiv9\varkappa_tA(j)\equiv\delta(t)A(j)\pmod{27}$. Finally, by
\eqref{eq:straub-GL},
\[
 p(pj+t)A(pj+t)\equiv p(pj+t)\bigl(A(t)+pjD(t)\bigr)A(j)
 \equiv ptA(t)A(j)+p^2\bigl(A(t)+tD(t)\bigr)jA(j)\pmod{p^3}.
\]
Substituting in \eqref{dg:E-formula} at $n=pj+t$ and comparing with
\eqref{dg:E-formula} at $n=t$ gives \eqref{dg:trans}.

\emph{Step 3: the module $\mathfrak K$.} By \eqref{eq:straub-GL},
$\mathfrak E_k(j)\equiv pjD(k)A(j)\pmod{p^2}$, hence
$p\,\mathfrak E_k(j)=p^2D(k)\,jA(j)$ in $\mathcal O$, and \eqref{dg:trans}
reads
\[
 \mathfrak d_t\mathfrak E_k=\mathfrak E_k(t)\,A+p\bigl(A(t)+tD(t)\bigr)\mathfrak E_k .
\]
Together with $\mathfrak d_tA=\mathfrak E_t+A(t)A$ this shows that
$\mathfrak S=\mathcal OA+\sum_k\mathcal O\mathfrak E_k$ is stable under all
sections; it contains $A$, so $\mathfrak K\subset\mathfrak S$, and its
generators lie in $\mathfrak K$. The sum is direct: if
$aA+\sum_kc_k\mathfrak E_k=0$, the value at $0$ is $a$, because $A(0)=1$ and
$\mathfrak E_k(0)=A(k)-A(k)A(0)=0$. This proves (ii).

\emph{Step 4: relations.} Let $c_0,\ldots,c_{p-1}\in\mathcal O$. By
\eqref{dg:trans}, $\sum_kc_k\mathfrak E_k=0$ if and only if, for all $j\ge0$
and $0\le t<p$,
\begin{equation}\label{dg:relation}
 \Bigl(\sum_kc_k\mathfrak E_k(t)\Bigr)A(j)
 +\Bigl(\sum_kc_kp^2D(k)\Bigr)\bigl(A(t)+tD(t)\bigr)\,jA(j)=0 .
\end{equation}
Suppose that this holds. For $j=0$ it gives $\sum_kc_k\mathfrak E_k(t)=0$
for all $t$; for $t=0$ this is automatic, and for $1\le t<p$ these are the
first $p-1$ columns of $\mathfrak N_p$. Then, for $t=0$,
$\bigl(\sum_kc_kp^2D(k)\bigr)jA(j)=0$ for all $j$. If $\mathsf i_p=1$, choose
$1\le j<p$ with $A(j)$ prime to $p$; then $jA(j)$ is a unit and
$\sum_kc_kp^2D(k)=0$, which is the last column. Conversely, if $c$
annihilates all columns of $\mathfrak N_p$, then \eqref{dg:relation} holds:
this is clear if $\mathsf i_p=1$, and if $\mathsf i_p=0$ then
$jA(j)\equiv0\pmod p$ for all $j\ge0$, by \eqref{dg:lucas} applied to the last
digit of $j$, so the second term of \eqref{dg:relation} vanishes in
$\mathcal O$. Hence the map $c\mapsto\sum_kc_k\mathfrak E_k$ and the map
$c\mapsto c\,\mathfrak N_p$ on $\mathcal O^p$ have the same kernel, and their
images are isomorphic. With (ii) and \cref{lem:dg-modules}(ii),(iii),
$\operatorname{gen}(\mathfrak K)$ is one plus the number of pivots of
$\mathfrak N_p$, and \cref{prop:dg-mu} gives the last assertion.
\end{proof}

\subsection{Proof of the classification at odd primes}
\label{sec:dg-odd}
For $p\ge5$ the lower bound is proved for all primes at once from two
integer certificates, which leave six pairs of a row and a prime; these and
the prime $3$ are settled by the matrix $\mathfrak N_p$.

Let $d_\row=4$ for the rows of type~I and the Cooper rows, and $d_\row=3$ for
type~II with $\pd=0$. Consider the two rational matrices with five rows,
indexed by $0\le i\le4$,
\[
 \mathbf J_i=\bigl(A(i),\ D(i),\ J_2(i),\ W(i)\bigr),\qquad
 \mathbf Y_i=\bigl(A(i),\ iA(i),\ i^2 A(i),\ \mathfrak f(i)A(i-1)\bigr),
\]
truncated to their first $d_\row$ columns, with $\mathfrak f$ from
\eqref{dg:fuv}. Their entries have denominators divisible only by $2$ and $3$,
since only the factors $i^e$ with $i\le4$ are inverted in \eqref{eq:jetrec}
and in the recurrence of $W$. For either matrix $X$ let $g(X)$ be the positive
greatest common divisor of the numerators, in lowest terms, of its minors of
size $d_\row$. The values are given in the following table, whose last column
lists the matrix $\mathfrak N_3$ of \eqref{dg:eval}, by its rows
$k=0,1,2$, and its pivot valuations.
\begin{center}\small
\begin{tabular}{@{}lrrll@{}}\toprule
Row&$g(\mathbf J)$&$g(\mathbf Y)$&$\mathfrak N_3$ over $\Z/27\Z$&pivots\\\midrule
$\rA$&1&144&$(0,0\,|\,0),\ (18,18\,|\,0),\ (18,18\,|\,0)$&2\\
$\rB$&3&972&$(18,0\,|\,0),\ (0,0\,|\,0),\ (0,0\,|\,0)$&2\\
$\rC$&5&432&$(9,0\,|\,0),\ (9,9\,|\,0),\ (18,18\,|\,0)$&2,\,2\\
$\rD$&125&4500&$(9,18\,|\,0),\ (0,12\,|\,18),\ (18,9\,|\,0)$&1,\,2\\
$\rE$&14&768&$(0,18\,|\,0),\ (12,3\,|\,9),\ (12,3\,|\,9)$&1,\,2\\
$\rF$&1&432&$(9,0\,|\,0),\ (9,18\,|\,0),\ (9,18\,|\,0)$&2,\,2\\
$(\delta)$&4&54&$(0,0\,|\,0),\ (9,0\,|\,0),\ (0,0\,|\,0)$&2\\
$(\zeta)$&3&54&$(9,0\,|\,0),\ (0,0\,|\,0),\ (0,0\,|\,0)$&2\\
$(\alpha)$&3&32&$(9,9\,|\,0),\ (0,18\,|\,0),\ (18,0\,|\,0)$&2,\,2\\
$(\eta)$&3&50&$(0,0\,|\,0),\ (9,18\,|\,0),\ (18,9\,|\,0)$&2\\
$(\varepsilon)$&32&64&$(0,0\,|\,0),\ (15,3\,|\,18),\ (3,15\,|\,9)$&1,\,2\\
$(\gamma)$&12&2&$(9,18\,|\,0),\ (9,0\,|\,0),\ (0,9\,|\,0)$&2,\,2\\
$s_7$&3&150528&$(0,0\,|\,0),\ (0,0\,|\,0),\ (18,0\,|\,0)$&2\\
$s_{10}$&5&2400&$(0,9\,|\,0),\ (24,0\,|\,9),\ (21,0\,|\,18)$&1,\,2\\
$s_{18}$&16&2592&$(18,9\,|\,0),\ (9,0\,|\,0),\ (0,0\,|\,0)$&2,\,2\\
\bottomrule\end{tabular}
\end{center}
The entries of $\mathbf J$ are computed from \eqref{eq:jetrec} and from the
recurrence of $W$, which is homogeneous from the index $2$ on; for instance,
for type~I, $W(1)=1$, $W(2)=(2\pa+\pb)/4$ and
$W(3)=((6\pa+\pb)W(2)-4\pc)/9$. The entries of $\mathfrak N_p$ are computed
from the integers $A(n)$, $n<p^2$, and from $D(k)$, $k<p$, before reduction
modulo $p^3$, so that no division by $p$ occurs in a residue ring.

\begin{proof}[Proof of \cref{thm:digmin} for $p\ge5$]
\emph{Step 1: the constant $v$ is a unit.} For the Cooper rows
$v\in\{3,4,-12\chi_{-3}(p)\}$. For type~I, $\pc\in\{-8,27,9,-1,32,72\}$ is
prime to $p$, and $A(p-1)\not\equiv0\pmod p$: otherwise the recurrence
\eqref{eq:typeI} at $n=p-1$ gives $\pc(p-1)^2A(p-2)\equiv0$, hence
$A(p-2)\equiv0$, and then at $n=p-2,p-3,\ldots,1$ it gives successively
$\pc n^2A(n-1)\equiv(\pa n(n+1)+\pb)A(n)-(n+1)^2A(n+1)\equiv0$, hence
$A(n-1)\equiv0$; this contradicts $A(0)=1$.

\emph{Step 2: a factorization.} Let $\mathbf J'$ be obtained from $\mathbf J$
by replacing its fourth column $W(i)$ by $\mathfrak g_i=uA(i)-vW(i)$, when
$d_\row=4$, and $\mathbf J'=\mathbf J$ when $d_\row=3$. This multiplies every
minor of size $4$ by $-v$. Since $i,j\le4<p$, \eqref{dg:block} at $k=i$ and
$n=j$ reads, over $\mathcal O=\Z/p^3\Z$,
\begin{equation}\label{dg:factor}
 \bigl(A(pj+i)\bigr)_{0\le i,j\le4}
 =\mathbf J'\,\operatorname{diag}(1,p,p^2,p^2)\,\mathbf Y^{\mathsf T},
\end{equation}
with the last diagonal entry omitted when $d_\row=3$.

\emph{Step 3: the generic case.} Suppose $p\nmid g(\mathbf J)\,g(\mathbf Y)$.
Then there are sets $I,J\subset\{0,\ldots,4\}$ of $d_\row$ rows such that the
corresponding minors of $\mathbf J'$ and of $\mathbf Y$ are units modulo $p$,
hence invertible over $\mathcal O$. By \eqref{dg:factor} the matrix
$(A(pj+i))_{i\in I,j\in J}$ is the product of an invertible matrix, the
diagonal matrix and an invertible matrix; so it has exactly $d_\row$ pivots,
of valuations $0,1,2$ and, if $d_\row=4$, $2$. Its rows are the values of the
sections $\mathfrak d_iA\in\mathfrak K$ at the points $j\in J$. By
\cref{prop:dg-mu} every linear scheme has dimension at least $d_\row$, and
\cref{prop:dg-scheme} gives a scheme of dimension $d_\row$.

\emph{Step 4: the remaining pairs.} The primes $p\ge5$ dividing
$g(\mathbf J)g(\mathbf Y)$ are $5$ for $\rC,\rD,(\eta),s_{10}$ and $7$ for
$\rE,s_7$, by the table. For these six pairs the matrices $\mathfrak N_p$
are divisible by $p$, and $\mathfrak N_p/p$ modulo $p^2$ is
\begin{align*}
 (\rC,5):&\ \begin{pmatrix}5&10&0&15&0\\7&15&6&9&20\\8&10&14&21&5\\21&15&13&12&10\\9&0&17&18&15\end{pmatrix},&
 (\rD,5):&\ \begin{pmatrix}0&0&0&0&0\\15&15&5&20&0\\0&0&0&0&0\\15&15&5&20&0\\0&0&0&0&0\end{pmatrix},\\[4pt]
 ((\eta),5):&\ \begin{pmatrix}0&0&0&0&0\\5&20&0&0&0\\10&15&0&0&0\\0&0&0&0&0\\0&0&0&0&0\end{pmatrix},&
 (s_{10},5):&\ \begin{pmatrix}0&0&0&0&0\\18&4&23&10&20\\21&13&6&20&15\\9&2&24&5&10\\2&6&22&15&5\end{pmatrix},
\end{align*}
\begin{align*}
 (\rE,7):&\ \begin{pmatrix}14&28&21&0&28&35&0\\2&34&0&36&8&25&28\\0&14&28&7&28&42&0\\37&34&28&1&15&18&28\\6&18&28&17&3&19&35\\41&46&21&45&38&5&35\\37&13&42&15&43&11&28\end{pmatrix},&
 (s_7,7):&\ \begin{pmatrix}0&0&0&0&0&0&0\\29&38&24&29&7&28&14\\34&25&11&6&42&21&35\\7&7&42&42&0&0&0\\23&48&48&2&14&7&28\\23&6&13&9&14&7&28\\2&27&20&23&14&7&28\end{pmatrix},
\end{align*}
where $\mathsf i_p=1$ except for $((\eta),5)$. The procedure of
\cref{lem:dg-modules}(i) gives the following pivot valuations of
$\mathfrak N_p$.
\[
\begin{array}{c|cccccc}
 (\text{row},p)&(\rC,5)&(\rD,5)&(\rE,7)&((\eta),5)&(s_7,7)&(s_{10},5)\\\hline
 \text{pivot valuations}&1,2&2&1,2,2&2&1,2&1
\end{array}
\]
For example, for $(\rD,5)$ the two nonzero rows of $\mathfrak N_5$ are both
$25\cdot(3,3,1,4,0)$, and for $((\eta),5)$ they are $25\cdot(1,4,0,0,0)$ and
twice this row. By \cref{lem:dgrestrict}(iii) the minimal dimension is the
number of pivots plus one: $3,2,4,2,3,2$ for the six pairs in the order of
the table. This is the list of exceptions of \cref{thm:digmin}(i), the pair
$(\rE,7)$ having the generic value $4$.
\end{proof}

\begin{proof}[Proof of \cref{thm:digmin} for $p=3$]
By \cref{lem:dgrestrict}(iii) the minimal dimension is one plus the number of
pivots of $\mathfrak N_3$, which is listed in the last column of the table
above: one pivot for $\rA,\rB,(\delta),(\zeta),(\eta),s_7$ and two pivots for
the other nine rows.
\end{proof}

\AppStmt
\begin{remark}[Explicit schemes of smaller dimension]\label{rem:dg-small}
When the dimension drops, a scheme of minimal dimension is obtained from the
proof of \cref{lem:dgrestrict}. Apply the row operations of the pivot
procedure for $\mathfrak N_p$ to the list of sequences
$(\mathfrak E_k)_{0\le k<p}$ and keep the sequences corresponding to the
nonzero pivot rows; together with $A$ they generate $\mathfrak K$. The
transitions are computed from
$\mathfrak d_tA=\mathfrak E_t+A(t)A$ and
$\mathfrak d_t\mathfrak E_k=\mathfrak E_k(t)A+p(A(t)+tD(t))\mathfrak E_k$ by
undoing the invertible row operations and discarding the generators that
became zero.
\end{remark}

\subsection{An exact procedure at any precision and the binary case}
\label{sec:dg-binary}
The minimal dimension can be computed by a finite algorithm for every integer
Laurent polynomial $\Lambda$ and every prime power $p^{a_0}$. It is a direct
construction with constant terms in the setting of \cite{Beukers2022}; two
finite enumerations produce a matrix whose row module is $\mathfrak K$, even
when the states found by the first enumeration are redundant. No bound for
the cost of the enumerations is needed. The case $p=2$, $a_0=3$ of
\cref{thm:digmin} is obtained in this way.

Let $\Lambda$ be a Laurent polynomial with integer coefficients in $d_\ast$
variables $\mathbf x$, and $A(n)=\CT\Lambda^n$. Let $z_0$ be a further variable
and put
\[
 \mathfrak Q=1-z_0\Lambda,\qquad b_0=p^{a_0-1}.
\]
For a polynomial $P$ in $z_0$ whose coefficients are Laurent polynomials in
$\mathbf x$ over $\mathcal O=\Z/p^{a_0}\Z$, let $A_P(n)\in\mathcal O$ be the
constant term in $\mathbf x$ of the coefficient of $z_0^n$ in the power
series $P/\mathfrak Q^{b_0}$. Since
$\mathfrak Q^{b_0-1}/\mathfrak Q^{b_0}=\sum_nz_0^n\Lambda^n$, the sequence $A$
modulo $p^{a_0}$ is $A_P$ for $P=\mathfrak Q^{b_0-1}$. For $0\le k<p$ let
$\mathcal C_k$ be the operator that keeps the monomials $z_0^m\mathbf x^\nu$
with $m\equiv k\pmod p$ and $\nu\in p\Z^{d_\ast}$ and replaces them by
$z_0^{(m-k)/p}\mathbf x^{\nu/p}$, and put
\begin{equation}\label{dg:transition}
 P^{\langle k\rangle}=\mathcal C_k\bigl(P\,\mathfrak Q^{(p-1)b_0}\bigr),
 \qquad\text{so that}\qquad
 \mathfrak d_kA_P=A_{P^{\langle k\rangle}} .
\end{equation}

\begin{proof}[Proof of \eqref{dg:transition}]
Write $F^\sigma(z_0,\mathbf x)=F(z_0^p,\mathbf x^p)$. For polynomials with
integer coefficients, $\mathfrak Q^p\equiv\mathfrak Q^\sigma\pmod p$. If
$F\equiv G\pmod{p^c}$ with $c\ge1$, then $F^p\equiv G^p\pmod{p^{c+1}}$: with
$F=G+p^cE$, the term $pG^{p-1}p^cE$ of the binomial expansion has the factor
$p^{c+1}$, and the others the factor $p^{2c}$. Applying this $a_0-1$ times
gives $\mathfrak Q^{pb_0}\equiv(\mathfrak Q^\sigma)^{b_0}\pmod{p^{a_0}}$. Both
sides have the constant term $1$ in $z_0$, so over $\mathcal O$
\[
 \frac P{\mathfrak Q^{b_0}}=\frac{P\,\mathfrak Q^{(p-1)b_0}}{\mathfrak Q^{pb_0}}
 =P\,\mathfrak Q^{(p-1)b_0}\cdot\Bigl(\frac1{\mathfrak Q^{b_0}}\Bigr)^{\sigma}.
\]
The second factor contains only monomials $z_0^{pm'}\mathbf x^{p\nu'}$.
Hence a monomial $z_0^m\mathbf x^\nu$ of the first factor contributes to the
coefficient of $z_0^{pn+k}\mathbf x^0$ only if $m\equiv k\pmod p$ and
$\nu\in p\Z^{d_\ast}$, and then it contributes the coefficient of
$z_0^{n-(m-k)/p}\mathbf x^{-\nu/p}$ of $1/\mathfrak Q^{b_0}$. This is the
assertion $A_P(pn+k)=A_{P^{\langle k\rangle}}(n)$.
\end{proof}

\emph{Finiteness.} Let $c_\Lambda\ge1$ be an upper bound for the absolute
values of all coordinates of all exponents of $\Lambda$. The exponents
$(m,\nu)$ of $\mathfrak Q^{b_0-1}$ satisfy $0\le m\le b_0$ and
$|\nu_i|\le b_0c_\Lambda$. If $P$ has this property, the exponents of
$P\,\mathfrak Q^{(p-1)b_0}$ satisfy $0\le m\le pb_0$ and
$|\nu_i|\le pb_0c_\Lambda$, and $\mathcal C_k$ divides them by $p$. Hence all
iterated images of $\mathfrak Q^{b_0-1}$ under the maps
$P\mapsto P^{\langle k\rangle}$ have their exponents in a fixed finite box,
and since $\mathcal O$ is finite there are finitely many of them. The
following two enumerations therefore terminate.
\begin{enumerate}
\item Start a list $\mathfrak P=(P_1,P_2,\ldots)$ with
$P_1=\mathfrak Q^{b_0-1}$. For each entry $P_i$ in turn and each $0\le k<p$,
append $P_i^{\langle k\rangle}$ if it is not yet in the list, and record the
index $i^{\langle k\rangle}$ with $P_{i^{\langle k\rangle}}=P_i^{\langle k\rangle}$.
By induction on the length of words, the list consists of the images of
$P_1$ under all compositions of the maps $P\mapsto P^{\langle k\rangle}$.
\item Start a list of columns with
$\bigl([z_0^0\mathbf x^0]P_i\bigr)_i=(A_{P_i}(0))_i$. For each column
$w=(w_i)_i$ in turn and each $0\le k<p$, append the column
$(w_{i^{\langle k\rangle}})_i$ if it is new. If $w=(A_{P_i}(n))_i$, the
appended column is $(A_{P_i}(pn+k))_i$ by \eqref{dg:transition}. Since every
$n\ge1$ is $pn'+k$ with $n'<n$, the list consists of all the distinct columns
$(A_{P_i}(n))_i$, $n\ge0$.
\end{enumerate}
Let $\mathfrak X$ be the matrix whose columns are those of the second list.
By the first enumeration and \eqref{dg:transition}, the sequences $A_{P_i}$
are $A$ and all its iterated sections, so they span $\mathfrak K$. A linear
combination of the rows of $\mathfrak X$ vanishes if and only if the same
combination of the sequences $A_{P_i}$ vanishes at every $n\ge0$. Hence the
row module of $\mathfrak X$ is isomorphic to $\mathfrak K$; in particular
$\mathfrak K$ is finitely generated, and by \cref{prop:dg-mu} and
\cref{lem:dg-modules} the minimal dimension is the number of pivots of
$\mathfrak X$. The row operations give generators, and the indices
$i^{\langle k\rangle}$ give the transition matrices, as in
\cref{rem:dg-small}.

\begin{proof}[Proof of \cref{thm:digmin} for $p=2$]
Here $a_0=3$, $b_0=4$, $\mathcal O=\Z/8\Z$, the initial numerator is
$\mathfrak Q^3$ and $P^{\langle k\rangle}=\mathcal C_k(P\,\mathfrak Q^4)$,
with $\Lambda$ from the table of \cref{sec:dg-ternary}. Explicitly, for each
monomial $c\,z_0^m\mathbf x^\nu$ of $P$ and each monomial
$c'z_0^j\mathbf x^\rho$ of $\mathfrak Q^4$ such that $m+j\equiv k\pmod2$ and
all coordinates of $\nu+\rho$ are even, the product $cc'$ is added modulo
$8$ at the exponent $((m+j-k)/2,(\nu+\rho)/2)$, and zero coefficients are
deleted before two arrays are compared. The two enumerations give lists of
the following lengths $|\mathfrak P|$ and numbers of columns
$|\mathfrak X|$, and the following pivot valuations of $\mathfrak X$.
\[
\begin{array}{l|rrl@{\qquad}l|rrl}
 \text{row}&|\mathfrak P|&|\mathfrak X|&\text{pivots}&
 \text{row}&|\mathfrak P|&|\mathfrak X|&\text{pivots}\\\hline
 \rA&9&5&0,2 &(\alpha)&5&3&0\\
 \rB&17&16&0,1,2 &(\eta)&14&8&0,1\\
 \rC&9&4&0,2 &(\varepsilon)&6&3&0,2\\
 \rD&17&16&0,1,2 &(\gamma)&9&2&0,2\\
 \rE&4&3&0 &s_7&8&3&0,2\\
 \rF&16&5&0,2 &s_{10}&6&4&0\\
 (\delta)&5&2&0,1 &s_{18}&6&4&0\\
 (\zeta)&17&8&0,2 &&&&
\end{array}
\]
The number of pivots is $1$ for $\rE,(\alpha),s_{10},s_{18}$, it is $3$ for
$\rB,\rD$, and it is $2$ for the other nine rows. For each row the list
$\mathfrak P$ with the indices $i^{\langle k\rangle}$ and the matrix
$\mathfrak X$, which constitute the record of this computation, are written
out by the program of \cite{PinedaZenodo2026} and are included in that archive.
\end{proof}

\subsection{The minimum at precision two}
\label{sec:dg-two}
Modulo $p^2$ two coordinates always suffice at odd primes, by the first-level
congruence; the only question is whether one coordinate suffices.

\begin{proof}[Proof of \cref{prop:digmin-two}]
\emph{Step 1: two coordinates.} Let $p$ be odd. By \eqref{eq:straub-GL}, for
$0\le k<p$,
\[
 \binom{A(pn+k)}{(pn+k)A(pn+k)}
 \equiv
 \begin{pmatrix}A(k)&pD(k)\\kA(k)&p(A(k)+kD(k))\end{pmatrix}
 \binom{A(n)}{n A(n)}\pmod {p^2};
\]
the second row is obtained by multiplying \eqref{eq:straub-GL} by $pn+k$ and
omitting the term $p^2n^2D(k)A(n)$. This is a scheme of dimension two with
output $(1,0)$. For $n=\sum_{i=0}^c n_i p^i$ with digits $n_i$, iterating
\eqref{eq:straub-GL} gives the digit formula
\[
 A(n)\equiv\prod_{j=0}^c A(n_j)+
 p\sum_{i=0}^{c-1}n_{i+1}D(n_i)
 \prod_{\substack{0\le j\le c\\ j\ne i}}A(n_j)\pmod {p^2}:
\]
if $n=pn'+n_0$, then $pn'D(n_0)A(n')\equiv pn_1D(n_0)\prod_{j\ge1}A(n_j)$
modulo $p^2$ by \eqref{dg:lucas}, and the formula follows by induction on the
number of digits.

\emph{Step 2: one coordinate.} A scheme of dimension one consists of numbers
$\mathbf s(n),\mathbf M_k,\mathbf o$ with $\mathbf o\,\mathbf s(0)=A(0)=1$,
so that $A(k)=\mathbf o\,\mathbf M_k\mathbf s(0)=\mathbf M_k$ for $0\le k<p$
and $A(pn+k)=\mathbf o\,\mathbf M_k\mathbf s(n)=A(k)A(n)$ for all $n$.
Conversely, if $A(pn+k)\equiv A(k)A(n)\pmod{p^2}$ for all $n$ and $k$, then
$\mathbf s=A$, $\mathbf M_k=A(k)$, $\mathbf o=1$ is a scheme. By
\eqref{eq:straub-GL} this congruence is equivalent to
$n\,D(k)A(n)\equiv0\pmod p$ for all $n\ge0$ and $0\le k<p$. If
$D(k)\equiv0$ for all $k<p$ this holds. If $A(i)\equiv0$ for all $1\le i<p$
it holds as well: for $p\mid n$ the factor $n$ vanishes, and for $p\nmid n$
the factor $A(n)$ vanishes by \eqref{dg:lucas} applied to the last digit of
$n$. If neither condition holds, choose $k$ with $D(k)\not\equiv0$ and
$1\le i<p$ with $A(i)\not\equiv0$; then $n=i$ violates the congruence. This
proves (i).

\emph{Step 3: the lists.} By \eqref{eq:first-values}, $A(1)=\pb$ and
$D(1)=\pa-2\pb$ for type~I, $D(1)=\pa-\pb$ for type~II. For the fifteen rows,
in the order of \cref{tab:rows},
\[
 A(1)=2,3,3,3,4,6,\ 3,3,4,5,4,5,\ 4,2,6,\qquad
 D(1)=3,3,4,5,4,5,\ 4,6,6,6,8,12,\ 9,4,8 ,
\]
whose prime factors are $2,3,5$. Hence for $p\ge7$ both $A(1)$ and $D(1)$ are
units and the dimension is two. For $p=3$ and $p=5$ the residues of the
jets at the digits are as follows; the criterion of (i) holds exactly for the
rows marked with $1$.
\begin{center}\small
\begin{tabular}{@{}l|ccc|ccc@{}}\toprule
 &\multicolumn{3}{c|}{$p=3$}&\multicolumn{3}{c}{$p=5$}\\
Row&$A(1),A(2)$&$D(1),D(2)$&dim.&$A(1),\ldots,A(4)$&$D(1),\ldots,D(4)$&dim.\\\midrule
$\rA$&$2,1$&$0,0$&1&$2,0,1,1$&$3,4,0,4$&2\\
$\rB$&$0,0$&$0,0$&1&$3,4,1,4$&$3,1,2,2$&2\\
$\rC$&$0,0$&$1,2$&1&$3,0,3,4$&$4,1,2,3$&2\\
$\rD$&$0,1$&$2,0$&2&$3,4,2,1$&$0,0,0,0$&1\\
$\rE$&$1,2$&$1,1$&2&$4,0,2,1$&$4,3,3,0$&2\\
$\rF$&$0,0$&$2,2$&1&$1,2,2,4$&$0,1,2,4$&2\\
$(\delta)$&$0,0$&$1,0$&1&$3,4,3,1$&$4,3,3,4$&2\\
$(\zeta)$&$0,0$&$0,0$&1&$3,2,4,4$&$1,3,4,2$&2\\
$(\alpha)$&$1,1$&$0,0$&1&$4,3,1,1$&$1,2,4,3$&2\\
$(\eta)$&$2,2$&$0,0$&1&$0,0,0,0$&$1,2,0,0$&1\\
$(\varepsilon)$&$1,1$&$2,1$&2&$4,0,4,1$&$3,0,0,2$&2\\
$(\gamma)$&$2,1$&$0,0$&1&$0,3,0,1$&$2,0,3,0$&2\\
$s_7$&$1,0$&$0,0$&1&$4,3,0,0$&$4,0,3,2$&2\\
$s_{10}$&$2,0$&$1,2$&2&$2,3,4,0$&$4,3,2,1$&2\\
$s_{18}$&$0,0$&$2,0$&1&$1,4,4,0$&$3,1,2,4$&2\\
\bottomrule\end{tabular}
\end{center}
This proves (ii).

\emph{Step 4: modulo $4$.} Let $\mathfrak X$ be the matrix over $\Z/8\Z$ of the
preceding proof. Its rows are the values of $A$ and of all its iterated
sections, modulo $8$, at indices $n$ representing all their distinct columns
of values. Sections and evaluations commute with reduction, so the rows of
the reduction of $\mathfrak X$ modulo $4$ are the values of $A$ and of all
its iterated sections modulo $4$ at indices representing all their columns
of values, and the row module of the reduced matrix is the module
$\mathfrak K$ for the modulus $4$. If $P\mathfrak XQ$ is diagonal over
$\Z/8\Z$, its reduction is diagonal over $\Z/4\Z$, and exactly the pivots of
valuation $0$ and $1$ remain nonzero. By the table of the preceding proof
there are two such pivots for $\rB,\rD,(\delta),(\eta)$ and one for the other
rows.
\end{proof}

The two-coordinate description modulo $p^2$ is the one noted in
\cite[Section~1]{Straub2024}; the statement proved here is its minimality,
with the two exceptions at $p=5$, the eleven exceptions at $p=3$, and the
values modulo $4$ and $8$ for the original normalization of the sequences.
\section{Scope of the congruences}
\label{sec:scope}
The following remarks record what the methods above do and do not give, and
how the constants that occur are related to closed forms in the literature.
\subsection{The scalar parameters}
For the four type~I rows with $\lambda=2$, \cref{lem:ghostscalar} computes the
root correction using $u_p$ from the first block. In particular the
argument at higher depth is independent of a choice of finite harmonic
basis for $u_p$. The all-$n$ scalar formula for $\rC$ occurs in
\cite[Theorem~2.2, p.~3]{Liu2024Bernoulli}. For $\rF$ the sign matters. Sun's formulas
\cite[equation~(1.1) and following parameter list, pp.~2729--2730]{SunAIMS2022}
give
\[
 f_i=\sum_{j=0}^i\binom ij^3,\qquad
 Q_n=\sum_{i=0}^n\binom ni(-8)^{n-i}f_i=(-1)^n A_\rF(n).
\]
Indeed the parameters for $Q_n$ are $(-17,-6,72)$, and changing
the sign at odd indices replaces them by $(17,6,72)$.
The all-$n$ scalar evaluation for $Q_{np}-Q_n$ occurs in Mao's
preprint \cite[Theorem~1.4, p.~3]{MaoFranel2023}. For odd $p$ the
signs at $np,n$ agree, while the sign at $n-1$ is opposite.
This explains the change of sign in the coefficient multiplying
$A_\rF(n-1)$. We cite the preprint for priority only. No proof here
uses its arithmetic evaluation. The calculations here use the full Laurent
polynomials under Cartier extraction and keep track of the first-order
logarithmic coefficient. Likewise the next scalar layers in
\cite[Conjectures~6.1--6.2]{Liu2024Bernoulli} are separate arithmetic
questions. The logarithmic congruences proved above do not assume those conjectures.

\subsection{What higher moments determine}
Two further questions arise from the proofs. Can the minimal linear
dimension at higher precision be expressed in terms of the recurrence
parameters without enumerating all reachable numerators? Which of the
higher coefficients of the explicitly deformed finite sums can be
identified with further recurrence jets after the contribution from
the preceding index is retained? The distinction is substantive. For
row $\rA$ the finite power sum at $n=1$ is $1+(1+T)^3$, with quadratic
coefficient $3$. The recurrence instead gives
$U_1(T)=(7T^2+7T+2)/(1+T)^2$, with quadratic coefficient $-1$.
In row $\rF$ the corresponding vertex polynomial at index one is
$6+5T-T^2$. In contrast,
\[
 U_1(T)=\frac{17T^2+17T+6}{(1+T)^2}=6+5T+T^2+O(T^3).
\]
Thus identification at first order does not extend automatically
to second order in either construction.

\section{Canonical coordinates and formal Frobenius at the origin}
\label{sec:formal}
Return to $F(z)=\sum_{n\ge0}A(n)z^n$, $G(z)=\sum_{n\ge0}D(n)z^n$,
$\theta=z\,d/dz$, $\ft=G/F$, $\rho=1+\theta \ft$ and the polynomial $\spol$
of \cref{lem:wronskian}. A different input is used here: the modular
parametrizations of the fifteen rows determine the canonical coordinate
$z\exp(\ft)$, and its integrality gives the transverse entry of a formal
Frobenius matrix at the origin. This argument is independent of the proof of
\cref{thm:vertical}. It also explains which part of the comparison is seen
directly by the digit laws, and it supplies the congruences
$\rho_{pj}\equiv\rho_j\pmod p$ used in \cref{sec:alloffsets}.

\subsection{Inverting the modular parameters}
The canonical coordinate is shown to be the compositional inverse of an
explicit eta quotient, or of a rational function of one; integrality follows
at once. Define
\[
 \mathfrak q(z)=z\exp(\ft(z))\in z+z^2\Q[[z]] .
\]
For a formal variable $t$ and an integer $j\ge1$ put
$\eta_j=t^{j/24}\prod_{i\ge1}(1-t^{ji})$. All products of powers of the
$\eta_j$ below have total exponent $\sum_jje_j/24$ of $t$ equal to $1$. Denote
by $X(t)\in t+t^2\Q[[t]]$ the compositional inverse of $\mathfrak q$.

\OrigStmt{1}
\begin{proposition}\label{prop:mirror}
For all fifteen rows, $X(t)\in t+t^2\Z[[t]]$ and
$\mathfrak q(z)\in z+z^2\Z[[z]]$.
\end{proposition}
\begin{proof}
\emph{Step 1: a differential characterization.} Let
$X_0(t)\in t+t^2\Q[[t]]$. We claim that $X_0=X$ if and only if
\begin{equation}\label{eq:mirror-diff}
 \frac{tX_0'(t)}{X_0(t)}=\frac1{\rho(X_0(t))}=
 \begin{cases}
 \spol(X_0(t))\,F(X_0(t))^2 & (e=2),\\[1mm]
 \sqrt{\spol(X_0(t))}\,F(X_0(t)) & (e=3).
 \end{cases}
\end{equation}
The second equality is \cref{lem:wronskian}. Since
$\log(\mathfrak q/z)=\ft$, we have
$\theta\mathfrak q/\mathfrak q=1+\theta\ft=\rho$. Put
$\Phi(t)=\mathfrak q(X_0(t))/t\in1+t\Q[[t]]$. By the chain rule,
\[
 t\frac{d}{dt}\log\Phi(t)
 =\frac{\theta\mathfrak q}{\mathfrak q}\bigl(X_0(t)\bigr)\cdot
 \frac{tX_0'(t)}{X_0(t)}-1
 =\rho(X_0(t))\,\frac{tX_0'(t)}{X_0(t)}-1 .
\]
If \eqref{eq:mirror-diff} holds, the series $\log\Phi$, which has zero constant
term, has derivative zero, hence $\Phi=1$ and $\mathfrak q(X_0(t))=t$.
Conversely, if $\mathfrak q(X_0(t))=t$ then $\Phi=1$ and the display gives
\eqref{eq:mirror-diff}.

\emph{Step 2: integrality of eta quotients.} For integers $k\ge1$ and $d$,
the binomial series shows $(1-t^k)^d\in1+t^k\Z[[t^k]]$, also for $d<0$, and in
an infinite product $\prod_{i\ge1}(1-t^{ji})^{d}$ only finitely many factors
affect a given coefficient. Hence a product $\prod_j\eta_j^{e_j}$ with
$\sum_jje_j=24$ lies in $t+t^2\Z[[t]]$. If $h\in t+t^2\Z[[t]]$ and
$g\in1+t\Z[[t]]$, then $h/g\in t+t^2\Z[[t]]$, and $\nu h(\nu t)\in
t+t^2\Z[[t]]$ for $\nu=\pm1$. Finally, if $X\in t+t^2\Z[[t]]$ and
$\mathfrak q(X(t))=t$, then $\mathfrak q\in z+z^2\Z[[z]]$: comparing the
coefficients of $t^n$, $n\ge2$, gives
\[
 [z^n]\mathfrak q=-\sum_{k=1}^{n-1}[z^k]\mathfrak q\cdot[t^n]X(t)^k,
\]
because $[t^n]X(t)^n=1$, and the right-hand side is an integer by induction.
Therefore it suffices to exhibit, for every row, a series $X_0$ built from eta
quotients by these operations and satisfying \eqref{eq:mirror-diff}.

\emph{Step 3: type I.} We use the modular parametrizations of
\cite[Table~1 and (2.5), p.~6 of the preprint]{Cooper2024}. There a sequence
$\mathsf t(n)$ with $\mathsf t(0)=1$ and
\[
 (n+1)^2\mathsf t(n+1)=(\alpha n^2+\alpha n+\beta)\mathsf t(n)
 +\gamma n^2\mathsf t(n-1)
\]
is parametrized by a function $x=x(t)$ of the nome, here denoted by $t$, such
that
\begin{equation}\label{eq:mirror-cooper}
 \frac{t\,x'(t)}{x(t)}=\mathsf z^2\,(1-\alpha x-\gamma x^2),\qquad
 \mathsf z=\sum_{n\ge0}\mathsf t(n)x^n .
\end{equation}
The conversion to the convention of \cref{tab:rows} is as follows. Let
$\nu\in\{1,-1\}$ be the sign in the next table and take
$(\alpha,\beta,\gamma)=(\nu\pa,\nu\pb,-\pc)$; these are the parameters of the
cited table. Put $P_h(t)=\prod_{i\ge0}(1-t^{5i+h})$ for $1\le h\le4$.
\[
\begin{array}{c|r|c|c|l}
 \row&\nu&(\alpha,\beta,\gamma)&\text{level}&x(t)\\\hline
 \rA&1&(7,2,8)&6\,(\mathrm C)&\eta_1^3\eta_6^9/(\eta_2^3\eta_3^9)\\
 \rB&-1&(-9,-3,-27)&9&\eta_9^3/\eta_1^3\\
 \rC&1&(10,3,-9)&6\,(\mathrm B)&\eta_1^4\eta_6^8/(\eta_2^8\eta_3^4)\\
 \rD&1&(11,3,1)&5&t\,(P_1P_4/(P_2P_3))^5\\
 \rE&-1&(-12,-4,-32)&8&\eta_2^2\eta_8^4/(\eta_1^4\eta_4^2)\\
 \rF&-1&(-17,-6,-72)&6\,(\mathrm A)&\eta_2\eta_6^5/(\eta_1^5\eta_3)
\end{array}
\]
Multiplying the recurrence \eqref{eq:typeI} of the row by $\nu^{k+1}$ and
using $\nu^{k+1}=\nu^{k-1}$ shows that $\nu^kA(k)$ satisfies the displayed
recurrence with these parameters; hence $\mathsf t(n)=\nu^nA(n)$ and
$\mathsf z=F(\nu x)$. Define $X_0(t)=\nu\,x(\nu t)$. Then
$x(\nu t)=\nu X_0(t)$, $x(\nu t)^2=X_0(t)^2$, and replacing $t$ by $\nu t$ in
\eqref{eq:mirror-cooper},
\[
 \frac{tX_0'(t)}{X_0(t)}=\frac{\nu t\,x'(\nu t)}{x(\nu t)}
 =F(X_0)^2\bigl(1-\nu\pa\cdot\nu X_0+\pc X_0^2\bigr)
 =\spol(X_0)F(X_0)^2 ,
\]
which is \eqref{eq:mirror-diff}. Each $x(t)$ in the table lies in
$t+t^2\Z[[t]]$ by Step~2 (for $\rD$ directly from the definition of the
$P_h$), hence so does $X_0$, and $X=X_0$ by Step~1.

\emph{Step 4: the six rows of type II with $\pd=0$.} Pair the rows as follows,
with $\pa,\pb,\pc$ the parameters of the upper row $\row$ and
$\pa',\pb',\pc'$ those of the lower row $\row'$:
\[
\begin{array}{c|cccccc}
 \row&\rA&\rB&\rC&\rD&\rE&\rF\\\hline
 \row'&(\delta)&(\zeta)&(\alpha)&(\eta)&(\varepsilon)&(\gamma)
\end{array}
\qquad
 (\pa',\pb',\pc')=(\pa,\pa-2\pb,\pa^2-4\pc).
\]
The relation between the parameters is read off from \cref{tab:rows}. The
identity of Almkvist, van Straten and Zudilin, in the form of
\cite[Theorem~3.2, (3.16)--(3.17), p.~10 of the preprint]{Cooper2024}, applied
with $(\alpha,\beta,\gamma)=(\pa,\pb,-\pc)$ and $\mathsf t(n)=A_\row(n)$,
states that
\[
 x\,F_\row(x)^2=\sum_{n\ge0}\mathsf t^\sharp(n)\Bigl(\frac{x}{s_0}\Bigr)^{n+1},
 \qquad s_0=1-\pa x+\pc x^2=\spol_\row(x),
\]
where $\mathsf t^\sharp(0)=1$ and
$(n+1)^3\mathsf t^\sharp(n+1)=-(2n+1)(\pa n^2+\pa n+\pa-2\pb)\mathsf t^\sharp(n)
-(\pa^2-4\pc)n^3\mathsf t^\sharp(n-1)$. The sequence $(-1)^n\mathsf t^\sharp(n)$ then
satisfies \eqref{eq:typeII} with the parameters $(\pa',\pb',\pc')$ and
$\pd'=0$, so $(-1)^n\mathsf t^\sharp(n)=A_{\row'}(n)$, and with $w=-x/s_0$ the
identity becomes
\begin{equation}\label{eq:mirror-square}
 F_{\row'}(w)=s_0\,F_\row(x)^2,\qquad w=-\frac{x}{s_0},
\end{equation}
an identity of power series in $x$. Now specialize $x=X_\row(-t)$, which lies
in $-t+t^2\Z[[t]]$ by Step~3; then $w\in t+t^2\Z[[t]]$ by Step~2. We verify
\eqref{eq:mirror-diff} for $\row'$ and $X_0=w$. First,
$1-\pa w=(s_0+\pa x)/s_0=(1+\pc x^2)/s_0$, so
\[
 \spol_{\row'}(w)=(1-\pa w)^2-4\pc w^2
 =\frac{(1+\pc x^2)^2-4\pc x^2}{s_0^2}=\frac{(1-\pc x^2)^2}{s_0^2},
 \qquad \sqrt{\spol_{\row'}(w)}=\frac{1-\pc x^2}{s_0},
\]
the square root with constant term $1$. Second, by \eqref{eq:mirror-diff} for
$\row$ with $t$ replaced by $-t$, $t\,x'/x=s_0F_\row(x)^2$, and
\[
 \frac{tw'}w=\frac{tx'}x-\frac{t\,s_0'}{s_0}
 =\frac{tx'}x\cdot\frac{s_0-x(-\pa+2\pc x)}{s_0}
 =\frac{tx'}x\cdot\frac{1-\pc x^2}{s_0}
 =(1-\pc x^2)F_\row(x)^2 .
\]
Third, by \eqref{eq:mirror-square},
$\sqrt{\spol_{\row'}(w)}\,F_{\row'}(w)=(1-\pc x^2)F_\row(x)^2$. The last two
expressions agree, so $w$ satisfies \eqref{eq:mirror-diff} for $\row'$, and
\begin{equation}\label{eq:mirror-pair}
 X_{\row'}(t)=-\frac{x}{1-\pa x+\pc x^2},\qquad x=X_\row(-t).
\end{equation}

\emph{Step 5: the rows $s_7$, $s_{10}$, $s_{18}$.} Define
\[
 h_7=\frac{\eta_7^4}{\eta_1^4},\qquad
 h_{10}=\frac{\eta_2^4\eta_{10}^4}{\eta_1^4\eta_5^4},\qquad
 h_{18}=\frac{\eta_1^2\eta_2^2\eta_9^2\eta_{18}^2}
                {\eta_3^4\eta_6^4},
\]
which lie in $t+t^2\Z[[t]]$ by Step~2, and
\[
 X_{s_7}=\frac{h_7}{1+13h_7+49h_7^2},\quad
 X_{s_{10}}=\frac{h_{10}}{(1+4h_{10})^2},\quad
 X_{s_{18}}=\frac{h_{18}}{(1+3h_{18})^2},
\]
which lie in $t+t^2\Z[[t]]$ as well. For $s_7$ and $s_{18}$,
\cite[Theorem~3.1, p.~8 of the author copy]{Cooper2012} is stated with
$x_7=1/h_7$, $x_{18}=1/h_{18}$, $y_7=x_7/(x_7^2+13x_7+49)$ and
$y_{18}=x_{18}/(x_{18}+3)^2$, which are the two series $X_{s_7},X_{s_{18}}$
above, and asserts
\[
 t\frac{d}{dt}\log y_7=\mathsf z_7\sqrt{1-26y_7-27y_7^2},\qquad
 t\frac{d}{dt}\log y_{18}=\mathsf z_{18}\sqrt{1-28y_{18}+192y_{18}^2},
\]
with $\mathsf z_7=\sum_ks_7(k)y_7^k$ and
$\mathsf z_{18}=\sum_ks_{18}(k)y_{18}^k$. For $s_{10}$,
\cite[Theorem~4.2\,(a),\,(c), p.~15 of the preprint]{Cooper2024} is stated
with $1/X=1/h_{10}+8+16h_{10}$, that is, $X=X_{s_{10}}$, and asserts
$t\,X'/X=\mathsf Z\sqrt{(1+4X)(1-16X)}$ with
$\mathsf Z=\sum_n\bigl(\sum_j\binom nj^4\bigr)X^n$. The three radicands are
$\spol=1-2\pa z+\pc z^2$ for the parameters $(\pa,\pc)=(13,-27)$,
$(14,192)$ and $(6,-64)$ of \cref{tab:rows}, and the three series are the
generating series $F$ of the rows. These are the remaining instances of
\eqref{eq:mirror-diff}.

By Steps~3 to~5 and Step~1, for every row $X$ is one of the series exhibited,
and by Step~2 both $X$ and $\mathfrak q$ have integer coefficients.
\end{proof}

\subsection{The horizontal matrix and the Frobenius lift}
The integrality of $\mathfrak q$ is now converted into integrality of the
matrix that compares the solutions of $\mathcal L$ at $z$ and at $z^p$, and
into the Gauss congruences for the coefficients of $\rho$. We work over formal
series at the origin.

For a prime $p$ write $S^\sigma(z)=S(z^p)$ for a series or a matrix of series
$S$, and put
\[
 \omega_p=p\,\ft-\ft^\sigma .
\]
Let $\mathsf N$ be the $e\times e$ matrix with ones on the first superdiagonal
and zeros elsewhere, and $\mathsf D_p=\operatorname{diag}(1,p,\ldots,p^{e-1})$;
rows and columns are indexed from $0$. Write
$\mathcal L=\sum_{i=0}^e\spol_i(z)\theta^i$ with $\spol_e=\spol$, and let
$\mathsf A(z)$ be the companion matrix: its rows $0,\ldots,e-2$ have a single
entry $1$, in position $(i,i+1)$, and its last row is
$(-\spol_0/\spol,\ldots,-\spol_{e-1}/\spol)$. Thus for every series, or series
with logarithms, $y$,
\begin{equation}\label{eq:companion}
 \theta\,\mathsf v(y)=\mathsf A\,\mathsf v(y)+\frac{\mathcal Ly}{\spol}\,
 \mathbf e_{e-1},\qquad
 \mathsf v(y)=(y,\theta y,\ldots,\theta^{e-1}y)^{\mathsf T},
\end{equation}
where $\mathbf e_{e-1}$ is the last coordinate vector. Define the lower
triangular matrix
\[
 \mathsf B(z)=
 \begin{pmatrix}
 F&0&0\\
 \theta F& F\rho&0\\
 \theta^2 F&2(\theta F)\rho+F\theta\rho& F\rho^2
 \end{pmatrix}
\]
for $e=3$, and its upper left $2\times2$ block for $e=2$. Since $F,\rho\in
1+z\Z[[z]]$ by \cref{cor:D-denominators}, the matrix $\mathsf B$ has integer
coefficients, $\mathsf B(0)=I$, its diagonal entries are units of $\Z[[z]]$,
and $\mathsf B^{-1}$ is lower triangular with integer coefficients. Set
\[
 \mathsf H=\mathsf B\exp(\ft\,\mathsf N),\qquad
 \mathsf Y=\mathsf B\exp\bigl((\log z+\ft)\mathsf N\bigr)
 =\mathsf H\exp\bigl((\log z)\mathsf N\bigr).
\]

\InsStmt
\begin{lemma}\label{lem:fundamental}
The columns of $\mathsf Y$ are the vectors $\mathsf v(y_j)$ of the solutions
\[
 y_0=F,\qquad y_1=F(\log z+\ft),\qquad y_2=\tfrac12F(\log z+\ft)^2\quad(e=3)
\]
of $\mathcal L$. Consequently
\begin{equation}\label{eq:frame}
 \theta\mathsf Y=\mathsf A\mathsf Y,\qquad
 \theta\mathsf H=\mathsf A\mathsf H-\mathsf H\mathsf N,\qquad
 \theta \mathsf B=\mathsf A \mathsf B-\rho\, \mathsf B\mathsf N .
\end{equation}
\end{lemma}
\begin{proof}
By \cref{lem:logsol}, $F\log z+G=F(\log z+\ft)$ is a solution, and for $e=3$
the proof of \cref{lem:third-denominator} shows that
$\frac12F(\log z)^2+G\log z+\frac12F\ft^2=\frac12F(\log z+\ft)^2$ is a
solution. Put $u=\log z+\ft$, so that $\theta u=\rho$, and
$\exp(u\mathsf N)=I+u\mathsf N+\frac12u^2\mathsf N^2$. The rows of
$\mathsf B\exp(u\mathsf N)$ are
\begin{align*}
 &(F,\ Fu,\ \tfrac12Fu^2),\\
 &(\theta F,\ (\theta F)u+F\rho,\ \tfrac12(\theta F)u^2+F\rho u),\\
 &\bigl(\theta^2F,\ (\theta^2F)u+2(\theta F)\rho+F\theta\rho,\
 \tfrac12(\theta^2F)u^2+(2(\theta F)\rho+F\theta\rho)u+F\rho^2\bigr),
\end{align*}
and by the product rule each row is $\theta$ applied to the preceding one:
for instance $\theta(\frac12(\theta F)u^2+F\rho u)
=\frac12(\theta^2F)u^2+(\theta F)u\rho+(\theta F)\rho u+F(\theta\rho)u+F\rho^2$.
This proves the first assertion, and $\theta\mathsf Y=\mathsf A\mathsf Y$
follows from \eqref{eq:companion}. Since
$\theta\exp((\log z)\mathsf N)=\mathsf N\exp((\log z)\mathsf N)$,
\[
 \mathsf A\mathsf H\exp((\log z)\mathsf N)=\theta\mathsf Y
 =(\theta\mathsf H+\mathsf H\mathsf N)\exp((\log z)\mathsf N),
\]
which gives the second identity. Finally
$\theta\mathsf H=(\theta\mathsf B+(\theta\ft)\mathsf B\mathsf N)\exp(\ft\mathsf N)$,
so $\theta\mathsf B+(\theta\ft)\mathsf B\mathsf N
=\mathsf A\mathsf B-\mathsf B\mathsf N$, and $1+\theta\ft=\rho$ gives the
third.
\end{proof}

\OrigStmt{2}
\begin{theorem}\label{thm:formal-frobenius}
For all fifteen rows and every prime $p$ the following statements hold.
\begin{enumerate}[label=\textup{(\roman*)}]
\item $\omega_p\in pz\Zp[[z]]$. The coefficients $\rho_j=[z^j]\rho$ satisfy
\[
 \rho_{p^r m}-\rho_{p^{r-1}m}\in p^{r+v_p(m)}\Zp
 \qquad(r,m\ge1).
\]
In particular $\rho_{p^wb}\equiv\rho_b\pmod p$ for all $w,b\ge0$.
\item The matrix $\Psi_p=\mathsf H\mathsf D_p(\mathsf H^\sigma)^{-1}$
lies in $M_e(\Zp[[z]])$ and has constant term $\mathsf D_p$. It satisfies
\[
 \theta\Psi_p=\mathsf A\Psi_p-p\Psi_p\mathsf A^\sigma,\qquad
 \Psi_p=\mathsf B\mathsf D_p\exp(\omega_p\mathsf N)(\mathsf B^\sigma)^{-1}.
\]
Its column $j$ lies in $p^{j-v_p(j!)}\Zp[[z]]^e$.
\item For the lift $\phi(z)=X(\mathfrak q(z)^p)$ one has
$\phi\in z^p+z^{p+1}\Z[[z]]$ and $\phi\equiv z^p\pmod p$. The matrix
$\Psi_\phi=\mathsf Y\mathsf D_p\mathsf Y(\phi)^{-1}$ equals
$\mathsf B\mathsf D_p \mathsf B(\phi)^{-1}$ and satisfies
$\theta\Psi_\phi=\mathsf A\Psi_\phi-(\theta\phi/\phi)\,\Psi_\phi\,\mathsf A(\phi)$.
Its column $j$ lies in $p^j\Zp[[z]]^e$, also for $p=2$.
\end{enumerate}
\end{theorem}
\begin{proof}
\emph{(i).} By \cref{prop:mirror}, $\mathfrak Y=\mathfrak q/z=\exp(\ft)$ lies in
$1+z\Z[[z]]$. Reduction modulo $p$ gives
$\mathfrak Y^p\equiv\mathfrak Y^\sigma$, and $\mathfrak Y^\sigma$ is a unit, so
$\mathfrak Y^p/\mathfrak Y^\sigma=1+pS$ with $S\in z\Zp[[z]]$. Therefore
\[
 \omega_p=\log\frac{\mathfrak Y^p}{\mathfrak Y^\sigma}
 =\sum_{k\ge1}\frac{(-1)^{k-1}p^k}{k}S^k\in pz\Zp[[z]],
\]
because $k-v_p(k)\ge1$ for all $k\ge1$ and all primes. From
$\rho=1+\theta\ft$ we get $\ft=\sum_{j\ge1}\rho_jz^j/j$, hence for
$n=p^rm$ with $r,m\ge1$
\[
 [z^{n}]\omega_p=\frac{p\rho_{n}}{n}-\frac{\rho_{n/p}}{n/p}
 =\frac{\rho_{p^rm}-\rho_{p^{r-1}m}}{p^{r-1}m}\in p\Zp ,
\]
which is the stated bound. Iterating it with $r=w,w-1,\ldots,1$ and $m$
replaced by $p^{w-r}b$ gives $\rho_{p^wb}\equiv\rho_b\pmod p$ for $b\ge1$, and
$\rho_0=1$.

\emph{(ii).} Since $(\mathsf N\mathsf D_p)_{i,i+1}=p^{i+1}$ and
$(\mathsf D_p\mathsf N)_{i,i+1}=p^i$, we have
$\mathsf N\mathsf D_p=p\,\mathsf D_p\mathsf N$, and therefore
$\exp(c\mathsf N)\mathsf D_p=\mathsf D_p\exp(pc\mathsf N)$ for every series
$c$. Hence
\[
 \Psi_p=\mathsf B\exp(\ft\mathsf N)\mathsf D_p\exp(-\ft^\sigma\mathsf N)
 (\mathsf B^\sigma)^{-1}
 =\mathsf B\mathsf D_p\exp\bigl((p\ft-\ft^\sigma)\mathsf N\bigr)
 (\mathsf B^\sigma)^{-1},
\]
which is the factorization. For a series $S$,
$\theta(S^\sigma)=p(\theta S)^\sigma$; with \eqref{eq:frame},
$\theta(\mathsf H^\sigma)=p(\mathsf A^\sigma\mathsf H^\sigma
-\mathsf H^\sigma\mathsf N)$. Differentiating
$\Psi_p\mathsf H^\sigma=\mathsf H\mathsf D_p$,
\[
 (\theta\Psi_p)\mathsf H^\sigma
 +p\Psi_p(\mathsf A^\sigma\mathsf H^\sigma-\mathsf H^\sigma\mathsf N)
 =(\mathsf A\mathsf H-\mathsf H\mathsf N)\mathsf D_p .
\]
Here $p\Psi_p\mathsf H^\sigma\mathsf N=p\mathsf H\mathsf D_p\mathsf N
=\mathsf H\mathsf N\mathsf D_p$, so the two terms with $\mathsf N$ cancel and
$\theta\Psi_p=\mathsf A\Psi_p-p\Psi_p\mathsf A^\sigma$.

In $\mathsf D_p\exp(\omega_p\mathsf N)$ the entry $(i,j)$ vanishes for $i>j$
and equals $p^i\omega_p^{j-i}/(j-i)!$ for $i\le j$. By (i) its valuation is at
least $i+(j-i)-v_p((j-i)!)\ge c_j$, where $c_j=j-v_p(j!)$. For $j=0,1,2$
these numbers are $0,1,2-v_p(2)$; they are nondecreasing. Thus column $j$ of
$\mathsf D_p\exp(\omega_p\mathsf N)$ lies in $p^{c_j}\Zp[[z]]^e$. Right
multiplication by the lower triangular integral matrix
$(\mathsf B^\sigma)^{-1}$ replaces column $j$ by a combination of the columns
$l\ge j$, which lies in $p^{c_j}\Zp[[z]]^e$ because $c_l\ge c_j$; left
multiplication by the integral matrix $\mathsf B$ preserves this. In
particular $\Psi_p$ is integral, and its constant term is
$\mathsf B(0)\mathsf D_p\exp(0)\mathsf B(0)^{-1}=\mathsf D_p$.

\emph{(iii).} By \cref{prop:mirror}, $\mathfrak q^p\in z^p+z^{p+1}\Z[[z]]$ and
$X\in t+t^2\Z[[t]]$, so $\phi=X(\mathfrak q^p)\in z^p+z^{p+1}\Z[[z]]$. Modulo
$p$, $\mathfrak q(z)^p\equiv\mathfrak q(z^p)$, and since $X$ has integer
coefficients, $\phi\equiv X(\mathfrak q(z^p))=z^p$. By construction
$\mathfrak q(\phi)=\mathfrak q^p$. Writing
$\log\phi=p\log z+\log(\phi/z^p)$, where the last logarithm is that of a
series with constant term $1$, the relation $\mathfrak q=z\exp(\ft)$ gives
\[
 \log\phi+\ft(\phi)=p\,(\log z+\ft).
\]
Let $\mathsf Y(\phi)=\mathsf B(\phi)\exp((\log\phi+\ft(\phi))\mathsf N)$ be the
fundamental matrix with $z$ replaced by $\phi$. With $u=\log z+\ft$,
\[
 \Psi_\phi=\mathsf B\exp(u\mathsf N)\,\mathsf D_p\,\exp(-pu\mathsf N)
 \mathsf B(\phi)^{-1}
 =\mathsf B\,\mathsf D_p\exp(pu\mathsf N)\exp(-pu\mathsf N)\mathsf B(\phi)^{-1}
 =\mathsf B\mathsf D_p\mathsf B(\phi)^{-1}.
\]
By the chain rule and \eqref{eq:frame},
$\theta(\mathsf Y(\phi))=(\theta\phi/\phi)\,\mathsf A(\phi)\mathsf Y(\phi)$, and
differentiating $\Psi_\phi\mathsf Y(\phi)=\mathsf Y\mathsf D_p$ gives the
stated equation. Since $\mathsf B(\phi)^{-1}$ is lower triangular and
integral, the entry $(i,j)$ of $\mathsf D_p\mathsf B(\phi)^{-1}$ vanishes for
$i<j$ and is divisible by $p^i$, hence by $p^j$, for $i\ge j$. Left
multiplication by $\mathsf B$ preserves the divisibility of the columns. No
factorial occurs.
\end{proof}

The determinant of $\Psi_p$ is $p^{e(e-1)/2}\det\mathsf B/\det\mathsf B^\sigma$,
a unit multiple of $p^{e(e-1)/2}$; thus $\Psi_p$ becomes invertible after $p$
is inverted.

\subsection{A transverse congruence at every finite truncation}
The vertical law of \cref{thm:vertical} and the Gauss congruences of
\cref{thm:formal-frobenius}\,(i) are combined into one statement about the
truncated quotients $G/F$ along the Frobenius tower. In this subsection
$\mathcal C(\sum a_i z^i)=\sum a_{pi}z^i$ is the Cartier operator in one
variable, and $[\,\cdot\,]_{<d}$ denotes truncation at degree $d-1$. Fix
$d\ge2$, work in $\Qp[z]/(z^d)$, put $w=\ell_p(d-1)$ and, for $r\ge0$,
\[
 \mathsf P_r=[\mathcal C^r F]_{<d}=\sum_{n<d}A(p^rn)z^n,\qquad
 \mathsf G_r=[p^r\mathcal C^r G]_{<d}=\sum_{n<d}p^rD(p^rn)z^n,
\]
\[
 \mathsf V_r=\mathsf G_r/\mathsf P_r,\qquad
 \mathsf T_r=1+\theta \mathsf V_r-[\mathcal C^r\rho]_{<d}.
\]
The inverse of $\mathsf P_r$ is integral since its constant coefficient is
$1$. For $r=0$ and $d\to\infty$ one has $\mathsf V_0=\ft$ and
$\mathsf T_0=0$; the next statement measures how far this persists along the
tower.

\AppStmt
\begin{proposition}\label{prop:transverse}
Let $p\ge5$. For every row, every $d\ge2$ and every $r\ge1$,
\begin{align}
 \mathsf V_r-\mathsf V_{r-1}&\in p^{\lambda r-w}\Zp[z]/(z^d),\notag\\
 \mathsf T_r-\mathsf T_{r-1}&\in p^{\min(r,\lambda r-w)}\Zp[z]/(z^d).
 \label{eq:transverse}
\end{align}
For $d=p$ and every prime $p$, including $2$ and $3$,
$\mathsf T_r-\mathsf T_{r-1}\in p^r\Zp[z]/(z^p)$.
\end{proposition}
\begin{proof}
For $1\le n<d$ we have $\ell_p(n)\le w$. The coefficients of
$\mathsf G_r-\mathsf G_{r-1}$ are the vertical defects $\Delta_r(n)$, which lie
in $p^{\lambda r-\ell_p(n)}\Zp\subseteq p^{\lambda r-w}\Zp$ by
\cref{thm:vertical}. The coefficients of $\mathsf P_r-\mathsf P_{r-1}$ are
$A(p^rn)-A(p^{r-1}n)\in p^{\lambda r}\Zp$ by \eqref{eq:scalar-input}. The
coefficients of $\mathsf G_{r-1}$ are $p^{r-1}D(p^{r-1}n)$, of valuation at
least $r-1-\ell_p(p^{r-1}n)=-\ell_p(n)\ge-w$ by \cref{cor:D-denominators}.
Since $\mathsf P_r,\mathsf P_{r-1}$ are units of $\Zp[z]/(z^d)$,
\[
 \mathsf V_r-\mathsf V_{r-1}
 =\frac{(\mathsf G_r-\mathsf G_{r-1})\mathsf P_{r-1}
 -\mathsf G_{r-1}(\mathsf P_r-\mathsf P_{r-1})}{\mathsf P_r\mathsf P_{r-1}}
 \in p^{\lambda r-w}\Zp[z]/(z^d).
\]
The operator $\theta$ multiplies the coefficient of $z^n$ by $n$ and does not
decrease valuations, and the coefficients of
$[\mathcal C^r\rho-\mathcal C^{r-1}\rho]_{<d}$ are
$\rho_{p^rn}-\rho_{p^{r-1}n}\in p^r\Zp$ by \cref{thm:formal-frobenius}\,(i).
This proves \eqref{eq:transverse}.

Let $d=p$, so that $w=0$ and all coefficients above are integral. For
$p\ge5$ the bound is $\min(r,\lambda r)=r$. For $p=3$ the same computation
applies with the following inputs: $\Delta_r(n)\in3^r\Z_3$ for $n=1,2$,
because the exponents $b_3(\row,r)$ of \cref{thm:vertical} are at least $r$;
and $A(3^rn)\equiv A(3^{r-1}n)\pmod{3^{2r}}$ by
\cref{thm:digit-main}\,(i) with $k=0$. For $p=2$ the ring is $\Q_2[z]/(z^2)$,
in which $\mathsf G_r=2^rD(2^r)z$ and $\mathsf V_r=\mathsf G_r$, so only the
vertical defect $\Delta_r(1)$ enters; it lies in $2^r\Z_2$ because
$b_2(\row,r)\ge r$ in \cref{thm:vertical}.
\end{proof}

\subsection{The matrix seen through two digits}
The first-order digit laws of \cref{thm:digit-main} determine the Frobenius
matrix of the first two solutions modulo $(p^2,z^{p^2})$. For each row take
the matrix of the first two solutions without their logarithms and of their
Euler derivatives,
\[
 \mathsf H_2=\begin{pmatrix}F&G\\\theta F&F+\theta G\end{pmatrix}
 =\begin{pmatrix}F&0\\\theta F&F\rho\end{pmatrix}
 \begin{pmatrix}1&\ft\\0&1\end{pmatrix},
\]
which is the upper left $2\times2$ block of $\mathsf H$; the two forms agree
because $G=F\ft$ and $F+\theta G=(\theta F)\ft+F\rho$. For $e=3$ the comparison
of these two solutions is formed separately from the third. Let
$\mathsf P=[F]_{<p}$, $\mathsf Q=[G]_{<p}$ and
\[
 \mathsf M_{\rm dig}=
 \begin{pmatrix}\mathsf P&p\mathsf Q\\\theta \mathsf P&p(\mathsf P+\theta \mathsf Q)\end{pmatrix}.
\]

\AppStmt
\begin{proposition}\label{prop:digmatrix}
For $p\ge5$, and for $p=3$ outside $s_{18}$,
\begin{equation}\label{eq:digmatrix}
 \mathsf H_2\operatorname{diag}(1,p)(\mathsf H_2^\sigma)^{-1}
 \equiv \mathsf M_{\rm dig}\pmod{(p^2,z^{p^2})}.
\end{equation}
For $s_{18}$ and $p=3$ the congruence holds modulo $(p,z^{p^2})$. The
upper right entry of the left-hand side is $F\omega_p/(F^\sigma\rho^\sigma)$.
\end{proposition}
\begin{proof}
All computations are in $\Qp[z]/(z^{p^2})$. The entries of
$\mathsf H_2^\sigma$ involve only $A(n)$ and $D(n)$ with $n<p$, which are
$p$-integral by \cref{cor:D-denominators}, and
$\det\mathsf H_2^\sigma=(F^2\rho)^\sigma$ is a unit. Hence
\eqref{eq:digmatrix} is equivalent to
$\mathsf H_2\operatorname{diag}(1,p)\equiv\mathsf M_{\rm dig}\mathsf H_2^\sigma$.
Denote the rows of the left-hand side by $\mathsf L_1,\mathsf L_2$ and those
of the right-hand side by $\mathsf R_1,\mathsf R_2$:
\begin{align*}
 \mathsf L_1&=(F,\ pG),&
 \mathsf R_1&=\bigl(\mathsf PF^\sigma+p\mathsf Q(\theta F)^\sigma,\
 \mathsf PG^\sigma+p\mathsf Q(F^\sigma+(\theta G)^\sigma)\bigr),\\
 \mathsf L_2&=(\theta F,\ p(F+\theta G)),&
 \mathsf R_2&=\bigl((\theta\mathsf P)F^\sigma+p(\mathsf P+\theta\mathsf Q)
 (\theta F)^\sigma,\
 (\theta\mathsf P)G^\sigma+p(\mathsf P+\theta\mathsf Q)(F^\sigma+(\theta G)^\sigma)
 \bigr).
\end{align*}

\emph{First row.} Let $0\le n,k<p$. The coefficients of $z^{pn+k}$ in the two
entries of $\mathsf R_1$ are
\[
 A(k)A(n)+pD(k)\,nA(n)=\bigl(A(k)+pnD(k)\bigr)A(n),\qquad
 \bigl(A(k)+pnD(k)\bigr)D(n)+pD(k)A(n).
\]
Those of $\mathsf L_1$ are $A(pn+k)$ and $pD(pn+k)$. By
\cref{thm:digit-main}\,(i) and (ii) with $r=1$, $m=n<p$ and $\ell=0$, the
differences are divisible by $p^2$, respectively by $p$ for $s_{18}$ at $p=3$.
Hence $\mathsf L_1\equiv\mathsf R_1$.

\emph{Second row.} Clearly $\mathsf L_2=\theta\mathsf L_1+(0,p(\mathsf L_1)_1)$,
where $(\cdot)_1$ is the first component. For $\mathsf R_1$ the rule
$\theta(S^\sigma)=p(\theta S)^\sigma$ gives
\begin{align*}
 \theta(\mathsf R_1)_1&=(\theta\mathsf P)F^\sigma+p\mathsf P(\theta F)^\sigma
 +p(\theta\mathsf Q)(\theta F)^\sigma+p^2\mathsf Q(\theta^2F)^\sigma
 =(\mathsf R_2)_1+p^2\mathsf Q(\theta^2F)^\sigma,\\
 \theta(\mathsf R_1)_2&=(\theta\mathsf P)G^\sigma+p\mathsf P(\theta G)^\sigma
 +p(\theta\mathsf Q)(F^\sigma+(\theta G)^\sigma)
 +p^2\mathsf Q\bigl((\theta F)^\sigma+(\theta^2G)^\sigma\bigr)\\
 &=(\mathsf R_2)_2-p\mathsf PF^\sigma
 +p^2\mathsf Q\bigl((\theta F)^\sigma+(\theta^2G)^\sigma\bigr).
\end{align*}
Adding $p(\mathsf R_1)_1=p\mathsf PF^\sigma+p^2\mathsf Q(\theta F)^\sigma$ to
the second line,
\[
 \theta \mathsf R_1+(0,p(\mathsf R_1)_1)-\mathsf R_2
 =p^2\mathsf Q\bigl((\theta^2 F)^\sigma,\,
                  (2\theta F+\theta^2G)^\sigma\bigr).
\]
The right-hand side has $p$-integral coefficients in the truncated ring and
is divisible by $p^2$. Since $\theta$ and multiplication by $p$ preserve
congruences, the first row gives
$\mathsf R_2\equiv\theta\mathsf L_1+(0,p(\mathsf L_1)_1)=\mathsf L_2$.

\emph{The upper right entry.} By the factorization of $\mathsf H_2$ and
$\exp(\ft\mathsf N)\operatorname{diag}(1,p)\exp(-\ft^\sigma\mathsf N)
=\operatorname{diag}(1,p)\exp(\omega_p\mathsf N)$, as in the proof of
\cref{thm:formal-frobenius}\,(ii),
\[
 \mathsf H_2\operatorname{diag}(1,p)(\mathsf H_2^\sigma)^{-1}
 =\begin{pmatrix}F&0\\\theta F&F\rho\end{pmatrix}
 \begin{pmatrix}1&\omega_p\\0&p\end{pmatrix}
 \frac1{(F^2\rho)^\sigma}
 \begin{pmatrix}(F\rho)^\sigma&0\\-(\theta F)^\sigma&F^\sigma\end{pmatrix},
\]
whose upper right entry is $F\omega_p\cdot F^\sigma/(F^2\rho)^\sigma
=F\omega_p/(F^\sigma\rho^\sigma)$.
\end{proof}

Thus the finite digit matrix $\mathsf M_{\rm dig}$ is the reduction of the
$2\times2$ Frobenius matrix in the formal basis, and its transverse entry
$p\mathsf Q$ is the reduction of $F\omega_p/(F^\sigma\rho^\sigma)$. These
constructions do not prove analytic continuation to a global overconvergent
Frobenius structure.
\section{All recurrence coefficients and offsets of arbitrary length}
\label{sec:alloffsets}
The estimate \eqref{eq:longoffset} used only the leading coefficient
of the recurrence. The next theorem removes its factorial loss for $U_K$, and
replaces that loss by $e\ell_p(K)$ for $W_K$. In particular the number
of Taylor terms required for a full block is at most linear in its
number of digits. The proof also identifies the reductions of the
two rescaled series, including all their higher coefficients.

\OrigStmt{1}
\begin{theorem}[Integral rescaling and digit reduction]\label{thm:jetden}
Fix any row, a prime $p$ and an integer $w\ge0$. Put $t=p^w$ and
write $K=tk+l$, where $0\le k<p$ and $0\le l<t$. In $\Zp[[Z]]$ one has
\begin{align}
 U_K(tZ)&\equiv A(l)U_k(Z)\pmod p,\label{eq:jetcart-u}\\
 t^eW_K(tZ)&\equiv A(l)A(t-1)W_k(Z)\pmod p.\label{eq:jetcart-w}
\end{align}
In particular both left sides are integral. For all $K,j\ge0$ this gives
\begin{equation}\label{eq:jetden}
 v_p(J_j(K))\ge-j\ell_p(K),\qquad
 v_p([T^j]W_K(T))\ge-(e+j)\ell_p(K).
\end{equation}
Equivalently, with $d_K=\operatorname{lcm}(1,\ldots,K)$ and $d_0=1$,
the numbers $d_K^jJ_j(K)$ and $d_K^{e+j}[T^j]W_K(T)$ are integers.
\end{theorem}
\begin{proof}
We use the matrices $\mathsf A$, $\mathsf B$, $\mathsf N$ of
\cref{sec:formal} and the third identity of \eqref{eq:frame}.

\emph{Step 1: two inhomogeneous equations.} Write
$\mathcal L=\sum_{i=0}^e\spol_i(z)\theta^i$ and, for a variable $T$,
$\mathcal L_T=\sum_{i=0}^e\spol_i(z)(\theta+T)^i$. By
\eqref{eq:L-on-series}, applied with $k+T$ in place of $k$,
$\mathcal L_T\bigl(\sum_ia_iz^i\bigr)=\sum_{k\ge0}
\bigl(\sum_{i=0}^2c_i(k+T)a_{k-i}\bigr)z^k$. For $a_i=U_i(T)$ the coefficient
vanishes for $k\ge1$ by \eqref{eq:Urec}, and for $k=0$ it is
$c_0(T)U_0=T^e$. For $a_i=W_i(T)$ it vanishes for $k=0$ and $k\ge2$, and for
$k=1$ it is $c_0(1+T)W_1(T)=1$. Hence, with $T=tZ$,
\[
 f_U=\sum_{i\ge0}U_i(tZ)z^i,\qquad
 f_W=t^e\sum_{i\ge0}W_i(tZ)z^i
\]
satisfy
\begin{equation}\label{eq:frame-forcing}
 \mathcal L_{tZ}f_U=t^eZ^e,\qquad \mathcal L_{tZ}f_W=t^ez .
\end{equation}
Both series lie in $\Q[[Z]][[z]]$, because $U_i(T)$ and $W_i(T)$ are regular
at $T=0$.

\emph{Step 2: the frame.} Let $f$ be $f_U$ or $f_W$, and let $v$ be the
column with entries $v_j=(\theta+T)^jf$, $0\le j<e$. As in
\eqref{eq:companion},
$(\theta+T)v=\mathsf Av+\mathbf e_{e-1}\,\mathcal L_Tf/\spol$. Put
$y=\mathsf B^{-1}v$. By \eqref{eq:frame},
\[
 (\theta+T)(\mathsf By)=(\mathsf A\mathsf B-\rho\mathsf B\mathsf N)y
 +\mathsf B(\theta+T)y,
\]
and comparing the two expressions for $(\theta+T)v$,
\[
 (\theta+T)y=\rho\,\mathsf Ny+\mathsf B^{-1}\mathbf e_{e-1}\,
 \frac{\mathcal L_Tf}{\spol}.
\]
Since $\mathsf B$ is lower triangular with last diagonal entry $F\rho^{e-1}$,
$\mathsf B^{-1}\mathbf e_{e-1}=\mathbf e_{e-1}/(F\rho^{e-1})$, and
$\spol F^2\rho^{e-1}=1$ by \cref{lem:wronskian}. Hence
$\mathsf B^{-1}\mathbf e_{e-1}/\spol=F\mathbf e_{e-1}$ and
\begin{equation}\label{eq:frame-y}
 (\theta+T)y_j=\rho\,y_{j+1}\quad(0\le j<e-1),\qquad
 (\theta+T)y_{e-1}=F\cdot\mathcal L_Tf .
\end{equation}
Define $y_{i,j}\in\Q[[Z]]$ by $y_j=t^j\sum_{i\ge0}y_{i,j}z^i$, and recall
$\rho=\sum_{a\ge0}\rho_az^a$. Taking the coefficient of $z^i$ in
\eqref{eq:frame-y} at $T=tZ$, using \eqref{eq:frame-forcing}, and dividing by
$t^{j+1}$, respectively by $t^e$,
\begin{align}
 (i/t+Z)y_{i,j}&=\sum_{a=0}^i \rho_a y_{i-a,j+1}
                    &&(0\le j<e-1),\label{eq:frame-rec}\\
 (i/t+Z)y_{i,e-1}&=
 \begin{cases} Z^e A(i)&(f=f_U),\\ A(i-1)&(f=f_W).\end{cases}
 \label{eq:frame-last}
\end{align}
At $z=0$ we have $\mathsf B(0)=I$ and $v_j(0)=T^jf(0)$, with $f_U(0)=1$ and
$f_W(0)=0$. Hence
\begin{equation}\label{eq:frame-initial}
 y_{0,j}=Z^j\quad(f=f_U),\qquad y_{0,j}=0\quad(f=f_W),
\end{equation}
in agreement with \eqref{eq:frame-rec} and \eqref{eq:frame-last} at $i=0$.

\emph{Step 3: integrality.} For $0<i<pt$ we have $v_p(i)\le w$, so $t/i\in\Zp$
and
\[
 (i/t+Z)^{-1}=\frac ti\sum_{a\ge0}\Bigl(-\frac{tZ}i\Bigr)^a
 \in\Zp[[Z]] ;
\]
if $t\nmid i$, then $t/i\in p\Zp$ and the inverse lies in $p\Zp[[Z]]$. We
claim that for $0\le i<pt$ and $0\le j<e$
\begin{equation}\label{eq:frame-claim}
 y_{i,j}\in\Zp[[Z]],\qquad y_{i,j}\equiv0\pmod p\quad\text{if }t\nmid i .
\end{equation}
For $i=0$ this is \eqref{eq:frame-initial}. Let $0<i<pt$ and assume the claim
for smaller first index. For $j=e-1$, \eqref{eq:frame-last} gives $y_{i,e-1}$
as the product of $(i/t+Z)^{-1}$ and an integral series. For $j<e-1$, in
decreasing order, the right-hand side of \eqref{eq:frame-rec} is integral: the
term $a=0$ is $y_{i,j+1}$, which is already treated, the others have first
index $i-a<i$, and $\rho_a\in\Z$ by \cref{cor:D-denominators}. Multiplying by
$(i/t+Z)^{-1}$ proves \eqref{eq:frame-claim}.

The first row of $\mathsf B$ is $(F,0,\ldots,0)$, so $f=v_0=Fy_0$ and
\begin{equation}\label{eq:frame-conv}
 [z^K]f=\sum_{i=0}^KA(K-i)\,y_{i,0} .
\end{equation}
For $K<pt$ this is integral: $U_K(tZ)\in\Zp[[Z]]$ and
$t^eW_K(tZ)\in\Zp[[Z]]$.

\emph{Step 4: reduction modulo $p$.} By \eqref{eq:frame-claim} only the
indices $i=tv$ with $0\le v<p$ survive modulo $p$. We use three congruences
modulo $p$, for $0\le b,v<p$:
\[
 \rho_{tb}\equiv\rho_b,\qquad
 A(tv)\equiv A(v),\qquad
 A(tv-1)\equiv A(t-1)A(v-1)\quad(v\ge1).
\]
The first is \cref{thm:formal-frobenius}\,(i). The other two follow from the
Lucas congruences $A(pn+k)\equiv A(n)A(k)$, $0\le k<p$, of
\cite[Theorem~3.1]{MalikStraub2016}, applied $w$ times: the digits of $tv$ in
base $p$ are $v$ followed by $w$ zeros, and $tv-1=t(v-1)+(t-1)$ has the
leading digit $v-1$ followed by the $w$ digits of $t-1$.

Put $\tilde y_{v,j}=y_{tv,j}\bmod p$. In \eqref{eq:frame-rec} at $i=tv$ the
terms with $t\nmid a$ vanish modulo $p$, and those with $a=tb$ give
\begin{align*}
 (v+Z)\,\tilde y_{v,j}&\equiv\sum_{b=0}^v\rho_b\,\tilde y_{v-b,j+1}
 &&(0\le j<e-1),\\
 (v+Z)\,\tilde y_{v,e-1}&\equiv
 \begin{cases}Z^eA(v)&(f=f_U),\\ A(t-1)A(v-1)&(f=f_W),\end{cases}
\end{align*}
for $1\le v<p$, with the initial values \eqref{eq:frame-initial}. Let
$y^{(1)}_{v,j}$ be the corresponding series for $w=0$, that is, for $t=1$.
They satisfy the same equations exactly, with $A(t-1)$ replaced by $A(0)=1$.
For $1\le v<p$ the series $v+Z$ is a unit of $\Zp[[Z]]$, so the equations
determine the unknowns modulo $p$ recursively, by induction on $v$ and, for
fixed $v$, on decreasing $j$. For $f_U$ the two systems and their initial
values coincide, hence $\tilde y_{v,j}\equiv y^{(1)}_{v,j}$. For $f_W$ the
initial values are zero and the forcing terms differ by the constant factor
$A(t-1)$, hence $\tilde y_{v,j}\equiv A(t-1)\,y^{(1)}_{v,j}$.

Finally let $K=tk+l$ with $0\le k<p$ and $0\le l<t$. For $0\le v\le k$ the
Lucas congruences give $A(K-tv)=A(t(k-v)+l)\equiv A(k-v)A(l)\pmod p$. By
\eqref{eq:frame-conv} for $t$ and for $1$,
\[
 [z^K]f\equiv\sum_{v=0}^kA(l)A(k-v)\,\tilde y_{v,0}
 \equiv A(l)\,\mathsf c\sum_{v=0}^kA(k-v)\,y^{(1)}_{v,0}
 =A(l)\,\mathsf c\,[z^k]f^{(1)}\pmod p,
\]
where $\mathsf c=1$ for $f_U$ and $\mathsf c=A(t-1)$ for $f_W$, and
$f^{(1)}$ is $\sum_iU_i(Z)z^i$, respectively $\sum_iW_i(Z)z^i$. This is
\eqref{eq:jetcart-u} and \eqref{eq:jetcart-w}.

\emph{Step 5: the denominators.} Let $K\ge1$ and $w=\ell_p(K)$, so that
$t\le K<pt$. By Step~3, $U_K(tZ)=\sum_jJ_j(K)t^jZ^j$ and
$t^eW_K(tZ)=\sum_j[T^j]W_K\cdot t^{e+j}Z^j$ have coefficients in $\Zp$, which
is \eqref{eq:jetden}; for $K=0$ the statement is trivial. Since
$v_p(d_K)=\ell_p(K)$ for every prime $p$, the numbers $d_K^jJ_j(K)$ and
$d_K^{e+j}[T^j]W_K(T)$ are $p$-integral rational numbers for all $p$, hence
integers.
\end{proof}

\InsStmt
\begin{remark}[Generality]\label{rem:jetden-general}
The proof of \cref{thm:jetden} uses the following properties of the row at the
prime $p$, and nothing else: the series $F$ has coefficients in $\Zp$; the
canonical coordinate $\mathfrak q(z)=z\exp(G/F)$ of \cref{sec:formal} lies in
$z+z^2\Zp[[z]]$, which gives $\rho=\theta\mathfrak q/\mathfrak q\in\Zp[[z]]$ and
$\rho_{pj}\equiv\rho_j\pmod p$; and $A$ satisfies the Lucas congruences
$A(pn+k)\equiv A(n)A(k)\pmod p$ for $0\le k<p$. The identity
$\spol F^2\rho^{e-1}=1$ of \cref{lem:wronskian} holds for arbitrary parameters.
Hence \eqref{eq:jetcart-u}, \eqref{eq:jetcart-w} and \eqref{eq:jetden} hold for
every recurrence of the form \eqref{eq:typeI} or \eqref{eq:typeII} with
parameters in $\Zp$ that has these three properties. In the same way,
\cref{prop:cocycle,prop:transfer,lem:tail} hold for arbitrary $p$-integral
parameters, and \cref{thm:direct-poly,thm:direct-central,thm:dual-multivar,thm:dual-central-all,thm:vertex-transfer}
are statements about families of sums that contain the fifteen rows as
special cases.
\end{remark}

For instance, when $K=p^w$ we obtain $U_K(p^wZ)\equiv U_1(Z)\bmod p$
and $p^{ew}W_K(p^wZ)\equiv A(p^w-1)/(1+Z)^e\bmod p$.
The second denominator bound at $j=0$ is attained whenever $A(p-1)$
is a unit, by Lucas. For the first bound, equality at $j$ holds if
$[Z^j]U_1(Z)$ is a unit. These are tests on the original recurrence
coefficients, independent of a choice of interpolation.

\subsection{Taylor orders that retain a prescribed precision}
The integrality of the rescaled responses determines how many Taylor terms are
needed for an offset of arbitrary length.
Let $r,m\ge1$, $q=p^r$, $N=qm$, $M=N/p$ and $0\le K<q$.
Put $w=\ell_p(K)$, $\nu=r-w>0$ and $\ell=\ell_p(m)$.
Write $[f]_{<h}$ for the truncation in the argument of $f$, including
$[f]_{<0}=0$. For any $h,j\ge0$, \eqref{eq:jetden} gives
\begin{align}
 v_p\bigl([\xi^j](U_K-[U_K]_{<h})(N+q\xi)\bigr)&\ge h\nu,\notag\\
 v_p\bigl([\xi^j](W_K-[W_K]_{<h})(N+q\xi)\bigr)&\ge h\nu-ew.
 \label{eq:tail-all}
\end{align}
Indeed the monomial of degree $i\ge\max(h,j)$ is multiplied by
$\binom ij N^{i-j}q^j$, of valuation at least $ir$. The resulting
bounds tend to infinity, justifying coefficientwise evaluation.

Put $\varsigma=e$ for $\sR(x)=\pc x^e$ and $\varsigma=2$ for the three
Cooper rows. Define
\[
 a_*=\begin{cases}\lambda r&p\ge5,\\2r&p=2,3,\end{cases}
 \quad b^\circ=\min(a_*,b_p(\row,r)),\qquad
 A^\circ_M=\begin{cases}\epsilon_\row^M A(M)&p=2,\\A(M)&p>2,\end{cases}
\]
using the signs of \cref{thm:dyadic} and the exponents of
\cref{thm:vertical}. The logarithmic column is kept in the original sign convention.
\OrigStmt{2}
\begin{theorem}[Corrected full-block formula]\label{thm:alloffsets}
For every row and prime put
\[
 h=\left\lceil\frac{a_*}{\nu}\right\rceil,\qquad
 g=\max\left(0,\left\lceil\frac{a_*+ew-\varsigma r}{\nu}\right\rceil\right),
 \qquad U^\flat=[U_K]_{<h},\quad W^\flat=[W_K]_{<g}.
\]
With the boundary data $\bz,\bo$ of \eqref{eq:boundary-data}, all offsets $0\le K<p^r$
satisfy
\begin{align}
 A(N+K)&\equiv U^\flat(N) A^\circ_M-W^\flat(N)\,\bz
                 \pmod{p^{a_*}},\label{eq:alloffset-a}\\
 qD(N+K)&\equiv U^\flat(N)\,p^{r-1}D(M)+q(U^\flat)'(N)A^\circ_M\notag\\
 &\quad-qW^\flat(N)\,\bo-q(W^\flat)'(N)\,\bz
                 \pmod{p^{b^\circ-\ell}}.\label{eq:alloffset-d}
\end{align}
The preceding-index data in this formula are at the upper scale.
\end{theorem}
\begin{proof}
At $k=0$ the scalar results give $A(N)-A^\circ_M\in p^{a_*}\Zp$,
since $\epsilon_\row^N=1$ for $p=2$. Also $qD(N)-p^{r-1}D(M)\in
p^{b_p(\row,r)-\ell}\Zp$. By \eqref{eq:tail-all}, $U_K(N)$ and
$qU'_K(N)$ are integral, and the two truncation errors are in
$p^{h\nu}\Zp\subseteq p^{a_*}\Zp$. Multiplication by $p^{r-1}D(M)$ costs
at most $\ell$ powers. The errors in $W_K(N),qW_K'(N)$ are in
$p^{g\nu-ew}\Zp$. By \cref{lem:preceding}, multiplication by $\bz$
adds at least $\varsigma r$ powers and multiplication by $q\bo$ adds
at least $\varsigma r-\ell$. Since $g\nu-ew+\varsigma r\ge a_*$ even if
$g=0$, substitution in \eqref{eq:trA} and \eqref{eq:trD} proves both
claims.
\end{proof}

For $K<p$ and target $2r$, these orders become $h=2$ and $g=0$.
At $p=5$, $r=2$, $K=5$ in row $\rA$, asking only for $2r$ gives
$h=4$ and $g=2$ by the same proof with $a_*$ reduced to $2r$.
For $m=1$ the actual polynomials in this example are
\begin{align*}
 U^\flat(T)&=2252+\frac{42631}{10}T+\frac{665053}{1800}T^2
                  -\frac{182575489}{108000}T^3,\\
 W^\flat(T)&=\frac{208384}{225}-\frac{9160313}{6750}T .
\end{align*}
They follow by the coefficient recurrence in \cref{sec:main}, using
$W_1(T)=(1+T)^{-2}$ for the second one. With $\bz=-8\cdot25^2 A(24)$
we find $U^\flat(25)A(5)\equiv609$ and $W^\flat(25)\,\bz\equiv300$
modulo $625$. Their difference is $309$, the residue of $A(30)$.
The uncorrected expression of \cref{ex:long-offset} gives $284$.
In general $h\le3r$ and $g\le4r$ since $e\le3$, $\varsigma\ge2$ and
$w<r$. The uniform precision thus does not require an exponentially
long Taylor expansion.

\subsection{Full blocks for higher coefficients}
The same formula holds for all jets simultaneously.
For any $d_0\ge0$ let
$\mathcal U(i,V)=\sum_{j=0}^{d_0} J_j(i)V^j$ and work modulo
$\xi^{d_0+1}$. Set $Y=N+q\xi$. The cocycle identity
\eqref{eq:cocycle} at $T=q\xi$, read modulo $\xi^{d_0+1}$, gives
\[
 \mathcal U(N+K,q\xi)=U_K(Y)\mathcal U(N,q\xi)
   -W_K(Y)\sR(Y)\mathcal U(N-1,q\xi).
\]
To evaluate this expression modulo $p^a$ for an arbitrary positive
integer $a$, it suffices to use the following orders for $U_K,W_K$.
\[
 h=\left\lceil\frac{a+d_0\ell}{\nu}\right\rceil,\qquad
 g=\max\left(0,\left\lceil
       \frac{a+d_0\ell+ew-\beta r}{\nu}\right\rceil\right),
 \quad
 \beta=\begin{cases} e&\sR(x)=\pc x^e,\\1&\text{otherwise}.\end{cases}
\]
Indeed \eqref{eq:jetden} bounds the scaled coefficients at $N,N-1$
below by $-d_0\ell$, and $\sR(Y)$ contributes $\beta r$ powers.
Adding these valuations to \eqref{eq:tail-all} proves sufficiency.
For $e=3$ and $d_0=2$, \cref{cor:dual-block} at $k=0$ also permits
replacing $\mathcal U(N,q\xi)$ by $\mathcal U(M,(q/p)\xi)$ through
the precision \eqref{eq:third-bounds}. In the exceptional dyadic
constant term retain $A(N)$, or use the weaker modulus stated there.
Products with $U_K(Y)$ preserve the resulting common precision by
\eqref{eq:tail-all}. For still higher coefficients the identity is
a transfer from the upper initial data and makes no unproved radial
substitution.

\appendix
\section{Integer certificates for the two order-three operators}\label{app:dz}
This appendix specifies the two vectors required in
\eqref{eq:dz-certificate}, including the finite arithmetic for checking
the identity. All triples in coefficient columns represent polynomials
$b_0+b_1 n+b_2 n^2$ in \emph{twice} the vector $B$.
Write $\Lambda=\sum_v l_v x^v$ and $2B_i=\sum_{u,h} b_{i,u,h}x^u n^h$.
For the signed model use the following orbit convention. A pair
$(\pi,s)$ sends $x_i$ to $s_i x_{\pi(i)}$, with $\pi\in S_4$,
$s_i=\pm1$, $s_4=1$. Retain it exactly when
\[
 l_{\pi v}=s^v l_v\quad(v\in\operatorname{supp}\Lambda_\delta),
 \qquad (\pi v)_{\pi(i)}=v_i,\quad s^v=\prod_i s_i^{v_i}.
\]
For an explicit check, the terms other than $3$ have exponents obtained
by permuting $(2,0,-1,-1)$. In the matrix below the row is the position
of $2$ and the column the position of $0$. Expansion of \eqref{eq:d-model}
gives the following signs.
\[
 \begin{pmatrix}
 0&-1&1&-1\\
 1&0&1&1\\
 -1&-1&0&1\\
 1&-1&-1&0
 \end{pmatrix}.
\]
For each permutation, test the eight possible triples $(s_1,s_2,s_3)$
against these twelve entries. Exactly one passes for each permutation.
Equivalently the sign product on the two remaining positions must be the
quotient of the permuted and original matrix entries. For instance the adjacent transpositions $(12),(23),(34)$
have sign triples $(1,1,-1),(-1,-1,-1),(1,-1,1)$ respectively,
by substitution. These generate lifts of all permutations after
normalizing the common sign. The three pairs
containing position four determine the three signs immediately, and the
other pairs check consistency. Composition of these transformations
up to common sign acts on degree-zero monomials, so the resulting action
is a group. For each entry $(u,i)$ of the next table place its polynomial,
multiplied by $s^u$, at $(\pi u,\pi(i))$ for all retained pairs.
Repeated positions from the same row are filled once, with the same sign.
Equivalently average the signed images over the stabilizer multiplicity.
All unlisted coefficients are zero.

\begin{center}\small\begin{tabular}{crr}\toprule $u$&$i$&$(b_0,b_1,b_2)$\\\midrule
$(-2,-2,0,4)$ & $1$ & $(-1,-2,-1)$\\
$(-2,-2,0,4)$ & $3$ & $(-62,-51,11)$\\
$(-2,-2,1,3)$ & $1$ & $(-87,29,2)$\\
$(-2,-2,2,2)$ & $1$ & $(-60,77,-9)$\\
$(-2,-1,-1,4)$ & $1$ & $(-2,57,-14)$\\
$(-2,-1,-1,4)$ & $2$ & $(-63,8,-2)$\\
$(-2,-1,0,3)$ & $1$ & $(-87,23,-7)$\\
$(-2,-1,0,3)$ & $2$ & $(180,-43,5)$\\
$(-2,-1,0,3)$ & $3$ & $(-6,-12,0)$\\
$(-2,-1,1,2)$ & $1$ & $(33,-5,-3)$\\
$(-2,-1,1,2)$ & $2$ & $(-86,34,12)$\\
$(-2,-1,1,2)$ & $3$ & $(32,-65,11)$\\
$(-2,0,0,2)$ & $2$ & $(-180,46,10)$\\
$(-2,0,1,1)$ & $1$ & $(-1,-5,-10)$\\
$(-2,0,1,1)$ & $2$ & $(237,0,0)$\\
$(-1,-1,0,2)$ & $1$ & $(-3,0,0)$\\
\bottomrule\end{tabular}\end{center}

For $\Lambda_\zeta$ the next table gives the three components directly,
without orbit expansion. In each case the identity check is the
following integer convolution. Let $c^{(j)}_v=[x^v]\Lambda^j$, computed by
$c^{(1)}_v=l_v$, $c^{(j+1)}_v=\sum_t l_t c^{(j)}_{v-t}$.
For $h=0,1,2,3$ use $\alpha_h=(1,3,3,1)_h$ and
$\beta_h=(\pb,\pa+2\pb,3\pa,2\pa)_h$ with zero-based indexing. Direct substitution
in the coefficient arrays gives
\begin{align*}
 \sum_{i,u+v=t}l_v
 \bigl((u_i-v_i)b_{i,u,h}+v_i b_{i,u,h-1}\bigr)
 =2\left(\alpha_h c^{(3)}_t-\beta_h c^{(2)}_t
             +\mathbf1_{h=3}\pc\,l_t\right).
\end{align*}
For an alternative order of the same check, initialize a zero array.
For every table coefficient $b_{i,u,h}$ and every term $l_v$ add
$(u_i-v_i)l_v b_{i,u,h}$ at $(u+v,h)$ and $v_i l_v b_{i,u,h}$ at
$(u+v,h+1)$. Subtract the right side at every position in the union
of supports. At each of the four degrees the number of nonzero
remainders is zero for both tables. The coefficient formula follows
because an Euler derivative multiplies a monomial by its corresponding
exponent. It proves \eqref{eq:dz-certificate} as an identity in $n$.

\begingroup\small\setlength{\tabcolsep}{5pt}\begin{longtable}{rrrr}\toprule $u$&$2B_x$&$2B_y$&$2B_z$\\\midrule\endhead
$(-2,-2,-2)$ & $(-1292,-1396,-104)$ & $(360,464,104)$ & $(930,928,-2)$\\
$(-2,-2,-1)$ & $(-5466,-2880,-64)$ & $(3598,2482,300)$ & $(2246,1998,-248)$\\
$(-2,-2,0)$ & $(-3792,-1038,246)$ & $(2180,2336,20)$ & $(1032,262,-770)$\\
$(-2,-2,1)$ & $(320,404,226)$ & $(-1668,-594,-478)$ & $(-954,-1758,-804)$\\
$(-2,-2,2)$ & $(-62,-42,20)$ & $(-610,-912,-302)$ & $(-670,-950,-280)$\\
$(-2,-1,-2)$ & $(-1288,-1796,-148)$ & $(836,1100,264)$ & $(560,1456,84)$\\
$(-2,-1,-1)$ & $(-7054,-1314,76)$ & $(5912,4330,644)$ & $(2914,2642,-82)$\\
$(-2,-1,0)$ & $(-3736,364,78)$ & $(2480,3638,182)$ & $(1744,400,-540)$\\
$(-2,-1,1)$ & $(248,-472,-264)$ & $(-1340,-138,-516)$ & $(-1280,-1042,-488)$\\
$(-2,-1,2)$ & $(-64,-110,-108)$ & $(-462,-774,-312)$ & $(-670,-256,-114)$\\
$(-2,0,-2)$ & $(-106,-428,-34)$ & $(632,864,232)$ & $(-226,636,110)$\\
$(-2,0,-1)$ & $(-1736,1016,134)$ & $(2730,2468,486)$ & $(512,262,110)$\\
$(-2,0,0)$ & $(32,-10,-174)$ & $(922,1872,278)$ & $(-74,16,98)$\\
$(-2,0,1)$ & $(-58,-46,-142)$ & $(494,692,8)$ & $(-812,370,78)$\\
$(-2,0,2)$ & $(-2,-24,-22)$ & $(148,138,-10)$ & $(0,-20,-20)$\\
$(-2,1,-2)$ & $(-72,24,24)$ & $(196,284,88)$ & $(144,108,24)$\\
$(-2,1,-1)$ & $(300,696,112)$ & $(628,756,174)$ & $(-528,-276,-14)$\\
$(-2,1,0)$ & $(254,360,32)$ & $(662,626,132)$ & $(-826,-518,-42)$\\
$(-2,1,1)$ & $(14,46,2)$ & $(166,236,46)$ & $(-154,-134,-4)$\\
$(-2,2,-2)$ & $(38,52,14)$ & $(40,56,16)$ & $0$\\
$(-2,2,-1)$ & $(208,260,52)$ & $(212,136,32)$ & $(-132,-156,-24)$\\
$(-2,2,0)$ & $(38,52,14)$ & $(40,56,16)$ & $(-132,-156,-24)$\\
$(-1,-2,-2)$ & $(-1144,-1214,-70)$ & $(1200,1434,122)$ & $(88,-1486,-160)$\\
$(-1,-2,-1)$ & $(-4886,-2504,8)$ & $(5274,82,-206)$ & $(44,-2888,-202)$\\
$(-1,-2,0)$ & $(-3594,-798,312)$ & $(3704,-1456,-304)$ & $(-152,-1388,130)$\\
$(-1,-2,1)$ & $(424,526,256)$ & $(-508,-254,72)$ & $(-194,-78,226)$\\
$(-1,-2,2)$ & $(-54,-32,22)$ & $(-28,-128,48)$ & $(-86,-92,54)$\\
$(-1,-1,-2)$ & $(-964,-1536,-80)$ & $(1928,2462,314)$ & $(-200,-784,-158)$\\
$(-1,-1,-1)$ & $(-6308,-1114,116)$ & $(9958,82,-206)$ & $(-814,-1788,-312)$\\
$(-1,-1,0)$ & $(-3542,450,58)$ & $(4402,-1428,-296)$ & $(-1018,-1326,-116)$\\
$(-1,-1,1)$ & $(340,-450,-282)$ & $(-246,-338,62)$ & $(-472,-342,94)$\\
$(-1,-1,2)$ & $(-50,-76,-80)$ & $(52,-106,68)$ & $(-84,-36,56)$\\
$(-1,0,-2)$ & $(332,-174,46)$ & $(1260,1384,280)$ & $(-246,0,0)$\\
$(-1,0,-1)$ & $(-1522,1192,132)$ & $(5966,0,0)$ & $(-286,0,0)$\\
$(-1,0,0)$ & $(76,-66,-304)$ & $(1538,0,0)$ & $(-176,0,0)$\\
$(-1,0,1)$ & $(-14,-32,-160)$ & $(362,-22,12)$ & $(-76,0,0)$\\
$(-1,0,2)$ & $(0,-20,-20)$ & $(80,22,20)$ & $(2,-12,6)$\\
$(-1,1,-2)$ & $(0,250,94)$ & $(616,412,104)$ & $(282,0,0)$\\
$(-1,1,-1)$ & $(404,826,120)$ & $(1672,0,0)$ & $0$\\
$(-1,1,0)$ & $(286,410,24)$ & $(882,0,0)$ & $(228,0,0)$\\
$(-1,1,1)$ & $(30,62,8)$ & $(100,62,22)$ & $(-20,0,0)$\\
$(-1,2,-2)$ & $(88,124,36)$ & $(84,56,16)$ & $0$\\
$(-1,2,-1)$ & $(264,342,78)$ & $(390,0,0)$ & $0$\\
$(-1,2,0)$ & $(44,62,18)$ & $(42,28,8)$ & $0$\\
$(0,-2,-2)$ & $(148,182,34)$ & $(-142,-172,-30)$ & $(140,168,28)$\\
$(0,-2,-1)$ & $(580,376,72)$ & $(-288,0,0)$ & $(208,256,48)$\\
$(0,-2,0)$ & $(198,240,66)$ & $(-42,-4,-2)$ & $(106,136,30)$\\
$(0,-2,1)$ & $(104,122,30)$ & $(-8,14,6)$ & $(38,44,6)$\\
$(0,-2,2)$ & $(8,10,2)$ & $(-2,-8,-6)$ & $(0,-4,-4)$\\
$(0,-1,-2)$ & $(340,274,74)$ & $(-382,-172,-30)$ & $(228,0,0)$\\
$(0,-1,-1)$ & $(766,228,52)$ & $(-404,0,0)$ & $(178,0,0)$\\
$(0,-1,0)$ & $(202,100,-14)$ & $(-100,0,0)$ & $0$\\
$(0,-1,1)$ & $(92,22,-18)$ & $(-18,0,0)$ & $(16,0,0)$\\
$(0,-1,2)$ & $(14,34,28)$ & $(6,6,0)$ & $(2,10,10)$\\
$(0,0,-2)$ & $(484,306,102)$ & $0$ & $(-152,0,0)$\\
$(0,0,-1)$ & $(238,192,-8)$ & $0$ & $(-230,0,0)$\\
$(0,0,0)$ & $(68,-28,-118)$ & $(6,0,0)$ & $(-84,0,0)$\\
$(0,0,1)$ & $(44,14,-18)$ & $0$ & $(2,0,0)$\\
$(0,0,2)$ & $(2,4,2)$ & $(8,14,6)$ & $(2,4,2)$\\
$(0,1,-2)$ & $(116,288,96)$ & $(288,0,0)$ & $0$\\
$(0,1,-1)$ & $(116,132,-4)$ & $(164,0,0)$ & $0$\\
$(0,1,0)$ & $(44,64,-2)$ & $(66,0,0)$ & $0$\\
$(0,1,1)$ & $(16,16,6)$ & $(10,14,6)$ & $(2,0,0)$\\
$(0,2,-2)$ & $(64,96,32)$ & $(48,0,0)$ & $0$\\
$(0,2,-1)$ & $(64,96,32)$ & $(48,0,0)$ & $0$\\
$(0,2,0)$ & $(6,10,4)$ & $(2,4,2)$ & $0$\\
$(1,-1,-2)$ & $(16,14,6)$ & $(-8,0,0)$ & $(6,0,0)$\\
$(1,-1,-1)$ & $(20,28,12)$ & $(-4,0,0)$ & $0$\\
$(1,-1,0)$ & $(8,14,6)$ & $(-4,0,0)$ & $(-2,0,0)$\\
$(1,0,-2)$ & $(48,56,24)$ & $(-12,0,0)$ & $0$\\
$(1,0,-1)$ & $(24,16,-6)$ & $(-6,0,0)$ & $0$\\
$(1,0,0)$ & $(24,28,12)$ & $(-4,0,0)$ & $0$\\
$(1,1,-2)$ & $(48,70,30)$ & $0$ & $(-6,0,0)$\\
$(1,1,-1)$ & $(12,2,-12)$ & $0$ & $0$\\
$(1,1,0)$ & $(12,14,6)$ & $0$ & $(2,0,0)$\\
$(1,2,-2)$ & $(16,28,12)$ & $(4,0,0)$ & $0$\\
$(1,2,-1)$ & $(8,14,6)$ & $(2,0,0)$ & $0$\\
$(2,0,-2)$ & $(2,4,2)$ & $0$ & $0$\\
$(2,1,-2)$ & $(4,8,4)$ & $0$ & $0$\\
$(2,2,-2)$ & $(2,4,2)$ & $0$ & $0$\\
\bottomrule\end{longtable}\endgroup

\section{Expanded forms of the telescoping certificates}\label{app:expanded}
The certificates of \cref{sec:direct-certificates,sec:dual-five} are finite
identities between polynomials or rational functions. They are recorded here
in expanded form, so that each can be checked coefficient by coefficient.

\subsection{The six polynomial certificates of Lemma~\ref{lem:direct-gosper}}
Recall $y=x+1-k$. For the rows $\rA,\rD,(\gamma),s_{10}$ let $\mathscr C_\row(x,k)$ be
$x^{\nu}$ times either side of the identity
\[
 y^a(x+k)^b\bigl(G(x,k+1)+\sP(x)\bigr)-k^{a+b}G(x,k)
 =(x+1)^{e+a-b}(x+k+1)^b(x+k)^b+\sR(x)(x-k)^a x^{b-a}y^a
\]
of the proof of \cref{lem:direct-gosper}, where $\nu=1,0,0,3$ respectively. For
$\rC$ and $\rE$ let $\mathscr C_\row(x,k)$ be either side of the corresponding
identity of that proof multiplied by $y^2$ and by $y^2(2x-2k-1)$,
respectively. In each case both sides are polynomials in $k$ with
coefficients in $\Z[x]$, and their common expansion in powers of $k$ is as
follows; the line ``Multiplier'' repeats the factor just described.

\paragraph{Row $\rA$} Multiplier $x$.
\[
\begin{array}{@{}r@{\quad}l@{}}
 i&[k^i]\,\mathscr C_{\rA}(x,k)\\\hline
 0&- x (x + 1)^{3} (7 x^{2} - 2 x - 1)\\
 1&24 x^{2} (x + 1)^{2} (2 x + 1)\\
 2&- 24 x (x + 1) (5 x^{2} + 5 x + 1)\\
 3&8 (2 x + 1) (10 x^{2} + 10 x + 1)\\
 4&- 24 (5 x^{2} + 5 x + 1)\\
 5&24 (2 x + 1)\\
 6&-8
\end{array}
\]
\paragraph{Row $\rD$} Multiplier $1$.
\[
\begin{array}{@{}r@{\quad}l@{}}
 i&[k^i]\,\mathscr C_{\rD}(x,k)\\\hline
 0&x (x + 1)^{2} (2 x + 1)\\
 1&(x + 1) (2 x + 1) (3 x^{2} + 2 x + 1)\\
 2&- 5 x^{3} - 3 x^{2} + 2 x + 1\\
 3&2 x (2 x + 1)\\
 4&- x
\end{array}
\]
\paragraph{Row $(\gamma)$} Multiplier $1$.
\[
\begin{array}{@{}r@{\quad}l@{}}
 i&[k^i]\,\mathscr C_{(\gamma)}(x,k)\\\hline
 0&x^{2} (x + 1)^{2} (2 x + 1) (x^{2} + x + 1)\\
 1&2 x (x + 1) (2 x + 1) (3 x^{2} + 3 x + 1)\\
 2&(2 x + 1) (x^{2} + x + 1) (6 x^{2} + 6 x + 1)\\
 3&2 (2 x + 1) (3 x^{2} + 3 x + 1)\\
 4&(2 x + 1) (x^{2} + x + 1)
\end{array}
\]
\paragraph{Row $s_{10}$} Multiplier $x^3$.
\[
\begin{array}{@{}r@{\quad}l@{}}
 i&[k^i]\,\mathscr C_{s_{10}}(x,k)\\\hline
 0&- x^{3} (x + 1)^{4} (63 x^{3} - 3 x^{2} - 7 x - 1)\\
 1&16 x^{3} (x + 1)^{3} (2 x + 1) (4 x - 1) (4 x + 1)\\
 2&- 8 x^{2} (x + 1)^{2} (4 x - 1) (4 x + 1) (14 x^{2} + 14 x + 3)\\
 3&16 x (x + 1) (2 x + 1) (4 x - 1) (4 x + 1) (7 x^{2} + 7 x + 1)\\
 4&- 4 (4 x - 1) (4 x + 1) (70 x^{4} + 140 x^{3} + 90 x^{2} + 20 x + 1)\\
 5&16 (2 x + 1) (4 x - 1) (4 x + 1) (7 x^{2} + 7 x + 1)\\
 6&- 8 (4 x - 1) (4 x + 1) (14 x^{2} + 14 x + 3)\\
 7&16 (2 x + 1) (4 x - 1) (4 x + 1)\\
 8&- 4 (4 x - 1) (4 x + 1)
\end{array}
\]
\paragraph{Row $\rC$} Multiplier $y^2$.
\[
\begin{array}{@{}r@{\quad}l@{}}
 i&[k^i]\,\mathscr C_{\rC}(x,k)\\\hline
 0&- 2 (x + 1)^{2} (4 x + 1)\\
 1&- 2 (x + 1) (8 x^{2} - x - 3)\\
 2&2 (22 x^{2} + 22 x + 3)\\
 3&- 18 (2 x + 1)\\
 4&9
\end{array}
\]
\paragraph{Row $\rE$} Multiplier $y^2(2x-2k-1)$.
\[
\begin{array}{@{}r@{\quad}l@{}}
 i&[k^i]\,\mathscr C_{\rE}(x,k)\\\hline
 0&- 2 (x - 1) (x + 1)^{2} (2 x + 1)\\
 1&- 8 x (x + 1) (x^{2} - x - 1)\\
 2&4 (8 x^{3} + 3 x^{2} - 5 x - 1)\\
 3&- 8 (5 x^{2} + x - 1)\\
 4&16 x
\end{array}
\]

\subsection{The shift ratios of Lemma~\ref{lem:dual-normalization}}
For the five summands of \cref{sec:dual-five}, with the sums over $j$ written in
the form \eqref{eq:dual-single}, the quotients
$R_{1,0}=T(x+1,k)/T(x,k)$, $R_{-1,0}=T(x-1,k)/T(x,k)$ and
$R_{0,1}=T(x,k+1)/T(x,k)$ are obtained from $\Gamma(y+1)=y\Gamma(y)$ and are
listed in \cref{tab:dual-ratios}. With these ratios,
\eqref{eq:dual-certificate} becomes, after multiplication by the common
denominator, an identity between polynomials in $(x,k)$ with integer
coefficients; these polynomials are written out in
\cref{sec:app-dual-expanded}.
\begin{table}[ht]
\centering\small
\renewcommand{\arraystretch}{2.1}
\begin{tabular}{@{}ll@{}}\toprule
Row&Ratios\\\midrule
$s_7$&$R_{1,0}=\dfrac{(2k-x)(x+k+1)}{(x+1-k)^2}$,\quad
$R_{-1,0}=\dfrac{(x-k)^2}{(x+k)(2k+1-x)}$,\\
&$R_{0,1}=\dfrac{2(x-k)^2(2k+1)(x+k+1)}{(k+1)^2(2k+2-x)(2k+1-x)}$\\
$(\varepsilon)$&$R_{1,0}=\dfrac{(x-2k)^2}{(x+1-k)^2}$,\quad
$R_{-1,0}=\dfrac{(x-k)^2}{(x-2k-1)^2}$,\quad
$R_{0,1}=\dfrac{4(x-k)^2(2k+1)^2}{(x-2k-2)^2(x-2k-1)^2}$\\
$(\alpha)$&$R_{1,0}=\dfrac{2(x+1)^2(2x-2k+1)}{(x+1-k)^3}$,\quad
$R_{-1,0}=\dfrac{(x-k)^3}{2x^2(2x-2k-1)}$,\quad
$R_{0,1}=\dfrac{(x-k)^3(2k+1)}{(k+1)^3(2x-2k-1)}$\\
$s_{18}$&$R_{1,0}=\dfrac{2(2x-3k)(2x-3k+1)(x-2k+1)(2x-2k+1)}{(x-2k)(x-3k+1)(x+1-k)^2}$,\\
&$R_{-1,0}=\dfrac{(x-3k)(x-k)^2(x-2k-1)}{2(x-2k)(2x-3k-2)(2x-3k-1)(2x-2k-1)}$,\\
&$R_{0,1}=-\dfrac{(x-3k)(x-k)^2(2k+1)(x-3k-2)(x-3k-1)(x-2k-2)}
{(x-2k)(k+1)^2(2x-3k-3)(2x-3k-2)(2x-3k-1)(2x-2k-1)}$\\
$(\eta)$&$R_{1,0}=\dfrac{(x+1)^2(x-2k+1)\prod_{i=0}^{3}(4x-5k+i)}
{3(x-2k)(3x+1)(3x+2)(x-5k+1)(x+1-k)^3}$,\\
&$R_{-1,0}=\dfrac{3(x-5k)(x-k)^3(3x-2)(3x-1)(x-2k-1)}
{x^2(x-2k)\prod_{i=1}^{4}(4x-5k-i)}$,\\
&$R_{0,1}=-\dfrac{(x-k)^3(x-2k-2)\prod_{i=0}^{4}(x-5k-i)}
{(x-2k)(k+1)^3\prod_{i=1}^{5}(4x-5k-i)}$\\\bottomrule
\end{tabular}
\caption{Shift ratios of the five summands of \cref{sec:dual-five}.}
\label{tab:dual-ratios}
\end{table}

\subsection{The five rational identities of Lemma~\ref{lem:dual-normalization}}
\label{sec:app-dual-expanded}
For $i\in\{7,\varepsilon,\alpha,18,\eta\}$ let $\mathscr K_i(x,k)$ be either side of
\eqref{eq:dual-certificate}, with the ratios of \cref{tab:dual-ratios} and the
functions $Q_i$ of the proof of \cref{lem:dual-normalization}, multiplied by the
polynomial $\mathscr M_i(x,k)$ given below, which is the least common multiple of
the denominators of the four terms $R_{0,1}Q_i(x,k+1)$, $Q_i(x,k)$,
$(x+1)^3R_{1,0}$ and $\sR(x)R_{-1,0}$. After this multiplication each of the
four terms is a polynomial in $(x,k)$ with integer coefficients, so that each
side can be expanded by hand. Both sides give the same polynomial in $k$ with
coefficients in $\Z[x]$, whose coefficients are listed below; this common
expansion is \eqref{eq:dual-certificate} for the row in question. The
polynomials $\sP,\sR$ are those of \cref{tab:rows}; for instance, for $s_7$,
$\sP(x)=(2x+1)(13x^2+13x+4)$ and $\sR(x)=x(3-27x^2)$.

\paragraph{Row $s_7$ ($i=7$)} Multiplier $\mathscr M_{7}=(x+k)(x+1-k)^2(x-2k-1)$.
\[
\begin{array}{@{}r@{\quad}l@{}}
 i&[k^i]\,\mathscr K_{7}(x,k)\\\hline
 0&-2x(x+1)^{2}(7x^{3}-8x^{2}-9x-2)\\
 1&-2(x+1)\bigl(14x^{5}-35x^{4}-54x^{3}-29x^{2}-10x-2\bigr)\\
 2&139x^{5}+155x^{4}+25x^{3}-13x^{2}-8x-2\\
 3&-190x^{4}-267x^{3}-198x^{2}-91x-18\\
 4&75x^{3}+66x^{2}+27x+4
\end{array}
\]

\paragraph{Row $(\varepsilon)$ ($i=\varepsilon$)} Multiplier $\mathscr M_{\varepsilon}=(x+1-k)^2(x-2k-1)^2$.
\[
\begin{array}{@{}r@{\quad}l@{}}
 i&[k^i]\,\mathscr K_{\varepsilon}(x,k)\\\hline
 0&-(x+1)^{3}(7x^{4}-18x^{3}-9x^{2}+8x+4)\\
 1&4(x+1)^{2}(18x^{4}+3x^{3}-18x^{2}-13x-2)\\
 2&-4(x+1)(48x^{4}+69x^{3}+27x^{2}-2x-4)\\
 3&16(x+1)(3x+2)(4x^{2}+2x+1)\\
 4&-32x(x+1)(2x+1)
\end{array}
\]

\paragraph{Row $(\alpha)$ ($i=\alpha$)} Multiplier $\mathscr M_{\alpha}=(x+1-k)^3(2x-2k-1)$.
\[
\begin{array}{@{}r@{\quad}l@{}}
 i&[k^i]\,\mathscr K_{\alpha}(x,k)\\\hline
 0&-2(x+1)^{3}(12x^{3}-3x-1)\\
 1&-2(x+1)^{2}(24x^{4}-38x^{3}-33x^{2}+x+2)\\
 2&2(x+1)(124x^{4}+46x^{3}-81x^{2}-35x-2)\\
 3&-10(2x+1)(24x^{3}+19x^{2}-5x-2)\\
 4&4(110x^{3}+105x^{2}+15x-2)\\
 5&-96x(2x+1)\\
 6&32x
\end{array}
\]

\paragraph{Row $s_{18}$ ($i=18$)} Multiplier
\[
 \mathscr M_{18}=(x-k)^2(x+1-k)^2(x-2k)(x-2k-2)(2x-2k-1)(x-3k+1)(x-3k-2)\prod_{i=1}^{3}(2x-3k-i) .
\]
\[
\begin{array}{@{}r@{\quad}l@{}}
 i&[k^i]\,\mathscr K_{18}(x,k)\\\hline
 0&2x^{3}(x-2)^{2}(x-1)(x+1)^{3}(2x-3)(8x^{4}+x^{3}+6x^{2}+2x-2)\\
 1&\begin{array}[t]{@{}l@{}}2x^{2}(x-2)(x+1)^{2}\bigl(32x^{9}-448x^{8}+1075x^{7}\\\qquad-739x^{6}+71x^{5}+374x^{4}-762x^{3}+153x^{2}+214x-60\bigr)\end{array}\\
 2&\begin{array}[t]{@{}l@{}}-2x(x+1)\bigl(424x^{11}-4216x^{10}+9701x^{9}-4204x^{8}-5651x^{7}\\\qquad+7455x^{6}-8332x^{5}-1241x^{4}+7696x^{3}-914x^{2}-1120x+168\bigr)\end{array}\\
 3&\begin{array}[t]{@{}l@{}}2\bigl(2428x^{12}-15036x^{11}+10603x^{10}+22696x^{9}-14354x^{8}+13126x^{7}\\\qquad-5409x^{6}-42368x^{5}+5466x^{4}+18000x^{3}-1182x^{2}-1224x+72\bigr)\end{array}\\
 4&\begin{array}[t]{@{}l@{}}-2\bigl(7900x^{11}-28230x^{10}-15254x^{9}+44856x^{8}+671x^{7}\\\qquad+62093x^{6}+26695x^{5}-99502x^{4}-16796x^{3}+23276x^{2}+636x-504\bigr)\end{array}\\
 5&\begin{array}[t]{@{}l@{}}2\bigl(16120x^{10}-2700x^{9}-124378x^{8}+44268x^{7}-14868x^{6}\\\qquad+120099x^{5}+159731x^{4}-117888x^{3}-44858x^{2}+14739x+594\bigr)\end{array}\\
 6&\begin{array}[t]{@{}l@{}}-2\bigl(21424x^{9}+113290x^{8}-303921x^{7}+47103x^{6}\\\qquad-138270x^{5}+38646x^{4}+302333x^{3}-54130x^{2}-40137x+3672\bigr)\end{array}\\
 7&\begin{array}[t]{@{}l@{}}2\bigl(18572x^{8}+288508x^{7}-433184x^{6}+137647x^{5}\\\qquad-242783x^{4}-186218x^{3}+262457x^{2}+9327x-12708\bigr)\end{array}\\
 8&-6\bigl(3380x^{7}+128802x^{6}-138123x^{5}+86958x^{4}-44808x^{3}-93087x^{2}+33445x+3732\bigr)\\
 9&18\bigl(352x^{6}+35372x^{5}-31904x^{4}+26498x^{3}+5287x^{2}-17140x+1254\bigr)\\
 10&-54\bigl(16x^{5}+5994x^{4}-5477x^{3}+3429x^{2}+2878x-1116\bigr)\\
 11&972(96x^{3}-106x^{2}+3x+46)\\
 12&-5832(x-2)(2x+1)
\end{array}
\]

\paragraph{Row $(\eta)$ ($i=\eta$)} Multiplier
\[
 \mathscr M_{\eta}=3(3x+1)(3x+2)(x+1-k)^3(x-2k)(x-5k+1)\prod_{i=1}^{4}(4x-5k-i) .
\]
\[
\begin{array}{@{}r@{\quad}l@{}}
 i&[k^i]\,\mathscr K_{\eta}(x,k)\\\hline
 0&x(x-3)(x-2)(x-1)(x+1)^{4}\bigl(4597x^{6}+1993x^{5}-1394x^{4}-560x^{3}-152x^{2}-8x+24\bigr)\\
 1&\begin{array}[t]{@{}l@{}}-6(x+1)^{3}\bigl(24287x^{10}-93781x^{9}+43145x^{8}+109555x^{7}\\\qquad-38539x^{6}-37343x^{5}+3850x^{4}+2395x^{3}+1277x^{2}+274x-120\bigr)\end{array}\\
 2&\begin{array}[t]{@{}l@{}}3(x+1)^{2}\bigl(669148x^{10}-1488128x^{9}-1254900x^{8}+2147265x^{7}\\\qquad+1186744x^{6}-585759x^{5}-304915x^{4}-14840x^{3}+5583x^{2}+6862x+1340\bigr)\end{array}\\
 3&\begin{array}[t]{@{}l@{}}-2(x+1)\bigl(5542596x^{10}-6797502x^{9}-20155665x^{8}+1896060x^{7}+15398118x^{6}\\\qquad+4244649x^{5}-1833775x^{4}-891010x^{3}-217914x^{2}-27997x+7640\bigr)\end{array}\\
 4&\begin{array}[t]{@{}l@{}}3\bigl(10578364x^{10}-5214461x^{9}-50924810x^{8}-36752620x^{7}+13532967x^{6}\\\qquad+19849382x^{5}+4777340x^{4}-99905x^{3}-262856x^{2}-186196x-38805\bigr)\end{array}\\
 5&\begin{array}[t]{@{}l@{}}-30\bigl(1767244x^{9}-1599123x^{8}-8605080x^{7}-5943270x^{6}\\\qquad+436784x^{5}+1310248x^{4}+339345x^{3}+122915x^{2}+46912x+2885\bigr)\end{array}\\
 6&\begin{array}[t]{@{}l@{}}75\bigl(719168x^{8}-1016486x^{7}-3479970x^{6}-2071145x^{5}\\\qquad-87908x^{4}+82546x^{3}-34285x^{2}+5510x+5550\bigr)\end{array}\\
 7&-750\bigl(44032x^{7}-87770x^{6}-201635x^{5}-85865x^{4}+3778x^{3}-1595x^{2}-4815x-650\bigr)\\
 8&9375\bigl(1196x^{6}-3144x^{5}-4740x^{4}-641x^{3}+870x^{2}+168x-49\bigr)\\
 9&-31250\bigl(52x^{5}-172x^{4}-149x^{3}+70x^{2}+80x+19\bigr)
\end{array}
\]


\begin{thebibliography}{99}\raggedright

\bibitem{Gessel1982}
I.~Gessel,
\emph{Some congruences for Ap\'ery numbers},
J. Number Theory \textbf{14} (1982), no.~3, 362--368.
\href{https://doi.org/10.1016/0022-314X(82)90071-3}{10.1016/0022-314X(82)90071-3}.

\bibitem{Straub2024}
A.~Straub,
\emph{Gessel--Lucas congruences for sporadic sequences},
Monatsh. Math. \textbf{203} (2024), 883--898.
\href{https://doi.org/10.1007/s00605-023-01894-3}{10.1007/s00605-023-01894-3}. \href{https://arminstraub.com/downloads/pub/gessel-lucas.pdf}{Corrected author version}, 10 December 2024.

\bibitem{Gorodetsky2023}
O.~Gorodetsky,
\emph{New representations for all sporadic Ap\'ery-like sequences, with applications to congruences},
Exp. Math. \textbf{32} (2023), no.~4, 641--656. \href{https://doi.org/10.1080/10586458.2021.1982080}{10.1080/10586458.2021.1982080}.

\bibitem{MalikStraub2016}
A.~Malik and A.~Straub,
\emph{Divisibility properties of sporadic Ap\'ery-like numbers},
Res. Number Theory \textbf{2} (2016), Article~5.
\href{https://doi.org/10.1007/s40993-016-0036-8}{10.1007/s40993-016-0036-8}. \href{https://arxiv.org/abs/1508.00297v1}{arXiv:1508.00297v1}.

\bibitem{OsburnSahuStraub2016}
R.~Osburn, B.~Sahu, and A.~Straub,
\emph{Supercongruences for sporadic sequences},
Proc. Edinb. Math. Soc. \textbf{59} (2016), no.~2, 503--518. \href{https://doi.org/10.1017/S0013091515000255}{10.1017/S0013091515000255}.

\bibitem{OsburnSahu2013}
R.~Osburn and B.~Sahu,
\emph{A supercongruence for generalized Domb numbers},
Funct. Approx. Comment. Math. \textbf{48} (2013), no.~1, 29--36. \href{https://doi.org/10.7169/facm/2013.48.1.3}{10.7169/facm/2013.48.1.3}. \href{https://arxiv.org/abs/1201.6195v2}{arXiv:1201.6195v2}.

\bibitem{Gorodetsky2019}
O.~Gorodetsky,
\emph{$q$-congruences, with applications to supercongruences and the cyclic sieving phenomenon},
Int. J. Number Theory \textbf{15} (2019), 1919--1968. \href{https://doi.org/10.1142/S1793042119501069}{10.1142/S1793042119501069}. \href{https://arxiv.org/abs/1805.01254v2}{arXiv:1805.01254v2}.

\bibitem{AlinquantOsburn2024}
B.~Alinquant and R.~Osburn,
\emph{On sporadic sequences},
Monatsh. Math. \textbf{205} (2024), 217--234.
\href{https://doi.org/10.1007/s00605-024-01994-8}{10.1007/s00605-024-01994-8}. \href{https://arxiv.org/abs/2312.07134v2}{arXiv:2312.07134v2}.

\bibitem{StraubErrata}
A.~Straub,
\emph{Correction on the web page for Gessel--Lucas congruences for sporadic sequences},
\href{https://arminstraub.com/pub/gessel-lucas}{author's publication page}, accessed 9 December 2026.

\bibitem{RYK2021}
E.~Rowland, R.~Yassawi, and C.~Krattenthaler,
\emph{Lucas congruences for the Ap\'ery numbers modulo $p^2$},
Integers \textbf{21} (2021), \href{https://math.colgate.edu/~integers/v20/v20.pdf}{Paper A20}. \href{https://arxiv.org/abs/2005.04801v3}{arXiv:2005.04801v3}.
\href{https://doi.org/10.48550/arXiv.2005.04801}{10.48550/arXiv.2005.04801}.

\bibitem{Tsuruta2026}
S.~Tsuruta,
\emph{A Casoratian route to Dwork-type congruences for the second solutions of Ap\'ery-like recurrences},
\href{https://tsurutalab.org/papers/apery-seed-theorem-appendix-2026-07.pdf}{author's manuscript}, July 2026.

\bibitem{Liu2024Bernoulli}
J.-C.~Liu,
\emph{Supercongruences involving Ap\'ery-like numbers and Bernoulli numbers},
\href{https://arxiv.org/abs/2403.19503v2}{arXiv:2403.19503v2} (2024).
\href{https://doi.org/10.48550/arXiv.2403.19503}{10.48550/arXiv.2403.19503}.

\bibitem{MaoFranel2023}
G.-S.~Mao,
\emph{Congruences involving Franel numbers and Ap\'ery-like numbers},
preprint, December 2023, author PDF uploaded 8 January 2025.
\href{https://doi.org/10.13140/RG.2.2.23378.73922}{10.13140/RG.2.2.23378.73922}.

\bibitem{Beukers2022}
F.~Beukers,
\emph{$p$-linear schemes for sequences modulo $p^r$},
Indag. Math. (N.S.) \textbf{35} (2024), no.~4, 698--707.
\href{https://doi.org/10.1016/j.indag.2023.12.003}{10.1016/j.indag.2023.12.003}. \href{https://arxiv.org/abs/2211.15240v3}{arXiv:2211.15240v3}.

\bibitem{RowlandYassawi2026}
E.~Rowland and R.~Yassawi,
\emph{Algebraic power series and their automatic complexity modulo prime powers},
Math. Comp., published electronically 25 June 2026.
\href{https://doi.org/10.1090/mcom/4227}{10.1090/mcom/4227}. \href{https://arxiv.org/abs/2408.00750v4}{arXiv:2408.00750v4}.

\bibitem{Shvets2026}
A.~Shvets,
\emph{Linear-exponent bounds for the automatic complexity of rational diagonals modulo prime powers},
preprint, 28 November 2026. \href{https://arxiv.org/abs/2611.01481v2}{arXiv:2611.01481v2}.
\href{https://doi.org/10.48550/arXiv.2611.01481}{10.48550/arXiv.2611.01481}.

\bibitem{Kohen2026}
N.~Kohen,
\emph{A linear representation for constant term sequences mod $p^a$ with applications to uniform recurrence},
J. Integer Seq. \textbf{29} (2026),
\href{https://cs.uwaterloo.ca/journals/JIS/VOL29/Kohen/kohen9.html}{Article 26.4.2}.

\bibitem{Cooper2012}
S.~Cooper,
\emph{Sporadic sequences, modular forms and new series for $1/\pi$},
Ramanujan J. \textbf{29} (2012), 163--183.
\href{https://doi.org/10.1007/s11139-011-9357-3}{10.1007/s11139-011-9357-3}.

\bibitem{Cooper2024}
S.~Cooper,
\emph{Ap\'ery-like sequences defined by four-term recurrence relations},
in: Classical Hypergeometric Functions and Generalizations,
Contemporary Mathematics \textbf{818}, American Mathematical Society,
Providence, RI, 2025, 137--179.
\href{https://doi.org/10.1090/conm/818/16373}{10.1090/conm/818/16373}. \href{https://arxiv.org/abs/2302.00757v2}{arXiv:2302.00757v2}.

\bibitem{PinedaZenodo2026}
S.~Pineda Montoya,
\emph{Verification program and computational record for ``Higher Gessel--Lucas congruences and logarithmic columns for the fifteen sporadic Ap\'ery-like sequences''}, version~1.0.0,
Zenodo, 2026.
\href{https://doi.org/10.5281/zenodo.25034836}{10.5281/zenodo.25034836}.

\bibitem{Sun2018}
Z.-H.~Sun,
\emph{Congruences involving binomial coefficients and Ap\'ery-like numbers},
Publ. Math. Debrecen \textbf{96} (2020), no.~3--4, 315--346.
\href{https://doi.org/10.5486/PMD.2020.8577}{10.5486/PMD.2020.8577}. \href{https://arxiv.org/abs/1803.10051v7}{arXiv:1803.10051v7}.

\bibitem{SunAIMS2022}
Z.-H.~Sun,
\emph{Supercongruences involving Ap\'ery-like numbers and binomial coefficients},
AIMS Mathematics \textbf{7} (2022), no.~2, 2729--2781.
\href{https://doi.org/10.3934/math.2022153}{10.3934/math.2022153}.
\end{thebibliography}
\end{document}